\documentclass[11pt]{amsart}
\usepackage[letterpaper, total={15.5cm, 21.5cm}]{geometry}
\usepackage{amsmath}
\usepackage{amssymb}
\usepackage{amsfonts}
\usepackage{amscd}
\usepackage{mathrsfs}
\usepackage{amsthm}
\usepackage[numbers]{natbib}
\usepackage{xcolor}
\usepackage{array}
\usepackage{tikz}
\usepackage{placeins}
\usepackage{longtable}
\usepackage[hidelinks]{hyperref}
\newcounter{eqanchor}
\AddToHook{env/equation/begin}{\stepcounter{eqanchor}}
\AtBeginDocument{}

\theoremstyle{plain}

\theoremstyle{plain}
\newtheorem{theorem}{Theorem}[section]
\newtheorem{lemma}[theorem]{Lemma}
\newtheorem{corollary}[theorem]{Corollary}
\newtheorem{proposition}[theorem]{Proposition}
\newtheorem{conjecture}[theorem]{Conjecture}

\theoremstyle{remark}
\newtheorem{remark}[theorem]{Remark}
\newtheorem{definition}[theorem]{Definition}

\newcommand{\CC}{{\rm\bf C}}
\newcommand{\RR}{{\rm\bf R}}
\newcommand{\QQ}{{\rm\bf Q}}
\newcommand{\ZZ}{{\rm\bf Z}}
\newcommand{\NN}{{\rm\bf N}}

\newcommand{\PP}{{\rm\bf P}}

\newcommand{\OO}{\mathcal{O}}

\DeclareMathOperator{\diag}{\mathrm{diag}}
\DeclareMathOperator{\Gm}{\mathrm{{\bf G}_m}}
\DeclareMathOperator{\GL}{\mathrm{GL}}
\DeclareMathOperator{\SL}{\mathrm{SL}}

\DeclareMathOperator{\Oo}{\mathrm{O}}
\DeclareMathOperator{\U}{\mathrm{U}}
\DeclareMathOperator{\SO}{\mathrm{SO}}

\DeclareMathOperator{\Sp}{\mathrm{Sp}}

\DeclareMathOperator{\Int}{\mathrm{Int}}

\DeclareMathOperator{\End}{\mathrm{End}}
\DeclareMathOperator{\Hom}{\mathrm{Hom}}

\DeclareMathOperator{\Tor}{\mathrm{Tor}}

\DeclareMathOperator{\image}{\mathrm{im}}

\DeclareMathOperator{\tr}{\mathrm{tr}}

\DeclareMathOperator{\ind}{\mathrm{Ind}}

\DeclareMathOperator{\Ad}{\mathrm{Ad}}
\DeclareMathOperator{\ad}{\mathrm{ad}}

\DeclareMathOperator{\Lie}{\mathrm{Lie}}

\DeclareMathOperator{\sgn}{\mathrm{sgn}}

\DeclareMathOperator{\pr}{\mathrm{pr}}

\DeclareMathOperator{\D}{{\mathcal D}}

\DeclareMathOperator{\ev}{\mathrm{ev}}

\newcommand{\liea}{{\mathfrak {a}}}
\newcommand{\lieb}{{\mathfrak {b}}}
\newcommand{\liec}{{\mathfrak {c}}}

\newcommand{\lieg}{{\mathfrak {g}}}
\newcommand{\lieh}{{\mathfrak {h}}}

\newcommand{\liek}{{\mathfrak {k}}}
\newcommand{\liel}{{\mathfrak {l}}}
\newcommand{\liem}{{\mathfrak {m}}}
\newcommand{\lien}{{\mathfrak {n}}}

\newcommand{\liep}{{\mathfrak {p}}}
\newcommand{\lieq}{{\mathfrak {q}}}

\newcommand{\lies}{{\mathfrak {s}}}
\newcommand{\liet}{{\mathfrak {t}}}
\newcommand{\lieu}{{\mathfrak {u}}}

\newcommand{\liez}{{\mathfrak {z}}}
\newcommand{\liegl}{{\mathfrak {gl}}}
\newcommand{\liesl}{{\mathfrak {sl}}}
\newcommand{\lieso}{{\mathfrak {so}}}

\newcommand{\Ll}{{\mathcal {L}}}
\newcommand{\Mm}{{\mathcal {M}}}

\newcommand{\mscfootnote}[1]{{%
  \let\thempfn\relax
  \footnotetext[0]{\emph{#1}}%
}}

\newcommand{\Hh}{{\mathcal {H}}}

\newcommand{\xnum}[2]{#2}

\begin{document}

\title[Multiplicity one and automatic continuity]{Multiplicity one for Harish-Chandra modules\\and automatic continuity}
\author{Fabian Januszewski}
\address{Institut f\"ur Mathematik, Fakult\"at EIM, Paderborn University, Warburger Str.\ 100, 33098 Paderborn, Germany}
\email{fabian.januszewski@math.uni-paderborn.de}
\date{December 30, 2026}

\subjclass[2020]{Primary: 22E47; Secondary: 11F70, 14M15, 22E45, 22E46}
\keywords{Harish-Chandra modules, multiplicity one, automatic continuity, cohomological induction, Rankin--Selberg periods, Gan--Gross--Prasad pairs, local cohomology}

\begin{abstract}
Let $G$ be a real reductive group, $H$ a reductive subgroup and $V$ a cohomologically induced Harish-Chandra module. We study the
equivariant linear functionals on the $K$-finite vectors of $V$ for a character of $H$, without assuming that they are continuous. We give geometric
conditions, on the orbits of the complexification of $H\cap K$ on a closed orbit of the complexification of $K$ in the flag variety, under which these functionals form a space of
dimension at most one and are determined by their restriction to the bottom layer, or to one step of the Hodge filtration. If a
non-zero continuous functional exists, every such functional is then continuous. We verify the conditions for the Rankin--Selberg pair
$(\GL_{n+1}\times\GL_n,\GL_n)$ over $\RR$ and $\CC$, under conditions on the parameters, for discrete series representations of $\U(p+1,q)\times\U(p,q)$ and
tempered cohomological representations of $\SO(p+1,q)\times\SO(p,q)$ whose Harish-Chandra parameters satisfy an interlacing
condition, and for three families of symmetric pairs. We also show by examples that the conditions at the non-open orbits do not follow
from the contribution of the open orbit.
\end{abstract}

\maketitle

{
\small
\tableofcontents
}

\begingroup\emergencystretch=3em
\section{Introduction}\label{mult:sec:introduction}

Let $G$ be a real reductive group with maximal compact subgroup $K$, $H\subseteq G$ a closed reductive
subgroup with maximal compact subgroup $L=H\cap K$, $\psi$ a continuous character of $H$, and $V$ a
Harish-Chandra module of finite length for $(\lieg,K)$. An element of $\Hom_{\lieh,L}(V,\psi)$ is a linear
form on the $K$-finite vectors only. We call it {\em continuous} if it extends to a continuous linear form on
the Casselman--Wallach globalization $V^\infty$; the extension is then $H$-equivariant (Lemma
\ref{mult:lem:equivariantextension}). For cohomologically induced modules $V$, the present paper studies whether every element of $\Hom_{\lieh,L}(V,\psi)$
is continuous, what the dimension of this space is, and how its elements restrict to a bottom layer $B\subseteq V$.

The question arises in the arithmetic of critical values. In the author's approach to period relations for the Rankin--Selberg $L$-functions of $\GL_{n+1}\times\GL_n$
\cite{januszewskiperiodrelations}, the archimedean zeta integral (a continuous $H$-equivariant functional on
$V^\infty$) is compared with Sun's cohomologically induced functional \cite{sun2019}. The latter is defined on the
Harish-Chandra module $V$ and is not a priori continuous; its continuity is carried as a hypothesis in loc.\ cit. The
conjectures on the archimedean Rankin--Selberg functional on which these period relations rest were first formulated in
\cite[Conjectures 4.3 and 4.6]{januszewskiperiodrelationsI}, where their reduction to the continuity of a
cohomologically induced functional is announced \cite[p.~6549]{januszewskiperiodrelationsI}. For symmetric pairs,
automatic continuity is known for all characters \cite[Theorem 1.1]{sun2019}, following van den Ban and Delorme
\cite{bandelorme1988} and Brylinski and Delorme \cite{brylinskidelorme1992}, whose written proofs treat the trivial
character. The Rankin--Selberg pair $(\GL_{n+1}\times\GL_n,\GL_n)$ is not symmetric. In the companion paper
\cite{indfunct}, the cohomologically induced functional for the Rankin--Selberg pair is shown to be continuous for every
quasi-character whenever the two factors of $V$ are irreducible, cohomological and essentially tempered. The proof
proceeds by comparison with the Rankin--Selberg functional, and the method concerns this one functional. The present
paper bounds the dimension of $\Hom_{\lieh,L}(V,\psi)$ at the level of Harish-Chandra modules for all equivariant
functionals at once. It also applies to pairs for which no family of characters as in
\cite[Remark~\xnum{ind:rmk:scopeII}{6.9}]{indfunct} is available, including the orthogonal and unitary
Gan--Gross--Prasad pairs.

Let $W_\psi(V)$ be the span of the vectors $Xv-d\psi(X)v$ and $lv-\psi(l)v$, $X\in\lieh$, $l\in L$, $v\in V$, so that
$\Hom_{\lieh,L}(V,\psi)$ is the dual of $V/W_\psi(V)$. We say that $V$ is generated by $B$ modulo $\psi$ if
$$
V\;=\;B+W_\psi(V),
$$
equivalently, if restriction $\Hom_{\lieh,L}(V,\psi)\to\Hom_L(B,\psi|_L)$ is injective. We prove this together with
$\dim\Hom_{\lieh,L}(V,\psi)\leq1$, and deduce continuity from one continuous functional. The passage from multiplicity
one to continuity is elementary: if $\dim\Hom_{\lieh,L}(V,\psi)\leq1$, and if there is one non-zero
continuous $H$-equivariant functional $\Lambda$ on $V^\infty$, then every element of $\Hom_{\lieh,L}(V,\psi)$
is a multiple of $\Lambda|_V$ (Proposition \ref{mult:prop:multone}). Except where another source is named, the results below are obtained in this way from Theorem A (a theorem on an
abstract datum, stated in section~\ref{mult:sec:introtheoremA}) and its variants. We first state them case by case.

\subsection{Main results}\label{mult:sec:intromain}

{\em The Rankin--Selberg pair.} Let $F_v\in\{\RR,\CC\}$, set $G=\GL_{n+1}(F_v)\times\GL_n(F_v)$, and embed
$H=\GL_n(F_v)$ diagonally. Let $\pi$ and $\sigma$ be irreducible cohomological essentially tempered $(\lieg,K)$-modules
of $\GL_{n+1}(F_v)$ and $\GL_n(F_v)$, put $V=\pi\otimes\sigma$, and let $B$ be the tensor product of their bottom
layers $B_\pi$ and $B_\sigma$ (section~\ref{mult:sec:rsdatum}). At a real place with $n\geq2$, Theorem A yields bottom
layer generation $V=B+W_\psi(V)$, the equalities
$$
\dim\Hom_{\lieh,L}(V,\psi)\;=\;\dim\Hom_H(V^\infty,\psi)\;=\;\dim\Hom_L(B,\psi|_L)\;=\;1,
$$
automatic continuity, and the non-vanishing of the archimedean Rankin--Selberg functional on the bottom layer. These
conclusions hold for every continuous character $\psi$ of $H$ under an interlacing condition (Il) on the highest
weights of the bottom layers, which is satisfied for balanced weights (section~\ref{mult:sec:caseRSreal}; Theorem
\ref{mult:thm:rsreal}). When $n=2$, the weaker condition $\Hom_L(B,\psi|_L)\neq0$ suffices and is necessary for bottom
layer generation (Proposition \ref{mult:prop:rsrealtwo}). When $n=1$, the hypotheses of Theorem A are verified in
section~\ref{mult:sec:example}. At a complex place, the same conclusions hold for every $n\geq1$ where a distance
between the highest weight of $B_\pi$ and that of $B_\sigma^*$ twisted by $\psi|_L$ vanishes. They follow from Theorem A
itself with the orbits and cocharacters of section~\ref{mult:sec:glblock}, which serve for the unitary groups as well
(Proposition \ref{mult:prop:rscomplexlocal}). For $n\geq2$, a variant of Theorem A in which localization is replaced by
an Euler characteristic (Corollary \ref{mult:cor:routeE}) recovers these conclusions where this distance vanishes, and
in a range where it is positive still yields multiplicity one and continuity, with vanishing on the bottom layer
(Theorem \ref{mult:thm:rscomplex}). For $n\geq2$, these conclusions hold for finite products of real and
complex places, provided that each real place satisfies (Il) (or $\Hom_L(B,\psi|_L)\neq0$ when $n=2$) and each complex
place has vanishing distance (Theorem \ref{mult:thm:A}\,(5)). Where the distance is positive, the positivity condition
(G5) of Theorem A fails at some orbit for every choice of tori and cocharacters satisfying (G2)--(G4). This occurs at a
complex place (Proposition \ref{mult:prop:rscomplexlocal}\,(iii)), and likewise at a real place for $n\geq2$ at every
parameter of positive distance (Proposition \ref{mult:prop:rsrealfailure}). The proof of Theorem \ref{mult:thm:rsreal}
uses neither the theorem of Sun and Zhu nor that of Aizenbud, Gourevitch, Kr\"otz and Liu \cite{agkl2016}.

For $\GL_3(\RR)\times\GL_2(\RR)$ multiplicity one at the level of Harish-Chandra modules goes back to Kasten and Schmidt. They
show by an explicit calculation in the universal enveloping algebra, without a continuity assumption, that a non-zero
equivariant pairing of $\pi$ and $\sigma$ does not vanish on the minimal $K$-types, if these occur with multiplicity one and their highest weights
satisfy $k_1>l_1$, which is (Il) for $n=2$ \cite[Theorem 4.4 and Remark, p.~247]{kastenschmidt2008}. This is bottom layer generation, and
$\dim\Hom_{\lieh,L}(V,\psi)\leq\dim\Hom_L(B,\psi|_L)=1$ follows for every $\psi$. Theorem \ref{mult:thm:rsreal} gives another proof for $n=2$.

{\em Combined with \cite{indfunct}.} For a non-zero seed and the character $\psi=\chi^{-1}$ attached to a
quasi-character $\chi$, the cohomologically induced functional $\eta_{\lieh,0}$ of \cite{indfunct} lies in
$\Hom_{\lieh,L}(V,\psi)$. In the ranges covered by the results above (Theorem \ref{mult:thm:rsreal}, Proposition
\ref{mult:prop:rsrealtwo}, Proposition \ref{mult:prop:rscomplexlocal}\,(ii) and Theorem \ref{mult:thm:rscomplex}), we
obtain the continuity of $\eta_{\lieh,0}$ independently of \cite[Corollary~\xnum{ind:cor:C}{6.7}]{indfunct}. We also
obtain multiplicity one for every character, including those in the finite union of cosets of $\ZZ$ at which
multiplicity one is not claimed in loc.\ cit. By \cite[Theorem~\xnum{ind:thm:NR}{5.7}]{indfunct}, the functional
$\eta_{\lieh,0}$ is non-zero on $B$ if and only if $\Hom_L(B,\psi|_L)\neq0$. Where $\Hom_L(B,\psi|_L)\neq0$ as well,
combining this with the results above gives $\eta_{\lieh,0}=a\,\Lambda_\psi|_V$ with $a\neq0$, where $\Lambda_\psi$ is
the archimedean Rankin--Selberg functional. In the range of Theorem \ref{mult:thm:rscomplex}\,(b), both
$\eta_{\lieh,0}$ and $\Lambda_\psi$ vanish on $B$. For all parameters for which the two factors of $V$ are irreducible,
essentially tempered and cohomological, another method establishes the continuity of $\eta_{\lieh,0}$ and multiplicity
one off a discrete set \cite[Corollary~\xnum{ind:cor:C}{6.7}]{indfunct}. Under the same hypotheses and the branching
condition, the non-vanishing of $\Lambda_\psi$ on the bottom layer is proved for every $n$, at all archimedean places
and for every quasi-character in \cite[Corollary~\xnum{ind:cor:Cbottom}{6.8}]{indfunct}.

For balanced weights and the critical characters, the non-vanishing of the archimedean Rankin--Selberg
functional on the bottom layer is a theorem of Sun \cite[Proposition 4.1 and section 6.2]{sun2017}, from which he
deduces that the functional induces a non-zero map in relative Lie algebra cohomology, the non-vanishing
hypothesis at infinity \cite[Theorems A and C]{sun2017}. His proof proceeds by translation from a positive matrix
coefficient integral on the minimal $K$-type and uses the multiplicity one theorems of Aizenbud and Gourevitch and
of Sun and Zhu \cite[Lemma 4.7]{sun2017}. Under their respective hypotheses, Theorem \ref{mult:thm:rsreal}\,(iv) and Theorem \ref{mult:thm:rscomplex}\,(a) give the
non-vanishing on the bottom layer for every continuous character of $H$, critical or not. At a real place, condition
(Il) holds for balanced weights (Lemma \ref{mult:lem:rsrealinterlacing}), so for $n\geq2$ and the critical characters
Theorem \ref{mult:thm:rsreal}\,(iv) gives a second proof of Sun's statement on the bottom layer at the real places. The
passage to cohomology is not treated here. For balanced coefficient systems and all generic cohomological
representations (not necessarily essentially tempered), Jin, Liu and Sun prove the non-vanishing of the archimedean
modular symbols as a consequence of their archimedean period relations \cite[Theorem 1.6\,(b)]{jinliusun2025}.

{\em Unitary groups.} For the unitary groups Theorem A applies at the Harish-Chandra orders of Gan--Gross--Prasad type with
$+$-interlacing (section~\ref{mult:sec:unitary}), and (An) is supplied by He's proof of the archimedean
Gan--Gross--Prasad conjecture for discrete series \cite{he2017}.

\medskip
\noindent{\bf Theorem G} (Theorem \ref{mult:thm:G}). {\em Let $\pi$ and $\sigma$ be discrete series representations of
$\U(p+1,q)$ and $\U(p,q)$ whose Harish-Chandra order is a Gan--Gross--Prasad order with $+$-interlacing, and
$H=\Delta\U(p,q)$. Then
$$
\dim\Hom_{\lieh,L}(\pi\otimes\sigma,\CC)\;=\;\dim\Hom_H(\pi^\infty\hat\otimes\sigma^\infty,\CC)\;=\;1,
$$
every $(\lieh,L)$-invariant functional on $\pi\otimes\sigma$ is continuous, and $\pi\otimes\sigma$ is generated modulo
$W_\psi(\pi\otimes\sigma)$, $\psi$ trivial, by the $d_0$-th step of the product of the Hodge filtrations, $d_0$ being given explicitly. If
$d_0=0$, the invariant functionals are non-zero on the tensor product of the minimal $K$-types, and if
$d_0>0$, they vanish on it.}
\medskip

The bound $\dim\Hom_H(\pi^\infty\hat\otimes\sigma^\infty,\CC)\leq1$ is a case of the theorem of Sun and Zhu
\cite{sunzhu2012}, and the existence of a non-zero continuous invariant functional is He's theorem; what Theorem
G adds is the bound at the level of Harish-Chandra modules, the automatic continuity, and the statements on the
bottom layer. It says nothing at the Gan--Gross--Prasad orders without $+$-interlacing (see the paragraph
preceding Remark \ref{mult:rmk:Gliterature}).

{\em Orthogonal groups.} For the orthogonal groups $\SO(p+1,q)\times\SO(p,q)$ the orbits and cocharacters on the factor of the
flag varieties belonging to $\SO(p+1)\times\SO(p)$ are those of the Rankin--Selberg pair at a real place, of size $p$. For $q=1$,
$n=p+1$, Theorem A gives the following.

\medskip
\noindent{\bf Theorem O} (Theorem \ref{mult:thm:O}). {\em Let $n\geq3$, and let $\pi$, $\sigma$ be tempered cohomological
representations of $\SO(n,1)$ and $\SO(n-1,1)$ with coefficient systems $E_a$, $E_b$ such that
$\Hom_{\SO(n,\CC)}(E_a\otimes E_b,\CC)\neq0$, $V=\pi\otimes\sigma$, $B$ the tensor product of the bottom layers, and
$\psi$ one of the two characters of $H$ trivial on $H^0$. Then $V=B+W_\psi(V)$ and $\dim\Hom_{\lieh,L}(V,\psi)\leq
1=\dim\Hom_L(B,\psi|_L)$. If in addition there is a non-zero continuous $H$-equivariant functional
$\pi^\infty\hat\otimes\sigma^\infty\to\CC_\psi$ \textup{(}hypothesis \textup{(An))}, then $\dim\Hom_H(\pi^\infty\hat\otimes\sigma^\infty,\psi)=1$,
every element of $\Hom_{\lieh,L}(V,\psi)$ is continuous, and the restriction maps to $\Hom_{\lieh,L}(V,\psi)$ and to $\Hom_L(B,\psi|_L)$ are
isomorphisms of lines.}
\medskip

The hypothesis (An) follows from statements of the preprint \cite{luo2020} and of \cite{chenluo2022} (Proposition
\ref{mult:prop:oggpexistence}, Remark \ref{mult:rmk:oggppreprints}), and we carry it as a hypothesis. The first half of
Theorem O does not depend on it. The bound $\dim\Hom_H(\pi^\infty\hat\otimes\sigma^\infty,\psi)\leq1$ is a case of the
theorem of Sun and Zhu \cite{sunzhu2012}, and equality follows from statements of \cite{luo2020} and
\cite{chenluo2022}. For $(\Oo(1,n),\Oo(1,n-1))$, automatic continuity is known for the spherical principal series and
their subquotients \cite[Corollary 4.12]{frahmorsted2019}, while for trivial $\sigma$ the pair is symmetric. For
tempered cohomological representations with non-trivial coefficients, Theorem O adds the bound at the level of
Harish-Chandra modules, the injectivity of restriction to the bottom layer, and, under (An), automatic continuity and
the isomorphisms with the bottom layer.

For $q\geq2$, the interlacing condition $\Hom_{\SO(p+q,\CC)}(E_a\otimes E_b,\CC)\neq0$ is not the relevant one. This
condition forces the Harish-Chandra parameters, ordered by absolute value, to alternate between $\pi$ and $\sigma$,
beginning with $\pi$. A Gan--Gross--Prasad order, by contrast, places only parameters of the block $\SO(p+1)$ of $\pi$
and of the block $\SO(q)$ of $\sigma$ at the odd positions; for $q\geq2$, no alternating order beginning with $\pi$ is
of this kind. For the Gan--Gross--Prasad orders with $+$-interlacing, condition (O$^+$), Theorem A gives an analogue of
Theorem G (Theorem O$'$, Theorem \ref{mult:thm:Oprime}). It gives $\dim\Hom_{\lieh,L}(V,\psi)\leq1$ and
$V=\mathrm{Fil}_{d_0}V+W_\psi(V)$, with $d_0$ given by the parameters of the blocks $\SO(q)$, together with automatic
continuity under (An), which we carry as a hypothesis. For $q=1$, this is Theorem O. For $p\geq1$, hypothesis (An)
follows from statements of \cite{luo2020} and \cite{chenluo2022} together with a hypothesis (V), namely that the
parametrization of discrete series packets over pure inner forms used there agrees with that of Kaletha
\cite{kaletha2016}, while for $p=0$ it holds (Proposition \ref{mult:prop:oqexistence}). Along the way, Conjecture
\ref{mult:conj:Ua} is proved for these pairs (Theorem \ref{mult:thm:oqlp}). For the bound on the factor
$\SO(p+1)\times\SO(p)$, the cocharacters of the Rankin--Selberg pair are replaced by cocharacters with powers of $2$ as
coefficients.

{\em Linear periods.} We also treat, as examples of Theorem A in the symmetric shape, the linear periods
$(\GL_{2n}(\RR),\GL_n(\RR)\times\GL_n(\RR))$ (Theorem \ref{mult:thm:fj}) and the pairs
$(\GL_{2n+1}(\RR),\GL_{n+1}(\RR)\times\GL_n(\RR))$ (Theorem \ref{mult:thm:odd}). For both families, automatic continuity for all characters holds by \cite[Theorem 1.1]{sun2019}. Multiplicity at most
one for continuous functionals is due to Aizenbud and Gourevitch for the trivial character
\cite[Theorem 8.2.4]{aizenbudgourevitch2009} and to Li and Xiao for all characters \cite[Theorem 1.1]{lixiao2026}; for
the linear periods it is also due to Chen and Sun for all but countably many characters
\cite[Theorem B]{chensun2017}. The bounds at the level of Harish-Chandra modules are therefore corollaries of the
literature. Theorem \ref{mult:thm:fj} and part (i) of Theorem \ref{mult:thm:odd} give second proofs of these bounds
without using automatic continuity or invariant distributions. For the linear periods, the existence of a non-zero
continuous functional is given by \cite[Theorem 5.1]{sun2019} for every character for which it is possible
(section~\ref{mult:sec:caseFJ}). For the pairs $(\GL_{2n+1}(\RR),\GL_{n+1}(\RR)\times\GL_n(\RR))$, we are not aware of
a reference for the exact existence criterion or for the vanishing when $s\neq0$
(Theorem \ref{mult:thm:odd}\,(ii), (iii)).

{\em The pairs $(\Sp_{2n}(\RR),\GL_n(\RR))$.} Let $n\geq1$, $L=\Oo(n)$ and $\psi=|\det|^s\sgn(\det)^e$. Theorem A
applies to every discrete series representation, and in the form of Theorem \ref{mult:thm:Aq} (on the closed orbit in a
variety of parabolic subalgebras) it applies to every module $A_\lieq(\lambda)$ with $\lambda$ admissible and integral.
Every such module $\pi$, with bottom layer $\tau$ of highest weight $k$, is generated by $\tau$ modulo $\psi$, and
$$
\dim\Hom_{\lieh,L}(\pi,\psi)\;\leq\;[k_1\equiv\cdots\equiv k_n\equiv e\bmod2],
$$
with the same bound for $\Hom_H(\pi^\infty,\psi)$ (Theorem \ref{mult:thm:sp}). For $\Sp_6(\RR)$ and
$L_\lieq\cong\U(2,1)$, there are no non-zero functionals (Corollary \ref{mult:cor:spsix}). For the discrete series, the
bound for $\Hom_{\lieh,L}(\pi,\psi)$ is attained for every $s$; this holds by a direct argument in the holomorphic and
antiholomorphic chambers, and by the construction of Sun \cite[Theorem 1.10]{sun2019} in the other chambers
(Proposition \ref{mult:prop:spexistence}). When $s=0$, every element of $\Hom_{\lieh,L}(\pi,\psi)$ is continuous if
$\pi$ is a discrete series representation, or if $\pi=A_\lieq(\lambda)$ for $\Sp_6(\RR)$ and
$L_\lieq\cong\U(1,1)\times\Sp_2(\RR)$. This follows from the automatic continuity theorem of Brylinski and Delorme
\cite{brylinskidelorme1992}, used in its form for the open subgroup $\GL_n(\RR)^+$ when $e$ is odd (Proposition
\ref{mult:prop:spcontinuity}).

{\em A word on the scope.} For the pairs $(\Sp_{2n}(\RR),\GL_n(\RR))$ and $\psi=|\det|^s\sgn(\det)^e$ with $s\neq0$, we
do not prove continuity and instead carry it as a hypothesis (AC$_\psi$), on which no statement of this paper depends.
This hypothesis is the statement of \cite[Theorem 1.1]{sun2019} for this pair; we do not use it for $s\neq0$, as the
written proofs of \cite{bandelorme1988} and \cite{brylinskidelorme1992} treat the trivial character. For $\Sp_6(\RR)$
and $L_\lieq\cong\U(1,1)\times\Sp_2(\RR)$, the bound is attained for $s=0$ by \cite[Theorem 1.10]{sun2019}, and for
$s\neq0$ we do not know whether it is attained (section~\ref{mult:sec:caseSp}). For $\SO(p+1,q)\times\SO(p,q)$ with
$q\geq2$, multiplicity one at the level of Harish-Chandra modules is proved here only under (O$^+$), and for $p\geq1$
hypothesis (An) is deduced only from statements of \cite{luo2020} and \cite{chenluo2022} together with the hypothesis
(V). For the Rankin--Selberg pair at a real place with $n\geq3$ and parameters violating (Il), the method of this paper
does not apply as it stands (Remark \ref{mult:rmk:rsrealrange}). The constants of
Theorem \ref{mult:thm:rsreal}\,(v) are not computed. Results whose proofs use machine computation are not included; some
of them, for instance the closure order of the orbits of section~\ref{mult:sec:glblock} for $n\leq4$, will be treated in
\cite{paper7}.

\subsection{The datum, the hypotheses and Theorem A}\label{mult:sec:introtheoremA}

We formulate the problem for a local datum
$$
\mathfrak D\;=\;(G,H,L,\psi,V,B,\mathcal X)
$$
(section~\ref{mult:sec:datum}), where either $H$ is an open subgroup of the fixed points of an involution of $G$ (the
symmetric shape) or $G=G'\times H'$ and $H=\Delta H'$ (the Gan--Gross--Prasad shape). Here $B$ is a finite-dimensional
$K$-stable subspace of $V$, and $\mathcal X$, the {\em realization variety}, is a component of a closed orbit of the
complexification $K_\CC$ of $K$ on the flag variety. The bound is obtained from a geometric
realization of $V$. Under the hypothesis
\begin{itemize}
\item[(R1)] $V$ has, up to a character $\chi_V$ of $G$, an exhaustive $K$-stable filtration starting with
$B$ whose graded module is the space of sections $\Gamma(\mathcal Y,\pr^*\Ll)$ of a line bundle on the conormal
bundle $\mathcal Y$ of the closed orbit,
\end{itemize}
which is supplied by the Hodge filtration of the geometric realization of $V$ proved in the companion paper
\cite{indfunct} (Theorems \ref{mult:thm:hodge}, \ref{mult:thm:realization}; for the general linear groups Corollary
\ref{mult:cor:R1R2}), the space of coinvariants
$V/W_\psi(V)$ is bounded, degree by degree, by the coinvariants of the graded module (Lemma
\ref{mult:lem:graded}). The hypothesis (G7) below compares these coinvariants with the $G_0$-invariants of the zeroth hypercohomology of a
Koszul complex $\mathcal K_d$ on $\mathcal X$, where $G_0$ is the identity component of the complexification of $L$ or
the stabilizer of $\mathcal X$ in it. The terms of $\mathcal K_d$ are $\Lambda^iF\otimes S^{d-i}N\otimes\Ll$, where $N$
is the normal bundle of the closed orbit and $F$ is the quotient of $\lieh\cap\lies$ by its intersection with the
centre, which maps to $N$ (section~\ref{mult:sec:axiomsG}). The invariant hypercohomology is computed by localization
along the finitely many $G_0$-orbits on $\mathcal X$ (Theorem \ref{mult:thm:localization}). At each non-open orbit, the
contribution vanishes if there is a cocharacter of the stabilizer with a positivity property, leaving only the open
orbit. The hypotheses
of section~\ref{mult:sec:axiomsG} are:
\begin{itemize}
\item[(G1)] $\mathcal X$ is smooth and irreducible, and $G_0$ has finitely many orbits on it;
\item[(G2), (G3)] at every non-open orbit the weights of $F$ sum to zero on a torus $T_{\mathcal C}$ of the stabilizer,
as is the case if $F$ is self-dual, and there is a linear slice with equivariant trivializations;
\item[(G4)] at every non-open orbit $\mathcal C\ni y$ a cocharacter $\varphi_{\mathcal C}$ of $T_{\mathcal C}$ which is positive on the
weights of the conormal space of $\mathcal C$ and of a space $Z_y$ of the Koszul data, and non-negative on those of a space $R_y$
and of the unipotent radical of the stabilizer, i.\,e.\ the conditions (LP$'$)(a)--(d) of Definition \ref{mult:def:lp};
\item[(G5)] the condition (M) of Definition \ref{mult:def:lp}, $\varphi_{\mathcal C}$ being non-positive on the weight of the line
bundle $\Ll'$, twisted by the character, at $y$, or the weaker condition (M$^+$) of Lemma \ref{mult:lem:mplus};
\item[(G6)] the rational hypercohomology in degree zero of the stabilizer of a point of the open orbit, with coefficients in the
Koszul complex at this point, twisted by the character, vanishes for $d\geq1$ and is at most a line for $d=0$;
\item[(G7)] the $(L,\psi|_L)$-isotypic part of the coinvariants of the graded module is bounded, degree by degree, by
the invariant hypercohomology of $\mathcal K_d$.
\end{itemize}
The hypotheses (G1)--(G6) concern $\mathcal X$ and the Koszul data only; (G7) is the only one which involves $V$. The
hypotheses (R1), (R2), (R3) on the realization are displayed in section~\ref{mult:sec:hypothesesA}. The analytic hypothesis is
\begin{itemize}
\item[(An)] there is a non-zero continuous $H$-equivariant functional $\Lambda:V^\infty\to\CC_\psi$.
\end{itemize}

\medskip
\noindent{\bf Theorem A} (Theorem \ref{mult:thm:A}). {\em Assume \textup{(R1)} and \textup{(G1)}--\textup{(G7)}.
Then $V=B+W_\psi(V)$,
$$
\dim\Hom_{\lieh,L}(V,\psi)\;\leq\;\dim\Hom_L(B,\psi|_L)\;\leq\;1,\qquad\dim\Hom_H(V^\infty,\psi)\;\leq\;1,
$$
and every non-zero element of $\Hom_{\lieh,L}(V,\psi)$, or of $\Hom_H(V^\infty,\psi)$, is non-zero on $B$. If in
addition \textup{(An)} holds, then every element of $\Hom_{\lieh,L}(V,\psi)$ is continuous, and the restriction
maps
$$
\Hom_H(V^\infty,\psi)\;\to\;\Hom_{\lieh,L}(V,\psi)\;\to\;\Hom_L(B,\psi|_L)
$$
are isomorphisms of one-dimensional spaces.}
\medskip

Theorem A has a variant under the weak form (G6$_{d_0}$) of (G6) for $d_0>0$, in which the invariant hypercohomology is
at most a line for all $d$ together and is concentrated in degree $d=d_0$. In this case, the multiplicity is still at
most one, and the functionals vanish on the $(d_0-1)$-st step of the filtration, in particular on $B$
(Theorem \ref{mult:thm:A}\,(3)). Theorem A\,(1) is compatible with finite products of data, so the conclusions pass from
the individual archimedean places to all of them (Theorem \ref{mult:thm:A}\,(5)). In the symmetric shape, the theorem
also holds with the same proof when $\mathcal X$ is a component of a closed $K_\CC$-orbit in the variety of parabolic
subalgebras conjugate to a $\theta$-stable one (Theorem \ref{mult:thm:Aq}). For the complex places of the
Rankin--Selberg pair, localization can be replaced by an Euler characteristic via hypothesis (R4) of
section~\ref{mult:sec:hypothesesA} (Corollary \ref{mult:cor:routeE}). No bound on the $K$-types of $V$ is proved or used, and the only analytic
input of Theorem A is (An). Conversely, if the open orbit has finite stabilizer, if $Z_{y_0}=R_{y_0}=0$ for the
Koszul data at the open orbit, and if the invariant Koszul homology is not concentrated in degree zero, then the
positivity (G5) fails at some orbit for every choice of cocharacters satisfying (G2)--(G4) (Proposition
\ref{mult:prop:obstruction}).

In the Gan--Gross--Prasad shape, the hypotheses (G4) and (G5) at an orbit become conditions on a single complex orbit.
The four representations of the torus which enter them are the $\theta$-graded pieces of the conormal fibre and of the
Lie algebra of the stabilizer, for the orbit of the complexification of $H'$ through a point of the full flag variety
of $\lieg'\times\lieh'$.

\medskip
\noindent{\bf Theorem U} (Theorem \ref{mult:thm:U}). {\em Assume that $\lieg'$ carries a non-degenerate invariant
$\theta$-invariant symmetric bilinear form whose restriction to $\lieh'$ is non-degenerate. Let $\mathcal C$ be a
$G_0$-orbit on $\mathcal X$ and $y\in\mathcal C$. Then, equivariantly for a torus $T_{\mathcal C}$ in the stabilizer,
the conormal space $N_{\mathcal C}^*$ of $\mathcal C$ in $\mathcal X$ at $y$ and the space $Z_y$ of the Koszul data
\textup{(}section~\ref{mult:sec:koszuldata}\textup{)} are the $\liek'$- and the $\lies'$-part of the conormal fibre at $y$
of the orbit $H'_\CC y$ in $\mathcal X_{\lieg'}\times\mathcal X_{\lieh'}$, and the Lie algebra of the stabilizer
$S_{\mathcal C}$ of $y$ in $G_0$ and the space $R_y$ of the Koszul data are the $\liel'$- and the $\lies_{H'}$-part of the
Lie algebra of the stabilizer of $y$ in $H'_\CC$.}
\medskip

Consequently (LP$'$) at an orbit is a condition on the weights of a complex orbit, and (M$^+$) the condition
that one weight lie outside a polyhedral cone (Corollary \ref{mult:cor:cone}). Theorem U does not produce the
cocharacters. For the strongly tempered pairs of codimension one we formulate their existence as Conjecture
\ref{mult:conj:Ua}. It holds for $\GL_{n+1}(\RR)\times\GL_n(\RR)$, for $\U(p+1,q)\times\U(p,q)$, and for $\SO(p+1,q)\times\SO(p,q)$ with
$q\geq1$ and $p+q\geq3$. In these cases, the cocharacters are constructed explicitly in section~\ref{mult:sec:cases}.
By contrast, the strict positivity (LP$^+$) at the non-open orbits does not follow, as one might expect it to, from the
non-vanishing of the open orbit term together with a branching condition for the compact pair contained in $(G',H')$.
It can fail
for $\U(p+1,q)\times\U(p,q)$ with $q\geq2$ and for $\SO(1,4)\times\SO(4)$, and the open orbit alone does not decide it. For $\U(1,2)\times\U(2)$ we give an example in which the open orbit term is a line while there are no
non-zero invariant functionals (Proposition \ref{mult:prop:Ubfails}).

\subsection{An example}\label{mult:sec:example}

We illustrate Theorem A and its proof in the smallest case of the Rankin--Selberg pair, $n=1$ at a real place.
It lies outside the range $n\geq2$ of Theorem \ref{mult:thm:rsreal}; the geometry degenerates, and every step can
be made explicit. At the end we describe the case $n=2$, in which the localization is first visible.

Let $G=\GL_2(\RR)\times\GL_1(\RR)$, $H=\GL_1(\RR)$ embedded by $h\mapsto(\diag(h,1),h)$, $K=\Oo(2)\times\Oo(1)$
and $L=\Oo(1)=\{1,\gamma\}$, $\gamma=(\diag(-1,1),-1)$. Put $E_{11}=\diag(1,0)$ and $Y_1=(E_{11},1)$. Then
$\lieh=\CC Y_1=\lieh\cap\lies$, and $\Ad(\gamma)Y_1=Y_1$. Let $\pi$ and $\sigma$ be irreducible cohomological essentially tempered $(\lieg,K)$-modules of $\GL_2(\RR)$
and $\GL_1(\RR)$, where $\pi$ is cohomological for the irreducible algebraic representation of $\GL_2$ of
highest weight $(\mu_1,\mu_2)$. Put $V=\pi\otimes\sigma$ and $k=\mu_1-\mu_2+2$.

{\em The realization.} The flag variety of $\liegl_2$ is the projective line of lines in $\CC^2$, and the closed
$K_\CC$-orbit $Q_\pi$ consists of the two isotropic lines $x_\pm=\CC(e_1\pm ie_2)$, which $\gamma$ interchanges.
For $\GL_1(\RR)$, both the flag variety and the closed orbit are a point. The conormal fibre at $x_\pm$ is
$\lies\cap\lieu_{x_\pm}=\CC E_\pm$,
$$
E_\pm\;=\;\begin{pmatrix}1&\pm i\\ \pm i&-1\end{pmatrix},
$$
the nilpotent radical of the stabilizer $\lieb_{x_\pm}$ of $x_\pm$ in $\liegl_2$, which lies in $\lies$. By
Corollary \ref{mult:cor:R1R2} and the paragraph following its proof, (R1) holds for $V$ with the product
filtration, $B=B_\pi\otimes B_\sigma$, where $B_\sigma=\sigma$ and $\mathrm{gr}\,\sigma=\sigma$ sits in degree $0$,
and
$$
\mathrm{gr}\,\pi\;\cong\;\Gamma(\mathcal Y_\pi,\pr^*\Ll_{\mu_K})\;=\;\bigoplus_{y\in\{x_+,x_-\}}S(N_y)\otimes(\Ll_{\mu_K})_y,
\qquad N_y\;=\;\lies/(\lies\cap\lieb_y),
$$
up to the character $\chi_V$ of (R1). Each $N_y$ is a line. By (Wt) of Lemma \ref{mult:lem:rsrealinterlacing}, the weight $\mu_K$ is $k$ in the coordinates of
section~\ref{mult:sec:caseRSreal}, since the coefficient of $e_1$ in $2\rho(\lieu\cap\lies)$ is $2$. Thus
$B_\pi$ is the irreducible $\Oo(2)$-module of $\SO(2)$-weights $\pm k$. By the paragraph following Theorem
\ref{mult:thm:realization}, $\mathrm{gr}_r\pi$ is the sum of the two lines over $x_\pm$, of $\SO(2)$-weights
$\pm(k+2r)$. In the notation of section~\ref{mult:sec:caseRSreal},
$\mathcal X=Q_\pi^0\times Q_\sigma^0$ is the point $\{x_+\}$, and $G_0$, the identity component of $L_\CC=\Oo(1,\CC)$,
is trivial.

{\em The Koszul complex.} Here $F=\lies_{H'}=\CC$, and its generator maps to the image of $E_{11}$ in $N_{x_+}$,
since the normal bundle of the point $Q_\sigma^0$ is $0$. This image is non-zero, as
$E_{11}(e_1+ie_2)=e_1\notin x_+$, i.\,e.\ $E_{11}\notin\lieb_{x_+}$. Hence $F\to N_{y_0}$ is an isomorphism at
$y_0=x_+$, the spaces $Z_{y_0}$ and $R_{y_0}$ of section~\ref{mult:sec:koszuldata} vanish, and
$\mathcal K_d(y_0)$ is the Koszul complex of an isomorphism of lines. By Proposition \ref{mult:prop:openorbitterm},
its cohomology is $\Ll_{y_0}$ in degree $0$ for $d=0$, and $0$ for $d\geq1$. The only $G_0$-orbit on $\mathcal X$
is the open one, with trivial stabilizer $S_0$. Thus (G1) holds, (G2)--(G5) are void, and the localization of
Theorem \ref{mult:thm:localization} is the identity. Corollary \ref{mult:cor:openorbitreductive} gives (G6), and
$\dim\mathbb H^0(\mathcal X,\mathcal K_d\otimes\varepsilon'^{-1})^{G_0}=\delta_{d,0}$ for both characters
$\varepsilon'$ of $L$.

{\em The graded module.} By Theorem \ref{mult:thm:hodge}\,(ii), the element $Y_1$ acts on
$\mathrm{gr}\,V=\mathrm{gr}\,\pi\otimes\sigma$ through the principal symbol of $E_{11}$, i.\,e.\ on $S(N_y)$
by multiplication by the image of $E_{11}$ in $N_y$. This image is non-zero for $y=x_\pm$, as
$E_{11}(e_1\pm ie_2)=e_1$. The second component $1\in\lies_{H'}$ of $Y_1$ acts by $0$, since $\mathrm{gr}\,\sigma$
is concentrated in degree $0$. Because multiplication by a non-zero vector of a line $N_y$ maps $S^{r-1}N_y$ onto
$S^rN_y$, we have
$$
\big(\mathrm{gr}\,V/(\lieh\cap\lies)\mathrm{gr}\,V\big)_r\;=\;0\quad(r\geq1),\qquad
\big(\mathrm{gr}\,V/(\lieh\cap\lies)\mathrm{gr}\,V\big)_0\;=\;B.
$$
On $B_\pi$, the element $\gamma$ acts by $\diag(-1,1)\in\Oo(2)\smallsetminus\SO(2)$, which interchanges the weight
spaces of weights $k$ and $-k$ and hence has eigenvalues $1$ and $-1$. On $B_\sigma$, it acts by the sign
$\sigma(-1)$. Writing $d_r(\varepsilon)=\dim\Hom_L\big((\mathrm{gr}\,V/(\lieh\cap\lies)\mathrm{gr}\,V)_r,\varepsilon\big)$
for the left hand side of (G7), we obtain
$$
d_r(\varepsilon)\;=\;0\quad(r\geq1),\qquad d_0(\varepsilon)\;=\;\dim\Hom_L(B,\varepsilon)\;=\;1,
$$
for both characters $\varepsilon$ of $L$, so (G7) holds with equality. Lifted to $V$, the vanishing for $r\geq1$
gives $\mathrm{Fil}_rV=\mathrm{Fil}_{r-1}V+Y_1\mathrm{Fil}_{r-1}V$, whence $V=\CC[Y_1]\cdot B$. Modulo
$W_\psi(V)$, $Y_1^jb$ is congruent to $d\psi(Y_1)^jb$, so $V=B+W_\psi(V)$ is visible directly.

{\em The conclusions.} The hypotheses (R1) and (G1)--(G7) of Theorem A hold for every continuous character $\psi$
of $H$, and (An) holds by Lemma \ref{mult:lem:rsfunctional}, which applies to $\pi\otimes\sigma$ by (D). For every
$\psi$, Theorem \ref{mult:thm:A}\,(1), (2) gives $V=B+W_\psi(V)$ and
$$
\dim\Hom_{\lieh,L}(V,\psi)\;=\;\dim\Hom_H(V^\infty,\psi)\;=\;\dim\Hom_L(B,\psi|_L)\;=\;1,
$$
and shows that every element of $\Hom_{\lieh,L}(V,\psi)$ is continuous and, if non-zero, non-zero on $B$. Let
$\chi$ be a quasi-character, let $\Lambda_s$ be the functional of Lemma \ref{mult:lem:rsfunctional} at
$\psi_s=\chi_s^{-1}$, and let $b_0\in B$ be a vector of $\SO(2)$-weight $k$; its projections to both eigenspaces
of $\gamma$ are non-zero. By Theorem \ref{mult:thm:A}\,(4), $\Lambda_s(b_0)$ does not depend on $s$ and is
non-zero. Thus, with $\xi=\chi|\cdot|^{\frac12}$, the entire function
$s\mapsto\Psi(s,W^\xi_{b_0})/L(s,\pi\times\sigma^\xi)$ of \eqref{mult:eq:rsfunctional}, at the vector $b_0$ of the
bottom layer, is a non-zero constant. Neither the theorem of Sun and Zhu nor a bound on $K$-types is used.

{\em The case $n=2$.} For $n=1$ the open orbit is all of $\mathcal X$. The localization is first visible for $n=2$
at a real place, where $G=\GL_3(\RR)\times\GL_2(\RR)$. In the notation of section~\ref{mult:sec:caseRSreal},
$\mathsf V=\langle f_1,e_0,f_{-1}\rangle$ and $x'=\CC f_1$. Here $Q_\pi$ is the conic of isotropic lines in
$\mathsf V$ (a projective line), $Q_\sigma$ consists of the two isotropic lines $\CC f_{\pm1}$ of $\mathsf V_2$,
$\mathcal X=Q_\pi\times\{x'\}$, and $G_0=\SO(2,\CC)=T_L$. By Theorem \ref{mult:thm:rsorbits} (cases (B2) and (A)),
the $G_0$-orbits on $\mathcal X$ are the open orbit of $\CC w_1$ and the two fixed points $p_\pm=\CC f_{\pm1}$.
The open orbit has trivial stabilizer and again satisfies $Z_{y_0}=R_{y_0}=0$, while $p_\pm$ have stabilizer
$G_0$. At $p_+$, $N_{\mathcal C}^*$ has weight $e_1$, $Z_y$ has weights $e_1$ and $2e_1$, and $R_y$ has weights
$0$ and $2e_1$. At $p_-$, their weights are $-e_1$, $-e_1$ and $0$, respectively. At both points $\lieu_{\mathcal
C}=0$. Hence the cocharacters $\varphi=\pm e_1^\vee$ from the proof of Theorem \ref{mult:thm:rslp}
satisfy (LP$'$)(a)--(d) at $p_\pm$. Let $\mu_\pi=(k_1)$ and $\mu_\sigma=(l_1)$ be as in
section~\ref{mult:sec:caseRSreal}. Then $\Ll'=\Ll_{\lambda_\pi}\boxtimes\Ll_{\lambda_\sigma}$ with
$\lambda_\pi=k_1-3$ and $\lambda_\sigma=l_1-2$, and $\varphi$ pairs with the weight of $\Ll'_y$ to $-(k_1+l_1-5)$
at $p_+$ and to $l_1-k_1+1$ at $p_-$. Since $\lambda_\pi,\lambda_\sigma\geq0$ by (Wt), condition (M) holds at
$p_+$. At $p_-$, (M) holds if and only if $k_1>l_1$, which is (Il) for $n=2$, whereas (M$^+$) holds if and only if
$k_1\geq l_1$, which is the branching from $\SO(3)$ to $\SO(2)$ of the bottom layers. For $l_1>k_1$, Proposition
\ref{mult:prop:rsrealeuler} shows that the series
$\sum_{i,d}(-1)^i\dim\mathbb H^{-i}(\mathcal X,\mathcal K_d)^{G_0}q^d$ equals $q^{l_1-k_1}$, where
$\mathrm{dist}(\mu_\pi,\mu_\sigma)=(l_1-k_1)_+$. Thus Proposition \ref{mult:prop:obstruction} applies, and
$\Hom_L(B,\varepsilon)=0$ by (Br). For $k_1\geq l_1$, the hypotheses of Theorem A hold by Proposition
\ref{mult:prop:rsrealaxioms} under (Il) and by Proposition \ref{mult:prop:rsrealtwo} for $k_1=l_1$, so Theorem A
gives for $n=2$ the same conclusions as obtained above for $n=1$. For $k_1=l_1$, $\Ll'$ has no non-zero
$G_0$-invariant section, and (G5) holds at $p_-$ only in the form (M$^+$).

{\em Larger $n$.} At the real places with $n\geq3$, we have $\mathcal X=Q_\pi^0\times Q_\sigma^0$ and
$G_0=\SO(n,\CC)$. Under (Il), Theorem \ref{mult:thm:localization} removes the contributions of the non-open
orbits to the invariant hypercohomology in the same way (Theorem \ref{mult:thm:rsreal}), whereas the positivity
fails at every parameter of positive distance (Proposition \ref{mult:prop:rsrealfailure}). At the complex places,
for every $n\geq1$, the localization applies where the distance of section~\ref{mult:sec:caseRScomplex} vanishes,
with the orbits and cocharacters of section~\ref{mult:sec:glblock} (Proposition \ref{mult:prop:rscomplexlocal}).
Where this distance is positive, the positivity fails, and an Euler characteristic replaces the localization in
a range (Corollary \ref{mult:cor:routeE}, Theorem \ref{mult:thm:rscomplex}).

{\em Comparison with \cite{indfunct}.} In \cite[section~\xnum{ind:sec:example}{1.3}]{indfunct}, the same example
is treated from the side of the cohomologically induced functional $\eta_{\lieh,0}$. There the Borel subalgebra
$\lieq$ transversal to $\lieh$ gives $\lieg=\lieh\oplus\overline\lieq$, and $V$ is read off as a free
$\CC[Y_1]\otimes\CC[L]$-module of rank one on a vector of $B$. The functional $\eta_{\lieh,0}$ at $\psi_s$ is
computed explicitly as a polynomial in $s$, and $\eta_{\lieh,0}=a\,\Lambda_s|_V$ with a non-zero constant $a$
follows from the non-vanishing of $\eta_{\lieh,0}$ on $B$ \cite[Theorem~\xnum{ind:thm:NR}{5.7}]{indfunct}. The
present method uses only the graded module of the Hodge filtration. It bounds all $(\lieh,L)$-equivariant
functionals at once for every character $\psi$, needs no family $\psi_s$ except in Theorem
\ref{mult:thm:A}\,(4), and singles out no functional. Applied to $\eta_{\lieh,0}$, it establishes its continuity
and, by (C4), shows that $\eta_{\lieh,0}$ is non-zero on $B$ as soon as it is non-zero. In the present case,
the fact that $\eta_{\lieh,0}$ is non-zero, and non-zero on $B$, is
\cite[Theorem~\xnum{ind:thm:NR}{5.7}]{indfunct}. For larger $n$, the two methods separate. The method of
\cite{indfunct} gives multiplicity one off a discrete set $E$ of parameters for all irreducible cohomological
essentially tempered factors, whereas the present method gives multiplicity one for every character under the
hypotheses of Theorems \ref{mult:thm:rsreal} and \ref{mult:thm:rscomplex}.

\subsection{The hypotheses in the cases}\label{mult:sec:introhypotheses}

Figure \ref{mult:fig:hypotheses} shows, for each case of section~\ref{mult:sec:cases}, the result by which each hypothesis of
Theorem A is verified, and the result in which they are collected. In every case (G2) holds by the self-duality of $F$
(section~\ref{mult:sec:axiomsG}), and (G3) by Lemma \ref{mult:lem:bigcell} (Lemma \ref{mult:lem:bigcellq} on partial flag varieties). Table \ref{mult:tab:conditions} records, for each
condition, where it holds in general, where it is verified, where it fails or is open, and what replaces it there.

The hypotheses (R1)--(R3), (G1)--(G3) and (G7) hold in all cases of section~\ref{mult:sec:cases}. Hypothesis (G6)
holds whenever $Z_{y_0}=0$ and the stabilizer of the open orbit is reductive; this covers every case except the
unitary groups and the orthogonal groups with $q\geq2$, where (G6$_{d_0}$) holds. The hypothesis (G4) is the
construction of the cocharacters, which is carried out case by case. The parameters of the representations enter
through (G5). For the Rankin--Selberg pair, (G5) holds under (Il) at the real places and where the distance
vanishes at the complex places, while it fails at positive distance at both the real and the complex places. It
also holds for the unitary groups under $+$-interlacing, for $\SO(n,1)\times\SO(n-1,1)$ if
$\Hom_{\SO(n,\CC)}(E_a\otimes E_b,\CC)\neq0$, for $\SO(p+1,q)\times\SO(p,q)$ with $q\geq2$ under (O$^+$), and for the
symmetric pairs treated here. At positive distance, the
Euler characteristic (R4) replaces the localization at the complex places in the range $(\mathrm R^\CC_n)$. For
all parameters of the Rankin--Selberg pair for which the two factors of $V$ are irreducible, essentially
tempered and cohomological, the continuity of the cohomologically induced functional is proved in \cite{indfunct}
by another method. The hypothesis (An) is supplied by the literature or by a construction, except in the
following cases. For the linear periods it is a hypothesis. For the orthogonal groups it is carried as a
hypothesis. For $q=1$, it follows from statements of \cite{luo2020} and \cite{chenluo2022}; for $q\geq2$ and
$p\geq1$, it follows from these statements and a hypothesis (V) on the parametrization of packets; for $p=0$, it
holds (Proposition \ref{mult:prop:oqexistence}). Finally, (An) is false for the pairs
$(\GL_{2n+1},\GL_{n+1}\times\GL_n)$ at $s\neq0$, and it is not proved for the pairs $(\Sp_{2n},\GL_n)$ at
$s\neq0$.

\begin{figure}[!tp]
\centering
\begin{tikzpicture}[x=1cm,y=-1.0cm,every node/.style={font=\footnotesize,inner sep=1pt,align=center}]
\def\cx{{4.25,5.55,6.85,8.4,10.0,11.4,12.65,14.05}}
\node[anchor=west] at (0,0) {case};
\foreach \h [count=\i from 0] in {(R1),(G1),(G4),(G5),(G6),(G7),(An),result}{
  \pgfmathsetmacro{\x}{\cx[\i]}
  \node at (\x,0) {\h};
}
\draw (0,0.5) -- (14.9,0.5);
\draw (3.6,-0.4) -- (3.6,11.6);
\draw (13.35,-0.4) -- (13.35,11.6);
\newcommand{\caserow}[3]{%
  \node[anchor=west,text width=3.5cm,align=left] at (0,#1) {#2};
  \foreach \c [count=\i from 0] in {#3}{%
    \pgfmathsetmacro{\x}{\cx[\i]}%
    \node at (\x,#1) {\c};}}
\caserow{1}{RS, $F_v=\RR$, $n\geq2$, (Il)}{\ref{mult:cor:R1R2},\ref{mult:thm:rsorbits},\ref{mult:thm:rslp},{(M): \ref{mult:lem:lpmonotone}},{\ref{mult:cor:openorbitreductive}, \ref{mult:thm:rsorbits},\\ \ref{mult:thm:rslp}},\ref{mult:lem:rscomponents},\ref{mult:lem:rsfunctional},{\ref{mult:prop:rsrealaxioms}\\$\Rightarrow$\ref{mult:thm:rsreal}}}
\caserow{2}{RS, $F_v=\RR$, $n=2$, $k_1\geq l_1$}{\ref{mult:cor:R1R2},\ref{mult:thm:rsorbits},\ref{mult:thm:rslp},{(M), (M$^+$):\\ \ref{mult:prop:rsrealtwo}},{\ref{mult:cor:openorbitreductive}, \ref{mult:thm:rsorbits},\\ \ref{mult:thm:rslp}},\ref{mult:lem:rscomponents},\ref{mult:lem:rsfunctional},\ref{mult:prop:rsrealtwo}}
\caserow{3}{RS, $F_v=\RR$, $n=1$}{\ref{mult:cor:R1R2},\S\ref{mult:sec:example},void,void,\ref{mult:cor:openorbitreductive},\S\ref{mult:sec:example},\ref{mult:lem:rsfunctional},\S\ref{mult:sec:example}}
\caserow{4}{RS, $F_v=\CC$, $n\geq1$, $\mathrm{dist}=0$}{\ref{mult:cor:R1R2},\ref{mult:thm:glblock},{\ref{mult:thm:U},\\ \ref{mult:thm:glblock}},{(M$^+$): \ref{mult:lem:lpmonotone},\\ \ref{mult:prop:rscomplexlocal}},\ref{mult:cor:openorbitreductive},\ref{mult:lem:G7connected},\ref{mult:lem:rsfunctional},\ref{mult:prop:rscomplexlocal}}
\node[anchor=west,text width=3.5cm,align=left] at (0,5) {RS, $F_v=\CC$, $n\geq2$, $(\mathrm R^\CC_n)$};
\node at (4.25,5) {\ref{mult:cor:R1R2}};
\node[text width=7.2cm] at (8.25,5) {(R4), resp.\ the series $q^{\mathrm{dist}}$, in place of (G1)--(G7): \ref{mult:prop:rscomplexinputs}, via \ref{mult:prop:ctidentity}, \ref{mult:prop:eulerseriescomplex}};
\node at (12.65,5) {\ref{mult:lem:rsfunctional}};
\node at (14.05,5) {\ref{mult:prop:core}, \ref{mult:cor:routeE}\\$\Rightarrow$\ref{mult:thm:rscomplex}};
\draw (0,5.5) -- (14.9,5.5);
\caserow{6}{$\U(p+1,q)\times\U(p,q)$, $+$-interlacing}{{\ref{mult:lem:ggprealization},\\ \ref{mult:lem:ggpkoszul}},\ref{mult:cor:ggporbits},\ref{mult:thm:ggplp},{(M$^+$): \ref{mult:lem:mplus},\\ \ref{mult:lem:ggpkindb}, \S\ref{mult:sec:ggpD}},{(G6$_{d_0}$):\\ \S\ref{mult:sec:ggpD}},\ref{mult:lem:ggpkoszul},{\ref{mult:thm:he},\\ \ref{mult:prop:Anunitary}},{\ref{mult:prop:ggpinput}\\$\Rightarrow$\ref{mult:thm:G}}}
\caserow{7}{$\SO(n,1)\times\SO(n-1,1)$, $n\geq3$}{\ref{mult:lem:oggprealization},\ref{mult:thm:rsorbits},\ref{mult:prop:oggplp},{(M): \ref{mult:lem:oggpweights}},{\ref{mult:cor:openorbitreductive}, \ref{mult:thm:rsorbits},\\ \ref{mult:prop:oggplp}},\ref{mult:lem:oggpcomponents},\ref{mult:prop:oggpexistence},\ref{mult:thm:O}}
\caserow{8}{$\SO(p+1,q)\times\SO(p,q)$, $q\geq2$, (O$^+$)}{\ref{mult:lem:oqrealization},\ref{mult:prop:oqorbits},\ref{mult:thm:oqlp},{(M$^+$): \ref{mult:lem:oqkinda},\\ \ref{mult:lem:oqkindb}},{(G6$_{d_0}$):\\ \ref{mult:lem:oqopen}},\ref{mult:lem:oqcomponents},hyp.,{\ref{mult:prop:oqinput}\\$\Rightarrow$\ref{mult:thm:Oprime}}}
\draw (0,8.5) -- (14.9,8.5);
\caserow{9}{$(\GL_{2n},\GL_n\times\GL_n)$}{\ref{mult:cor:R1R2},\ref{mult:lem:symfinite},\ref{mult:prop:symlp},{(M): \ref{mult:prop:symlp}},{\ref{mult:cor:openorbitreductive},\\ \ref{mult:lem:symopen}},\ref{mult:lem:symG7},hyp.,{\ref{mult:prop:symglpq}\\$\Rightarrow$\ref{mult:thm:fj}}}
\caserow{10}{$(\GL_{2n+1},\GL_{n+1}\times\GL_n)$}{\ref{mult:cor:R1R2},\ref{mult:lem:symfinite},\ref{mult:prop:symlp},{(M): \ref{mult:prop:symlp}},{\ref{mult:cor:openorbitreductive},\\ \ref{mult:lem:symopen}},\ref{mult:lem:symG7},{\ref{mult:prop:oddexistence}\\($s=0$)},{\ref{mult:prop:symglpq}\\$\Rightarrow$\ref{mult:thm:odd}}}
\caserow{11}{$(\Sp_{2n},\GL_n)$}{\ref{mult:lem:sprealization},\ref{mult:lem:symfinite},\ref{mult:prop:splp},{(M): \ref{mult:prop:splp}},{\ref{mult:cor:openorbitreductive},\\ \ref{mult:lem:spopen}},\ref{mult:lem:G7connected},{\ref{mult:prop:spcontinuity}\\($s=0$)},{\ref{mult:thm:sp}\\(\ref{mult:thm:Aq})}}
\end{tikzpicture}
\caption{The hypotheses of Theorem A (Theorem \ref{mult:thm:A}) in the cases of section~\ref{mult:sec:cases}. Each entry is the
number of the result by which the hypothesis is verified; RS is the Rankin--Selberg pair, $\mathrm{dist}$ the distance of
section~\ref{mult:sec:caseRScomplex}. The rules separate the Rankin--Selberg pair, the other pairs of the
Gan--Gross--Prasad shape, and the symmetric pairs. In every case (G2) holds by the self-duality of $F$ and (G3) by Lemma
\ref{mult:lem:bigcell} (Lemma \ref{mult:lem:bigcellq} on partial flag varieties). In the unitary case and for $\SO(p+1,q)\times\SO(p,q)$, $q\geq2$, Theorem \ref{mult:thm:A}\,(3) is applied; for the linear periods (An) is a hypothesis of
Theorem \ref{mult:thm:fj}\,(iii); for $(\Sp_{2n},\GL_n)$ Theorem \ref{mult:thm:Aq} replaces Theorem A when $\lieq$ is not a Borel subalgebra.}
\label{mult:fig:hypotheses}
\end{figure}

\subsection{Organization of the paper}\label{mult:sec:introorganization}

Section~\ref{mult:sec:data} fixes the datum, recalls the Casselman--Wallach globalization, and recalls from
\cite{indfunct} the Rankin--Selberg datum and the archimedean Rankin--Selberg functional.
Section~\ref{mult:sec:multone} contains the passage from multiplicity one to continuity, and
section~\ref{mult:sec:realization} presents the graded criterion and, after \cite{indfunct}, the realization.
Section~\ref{mult:sec:localization} develops the localization along orbits and the hypotheses of Theorem A, and
section~\ref{mult:sec:theoremA} contains Theorem A. Section~\ref{mult:sec:ggpshape} treats the Gan--Gross--Prasad
shape with Theorems U and G, and section~\ref{mult:sec:cases} treats the cases. Figure \ref{mult:fig:map} shows the
dependencies. The results of \cite{indfunct} used in proofs are the Hodge filtration and the realization (Theorems
\ref{mult:thm:hodge} and \ref{mult:thm:realization}, Lemma \ref{mult:lem:quotients}, Proposition
\ref{mult:prop:cohomologicalrealization}), the comparison of weights with coefficient systems (Lemma
\ref{mult:lem:rsrealinterlacing} and section~\ref{mult:sec:cases}), and the archimedean Rankin--Selberg functional
(Lemma \ref{mult:lem:rsfunctional}). The principal ones are stated here, and for the others we refer to
\cite[Lemmas~\xnum{ind:lem:rhodominant}{2.26}, \xnum{ind:lem:kampsimple}{3.2},
\xnum{ind:lem:rhonkdominant}{3.3} and~\xnum{ind:lem:coefficientweight}{3.11}]{indfunct}.

\begin{figure}[!tp]
\centering
\begin{tikzpicture}[x=1cm,y=1cm,
  box/.style={draw,font=\footnotesize,align=center,text width=3.2cm,inner sep=3pt,minimum height=1.1cm},
  cbox/.style={draw,font=\footnotesize,align=center,text width=2.6cm,inner sep=3pt,minimum height=1.6cm},
  >=stealth]
\node[box] (hodge) at (1.75,0) {\S\S\ref{mult:sec:hodge}--\ref{mult:sec:geometricrealization}, after \cite{indfunct}: Hodge filtration, realization (\ref{mult:thm:hodge}, \ref{mult:thm:realization}); (R1) for $\GL_m$ (\ref{mult:cor:R1R2})};
\node[box] (graded) at (5.55,0) {\S\ref{mult:sec:gradedcriterion}: graded criterion (\ref{mult:lem:graded})};
\node[box] (loc) at (9.35,0) {\S\S\ref{mult:sec:localizationtheorem}--\ref{mult:sec:koszuldata}: localization (\ref{mult:thm:localization}); open orbit (\ref{mult:prop:openorbitterm}, \ref{mult:cor:openorbitreductive})};
\node[box] (lp) at (13.15,0) {\S\ref{mult:sec:localcondition}: (LP$'$), (M), (M$^+$) (\ref{mult:def:lp}, \ref{mult:thm:lpweightbound}, \ref{mult:lem:mplus}, \ref{mult:lem:lpmonotone})};
\node[box] (core) at (3.65,-2.4) {\S\ref{mult:sec:core}: algebraic core (\ref{mult:prop:core})};
\node[box] (mult) at (7.45,-2.4) {\S\ref{mult:sec:multone}: multiplicity one implies continuity (\ref{mult:prop:multone}, \ref{mult:cor:lines})};
\node[box] (axG) at (11.25,-2.4) {\S\ref{mult:sec:axiomsG}: (G1)--(G6) $\Rightarrow$ open orbit term (\ref{mult:prop:axiomsG})};
\node[box] (route) at (4.6,-5.1) {\S\S\ref{mult:sec:theoremAhypotheses}--\ref{mult:sec:theoremAconsequences}: (R4) (\ref{mult:cor:routeE}); (An) and continuity (\ref{mult:cor:ACexistence}); obstruction (\ref{mult:prop:obstruction})};
\node[box] (thmA) at (10.3,-5.1) {\S\S\ref{mult:sec:theoremAstatement}, \ref{mult:sec:theoremAq}: \mbox{Theorem A} (\ref{mult:thm:A}), \mbox{Theorem A$_\lieq$} (\ref{mult:thm:Aq})};
\node[cbox] (ort) at (1.35,-8.2) {\S\ref{mult:sec:caseOGGP}: orthogonal (\ref{mult:prop:oggplp}, \ref{mult:lem:oggpweights}) $\Rightarrow$ Theorem O (\ref{mult:thm:O}); \S\ref{mult:sec:caseOGGPq}: (\ref{mult:thm:oqlp}) $\Rightarrow$ Theorem O$'$ (\ref{mult:thm:Oprime})};
\node[cbox] (rsr) at (4.4,-8.2) {\S\ref{mult:sec:caseRSreal}: RS, real; orbits, (LP$'$) (\ref{mult:thm:rsorbits}, \ref{mult:thm:rslp}) $\Rightarrow$ \ref{mult:thm:rsreal}, \ref{mult:prop:rsrealtwo}};
\node[cbox] (rsc) at (7.45,-8.2) {\S\S\ref{mult:sec:glblock}, \ref{mult:sec:caseRScomplex}: RS, complex; orbits (\ref{mult:thm:glblock}); Euler identities (\ref{mult:prop:rscomplexinputs}) $\Rightarrow$ \ref{mult:thm:rscomplex}; (\ref{mult:prop:rscomplexlocal})};
\node[cbox] (uni) at (10.5,-8.2) {\S\ref{mult:sec:caseunitary}: unitary; (\ref{mult:cor:ggporbits}, \ref{mult:thm:ggplp}) $\Rightarrow$ \ref{mult:prop:ggpinput}, Theorem G (\ref{mult:thm:G})};
\node[cbox] (sym) at (13.55,-8.2) {\S\S\ref{mult:sec:caseFJ}--\ref{mult:sec:caseSp}: symmetric pairs (\ref{mult:prop:symglpq}, \ref{mult:prop:splp}) $\Rightarrow$ \ref{mult:thm:fj}, \ref{mult:thm:odd}, \ref{mult:thm:sp}};
\node[box] (ggp) at (3.65,-11.2) {\S\ref{mult:sec:ggpshape}: Theorem U (\ref{mult:thm:U}, \ref{mult:cor:cone}); He's theorem (\ref{mult:thm:he}) $\Rightarrow$ (An) (\ref{mult:prop:Anunitary})};
\node[box] (glob) at (10.5,-11.2) {\S\ref{mult:sec:data}: globalization, Rankin--Selberg functional (\ref{mult:lem:rsfunctional})};
\draw[->,dashed] (hodge) -- (core);
\draw[->] (graded) -- (core);
\draw[->] (loc) -- (axG);
\draw[->] (lp) -- (axG);
\draw[->] (core) -- (thmA);
\draw[->] (mult) -- (thmA);
\draw[->] (axG) -- (thmA);
\draw[->] (core) -- (route);
\draw[->] (mult) -- (route);
\draw[->] (axG) -- (route);
\draw[->] (route) -- (rsc);
\draw[->] (thmA) -- (rsc);
\draw[->] (rsc) -- (uni);
\draw[->] (thmA) -- (ort.north);
\draw[->] (thmA) -- (rsr);
\draw[->] (thmA) -- (uni);
\draw[->] (thmA) -- (sym);
\draw[->] (rsr) -- (ort);
\draw[->] (ggp) -- (ort);
\draw[->] (ggp) -- (rsr);
\draw[->] (ggp) -- (rsc);
\draw[->] (ggp.east) -- (uni.south west);
\draw[->] (glob.north west) -- (rsr.south east);
\draw[->] (glob) -- (rsc);
\draw[->] (glob) -- (uni);
\end{tikzpicture}
\caption{The logical structure of the paper. Numbers are those of the results; an arrow means that the target uses the
source, a dashed arrow that the source supplies a hypothesis of the target. Theorem A, or in
section~\ref{mult:sec:caseRScomplex} its variant Corollary \ref{mult:cor:routeE}, is applied in every case of
section~\ref{mult:sec:cases}; the orthogonal case uses the orbits and cocharacters of
the real Rankin--Selberg case, the unitary case those of section~\ref{mult:sec:glblock}, and the complex Rankin--Selberg case is treated both by the Euler characteristic
(section~\ref{mult:sec:caseRScomplex}) and by localization (section~\ref{mult:sec:rscomplexlocal}).}
\label{mult:fig:map}
\end{figure}
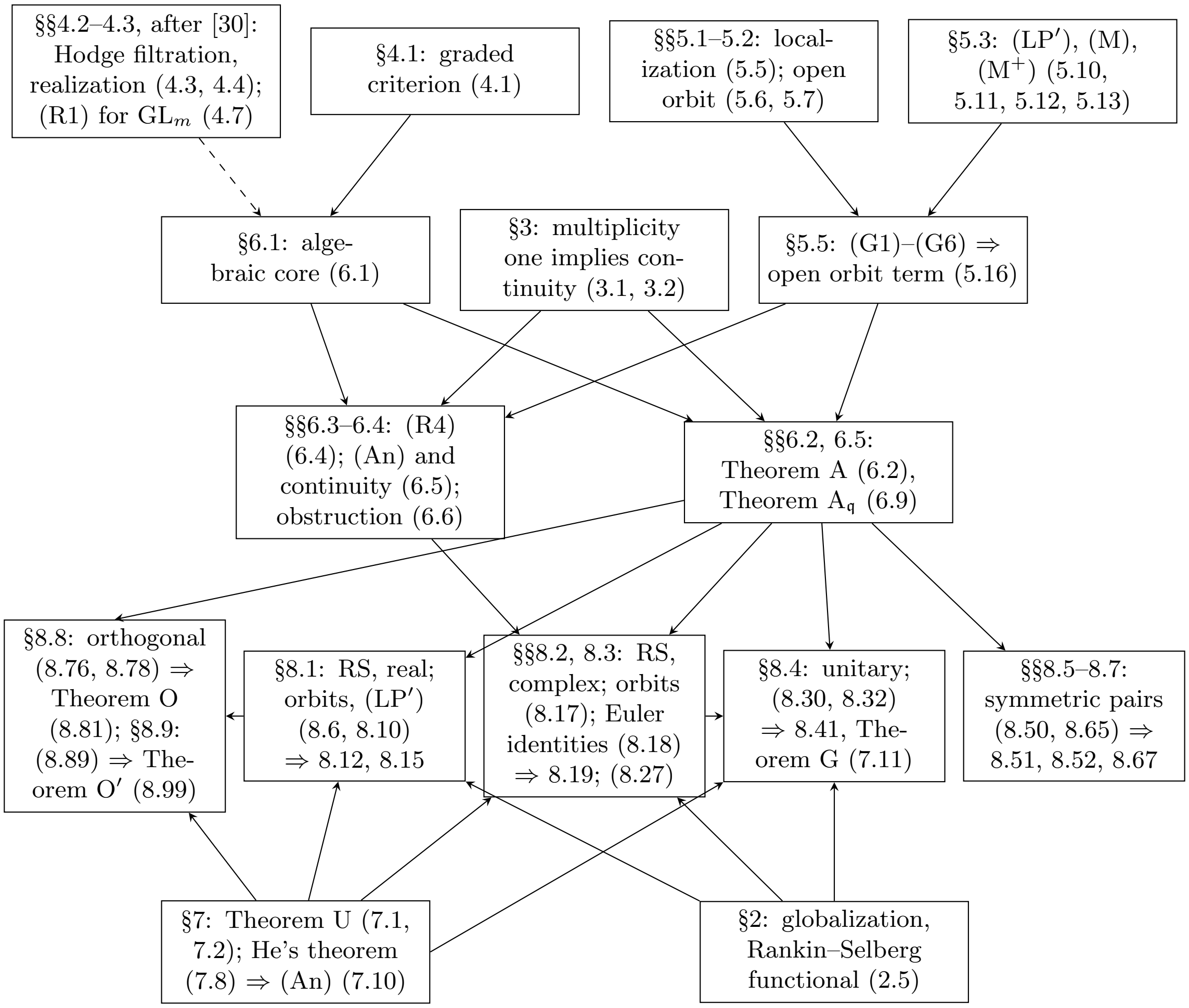

{\em Conventions.} Lie algebras of real groups are denoted by Gothic letters and are complexified unless
the contrary is stated; $(\lieg,K)$ and $(\lieh,L)$ are the associated pairs. A linear form on a
Harish-Chandra module is continuous if it is continuous for the topology induced from the Casselman--Wallach
globalization (Definition \ref{mult:def:continuous}).

\begingroup
\scriptsize
\begin{longtable}{@{}>{\raggedright\arraybackslash}p{1.6cm}>{\raggedright\arraybackslash}p{6.65cm}>{\raggedright\arraybackslash}p{6.4cm}@{}}
\caption{The conditions of Theorem A and related conditions: where they hold, and where they fail, are open, or are replaced;
$\mathrm{dist}$ is the distance of Remark \ref{mult:rmk:rsrealrange} at the real places and of section~\ref{mult:sec:caseRScomplex} at the
complex places.}\label{mult:tab:conditions}\\
\hline
condition & holds & fails, open, replaced by\\
\hline
\endfirsthead
\hline
condition & holds & fails, open, replaced by\\
\hline
\endhead
\hline
\endfoot
(R1)--(R3) & (R1), (R2) for the modules $A_\lieq(\lambda)$ on a closed $K_\CC$-orbit (Theorems \ref{mult:thm:hodge},
\ref{mult:thm:realization}, after \cite{indfunct}); in the cases by Corollary \ref{mult:cor:R1R2} ($\GL_m$), Lemmas
\ref{mult:lem:ggprealization} ($\U(r,s)$), \ref{mult:lem:oggprealization} ($\SO(n,1)$), \ref{mult:lem:oqrealization} ($\SO(m_1,m_2)$), \ref{mult:lem:sprealization} ($\Sp_{2n}$); (R3)
follows from (R1), (R2) (section~\ref{mult:sec:hypothesesA}) & ---\\[3pt]
(G1) & in the symmetric shape always (Lemma \ref{mult:lem:symfinite}); in the Gan--Gross--Prasad shape by Theorems
\ref{mult:thm:rsorbits}, \ref{mult:thm:glblock} and Proposition \ref{mult:prop:oqorbits} & ---\\[3pt]
(G2), (G3) & (G2) if $F\cong F^*$ as $T_{\mathcal C}$-modules (section~\ref{mult:sec:axiomsG}); (G3), i.\,e.\ (Sl$_{\mathcal C}$) without the contraction clause and
(Tr$_{\mathcal C}$), if $\mathcal X$ is a product of flag varieties and $T_{\mathcal C}\subseteq T_{B_y}$ (Lemma \ref{mult:lem:bigcell}); in
all cases & ---\\[3pt]
(G4), i.\,e.\ (LP$'$)(a)--(d) & no general statement; in the Gan--Gross--Prasad shape a condition on one complex orbit (Theorem
\ref{mult:thm:U}, Corollary \ref{mult:cor:cone}); existence conjectured for strongly tempered pairs of codimension one (Conjecture
\ref{mult:conj:Ua}); proved for the Rankin--Selberg pair (Theorem \ref{mult:thm:rslp}, Proposition \ref{mult:prop:rscomplexlocal}\,(i)),
$\U(p+1,q)\times\U(p,q)$ for every pair of words (Theorem \ref{mult:thm:ggplp}), $\SO(n,1)\times\SO(n-1,1)$ (Proposition
\ref{mult:prop:oggplp}), $\SO(p+1,q)\times\SO(p,q)$, $q\geq2$ (Theorem \ref{mult:thm:oqlp}), and the symmetric pairs (Propositions
\ref{mult:prop:symlp}, \ref{mult:prop:splp}) & ---\\[3pt]
(G5), i.\,e.\ (M) or (M$^+$) & (M) implies (M$^+$) (after Lemma \ref{mult:lem:mplus}), and follows from (G4)(a) if
$\Ll'\otimes\varepsilon'^{-1}$ has a non-zero $G_0$-invariant section (Lemma \ref{mult:lem:lpmonotone}); (M) for the Rankin--Selberg pair at
a real place under (Il) (Proposition \ref{mult:prop:rsrealaxioms}), for $\SO(n,1)\times\SO(n-1,1)$ (Lemma \ref{mult:lem:oggpweights}) and the
symmetric pairs (Propositions \ref{mult:prop:symlp}, \ref{mult:prop:splp}); (M) and (M$^+$) for $n=2$, $k_1\geq l_1$ (Proposition
\ref{mult:prop:rsrealtwo}); (M$^+$) at a complex place for $\mathrm{dist}=0$ (Proposition \ref{mult:prop:rscomplexlocal}\,(ii)) and for
$+$-interlacing (Proposition \ref{mult:prop:ggpinput}); (M$^+$) for $\SO(p+1,q)\times\SO(p,q)$ under (O$^+$) (Proposition \ref{mult:prop:oqinput}) &
fails for every choice of cocharacters satisfying (G2)--(G4) at the real places for $\mathrm{dist}>0$
(Proposition \ref{mult:prop:rsrealfailure}), in particular for $n=2$,
$l_1>k_1$ (Proposition \ref{mult:prop:rsrealtwo}), and at the complex places for $\mathrm{dist}>0$ (Proposition
\ref{mult:prop:rscomplexlocal}\,(iii)); for $n=2$, $k_1=l_1$ (M) fails at one orbit, (M$^+$) holds (Proposition
\ref{mult:prop:rsrealtwo}); open at the real places outside (Il) for $n\geq3$ and $\mathrm{dist}=0$
(Remark \ref{mult:rmk:rsrealrange}),
outside $+$-interlacing (Remark \ref{mult:rmk:ggpbeyond}), and outside (O$^+$) (Remark \ref{mult:rmk:oqliterature}); can fail for $\U(p+1,q)\times\U(p,q)$, $q\geq2$, and for $\SO(1,4)\times\SO(4)$, if the
order is not a GGP order, although the open orbit term is non-zero (Proposition \ref{mult:prop:Ubfails}); replaced at the complex places by the Euler characteristic (R4)
(Corollary \ref{mult:cor:routeE}, Theorem \ref{mult:thm:rscomplex}), and for all parameters of the Rankin--Selberg pair for which the two factors of $V$ are irreducible, essentially tempered and cohomological by the method of
\cite[Corollary~\xnum{ind:cor:C}{6.7}]{indfunct}\\[3pt]
(G6) & if $Z_{y_0}=0$ and $S_0$ is reductive (Corollary \ref{mult:cor:openorbitreductive}); in all cases except the unitary one and $\SO(p+1,q)\times\SO(p,q)$, $q\geq2$ &
for $\U(p+1,q)\times\U(p,q)$ with $d_0>0$ only (G6$_{d_0}$) (Proposition \ref{mult:prop:ggpinput}, Corollary \ref{mult:cor:ggpdzero}),
used through Theorem \ref{mult:thm:A}\,(3); likewise for $\SO(p+1,q)\times\SO(p,q)$, $q\geq2$, with $d_0>0$ (Lemma \ref{mult:lem:oqopen}); for $(\GL_m,\GL_p\times\GL_q)$, $p-q\geq2$, (G6) holds with the zero space: the invariant hypercohomology vanishes
(Proposition \ref{mult:prop:symglpq}\,(iii)), and so do the spaces of functionals (Theorem \ref{mult:thm:odd}\,(iv))\\[3pt]
(G7) & if $\mathcal X_Q$ is connected (Lemma \ref{mult:lem:G7connected}); otherwise depending on the pair, with equality for the
Rankin--Selberg pair at a real place (Lemma \ref{mult:lem:rscomponents}), $(\GL_m,\GL_p\times\GL_q)$ (Lemma \ref{mult:lem:symG7}) and
$\SO(n,1)\times\SO(n-1,1)$ (Lemma \ref{mult:lem:oggpcomponents}), and for $\SO(p+1,q)\times\SO(p,q)$, $q\geq2$, on a transversal component
(Lemma \ref{mult:lem:oqcomponents}, Proposition \ref{mult:prop:oqinput}) & ---\\[3pt]
(Il) & at a real place for balanced weights (Lemma \ref{mult:lem:rsrealinterlacing}) & not necessary for $n=2$, where $k_1\geq l_1$
suffices (Proposition \ref{mult:prop:rsrealtwo}); for $n\geq3$ outside (Il) see (G5)\\[3pt]
(R4) & at the complex places of the Rankin--Selberg pair, $n\geq2$, for $\mathrm{dist}=0$ (Proposition \ref{mult:prop:rscomplexinputs}; dimension count and
constant term identity, Proposition \ref{mult:prop:ctidentity}) & for $\mathrm{dist}>0$ in $(\mathrm R^\CC_n)$ the Hilbert series is
$q^{\mathrm{dist}}$, and Proposition \ref{mult:prop:core} gives Theorem \ref{mult:thm:rscomplex}\,(b); outside $(\mathrm R^\CC_n)$ not computed\\[3pt]
(An) & equivalent to the continuity of one non-zero element if $\dim\Hom_{\lieh,L}(V,\psi)\leq1$ (Corollary \ref{mult:cor:ACexistence});
for the Rankin--Selberg pair by Lemma \ref{mult:lem:rsfunctional}, after \cite{indfunct}; for $\U(p+1,q)\times\U(p,q)$ by He's theorem
(Theorem \ref{mult:thm:he}, Proposition \ref{mult:prop:Anunitary}); for $\SO(n,1)\times\SO(n-1,1)$ from statements of \cite{luo2020}, \cite{chenluo2022} (Proposition \ref{mult:prop:oggpexistence},
Remark \ref{mult:rmk:oggppreprints}), carried as a hypothesis in Theorem \ref{mult:thm:O}\,(3), (4); for $(\GL_{2n+1},\GL_{n+1}\times\GL_n)$ at $s=0$ (Proposition
\ref{mult:prop:oddexistence}); for $(\Sp_{2n},\GL_n)$ at $s=0$ (Proposition \ref{mult:prop:spcontinuity}\,(i)); (An$'$) for the Rankin--Selberg pair by Lemma \ref{mult:lem:rsfunctional} & a hypothesis for $\SO(p+1,q)\times\SO(p,q)$, $q\geq2$ (Theorem \ref{mult:thm:Oprime}\,(3)), for $p\geq1$ following from statements of \cite{luo2020}, \cite{chenluo2022} and (V), for $p=0$ holding (Proposition \ref{mult:prop:oqexistence}); a hypothesis for the
linear periods (Theorem \ref{mult:thm:fj}\,(iii)), which by \cite[Theorem 5.1]{sun2019} holds for every character for which a non-zero functional is possible; false for
$(\GL_{2n+1},\GL_{n+1}\times\GL_n)$ at $s\neq0$ (Theorem \ref{mult:thm:odd}\,(ii)); for $(\Sp_{2n},\GL_n)$ at $s\neq0$ equivalent to
(AC$_\psi$), which is not proved here (Proposition \ref{mult:prop:spcontinuity}\,(ii); cf.\ \cite[Theorem 1.1]{sun2019})\\
\end{longtable}
\endgroup

\FloatBarrier
\subsection{Concurrent work}\label{mult:sec:xue}
After the main results of this paper were obtained, Hang~Xue sent the author two preliminary manuscripts (personal
communication, 2026). The first concerns the archimedean local integrals in the Ichino--Ikeda type refinement of the
Gan--Gross--Prasad conjecture for discrete series representations of unitary groups, the second the theta correspondence
for real unitary groups. The results of the first manuscript overlap with Theorem \ref{mult:thm:G}\,(4) in the case $d_0=0$, for
continuous functionals. Theorem \ref{mult:thm:G} concerns all $(\lieh,L)$-invariant functionals on the Harish-Chandra module, and
it also treats the case $d_0>0$.

For the discrete series representations considered by Grobner, Harris and Lin, the author has computed the archimedean
integrals of Ichino--Ikeda type on the minimal $K$-types in closed form in \cite{januszewskighl}. The product form of their conjecture on
the rationality of these integrals is deduced there for suitable test vectors.
\endgroup

\section{Data and globalizations}\label{mult:sec:data}

In this section we fix the local datum to which the results of this paper apply and recall
the Casselman--Wallach globalization. Sections~\ref{mult:sec:rsdatum} and~\ref{mult:sec:rsfunctional}
record the Rankin--Selberg datum and the archimedean Rankin--Selberg functional, after
\cite[sections~\xnum{ind:sec:rsdatum}{2.9} and~\xnum{ind:sec:rsfunctional}{2.10}]{indfunct}.

\subsection{The datum}\label{mult:sec:datum}

Let $G$ be a real reductive group of Harish-Chandra class with Cartan involution $\theta$
and maximal compact subgroup $K=G^\theta$, which need not be connected. Let $H\subseteq G$
be a closed $\theta$-stable reductive subgroup, $L=H\cap K$, $\psi:H\to\CC^\times$ a
continuous character and $\varepsilon:=\psi|_L$. We write $\lieg$, $\liek$, $\lieh$,
$\liel$ for the complexified Lie algebras, $\lieg_\RR$, $\lieh_\RR$ for the real Lie
algebras of $G$ and $H$, $\lieg=\liek\oplus\lies$ for the Cartan decomposition, and
$(\lieg,K)$, $(\lieh,L)$ for the associated pairs. Two shapes
of $H$ occur:
\begin{itemize}
\item[(a)] the {\em symmetric shape}: $H$ is an open subgroup of the fixed points $G^\sigma$
of an involution $\sigma$ of $G$ commuting with $\theta$;
\item[(b)] the {\em Gan--Gross--Prasad shape}: $G=G'\times H'$ with $H'\subseteq G'$ a
closed $\theta$-stable reductive subgroup, and $H=\Delta H'$ embedded diagonally.
\end{itemize}

Let $V$ be a Harish-Chandra module of finite length for $(\lieg,K)$, and let $B\subseteq V$ be a
finite-dimensional $K$-stable subspace, called the {\em bottom layer}. In shape (b), we take
$V=\pi\otimes\sigma$ for Harish-Chandra modules $\pi$ of $G'$ and $\sigma$ of $H'$, and $B$ is the tensor
product of the bottom layers of $\pi$ and $\sigma$. The datum
$$
\mathfrak D\;=\;(G,H,L,\psi,V,B,\mathcal X)
$$
is completed by the {\em realization variety} $\mathcal X$, a smooth variety with an action of a complex reductive
group $G_0$, on which the geometric hypotheses of section~\ref{mult:sec:localization} are formulated.
The variety $\mathcal X$ is a connected component of a closed $K_\CC$-orbit in the flag variety of $\lieg$ in
shape (a), or a product of two such components in shape (b). Here $G_0=L_\CC^0$ or $G_0$ is the stabilizer of the
component in $L_\CC$, and it acts diagonally in shape (b). The precise form of $\mathcal X$ enters only through the
hypotheses of section~\ref{mult:sec:localization} and the hypotheses (R1)--(R3) of
section~\ref{mult:sec:hypothesesA}.

For a $(\lieh,L)$-module $V$ put
$$
W_\psi(V)\;:=\;{\rm span}\{Xv-d\psi(X)v,\;lv-\psi(l)v\mid X\in\lieh,\;l\in L,\;v\in V\},
$$
so that $\Hom_{\lieh,L}(V,\psi)$ is the dual of $V/W_\psi(V)$. We say that $V$ is {\em
generated by $B$ modulo $\psi$} if
\begin{equation}
V\;=\;B+W_\psi(V),
\label{mult:eq:bottomlayergeneration}
\end{equation}
equivalently, if restriction $\Hom_{\lieh,L}(V,\psi)\to\Hom_L(B,\varepsilon)$ is injective.

\begin{lemma}\label{mult:lem:localglobal}
Let $V=\bigotimes_vV_v$, $B=\bigotimes_vB_v$, $L=\prod_vL_v$, $\lieh=\bigoplus_v\lieh_v$ and
$\psi=\bigotimes_v\psi_v$ be finite products of data as above. Then
$$
V/W_\psi(V)\;=\;\bigotimes_vV_v/W_{\psi_v}(V_v).
$$
In particular, if $V_v=B_v+W_{\psi_v}(V_v)$ for every $v$, then $V=B+W_\psi(V)$.
\end{lemma}

\begin{proof}
As $\lieh$ and $L$ act factorwise, and
$l_1l_2v-\psi(l_1l_2)v=l_1(l_2v-\psi(l_2)v)+\psi(l_2)(l_1v-\psi(l_1)v)$, we have
$W_\psi(V)=\sum_vW_{\psi_v}(V_v)\otimes\bigotimes_{w\neq v}V_w$, whence the first
assertion. The map from $B=\bigotimes_vB_v$ to $V/W_\psi(V)$ is the tensor product of the
local maps, which are surjective by hypothesis.
\end{proof}

\subsection{Globalizations}\label{mult:sec:globalizations}

By the theorem of Casselman and Wallach \cite{casselman1989}, \cite[Chapter 11]{wallach1992},
\cite[Theorem 1.1]{bernsteinkrotz2014}, a Harish-Chandra module $V$ admits a unique smooth
Fr\'echet globalization of moderate growth $V^\infty$, the {\em Casselman--Wallach
globalization}, and $V$ is dense in $V^\infty$ \cite[11.5.6, Theorem 11.6.7\,(1)]{wallach1992}. If $V$ is the space of $K$-finite vectors of
a unitary representation on a Hilbert space $\Hh$, then $V^\infty=\Hh^\infty$ is the space of
smooth vectors of $\Hh$, with the topology defined by the seminorms $v\mapsto\|d\pi(u)v\|$,
$u\in U(\lieg)$ \cite[Chapter 11]{wallach1992}. The same holds after a twist by a continuous
character $\nu$ of $G$: the globalization of $V\otimes\nu$ is $V^\infty\otimes\nu$ as a
topological vector space.

In the shape (b) we take as part of the datum that
\begin{equation}
V^\infty\;=\;\pi^\infty\,\hat\otimes\,\sigma^\infty,
\label{mult:eq:tensorglobalization}
\end{equation}
the completed projective tensor product, and likewise
$V^\infty=\hat\bigotimes_vV_v^\infty$ for finite products over places.

\begin{definition}\label{mult:def:continuous}
A linear functional $\eta:V\to\CC$ is {\em continuous} if it is continuous for the
topology induced from $V^\infty$, i.\,e.\ if it extends, necessarily uniquely, to a
continuous linear functional on $V^\infty$.
\end{definition}

Restriction to $V$ defines a map
\begin{equation}
\Hom_H(V^\infty,\psi)\;\to\;\Hom_{\lieh,L}(V,\psi),
\label{mult:eq:restrictiontoV}
\end{equation}
where the left hand side denotes the continuous $H$-equivariant functionals. It is
injective, $V$ being dense in $V^\infty$. Its image consists of continuous functionals, and
conversely we have the following lemma, which transports $(\lieh,L)$-equivariance to the
globalization.

\begin{lemma}\label{mult:lem:equivariantextension}
Let $H\subseteq G$ be a closed subgroup with Lie algebra $\lieh_\RR$ and $L\subseteq H\cap K$
a subgroup with $H=L\cdot H^0$, and let $\psi:H\to\CC^\times$ be a continuous character. Let
$\eta:V\to\CC$ be $(\lieh,L)$-equivariant for $\psi$. If $\eta$ is continuous, its extension
$\tilde\eta$ to $V^\infty$ satisfies $\tilde\eta(hw)=\psi(h)\tilde\eta(w)$ for all $h\in H$
and $w\in V^\infty$.
\end{lemma}

\begin{proof}
Since $V$ is dense in $V^\infty$ and $\lieg$ and $K$ act continuously on $V^\infty$, the
identities $\tilde\eta(Xw)=d\psi(X)\tilde\eta(w)$ and $\tilde\eta(lw)=\psi(l)\tilde\eta(w)$
hold for $w\in V^\infty$, $X\in\lieh$, $l\in L$. Fix $X\in\lieh_\RR$ and $w\in V^\infty$, and
put $f(t)=\tilde\eta(\exp(tX)w)$. As $V^\infty$ is a smooth representation,
$t\mapsto\exp(tX)w$ is differentiable in $V^\infty$ with derivative $\exp(tX)Xw=X\exp(tX)w$,
whence $f'(t)=d\psi(X)f(t)$ and $f(t)=\psi(\exp tX)f(0)$. Since $H^0$ is generated by
$\exp(\lieh_\RR)$ and $H=L\cdot H^0$, the claim follows.
\end{proof}

The hypothesis $H=L\cdot H^0$ holds for every reductive $H$ with maximal compact subgroup
$L$, by the Cartan decomposition. Hence \eqref{mult:eq:restrictiontoV} is a bijection onto
the continuous elements of $\Hom_{\lieh,L}(V,\psi)$. The question this paper addresses is
whether every element of $\Hom_{\lieh,L}(V,\psi)$ is continuous.

\begin{remark}\label{mult:rmk:notused}
We do not consider two stronger properties of a functional on a unitarizable $V$:
boundedness for the norm of the unitary completion, and polynomial bounds for its norms on
the $K$-isotypic components. Neither is used in this paper.
\end{remark}

\subsection{The Rankin--Selberg datum}\label{mult:sec:rsdatum}

Let $F_v\in\{\RR,\CC\}$, $n\geq1$, and
$$
G\;=\;\GL_{n+1}(F_v)\times\GL_n(F_v),\qquad
H\;=\;\GL_n(F_v),\quad h\;\mapsto\;(\diag(h,1),h),
$$
with the Cartan involution $\theta(g)=\overline{g}^{-t}$ on both factors, so that
$K=\Oo(n+1)\times\Oo(n)$ if $F_v=\RR$ and $K=\U(n+1)\times\U(n)$ if $F_v=\CC$, and
$L=H\cap K$ is $\Oo(n)$, resp.\ $\U(n)$, embedded in the same way. This is the shape (b) of
section~\ref{mult:sec:datum} with $G'=\GL_{n+1}(F_v)$, $H'=\GL_n(F_v)$. We identify $\lieh$
with the complexified Lie algebra of $\GL_n(F_v)$ via $X\mapsto(\diag(X,0),X)$.

\subsubsection{The modules}\label{mult:sec:rslevi}

We recall from \cite[section~\xnum{ind:sec:rsdatum}{2.9}]{indfunct} the cohomologically induced modules of the Rankin--Selberg datum, which we
use only for comparison. There a $\theta$-stable Borel subalgebra $\lieq\subseteq\lieg$ with $\lieg=\lieq\oplus\lieh$ is
fixed; $\liec=\lieq\cap\overline\lieq$ is a $\theta$-stable Cartan subalgebra, $\lieu$ denotes the nilpotent radical of
$\lieq$, and $C=Z_K(\liec)$ is the compact Levi group, so that $(\lieq,C)$ is a $\theta$-stable parabolic pair. For an
irreducible finite-dimensional representation $M(\mu)$ of $G$ which is the restriction of an algebraic representation,
of highest weight $\mu$ with respect to $\lieq$, the $(\lieg,K)$-module $A_\lieq(\mu)$ is cohomologically induced from
$\mu\otimes\bigwedge^{\dim\lieu}\lieu$, and its bottom layer $B_\lieq(\mu)\subseteq A_\lieq(\mu)$ is the corresponding
$(\liek,K)$-module. The latter is induced from a $(\liek,CK^0)$-module $B^\circ_\lieq(\mu)$ whose restriction to $K^0$ is
irreducible, of highest weight
\begin{equation}
\mu_K\;:=\;\mu|_{\liec\cap\liek}+2\rho(\lieu\cap\lies)
\label{mult:eq:ktypeweight}
\end{equation}
with respect to the Borel subalgebra $\lieq\cap\liek$ of $\liek$ \cite[Proposition~\xnum{ind:prop:ktypeweight}{2.27}]{indfunct}, $2\rho(\lieu\cap\lies)$
denoting the sum of the weights of $\liec\cap\liek$ on $\lieu\cap\lies$. If the archimedean component of a cuspidal
automorphic representation of $\GL_{n+1}\times\GL_n$ has non-zero relative Lie algebra cohomology with coefficients in
$M(\mu)^\vee$, its Harish-Chandra module is $A_\lieq(\mu)$, at a real place up to a twist by a character of $\pi_0(G)$
\cite[section~\xnum{ind:sec:rslevi}{2.9.2}]{indfunct}.

\subsection{Quasi-characters and the Rankin--Selberg functional}\label{mult:sec:rsfunctional}

We keep the Rankin--Selberg datum of section~\ref{mult:sec:rsdatum} at one archimedean place $v$.
Every continuous character of $H=\GL_n(F_v)$ factors through the determinant, as
$[H,H]=\SL_n(F_v)$. A {\em quasi-character} of $H$ is a character of the form
$$
\chi\;=\;(\sgn^\delta\circ\det)\otimes|\det|_v^{s},\qquad\delta\in\{0,1\},\;s\in\CC,
$$
with $\delta=0$ if $F_v=\CC$; in particular a quasi-character is trivial on $\U(n)$ at a complex
place. The {\em connected component} of $\chi$ is the set of characters $\chi_s:=\chi\otimes|\det|_v^s$ for $s\in\CC$;
all of them have the same restriction to $L$. To $\chi$ we attach the character
$$
\psi\;:=\;\chi^{-1},
$$
and we write $\psi_s=\chi_s^{-1}$ and $\varepsilon=\psi|_L=\psi_s|_L$. For finitely many places one takes
exterior products, using the same $s$ at all places.

We turn to the archimedean Rankin--Selberg integrals of Jacquet \cite{jacquet2009}, which provide the
continuous functionals. We use one fact from the literature.
\begin{itemize}
\item[(D)] Every irreducible cohomological essentially tempered $(\lieg,K)$-module of $\GL_m(\RR)$ or
$\GL_m(\CC)$ is the space of $K$-finite vectors of an irreducible induced representation
$I_{\varsigma,u}$ in the sense of \cite[\S2, following (2.3)]{jacquet2009}, with all $u_i$ equal.
\end{itemize}
Indeed, the irreducible tempered representations of $\GL_m(\RR)$ are the irreducible constituents of the
representations unitarily induced from discrete series of $\GL_2(\RR)$ and unitary characters of $\GL_1(\RR)$,
and these induced representations are irreducible \cite[\S2, Theorem 1, p.~400, and p.~401]{knapp1994}. For
$\GL_m(\CC)$, see \cite[\S4, Theorem 4, p.~405]{knapp1994}; irreducibility follows from \cite[\S2, after
Lemma 2.5]{jacquet2009}, where an $I_{\varsigma,u}$ whose Langlands quotient is generic is shown to be
irreducible. The infinitesimal character of a cohomological representation is regular and integral up to the
central twist. Therefore at most one factor $\GL_1$ occurs at a real place, and the essentially tempered
representation is such an induced representation twisted by $|\det|^t$, i.\,e.\ all $u_i$ equal $t$. The inducing data are given explicitly in the proof of Lemme 3.14 of
\cite{clozel1990}, pp.~114--120.

Fix the standard additive character $\vartheta$ of $F_v$ \cite[\S2, before Theorem 2.7]{jacquet2009}. This
choice is made for (c) below, since Proposition 8.1 of loc.\ cit.\ (\S8.4) is proved by induction with standard
Schwartz functions. For a continuous character $\xi$ of $F_v^\times$ and a
representation $\sigma$ of $\GL_n(F_v)$ let $\sigma^\xi=\sigma\otimes(\xi\circ\det)$, on the same space.

Let $\pi$, $\sigma$ be irreducible essentially tempered Casselman--Wallach representations of
$\GL_{n+1}(F_v)$ and $\GL_n(F_v)$ which are irreducible induced representations $I_{\varsigma,u}$,
$I_{\varsigma',u'}$ in the sense of \cite{jacquet2009}, with all $u_i$ equal and all $u'_j$ equal, $\xi$ a continuous
character of $F_v^\times$, and $\sigma^\xi\cong I_{\varsigma'\otimes\xi_0,u'+t}$ for $\xi=\xi_0|\cdot|_v^t$ with $\xi_0$
unitary \cite[proof of Lemma~\xnum{ind:lem:rsfunctional}{2.31}]{indfunct}. Fix a $\vartheta$-form
$\lambda$ on $\pi$ and a $\bar\vartheta$-form $\lambda'$ on $\sigma$ \cite[\S2, before (2.4)]{jacquet2009}; they exist,
and are unique up to scalars, for every $u$, $u'$ (loc.\ cit., \S2, following (2.3)), so that $\pi$, $\sigma$ are
generic. As $\xi\circ\det$ is trivial on the unipotent upper triangular matrices, $\lambda'$ is a
$\bar\vartheta$-form on $\sigma^\xi$, and its Whittaker functions are the $\xi(\det g)W_{f'}(g)$. For
$x\in\pi\hat\otimes\sigma$ put $W^\xi_x(g,g')=(\lambda\otimes\lambda')\big((\pi(g)\otimes\sigma^\xi(g'))x\big)$
and
$$
\Psi(s,W^\xi_x)\;=\;\int_{N_n\backslash\GL_n(F_v)}W^\xi_x(\diag(g,1),g)\,|\det g|_v^{s-\frac12}\,dg,
$$
the integral (2.4) of loc.\ cit., which is defined on $\pi\hat\otimes\sigma$ with the properties stated
in Theorems 2.1 and 2.3 of loc.\ cit.\ (for the completed tensor product see the paragraph following Theorem 2.3 there). Put
\begin{equation}
\Lambda_\psi(x)\;=\;\frac{\Psi(s,W^\xi_x)}{L(s,\pi\times\sigma^\xi)}\Big|_{s=s_0},
\label{mult:eq:rsfunctional}
\end{equation}
$L(s,\pi\times\sigma^\xi)$ the $L$-factor of loc.\ cit.\ attached to the inducing data of $\pi$ and of
$\sigma^\xi$, and $s_0$ as in the following lemma; the quotient is entire \cite[Theorem 2.1\,(ii)]{jacquet2009}.
The following lemma is proved in \cite{indfunct}, after \cite{jacquet2009}.

\begin{lemma}[{\cite[Lemma~\xnum{ind:lem:rsfunctional}{2.31}]{indfunct}}]\label{mult:lem:rsfunctional}
Let $\pi$, $\sigma$ be irreducible essentially tempered Casselman--Wallach representations of
$\GL_{n+1}(F_v)$ and $\GL_n(F_v)$ which are irreducible induced representations $I_{\varsigma,u}$,
$I_{\varsigma',u'}$ in the sense of \cite{jacquet2009}, with all $u_i$ equal and all $u'_j$ equal, $V$ the
space of $K$-finite vectors of $\pi\hat\otimes\sigma$, and $\psi=\omega\circ\det$ a continuous character
of $H$. Let $\xi$ be a continuous character of $F_v^\times$ and $s_0\in\CC$ with
$\xi^{-1}|\cdot|_v^{\frac12-s_0}=\omega$, and put $\psi^\xi_s=(\xi^{-1}|\cdot|_v^{\frac12-s})\circ\det$, so that
$\psi=\psi^\xi_{s_0}$. Then the linear form $\Lambda_\psi$ on $\pi\hat\otimes\sigma$ defined in
\eqref{mult:eq:rsfunctional} is continuous, and:
\begin{itemize}
\item[(a)] $\Lambda_\psi(hx)=\psi(h)\Lambda_\psi(x)$ for $h\in H$ and $x\in\pi\hat\otimes\sigma$;
\item[(b)] there is $x_1\in V$, depending on $\xi$ only, with $\Lambda_\psi(x_1)=1$;
\item[(c)] for $x\in V$, $s\mapsto\Lambda_{\psi^\xi_s}(x)$ is a polynomial, $\Lambda_{\psi^\xi_s}$ being
formed with the same $\xi$.
\end{itemize}
\end{lemma}

For a quasi-character $\chi$ we take $\xi=\chi|\cdot|_v^{\frac12}$, regarded as a character of
$F_v^\times$; then $\psi^\xi_s=\chi_s^{-1}=\psi_s$, and we write $\Lambda_s:=\Lambda_{\psi_s}$. By (D), the lemma applies to $V=A_\lieq(\mu)$ whenever the two factors of $A_\lieq(\mu)$ are irreducible
cohomological essentially tempered, which is the situation of interest (section~\ref{mult:sec:rslevi}). For
every $s\in\CC$, $\Lambda_s$ is then a non-zero continuous $H$-equivariant functional $V^\infty\to\psi_s$. For
every $x\in V$, $s\mapsto\Lambda_s(x)$ is a polynomial, and $\Lambda_s(x_1)=1$ for all $s$. The same holds for finitely many places, with
$V^\infty=\hat\bigotimes_vV_v^\infty$ and the tensor product of the local functionals
\eqref{mult:eq:tensorglobalization}. In the terminology of section~\ref{mult:sec:hypothesesA}, $\Lambda_0$
is an instance of (An) and $(\psi_s,\Lambda_s)_s$ one of (An$'$).

\section{Multiplicity one implies continuity}\label{mult:sec:multone}

Let $V$, $H$, $L$, $\psi$, $\varepsilon=\psi|_L$ and the bottom layer $B$ be as in section
\ref{mult:sec:datum}, and $V^\infty$ the Casselman--Wallach globalization of $V$. In this section we
show that an upper bound for the dimension of $\Hom_{\lieh,L}(V,\psi)$, together with one non-zero
continuous functional, gives the continuity of every $(\lieh,L)$-equivariant functional. The argument
uses no bound on the $K$-types of $V$ and no unitarity.

\begin{proposition}\label{mult:prop:multone}
Assume
\begin{itemize}
\item[(a)] $\dim\Hom_{\lieh,L}(V,\psi)\leq1$, and
\item[(b)] there is a non-zero continuous $H$-equivariant functional $\Lambda:V^\infty\to\CC_\psi$.
\end{itemize}
Then $\Hom_{\lieh,L}(V,\psi)$ is spanned by $\Lambda|_V$, every element of it is continuous, and the
element $c\cdot\Lambda|_V$ extends to the $H$-equivariant functional $c\cdot\Lambda$ on $V^\infty$.
\end{proposition}

\begin{proof}
By the density of $V$ in $V^\infty$, $\Lambda|_V\neq0$. It is $L$-equivariant by restriction. For
$X\in\lieh_\RR$ and $v\in V$ the map $t\mapsto\exp(tX)v$ is differentiable in $V^\infty$, with derivative
$Xv$ at $t=0$, and $\Lambda(\exp(tX)v)=\psi(\exp tX)\Lambda(v)$; differentiating at $t=0$ gives
$\Lambda(Xv)=d\psi(X)\Lambda(v)$, and by complex linearity this holds for $X\in\lieh$. So
$\Lambda|_V\in\Hom_{\lieh,L}(V,\psi)$, and it spans this space by (a). Every element of it is then of
the form $c\cdot\Lambda|_V$, which is continuous and extends to $c\cdot\Lambda$.
\end{proof}

In particular, under (a) and (b), restriction \eqref{mult:eq:restrictiontoV} is an isomorphism of lines
$\Hom_H(V^\infty,\psi)\to\Hom_{\lieh,L}(V,\psi)$. Lemma \ref{mult:lem:equivariantextension} and the
hypothesis $H=L\cdot H^0$ are not needed here; they are needed only to extend a continuous
$(\lieh,L)$-equivariant functional when no $\Lambda$ is given. Hypothesis (b) is the hypothesis (An) of
section~\ref{mult:sec:hypothesesA}.

\begin{corollary}\label{mult:cor:lines}
Assume \textup{(a)} and \textup{(b)} of Proposition \ref{mult:prop:multone}, that $V=B+W_\psi(V)$, and that
$\dim\Hom_L(B,\varepsilon)\leq1$. Then the restriction maps
$$
\Hom_H(V^\infty,\psi)\;\to\;\Hom_{\lieh,L}(V,\psi)\;\to\;\Hom_L(B,\varepsilon)
$$
are isomorphisms of one-dimensional spaces, and $\Lambda|_B\neq0$.
\end{corollary}

\begin{proof}
The first map is injective by density, and surjective by Proposition \ref{mult:prop:multone}; its source
contains $\Lambda\neq0$, so both spaces are lines. The second map is injective, as $V=B+W_\psi(V)$
(section~\ref{mult:sec:datum}); its source is a line and its target has dimension at most one, so it is
an isomorphism. As $\Lambda|_V\neq0$ spans the middle space, its image $\Lambda|_B$ is non-zero.
\end{proof}

The lower bound $\dim\Hom_L(B,\varepsilon)\geq1$ is not a hypothesis: it follows from (b) and the
generation $V=B+W_\psi(V)$. In particular no branching law is needed for it.

\begin{lemma}\label{mult:lem:family}
Let $(\psi_s)_{s\in\CC}$ be a family of continuous characters of $H$ with $\psi_s|_L=\varepsilon$ for all
$s$, and $0\neq\Lambda_s\in\Hom_H(V^\infty,\psi_s)$ for every $s$. Assume that $V=B+W_{\psi_s}(V)$ for
every $s$ and that $\dim\Hom_L(B,\varepsilon)\leq1$, and let $b_0\in B$ be a vector on which a non-zero
element of $\Hom_L(B,\varepsilon)$ does not vanish. Then $\Lambda_s(b_0)\neq0$ for every $s\in\CC$. If
$s\mapsto\Lambda_s(b_0)$ is a polynomial, it is a non-zero constant.
\end{lemma}

\begin{proof}
As $\psi_s|_L=\varepsilon$, the space $\Hom_L(B,\varepsilon)$ and the vector $b_0$ do not depend on $s$. By
density $\Lambda_s|_V\neq0$, and $\Lambda_s|_V\in\Hom_{\lieh,L}(V,\psi_s)$ by the proof of Proposition
\ref{mult:prop:multone}. As $V=B+W_{\psi_s}(V)$, $\Lambda_s|_B\neq0$, so that $\Lambda_s|_B$ spans the line
$\Hom_L(B,\varepsilon)$, and $\Lambda_s(b_0)\neq0$. A polynomial without zeros in $\CC$ is constant.
\end{proof}

The hypotheses of Lemma \ref{mult:lem:family} depend on $\psi_s$ only through $\varepsilon$ and through the
generation $V=B+W_{\psi_s}(V)$; in the applications the latter is proved for every character with
restriction $\varepsilon$ to $L$ at once. In the Rankin--Selberg case the family is that of
Lemma \ref{mult:lem:rsfunctional}, and $s\mapsto\Lambda_s(b_0)$ is a polynomial by part (c) of that lemma.

\begin{remark}\label{mult:rmk:multoneRS}
In the Rankin--Selberg case, (b) is supplied by the functional $\Lambda_s$ of Lemma
\ref{mult:lem:rsfunctional}, at one place or, by taking tensor products, for finitely many places. The factors of $V$
are irreducible, and by the multiplicity one theorem of Sun and Zhu \cite[Theorem B]{sunzhu2012} the space
$\Hom_H(V^\infty,\psi)$ is at most one-dimensional. For one place, the theorem is applied to
irreducible Casselman--Wallach representations $\pi$ and $\sigma\otimes\psi^{-1}$; for finitely many places, the
bound for $\Hom_H(\hat\bigotimes_vV_v^\infty,\psi)$ factorizes over the places. Hence the continuity of an
element $\eta$ of $\Hom_{\lieh,L}(V,\psi)$ is equivalent to $\eta\in\CC\cdot\Lambda|_V$. This is the form in
which the continuity of the cohomologically induced functional $\eta_{\lieh,0}$ is proved for the
Rankin--Selberg pair in \cite[Corollary~\xnum{ind:cor:C}{6.7}]{indfunct}. Theorem B of Sun and Zhu concerns
continuous functionals and gives no information on $\dim\Hom_{\lieh,L}(V,\psi)$; the latter is the content of
(a), which is the subject of this paper.
\end{remark}

\begin{remark}\label{mult:rmk:agkl}
For symmetric pairs and the trivial character every $(\lieh,L)$-equivariant functional on a
Harish-Chandra module is continuous by Brylinski and Delorme \cite[Theorem 1]{brylinskidelorme1992}, on
the basis of van den Ban and Delorme \cite{bandelorme1988}. For the Rankin--Selberg pair, the best general statement we know is the comparison theorem of Aizenbud,
Gourevitch, Kr\"otz and Liu \cite[Theorem A, Theorem 4.1.1, Remark 4.1.2]{agkl2016} (with
\cite{agkl2016erratum}). Suppose that $H_\CC$ has finitely many orbits on $G_\CC/P_\CC$, where $P$ is a minimal
parabolic subgroup of $G$ defined over $\RR$, and that $\psi$ is tempered in the sense of loc.\ cit. Then
$H_0(\lieh,V^\infty\otimes\psi^{-1})$ is Hausdorff and finite-dimensional, the natural map
$H_0(\lieh,V\otimes\psi^{-1})\to H_0(\lieh,V^\infty\otimes\psi^{-1})$ is surjective, and it is an isomorphism
if and only if every $(\lieh,\psi)$-equivariant functional on $V$ is continuous. This reduces the continuity of all equivariant functionals at once to an open comparison
statement for zero homology. We do not use it.
\end{remark}

\section{Realization and the graded criterion}\label{mult:sec:realization}

In this section we show how a filtration as in (R1) reduces bottom layer generation and the bound on the
multiplicity to a statement on a graded module, and we recall from \cite{indfunct} the Hodge filtration of the
modules $\Gamma(\mathcal X_\lieq,i_*\Mm)$ attached to a closed $K_\CC$-orbit and their identification with
$A_\lieq(\lambda)$ as $(\lieg,K^0)$-modules. From these we obtain the representation theoretic hypotheses (R1), (R2)
of section~\ref{mult:sec:hypothesesA} for the irreducible cohomological essentially tempered representations of
$\GL_m(\RR)$ and $\GL_m(\CC)$, and (R3) for the Rankin--Selberg datum. The filtration is the Hodge filtration of the
$\D$-module on a closed $K_\CC$-orbit whose global sections are the representation.

\subsection{The graded criterion}\label{mult:sec:gradedcriterion}

Let $G$, $K$, $H$, $L$ be as in section~\ref{mult:sec:datum}, $\lieg=\liek\oplus\lies$, and $V$ a
$(\lieg,K)$-module. For a character $\varepsilon$ of $L$ and an $L$-module $E$ let $W_\varepsilon(E)$ be
the span of the $lw-\varepsilon(l)w$, $l\in L$, $w\in E$. Let $0=\mathrm{Fil}_{-1}V\subseteq \mathrm{Fil}_0V\subseteq
\mathrm{Fil}_1V\subseteq\cdots$ be subspaces of $V$ with
\begin{itemize}
\item[(F1)] $\mathrm{Fil}_rV$ is $L$-stable,
\item[(F2)] $(\lieh\cap\lies)\mathrm{Fil}_{r-1}V\subseteq \mathrm{Fil}_rV$,
\item[(F3)] $V=\bigcup_r\mathrm{Fil}_rV$.
\end{itemize}
As $V$ is a locally finite $L$-module, so is $\mathrm{Fil}_rV$, which is therefore stable under $\liel$; as
$[\lieh\cap\lies,\lieh\cap\lies]\subseteq\liel$, the space $\mathrm{gr}\,V=\bigoplus_r\mathrm{Fil}_rV/\mathrm{Fil}_{r-1}V$ is a graded
$S(\lieh\cap\lies)$-module with a compatible action of $L$, and
$(\mathrm{gr}\,V/(\lieh\cap\lies)\mathrm{gr}\,V)_r=\mathrm{Fil}_rV/(\mathrm{Fil}_{r-1}V+(\lieh\cap\lies)\mathrm{Fil}_{r-1}V)$. For a
character $\varepsilon$ of $L$ and $r\geq0$ put
$$
d_r(\varepsilon)\;=\;\dim\Hom_L\big((\mathrm{gr}\,V/(\lieh\cap\lies)\mathrm{gr}\,V)_r,\varepsilon\big),
$$
so that $d_0(\varepsilon)=\dim\Hom_L(\mathrm{Fil}_0V,\varepsilon)$. We formulate the following.

{\emergencystretch=3em
\begin{lemma}\label{mult:lem:graded}
Let $V$ be a $(\lieg,K)$-module with a filtration satisfying \textup{(F1)--(F3)}, $\tau=\mathrm{Fil}_0V$, $\psi$ a
character of $(\lieh,L)$ and $\varepsilon=\psi|_L$.
\begin{itemize}
\item[(i)] $\dim\Hom_{\lieh,L}(V,\psi)\leq\sum_{r\geq0}d_r(\varepsilon)$; more precisely, if $Q_r$ is the image of
$\mathrm{Fil}_rV$ in $V/W_\psi(V)$ and $Q_{-1}=0$, then $\dim Q_r/Q_{r-1}\leq d_r(\varepsilon)$ for $r\geq0$. If $V$ is a Harish-Chandra module
and $\psi$ is a continuous character of $H$, then $\dim\Hom_H(V^\infty,\psi)\leq\sum_{r\geq0}d_r(\varepsilon)$.
\end{itemize}
Assume moreover $d_r(\varepsilon)=0$ for all $r\geq1$. Then:
\begin{itemize}
\item[(ii)] $V=\tau+W_\psi(V)$;
\item[(iii)] $\dim\Hom_{\lieh,L}(V,\psi)\leq{}$\linebreak[2]$\dim\Hom_L(\tau,\varepsilon)$, and every non-zero
element of $\Hom_{\lieh,L}(V,\psi)$ is non-zero on $\tau$;
\item[(iv)] if $V$ is a Harish-Chandra module and $\psi$ is a continuous character of $H$, then
$\dim\Hom_H(V^\infty,\psi)\leq\dim\Hom_L(\tau,\varepsilon)$, and every non-zero element of
$\Hom_H(V^\infty,\psi)$ is non-zero on $\tau$.\par
\end{itemize}
\end{lemma}

\begin{proof}
Let $Q=V/W_\psi(V)$, and $Q_r$ the image of $\mathrm{Fil}_rV$. For $x\in \mathrm{Fil}_{r-1}V$ and $X\in\lieh\cap\lies$ we have
$Xx=(X-d\psi(X))x+d\psi(X)x\in W_\psi(V)+\mathrm{Fil}_{r-1}V$, and $W_\varepsilon(\mathrm{Fil}_rV)\subseteq W_\psi(V)$ as
$\psi|_L=\varepsilon$. Hence $Q_r/Q_{r-1}$ is a quotient of
$\mathrm{Fil}_rV/(\mathrm{Fil}_{r-1}V+(\lieh\cap\lies)\mathrm{Fil}_{r-1}V+W_\varepsilon(\mathrm{Fil}_rV))$. By (F1) and (F2) the subspace
$\mathrm{Fil}_{r-1}V+(\lieh\cap\lies)\mathrm{Fil}_{r-1}V$ is $L$-stable, so that this is the space of
$(L,\varepsilon)$-coinvariants of $(\mathrm{gr}\,V/(\lieh\cap\lies)\mathrm{gr}\,V)_r$, which has dimension $d_r(\varepsilon)$. By (F3), $Q=\bigcup_rQ_r$, and
$\dim Q\leq\sum_rd_r(\varepsilon)$; $\Hom_{\lieh,L}(V,\psi)$ is the dual of $Q$. Restriction $\Hom_H(V^\infty,\psi)\to\Hom_{\lieh,L}(V,\psi)$ is injective because $V$ is dense in $V^\infty$; this
gives (i). If $d_r(\varepsilon)=0$ for $r\geq1$, then $Q=Q_0$, which is (ii), and restriction to $\tau$ embeds
$\Hom_{\lieh,L}(V,\psi)$, the dual of $Q_0$, into the dual of $\tau/W_\varepsilon(\tau)$, namely
$\Hom_L(\tau,\varepsilon)$; this gives (iii). Together with the injectivity of restriction, (iii) implies (iv).
\end{proof}}

The proof does not use $\mathrm{Fil}_rV=\mathrm{Fil}_{r-1}V+\lies \mathrm{Fil}_{r-1}V$, the generation of $V$ by
$\tau$, or any property of $\mathrm{gr}\,V$ as a quotient of $S(\lies)\otimes\tau$. Part (iv) uses no automatic
continuity; the latter would be needed only for the existence of continuous functionals, which is not
part of the statement.

In the shape (b) of section~\ref{mult:sec:datum} the filtrations are products, and the graded module
is a tensor product over the symmetric algebra, up to a sign.

\begin{lemma}\label{mult:lem:productfiltration}
Let $G=G'\times H'$, $H=\Delta H'$ be of the shape \textup{(b)}, $K=K'\times L'$, $V=\pi\otimes\sigma$, and
let $\mathrm{Fil}_\bullet\pi$, $\mathrm{Fil}_\bullet\sigma$ be exhaustive filtrations by $K'$-, resp.\ $L'$-stable subspaces with
$\lies'\mathrm{Fil}_{i-1}\pi\subseteq \mathrm{Fil}_i\pi$ and $\lies_{H'}\mathrm{Fil}_{j-1}\sigma\subseteq \mathrm{Fil}_j\sigma$, where $\lies_{H'}$ is the
$(-1)$-eigenspace of $\theta$ in the complexified Lie algebra of $H'$. Put
$\mathrm{Fil}_rV=\sum_{i+j=r}\mathrm{Fil}_i\pi\otimes \mathrm{Fil}_j\sigma$, and regard $\mathrm{gr}\,\pi$ as an $S(\lies_{H'})$-module through
$\lies_{H'}\subseteq\lies'$. Then $\mathrm{Fil}_\bullet V$ satisfies \textup{(F1)--(F3)}, $\mathrm{Fil}_0V=\mathrm{Fil}_0\pi\otimes \mathrm{Fil}_0\sigma$, and
there is an isomorphism of graded $L$-modules
$$
\mathrm{gr}\,V/(\lieh\cap\lies)\mathrm{gr}\,V\;\cong\;\mathrm{gr}\,\pi\otimes_{S(\lies_{H'})}\mathrm{gr}\,\sigma
\;=\;\Tor_0^{S(\lies_{H'})}(\mathrm{gr}\,\pi,\mathrm{gr}\,\sigma).
$$
\end{lemma}

\begin{proof}
Here $\lieh\cap\lies=\{(x,x):x\in\lies_{H'}\}$ and $L=\Delta L'$. Each summand of $\mathrm{Fil}_rV$ is $K$-stable,
which gives (F1); (F2) holds as $(x,x)(u\otimes w)=xu\otimes w+u\otimes xw$ lies in
$\mathrm{Fil}_{i+1}\pi\otimes \mathrm{Fil}_j\sigma+\mathrm{Fil}_i\pi\otimes \mathrm{Fil}_{j+1}\sigma$ for $u\in \mathrm{Fil}_i\pi$, $w\in \mathrm{Fil}_j\sigma$; (F3) holds as both
filtrations are exhaustive. By linear algebra
$\mathrm{gr}_rV=\bigoplus_{i+j=r}\mathrm{gr}_i\pi\otimes\mathrm{gr}_j\sigma$, $K$-equivariantly, $(x,x)$ acting
by $x\otimes1+1\otimes x$. So $(\mathrm{gr}\,V/(\lieh\cap\lies)\mathrm{gr}\,V)_r$ is the degree $r$ part of the
quotient of $\mathrm{gr}\,\pi\otimes\mathrm{gr}\,\sigma$ by the span of the $xu\otimes w+u\otimes xw$. The
automorphism of $\mathrm{gr}\,\pi\otimes\mathrm{gr}\,\sigma$ which is $(-1)^j$ on
$\mathrm{gr}\,\pi\otimes\mathrm{gr}_j\sigma$ is $L$-equivariant, preserves the total degree, and carries this
span to the span of the $xu\otimes w-u\otimes xw$; the quotient by the latter is
$\mathrm{gr}\,\pi\otimes_{S(\lies_{H'})}\mathrm{gr}\,\sigma$.
\end{proof}

Let $V$ satisfy (R1) of section~\ref{mult:sec:hypothesesA}, with the filtration
$(\mathrm{Fil}_r\otimes\chi_V)_r$ of $V$. It satisfies (F1)--(F3): it is $K$-stable, and for $X\in\lies$
and $v\in\mathrm{Fil}_{r-1}$, $X(v\otimes1)=Xv\otimes1+d\chi_V(X)\,v\otimes1$ lies in
$\mathrm{Fil}_r\otimes\chi_V$. Its term of degree $0$ is $B$, and its graded module is the module
$\mathrm{gr}\,V$ of (R1). Lemma \ref{mult:lem:graded} applies with $\tau=B$, and $d_r(\varepsilon)$ is the left
hand side of the inequality (G7) of section~\ref{mult:sec:axiomsG}. In the shape (b) the filtration of
(R1) is the product filtration, and Lemma \ref{mult:lem:productfiltration} identifies
$\mathrm{gr}\,V/(\lieh\cap\lies)\mathrm{gr}\,V$ with a $\Tor_0$; this is the sign rule used for (R3) in
section~\ref{mult:sec:hypothesesA}.

\subsection{The Hodge filtration on a closed orbit}\label{mult:sec:hodge}

Let $G_\CC$ be a connected reductive group over $\CC$, $\theta$ a holomorphic involution of $G_\CC$, and
$G\subseteq G_\CC$ a real form of Harish-Chandra class, stable under $\theta$, on which $\theta$ is a Cartan
involution. Let $K=G^\theta$, let $K_\CC$ be its complexification in $G_\CC$ with identity component $K^0_\CC$, and write
$\lieg=\liek\oplus\lies$. We fix a non-degenerate invariant symmetric bilinear form $\langle\cdot,\cdot\rangle$ on
$\lieg$ which is $\theta$-invariant (the Killing form on $[\lieg,\lieg]$ plus a $\theta$-invariant non-degenerate
form on the centre $\liez$); then $\liek\perp\lies$, and we identify $\lies$ with $\lies^*$. Let
$\liet\subseteq\liek$ be a Cartan subalgebra, and let $\liec=Z_\lieg(\liet)=\liet\oplus\liea$ be the corresponding
$\theta$-stable fundamental Cartan subalgebra. Let $\xi\in\liet$ be an element on which all roots of $(\lieg,\liec)$
take real values, and let $\lieq=\liel_\lieq\oplus\lieu$ be the sum of the eigenspaces of $\ad\xi$ with non-negative
eigenvalues, where $\lieu$ is the sum of those with positive eigenvalues. Then $\lieq$ is a $\theta$-stable parabolic
subalgebra with $\liec\subseteq\liel_\lieq$; we write $L_\lieq=N_G(\lieq)$ (not to be confused with $L=H\cap K$). For
$\xi$ regular, $\lieq=\lieb$ is a $\theta$-stable Borel subalgebra containing $\liec$, and $L_\lieb\cap K=Z_K(\liec)$
is the compact Levi group $C$ of section~\ref{mult:sec:rslevi}. We write $\Delta(\lieu\cap\liek)$ and
$\Delta(\lieu\cap\lies)$ for the multisets of $\liet$-weights of $\lieu\cap\liek$ and of $\lieu\cap\lies$, all of
which are non-zero because they are positive on $\xi$, and $2\rho(\lieu\cap\liek)$ and $2\rho(\lieu\cap\lies)$ for
their sums. We write $\Delta(\liel_\lieq\cap\liek)$ for the roots of $(\liel_\lieq\cap\liek,\liet)$, that is, the
roots of $\liek$ orthogonal to $\xi$. We fix a positive system $\Delta_K^+$ of $(\liek,\liet)$ containing
$\Delta(\lieu\cap\liek)$, so that $\xi$ is $\Delta_K^+$-dominant and $\Delta_K^+$ is the disjoint union of
$\Delta(\lieu\cap\liek)$ and $\Delta^+(\liel_\lieq\cap\liek)=\Delta_K^+\cap\Delta(\liel_\lieq\cap\liek)$. We denote
by $\rho_K$ the half sum of $\Delta_K^+$, and by $w_{0,K}$ the longest element of $W(\liek,\liet)$.

Let $\mathcal X_\lieq$ be the variety of parabolic subalgebras of $\lieg$ conjugate to $\lieq$ under $\Int(\lieg)$,
and let $x\in\mathcal X_\lieq$ be the point $\lieq$. Denote its stabilizer in $K_\CC$ by $P_K=N_{K_\CC}(\lieq)$, and
put $Q_\lieq=K_\CC\cdot x\cong K_\CC/P_K$ and $Q^0_\lieq=K^0_\CC\cdot x$. The Lie algebra of $P_K$ is the normalizer
$\liek\cap\lieq$ of $\lieq$ in $\liek$, a parabolic subalgebra of $\liek$. Since parabolic subgroups are their own
normalizers, $P_K\cap K^0_\CC$ is the parabolic subgroup $P^0_K$ of $K^0_\CC$ with this Lie algebra. Hence
$Q^0_\lieq\cong K^0_\CC/P^0_K$ is a partial flag variety of $K^0_\CC$, and $Q_\lieq$, as the finite union of its
translates, is a smooth closed subvariety of $\mathcal X_\lieq$. We also have $P_K\cap K=L_\lieq\cap K$. Let
$K_1\subseteq K$ be the stabilizer of $Q^0_\lieq$; it contains $K^0$, and $K$ permutes the components of
$Q_\lieq$ transitively, with stabilizer $K_1$. For $\lieq=\lieb$, $\mathcal X_\lieb=\mathcal X_\lieg$ is the flag
variety, and $Q_\lieb$ is the closed $K_\CC$-orbit $\mathcal X_Q$ to which we apply section~\ref{mult:sec:hypothesesA}. As $\lieq$ is
$\theta$-stable, $\liek+\lieq=\liek\oplus(\lies\cap\lieq)$, so that
$$
T_xQ_\lieq=\liek/(\liek\cap\lieq),\qquad N_\lieq:=N_{Q_\lieq/\mathcal X_\lieq},\quad N_{\lieq,x}=\lies/(\lies\cap\lieq),
\qquad c:=\mathrm{codim}\,Q_\lieq=\dim(\lieu\cap\lies).
$$
With respect to $\langle\cdot,\cdot\rangle$, we have $\lieq^\perp=\lieu$, and hence
$(\liek+\lieq_y)^\perp=\lies\cap\lieu_y$ for $y\in Q_\lieq$, where $\lieq_y$ is the parabolic subalgebra $y$ with
nilpotent radical $\lieu_y$. The conormal bundle $\mathcal Y_\lieq=T^*_{Q_\lieq}\mathcal X_\lieq$ is therefore the
subbundle of $Q_\lieq\times\lies$ with fibres $\lies\cap\lieu_y$. For the projection $\pr:\mathcal Y_\lieq\to Q_\lieq$
we have $\pr_*\OO_{\mathcal Y_\lieq}=S(N_\lieq)$, and for a $K_\CC$-equivariant line bundle $\Ll$ on $Q_\lieq$ the
space
$$
\Gamma(\mathcal Y_\lieq,\pr^*\Ll)\;=\;\bigoplus_{r\geq0}\Gamma(Q_\lieq,\Ll\otimes S^rN_\lieq)
$$
is a graded $(S(\lies),K_\CC)$-module on which $S(\lies)$ acts through $\mathcal Y_\lieq\to\lies$, i.\,e.\ through
$\lies\otimes\OO_{Q_\lieq}\to N_\lieq$.

For a character $\kappa$ of $P_K$, trivial on its unipotent radical, we write $\Ll_\nu$ for the
$K_\CC$-equivariant line bundle $K_\CC\times^{P_K}\CC_\kappa$, where $-\nu$ is the differential of $\kappa$ on
$\liet$; so the fibre of $\Ll_\nu$ at $x$ has the literal weight $-\nu$, and $\nu$ is orthogonal to
$\Delta(\liel_\lieq\cap\liek)$. The bundle $\Ll_\nu$ depends on $\kappa$, not only on $\nu$, when $K$ is
disconnected; we keep $\kappa$ in the notation only where it matters. By the Borel--Weil theorem for
$K^0_\CC/P^0_K$ \cite[II.2.6, II.4.6, II.5.6]{jantzen2003}, $\Gamma(Q^0_\lieq,\Ll_\nu)\neq0$ if and only if
$\nu$ is $\Delta_K^+$-dominant, and then it is the irreducible $K^0$-module $V_{-w_{0,K}\nu}$ of highest
weight $-w_{0,K}\nu$. By \cite[II.4.4 and the remark following its proof]{jantzen2003}, $\Ll_\nu$ is ample
on $Q^0_\lieq$ if and only if $\langle\nu,\alpha^\vee\rangle>0$ for every simple root $\alpha$ of $\Delta_K^+$ not in
$\Delta(\liel_\lieq\cap\liek)$. The tangent bundle and the normal bundle are
$K_\CC\times^{P_K}(\liek/(\liek\cap\lieq))$ and $K_\CC\times^{P_K}(\lies/(\lies\cap\lieq))$, with $\liet$-weights
$-\Delta(\lieu\cap\liek)$ and $-\Delta(\lieu\cap\lies)$ on the fibres at $x$; hence
\begin{equation}
\omega_{Q_\lieq}=\Ll_{-2\rho(\lieu\cap\liek)},\qquad\det N_\lieq=\Ll_{2\rho(\lieu\cap\lies)},
\label{mult:eq:canonicalbundles}
\end{equation}
with the characters $\det$ of the coadjoint, resp.\ the adjoint, action of $P_K$ on these fibres. The
weight $2\rho(\lieu\cap\liek)$ is orthogonal to $\Delta(\liel_\lieq\cap\liek)$, the Weyl group of
$\liel_\lieq\cap\liek$ permuting $\Delta(\lieu\cap\liek)$.

The data consist of an $\Int(\lieg)$-homogeneous twisted sheaf of differential operators $\D$ on $\mathcal X_\lieq$,
with structure map $\Psi:U(\lieg)\to\Gamma(\mathcal X_\lieq,\D)$ and $K_\CC$-action given by $K_\CC\to\Int(\lieg)$,
together with an irreducible $K_\CC$-homogeneous $\D|_{Q_\lieq}$-connection $\Mm$ of rank one on $Q_\lieq$. The
underlying line bundle of $\Mm$ is $\Ll_\lambda=K_\CC\times^{P_K}\CC_{\kappa_\lambda}$ for a character $\kappa_\lambda$
of $P_K$ and a weight $\lambda$ of $\liet$ orthogonal to $\Delta(\liel_\lieq\cap\liek)$, and the fibre of $\Mm$ at $x$
has the literal weight $-\lambda$ on $\liet$. (For $\lieq=\lieb$, every irreducible $K_\CC$-homogeneous connection on
$Q_\lieb$ has rank one because the quotient of $P_K$ by its unipotent radical is abelian; for $\lieq\neq\lieb$, rank
one is an assumption.) Let $i:Q_\lieq\to\mathcal X_\lieq$ be the inclusion, put $\mathcal N=i_*\Mm$, and let
$\mathcal J\subseteq\OO_{\mathcal X_\lieq}$ be the ideal of $Q_\lieq$. Let $F_\bullet\D$ be the filtration of $\D$ by
order and $\sigma_k:F_k\D\to S^kT_{\mathcal X_\lieq}$ the principal symbol, so that
$\mathrm{gr}\,\D=\varpi_*\OO_{T^*\mathcal X_\lieq}$ for the projection
$\varpi:T^*\mathcal X_\lieq\to\mathcal X_\lieq$. Put
$$
\mathcal N^{\mathcal J}=\{t\in\mathcal N:\mathcal Jt=0\},\qquad F_{c+k}\mathcal N=F_k\D\cdot\mathcal N^{\mathcal J}\quad(k\geq0),
\qquad F_p\mathcal N=0\quad(p<c),
$$
and
$$
\pi=\Gamma(\mathcal X_\lieq,\mathcal N),\qquad F^H_p\pi=\Gamma(\mathcal X_\lieq,F_p\mathcal N),\qquad
\mu_K=\lambda+2\rho(\lieu\cap\lies),\qquad\Ll_{\mu_K}=\Ll_\lambda\otimes\det N_\lieq.
$$
For $\lieq=\lieb$ this is the Hodge filtration of $\pi$ in the sense of Davis and Vilonen
\cite{davisvilonenunitary}: the Hodge filtration of $\Mm$ is concentrated in one degree, and the Hodge
filtration of its direct image under a closed immersion is $F_\bullet\mathcal N$ \cite[\S5]{davisvilonen}. We
use only the definition. We consider the conditions
\begin{itemize}
\item[(K-amp)] $\langle\lambda+2\rho(\lieu\cap\liek),\alpha^\vee\rangle>0$ for every $\alpha\in\Delta(\lieu\cap\liek)$;
\item[(Out)] for every $k\in K\smallsetminus K_1$ the $K^0$-modules $\Gamma(Q^0_\lieq,\Ll_{\mu_K})$ and
$\Gamma(k\cdot Q^0_\lieq,\Ll_{\mu_K})$ are not isomorphic.
\end{itemize}
By the criterion above, (K-amp) holds if and only if $\Ll_{\lambda+2\rho(\lieu\cap\liek)}$ is ample on
$Q^0_\lieq$; it suffices to require it for the simple roots of $\Delta_K^+$ in $\Delta(\lieu\cap\liek)$, as
$\lambda+2\rho(\lieu\cap\liek)$ is orthogonal to $\Delta(\liel_\lieq\cap\liek)$. The $K^0$-module
$\Gamma(k\cdot Q^0_\lieq,\Ll_{\mu_K})$ is the conjugate of $\Gamma(Q^0_\lieq,\Ll_{\mu_K})$ by $k$; (Out) is void if
$K=K_1$, in particular if $K$ is connected.

The following theorem is proved in \cite[section~\xnum{ind:sec:hodge}{3.1}]{indfunct}.

\begin{theorem}[{\cite[Theorem~\xnum{ind:thm:hodge}{3.1}]{indfunct}}]\label{mult:thm:hodge}
Let the data be as above.
\begin{itemize}
\item[(i)] $F^H_\bullet\pi$ is an exhaustive $K_\CC$-stable filtration of $\pi$, with
$\lieg F^H_p\pi\subseteq F^H_{p+1}\pi$ and $\liek F^H_p\pi\subseteq F^H_p\pi$; $F^H_p\pi=0$ for $p<c$, and
$F^H_c\pi=\Gamma(Q_\lieq,\Ll_{\mu_K})$. As a $K$-module, $F^H_c\pi$ is induced from the $K_1$-module
$\Gamma(Q^0_\lieq,\Ll_{\mu_K})$. Moreover $\mathrm{gr}_{c+\bullet}\mathcal N\cong(\varpi|_{\mathcal Y_\lieq})_*\pr^*\Ll_{\mu_K}$
as graded modules over $\mathrm{gr}\,\D$.
\item[(ii)] Under \textup{(K-amp)}, $\mathrm{gr}^H_p\pi=\Gamma(\mathcal X_\lieq,\mathrm{gr}_p\mathcal N)$, and there is
an isomorphism of graded $(S(\lies),K_\CC)$-modules
$$
\mathrm{gr}^H_{c+\bullet}\pi\;\cong\;\Gamma(\mathcal Y_\lieq,\pr^*\Ll_{\mu_K})\;=\;\bigoplus_{r\geq0}\Gamma(Q_\lieq,\Ll_{\mu_K}\otimes S^rN_\lieq),
$$
$S(\lies)$ acting on the left by principal symbols.
\item[(iii)] Under \textup{(K-amp)}, $H^i(Q_\lieq,\Ll_{\mu_K}\otimes S^rN_\lieq)=0$ for all $i>0$ and $r\geq0$; hence
$H^i(\mathcal X_\lieq,F_p\mathcal N)=0$ and $H^i(\mathcal X_\lieq,\mathcal N)=0$ for all $i>0$ and all $p$.
\item[(iv)] If $\mu_K$ is $\Delta_K^+$-dominant, $\Gamma(Q^0_\lieq,\Ll_{\mu_K})$ is the irreducible $K^0$-module
$V_{-w_{0,K}\mu_K}$; otherwise $F^H_c\pi=0$. If $\mu_K$ is $\Delta_K^+$-dominant and \textup{(Out)} holds,
$F^H_c\pi$ is an irreducible $K$-module.
\end{itemize}
\end{theorem}

We say that $\lambda$ is {\em admissible} if it is the restriction to $\liet$ of the differential, denoted
$\lambda$ on $\liec\cap[\lieg,\lieg]$, of a one-dimensional unitary representation of $L_\lieq$, with $\langle\lambda,\alpha\rangle\geq0$ for
every root $\alpha$ of $\liec$ in $\lieu$ \cite[(5.1)]{voganzuckerman1984}, and $\lambda|_{\liea\cap[\lieg,\lieg]}=0$.
The group $L_\lieq$ need not be connected, whereas the group $L$ of \cite{voganzuckerman1984} is connected;
unitarity on all of $L_\lieq$ is a stronger condition, which suffices for what follows. Every $\liet$-weight of $\lieu\cap\liek$ is the restriction of a root of $\liec$ in $\lieu$, so an admissible
$\lambda$ is dominant for $\Delta(\lieu\cap\liek)$. By
\cite[Lemmas~\xnum{ind:lem:kampsimple}{3.2} and~\xnum{ind:lem:rhonkdominant}{3.3}]{indfunct}, (K-amp) holds and
$\mu_K=\lambda+2\rho(\lieu\cap\lies)$ is $\Delta_K^+$-dominant, so that Theorem \ref{mult:thm:hodge}\,(i)--(iv)
applies with $F^H_c\pi\neq0$. In particular it applies to every $\lieq$ and every $\lambda$ for which
$A_\lieq(\lambda)$ has non-zero cohomology with coefficients \cite[Theorems 5.5, 5.6]{voganzuckerman1984}.

\subsection{The geometric realization}\label{mult:sec:geometricrealization}

We recall from \cite[section~\xnum{ind:sec:geometricrealization}{3.2}]{indfunct} that for an integral twist the modules $\pi$ of section~\ref{mult:sec:hodge}
are irreducible and that their components are the modules $A_\lieq(\lambda)$. From the theory of $\D$-modules, the proof there uses the equivalence of Beilinson and Bernstein for integral regular
antidominant twists and Kashiwara's equivalence, in the form of
\cite[Corollary 11.2.6\,(ii), Theorem 1.6.1]{hottatakeuchitanisaki}. From representation theory, it uses the
characterization of $A_\lieq(\lambda)$ in \cite[Theorem 5.3]{voganzuckerman1984}, applied to $\lieg'=[\lieg,\lieg]$.

Let $\mathcal X$ be the flag variety, $p:\mathcal X\to\mathcal X_\lieq$ the map sending a Borel subalgebra to the
unique conjugate of $\lieq$ containing it, $\lieb\subseteq\lieq$ a Borel subalgebra containing $\liec$,
$\Delta^+$ the set of roots of $\liec$ in $\lieb$, so that $\Delta(\lieu)\subseteq\Delta^+$, and $\rho$ the half sum of
$\Delta^+$. The centre $\liez=(\liez\cap\liet)\oplus(\liez\cap\liea)$ of $\lieg$ acts on $\mathcal X_\lieq$ by zero
vector fields, so that $\Psi(\liez)\subseteq\Gamma(\mathcal X_\lieq,\OO_{\mathcal X_\lieq})=\CC$, and $\Psi|_\liez\in\liez^*$ is part
of the datum. On $\liez\cap\liet$ it is determined by $\Mm$: the derivative of the action of $K_\CC$ on $\Mm$ is the
action of $\Psi(\liek)$, and $\liez\cap\liet$ fixes every point of $Q_\lieq$ and acts on the fibre at $x$ by $-\lambda$, so
that $\Psi|_{\liez\cap\liet}=-\lambda|_{\liez\cap\liet}$. On $\liez\cap\liea$ it is not determined by $\Mm$. We extend
$\lambda$ to $\liec$ by $\lambda|_{\liea\cap\lieg'}=0$ and $\lambda|_{\liea\cap\liez}=\Psi|_{\liea\cap\liez}$, and say that $\lambda$ is {\em integral} if
$\langle\lambda,\alpha^\vee\rangle\in\ZZ$ for every root $\alpha$ of $(\lieg,\liec)$. By the vanishing part of
\cite[Theorem 5.5]{voganzuckerman1984}, applied to $\lieg'$, this holds whenever $A_\lieq(\lambda)$ has non-zero cohomology
with coefficients in an irreducible finite-dimensional representation $F$: on $\liec\cap\lieg'$, $-\lambda$ is then the
lowest weight of $F$ with respect to a positive system containing $\Delta(\lieu)$, hence a weight of $F$.

Let $\tilde w\in N_{K^0}(\liet)$ represent $w_{0,K}$, let $\lieq'$ be the $\theta$-stable parabolic subalgebra defined
by $-w_{0,K}\xi$, with nilpotent radical $\lieu'=\Ad(\tilde w)\overline\lieu$, and let $\lambda'$ be the weight with
$\lambda'|_\liet=-w_{0,K}\lambda$ and $\lambda'|_\liea=\lambda|_\liea$. Since $w_{0,K}$ fixes $\liez\cap\liet$
pointwise, $\lambda'|_\liez=\Psi|_\liez$, and $A_{\lieq'}(\lambda')$ denotes the module of \cite{voganzuckerman1984}
for $\lieg'$ on which $\liez$ acts by $\lambda'|_\liez$. Here $\rho'$ is the half sum of the positive roots for a
positive system containing the roots in $\lieu'$, and $\mu_K'=-w_{0,K}\mu_K=\lambda'|_\liet+2\rho(\lieu'\cap\lies)$,
as $\Delta(\lieu'\cap\lies)=-w_{0,K}\Delta(\lieu\cap\lies)$. If $-w_{0,K}=1$ on $\liet$, then
$(\lieq',\lambda')=(\lieq,\lambda)$. The map $(\lieq,\lambda)\mapsto(\lieq',\lambda')$ is a bijection of the set of
pairs $(\lieq,\lambda)$ onto itself, where $\lieq$ is a $\theta$-stable parabolic subalgebra containing $\liec$ with
$\Delta(\lieu\cap\liek)\subseteq\Delta_K^+$ and $\lambda$ is admissible; the map preserves integrality.

Let $\lambda$ be admissible and integral. Then $-\lambda$ is an integral character of $\liel_\lieq\cap\lieg'$, and we
write $\Ll_\lieq(-\lambda)$ for the $G'_\CC$-equivariant line bundle on $\mathcal X_\lieq$ with
$p^*\Ll_\lieq(-\lambda)=\Ll(-\lambda)$, where $G'_\CC$ is the simply connected group with Lie algebra $\lieg'$ and
$\Ll(-\lambda)$ is the line bundle of \cite[(11.2.1)]{hottatakeuchitanisaki} on $\mathcal X$. From now on
$\D=\D_{\mathcal X_\lieq}^{\Ll_\lieq(-\lambda)}$ is the sheaf of differential operators on $\Ll_\lieq(-\lambda)$, and its
pull-back to $\mathcal X$ is $\D'=\D_{\mathcal X}^{\Ll(-\lambda)}$. Put
$$
\lambda_0=-(\lambda+\rho)|_{\liec\cap\lieg'},\qquad\mathcal N^0=i_*(\Mm|_{Q^0_\lieq}),\qquad\pi^0=\Gamma(\mathcal X_\lieq,\mathcal N^0).
$$
In the normalization of the Harish-Chandra isomorphism of \cite[(2.9)]{voganzuckerman1984} the character
$\chi_{\lambda_0}$ of the centre of $U(\lieg')$ is $\chi_{\lambda'+\rho'}$, as $\lambda'+\rho'=-w_{0,K}(\lambda+\rho)$ on
$\liec\cap\lieg'$, $w_{0,K}$ being regarded as an element of $W(\lieg,\liec)$.

\begin{theorem}[{\cite[Theorem~\xnum{ind:thm:realization}{3.4}]{indfunct}}]\label{mult:thm:realization}
Let $\lambda$ be admissible and integral.
\begin{itemize}
\item[(i)] $H^i(\mathcal X_\lieq,\mathcal N)=0$ for $i>0$.
\item[(ii)] For every $k\in K$, $k\cdot\pi^0=\Gamma(\mathcal X_\lieq,i_*(\Mm|_{k\cdot Q^0_\lieq}))$ is a non-zero
irreducible $\lieg$-module, on which the centre of $U(\lieg')$ acts by the character $\chi_{\lambda_0}$ of
\cite[(9.4.9)]{hottatakeuchitanisaki} and $\liez$ by scalars, and $\End_\lieg(k\cdot\pi^0)=\CC$. For $k\notin K_1$ the
$\lieg$-modules $\pi^0$ and $k\cdot\pi^0$ are not isomorphic.
\item[(iii)] $\pi^0$ is a $(\lieg,K_1)$-submodule of $\pi$, $\pi=\bigoplus_{k\in K/K_1}k\cdot\pi^0$, the natural map
$\ind_{K_1}^K\pi^0\to\pi$ is an isomorphism, and $\pi$ is an irreducible $(\lieg,K)$-module.
\item[(iv)] As $(\lieg,K^0)$-modules, $\pi^0\cong A_{\lieq'}(\lambda')$.
\end{itemize}
\end{theorem}

The condition (Out) is not needed here. It is needed for the irreducibility of the $K$-module $F^H_c\pi$ in
Theorem \ref{mult:thm:hodge}\,(iv).

By condition (c) in the proof of \cite[Theorem~\xnum{ind:thm:realization}{3.4}\,(iv)]{indfunct}, the $K^0$-types of
$\mathrm{gr}^H_{c+r}\pi^0$ have highest weights $\mu_K'+\sum_\beta n_\beta\beta$ with
$\beta\in\Delta(\lieu'\cap\lies)$, $n_\beta\in\NN$ and $\sum_\beta n_\beta=r$, where $\mu_K'=-w_{0,K}\mu_K$. For
$r\geq1$, such a $K^0$-type has a strictly larger pairing with $-w_{0,K}\xi$ than $\mu_K'$ does, so the $K^0$-type
$\mu_K'$ occurs in $\pi^0$ exactly once, namely in $F^H_c\pi^0$. As $(\lieq,\lambda)\mapsto(\lieq',\lambda')$ is a
bijection, every $A_\lieq(\lambda)$ with $\lambda$ admissible and integral arises as a module $\pi^0$ for suitably
chosen data of the closed orbit.

For $K$ disconnected, Theorem \ref{mult:thm:realization} identifies only the $(\lieg,K^0)$-module $\pi^0$. We
compare $\pi$ with the irreducible $(\lieg,K)$-modules containing $\pi^0$.

\begin{lemma}[{\cite[Lemma~\xnum{ind:lem:quotients}{3.8}]{indfunct}}]\label{mult:lem:quotients}
Let $\lambda$ be admissible and integral.
\begin{itemize}
\item[(i)] Every irreducible $(\lieg,K_1)$-module $V$ with $\Hom_{\lieg,K^0}(\pi^0,V)\neq0$ is isomorphic to
$\pi^0\otimes W$ for an irreducible representation $W$ of $K_1/K^0$.
\item[(ii)] Every irreducible $(\lieg,K)$-module $A$ whose restriction to $(\lieg,K^0)$ contains $\pi^0$ is
isomorphic to $\ind_{K_1}^K(\pi^0\otimes W)$ for such a $W$, and these induced modules are irreducible.
\end{itemize}
\end{lemma}

If $K_1=K^0$, then $W=\CC$ and $A\cong\ind_{K^0}^K\pi^0\cong\pi$ by Theorem \ref{mult:thm:realization}\,(iii).

\begin{proposition}[{\cite[Proposition~\xnum{ind:prop:cohomologicalrealization}{3.9}]{indfunct}}]\label{mult:prop:cohomologicalrealization}
Let $A$ be an irreducible unitary $(\lieg,K)$-module with $H^*(\lieg,K;A\otimes F)\neq0$ for a
finite-dimensional representation $F$ of $G$. Then there are a $\theta$-stable parabolic subalgebra $\lieq$ as in
section~\ref{mult:sec:hodge} and an admissible integral $\lambda$ such that $A\cong\ind_{K_1}^K(\pi^0\otimes W)$ for an
irreducible representation $W$ of $K_1/K^0$, and $A\cong\pi$ if $K_1=K^0$.
\end{proposition}

\begin{corollary}[{cf.\ \cite[Corollary~\xnum{ind:cor:R1R2}{3.10}]{indfunct}}]\label{mult:cor:R1R2}
Let $G=\GL_m(F_v)$, $F_v\in\{\RR,\CC\}$, and let $V$ be an irreducible cohomological essentially tempered
$(\lieg,K)$-module. Then there are a $\theta$-stable Borel subalgebra $\lieb\supseteq\liec$, an admissible
integral $\lambda$, and a character $\chi_V$ of $G$ such that $V\otimes\chi_V^{-1}\cong\pi=\Gamma(\mathcal
X_\lieg,i_*\Mm)$ for the data of section~\ref{mult:sec:hodge} with $\lieq=\lieb$. The condition \textup{(Out)} holds,
$F^H_c\pi$ is an irreducible $K$-type of multiplicity one in $\pi$, and with
$\mathrm{Fil}_r=F^H_{c+r}\pi$, $B=F^H_c\pi\otimes\chi_V$ and $\Ll=\Ll_{\mu_K}$ the hypotheses \textup{(R1)} and
\textup{(R2)} of section~\ref{mult:sec:hypothesesA} hold for $V$.
\end{corollary}

\begin{proof}
There is a character $\nu$ of $G$ such that $A:=V\otimes\nu^{-1}$ is unitary with non-zero cohomology, and $A$ is
cohomologically induced from a $\theta$-stable Borel subalgebra containing a fundamental Cartan subalgebra
\cite[Theorem 5.6, Proposition 6.3\,(c)]{voganzuckerman1984}. In Proposition \ref{mult:prop:cohomologicalrealization}
we may therefore take $\lieq_1=\lieb_1$ to be a Borel subalgebra: by Theorem 6.16 there (cf.\ Proposition 6.3\,(c)
and the remark following Theorem 2.5 there), temperedness of $A$ forces $[\liel_1,\liel_1]\subseteq\liek$, which for
$\liegl_m$ means that $\liel_1$ is a Cartan subalgebra; hence $\lieq=\lieb$ is a Borel subalgebra as well. If $F_v=\CC$, $K=\U(m)$ is connected,
$K_1=K=K^0$, (Out) is void, and $A\cong\pi$; we put $\chi_V=\nu$. Let $F_v=\RR$,
$K=\Oo(m)$. In coordinates $e_1,\dots,e_l$ of $\liet$, numbered and signed so that $\xi_1>\cdots>\xi_l>0$ (no root
vanishes on $\xi$), the multiset $\Delta(\lieu\cap\lies)$ consists of the $2e_i$ and the $e_i\pm e_j$, $i<j$, and of the $e_i$ if
$m$ is odd, each once: the weights of $\liet$ on $\CC^m$ are the $\pm e_j$, and $0$ if $m$ is odd, each once, those on
$\lies\cong\mathrm{Sym}^2\CC^m$ are therefore the $\pm2e_i$, the $\pm e_i\pm e_j$, $i<j$, and the $\pm e_i$ if $m$ is odd, each once,
and $0$, and $\lieu\cap\lies$ is the sum of the eigenspaces of $\ad\xi$ on $\lies$ with positive eigenvalue. If $m$ is odd, $-{\bf 1}_m\in L_\lieb\cap K$ lies
in $K_1$ and meets $\Oo(m)\smallsetminus\SO(m)$, so that $K_1=K$, (Out) is void, and $A\cong\pi^0\otimes W=\pi\otimes W$
with $W$ trivial or the restriction of $\sgn\circ\det$, by Proposition \ref{mult:prop:cohomologicalrealization}; we put
$\chi_V=\nu$, resp.\ $\chi_V=\nu\cdot(\sgn\circ\det)$. If $m=2l$ is even, $Q_\lieb$ has two components, interchanged by $\Oo(m)\smallsetminus\SO(m)$, and $K_1=\SO(m)=K^0$;
so $A\cong\pi$ by Proposition \ref{mult:prop:cohomologicalrealization}, and we put $\chi_V=\nu$. In $2\rho(\lieu\cap\lies)$, the coefficient of $e_l$ is $2$, since the contributions of $e_i+e_l$ and $e_i-e_l$ for
$i<l$ cancel. The coefficient $\lambda_l$ of $\lambda$ is non-negative because $2e_l$ is an imaginary root of $\liec$
in $\lieb$. Hence the last coordinate of $\mu_K$ is positive, so $\mu_K$ is not fixed by the outer automorphism of
$\SO(m)$, and (Out) holds. In both cases $\mu_K$ is $\Delta_K^+$-dominant, and $F^H_c\pi$ is an irreducible
$K$-module by Theorem \ref{mult:thm:hodge}\,(iv). It has multiplicity one in $\pi$ by the paragraph following
Theorem \ref{mult:thm:realization}, and for $m$ even also in $\pi=\pi^0\oplus k\pi^0$. Indeed, the conjugate of
$\mu_K'$ under $k$ changes the sign of the last coordinate, which is non-zero and has the same sign as that of
$-w_{0,K}\xi$ because the last coordinates of $\mu_K$ and $\xi$ are both positive. It therefore has a strictly
smaller pairing with $-w_{0,K}\xi$ than $\mu_K'$ does, whereas every $K^0$-type of $\pi^0$ has a pairing at least as
large; hence $\mu_K'$ does not occur in $k\pi^0$. We call $F^H_c\pi$ the bottom layer of $\pi$; its identification
with the $K$-type of the bottom layer in the sense of Knapp and Vogan is postponed to
\cite[Lemma~\xnum{ind:lem:bottomgeo}{6.13}]{indfunct}. By Theorem \ref{mult:thm:hodge}\,(i), the filtration
$\mathrm{Fil}_r=F^H_{c+r}\pi$ of $V\otimes\chi_V^{-1}\cong\pi$ is exhaustive and $K$-stable, with
$\lies\,\mathrm{Fil}_{r-1}\subseteq\mathrm{Fil}_r$ and $\mathrm{Fil}_0=B\otimes\chi_V^{-1}$. By (ii), its graded
module is $\Gamma(\mathcal Y_\lieb,\pr^*\Ll_{\mu_K})$ as a graded $(S(\lies),K)$-module; since $\mathcal Y_\lieb$ is
the conormal bundle $\mathcal Y$ of section~\ref{mult:sec:hypothesesA}, this gives (R1). Finally, (iii) gives (R2).
\end{proof}

For the Rankin--Selberg datum, where $V=\pi\otimes\sigma$ with $\pi$ and $\sigma$ as in Corollary \ref{mult:cor:R1R2}
for $\GL_{n+1}(F_v)$ and $\GL_n(F_v)$, the product filtration gives (R1) and (R2) for $V$, with
$\chi_V=\chi_\pi\otimes\chi_\sigma$ and $B$ the tensor product of the minimal $K$-types. This follows from the
K\"unneth formula for $\Gamma$ and $H^i$ on $\mathcal X_{Q'}\times\mathcal X_{Q''}$ together with
$S^r(N'\boxplus N'')=\bigoplus S^iN'\boxtimes S^jN''$. Hypothesis (R3) holds by the sign rule of
section~\ref{mult:sec:hypothesesA} (Lemma \ref{mult:lem:productfiltration}). The same holds for finitely many places.

\section{Localization along orbits}\label{mult:sec:localization}

The algebraic half of Theorem A (section~\ref{mult:sec:theoremA}) bounds the invariants of the zeroth Koszul homology
of the graded module attached to $V$ by those of a complex of vector bundles on the realization
variety $\mathcal X$, and shows that only the open orbit of a reductive group $G_0$ on $\mathcal X$
contributes. In this section we prove the localization statement, for an arbitrary smooth
$G_0$-variety with finitely many orbits, and formulate the geometric hypotheses (G1)--(G7) of
Theorem A. Section~\ref{mult:sec:hypothesesA} collects all hypotheses of Theorem A. Nothing in this
section depends on a specific pair.

The localization theorem treats every homological degree at once, uses no bound on the excess,
no resolution and no spectral sequence in the homological degree, and its local hypothesis at a
non-open orbit is a positivity condition on a torus of the stabilizer alone (Definition
\ref{mult:def:lp}).

\subsection{Localization}\label{mult:sec:localizationtheorem}

Throughout, varieties are over $\CC$ and $G_0$ is a reductive linear algebraic group, not
necessarily connected. By a $G_0$-module we mean a rational one; such modules are semisimple, so
$(-)^{G_0}$ is exact on them. For a torus $T$, weights of functions are taken with respect to the
action $(t\cdot f)(x)=f(t^{-1}x)$, so that a linear function has the weight of the corresponding
dual vector. For a bounded complex $V^\bullet$ of rational modules of a linear algebraic group $S$ we
write $\mathbb H^n(S,V^\bullet)$ for its rational hypercohomology.
\begin{itemize}
\item[(S1$'$)] $\mathcal X$ is a smooth irreducible $G_0$-variety with finitely many orbits, $O$
is the open orbit, $y_0\in O$, and $S_0=\mathrm{Stab}_{G_0}(y_0)$.
\item[(S1)] As (S1$'$), and $S_0$ is finite.
\item[(S2)] For each $d\geq0$, $\mathcal K_d$ is a bounded complex of $G_0$-equivariant locally
free coherent sheaves on $\mathcal X$ with $G_0$-equivariant differentials.
\end{itemize}
For an orbit $\mathcal C$ put $k_{\mathcal C}=\mathrm{codim}_{\mathcal X}\mathcal C$. For
$y\in \mathcal C$ let $S_{\mathcal C}=\mathrm{Stab}_{G_0}(y)$ and let
$S_{\mathcal C}^0=M_{\mathcal C}\ltimes U_{\mathcal C}$ be a Levi decomposition \cite{mostow1956};
every torus of $S_{\mathcal C}^0$ lies in a Levi factor, so for a given torus $T_{\mathcal C}$ we
choose $M_{\mathcal C}\supseteq T_{\mathcal C}$. Put $\lieu_{\mathcal C}=\Lie U_{\mathcal C}$. Let
$Z^k$ be the union of the orbits of codimension $\geq k$ and $U_k=\mathcal X\smallsetminus Z^{k+1}$.
Since the boundary of an orbit is a union of orbits of smaller dimension, each $Z^k$ is closed,
with $Z^0=\mathcal X$, $Z^1=\mathcal X\smallsetminus O$ and $Z^{\dim\mathcal X+1}=\emptyset$, and
the orbits of codimension $k$ are closed in $U_k$ and pairwise disjoint. At a non-open orbit $\mathcal C$ we consider:
\begin{itemize}
\item[(Sl$_{\mathcal C}$)] there are $y\in \mathcal C$, a torus $T_{\mathcal C}\subseteq S_{\mathcal C}^0$, a cocharacter
$\varphi\in X_*(T_{\mathcal C})$ and a $T_{\mathcal C}$-stable smooth affine locally closed subvariety $\Sigma\ni y$ of
$\mathcal X$ with $T_y\mathcal X=T_y\mathcal C\oplus T_y\Sigma$ and $\lim_{z\to\infty}\varphi(z)s=y$ for
every $s\in\Sigma$;
\item[(LV$_{\mathcal C}$)] for all $a\geq0$, $p\in\ZZ$ and $d\geq0$ the $T_{\mathcal C}$-weight $0$ does not occur in
$\Lambda^a\lieu_{\mathcal C}^*\otimes\mathbb H^p_y(\Sigma,\mathcal K_d|_\Sigma)$, where
$\mathbb H^p_y$ is the local hypercohomology at the closed point $y$.
\end{itemize}

We record three standard facts.

\begin{lemma}\label{mult:lem:equivlocal}
Let $G$ be a linear algebraic group acting on a separated scheme $\mathcal X$ of finite type over
$\CC$, $Z\subseteq\mathcal X$ a closed $G$-stable subset and $\mathcal F$ a bounded complex of
$G$-equivariant quasi-coherent sheaves. Then the sheaves $\mathcal H^p_Z(\mathcal F)$ are
$G$-equivariant quasi-coherent sheaves, the groups $\mathbb H^n_Z(\mathcal X,\mathcal F)$ and
$H^r(\mathcal X,\mathcal H^p_Z(\mathcal F))$ are rational $G$-modules, and the long exact sequences
of excision and the local-to-global spectral sequence
$H^r(\mathcal X,\mathcal H^p_Z(\mathcal F))\Rightarrow\mathbb H^{r+p}_Z(\mathcal X,\mathcal F)$ are
$G$-equivariant.
\end{lemma}

\begin{proof}
Let $a,\pr:G\times\mathcal X\to\mathcal X$ be the action and the projection, and
$\phi:a^*\mathcal F\cong\pr^*\mathcal F$ the equivariant structure, which satisfies the cocycle
condition on $G\times G\times\mathcal X$. Both maps are flat, since $a$ is the composite of $\pr$ with the automorphism
$(g,x)\mapsto(g,gx)$. We have $a^{-1}(Z)=\pr^{-1}(Z)=G\times Z$. Local cohomology sheaves commute with
flat pull-back, so $\phi$ induces
$a^*\mathcal H^p_Z(\mathcal F)=\mathcal H^p_{G\times Z}(a^*\mathcal F)\cong
\mathcal H^p_{G\times Z}(\pr^*\mathcal F)=\pr^*\mathcal H^p_Z(\mathcal F)$, which again satisfies
the cocycle condition. Since $G$ is affine, $\pr$ is flat, and local cohomology on a noetherian
space commutes with direct sums, flat base change gives
$\mathbb H^n_{G\times Z}(G\times\mathcal X,\pr^*\mathcal F)=\CC[G]\otimes\mathbb H^n_Z(\mathcal
X,\mathcal F)$. Composing $a^*$ with $\phi$ and this identification gives a map
$\mathbb H^n_Z(\mathcal X,\mathcal F)\to\CC[G]\otimes\mathbb H^n_Z(\mathcal X,\mathcal F)$. This
map is a comodule structure by the cocycle condition (which includes the normalization at the
identity), and it specializes at $g\in G(\CC)$ to the action of $g^{-1}$ by transport of structure. The same applies to $H^r(\mathcal
X,\mathcal H^p_Z(\mathcal F))$, and all maps in question are natural for $a^*$ and $\pr^*$. Cf.\
\cite[\S\S2, 10]{kempf1978}.
\end{proof}

\begin{lemma}\label{mult:lem:homogeneousbundles}
Let $S\subseteq G_0$ be closed, $\mathcal C=G_0/S$ and $y=eS$. A $G_0$-equivariant coherent sheaf $\mathcal
E$ on $\mathcal C$ is locally free, $\mathcal E\mapsto\mathcal E(y)$ is an equivalence with the category of
finite-dimensional $S$-modules, and $H^q(\mathcal C,\mathcal E)^{G_0}\cong H^q(S,\mathcal E(y))$, rational
cohomology.
\end{lemma}

\begin{proof}
The equivalence and $H^q(G_0/S,\mathcal L(V))=R^q\mathrm{Ind}_S^{G_0}V$ are \cite[I.5.8, I.5.9,
I.5.12]{jantzen2003}. As $\mathrm{Ind}_S^{G_0}$ is right adjoint to the exact restriction it
preserves injectives, and $(\mathrm{Ind}_S^{G_0}V)^{G_0}=V^S$; the Grothendieck spectral sequence
$H^a(G_0,R^b\mathrm{Ind}_S^{G_0}V)\Rightarrow H^{a+b}(S,V)$ \cite[I.4.5]{jantzen2003} degenerates,
$G_0$ being reductive.
\end{proof}

\begin{lemma}\label{mult:lem:unipotentcoh}
Let $S$ be a linear algebraic group, $S^0=M\ltimes U$ a Levi decomposition, $T\subseteq M$ a torus,
$\lieu=\Lie U$, and $V$ a finite-dimensional $S$-module. If the $T$-weight $0$ does not occur in
$\Lambda^a\lieu^*\otimes V$, then $H^a(S,V)=0$.
\end{lemma}

\begin{proof}
Since $S/S^0$ is finite and $M$ is reductive, the Hochschild--Serre spectral sequence gives
$H^a(S,V)=H^a(S^0,V)^{S/S^0}$ and $H^a(S^0,V)=H^a(U,V)^M$, while $H^a(U,V)=H^a(\lieu,V)$ by
\cite[Theorem 5.1, p.~510]{hochschild1961}. Hence $H^a(S,V)$ is a subspace of $H^a(\lieu,V)^T$.
Since the Chevalley--Eilenberg complex is $T$-equivariant, $H^a(\lieu,V)^T$ is a subquotient of
$(\Lambda^a\lieu^*\otimes V)^T=0$.
\end{proof}

\begin{lemma}\label{mult:lem:contraction}
Assume that $\mathcal X$ is a smooth irreducible $G_0$-variety with finitely many orbits, and
\textup{(Sl$_{\mathcal C}$)} at a non-open orbit $\mathcal C$; let $k=k_{\mathcal C}$, and let $a:G_0\times\Sigma\to\mathcal X$,
$a(g,s)=gs$. Then:
\begin{itemize}
\item[(i)] every orbit meeting $\Sigma$ contains $\mathcal C$ in its closure; hence $\Sigma\subseteq U_k$,
$\Sigma\cap \mathcal C=\{y\}$, and $\Sigma$ meets no other orbit of codimension $k$;
\item[(ii)] $a$ is smooth, maps into $U_k$, and $a^{-1}(\mathcal C)=G_0\times\{y\}$ as schemes;
\item[(iii)] $G_0\Sigma$ is open and contains $\mathcal C$.
\end{itemize}
\end{lemma}

\begin{proof}
(i) For $s\in\Sigma$, $y\in\overline{\varphi(\CC^\times)s}\subseteq\overline{G_0s}$, so that
$\mathcal C\subseteq\overline{G_0s}$ and $\dim G_0s\geq\dim \mathcal C$, with equality only if $G_0s=\mathcal C$. Hence
$\Sigma\cap Z^{k+1}=\emptyset$, and $\Sigma\cap Z^k=\Sigma\cap \mathcal C$, which is closed in $\Sigma$ and
$T_{\mathcal C}$-stable. Its Zariski tangent space at $y$ lies in $T_y\Sigma\cap T_y\mathcal C=0$, so that $y$ is an
isolated point of it. A point $s\neq y$ of $\Sigma\cap \mathcal C$ is not $\varphi$-fixed, as it flows to
$y$, and $\overline{\varphi(\CC^\times)s}$ would be an irreducible curve in $\Sigma\cap \mathcal C$ through
$y$. (ii) The image of $a$ lies in $G_0\Sigma\subseteq U_k$ by (i). At $(1,y)$ the differential
$(\xi,v)\mapsto\xi_{\mathcal X}(y)+v$ has image $T_y\mathcal C+T_y\Sigma=T_y\mathcal X$, so that $a$ is smooth
at $(1,y)$. The smooth locus of $a$ is open. It is stable under $(g,s)\mapsto(hg,s)$ for $h\in G_0$, which
commutes with $a$ up to an automorphism of $\mathcal X$, and under $(g,s)\mapsto(gt^{-1},ts)$ for
$t\in T_{\mathcal C}$, which leaves $a$ unchanged. Hence it has the form $G_0\times\Sigma^\circ$
for an open $T_{\mathcal C}$-stable subset $\Sigma^\circ\ni y$. Since every point of $\Sigma$ flows
into $\Sigma^\circ$, we have $\Sigma^\circ=\Sigma$. As
sets $a^{-1}(\mathcal C)=G_0\times(\Sigma\cap \mathcal C)=G_0\times\{y\}$, and $a^{-1}(\mathcal C)\to \mathcal C$ is smooth, so that
$a^{-1}(\mathcal C)$ is reduced. (iii) Smooth morphisms are open.
\end{proof}

\begin{theorem}\label{mult:thm:localization}
Assume \textup{(S1$'$)}, \textup{(S2)}, and \textup{(Sl$_{\mathcal C}$)}, \textup{(LV$_{\mathcal C}$)} at every non-open
orbit $\mathcal C$. Then for all $n\in\ZZ$ and $d\geq0$ restriction to the open orbit gives isomorphisms
$$
\mathbb H^n(\mathcal X,\mathcal K_d)^{G_0}\;\cong\;\mathbb H^n(O,\mathcal K_d)^{G_0}\;\cong\;\mathbb H^n\big(S_0,\mathcal K_d(y_0)\big),
$$
$\mathcal K_d(y_0)=\mathcal K_d\otimes k(y_0)$ being the fibre complex at $y_0$, and there is a
convergent spectral sequence
$E_2^{a,b}=H^a\big(S_0,H^b(\mathcal K_d(y_0))\big)\Rightarrow\mathbb H^{a+b}\big(S_0,\mathcal K_d(y_0)\big)$.
If $S_0$ is reductive, in particular under \textup{(S1)},
$\mathbb H^n(\mathcal X,\mathcal K_d)^{G_0}\cong H^n(\mathcal K_d(y_0))^{S_0}$.
\end{theorem}

\begin{proof}
(i) {\em Reduction to the orbits.} By Lemma \ref{mult:lem:equivlocal} the excision sequences for
$Z^{k+1}\subseteq Z^k$,
$$
\cdots\to\mathbb H^n_{Z^{k+1}}(\mathcal X,\mathcal K_d)\to\mathbb H^n_{Z^k}(\mathcal X,\mathcal K_d)\to
\textstyle\bigoplus_{k_{\mathcal C}=k}\mathbb H^n_{\mathcal C}(U_k,\mathcal K_d)\to\mathbb H^{n+1}_{Z^{k+1}}(\mathcal X,\mathcal K_d)\to\cdots,
$$
are sequences of $G_0$-modules, the third term being identified by excision, as the orbits of
codimension $k$ are closed in $U_k$ and pairwise disjoint. Taking invariants is exact. By
descending induction on $k$, starting from $Z^{\dim\mathcal X+1}=\emptyset$, it suffices to show
$\mathbb H^n_{\mathcal C}(U_k,\mathcal K_d)^{G_0}=0$ for all $n$ and every non-open $\mathcal C$, $k=k_{\mathcal C}$: then
$\mathbb H^n_{Z^1}(\mathcal X,\mathcal K_d)^{G_0}=0$ for all $n$, and the excision sequence for
$Z^1\subseteq\mathcal X$ gives the first isomorphism.

(ii) {\em Local to global.} Let $\mathcal G=\mathcal H^p_{\mathcal C}(\mathcal K_d)$, a
$G_0$-equivariant quasi-coherent sheaf on $U_k$ supported on $\mathcal C$. By Lemma \ref{mult:lem:equivlocal} and the
local-to-global spectral sequence, which converges since $\mathcal K_d$ is bounded and $U_k$ has finite dimension,
it suffices to show that $H^r(U_k,\mathcal G)^{G_0}=0$ for all $r$. Only the vanishing of the invariants of the
$E_2$-terms is used, not a degeneration.

(iii) {\em Pull-back to the slice.} By Lemma \ref{mult:lem:contraction}\,(ii) and flat base change
for local cohomology sheaves,
$$
a^*\mathcal G\;\cong\;\mathcal H^p_{G_0\times\{y\}}(a^*\mathcal K_d)\;\cong\;\OO_{G_0}\boxtimes\mathcal H^p_y(\mathcal K_d|_\Sigma),
$$
using $a^*\mathcal K_d\cong\OO_{G_0}\boxtimes\mathcal K_d|_\Sigma$, the restriction of the equivariant
structure to $G_0\times\Sigma$; no derived pull-back is needed, the terms being locally free. Since $\Sigma$ is affine, $\mathcal H^p_y(\mathcal K_d|_\Sigma)$ is the sheaf of the module
$H=\mathbb H^p_y(\Sigma,\mathcal K_d|_\Sigma)$. This module is Artinian, as it is a subquotient of
finitely many local cohomology modules of finitely generated modules at a maximal ideal. For the
action $t(g,s)=(tgt^{-1},ts)$ of $T_{\mathcal C}$, the map $a$ is equivariant, and by the cocycle
condition so is the isomorphism, where $T_{\mathcal C}$ acts on $H$ through its action on $\Sigma$
and on $\mathcal K_d|_\Sigma$.

(iv) {\em The socle filtration.} Let $I$ be the ideal sheaf of $\mathcal C$ in $U_k$ and $F_m=\mathcal
Hom(\OO/I^m,\mathcal G)$. Since $\mathcal G$ is quasi-coherent and supported on $\mathcal C$, these form an increasing
exhaustive filtration by $G_0$-stable subsheaves. By Lemma \ref{mult:lem:contraction}\,(ii), $a^*I$
is the ideal $\OO_{G_0}\boxtimes\mathfrak m_y$ of $G_0\times\{y\}$, so
$a^*F_m=\OO_{G_0}\boxtimes(0:_H\mathfrak m_y^m)$; this sheaf is coherent because
$(0:_H\mathfrak m_y^m)$ has finite length. As $a$ is faithfully flat onto the open set $G_0\Sigma\supseteq \mathcal C$ and $F_m$ is
supported on $\mathcal C$, $F_m$ is coherent \cite[IV$_2$, 2.5.2]{ega}. The quotient $E_m=F_m/F_{m-1}$ is
killed by $I$, hence is a $G_0$-equivariant coherent $\OO_{\mathcal C}$-module, and by (iii) its fibre at $y$
is, as a $T_{\mathcal C}$-module, $V_m=(0:_H\mathfrak m_y^m)/(0:_H\mathfrak m_y^{m-1})$, a subquotient of $H$.

(v) {\em Orbit cohomology.} By Lemma \ref{mult:lem:homogeneousbundles},
$H^r(U_k,E_m)^{G_0}=H^r(\mathcal C,E_m)^{G_0}\cong H^r(S_{\mathcal C},V_m)$. By (LV$_{\mathcal C}$) the $T_{\mathcal C}$-weight $0$ does not
occur in $\Lambda^r\lieu_{\mathcal C}^*\otimes H$, hence not in its subquotient
$\Lambda^r\lieu_{\mathcal C}^*\otimes V_m$, and Lemma \ref{mult:lem:unipotentcoh} gives $H^r(S_{\mathcal C},V_m)=0$. By
induction on $m$, and exactness of invariants on the long exact sequences of $0\to F_{m-1}\to
F_m\to E_m\to0$, $H^r(U_k,F_m)^{G_0}=0$ for all $r$ and $m$. Cohomology on the noetherian space
$U_k$ commutes with filtered colimits \cite[III.2.9]{hartshorne1977}, and so do invariants, so that
$H^r(U_k,\mathcal G)^{G_0}=\varinjlim_mH^r(U_k,F_m)^{G_0}=0$.

(vi) {\em The open orbit.} The functor $\mathcal L(M)=G_0\times^{S_0}M$ is exact from rational
$S_0$-modules to $G_0$-equivariant quasi-coherent sheaves on $O\cong G_0/S_0$, with
$H^q(O,\mathcal L(M))=R^q\mathrm{Ind}_{S_0}^{G_0}M$ \cite[I.5.8, I.5.9, I.5.12]{jantzen2003}, and
$\mathcal K_d|_O\cong\mathcal L(V^\bullet)$, $V^\bullet=\mathcal K_d(y_0)$, by Lemma
\ref{mult:lem:homogeneousbundles}. Rational $S_0$-modules have enough injectives
\cite[I.3.9]{jantzen2003}; let $V^\bullet\to I^\bullet$ be a quasi-isomorphism onto a bounded below
complex of injective rational $S_0$-modules. Then $\mathcal L(V^\bullet)\to\mathcal L(I^\bullet)$ is a
quasi-isomorphism, and the $\mathcal L(I^j)$ are acyclic for $\Gamma(O,-)$, as
$R^q\mathrm{Ind}_{S_0}^{G_0}I^j=0$ for $q>0$. Hence $\mathbb H^n(O,\mathcal
K_d)=H^n(\mathrm{Ind}_{S_0}^{G_0}I^\bullet)$, $G_0$-equivariantly: the action of Lemma
\ref{mult:lem:equivlocal} on $\mathbb H^n(O,\mathcal K_d)$ and that on
$H^n(\mathrm{Ind}_{S_0}^{G_0}I^\bullet)$ are both induced by the $G_0$-equivariant structure of
$\mathcal L(I^\bullet)$, $\mathcal L$ being a functor to $G_0$-equivariant sheaves. Invariants under
the reductive group $G_0$ are exact on rational modules, and
$(\mathrm{Ind}_{S_0}^{G_0}I)^{G_0}=I^{S_0}$, so that $\mathbb H^n(O,\mathcal
K_d)^{G_0}=H^n((I^\bullet)^{S_0})=\mathbb H^n(S_0,V^\bullet)$. The spectral sequence is the second
hypercohomology spectral sequence, which converges as $V^\bullet$ is bounded. If $S_0$ is reductive,
$(-)^{S_0}$ is exact and $E_2^{a,b}=0$ for $a>0$.
\end{proof}

Finiteness of the number of orbits is used in (i) to obtain a finite filtration by closed
$G_0$-stable subsets whose strata are orbits, and in (v) to apply Lemma
\ref{mult:lem:homogeneousbundles}; reductivity of $G_0$ is used for the exactness of invariants.
Steps (i)--(v) concern the non-open orbits only and use their stabilizers $S_{\mathcal C}$, not
$S_0$. Neither properness of $\mathcal X$ nor any bound on the homological degree is used.

\subsection{Koszul data and the open orbit}\label{mult:sec:koszuldata}

The complexes of the applications are of the following form.
\begin{itemize}
\item[(K)] $N$ is a $G_0$-equivariant vector bundle on $\mathcal X$, $\Phi=N^\vee$, so that
$\pr_*\OO_\Phi=S(N)$, $F$ a finite-dimensional $G_0$-module with a $G_0$-map $F\otimes\OO_{\mathcal
X}\to N$, $\Ll$ a $G_0$-equivariant line bundle, and $\mathcal K_d^{-i}=\Lambda^iF\otimes
S^{d-i}N\otimes\Ll$ with the Koszul differential of the forms, the Koszul generators lying in fibre
degree $1$. At $y\in\mathcal X$ put
$$
R_y\;=\;\ker(F\to N_y),\qquad Z_y\;=\;\ker(\Phi_y\to F^*),\qquad r_{\mathcal C}=\dim Z_y
$$
for $y$ in the orbit $\mathcal C$.
\item[($\Gamma$)] $H^i(\mathcal X,S^rN\otimes\Ll)=0$ for all $i>0$ and $r\geq0$.
\end{itemize}
The complexes of (K) satisfy (S2). Under ($\Gamma$) the hypercohomology spectral sequence gives
\begin{equation}
\mathbb H^{-i}(\mathcal X,\mathcal K_d)\;=\;H_i\big(K(F;\Gamma(\mathcal X,S(N)\otimes\Ll))\big)_d,
\label{mult:eq:koszulhomology}
\end{equation}
the Koszul homology of the $S(F)$-module $\Gamma(\mathcal X,S(N)\otimes\Ll)$ in fibre degree $d$.

\begin{proposition}\label{mult:prop:openorbitterm}
In the situation \textup{(K)} let $T\subseteq S_0$ be a torus. Then
$H^0(\mathcal K_d(y_0))\cong S^d(Z_{y_0}^*)\otimes\Ll_{y_0}$, canonically and $S_0$-equivariantly,
and $H^{-i}(\mathcal K_d(y_0))\cong S^{d-i}(Z_{y_0}^*)\otimes\Lambda^iR_{y_0}\otimes\Ll_{y_0}$ as
$T$-modules, $S_0$-equivariantly if $S_0$ is reductive. In particular, if $Z_{y_0}=0$, then
$H^{-i}(\mathcal K_d(y_0))\cong\delta_{i,d}\,\Lambda^iR_{y_0}\otimes\Ll_{y_0}$.
\end{proposition}

\begin{proof}
$\mathcal K_d(y_0)$ is the degree $d$ part of the Koszul complex of the linear map $F\to N_{y_0}$ on
$S(N_{y_0})$. For $i=0$ its cohomology is $S^d(N_{y_0}/\image F)\otimes\Ll_{y_0}$, and
$N_{y_0}/\image F$ is the dual of $Z_{y_0}$. Choose a $T$-stable complement $F_1$ of $R_{y_0}$ (taken to be $S_0$-stable if $S_0$ is reductive).
Then $K(F;S(N_{y_0}))=K(F_1;S(N_{y_0}))\otimes\Lambda^\bullet R_{y_0}$, where the second factor has
zero differential. Since $F_1$ maps isomorphically onto $\image F$, the complex $K(F_1;S(N_{y_0}))$
is a resolution of $S(N_{y_0}/\image F)$. The generators of $\Lambda^iR_{y_0}$
have fibre degree $i$.
\end{proof}

\begin{corollary}\label{mult:cor:openorbitreductive}
In the situation \textup{(K)} assume $Z_{y_0}=0$ and $S_0$ reductive. Then
$$
\mathbb H^0(S_0,\mathcal K_d(y_0))=\delta_{d,0}\,\Ll_{y_0}^{S_0},
$$
of dimension at most $1$, and
$$
\mathbb H^{-i}(S_0,\mathcal K_d(y_0))=\delta_{i,d}\,(\Lambda^iR_{y_0}\otimes\Ll_{y_0})^{S_0}.
$$
\end{corollary}

\begin{proof}
For $S_0$ reductive $\mathbb H^n(S_0,V^\bullet)=H^n(V^\bullet)^{S_0}$, and Proposition
\ref{mult:prop:openorbitterm} applies.
\end{proof}

Under the hypotheses of Theorem \ref{mult:thm:localization} and ($\Gamma$), the corollary gives for
$i=d=0$ that $\Gamma(\mathcal X,\Ll)^{G_0}\cong\Ll_{y_0}^{S_0}$, so that
$\dim\Gamma(\mathcal X,\Ll)^{G_0}\leq1$; in the applications this is a branching multiplicity.

\subsection{The local condition}\label{mult:sec:localcondition}

At a non-open orbit $\mathcal C$ in the situation (K) we assume (Sl$_{\mathcal C}$) without the contraction clause,
and
\begin{itemize}
\item[(Tr$_{\mathcal C}$)] $\Sigma\cong\mathbb A^{c}$, $c=k_{\mathcal C}$, with $T_{\mathcal C}$ acting linearly, and there are
$T_{\mathcal C}$-equivariant trivializations $\Phi|_\Sigma\cong\Sigma\times\Phi_y$ and
$\Ll|_\Sigma\cong\Sigma\times\Ll_y$.
\end{itemize}
Let $A=\CC[t_1,\dots,t_c]$, where $t_1,\dots,t_c$ are linear coordinates whose weights are those of
$(T_y\Sigma)^*\cong N_{\mathcal C}^*$, with $N_{\mathcal C}=T_y\mathcal X/T_y\mathcal C$. Let
$c_1,\dots,c_N$ be the coordinates of a weight basis of $\Phi_y$, so that their weights $\kappa_b$
are the weights of $N_y$. Let $f_a=\sum_bA_{ab}(t)c_b$ ($a=1,\dots,M$) be the forms attached to a
weight basis of $F$ of weights $\omega_a$; each $A_{ab}$ is then homogeneous of weight
$\omega_a-\kappa_b$. Then $\mathcal
K_d|_\Sigma=K(f;A[c])_d\otimes\Ll_y$, and $A(0)$ is the matrix of $F\to N_y$.

\begin{lemma}\label{mult:lem:schur}
Let $\varphi\in X_*(T_{\mathcal C})$ be positive on the weights of $N_{\mathcal C}^*$. Choose $I_0\subseteq\{1,\dots,M\}$
and $J_0\subseteq\{1,\dots,N\}$ of cardinality $N-r_{\mathcal C}$ with $A_{I_0J_0}(0)$ invertible, and let
$I'$, $J'$ be their complements. Then:
\begin{itemize}
\item[(i)] $\det A_{I_0J_0}$ is a non-zero constant, and
$\sum_{a\in I_0}\omega_a=\sum_{b\in J_0}\kappa_b$;
\item[(ii)] the $\omega_a$, $a\in I'$, are the weights of $R_y$, and the $\kappa_b$, $b\in J'$, those
of $Z_y^*$, with multiplicities;
\item[(iii)] with $g=(f_s-A_{sJ_0}A_{I_0J_0}^{-1}f_{I_0})_{s\in I'}$, which are linear forms in the
$c_b$, $b\in J'$, over $A$, and $A'=A[c_b:b\in J']$, there is a $T_{\mathcal C}$-equivariant quasi-isomorphism
$K(f;A[c])\simeq K(g;A')$ preserving the fibre degree, the Koszul generator $e_s$ having degree $1$
and weight $\omega_s$.
\end{itemize}
\end{lemma}

\begin{proof}
(i) The minor is homogeneous of weight $\sum_{I_0}\omega_a-\sum_{J_0}\kappa_b$ and non-zero at
$t=0$, so that this weight is $0$; a polynomial in $t$ of $\varphi$-weight $0$ is constant, as
$\varphi$ is positive on every $t_l$. (ii) The rows $I_0$ of $A(0)$ map isomorphically onto the
image of $F\to N_y$, so that $F=R_y\oplus\langle e_a\rangle_{a\in I_0}$ as $T_{\mathcal C}$-modules; the
projection of the image to $\langle c_b\rangle_{b\in J_0}$ is invertible, so that
$N_y=\mathrm{im}\oplus\langle c_b\rangle_{b\in J'}$ and $\langle c_b\rangle_{b\in J'}\cong Z_y^*$. (iii) By
(i) $A_{I_0J_0}$ is invertible over $A$, so that $f_{I_0}$, $c_{J'}$ are homogeneous coordinates of
$A[c]$ over $A$; the change of generators $(f_{I_0},f_{I'})\mapsto(f_{I_0},g)$ is unitriangular with
homogeneous entries, and $f_{I_0}$ is a regular sequence with
$K(f_{I_0},g;A'[f_{I_0}])\simeq K(g;A')$.
\end{proof}

\begin{lemma}\label{mult:lem:slicelocalcoh}
$\mathbb H^p_y(\Sigma,K(g;A')_d)$ is a $T_{\mathcal C}$-subquotient of
$\bigoplus_SH^c_{(t)}(A)\otimes\CC[c_{J'}]_{d-|S|}\otimes e_S$, $S\subseteq I'$, $|S|=c-p$, and
$H^c_{(t)}(A)$ has the basis $t^{-1-\alpha}$, $\alpha\in\NN^c$, of weight
$-\sum_l(1+\alpha_l)\,\mathrm{wt}(t_l)$.
\end{lemma}

\begin{proof}
The terms $K(g;A')_d^{-j}=\bigoplus_{|S|=j}\CC[c_{J'}]_{d-j}\otimes e_S\otimes A$ are free over $A$, so
that their local cohomology at $(t)$ is concentrated in degree $c$, where it is
$\bigoplus_{|S|=j}H^c_{(t)}(A)\otimes\CC[c_{J'}]_{d-j}\otimes e_S$. Hence the spectral sequence of local
hypercohomology degenerates, $R\Gamma_{(t)}K(g;A')_d\simeq H^c_{(t)}(K(g;A')_d)[-c]$, and
$\mathbb H^p_y(\Sigma,K(g;A')_d)$ is the cohomology in degree $p-c$ of the complex
$H^c_{(t)}(K(g;A')_d)$, a $T_{\mathcal C}$-subquotient of its term in degree $p-c$, i.\,e.\ $j=c-p$. The basis of
$H^c_{(t)}(A)$ is the standard one of the \v{C}ech description.
\end{proof}

\begin{definition}\label{mult:def:lp}
Let $\mathcal C$ be a non-open orbit in the situation \textup{(K)}, $y\in \mathcal C$, $T_{\mathcal C}\subseteq S_{\mathcal C}^0$ a torus
and $\Ll'=\Ll\otimes\det N^{-1}$. A cocharacter $\varphi\in X_*(T_{\mathcal C})$ satisfies
\textup{(LP$'$)} at $\mathcal C$ if
\begin{itemize}
\item[(a)] $\langle\varphi,\beta\rangle>0$ for every weight $\beta$ of $N_{\mathcal C}^*$;
\item[(b)] $\langle\varphi,\beta\rangle>0$ for every weight $\beta$ of $Z_y$;
\item[(c)] $\langle\varphi,\beta\rangle\geq0$ for every weight $\beta$ of $R_y$;
\item[(d)] $\langle\varphi,\beta\rangle\geq0$ for every weight $\beta$ of $\lieu_{\mathcal C}$;
\item[(M)] $\langle\varphi,\mathrm{wt}\,\Ll'_y\rangle\leq0$.
\end{itemize}
\end{definition}

The weights of $Z_y$, $R_y$ and $\lieu_{\mathcal C}$ are those of the adjoint action, and (M) is stated
through the fibre of $\Ll'$ at $y$, so that no normalization of line bundles enters. The condition
replaces the dominance of $\varphi$ for the Borel subalgebra attached to $y$, which is not attainable
in general.

\begin{theorem}\label{mult:thm:lpweightbound}
In the situation \textup{(K)}, let $\mathcal C$ be a non-open orbit with \textup{(Sl$_{\mathcal C}$)}, without the
contraction clause, and \textup{(Tr$_{\mathcal C}$)}, assume
\begin{itemize}
\item[($\Omega$)] the weights of $F$, with multiplicity, sum to $0$ on $T_{\mathcal C}$,
\end{itemize}
as is the case if $F\cong F^*$ as $T_{\mathcal C}$-modules, and let $\varphi$ satisfy \textup{(LP$'$)} at $\mathcal C$.
Then $\varphi$ contracts $\Sigma$ to $y$, and every $T_{\mathcal C}$-weight $\omega$ of
$\Lambda^a\lieu_{\mathcal C}^*\otimes\mathbb H^p_y(\Sigma,\mathcal K_d|_\Sigma)$, for all $a$, $p$ and $d$,
satisfies
$$
\langle\varphi,\omega\rangle\;\leq\;-\sum_{l=1}^c\langle\varphi,\mathrm{wt}\,t_l\rangle-\sum_{\beta\in\mathrm{wt}(Z_y)}\langle\varphi,\beta\rangle\;\leq\;-(c+r_{\mathcal C})\;\leq\;-1.
$$
In particular \textup{(Sl$_{\mathcal C}$)} and \textup{(LV$_{\mathcal C}$)} hold at $\mathcal C$.
\end{theorem}

\begin{proof}
By (a), $t_l(\varphi(z)s)=z^{-\langle\varphi,\mathrm{wt}\,t_l\rangle}t_l(s)\to0$ for $z\to\infty$. Let
$\kappa=\sum_b\kappa_b$, the weight of $(\det N)_y$, and $\Omega=\sum_a\omega_a=0$. By Lemma
\ref{mult:lem:schur}\,(i), $\sum_{s\in I'}\omega_s=\Omega-\sum_{I_0}\omega_a=-\kappa+\sum_{b\in J'}\kappa_b$,
so that for $S\subseteq I'$ with complement $S'$, as $\mathrm{wt}\,\Ll_y=\mathrm{wt}\,\Ll'_y+\kappa$,
$$
\textstyle\sum_{s\in S}\omega_s+\mathrm{wt}\,\Ll_y\;=\;\sum_{b\in J'}\kappa_b-\sum_{s\in S'}\omega_s+\mathrm{wt}\,\Ll'_y.
$$
By Lemmas \ref{mult:lem:schur}\,(iii) and \ref{mult:lem:slicelocalcoh} every weight in question is the
weight of a vector $\xi_P\otimes t^{-1-\alpha}c_{J'}^\beta e_S\otimes v$, $\xi_P\in\Lambda^a\lieu_{\mathcal C}^*$,
$v\in\Ll_y$, that is
$$
\textstyle-\sum_{j\in P}\beta_j-\sum_l(1+\alpha_l)\,\mathrm{wt}\,t_l+\sum_{b\in J'}\beta_b\kappa_b+\sum_{b\in J'}\kappa_b-\sum_{s\in S'}\omega_s+\mathrm{wt}\,\Ll'_y,
$$
the $\beta_j$ being weights of $\lieu_{\mathcal C}$. We now apply $\varphi$ term by term. The first term is $\leq0$ by (d), and the second is at most
$-\sum_l\langle\varphi,\mathrm{wt}\,t_l\rangle$ by (a). By Lemma \ref{mult:lem:schur}\,(ii), the
$\kappa_b$ ($b\in J'$) are the negatives of the weights of $Z_y$, so
$\langle\varphi,\kappa_b\rangle\leq-1$ by (b). The fifth term is $\leq0$ by (c) and Lemma
\ref{mult:lem:schur}\,(ii), and the last is $\leq0$ by (M). Since the pairings are integers,
$\langle\varphi,\mathrm{wt}\,t_l\rangle\geq1$ and $-\langle\varphi,\kappa_b\rangle\geq1$, and
$c\geq1$ as $\mathcal C$ is not open.
\end{proof}

The identity used in the proof involves only $\Ll=\Ll'\otimes\det N$ and ($\Omega$); in particular it
does not depend on a choice of twist at $y$. The proof uses (M) only to discard the term
$\langle\varphi,\mathrm{wt}\,\Ll'_y\rangle$. Keeping it gives the following sharper form. For a
$T_{\mathcal C}$-module $W$ we write $\mathrm{wt}\det W$ for the sum of its weights, with multiplicity, so that
$\langle\varphi,\mathrm{wt}\det W\rangle=\tr(\varphi\,|\,W)$.

\begin{lemma}\label{mult:lem:mplus}
In the situation of Theorem \ref{mult:thm:lpweightbound}, let $\varphi$ satisfy \textup{(a)}--\textup{(d)}
of Definition \ref{mult:def:lp} at $\mathcal C$, and, in place of \textup{(M)},
$$
\langle\varphi,\mathrm{wt}\,\Ll'_y\rangle\;<\;\langle\varphi,\mathrm{wt}\det N_{\mathcal C}^*\rangle+\langle\varphi,\mathrm{wt}\det Z_y\rangle.
\leqno{(\mathrm M^+)}
$$
Then $\varphi$ contracts $\Sigma$ to $y$, and every $T_{\mathcal C}$-weight $\omega$ of
$\Lambda^a\lieu_{\mathcal C}^*\otimes\mathbb H^p_y(\Sigma,\mathcal K_d|_\Sigma)$ satisfies
$\langle\varphi,\omega\rangle\leq-1$. In particular \textup{(Sl$_{\mathcal C}$)} and \textup{(LV$_{\mathcal C}$)} hold at
$\mathcal C$.
\end{lemma}

\begin{proof}
The contraction uses only (a). In the proof of Theorem \ref{mult:thm:lpweightbound}, (a)--(d) bound
the pairing of $\varphi$ with the weight displayed there by
$-\sum_l\langle\varphi,\mathrm{wt}\,t_l\rangle+\sum_{b\in J'}\langle\varphi,\kappa_b\rangle+\langle\varphi,\mathrm{wt}\,\Ll'_y\rangle$,
and (M) is used only for the last term. The weights of the $t_l$ are those of $N_{\mathcal C}^*$, and the
$\kappa_b$, $b\in J'$, those of $Z_y^*$ (Lemma \ref{mult:lem:schur}\,(ii)). So
$\langle\varphi,\omega\rangle\leq-\langle\varphi,\mathrm{wt}\det N_{\mathcal C}^*\rangle-\langle\varphi,\mathrm{wt}\det Z_y\rangle+\langle\varphi,\mathrm{wt}\,\Ll'_y\rangle<0$,
and the pairings are integers.
\end{proof}

At a non-open orbit, (M) implies (M$^+$), since on the right hand side the first term is positive
by (a) and the second is non-negative by (b). Equivalently, (M$^+$) says $\langle\varphi,\nu_{\mathcal C}\rangle\leq-1$ for
$\nu_{\mathcal C}=\mathrm{wt}\,\Ll'_y-\mathrm{wt}\det N_{\mathcal C}^*-\mathrm{wt}\det Z_y$. If $\varphi_1$ satisfies
(a)--(d) and $\varrho\in X_*(T_{\mathcal C})$ is $\geq0$ on the weights of $N_{\mathcal C}^*$, $Z_y$, $R_y$ and $\lieu_{\mathcal C}$,
with $\langle\varrho,\nu_{\mathcal C}\rangle\leq-1$, then $\varphi_1+k\varrho$ satisfies (a)--(d) and (M$^+$) for
$k\geq\max(0,\langle\varphi_1,\nu_{\mathcal C}\rangle+1)$.

\begin{lemma}\label{mult:lem:lpmonotone}
Assume (K), \textup{(Sl$_{\mathcal C}$)} without the contraction clause and \textup{(Tr$_{\mathcal C}$)}, that $\mathcal X$ is smooth and
irreducible and that $G_0$ has finitely many orbits on $\mathcal X$, and let $\varphi$ satisfy
\textup{(a)}. Let $\mathcal M$ be a $G_0$-equivariant line bundle on $\mathcal X$ with a $T_{\mathcal C}$-equivariant
trivialization $\mathcal M|_\Sigma\cong\Sigma\times\mathcal M_y$. If $\Gamma(\mathcal X,\mathcal M)^{G_0}\neq0$, then
$\langle\varphi,\mathrm{wt}\,\mathcal M_y\rangle\leq0$. In particular, if $\Gamma(\mathcal X,\Ll')^{G_0}\neq0$, then
\textup{(M)} holds.
\end{lemma}

\begin{proof}
Let $s\neq0$ be invariant. $\mathcal X$ is irreducible and $G_0\Sigma$ is open by Lemma
\ref{mult:lem:contraction}\,(iii), $\varphi$ contracting $\Sigma$ by (a), so that $s|_\Sigma\neq0$. In
the trivialization $s|_\Sigma=f\,e$ with $f\in A$ non-zero, and $T_{\mathcal C}$-invariance forces $f$ to be
homogeneous of weight $-\mathrm{wt}\,\mathcal M_y$. It contains a monomial $t^\alpha$ of that weight, and
$\langle\varphi,\mathrm{wt}\,t^\alpha\rangle\geq0$ by (a). For $\mathcal M=\Ll'=\Ll\otimes\det N^{-1}$ the trivialization
is that of (Tr$_{\mathcal C}$), $\det N$ being dual to $\det\Phi$.
\end{proof}

{\em Twists.} Theorem \ref{mult:thm:lpweightbound} concerns a single line bundle $\Ll$, and we apply
both the theorem and the lemma to a twist. Let $\varepsilon'$ be a character of $G_0$. The complex
$\mathcal K_d\otimes\varepsilon'^{-1}$ is the complex of the Koszul data (K) with $\Ll$ replaced by
$\Ll\otimes\varepsilon'^{-1}$. It satisfies (S2), and ($\Gamma$) holds for it because the
underlying sheaves are those of $\mathcal K_d$. Tensoring $T_{\mathcal C}$-equivariant
trivializations as in (Tr$_{\mathcal C}$) with $\varepsilon'^{-1}$ preserves
$T_{\mathcal C}$-equivariance, so (Tr$_{\mathcal C}$) still holds while the fibre weight at $y$ is
shifted by $-\varepsilon'|_{T_{\mathcal C}}$. In particular,
$(\Ll\otimes\varepsilon'^{-1})'=\Ll'\otimes\varepsilon'^{-1}$ has fibre weight
$\mathrm{wt}\,\Ll'_y-\varepsilon'|_{T_{\mathcal C}}$. And $\mathbb
H^m(\mathcal X,\mathcal K_d\otimes\varepsilon'^{-1})=\mathbb H^m(\mathcal X,\mathcal
K_d)\otimes\varepsilon'^{-1}$ as $G_0$-modules, so that, $G_0$ being reductive,
\begin{equation}
\dim\mathbb H^m(\mathcal X,\mathcal K_d\otimes\varepsilon'^{-1})^{G_0}\;=\;\dim\Hom_{G_0}\big(\mathbb H^m(\mathcal X,\mathcal K_d),\varepsilon'\big).
\label{mult:eq:twistinvariants}
\end{equation}

\subsection{Slices and finiteness}\label{mult:sec:slices}

The hypotheses (Sl$_{\mathcal C}$) without the contraction clause and (Tr$_{\mathcal C}$) are automatic on flag
varieties, and the finiteness in (S1$'$) is automatic for symmetric subgroups.

\begin{lemma}\label{mult:lem:bigcell}
Let $M$ be a connected reductive group over $\CC$, $\mathcal X$ a product of flag varieties of $M$,
or of such groups, $y\in\mathcal X$, $T_{B_y}$ a maximal torus of the stabilizer $B_y$, $\lieu_y^-$
the opposite nilradical, $\Phi\subseteq\mathcal X\times E$ an $M$-equivariant subbundle for a
finite-dimensional $M$-module $E$, and $\Ll$ an $M$-equivariant line bundle. Let $T\subseteq T_{B_y}$
be a torus,
$V\subseteq T_y\mathcal X$ a $T$-stable subspace, and $W\subseteq\lieu_y^-$ a $T$-stable complement
of the subspace corresponding to $V$ under $\lieu_y^-\cong T_y\mathcal X$. Then $\Sigma=\exp(W)y$ is
a closed $T$-stable subvariety of the big cell through $y$, $T$-equivariantly isomorphic to $W$,
with $T_y\Sigma\oplus V=T_y\mathcal X$, and the action of $u$ at the points $uy$, $u\in\exp(W)$, defines
$T$-equivariant trivializations $\Phi|_\Sigma\cong\Sigma\times\Phi_y$,
$\Ll|_\Sigma\cong\Sigma\times\Ll_y$.
\end{lemma}

\begin{proof}
$w\mapsto\exp(w)y$ is an open immersion of $\lieu_y^-$ onto the big cell, equivariant for $T_{B_y}$
acting on $\lieu_y^-$ by $\Ad$, with differential at $0$ the isomorphism $\lieu_y^-\cong
T_y\mathcal X$; $\exp(w)\cdot\Phi_y=\Phi_{\exp(w)y}$ by equivariance, and
$t\exp(w)t^{-1}=\exp(\Ad(t)w)$.
\end{proof}

With $V=T_y\mathcal C$ this gives (Tr$_{\mathcal C}$) and (Sl$_{\mathcal C}$) without the contraction clause, for every torus
$T_{\mathcal C}\subseteq S_{\mathcal C}^0\cap T_{B_y}$.

\begin{lemma}\label{mult:lem:symfinite}
Let $M$ be a connected reductive group over $\CC$, $\sigma$ an automorphism of $M$ with
$\sigma^2=1$, and $G_0\subseteq M$ a closed subgroup containing $(M^\sigma)^0$. Then $G_0$ has
finitely many orbits on every partial flag variety of $M$.
\end{lemma}

\begin{proof}
We use that the orbits of an algebraic group on a variety are smooth, locally closed and open in
their closures, and we argue with the complex Lie groups of complex points. Let $\mathcal B$ be the
variety of Borel subgroups of $M$, on which $\sigma$ acts, with $\sigma(mx)=\sigma(m)\sigma(x)$. Let
$M$ act diagonally on $Y=\mathcal B\times\mathcal B$, and put $s(x,x')=(\sigma x',\sigma x)$; then $s$
is an involution of $Y$ with $s(m\cdot y)=\sigma(m)\cdot s(y)$. The $M$-orbits on $Y$ correspond to
the orbits of a Borel subgroup on $\mathcal B$, which are finite in number by the Bruhat
decomposition \cite[II.1.9]{jantzen2003}. Let $O$ be an $M$-orbit and put $O^s=O\cap Y^s$, a closed $M^\sigma$-stable subvariety of $O$. Let
$y\in O^s$; since $s(O)$ is the $M$-orbit of $s(y)=y$, the involution $s$ preserves $O$. Let
$\alpha:M\to O$ be the orbit map $m\mapsto my$. Then $\alpha\circ\sigma=s\circ\alpha$. Because
$M\to M/M_y\cong O$ is a submersion, the differential $d\alpha:\liem\to T_yO$ is surjective, and it
intertwines $d\sigma$ and $ds$. Since $s$ is the identity on $O^s$, every $v\in T_y(O^s)$ is fixed
by $ds$, so if $v=d\alpha(Z)$ then $v=d\alpha(\frac12(Z+d\sigma Z))$ as well. Because $\sigma$ is
holomorphic, for every $Z\in\liem^{d\sigma}$ the one-parameter group $\exp(tZ)$ lies in $M^\sigma$.
Thus $\Lie M^\sigma=\liem^{d\sigma}$, and
$$
T_y(O^s)\;\subseteq\;d\alpha(\liem^{d\sigma})\;=\;T_y\big((M^\sigma)^0y\big),
$$
since the orbit map of $(M^\sigma)^0$ at $y$ is also a submersion onto its orbit. Hence
$\dim_yO^s\leq\dim T_y(O^s)\leq\dim(M^\sigma)^0y$. The orbit $(M^\sigma)^0y$ is irreducible and lies
in an irreducible component $W$ of $O^s$ through $y$, of dimension at most $\dim_yO^s$; so it is
dense in $W$, and, being open in its closure, contains a dense open subset of $W$. Two orbits with
this property for the same $W$ meet, hence coincide, so that the number of $(M^\sigma)^0$-orbits on
$O^s$ is at most the number of irreducible components of $O^s$, and $(M^\sigma)^0$ has finitely many
orbits on $Y^s$. As $x\mapsto(x,\sigma x)$ is an $M^\sigma$-equivariant isomorphism of $\mathcal B$
onto $Y^s$, $(M^\sigma)^0$, and hence $G_0$, has finitely many orbits on $\mathcal B$; and a partial
flag variety $M/P$ is the image of $\mathcal B=M/B$, $B\subseteq P$, under an $M$-equivariant map.
\end{proof}

For symmetric subgroups the finiteness is due to Matsuki and Springer
\cite{matsuki1979,springer1985}; we use only the lemma. It gives no information on the stabilizers,
which are determined directly where they are needed.

\subsection{The geometric hypotheses of Theorem A}\label{mult:sec:axiomsG}

Let $\mathfrak D$ be a datum as in section~\ref{mult:sec:datum}, with realization variety $\mathcal X$
and reductive group $G_0$. We consider the following Koszul data (K) on $\mathcal X$, obtained by
restricting to $\mathcal X$ the data on the whole closed orbit introduced in
section~\ref{mult:sec:hypothesesA}. The bundle $N$ is the restriction to $\mathcal X$ of the normal
bundle of the closed $K_\CC$-orbit containing $\mathcal X$ (the sum of the two in the shape (b)).
The space $F=(\lieh\cap\lies)/(\lieh\cap\lies\cap\liez)$, where $\liez$ is the centre of $\lieg$,
maps to $N$ through $\lies$; in the shape (b), since $\liez(\lieh')\cap\liez(\lieg')=0$ in all
cases considered below, $F=\lies_{H'}$ is the $(-1)$-eigenspace of $\theta$ in the complexified Lie
algebra of $H'$, mapping by $x\mapsto(x,-x)$. Finally, $\Ll=\Ll'\otimes\det N$ is a
$G_0$-equivariant line bundle, and $\mathcal K_d^{-i}=\Lambda^iF\otimes S^{d-i}N\otimes\Ll$. Let
$\varepsilon'$ be a character of $G_0$; in Theorem A, $\varepsilon'=\varepsilon\cdot\chi_V|_L^{-1}$,
extended holomorphically to $L_\CC$ and restricted to $G_0$, where $\chi_V$ is the character of $G$
in hypothesis (R1) of section~\ref{mult:sec:hypothesesA}. At each non-open orbit $\mathcal C\ni y$ we are given a
torus $T_{\mathcal C}\subseteq S_{\mathcal C}^0$ and a cocharacter $\varphi_{\mathcal C}\in X_*(T_{\mathcal C})$. The geometric hypotheses of
Theorem A are:
\begin{itemize}
\item[(G1)] \textup{(S1$'$)}: $\mathcal X$ is smooth and irreducible, and $G_0$ has finitely many orbits
on $\mathcal X$.
\item[(G2)] \textup{($\Omega$)} at every non-open orbit $\mathcal C$.
\item[(G3)] \textup{(Sl$_{\mathcal C}$)} without the contraction clause, and \textup{(Tr$_{\mathcal C}$)}, at every
non-open orbit $\mathcal C$.
\item[(G4)] $\varphi_{\mathcal C}$ satisfies \textup{(LP$'$)(a)--(d)} at every non-open orbit $\mathcal C$.
\item[(G5)] $\varphi_{\mathcal C}$ satisfies \textup{(M)}, or \textup{(M$^+$)}, for the line bundle
$\Ll\otimes\varepsilon'^{-1}$, at every non-open orbit $\mathcal C$.
\item[(G6)] $\mathbb H^0\big(S_0,\mathcal K_d(y_0)\otimes\varepsilon'^{-1}\big)=0$ for $d\geq1$, and
$\dim\mathbb H^0\big(S_0,\mathcal K_0(y_0)\otimes\varepsilon'^{-1}\big)\leq1$.
\item[(G6$_{d_0}$)] (weak form of (G6)) $\sum_{d\geq0}\dim\mathbb H^0\big(S_0,\mathcal
K_d(y_0)\otimes\varepsilon'^{-1}\big)\leq1$, the sum being concentrated in one degree $d_0$.
\item[(G7)] For every $d\geq0$,
$$
\dim\Hom_L\big((\mathrm{gr}\,V/(\lieh\cap\lies)\mathrm{gr}\,V)_d,\varepsilon\big)\;\leq\;\dim\mathbb H^0\big(\mathcal X,\mathcal K_d\otimes\varepsilon'^{-1}\big)^{G_0},
$$
$\mathrm{gr}\,V$ being the graded module of the filtration of hypothesis (R1).
\end{itemize}

In the symmetric shape, (G1) holds by Lemma \ref{mult:lem:symfinite}. Condition (G2) holds if
$F\cong F^*$ as $T_{\mathcal C}$-modules, and in particular if $F$ carries a non-degenerate
invariant symmetric form. Condition (G3) holds if $\mathcal X$ is a product of flag varieties of
connected reductive groups and $T_{\mathcal C}\subseteq T_{B_y}$ (Lemma \ref{mult:lem:bigcell}).
Condition (G5) in the form (M) follows from (G4)(a) if
$\Gamma(\mathcal X,\Ll'\otimes\varepsilon'^{-1})^{G_0}\neq0$ (Lemma \ref{mult:lem:lpmonotone}), and
(G6) holds if $Z_{y_0}=0$ and $S_0$ is reductive (Corollary \ref{mult:cor:openorbitreductive},
applied to the twisted complex). Only (G7) involves the representation $V$; it passes
from $G_0$ on the component $\mathcal X$ to $(L,\varepsilon)$ on the whole closed orbit.

\begin{proposition}\label{mult:prop:axiomsG}
Assume \textup{(G1)}--\textup{(G5)}. Then for all $n\in\ZZ$ and $d\geq0$
$$
\mathbb H^n\big(\mathcal X,\mathcal K_d\otimes\varepsilon'^{-1}\big)^{G_0}\;\cong\;\mathbb H^n\big(S_0,\mathcal K_d(y_0)\otimes\varepsilon'^{-1}\big).
$$
If in addition \textup{(G6)} holds, then $\mathbb H^0(\mathcal X,\mathcal
K_d\otimes\varepsilon'^{-1})^{G_0}=0$ for $d\geq1$, and it has dimension at most $1$ for $d=0$; if
\textup{(G6$_{d_0}$)} holds, then the sum over $d$ of the dimensions of $\mathbb H^0(\mathcal X,\mathcal
K_d\otimes\varepsilon'^{-1})^{G_0}$ is at most $1$ and concentrated in $d=d_0$. If moreover
\textup{($\Gamma$)} holds, then $\mathbb H^0(\mathcal X,\mathcal K_d\otimes\varepsilon'^{-1})^{G_0}$ is
the space of $G_0$-invariants of the twist by $\varepsilon'^{-1}$ of the zeroth Koszul homology
$H_0\big(K(F;\Gamma(\mathcal X,S(N)\otimes\Ll))\big)_d$.
\end{proposition}

\begin{proof}
By the paragraph on twists in section~\ref{mult:sec:localcondition}, the complexes
$\mathcal K_d\otimes\varepsilon'^{-1}$ are complexes of Koszul data (K) for the line bundle
$\Ll\otimes\varepsilon'^{-1}$; they satisfy (S2), and (G3) holds for them. Together with
(G2)--(G5), Theorem \ref{mult:thm:lpweightbound} (under (M)) or Lemma \ref{mult:lem:mplus} (under (M$^+$)) gives
(Sl$_{\mathcal C}$) and (LV$_{\mathcal C}$) for
$\mathcal K_d\otimes\varepsilon'^{-1}$ at every non-open orbit. With (G1), Theorem
\ref{mult:thm:localization} gives the isomorphism. The second and third assertions follow with (G6) and (G6$_{d_0}$),
respectively, and the last follows from \eqref{mult:eq:koszulhomology} for the
twisted complex.
\end{proof}

Theorem A (section~\ref{mult:sec:theoremA}) combines Proposition \ref{mult:prop:axiomsG} with (G7) and with the
graded criterion of section~\ref{mult:sec:gradedcriterion}. The hypotheses (G4), (G5) and (G6) in the shape (b) are
discussed in section~\ref{mult:sec:ggpshape}.

\subsection{The hypotheses of Theorem A}\label{mult:sec:hypothesesA}

We display the remaining hypotheses of Theorem A, so that all of them are stated in one place. They
are developed in sections \ref{mult:sec:multone} and \ref{mult:sec:realization}. Let $\mathcal X_Q$ be the closed $K_\CC$-orbit in the flag variety $\mathcal X_\lieg$ of $\lieg$
containing $\mathcal X$ as a connected component (in the shape (b), a product of closed orbits for
$\lieg'$ and $\lieh'$); in the cases it is the orbit $Q_\lieb$ of the realization
(section~\ref{mult:sec:hodge}). Let $\Ll$ be a $K_\CC$-equivariant line bundle on $\mathcal X_Q$, set
$N=N_{\mathcal X_Q/\mathcal X_\lieg}$, and let $\mathcal Y=T^*_{\mathcal X_Q}\mathcal X_\lieg$ be
the conormal bundle with projection $\pr:\mathcal Y\to\mathcal X_Q$, so that
$\Gamma(\mathcal Y,\pr^*\Ll)=\Gamma(\mathcal X_Q,S(N)\otimes\Ll)$. Restricting $\Ll$ and $N$ to
$\mathcal X$ with the action of $G_0\subseteq K_\CC$ yields the bundles of
section~\ref{mult:sec:axiomsG}. Finally, let $\mathcal K^Q_r$ be the complex on $\mathcal X_Q$
associated with the Koszul data (K) for the group $L_\CC$, using the bundles $N$ and $\Ll$ above
and the map $F\to N$ from that section, so that $\mathcal K_r=\mathcal K^Q_r|_{\mathcal X}$.
\begin{itemize}
\item[(R1)] {\em Hodge realization.} There is a character $\chi_V$ of $G$ such that $V\otimes\chi_V^{-1}$
has an exhaustive $K$-stable filtration $\mathrm{Fil}_0\subseteq\mathrm{Fil}_1\subseteq\cdots$ with
$\lies\,\mathrm{Fil}_{r-1}\subseteq\mathrm{Fil}_r$, $\mathrm{Fil}_0=B\otimes\chi_V^{-1}$, and
$\mathrm{gr}^{\mathrm{Fil}}(V\otimes\chi_V^{-1})\cong\Gamma(\mathcal Y,\pr^*\Ll)$ as graded
$(S(\lies),K)$-modules; in the shape (b), $\mathrm{Fil}$ is the product of the filtrations of the two
factors. We write $\mathrm{gr}\,V=\mathrm{gr}^{\mathrm{Fil}}(V\otimes\chi_V^{-1})\otimes\chi_V$ for the
graded module of the filtration $(\mathrm{Fil}_r\otimes\chi_V)_r$ of $V$.
\item[(R2)] {\em Vanishing.} $H^i(\mathcal X_Q,\Ll\otimes S^rN)=0$ for $i>0$ and $r\geq0$.
\item[(R3)] {\em Koszul identification.} For every $r\geq0$ there is an isomorphism of $L$-modules
$$
\big(\mathrm{gr}\,V/(\lieh\cap\lies)\mathrm{gr}\,V\big)_r\;\cong\;\mathbb H^0(\mathcal X_Q,\mathcal
K^Q_r)\otimes\chi_V|_L.
$$
\item[(R4)] {\em Euler characteristic} (only for the variant of Theorem A at the complex places of the
Rankin--Selberg pair). $\Tor_i^{S(F)}(\mathrm{gr}\,V,\CC)=0$ for $i\geq1$, and the
$(L,\varepsilon)$-isotypic Hilbert series of $\Tor_0^{S(F)}(\mathrm{gr}\,V,\CC)$ is $1$.
\item[(An)] {\em Analytic hypothesis.} There is a non-zero continuous $H$-equivariant functional
$\Lambda:V^\infty\to\CC_\psi$.
\item[(An$'$)] {\em Family.} There are a family $(\psi_s)_{s\in\CC}$ of continuous characters of $H$
with $\psi_s|_L=\varepsilon$ for all $s$, and non-zero $\Lambda_s\in\Hom_H(V^\infty,\psi_s)$, such
that $s\mapsto\Lambda_s(b_0)$ is a polynomial for a vector $b_0\in B$ with $\lambda(b_0)\neq0$ for
some $\lambda\in\Hom_L(B,\varepsilon)$.
\end{itemize}

Since $\mathcal X_Q$ is the disjoint union of its connected components, (R2) implies condition
($\Gamma$) of section~\ref{mult:sec:koszuldata} both on $\mathcal X_Q$ and on $\mathcal X$ (for
$\Ll|_{\mathcal X}$ and $N|_{\mathcal X}$), so \eqref{mult:eq:koszulhomology} applies on both.
Under (R1) and (R2), hypothesis (R3) holds in the symmetric shape. Indeed, since
$\lieh\cap\lies\cap\liez$ maps to zero in $N$, the isomorphism of (R1) carries
$(\lieh\cap\lies)\,\mathrm{gr}\,V\otimes\chi_V^{-1}$ to
$F\cdot\Gamma(\mathcal X_Q,S(N)\otimes\Ll)$, and \eqref{mult:eq:koszulhomology} on $\mathcal X_Q$
gives the claim. In the shape (b), (R3) holds in the same way once the isomorphism of (R1) is
composed with the automorphism of $\mathrm{gr}\,V$ acting as $(-1)^j$ on
$\mathrm{gr}_i\otimes\mathrm{gr}_j$ (with $G'$ as the first factor and $H'$ as the second). This
automorphism is $L$-equivariant, preserves the total degree, and carries the action of $(x,x)$ for
$x\in\lies_{H'}$ to that of $(x,-x)$. We nevertheless keep (R3) as a hypothesis, as it is the form in which the
realization enters Theorem A. In (An$'$), under the hypotheses of Theorem A, $\Hom_L(B,\varepsilon)$ has
dimension at most $1$, and $b_0$ is a vector on which this line does not vanish.

\begingroup\emergencystretch=3em
\section{Theorem A}\label{mult:sec:theoremA}

In this section we combine the localization of section~\ref{mult:sec:localization}, the graded criterion of
section~\ref{mult:sec:gradedcriterion} and the passage from multiplicity one to continuity of section
\ref{mult:sec:multone} into one statement for an abstract datum. Its algebraic part bounds
$\Hom_{\lieh,L}(V,\psi)$ and proves that $V$ is generated by its bottom layer modulo $\psi$; its analytic
part needs one non-zero continuous functional, and gives the continuity of every element of
$\Hom_{\lieh,L}(V,\psi)$. The pair enters only through the hypotheses of sections~\ref{mult:sec:axiomsG} and
\ref{mult:sec:hypothesesA}.

Throughout, $\mathfrak D=(G,H,L,\psi,V,B,\mathcal X)$ is a datum as in section~\ref{mult:sec:datum}, with Koszul data
(K) as in section~\ref{mult:sec:axiomsG}, and $\psi$ is a continuous character of $H$. Put $\varepsilon=\psi|_L$;
under (R1), we also set $\varepsilon'=\varepsilon\cdot\chi_V|_L^{-1}$, extended holomorphically to $L_\CC$ and
restricted to $G_0$. Under (R1) we write
$\mathrm{Fil}_rV=\mathrm{Fil}_r\otimes\chi_V$ for the filtration of $V$ of section
\ref{mult:sec:gradedcriterion}, so that $\mathrm{Fil}_0V=B$, and
$$
d_r(\varepsilon)\;=\;\dim\Hom_L\big((\mathrm{gr}\,V/(\lieh\cap\lies)\mathrm{gr}\,V)_r,\varepsilon\big),\qquad r\geq0,
$$
which is the left hand side of (G7). We consider the following statements.
\begin{itemize}
\item[(C0)] $d_r(\varepsilon)=0$ for $r\geq1$, and $\dim\Hom_L(B,\varepsilon)\leq1$.
\item[(C1)] $V=B+W_\psi(V)$, equivalently, restriction $\Hom_{\lieh,L}(V,\psi)\to\Hom_L(B,\varepsilon)$ is injective.
\item[(C2)] $\dim\Hom_{\lieh,L}(V,\psi)\leq\dim\Hom_L(B,\varepsilon)\leq1$, and $\dim\Hom_H(V^\infty,\psi)\leq1$.
\item[(C3)] $\Hom_{\lieh,L}(V,\psi)=\CC\cdot\Lambda|_V$ for a non-zero $\Lambda\in\Hom_H(V^\infty,\psi)$; every
element of $\Hom_{\lieh,L}(V,\psi)$ is continuous and extends to an element of $\Hom_H(V^\infty,\psi)$.
\item[(C4)] Every non-zero element of $\Hom_{\lieh,L}(V,\psi)$, or of $\Hom_H(V^\infty,\psi)$, is non-zero on $B$.
\item[(C5)] The restriction maps $\Hom_H(V^\infty,\psi)\to\Hom_{\lieh,L}(V,\psi)\to\Hom_L(B,\varepsilon)$ are
isomorphisms of one-dimensional spaces, and $\Lambda|_B\neq0$ for every non-zero $\Lambda\in\Hom_H(V^\infty,\psi)$.
\end{itemize}

\subsection{The algebraic core}\label{mult:sec:core}

All algebraic conclusions of Theorem A follow from a condition on the numbers $d_r(\varepsilon)$
alone. We formulate the following.

\begin{proposition}\label{mult:prop:core}
Assume \textup{(R1)}, and that there is $d_0\geq0$ with $d_r(\varepsilon)=0$ for $r\neq d_0$ and
$d_{d_0}(\varepsilon)\leq1$ \textup{(}$d_0$ is unique if $\sum_rd_r(\varepsilon)=1$\textup{)}. Then:
\begin{itemize}
\item[(i)] $\dim\Hom_{\lieh,L}(V,\psi)\leq1$ and $\dim\Hom_H(V^\infty,\psi)\leq1$;
\item[(ii)] $V=\mathrm{Fil}_{d_0}V+W_\psi(V)$, and every element of $\Hom_{\lieh,L}(V,\psi)$ vanishes on
$\mathrm{Fil}_{d_0-1}V$;
\item[(iii)] if $d_0=0$, then \textup{(C0)}, \textup{(C1)}, \textup{(C2)} and \textup{(C4)} hold;
\item[(iv)] if $d_0>0$, then $\Hom_L(B,\varepsilon)=0$, every element of $\Hom_{\lieh,L}(V,\psi)$ and of
$\Hom_H(V^\infty,\psi)$ vanishes on $B$, and $V=B+W_\psi(V)$ if and only if $\Hom_{\lieh,L}(V,\psi)=0$.
\end{itemize}
\end{proposition}

\begin{proof}
By the paragraph following Lemma \ref{mult:lem:productfiltration} the filtration $\mathrm{Fil}_\bullet V$ satisfies
(F1)--(F3), its term of degree $0$ is $B$, and Lemma \ref{mult:lem:graded} applies with $\tau=B$. Let
$Q=V/W_\psi(V)$ and $Q_r$ the image of $\mathrm{Fil}_rV$, $Q_{-1}=0$. By Lemma \ref{mult:lem:graded}\,(i),
$\dim Q_r/Q_{r-1}\leq d_r(\varepsilon)$ for every $r\geq0$, and $Q=\bigcup_rQ_r$. Hence $Q_r=0$ for
$r<d_0$, $Q=Q_{d_0}$ and $\dim Q\leq1$. As $\Hom_{\lieh,L}(V,\psi)$ is the dual of $Q$, and restriction
\eqref{mult:eq:restrictiontoV} is injective, this gives (i) and (ii). If $d_0=0$, then $d_r(\varepsilon)=0$ for $r\geq1$, and $\dim\Hom_L(B,\varepsilon)$, which is $d_r(\varepsilon)$ for
$r=0$, is $\leq1$; this is (C0). Lemma \ref{mult:lem:graded}\,(ii)--(iv) give (C1), (C2) and (C4). If
$d_0>0$, then $\dim\Hom_L(B,\varepsilon)$, which is $d_r(\varepsilon)$ for $r=0$, is $0$, and
$B=\mathrm{Fil}_0V\subseteq \mathrm{Fil}_{d_0-1}V$ maps to $Q_{d_0-1}=0$. Hence every element of
$\Hom_{\lieh,L}(V,\psi)$ vanishes on $B$, and the same holds for every element of $\Hom_H(V^\infty,\psi)$, because
its restriction to $V$ lies in $\Hom_{\lieh,L}(V,\psi)$ (proof of Proposition \ref{mult:prop:multone}). Finally $V=B+W_\psi(V)$ means $Q=Q_0=0$.
\end{proof}

The hypothesis of the proposition concerns only the zeroth Koszul homology of
$\mathrm{gr}\,V$ as an $S(\lieh\cap\lies)$-module. Higher Koszul homology does not enter, and need not
vanish (it does not for the linear periods, Theorem \ref{mult:thm:fj}).

\subsection{The statement}\label{mult:sec:theoremAstatement}

\begin{theorem}[Theorem A]\label{mult:thm:A}
Let $\mathfrak D$, $\psi$, $\varepsilon$ and $\varepsilon'$ be as above.
\begin{itemize}
\item[(1)] Assume \textup{(R1)} and \textup{(G1)}--\textup{(G7)}. Then \textup{(C0)}, \textup{(C1)}, \textup{(C2)}
and \textup{(C4)} hold.
\item[(2)] If in addition \textup{(An)} holds, then \textup{(C3)} and \textup{(C5)} hold.
\item[(3)] Assume \textup{(R1)}, \textup{(G1)}--\textup{(G5)}, \textup{(G6$_{d_0}$)} and \textup{(G7)}. Then
$\dim\Hom_{\lieh,L}(V,\psi)\leq1$, $\dim\Hom_H(V^\infty,\psi)\leq1$, $V=\mathrm{Fil}_{d_0}V+W_\psi(V)$, and every
element of $\Hom_{\lieh,L}(V,\psi)$ vanishes on $\mathrm{Fil}_{d_0-1}V$. If $d_0=0$, then \textup{(C0)}, \textup{(C1)},
\textup{(C2)} and \textup{(C4)} hold; if $d_0>0$, then $\Hom_L(B,\varepsilon)=0$, and \textup{(C1)} holds if and only
if $\Hom_{\lieh,L}(V,\psi)=0$. If in addition \textup{(An)} holds, then $d_0$ is unique, \textup{(C3)} holds, and $d_0=0$ if and only if
$\Hom_L(B,\varepsilon)\neq0$; for $d_0=0$ \textup{(C5)} holds, and for $d_0>0$ every element of
$\Hom_{\lieh,L}(V,\psi)$ vanishes on $B$ and $V\neq B+W_\psi(V)$.
\item[(4)] Assume the hypotheses of \textup{(1)}, and let $(\psi_s,\Lambda_s)_{s\in\CC}$ and $b_0$ be as in
\textup{(An$'$)}. Then $\Lambda_s(b_0)$ does not depend on $s$ and is non-zero.
\item[(5)] Let $\mathfrak D_v$, $v\in S$, be finitely many data satisfying the hypotheses of \textup{(1)}, and
$\mathfrak D$ their product, with $V^\infty=\hat\bigotimes_vV_v^\infty$ as in \eqref{mult:eq:tensorglobalization}.
Then \textup{(C1)}, \textup{(C2)} and \textup{(C4)} hold for $\mathfrak D$. If \textup{(An)} holds for every
$\mathfrak D_v$, then \textup{(C3)} and \textup{(C5)} hold for $\mathfrak D$.
\end{itemize}
\end{theorem}

The hypotheses of (1) and (3) depend on $\psi$ only through $\varepsilon$; in (4) they hold for every
$\psi_s$ at once. In the product (5), $H=\prod_vH_v$, $L=\prod_vL_v$, $B=\bigotimes_vB_v$ and
$\psi=\bigotimes_v\psi_v$.

\begin{proof}
(1) By Proposition \ref{mult:prop:axiomsG}, (G1)--(G6) give $\mathbb H^0(\mathcal X,\mathcal
K_d\otimes\varepsilon'^{-1})^{G_0}=0$ for $d\geq1$, of dimension at most $1$ for $d=0$. By (G7),
$d_r(\varepsilon)=0$ for $r\geq1$ and $d_0(\varepsilon)\leq1$. Proposition \ref{mult:prop:core} with $d_0=0$ gives
the claim.

(2) By (1), $\dim\Hom_{\lieh,L}(V,\psi)\leq1$, so that Proposition \ref{mult:prop:multone} applies and gives
(C3). By (C1) and (C0), Corollary \ref{mult:cor:lines} applies and gives (C5).

(3) By Proposition \ref{mult:prop:axiomsG} with (G6$_{d_0}$), and (G7), $d_r(\varepsilon)=0$ for $r\neq d_0$ and
$d_{d_0}(\varepsilon)\leq1$. Proposition \ref{mult:prop:core} gives the assertions without (An). Under (An),
$\Hom_{\lieh,L}(V,\psi)\neq0$, as it contains $\Lambda|_V$, which is non-zero by density, and (C3) follows from
Proposition \ref{mult:prop:multone}. If $d_0=0$, Corollary \ref{mult:cor:lines} gives (C5), in particular
$\Hom_L(B,\varepsilon)\neq0$. If $d_0>0$, Proposition \ref{mult:prop:core}\,(iv) gives $\Hom_L(B,\varepsilon)=0$, the
vanishing on $B$, and $V\neq B+W_\psi(V)$.

(4) As $\psi_s|_L=\varepsilon$, (1) holds for every $\psi_s$; in particular $V=B+W_{\psi_s}(V)$ for every $s$ and
$\dim\Hom_L(B,\varepsilon)\leq1$. Lemma \ref{mult:lem:family} gives the claim.

(5) By Lemma \ref{mult:lem:localglobal}, $V/W_\psi(V)=\bigotimes_vV_v/W_{\psi_v}(V_v)$, and by (C1) and (C2) at
every $v$ each factor has dimension at most $1$ and is spanned by the image of $B_v$. So $V/W_\psi(V)$ has
dimension at most $1$ and is spanned by the image of $B$, which is (C1) and the first inequality of (C2) for
the $(\lieh,L)$-equivariant functionals. As $L$ is compact, $\dim\Hom_L(B,\varepsilon)=\prod_v\dim
\Hom_{L_v}(B_v,\varepsilon_v)\leq1$. Since each $V_v$ is dense in $V_v^\infty$, the algebraic tensor product $V=\bigotimes_vV_v$ is dense in
$\hat\bigotimes_vV_v^\infty$. Restriction \eqref{mult:eq:restrictiontoV} is therefore injective for $\mathfrak D$,
which gives (C4) and the bound for $\Hom_H(V^\infty,\psi)$ in (C2). If (An) holds at every $v$, with functionals
$\Lambda_v$, the multilinear form $(w_v)_v\mapsto\prod_v\Lambda_v(w_v)$ is continuous on $\prod_vV_v^\infty$, so
$\bigotimes_v\Lambda_v$ extends to a continuous functional $\Lambda$ on the completed projective tensor product. This
extension is non-zero, and it is $H$-equivariant for $\psi$ on the dense subspace $\bigotimes_vV_v^\infty$, hence
everywhere. So (An) holds for
$\mathfrak D$, and Proposition \ref{mult:prop:multone} and Corollary \ref{mult:cor:lines}, applied to $\mathfrak D$,
give (C3) and (C5).
\end{proof}

Part (2) is Proposition \ref{mult:prop:multone}: the analytic content of Theorem A is exactly one non-zero
continuous functional. No bound on the $K$-types of $V$ is proved or used, and the lower bound
$\dim\Hom_L(B,\varepsilon)\geq1$ in (C5) comes from (An) and (C1), not from a branching law. Lemma
\ref{mult:lem:equivariantextension} and the hypothesis $H=L\cdot H^0$ are not needed.

\subsection{On the hypotheses}\label{mult:sec:theoremAhypotheses}

The hypotheses (G1)--(G6) concern the realization variety and the Koszul data only. (R1) provides the
filtration, and (G7) is the only hypothesis that relates $V$ to the geometry. In the applications (G7)
is derived from (R2), (R3), by comparing $(L,\varepsilon)$ on the closed orbit $\mathcal X_Q$ with $G_0$ on its
component $\mathcal X$. When $\mathcal X_Q$ is connected the comparison is formal.

\begin{lemma}\label{mult:lem:G7connected}
Assume \textup{(R1)} and \textup{(R3)}, and that $\mathcal X_Q$ is connected, so that $\mathcal X=\mathcal X_Q$.
Then \textup{(G7)} holds.
\end{lemma}

\begin{proof}
By (R3), $d_r(\varepsilon)=\dim\Hom_L(\mathbb H^0(\mathcal X_Q,\mathcal K^Q_r)\otimes\chi_V|_L,\varepsilon)=
\dim\Hom_L(\mathbb H^0(\mathcal X_Q,\mathcal K^Q_r),\varepsilon')$. Since $\mathcal X_Q$ is projective, the space $\mathbb H^0(\mathcal X_Q,\mathcal K^Q_r)$ is a finite-dimensional
rational $L_\CC$-module on which $L$ acts by restriction. Because $L$ is compact, the dimension above is that of the
$L$-invariants of $\mathbb H^0(\mathcal X_Q,\mathcal K^Q_r)\otimes\varepsilon'^{-1}=\mathbb H^0(\mathcal
X_Q,\mathcal K^Q_r\otimes\varepsilon'^{-1})$. Since $L$ is Zariski dense in $L_\CC$, these coincide with the
$L_\CC$-invariants, which are contained in the $G_0$-invariants because $G_0\subseteq L_\CC$
(section~\ref{mult:sec:datum}).
\end{proof}

If $\mathcal X_Q$ is not connected, the components of $\mathcal X_Q$ which are not in the $L_\CC$-orbit of
$\mathcal X$ contribute to the left hand side of (G7) as well, and (G7) depends on the pair. For the
Rankin--Selberg pair it holds with equality (Lemma \ref{mult:lem:rscomponents}), and likewise for the pairs
$(\GL_m(\RR),\GL_p(\RR)\times\GL_q(\RR))$ (Lemma \ref{mult:lem:symG7}). In (R3) itself only the zeroth Koszul homology enters, so that
(R2) is needed only to compute it, through \eqref{mult:eq:koszulhomology}.

At the complex places of the Rankin--Selberg pair the bound on $d_r(\varepsilon)$ is obtained from an
Euler characteristic instead of a localization (section~\ref{mult:sec:caseRScomplex}). Its algebraic consequences are those of
Proposition \ref{mult:prop:core}. Where the distance of that section vanishes, the localization applies as well (Proposition
\ref{mult:prop:rscomplexlocal}).

\begin{corollary}\label{mult:cor:routeE}
Assume \textup{(R1)} and \textup{(R4)}. Then \textup{(C0)}, \textup{(C1)}, \textup{(C2)} and \textup{(C4)} hold, and if
in addition \textup{(An)} holds, \textup{(C3)} and \textup{(C5)} hold.
\end{corollary}

\begin{proof}
The centre $\liez$ is contained in every Borel subalgebra of $\lieg$, so that $\lies\cap\liez$ maps to zero in
$N$ and acts by zero on $\Gamma(\mathcal Y,\pr^*\Ll)$. By (R1), $\lieh\cap\lies\cap\liez$ acts by zero on
$\mathrm{gr}\,V$, and in the symmetric shape
$\Tor_0^{S(F)}(\mathrm{gr}\,V,\CC)=\mathrm{gr}\,V/(\lieh\cap\lies)\mathrm{gr}\,V$. In the shape (b), $F=\lies_{H'}$
acting through $x\mapsto(x,-x)$, the automorphism of $\mathrm{gr}\,V$ which is $(-1)^j$ on
$\mathrm{gr}_i\otimes\mathrm{gr}_j$ (section~\ref{mult:sec:hypothesesA}) identifies $\Tor_0^{S(F)}(\mathrm{gr}\,V,\CC)$
with $\mathrm{gr}\,V/(\lieh\cap\lies)\mathrm{gr}\,V$, preserving the degree and the action of $L$. In either case
the $(L,\varepsilon)$-isotypic Hilbert series of $\Tor_0^{S(F)}(\mathrm{gr}\,V,\CC)$ is $\sum_rd_r(\varepsilon)q^r$,
which is $1$ by (R4). Proposition \ref{mult:prop:core} with $d_0=0$,
and Proposition \ref{mult:prop:multone} and Corollary \ref{mult:cor:lines} as in the proof of Theorem
\ref{mult:thm:A}\,(2), give the claim.
\end{proof}

The vanishing of $\Tor_i^{S(F)}(\mathrm{gr}\,V,\CC)$ for $i\geq1$ in (R4) is not used in the proof; it is what
allows the Hilbert series of $\Tor_0$ to be computed as an Euler characteristic. If instead the Hilbert
series is $q^\delta$ with $\delta>0$, Proposition \ref{mult:prop:core} applies with $d_0=\delta$: then
$\dim\Hom_{\lieh,L}(V,\psi)\leq1$, and under (An) every element of $\Hom_{\lieh,L}(V,\psi)$ is continuous and
vanishes on $B$, and (C1), (C4) fail.

\subsection{Two consequences}\label{mult:sec:theoremAconsequences}

The first consequence separates, for a given character, the continuity of all equivariant functionals
from their existence.

\begin{corollary}\label{mult:cor:ACexistence}
Assume $\dim\Hom_{\lieh,L}(V,\psi)\leq1$. Then every element of $\Hom_{\lieh,L}(V,\psi)$ is
continuous if and only if $\Hom_{\lieh,L}(V,\psi)=0$ or \textup{(An)} holds.
\end{corollary}

\begin{proof}
If (An) holds, Proposition \ref{mult:prop:multone} applies. Conversely, if $0\neq\eta\in\Hom_{\lieh,L}(V,\psi)$ is continuous, its extension to $V^\infty$ is non-zero, and it
is $H$-equivariant by Lemma \ref{mult:lem:equivariantextension} (which applies with $L=H\cap K$ by the remark
following
it); this gives (An).
\end{proof}

Thus where the bound $\dim\Hom_{\lieh,L}(V,\psi)\leq1$ and the existence of a non-zero
$(\lieh,L)$-equivariant functional are known, a hypothesis of automatic continuity at $\psi$ is equivalent
to the existence of one non-zero continuous functional for $\psi$. For the symmetric pairs
$(\Sp_{2n}(\RR),\GL_n(\RR))$ and $\psi=|\det|^s\sgn(\det)^e$ with $s\neq0$ this is the form in which
the automatic continuity enters in section~\ref{mult:sec:caseSp}.

The second consequence is an obstruction: where the invariants of the Koszul homology are known
not to be concentrated in degree $0$, the positivity (G5) fails at some orbit, whatever the cocharacters.

\begin{proposition}\label{mult:prop:obstruction}
Assume \textup{(K)}, \textup{(G1)}, $Z_{y_0}=R_{y_0}=0$ and $S_0$ finite, and that
$\mathbb H^{-i}(\mathcal X,\mathcal K_d\otimes\varepsilon'^{-1})^{G_0}\neq0$ for some $(i,d)\neq(0,0)$. Then for
every choice of tori $T_{\mathcal C}$ and cocharacters $\varphi_{\mathcal C}$ at the non-open orbits for which
\textup{(G2)}--\textup{(G4)} hold, \textup{(G5)} fails at some non-open orbit.
\end{proposition}

\begin{proof}
If (G5) held as well, Proposition \ref{mult:prop:axiomsG} would give $\mathbb H^{-i}(\mathcal X,\mathcal
K_d\otimes\varepsilon'^{-1})^{G_0}\cong\mathbb H^{-i}(S_0,\mathcal K_d(y_0)\otimes\varepsilon'^{-1})$. As $S_0$ is finite,
the latter is the space of $S_0$-invariants of $H^{-i}(\mathcal K_d(y_0)\otimes\varepsilon'^{-1})$, which by
Proposition \ref{mult:prop:openorbitterm}, applied to the twisted complex with $Z_{y_0}=R_{y_0}=0$, vanishes
unless $i=d=0$.
\end{proof}

For the Rankin--Selberg pair at a real place, with $n\geq2$ and parameters at positive distance in the
sense of Remark \ref{mult:rmk:rsrealrange}, the hypothesis of the proposition holds with $i=0$ and some $d\geq1$
(Proposition \ref{mult:prop:rsrealfailure}), and the method of Theorem A does not reach these parameters. In the range
$(\mathrm R_n)$ of Remark \ref{mult:rmk:rsrealrange} the Euler characteristic of the invariant Koszul homology is
moreover a non-constant monomial, by the Euler identity of Proposition \ref{mult:prop:rsrealeuler}.

\begin{remark}\label{mult:rmk:Anotidentify}
Theorem A bounds $\Hom_{\lieh,L}(V,\psi)$ and, with (An), identifies it with the line spanned by $\Lambda|_V$.
It says nothing about a given element of $\Hom_{\lieh,L}(V,\psi)$, for instance whether the cohomologically
induced functional $\eta_{\lieh,0}$ of \cite[section~\xnum{ind:sec:etaconstruction}{2.5.2}]{indfunct} is non-zero, nor about the
normalization of $\Lambda$. For the Rankin--Selberg pair both questions are answered in \cite[sections~\xnum{ind:sec:theoremN}{5.3} and~\xnum{ind:sec:continuityRS}{6.7}]{indfunct}.
\end{remark}

\subsection{Partial flag varieties}\label{mult:sec:theoremAq}

The modules $A_\lieq(\lambda)$ for a $\theta$-stable parabolic subalgebra $\lieq$ which is not a Borel subalgebra are
realized on the closed orbit $Q_\lieq$ in the variety $\mathcal X_\lieq$ of parabolic subalgebras conjugate to $\lieq$
(section~\ref{mult:sec:hodge}), not on a closed orbit in the flag variety. Theorem A holds in this setting, with the
same proof.

Let $\lieq$ be a $\theta$-stable parabolic subalgebra as in section~\ref{mult:sec:hodge}, and let $H$ be of the symmetric
shape (a). By a {\em datum on $\mathcal X_\lieq$} we mean a datum $\mathfrak D=(G,H,L,\psi,V,B,\mathcal X)$ as in section
\ref{mult:sec:datum}, except that $\mathcal X$ is a connected component of $Q_\lieq$, with $G_0=L^0_\CC$ or the stabilizer
of $\mathcal X$ in $L_\CC$; in the Koszul data (K) of section~\ref{mult:sec:axiomsG} and in the hypotheses (R1)--(R3) of
section~\ref{mult:sec:hypothesesA}, $\mathcal X_\lieg$, $\mathcal X_Q$, $\mathcal Y$ and $N$ are replaced by $\mathcal X_\lieq$,
$Q_\lieq$, $\mathcal Y_\lieq=T^*_{Q_\lieq}\mathcal X_\lieq$ and $N_\lieq$, and $\Ll$ is a $K_\CC$-equivariant line bundle
on $Q_\lieq$. For $\lieq=\lieb$ this is the datum of section~\ref{mult:sec:datum}.

\begin{lemma}\label{mult:lem:bigcellq}
Lemma \ref{mult:lem:bigcell} holds for $\mathcal X$ a partial flag variety $M/P$ of a connected reductive group $M$ over
$\CC$, with $B_y$, $T_{B_y}$ and $\lieu_y^-$ replaced by the stabilizer $P_y$ of $y$, a maximal torus $T_{P_y}$ of $P_y$, and
the nilpotent radical $\lieu_y^-$ of the parabolic subalgebra opposite to $\Lie P_y$ with respect to the Levi factor
of $P_y$ containing $T_{P_y}$.
\end{lemma}

\begin{proof}
A maximal torus of $P_y$ lies in a unique Levi factor of $P_y$. Let $U_y^-$ be the unipotent subgroup with Lie algebra $\lieu_y^-$. Then $w\mapsto\exp(w)y$ is an open immersion of
$\lieu_y^-$ onto the big cell $U_y^-y$ through $y$; it is equivariant for $T_{P_y}$ acting on $\lieu_y^-$ by $\Ad$,
and its differential at $0$ is the isomorphism $\lieu_y^-\cong T_y\mathcal X$. The
rest of the proof of Lemma \ref{mult:lem:bigcell} applies unchanged.
\end{proof}

\begin{theorem}[Theorem A$_\lieq$]\label{mult:thm:Aq}
Let $\mathfrak D$ be a datum on $\mathcal X_\lieq$, with Koszul data \textup{(K)}, $\psi$, $\varepsilon$ and
$\varepsilon'$ as at the beginning of this section. Then Proposition \ref{mult:prop:axiomsG}, Proposition
\ref{mult:prop:core}, Theorem \ref{mult:thm:A} and Corollary \ref{mult:cor:ACexistence} hold for $\mathfrak D$, and so does
Lemma \ref{mult:lem:G7connected} if $Q_\lieq$ is connected. At a non-open orbit $\mathcal C\ni y$, \textup{(G3)} holds
for every torus $T_{\mathcal C}\subseteq S_{\mathcal C}^0\cap T_{P_y}$, $T_{P_y}$ a maximal torus of the stabilizer $P_y$ of $y$ in
$K^0_\CC$.
\end{theorem}

\begin{proof}
Sections~\ref{mult:sec:localizationtheorem}--\ref{mult:sec:slices} are formulated for an arbitrary smooth irreducible
$G_0$-variety, and Proposition \ref{mult:prop:axiomsG} combines them with (G1)--(G6) and the Koszul data (K); the
lemmas of section~\ref{mult:sec:slices} are sufficient conditions for (G1) and (G3). Proposition \ref{mult:prop:core},
Theorem \ref{mult:thm:A} and Corollary \ref{mult:cor:ACexistence} use $V$ only through the filtration of (R1), the numbers
$d_r(\varepsilon)$ and (G7), and sections~\ref{mult:sec:multone} and~\ref{mult:sec:gradedcriterion} do not involve
$\mathcal X$. The flag variety enters explicitly at four places, and each has its counterpart on $\mathcal X_\lieq$.
First, Lemma \ref{mult:lem:bigcell} gives (G3); here Lemma \ref{mult:lem:bigcellq} applies with $M=K^0_\CC$, of which
$\mathcal X$ is a partial flag variety (section~\ref{mult:sec:hodge}), and $\Phi=\mathcal Y_\lieq|_{\mathcal X}\subseteq\mathcal
X\times\lies$. Second, Lemma \ref{mult:lem:symfinite}, which gives (G1), is stated for partial flag varieties. Third,
the derivation of (R3) from (R1) and (R2) in section~\ref{mult:sec:hypothesesA} uses that $\lieh\cap\lies\cap\liez$ maps to zero
in $N$, and \eqref{mult:eq:koszulhomology} on the closed orbit: the centre $\liez$ lies in every parabolic subalgebra, so
that $\lies\cap\liez\subseteq\lies\cap\lieq_y$ maps to zero in $N_{\lieq,y}=\lies/(\lies\cap\lieq_y)$, and (R2) gives ($\Gamma$) on
$Q_\lieq$. Fourth, the proof of Lemma \ref{mult:lem:G7connected} uses only that the closed orbit is projective and
connected and that $G_0\subseteq L_\CC$, which holds for $Q_\lieq$ if it is connected.
\end{proof}

Corollary \ref{mult:cor:routeE} is not included. For $A_\lieq(\lambda)$ with $\lambda$ admissible and integral and $\Mm$ of rank one, hypotheses (R1) and (R2) are
supplied by Theorem \ref{mult:thm:hodge}\,(ii), (iii) (which are stated for $\mathcal X_\lieq$) and
Theorem \ref{mult:thm:realization}. If $Q_\lieq$ is not connected, (G7) depends on the pair, as for $\lieq=\lieb$
(section~\ref{mult:sec:theoremAhypotheses}). The theorem is applied in section~\ref{mult:sec:caseSp}.
\endgroup

\begingroup\emergencystretch=3em
\section{The Gan--Gross--Prasad shape}\label{mult:sec:ggpshape}

In this section $\mathfrak D$ has the shape (b) of section~\ref{mult:sec:datum}. The hypotheses (G4) and (G5)
of Theorem A are conditions on four representations of a torus $T_{\mathcal C}$ at every non-open orbit
$\mathcal C$ of $G_0$ on $\mathcal X$. We show that these four representations are the two $\theta$-graded
pieces of two objects attached to the orbit of the complexification of $H'$ through a point of $\mathcal C$ in
the full flag variety: its conormal fibre and its stabilizer (Theorem \ref{mult:thm:U}). Then (LP$'$) at $\mathcal C$
becomes a condition on the weights of a complex orbit, and (M$^+$) the condition that one weight lies
outside a polyhedral cone (Corollary \ref{mult:cor:cone}). The theorem does not produce the cocharacters; what
remains is formulated as a conjecture (section~\ref{mult:sec:conjectureU}), and we show that a natural expectation on the
parameters is false (Proposition \ref{mult:prop:Ubfails}). In section~\ref{mult:sec:unitary} we apply
Theorem A to the unitary groups.

\subsection{The setting}\label{mult:sec:ggpsetting}

Let $G=G'\times H'$, $H=\Delta H'$, with $H'\subseteq G'$ a closed $\theta$-stable reductive subgroup, both of
Harish-Chandra class. Let $K'=G'^\theta$, $L'=H'\cap K'$, so that $K=K'\times L'$ and $L=H\cap K=\Delta L'$. We write
$\lieg'=\liek'\oplus\lies'$ and $\lieh'=\liel'\oplus\lies_{H'}$ for the Cartan decompositions of the complexified
Lie algebras, so that $\liel'=\lieh'\cap\liek'$ and $\lies_{H'}=\lieh'\cap\lies'$. We fix:
\begin{itemize}
\item[(U0)] a non-degenerate invariant symmetric bilinear form $\langle\cdot,\cdot\rangle$ on $\lieg'$ which is
$\theta$-invariant and whose restriction to $\lieh'$ is non-degenerate.
\end{itemize}
On $\lieh'$ we use the restricted form. Let $\lieh'^\perp$ be the orthogonal complement of $\lieh'$ in $\lieg'$ and $\pr:\lieg'\to\lieh'$ the orthogonal
projection. Then $\lieh'^\perp$ is $\theta$- and $L'$-stable, and $\pr$ is $\theta$- and $L'$-equivariant. Condition
(U0) holds for the trace forms of the general linear, unitary and orthogonal groups.

Let $\lieb_\pi\subseteq\lieg'$ and $\lieb_\sigma\subseteq\lieh'$ be $\theta$-stable Borel subalgebras. Let $Q_\pi$ be
the $K'_\CC$-orbit of $\lieb_\pi$ in the flag variety $\mathcal X_{\lieg'}$, let $Q_\sigma$ be the $L'_\CC$-orbit of
$\lieb_\sigma$ in the flag variety $\mathcal X_{\lieh'}$, and let $Q_\pi^0$ and $Q_\sigma^0$ be the components of
$\lieb_\pi$ and $\lieb_\sigma$. Put
$$
\mathcal X_\lieg=\mathcal X_{\lieg'}\times\mathcal X_{\lieh'},\qquad\mathcal X_Q=Q_\pi\times Q_\sigma,\qquad\mathcal
X=Q_\pi^0\times Q_\sigma^0,
$$
with $G_0=L^0_\CC$ acting diagonally. A point $y=(y_\pi,y_\sigma)$ of $\mathcal X_\lieg$ is a pair of Borel
subalgebras $\lieb_{y_\pi}\subseteq\lieg'$ and $\lieb_{y_\sigma}\subseteq\lieh'$, with nilradicals $\lieu_{y_\pi}$
and $\lieu_{y_\sigma}$. For $y\in\mathcal X_Q$ both are $\theta$-stable, as $K_\CC$ commutes with $\theta$. Let $H'_\CC$ be the connected subgroup of
$\Int(\lieg')\times\Int(\lieh')$ with Lie algebra $\{(\ad x,\ad x):x\in\lieh'\}$, acting on $\mathcal X_\lieg$; the
image of $G_0$ lies in $H'_\CC$. For $y\in\mathcal X_\lieg$ we write $H'_\CC y$ for its orbit and
$$
\lieh'_y\;=\;\lieh'\cap\lieb_{y_\pi}\cap\lieb_{y_\sigma}
$$
for the Lie algebra of its stabilizer; strictly, the Lie algebra of $H'_\CC$ is $\lieh'/(\liez(\lieh')\cap\liez(\lieg'))$
and that of the stabilizer the image of $\lieh'_y$, but $\liez(\lieh')\cap\liez(\lieg')=0$ in all cases considered
below. The Koszul data (K) are those of section~\ref{mult:sec:axiomsG}. Here
$N=N_{\mathcal X_Q/\mathcal X_\lieg}|_{\mathcal X}$ has fibres
$N_y=\lies'/(\lies'\cap\lieb_{y_\pi})\oplus\lies_{H'}/(\lies_{H'}\cap\lieb_{y_\sigma})$, $\Phi=N^\vee$, and
$F=\lies_{H'}$ maps to $N$ by $x\mapsto(x,-x)$. We use $R_y$ and $Z_y$ as in section~\ref{mult:sec:koszuldata}. At $y\in\mathcal C$ we
use $S_{\mathcal C}$, $T_{\mathcal C}\subseteq S_{\mathcal C}^0$, $\lieu_{\mathcal C}$ and $N_{\mathcal C}=T_y\mathcal X/T_y\mathcal C$ as in
section~\ref{mult:sec:localizationtheorem}. The torus $T_{\mathcal C}$ fixes $y$ and acts on $\lieg'$ through
$L'_\CC\subseteq K'_\CC$; it preserves $\lieh'$, $\lieh'^\perp$, $\liek'$, $\lies'$, $\lieb_{y_\pi}$ and
$\lieb_{y_\sigma}$, and $\pr$ is $T_{\mathcal C}$-equivariant.

The invariant forms identify $(\lieg'/\lieb_{y_\pi})^*$ with $\lieu_{y_\pi}$ and $(\lieh'/\lieb_{y_\sigma})^*$ with
$\lieu_{y_\sigma}$, $\theta$- and $T_{\mathcal C}$-equivariantly, as $\lieb^\perp=\lieu$ for every Borel subalgebra.
We put
$$
\Xi_y\;=\;\{\xi\in\lieu_{y_\pi}:\pr(\xi)\in\lieu_{y_\sigma}\},
$$
a $\theta$-stable subspace, as $\pr$ is $\theta$-equivariant and $\lieu_{y_\pi}$, $\lieu_{y_\sigma}$ are $\theta$-stable.

We call $\mathfrak D$ {\em strongly tempered} if $\dim\lieh'=\dim\mathcal X_{\lieg'}+\dim\mathcal X_{\lieh'}$; we use
the term for this numerical condition only. It holds
for $(\GL_{n+1},\GL_n)$, $(\U_{n+1},\U_n)$ and $(\mathrm{SO}_{n+1},\mathrm{SO}_n)$, over $\RR$ and over $\CC$. The
dimension of a flag variety is half the dimension of the group minus half its rank. So twice the sum of the
dimensions of the two flag varieties is $n(n+1)+n(n-1)=2n^2$ for the general linear and unitary groups, and
$n(n+1)/2+n(n-1)/2-\lfloor(n+1)/2\rfloor-\lfloor n/2\rfloor=n(n-1)$ for the orthogonal groups, which is in each case
twice $\dim\lieh'$.

\subsection{Theorem U}\label{mult:sec:thmU}

\begin{theorem}[Theorem U]\label{mult:thm:U}
Assume \textup{(U0)}. Let $\mathcal C$ be a $G_0$-orbit in $\mathcal X$ and $y\in\mathcal C$. Then $\lieh'_y$ is
$\theta$-stable, and:
\begin{itemize}
\item[(1)] $\lieh'_y\cap\liel'=\Lie S_{\mathcal C}$ and $\lieh'_y\cap\lies_{H'}=R_y$;
\item[(2)] $T_{\mathcal C}$-equivariantly, $N_{\mathcal C}^*\cong\Xi_y\cap\liek'$ and $Z_y\cong\Xi_y\cap\lies'$;
\item[(3)] $\xi\mapsto(\xi,-\pr\xi)$ is a $T_{\mathcal C}$-equivariant isomorphism of $\Xi_y$ onto the conormal fibre
$(T^*_{H'_\CC y}\mathcal X_\lieg)_y\subseteq\lieu_{y_\pi}\oplus\lieu_{y_\sigma}=T_y^*\mathcal X_\lieg$.
\end{itemize}
In particular $N_{\mathcal C}^*\oplus Z_y\cong(T^*_{H'_\CC y}\mathcal X_\lieg)_y$ and $\Lie S_{\mathcal C}\oplus R_y=\lieh'_y$, as
$T_{\mathcal C}$-modules.
\end{theorem}

\begin{proof}
As $\lieb_{y_\pi}$, $\lieb_{y_\sigma}$ and $\lieh'$ are $\theta$-stable, so is $\lieh'_y$. (1) The stabilizer of
$y_\pi$ in $\lieg'$ is $\lieb_{y_\pi}$, and likewise for $y_\sigma$; $G_0$ acts through $L_\CC$, with Lie algebra
$\liel'$ embedded diagonally, so that $\Lie S_{\mathcal C}=\liel'\cap\lieb_{y_\pi}\cap\lieb_{y_\sigma}$. The kernel of
$F=\lies_{H'}\to N_y$, $x\mapsto(x,-x)$, is $\lies_{H'}\cap\lieb_{y_\pi}\cap\lieb_{y_\sigma}$.

(2) As $\lieb_{y_\pi}$ is $\theta$-stable, $\lieg'/\lieb_{y_\pi}=\liek'/(\liek'\cap\lieb_{y_\pi})\oplus
\lies'/(\lies'\cap\lieb_{y_\pi})$, and the form, for which $\liek'\perp\lies'$, identifies the duals of the two
summands with $\lieu_{y_\pi}\cap\liek'$ and $\lieu_{y_\pi}\cap\lies'$; likewise for $\lieh'$ and $y_\sigma$. The first
summands form $T_y\mathcal X$, the tangent space of the closed orbit, and the second ones $N_y$. The tangent space
$T_y\mathcal C$ is the image of $\liel'$ under $x\mapsto(x,x)$; its annihilator in
$T_y^*\mathcal X=(\lieu_{y_\pi}\cap\liek')\oplus(\lieu_{y_\sigma}\cap\liel')$ consists of the pairs $(\xi_1,\xi_2)$ with
$\langle\xi_1,x\rangle+\langle\xi_2,x\rangle=0$ for $x\in\liel'$. As $\pr$ maps $\liek'$ to $\liel'$ and $\lies'$ to
$\lies_{H'}$, this means $\xi_2=-\pr\xi_1$, so that $N_{\mathcal C}^*=\{(\xi,-\pr\xi):\xi\in\Xi_y\cap\liek'\}$.
Similarly $Z_y=\ker(\Phi_y\to F^*)$ consists of the $(\xi_1,\xi_2)\in N_y^*=(\lieu_{y_\pi}\cap\lies')\oplus
(\lieu_{y_\sigma}\cap\lies_{H'})$ with $\langle\xi_1,x\rangle-\langle\xi_2,x\rangle=0$ for $x\in\lies_{H'}$, that is,
$\xi_2=\pr\xi_1$; so $Z_y=\{(\xi,\pr\xi):\xi\in\Xi_y\cap\lies'\}$. These maps are $T_{\mathcal C}$-equivariant.

(3) The tangent space of $H'_\CC y$ at $y$ is the image of $\lieh'$ under $x\mapsto(x,x)$ in
$T_y\mathcal X_\lieg=\lieg'/\lieb_{y_\pi}\oplus\lieh'/\lieb_{y_\sigma}$. Its annihilator in
$\lieu_{y_\pi}\oplus\lieu_{y_\sigma}$ consists of the $(\xi_1,\xi_2)$ with $\langle\pr\xi_1+\xi_2,x\rangle=0$ for all
$x\in\lieh'$, that is, $\xi_2=-\pr\xi_1$, by the non-degeneracy of the form on $\lieh'$; and then $\xi_1\in\Xi_y$.
\end{proof}

The signs in (2) are those of the map $F\to N$ of section~\ref{mult:sec:axiomsG}; they do not affect the
weights. Thus $N_{\mathcal C}^*$ and $Z_y$ are the $\liek'$- and $\lies'$-parts of one $\theta$-stable space, the conormal
fibre of the $H'_\CC$-orbit of $y$ in $\mathcal X_\lieg$, and $\Lie S_{\mathcal C}$ and $R_y$ are the $\liel'$- and
$\lies_{H'}$-parts of the Lie algebra of its stabilizer. The real form enters only through $\theta$. For
$G'=\GL_{n+1}(\RR)$, $H'=\GL_n(\RR)$ the description (2) of $N_{\mathcal C}^*$ and $Z_y$ is the one used in section
\ref{mult:sec:caseRSreal} (Lemma \ref{mult:lem:rscompression}), and for the unitary groups it is the one of section
\ref{mult:sec:caseunitary} (Proposition \ref{mult:prop:ggpblocks}).

\subsection{Consequences}\label{mult:sec:Uconsequences}

For a non-open orbit $\mathcal C\ni y$ put
$$
\mathfrak A_{\mathcal C}=\mathrm{wt}\,\Xi_y,\qquad \mathfrak B_{\mathcal C}=\mathrm{wt}(R_y\oplus\lieu_{\mathcal C}),
$$
the multisets of $T_{\mathcal C}$-weights in $X^*(T_{\mathcal C})$, and let $\nu_{\mathcal C}=\mathrm{wt}\,\Ll'_y-\mathrm{wt}\det
N_{\mathcal C}^*-\mathrm{wt}\det Z_y$ be as in section~\ref{mult:sec:localcondition}. By Theorem \ref{mult:thm:U}, $\mathfrak A_{\mathcal C}$ is the union of the weights of $N_{\mathcal C}^*$ and of $Z_y$,
and
$$
\nu_{\mathcal C}\;=\;\mathrm{wt}\big(\Ll'\otimes\det N_{H'_\CC y/\mathcal X_\lieg}\big)_y,
$$
where $N_{H'_\CC y/\mathcal X_\lieg}$ is the normal bundle of the orbit. For a twist by a character $\varepsilon'$ of
$G_0$, $\mathrm{wt}\,\Ll'_y$ is replaced by $\mathrm{wt}\,\Ll'_y-\varepsilon'|_{T_{\mathcal C}}$ (section
\ref{mult:sec:localcondition}). We say that (LP$^+_{\mathcal C}$) holds if there is $\varphi\in X_*(T_{\mathcal C})$ satisfying
(a)--(d) of Definition \ref{mult:def:lp} and (M$^+$) at $\mathcal C$.

\begin{corollary}\label{mult:cor:cone}
Assume \textup{(U0)}, and let $\mathcal C$ be a non-open orbit.
\begin{itemize}
\item[(i)] $\varphi\in X_*(T_{\mathcal C})$ satisfies \textup{(a)--(d)} of Definition \ref{mult:def:lp} if and only if
$\langle\varphi,\alpha\rangle>0$ for $\alpha\in \mathfrak A_{\mathcal C}$ and $\langle\varphi,\beta\rangle\geq0$ for $\beta\in
\mathfrak B_{\mathcal C}$. If $S_{\mathcal C}^0=T_{\mathcal C}\ltimes U_{\mathcal C}$, then $\lieh'_y=\liet_{\mathcal C}\oplus\lieu_{\mathcal C}\oplus R_y$,
and \textup{(c), (d)} say $\varphi\geq0$ on all weights of $\lieh'_y$.
\item[(ii)] There is $\varphi$ satisfying \textup{(a)--(d)} if and only if there is no relation
$\sum_\alpha c_\alpha\alpha+\sum_\beta d_\beta\beta=0$ with $c_\alpha,d_\beta\in\QQ_{\geq0}$ and $(c_\alpha)_\alpha\neq0$, the
sums running over $\mathfrak A_{\mathcal C}$ and $\mathfrak B_{\mathcal C}$.
\item[(iii)] If there is no relation as in \textup{(ii)}, then \textup{(LP$^+_{\mathcal C}$)} holds if and only if $\nu_{\mathcal C}$ does not
lie in the cone $\mathrm{cone}(\mathfrak A_{\mathcal C}\cup \mathfrak B_{\mathcal C})\subseteq X^*(T_{\mathcal C})\otimes\QQ$ spanned by
$\mathfrak A_{\mathcal C}\cup \mathfrak B_{\mathcal C}$ with non-negative coefficients.
\item[(iv)] There is $\varphi$ satisfying \textup{(a)--(d)} and \textup{(M)} if and only if \textup{(ii)} holds with
$\mathfrak B_{\mathcal C}$ replaced by $\mathfrak B_{\mathcal C}\cup\{-\mathrm{wt}\,\Ll'_y\}$.
\end{itemize}
\end{corollary}

\begin{proof}
(i) is Theorem \ref{mult:thm:U}\,(2) and (1); under the hypothesis, $\Lie S_{\mathcal C}=\liet_{\mathcal C}\oplus\lieu_{\mathcal C}$, on
whose first summand every weight is $0$. The remaining assertions are linear algebra over $\QQ$, since cocharacters are the integral points of the dual of
$X^*(T_{\mathcal C})\otimes\QQ$ and every rational solution has a positive multiple which is integral. We use Farkas' lemma: a vector outside a finitely generated cone $P$ is
separated from it by a linear form which is $\geq0$ on $P$ and $<0$ on the vector. (ii) A relation as in (ii)
excludes $\varphi$, by pairing. Conversely, if there is no such relation, then $-\alpha\notin\mathrm{cone}(\mathfrak A_{\mathcal
C}\cup \mathfrak B_{\mathcal C})$ for every $\alpha\in \mathfrak A_{\mathcal C}$, as $\alpha+\sum c_{\alpha'}\alpha'+\sum d_\beta\beta=0$ would be
such a relation; Farkas' lemma gives $\varrho_\alpha\geq0$ on $\mathfrak A_{\mathcal C}\cup \mathfrak B_{\mathcal C}$ with
$\langle\varrho_\alpha,\alpha\rangle>0$, and $\sum_\alpha\varrho_\alpha$, scaled, is a $\varphi$ (for $\mathfrak A_{\mathcal C}$ empty
take $\varphi=0$). (iii) If $\varphi$ satisfies (a)--(d) and (M$^+$), it is $\geq0$ on the cone and $<0$ on
$\nu_{\mathcal C}$. Conversely, if $\nu_{\mathcal C}$ is not in the cone, Farkas' lemma gives $\varrho\geq0$ on
$\mathfrak A_{\mathcal C}\cup \mathfrak B_{\mathcal C}$, which by Theorem \ref{mult:thm:U}\,(2) are the weights of $N_{\mathcal C}^*$, $Z_y$, $R_y$ and
$\lieu_{\mathcal C}$, with $\langle\varrho,\nu_{\mathcal C}\rangle<0$, and after scaling $\langle\varrho,\nu_{\mathcal C}\rangle\leq-1$;
for $\varphi_1$ as in (ii), $\varphi_1+k\varrho$ satisfies (a)--(d) and (M$^+$) for $k$ large, by the paragraph
following Lemma \ref{mult:lem:mplus}. (iv) (M) is the condition $\langle\varphi,-\mathrm{wt}\,\Ll'_y\rangle\geq0$, and the
argument of (ii) applies.
\end{proof}

For fixed $\mathcal C$, $\nu_{\mathcal C}$ depends affinely on the parameters of $\pi$, $\sigma$ and $\varepsilon'$ through
$\mathrm{wt}\,\Ll'_y$, while $\mathfrak A_{\mathcal C}$ and $\mathfrak B_{\mathcal C}$ do not depend on them. So the set of parameters for which
(LP$^+_{\mathcal C}$) holds is the preimage of the complement of a polyhedral cone under an affine map, and the set
for which (G4) and (G5) hold, in the form (M$^+$), is the intersection of these over the non-open orbits. It is
not convex in general.

At the open orbit the same description gives the terms of (G6).

\begin{corollary}\label{mult:cor:openorbitU}
Assume \textup{(U0)} and \textup{(G1)}, and let $y_0$ lie in the open orbit. Then $\Lie S_0=\lieh'_{y_0}\cap\liel'$,
$R_{y_0}=\lieh'_{y_0}\cap\lies_{H'}$, $Z_{y_0}\cong\Xi_{y_0}\cap\lies'$ and $\Xi_{y_0}\cap\liek'=0$. Put
$e=\dim\lies_{H'}-\mathrm{rk}\,N$. Then
$$
e\;=\;(\dim\lieh'-\dim\mathcal X_\lieg)-\dim S_0,\qquad\dim Z_y-\dim R_y=-e\quad\mbox{for every }y\in\mathcal X.
$$
If $\mathfrak D$ is strongly tempered, then:
\begin{itemize}
\item[(i)] $\dim Z_y-\dim R_y=\dim S_0$ for every $y\in\mathcal X$; in particular $\dim S_0>0$ implies
$Z_{y_0}\neq0$;
\item[(ii)] the following are equivalent: $S_0$ is finite and $Z_{y_0}=0$; $S_0$ is finite and $R_{y_0}=0$; the
orbit $H'_\CC y_0$ is open in $\mathcal X_\lieg$ with finite stabilizer; and then $Z_{y_0}=R_{y_0}=0$;
\item[(iii)] $\dim S_0=\frac12(\dim\lies'-\dim\lies_{H'}-a'-a_{H'})$, where $a'$, $a_{H'}$ are the dimensions of the
$(-1)$-eigenspaces of $\theta$ in $\theta$-stable Cartan subalgebras of $\lieb_\pi$, $\lieb_\sigma$.
\end{itemize}
\end{corollary}

\begin{proof}
The first assertions are Theorem \ref{mult:thm:U} for the open orbit, where $N_{\mathcal C}=0$. The exact sequence
$0\to R_y\to F\to N_y\to Z_y^*\to0$ gives $\dim Z_y-\dim R_y=\mathrm{rk}\,N-\dim\lies_{H'}=-e$. As $\mathcal X$ has an
open $G_0$-orbit with stabilizer $S_0$, $\dim\mathcal X=\dim\liel'-\dim S_0$, and $\mathrm{rk}\,N=\dim\mathcal
X_\lieg-\dim\mathcal X$; with $\dim\lieh'=\dim\liel'+\dim\lies_{H'}$ this gives the formula for $e$. (i) is the case
$\dim\lieh'=\dim\mathcal X_\lieg$. (ii) By (i) the first two conditions are equivalent. By Theorem
\ref{mult:thm:U}\,(1), $\lieh'_{y_0}=0$ if and only if $\Lie S_0=0$ and $R_{y_0}=0$; and $\lieh'_{y_0}=0$ means that
$H'_\CC y_0$ has dimension $\dim\lieh'=\dim\mathcal X_\lieg$, that is, is open with finite stabilizer. (iii) For a
$\theta$-stable Borel subalgebra $\lieb=\liec\oplus\lieu$ of a reductive Lie algebra $\lieg$, $\liec$ $\theta$-stable
with $(-1)$-eigenspace $\liea$, the form identifies $\lieu^-$ with $\lieu^*$ $\theta$-equivariantly, so that
$\dim(\lieu\cap\lies)=\dim(\lieu^-\cap\lies)$ and $\dim(\lieb\cap\lies)=\frac12(\dim\lies+\dim\liea)$. Now
$\dim S_0=\dim\liel'-\dim Q_\pi-\dim Q_\sigma$, and $\dim Q_\sigma=\dim\liel'-\dim(\lieb_\sigma\cap\liel')$, so that
$$
\dim S_0\;=\;\dim(\lieb_\sigma\cap\liel')-\dim Q_\pi\;=\;\dim\lieb_\sigma-\dim(\lieb_\sigma\cap\lies_{H'})-\dim\mathcal
X_{\lieg'}+\dim\lies'/(\lies'\cap\lieb_\pi).
$$
As $\dim\lieb_\sigma=\dim\lieh'-\dim\mathcal X_{\lieh'}=\dim\mathcal X_{\lieg'}$ in the strongly tempered case,
this is $\frac12(\dim\lies'-a')-\frac12(\dim\lies_{H'}+a_{H'})$.
\end{proof}

For $\lieb$ $\theta$-stable the Cartan subalgebra $\liec$ is fundamental, so that $a'$ and $a_{H'}$ are the split
ranks of the fundamental Cartan subalgebras. In the following cases (G1) holds by Remark \ref{mult:rmk:strongGelfand}, and the formula (iii) gives the following
values, with $\lies$ including the centre for the general linear groups.
\begin{center}
\begin{tabular}{llll}
$G'\times H'$&$\dim\lies'-\dim\lies_{H'}$&$a'+a_{H'}$&$\dim S_0$\\\hline
$\GL_{n+1}(\RR)\times\GL_n(\RR)$&$n+1$&$\lceil\frac{n+1}2\rceil+\lceil\frac n2\rceil=n+1$&$0$\\
$\GL_{n+1}(\CC)\times\GL_n(\CC)$&$2n+1$&$(n+1)+n$&$0$\\
$\U(p+1,q)\times\U(p,q)$&$2q$&$0$&$q$\\
$\mathrm{SO}(n,1)\times\mathrm{SO}(n-1,1)$&$1$&$1$&$0$\\
$\mathrm{SO}(p+1,q)\times\mathrm{SO}(p,q)$&$q$&$1$ if $q$ is odd, $0$ if $q$ is even&$\lfloor\frac q2\rfloor$
\end{tabular}
\end{center}
Here $\GL_m(\CC)$ is regarded as a real group, so $\lies$ is the space of Hermitian matrices, of dimension $m^2$, and
$a=m$. For $\GL_m(\RR)$, $\lies$ is the space of symmetric matrices and $a=\lceil m/2\rceil$. For $\mathrm{SO}(r,s)$,
we have $a=1$ if $r$ and $s$ are odd, and $a=0$ otherwise. The first four rows agree with the stabilizers
found in sections~\ref{mult:sec:caseRSreal}, \ref{mult:sec:rscomplexlocal}, \ref{mult:sec:caseunitary} and~\ref{mult:sec:caseOGGP}.

When $\dim S_0>0$, Corollary \ref{mult:cor:openorbitU}\,(i) forces $Z_{y_0}\neq0$. The sufficient condition $Z_{y_0}=0$
for (G6) (section~\ref{mult:sec:axiomsG}) is then not available, and the open orbit term is a weight computation on
$S(Z_{y_0}^*)\otimes\Ll_{y_0}$ (Proposition \ref{mult:prop:openorbitterm}). This makes a shift of degree, in the form
(G6$_{d_0}$) with $d_0>0$, possible, without forcing one. For the unitary groups $\dim S_0=q$, and $d_0=0$ occurs
(Corollary \ref{mult:cor:ggpdzero}). For $S_0$ finite we have $\dim Z_{y_0}=\dim R_{y_0}$ in the strongly tempered
case, and both vanish if and only if $H'_\CC y_0$ is open in $\mathcal X_\lieg$ (Corollary
\ref{mult:cor:openorbitU}\,(i), (ii)). This is the case for the Rankin--Selberg pair and for
$(\mathrm{SO}(n,1),\mathrm{SO}(n-1,1))$
(sections~\ref{mult:sec:caseRSreal}, \ref{mult:sec:caseOGGP}).

\begin{remark}\label{mult:rmk:strongGelfand}
The orbits of $G_0$ on $\mathcal X$ are those of $L'^0_\CC$, embedded diagonally, on the product of the flag varieties of
$K'^0_\CC$ and $L'^0_\CC$, as $\lieb_\pi\cap\liek'$ and $\lieb_\sigma\cap\liel'$ are Borel subalgebras of $\liek'$ and
$\liel'$. By the theorem of Brion and Vinberg \cite{brion1986}, \cite{vinberg1986}, (G1) holds if and only if $\Delta L'^0_\CC$
is a spherical subgroup of $K'^0_\CC\times L'^0_\CC$. By Vinberg and Kimelfeld \cite{vinbergkimelfeld1978}, this holds
if and only if $(K'^0,L'^0)$ is a strong Gelfand pair, that is, the restriction of every irreducible representation of
$K'^0$ to $L'^0$ is multiplicity free. This applies to $(\U(n+1),\U(n))$, $(\mathrm{SO}(n+1),\mathrm{SO}(n))$, $(\U(p+1)\times\U(q),\U(p)\times\U(q))$ and
$(\mathrm{SO}(p+1)\times\mathrm{SO}(q),\mathrm{SO}(p)\times\mathrm{SO}(q))$. It replaces the classification of the orbits
for the finiteness only; the representatives, the tori $T_{\mathcal C}$ and the weights are still needed for (G4).
\end{remark}

The following lemma gives (a)--(d) at an orbit whose torus is large enough.

\begin{lemma}\label{mult:lem:compression}
Assume \textup{(U0)}. Let $\mathcal C$ be a non-open orbit, $y\in\mathcal C$, $T\subseteq T_{\mathcal C}$ a torus and
$\varphi\in X_*(T)$.
\begin{itemize}
\item[(i)] If $\varphi\geq0$ on the $T$-weights of $\lieb_{y_\sigma}$ and of $\lieu_{y_\pi}\cap\lieh'^\perp$, then
$\varphi\geq0$ on the weights of $N_{\mathcal C}^*$, $Z_y$, $R_y$ and $\lieu_{\mathcal C}$.
\item[(ii)] If $\varphi>0$ on the $T$-weights of $\lieu_{y_\sigma}$ and of $\lieu_{y_\pi}\cap\lieh'^\perp$, then $\varphi>0$
on the weights of $N_{\mathcal C}^*$, $Z_y$ and $\lieu_{\mathcal C}$, and $\varphi\geq0$ on those of $R_y$; so $\varphi$
satisfies \textup{(a)--(d)} of Definition \ref{mult:def:lp}.
\end{itemize}
\end{lemma}

\begin{proof}
$T$ fixes $y_\sigma$, so that it lies in the Borel subgroup of $\Int(\lieh')$ with Lie algebra $\lieb_{y_\sigma}$, and in
a maximal torus of it; so the $T$-weights of $\lieb_{y_\sigma}$ are $0$ and those of $\lieu_{y_\sigma}$. We have
$R_y\subseteq\lieh'_y\subseteq\lieb_{y_\sigma}$, and $\lieu_{\mathcal C}\subseteq\lieu_{y_\sigma}$: as $U_{\mathcal C}$ is
unipotent, $\lieu_{\mathcal C}$ consists of nilpotent elements of the reductive Lie algebra $\liel'$, which are nilpotent
elements of $\lieh'$, and a nilpotent element of $\lieh'$ lying in $\lieb_{y_\sigma}$ lies in $\lieu_{y_\sigma}$. This gives
the assertions on $R_y$ and $\lieu_{\mathcal C}$. Let $\xi\in\Xi_y$ be a $T$-weight vector of weight $\beta$. Then
$\pr\xi\in\lieu_{y_\sigma}$ has weight $\beta$. If $\langle\varphi,\beta\rangle<0$ in case (i), resp.\ $\leq0$ in case
(ii), then $\pr\xi=0$ by the hypothesis on $\lieb_{y_\sigma}$, resp.\ $\lieu_{y_\sigma}$, so that $\xi\in
\lieu_{y_\pi}\cap\lieh'^\perp$ has weight $\beta$, and $\xi=0$ by the hypothesis on $\lieu_{y_\pi}\cap\lieh'^\perp$.
Theorem \ref{mult:thm:U}\,(2) gives the claims on $N_{\mathcal C}^*$ and $Z_y$.
\end{proof}

For the pairs of codimension one, $\lieg'=\lieh'\oplus\lieh'^\perp$ with $\lieh'^\perp\cong E\oplus E^*\oplus\CC$ for
the general linear and unitary groups and $\lieh'^\perp\cong E$ for the orthogonal groups, $E$ the standard
representation of $\lieh'$. So the hypothesis on $\lieu_{y_\pi}\cap\lieh'^\perp$ concerns only the weights $0$ and
$\pm$ the weights of $E$. The lemma requires $T$ to be regular enough on $\lieu_{y_\sigma}$, and does not apply at
the orbits where $T_{\mathcal C}$ is small; there the cocharacters are constructed by a recursion (sections~\ref{mult:sec:caseRSreal},
\ref{mult:sec:caseunitary}).

\subsection{A conjecture and a question}\label{mult:sec:conjectureU}

Let $\mathfrak D$ be strongly tempered of codimension one: $(G',H')$ is one of
$(\GL_{n+1}(\RR),\GL_n(\RR))$, $(\U(p+1,q),\U(p,q))$ and $(\mathrm{SO}(p+1,q),\mathrm{SO}(p,q))$, with arbitrary
$\theta$-stable Borel subalgebras $\lieb_\pi$, $\lieb_\sigma$. We formulate the following.

\begin{conjecture}\label{mult:conj:Ua}
At every non-open orbit $\mathcal C$, with $T_{\mathcal C}$ a maximal torus of $S_{\mathcal C}^0$, the condition of
Corollary \ref{mult:cor:cone}\,\textup{(ii)} holds: there is no non-trivial relation with non-negative
coefficients among the weights of the conormal fibre of $H'_\CC y$, modulo non-negative combinations of the
weights of $R_y\oplus\lieu_{\mathcal C}$.
\end{conjecture}

The conjecture holds for
$\GL_{n+1}(\RR)\times\GL_n(\RR)$ for all $n$ (Theorem \ref{mult:thm:rslp}) and for $\U(p+1,q)\times\U(p,q)$ for all
$p$, $q$ (Theorem \ref{mult:thm:ggplp}), as well as for $\mathrm{SO}(n,1)\times\mathrm{SO}(n-1,1)$ for all $n\geq3$
(Proposition \ref{mult:prop:oggplp}) and for $\mathrm{SO}(p+1,q)\times\mathrm{SO}(p,q)$ for all $p\geq0$, $q\geq2$
with $p+q\geq3$ (Theorem \ref{mult:thm:oqlp}). In each case the cocharacters are constructed explicitly. The
remaining cases, $\mathrm{SO}(p+1,q)\times\mathrm{SO}(p,q)$ with $q=0$ or $p+q\leq2$, are not treated here. The pair
$\GL_{n+1}(\CC)\times\GL_n(\CC)$ has the same shape; there the
cocharacters of section~\ref{mult:sec:glblock}, which are those of the unitary case with $q=0$, satisfy (a)--(d) at
every non-open orbit (Proposition \ref{mult:prop:rscomplexlocal}). Theorem \ref{mult:thm:U} suggests a uniform approach.
Conditions (a) and (b) say that $\varphi$ contracts a transversal slice onto $H'_\CC y$ at $y$. For the
Rankin--Selberg pair, the recursion along the first line of a flag is a fibration of $\mathcal X_{\lieg'}$ over a
quadric whose fibres are flag varieties of the same type; this suggests an induction along the chain of
codimension-one pairs. We have not carried this out.

{\em The parameters.} They enter only through (M$^+$). By Corollary \ref{mult:cor:cone}\,(iii), given Conjecture
\ref{mult:conj:Ua}, (LP$^+_{\mathcal C}$) holds at $\mathcal C$ if and only if $\nu_{\mathcal C}$ lies outside the cone
spanned by $\mathfrak A_{\mathcal C}\cup \mathfrak B_{\mathcal C}$. For a twist by $\varepsilon'$, as in section~\ref{mult:sec:localcondition},
(LP$^+_{\mathcal C}$) and $\nu_{\mathcal C}$ are formed with $\mathrm{wt}\,\Ll'_y-\varepsilon'|_{T_{\mathcal C}}$ in place of
$\mathrm{wt}\,\Ll'_y$, and (M) with $\Ll'\otimes\varepsilon'^{-1}$; for $\psi$ trivial nothing changes. If (LP$^+_{\mathcal C}$) holds at every
non-open orbit, only the open orbit contributes (Proposition \ref{mult:prop:axiomsG}), and its contribution is a computation with the
weights of $S_0$. One could expect that, conversely, (LP$^+_{\mathcal C}$) at the non-open orbits can be read off from the open orbit,
together with a branching condition for a compact pair. We consider the conditions
\begin{itemize}
\item[(i)] the open orbit term is non-zero: $\mathbb H^0\big(S_0,S(Z_{y_0}^*)\otimes\Ll_{y_0}\otimes\varepsilon'^{-1}\big)\neq0$;
\item[(ii)] the restriction of $\Ll'\otimes\varepsilon'^{-1}$ to the factor of $\mathcal X$ on which $L'$ acts through a compact pair of
codimension one (for the unitary groups the product of the flag varieties of the factors $\U(p+1)$ of $K'$ and $\U(p)$ of
$L'$, for the orthogonal groups that of the flag varieties of $\SO(p+1)$ and $\SO(p)$, for $\GL_{n+1}(\RR)\times\GL_n(\RR)$ all of $\mathcal X$) has a non-zero section invariant under the
complexification of the smaller group of this pair,
\end{itemize}
and ask: {\em do \textup{(i)} and \textup{(ii)} imply \textup{(LP$^+_{\mathcal C}$)}, for $\Ll'\otimes\varepsilon'^{-1}$, at every non-open orbit $\mathcal C$?}

Condition (ii) is a branching condition for the compact pair, that is, an interlacing of the corresponding parts of
the highest weights. For $\GL_{n+1}(\RR)\times\GL_n(\RR)$, condition (ii) implies (M) (Lemma
\ref{mult:lem:lpmonotone}), so the answer is affirmative. Condition (ii) is not necessary there. For $n=2$ and
$k_1=l_1$, condition (i) holds, (ii) fails, and (LP$^+_{\mathcal C}$) holds at both non-open orbits (Proposition
\ref{mult:prop:rsrealtwo}). On the other hand, for $n\geq2$ and parameters at positive distance in the sense of Remark
\ref{mult:rmk:rsrealrange}, (M$^+$) fails at some orbit for every choice of cocharacters satisfying (G2)--(G4)
(Proposition \ref{mult:prop:rsrealfailure}). For the unitary groups, if the Harish-Chandra order is a GGP order with
$+$-interlacing (section~\ref{mult:sec:unitary}), both (i) and (ii) hold and (M$^+$) holds at every non-open orbit
(Proposition \ref{mult:prop:ggpinput}), whereas (M) is not available in general. For arbitrary orders the answer is
negative. The next proposition uses the notation of sections~\ref{mult:sec:unitary}, \ref{mult:sec:caseunitary}
and~\ref{mult:sec:caseOGGPq}; the results from those sections used in its proof do not depend on it.

\begin{proposition}\label{mult:prop:Ubfails}
Let $\psi$ be trivial.
\begin{itemize}
\item[(1)] Let $\pi$ be the discrete series representation of $\U(1,2)$ with Harish-Chandra parameter $(3;2,1)$ and $\sigma$ the trivial
representation of $\U(2)$. Then \textup{(i)} and \textup{(ii)} hold, the open orbit term being a line, in degree $d=2$; there is
one non-open orbit, and \textup{(LP$^+_{\mathcal C}$)} fails there. Moreover $\mathbb H^n(\mathcal X,\mathcal K_d)^{G_0}=0$ for all $n$ and $d$.
\item[(2)] Let $p\geq0$, $q\geq2$, and let $\pi$, $\sigma$ be discrete series representations of $\U(p+1,q)$, $\U(p,q)$ with
Harish-Chandra order
$$
\mathfrak O\;=\;\mathrm v^+\mathrm w^+\mathrm v^+\cdots\mathrm w^+\mathrm v^+\;\underbrace{\mathrm v^-\cdots\mathrm v^-}_q\;\underbrace{\mathrm w^-\cdots\mathrm w^-}_q.
$$
Then $\mathfrak O$ has $+$-interlacing and is not a GGP order, \textup{(i)} and \textup{(ii)} hold, and \textup{(LP$^+_{\mathcal C}$)} fails at
each of the $q!-1$ non-open orbits with $y_+=y_+^0$. There are discrete series representations $\tilde\pi$, $\tilde\sigma$ of the same groups
with the same $\mathcal X$, $N$ and $F$, the same complexes $\mathcal K_d(y_0)$ of $S_0$-modules and the same restriction
of $\Ll'$ to $\mathrm{Fl}(V_1^+)\times\mathrm{Fl}(V_2^+)$, for which \textup{(LP$^+_{\mathcal C}$)} holds at every non-open orbit; their order is a GGP order with
$+$-interlacing.
\item[(3)] Let $\pi$ be the tempered cohomological representation of $\SO(1,4)$ with the Harish-Chandra entries $\frac32,\frac12$ and
$\sigma$ the irreducible representation of $\SO(4)$ of highest weight $(2,2)$. On the transversal component $\mathcal X$ of $\mathcal X_Q$,
\textup{(i)} and \textup{(ii)} hold, the open orbit term being a line, in degree $d=2$, and \textup{(LP$^+_{\mathcal C}$)} fails at an orbit
of codimension one. Moreover $\mathbb H^n(\mathcal X_Q,\mathcal K^Q_d)^L=0$ for all $n$ and $d$.
\item[(4)] Let $\pi$, $\sigma$ be discrete series representations of $\U(p+1,q)$ and $\U(p,q)$ with Harish-Chandra order $\mathfrak O$. If $\mathfrak O$
is a GGP order, then \textup{(ii)} holds if and only if $\mathfrak O$ has $+$-interlacing. If $q=1$, then \textup{(i)} and \textup{(ii)} hold if and
only if $\mathfrak O$ is a GGP order with $+$-interlacing. So for GGP orders, and for $q\leq1$, \textup{(i)} and \textup{(ii)} imply
\textup{(LP$^+_{\mathcal C}$)} at every non-open orbit.
\end{itemize}
\end{proposition}

\begin{proof}
(1) Here $p=0$, $q=2$, $\lies_{H'}=0$, so that $F=0$ and $R_y=0$, $G_0=\GL(V^-)$, and $\mathcal X=\mathrm{Fl}(V^-)\times\mathrm{Fl}(V^-)=\PP^1\times\PP^1$ with two orbits, the diagonal
and its complement. Condition (ii) is empty. The word of $\pi$ is $\mathbf z'_\pi=+--$, so that $\mathbf z_\pi=--+$ and
$\Phi_y=\lieu_{y_\pi}\cap\lies'=V^-\otimes e_0^*$ for every $y$. As $G_0$ fixes $e_0$, $N=\OO_{\mathcal X}\otimes(V^-)^*$. Along $\mathbf z'_\pi$,
$\rho=(1,0,-1)$, so that $\lambda'_\pi=(2;2,2)$, and $\lambda'_\sigma=0$. Hence $\Ll'=\OO_{\mathcal X}\otimes\det^2$, $\Ll=\Ll'\otimes\det
N=\OO_{\mathcal X}\otimes\det$, and
$$
\mathcal K_d\;=\;\OO_{\mathcal X}\otimes E_d,\qquad E_d\;=\;S^d(V^-)^*\otimes\det,
$$
concentrated in degree $0$. The representation $E_d$ of $\GL(V^-)$ is irreducible of dimension $d+1$, and $E_0=\det$; so
$E_d^{G_0}=0$ for every $d$, and $\mathbb H^n(\mathcal X,\mathcal K_d)=\delta_{n0}E_d$ has no invariants. At the open orbit
$S_0=T_2$, and $\mathcal K_d(y_0)=E_d$ has the weights $(1-a)f_0+(1-b)f_1$, $a+b=d$, each once; so
$\dim E_d^{T_2}=\delta_{d,2}$, which is (i). As (G1)--(G3) hold (section~\ref{mult:sec:ggporbits}), (LP$^+_{\mathcal C}$) at the diagonal would give
$E_2^{G_0}\cong E_2^{T_2}$ by Proposition \ref{mult:prop:axiomsG}; so it fails. Directly: at the diagonal,
$N_{\mathcal C}^*$ and $\lieu_{\mathcal C}$ have the weight $f_0-f_1$, $Z_y=\Phi_y$ has the weights $f_0$, $f_1$, and
$$
\nu_{\mathcal C}\;=\;(2f_0+2f_1)-(f_0-f_1)-(f_0+f_1)\;=\;2f_1
$$
is twice a weight of $Z_y$, so that no $\varphi$ satisfies (b) and (M$^+$).

(2) Orders of this form exist, neighbours of $\mathfrak O$ being subject only to the congruences and to the minimal differences $1$ within a
group and $\frac12$ across groups. As $q\geq2$, the position $2p+3$, which is odd, carries $\mathrm v^-$, so that $\mathfrak O$ is not a GGP order. For
neighbours $z$, $z'$ among the marks $+$ the difference $\lambda'_z-\lambda'_{z'}$ is $\gamma_z-\gamma_{z'}-\frac12\geq0$, by the formulas for
$\lambda'$ in section~\ref{mult:sec:ggpD}, the numbers of marks $\mathrm v$ and $\mathrm w$ before a $\mathrm v^+$ being equal and those before a $\mathrm w^+$ differing by $1$; so
the $+$ entries of $\lambda'_\pi$ and $\lambda'_{\sigma^*}$ interlace, which is (ii).

We have $r'_b=p+1$, $s'_b=p$ and $\delta^0_b=0$ for every $b$. The integers $\delta_b=1-r'_{\varpi^{-1}(b)}+s'_b$ of Proposition
\ref{mult:prop:ggpblocks}\,(iii) are therefore $0$ at every orbit with $y_+=y_+^0$, and by this proposition $R_y=0$ and $Z_y$ has the weights
$f_0,\dots,f_{q-1}$, each once. The $T_q$-weight of $\Ll_{y_0}$ is $\sum_bW_bf_b$ with
$W_b=\gamma^-_{\pi,b}-\gamma^-_{\sigma^*,b}-\frac12$ (section~\ref{mult:sec:ggpD}, where the computation of $W_b$ does not use the hypotheses on
$\mathfrak O$). As every $\mathrm v^-$ precedes every $\mathrm w^-$, $W_b\in\ZZ_{\geq0}$, and $S(Z_{y_0}^*)\otimes\Ll_{y_0}$, with the weights
$\sum_b(W_b-m_b)f_b$, contains exactly one invariant, in degree $\sum_bW_b$; this is (i). At a non-open orbit with $y_+=y_+^0$, i.\,e.\
$w_-\neq w_0$, the formula for $\nu_{\mathcal C}$ preceding Lemma \ref{mult:lem:ggpkindb}, which holds for every $\mathfrak O$, gives
$$
\nu_{\mathcal C}\;=\;\sum_{b=0}^{q-1}\big(\gamma^-_{\pi,\varpi^{-1}(b)}-\gamma^-_{\sigma^*,b}-\tfrac12\big)f_b ,
$$
with non-negative integral coefficients. So $\langle\varphi,\nu_{\mathcal C}\rangle\geq0$ for every $\varphi$ satisfying (b), whereas (M$^+$) requires
$\langle\varphi,\nu_{\mathcal C}\rangle\leq-1$.

For $M\in\ZZ$ large put $\tilde\gamma^-_{\pi,b}=\gamma^-_{\pi,b}-bM$ and $\tilde\gamma^-_{\sigma^*,b}=\gamma^-_{\sigma^*,b}-bM$, and leave the entries
of the first blocks unchanged. These are the Harish-Chandra parameters of discrete series representations $\tilde\pi$ and $\tilde\sigma^*$, with the
order $\mathrm v^+\mathrm w^+\cdots\mathrm w^+\mathrm v^+(\mathrm v^-\mathrm w^-)^q$, which is a GGP order with $+$-interlacing; so (LP$^+_{\mathcal C}$) holds at every non-open orbit by
Proposition \ref{mult:prop:ggpinput}. The words $\mathbf z'_\pi$, $\mathbf z'_{\sigma^*}$ are unchanged, hence so are $\mathcal X$, $N$ and $F\to N$.
The $+$ entries of $\lambda'$ are unchanged, as the marks before a mark $+$ are, and so are the $W_b$. This gives the assertion on $\Ll'$. Since $\mathcal K_d(y_0)$ is formed from $F\to N_{y_0}$ and $\Ll_{y_0}$, the
assertion on $\mathcal K_d(y_0)$ follows as well.

(3) Here $p=0$, $q=4$, $c=2$, $\mathsf V=\CC e_0$, $\lies_{H'}=0$, so that $F=0$ and $R_y=0$, and (ii) is empty. The entries for $\sigma$ are $3,2$, and
$\mathfrak O=\mathrm w^-\mathrm w^-\mathrm v^-\mathrm v^-$. As $\rho$ for $\SO(1,4)$ has the coordinates $\frac32,\frac12$, $\lambda_\pi=0$, and $\lambda_\sigma=(2,2)$. By Lemma
\ref{mult:lem:oqborel}, $\Phi_y=e_0\otimes D_2\cong D_2$, where $D_1\subset D_2$ is the flag of $y_\pi$ in $\mathsf U$. So $N\cong D_2^*$, and $\Ll$ is the tensor product of $\det D_2^*$ and
$\Ll_{\lambda_\sigma}$. As $c$ is even, the flags of $y_\pi$ and $y_\sigma$ lie in the same component of $Q(\mathsf U)$ for $y$ in the
transversal component (Proposition \ref{mult:prop:oqorbits}). At the open orbit, $D_2=\langle g_{-1},g_{-2}\rangle$, $Z_{y_0}$ has the weights $-\eta_1$, $-\eta_2$, and
$\Ll_{y_0}$ the weight $(\eta_1+\eta_2)-(2\eta_1+2\eta_2)=-\eta_1-\eta_2$; so $S^d(Z_{y_0}^*)\otimes\Ll_{y_0}$ has the weights
$(a-1)\eta_1+(b-1)\eta_2$, $a+b=d$, and exactly one $T_2$-invariant, in degree $2$. This is (i). Let $\mathcal C$ be the orbit with
$\epsilon\equiv-1$ and $j$ the transposition. By Lemma \ref{mult:lem:oqspaces}, $N_{\mathcal C}^*$ and $\lieu_{\mathcal C}$ have the only weight
$\eta_1-\eta_2$, and $Z_y=D_2$ has the weights $-\eta_1$, $-\eta_2$, so that by \eqref{mult:eq:oqweight}
$$
\nu_{\mathcal C}\;=\;(-2\eta_1-2\eta_2)-(\eta_1-\eta_2)-(-\eta_1-\eta_2)\;=\;-2\eta_1
$$
is twice a weight of $Z_y$, and (LP$^+_{\mathcal C}$) fails as in (1).

For the last assertion let $\mathsf S_1$, $\mathsf S_2$ be the two-dimensional representations of the factors of $\mathrm{Spin}(\mathsf U)=\SL_2(\CC)\times\SL_2(\CC)$, so
that $\mathsf U\cong \mathsf S_1\otimes \mathsf S_2$ and $Q(\mathsf U)$ has the components formed by the flags with $D_2=\mathsf S_1\otimes\ell$, $\ell\subset \mathsf S_2$ a line, and
with $D_2=\ell\otimes \mathsf S_2$, $\ell\subset \mathsf S_1$ a line, both isomorphic to $\PP(\mathsf S_1)\times\PP(\mathsf S_2)$. We number the factors such that $\langle g_1,g_2\rangle$ is of the first form; then
the weights of $\mathsf S_1$ and $\mathsf S_2$ are $\pm\frac12(\eta_1-\eta_2)$ and $\pm\frac12(\eta_1+\eta_2)$, and $\sigma\cong S^4\mathsf S_2$. On the first component
$S^dD_2^*\otimes\det D_2^*=S^d\mathsf S_1^*\otimes(\ell^*)^{\otimes(d+2)}$, with the space of sections $S^d\mathsf S_1\otimes S^{d+2}\mathsf S_2$, and on the second one
it is $S^{d+2}\mathsf S_1\otimes S^d\mathsf S_2$. As $S^d\mathsf S_1\otimes S^{d+2}\mathsf S_2\otimes S^4\mathsf S_2$ has invariants only if $d=0$ and $d+2=4$, and
$S^{d+2}\mathsf S_1\otimes S^d\mathsf S_2\otimes S^4\mathsf S_2$ has none, $\mathbb H^0(\mathcal X_Q,\mathcal K_d^Q)^L=0$ for every $d$. The groups $\mathbb H^n$, $n\neq0$, vanish by (R2),
as $F=0$.

(4) For a mark $z$ let $D_z$ be the number of marks $\mathrm v$ before $z$ minus the number of marks $\mathrm w$ before $z$. The first $t$ entries of a GGP
order contain $\lceil t/2\rceil$ marks $\mathrm v^+$, $\mathrm w^-$ and $\lfloor t/2\rfloor$ marks $\mathrm v^-$, $\mathrm w^+$; so $D_z=2(\mathsf A_t-\mathsf B_t)-(t\bmod2)$ if $z$ is
preceded by $t$ entries. We index the marks $+$ of each group from $0$, so that (ii) says $\lambda'_{\mathrm v^+_i}\geq\lambda'_{\mathrm w^+_i}\geq\lambda'_{\mathrm v^+_{i+1}}$, by
(Br), and $+$-interlacing says that $\mathrm v^+_i$ precedes $\mathrm w^+_i$ and $\mathrm w^+_i$ precedes $\mathrm v^+_{i+1}$, for $0\leq i<p$. Let $\mathfrak O$ be a GGP order.
With $+$-interlacing (ii) holds by Lemma \ref{mult:lem:ggpmonotone}. Suppose that $\mathrm v^+_{i+1}$ precedes $\mathrm w^+_i$, with $m$ marks $\mathrm w$ between them.
Then $\gamma_{\mathrm v^+_{i+1}}-\gamma_{\mathrm w^+_i}\geq m+\frac12$, and the formulas for $\lambda'$ give
$$
\lambda'_{\mathrm w^+_i}-\lambda'_{\mathrm v^+_{i+1}}\;=\;-(\gamma_{\mathrm v^+_{i+1}}-\gamma_{\mathrm w^+_i})+\tfrac12+m-D_{\mathrm v^+_{i+1}}\;\leq\;-D_{\mathrm v^+_{i+1}}\;\leq\;-2,
$$
as $\mathrm v^+_{i+1}$ stands at an odd position, i.\,e.\ $t$ is even, $\mathsf A_t=i+1$ and $\mathsf B_t\leq i$. Suppose that $\mathrm w^+_i$ precedes $\mathrm v^+_i$, with $m$ marks
$\mathrm v$ between them. Then in the same way
$$
\lambda'_{\mathrm v^+_i}-\lambda'_{\mathrm w^+_i}\;=\;-(\gamma_{\mathrm w^+_i}-\gamma_{\mathrm v^+_i})-\tfrac12+m+D_{\mathrm w^+_i}\;\leq\;D_{\mathrm w^+_i}-1\;\leq\;-2,
$$
as $t$ is odd, $\mathsf B_t=i$ and $\mathsf A_t\leq i$. So (ii) fails without $+$-interlacing.

Let $q=1$, write $\mathrm v^-$, $\mathrm w^-$ for the two marks $-$, $r'=r'_0$, $s'=s'_0$, $\delta^0=1-r'+s'$. By Proposition
\ref{mult:prop:ggpblocks}\,(iii) $Z_{y_0}$ has the weight $-f_0$, with multiplicity $\delta^0$, if $\delta^0\geq1$, and the weight $f_0$, with
multiplicity $1-\delta^0$, if $\delta^0\leq0$, and $\Ll_{y_0}$ has the weight $Wf_0$, $W=\gamma_{\mathrm v^-}-\gamma_{\mathrm w^-}+\delta^0-\frac12$. So (i) says $W\leq0$ in the
first case, whence $\mathrm w^-$ precedes $\mathrm v^-$, and $W\geq0$ in the second, whence $\mathrm v^-$ precedes $\mathrm w^-$. Writing $[\cdot]$ for $1$ or $0$ according as the assertion holds or not,
(ii) says
$$
\begin{aligned}
\gamma_{\mathrm v^+_i}-\gamma_{\mathrm w^+_i}\;&\geq\;\tfrac12-[\mathrm v^-\mbox{ before }\mathrm v^+_i]+[\mathrm w^-\mbox{ before }\mathrm w^+_i],\\
\gamma_{\mathrm w^+_i}-\gamma_{\mathrm v^+_{i+1}}\;&\geq\;\tfrac12+[\mathrm v^-\mbox{ before }\mathrm v^+_{i+1}]-[\mathrm w^-\mbox{ before }\mathrm w^+_i].
\end{aligned}
$$
Assume (i) and (ii). If $\mathrm w^+_i$ preceded $\mathrm v^+_i$, the left hand side of the first inequality would be $\leq-\frac12$; so it would be $-\frac12$, $\mathrm v^-$ would stand
before $\mathrm v^+_i$ and $\mathrm w^-$ after $\mathrm w^+_i$, and, entries of the same group differing by at least $1$, $\mathrm v^-$ before $\mathrm w^+_i$ and $\mathrm w^-$ after
$\mathrm v^+_i$. Then $r'\leq i$, $s'\geq i+1$ and $\delta^0\geq2$, while $\mathrm v^-$ precedes $\mathrm w^-$, against (i). If $\mathrm v^+_{i+1}$ preceded
$\mathrm w^+_i$, then in the same way $\mathrm w^-$ would stand before and $\mathrm v^-$ after these two marks, so that $r'\geq i+2$, $s'\leq i$ and $\delta^0\leq-1$, while $\mathrm w^-$ precedes
$\mathrm v^-$, against (i). So $\mathfrak O$ has $+$-interlacing, and before any position there are as many marks $\mathrm v^+$ as $\mathrm w^+$, or one more. If $\mathrm w^-$ precedes $\mathrm v^-$, then $\delta^0\geq1$, i.\,e.\
$r'\leq s'$; as the number of marks $\mathrm w^+$ before $\mathrm v^-$ is at least $s'$ and at most $r'$, no mark $\mathrm w^+$ stands between $\mathrm w^-$ and
$\mathrm v^-$, and $r'=s'$, so that no mark $\mathrm v^+$ stands there either, the number of these before $\mathrm w^-$ being at least $s'$. If $\mathrm v^-$ precedes $\mathrm w^-$, then $r'\geq s'+1$, and as at most $s'$ marks
$\mathrm w^+$ stand before $\mathrm v^-$, $r'=s'+1$ and exactly $s'$ do; so no mark $\mathrm w^+$ stands between $\mathrm v^-$ and $\mathrm w^-$, and no mark $\mathrm v^+$, as at most $s'+1$ of these stand before $\mathrm w^-$. So the marks $-$ form a pair $\mathrm w^-\mathrm v^-$, at the beginning or after a $\mathrm w^+$, or a pair $\mathrm v^-\mathrm w^-$ after a $\mathrm v^+$, inserted
into $\mathrm v^+\mathrm w^+\cdots\mathrm w^+\mathrm v^+$, and $\mathfrak O$ is a GGP order. Conversely, for a GGP order with $+$-interlacing (ii) holds by Lemma \ref{mult:lem:ggpmonotone} and (i) by
section~\ref{mult:sec:ggpD}.

The last assertion follows for GGP orders, and for $q=1$, from Proposition \ref{mult:prop:ggpinput}. For $q=0$, $\mathcal X$ is the factor in (ii), so
that (ii) gives (M), by Lemma \ref{mult:lem:lpmonotone}, for the cocharacter of Theorem \ref{mult:thm:ggplp}.
\end{proof}

In (1) and (3) not only (LP$^+_{\mathcal C}$) but the localization itself fails: the contribution of the open orbit is not that of $\mathcal X$. As
$F=0$ there, the graded module of $\pi\otimes\sigma$ has no $L$-invariants, and $\Hom_{\lieh,L}(\pi\otimes\sigma,\CC)=0$.

{\em Why conditions on the open orbit do not suffice.} For the unitary groups, $G_0=\GL(V_2^+)\times\GL(V^-)$ and
$S_0=\{1\}\times T_q$. So (i) sees the action of $\GL(V^-)$ only through the weights of its maximal torus $T_q$, and (ii) concerns $\GL(V_2^+)$ only, while the
invariants of $\mathbb H^n(\mathcal X,\mathcal K_d)$ are those of $\GL(V^-)$ as well. On the factor
$\mathrm{Fl}(V^-)\times\mathrm{Fl}(V^-)$, whose open orbit is $\GL(V^-)/T_q$, neither condition requires that a representation of $\GL(V^-)$
matches, and for $q\geq2$ the weight $0$ of $T_q$ can occur without the trivial representation. This is visible in (1), where $\mathcal K_2$ is the trivial bundle with fibre $E_2\cong\liesl(V^-)$, a non-trivial
irreducible representation with a line of $T_2$-invariants. The corresponding invariant section over the open orbit
attaches to a pair of distinct lines $(\ell,\ell')$ of $V^-$ the endomorphism with eigenvalue $1$ on $\ell$ and $-1$
on $\ell'$. This section has a pole along the diagonal, and the constant sections of $\mathcal K_2$ contain no
invariant.

By (2) this does not depend on the formulation of (i) and (ii). For $q\geq2$, two pairs of representations can have
the same complexes of $S_0$-modules $\mathcal K_d(y_0)$ and the same restriction of $\Ll'$ to
$\mathrm{Fl}(V_1^+)\times\mathrm{Fl}(V_2^+)$, while (LP$^+_{\mathcal C}$) holds at every non-open orbit for one pair
and fails at some orbit for the other. Consequently, no condition that depends only on these data and holds for all
GGP orders with $+$-interlacing implies (LP$^+_{\mathcal C}$) at the non-open orbits. By Lemma
\ref{mult:lem:ggpweight}, $\Ll_{y_0}$ depends on the entries $\lambda'^-_{\pi,b}$ and $\lambda'^-_{\sigma^*,b}$ only
through the differences $\lambda'^-_{\pi,b}-\lambda'^-_{\sigma^*,b}$. At an orbit with $y_+=y_+^0$ and
$\varpi\neq\mathrm{id}$, however, the differences $\lambda'^-_{\pi,\varpi^{-1}(b)}-\lambda'^-_{\sigma^*,b}$ enter,
and the fibre at $y_0$ gives no information about them.

For $p=0$ one can say which conditions are not seen. Let $\mathrm v^+$ be the first mark of $\mathfrak O$. As in (1), $N=\OO_{\mathcal X}\otimes(V^-)^*$, so that
$\mathbb H^0(\mathcal X,\mathcal K_d)\cong V_\mu\otimes S^d(V^-)^*\otimes V_\kappa^*$, with $V_\mu$, $V_\kappa$ the representations of
$\GL(V^-)$ of highest weights $\mu=\mu'^-_\pi$ and $\kappa=\mu'^-_{\sigma^*}$. By Pieri's formula it has a non-zero invariant for some $d$ if and only if
$\mu_0\geq\kappa_0\geq\mu_1\geq\kappa_1\geq\cdots\geq\mu_{q-1}\geq\kappa_{q-1}$, that is, by the formulas for $\mu'$ in section~\ref{mult:sec:ggpD}, if and only if
$$
\gamma^-_{\pi,0}>\gamma^-_{\sigma^*,0}>\gamma^-_{\pi,1}>\gamma^-_{\sigma^*,1}>\cdots>\gamma^-_{\pi,q-1}>\gamma^-_{\sigma^*,q-1},
$$
which is the condition that $\mathfrak O$ is a GGP order. The open orbit term is non-zero if and only if $W_b=\mu_b-\kappa_b\geq0$, i.\,e.\ $\gamma^-_{\pi,b}>\gamma^-_{\sigma^*,b}$, for every $b$. The remaining $q-1$
inequalities $\gamma^-_{\sigma^*,b}>\gamma^-_{\pi,b+1}$ do not enter at the open orbit. For $q=1$ there are none: then $T_q=\GL(V^-)$, and a weight of $T_q$ is a representation of $\GL(V^-)$. This is
the difference between the cases $q\leq1$ and $q\geq2$ in (4) and (2).

{\em What remains.} For the unitary groups, if one adds to (i) and (ii) the hypothesis that $\mathfrak O$ is a GGP
order, then by (4) the three conditions together say that $\mathfrak O$ is a GGP order with $+$-interlacing, and (i)
is a consequence. Proposition \ref{mult:prop:ggpinput} then gives (LP$^+_{\mathcal C}$) at every non-open orbit, so
there is nothing to conjecture. In the cases where Conjecture \ref{mult:conj:Ua} is known, replacing (ii) by the
existence of a non-zero $G_0$-invariant section of $\Ll'\otimes\varepsilon'^{-1}$ on $\mathcal X$ gives (M) by Lemma
\ref{mult:lem:lpmonotone}. We do not know a condition on the parameters that is necessary and sufficient for
(LP$^+_{\mathcal C}$) at every non-open orbit. We also do not know whether Proposition \ref{mult:prop:axiomsG} has a
converse, that is, whether under (i) condition (LP$^+_{\mathcal C}$) holds at every non-open orbit whenever
restriction to the open orbit is an isomorphism
$\mathbb H^n(\mathcal X,\mathcal K_d\otimes\varepsilon'^{-1})^{G_0}\cong
\mathbb H^n(S_0,\mathcal K_d(y_0)\otimes\varepsilon'^{-1})$
for all $n$ and $d$. No result of this paper depends on these questions.

\subsection{Unitary groups}\label{mult:sec:unitary}

Let $p,q\geq0$ with $n=p+q\geq1$. We take $G'=\U(p+1,q)$ and $H'=\U(p,q)$, embedded as the stabilizer of a vector
$e_0$ of positive norm, and set $H=\Delta H'$. We take $\psi$ to be trivial; every character of $H$ is a power of the
determinant and may be absorbed into $\sigma$. All groups involved are connected.

{\em Harish-Chandra parameters.} A discrete series representation of $\U(r,s)$ is determined by its Harish-Chandra
parameter $\gamma\in(\ZZ+\frac{r+s-1}2)^{r+s}$, whose entries are pairwise distinct. The first $r$ entries (the
$\U(r)$-block) and the last $s$ entries (the $\U(s)$-block) are each in decreasing order; we mark the entries of the
first block by $+$ and those of the second by $-$. Let $\pi$ and $\sigma$ be discrete series representations of $G'$
and $H'$, and let $\sigma^*$ be the contragredient of $\sigma$. The $n+1$ entries of $\gamma_\pi$ lie in
$\ZZ+\frac n2$ and the $n$ entries of $\gamma_{\sigma^*}$ lie in $\ZZ+\frac{n-1}2$, so all $2n+1$ entries are
pairwise distinct. The {\em Harish-Chandra order} $\mathfrak O$ of $(\pi,\sigma)$ is their decreasing arrangement,
with the entries of $\gamma_\pi$ in the first and second blocks marked $\mathrm v^+$ and $\mathrm v^-$, and those of
$\gamma_{\sigma^*}$ correspondingly marked $\mathrm w^+$ and $\mathrm w^-$. We call $\mathfrak O$ a {\em GGP
order} if the odd positions of $\mathfrak O$, counted from $1$, carry $\mathrm v^+$ or $\mathrm w^-$ and the even positions
$\mathrm v^-$ or $\mathrm w^+$, and we say that $\mathfrak O$ has {\em $+$-interlacing} if the marks $+$ of $\mathfrak O$ read
$\mathrm v^+\mathrm w^+\mathrm v^+\cdots\mathrm w^+\mathrm v^+$. The parametrization by $\theta$-stable Borel subalgebras is recalled in section
\ref{mult:sec:ggpsettingunitary}.

The following theorem of He is the archimedean Gan--Gross--Prasad conjecture for discrete series of unitary
groups. In \cite[Definition 1, p.~838]{he2017} He defines, for Harish-Chandra parameters $(\chi,z)$ of $\U(p,q)$
and $(\eta,t)$ of $\U(p-1,q)$, the {\em Gan--Gross--Prasad interlacing relation}: one can line up $\chi$ and $\eta$ in
decreasing order so that the resulting sequence of signs from $z$ and $t$ has only the eight adjacent pairs
$(\oplus+)$, $(+\oplus)$, $(-\ominus)$, $(\ominus-)$, $(+-)$, $(-+)$, $(\oplus\ominus)$, $(\ominus\oplus)$, where $+$, $-$
are the signs of $z$ and $\oplus$, $\ominus$ those of $t$ \cite[p.~839]{he2017}.

\begin{theorem}[He]\label{mult:thm:he}
\cite[Theorem 1.1, p.~840]{he2017} The discrete spectrum of the restriction of the discrete series representation
$D(\chi,z)$ of $\U(p,q)$ to $\U(p-1,q)$ is the Hilbert direct sum of the discrete series $D(\eta,t)$ over all $(\eta,t)$ such that $(\chi,z)$ and $(\eta,t)$ satisfy the Gan--Gross--Prasad interlacing
relation.
\end{theorem}

Loc.\ cit.\ writes $\U(p-1,q)\subseteq\U(p,q)$ without specifying the embedding. As in the formulation of the
conjecture by Gan, Gross and Prasad \cite[\S2]{gangrossprasad2012}, which He follows, we take $\U(p-1,q)$ to be the
isometry group of a non-degenerate subspace of signature $(p-1,q)$. By Witt's theorem all such subgroups are
conjugate, and one of them is the stabilizer of a vector of positive norm.

\begin{lemma}\label{mult:lem:hedictionary}
Let $\pi\cong D(\chi,z)$ and $\sigma^*\cong D(\eta,t)$, for $\U(p+1,q)\supseteq\U(p,q)$. Then $(\chi,z)$ and $(\eta,t)$
satisfy the Gan--Gross--Prasad interlacing relation if and only if the Harish-Chandra order of $(\pi,\sigma)$ is a
GGP order.
\end{lemma}

\begin{proof}
Under $+\leftrightarrow\mathrm v^+$, $-\leftrightarrow\mathrm v^-$, $\oplus\leftrightarrow\mathrm w^+$,
$\ominus\leftrightarrow\mathrm w^-$, put $\mathcal A=\{\mathrm v^+,\mathrm w^-\}$ and $\mathcal B=\{\mathrm v^-,\mathrm w^+\}$.
The eight allowed adjacent pairs are exactly the eight ordered pairs with one entry in $\mathcal A$ and the other in
$\mathcal B$. So the relation says that the marks of $\mathfrak O$ alternate between $\mathcal A$ and $\mathcal B$. As $\mathfrak O$ has
$(p+1)+q=n+1$ entries in $\mathcal A$ and $q+p=n$ in $\mathcal B$, an alternating word of length $2n+1$ starts and ends
in $\mathcal A$; this is the definition of a GGP order. If the parameters of loc.\ cit.\ differed from ours by the
sign, $\gamma\mapsto-\gamma$, uniformly for both groups and compatibly with the blocks, the order $\mathfrak O$ would be
reversed with the same marks; a word of odd length alternating between $\mathcal A$ and $\mathcal B$ and starting in
$\mathcal A$ remains such a word, so that the statement does not depend on this convention.
\end{proof}

The parameters of loc.\ cit.\ are those of the $\U(p)$- and $\U(q)$-blocks, namely $\chi\in\RR^{p+q}$ with distinct
integral or half-integral entries \cite[p.~838]{he2017}, as are ours. As a second check of the lemma, Remark 2 of
\cite[p.~839]{he2017} reads the adjacent pairs as the simple roots of a positive system of $\U(p+q,q+p-1)$ and the
relation as the condition that all of them be non-compact. In terms of $\mathcal A$ and $\mathcal B$, this is again
the alternation.

\begin{proposition}\label{mult:prop:Anunitary}
If the Harish-Chandra order of $(\pi,\sigma)$ is a GGP order, then \textup{(An)} holds for $V=\pi\otimes\sigma$ and
$\psi$ trivial: there is a non-zero continuous $H$-invariant functional on $\pi^\infty\hat\otimes\sigma^\infty$.
\end{proposition}

\begin{proof}
Let $\hat\pi$, $\hat\sigma$ be the unitary completions, and write $\sigma^*\cong D(\eta,t)$; the complex conjugate of
$\hat\sigma$ is a unitary completion of $\sigma^*$. By Lemma \ref{mult:lem:hedictionary} and Theorem \ref{mult:thm:he}, there
is an isometric $H'$-equivariant embedding $j:\overline{\hat\sigma}\to\hat\pi$. For $v\in\hat\pi$ and $w\in\hat\sigma$, put $\Lambda(v\otimes w)=\langle v,j(\bar w)\rangle$, where $\bar w$ is the
image of $w$ in $\overline{\hat\sigma}$. Because the two antilinearities cancel, $\Lambda$ is bilinear; it is also
$H'$-invariant and satisfies $|\Lambda(v\otimes w)|\leq\|v\|\|w\|$. By section~\ref{mult:sec:globalizations}, $\pi^\infty$ and $\sigma^\infty$ are the
spaces of smooth vectors of $\hat\pi$ and $\hat\sigma$, with topologies finer than those induced by the Hilbert
norms; so $\Lambda$ is a continuous bilinear form on $\pi^\infty\times\sigma^\infty$, hence a continuous functional on
$\pi^\infty\hat\otimes\sigma^\infty$, which is $V^\infty$ by \eqref{mult:eq:tensorglobalization}. It is non-zero on
$\pi\otimes\sigma$: for $w\in\sigma$ non-zero, $j(\bar w)\neq0$, and $\pi$ is dense in $\hat\pi$.
\end{proof}

\begin{theorem}[Theorem G]\label{mult:thm:G}
Let $\pi$ and $\sigma$ be discrete series representations of $\U(p+1,q)$ and $\U(p,q)$ whose Harish-Chandra order
is a GGP order with $+$-interlacing, $V=\pi\otimes\sigma$, $B=\tau_\pi\otimes\tau_\sigma$ the tensor product of the
minimal $K$-types, $\mathrm{Fil}_\bullet V$ the product of the Hodge filtrations, and $d_0$ as in \eqref{mult:eq:ggpdzero}, section~\ref{mult:sec:ggpD}. Then:
\begin{itemize}
\item[(1)] $\dim\Hom_{\lieh,L}(\pi\otimes\sigma,\CC)=\dim\Hom_H(\pi^\infty\hat\otimes\sigma^\infty,\CC)=1$;
\item[(2)] every $(\lieh,L)$-invariant functional on $\pi\otimes\sigma$ is continuous for $\pi^\infty\hat\otimes\sigma^\infty$
and extends uniquely to an $H$-invariant continuous functional;
\item[(3)] $\pi\otimes\sigma=\mathrm{Fil}_{d_0}V+W_1(\pi\otimes\sigma)$, $W_1$ being $W_\psi$ for $\psi$ trivial, and the non-zero invariant functionals vanish on
$\mathrm{Fil}_{d_0-1}V$;
\item[(4)] $d_0=0$ if and only if $\Hom_L(\tau_\pi\otimes\tau_\sigma,\CC)\neq0$; in this case every non-zero invariant
functional is non-zero on $\tau_\pi\otimes\tau_\sigma$, $\pi\otimes\sigma=\tau_\pi\otimes\tau_\sigma+W_1(\pi\otimes\sigma)$,
and the restriction maps
$\Hom_H(\pi^\infty\hat\otimes\sigma^\infty,\CC)\to\Hom_{\lieh,L}(\pi\otimes\sigma,\CC)\to\Hom_L(\tau_\pi\otimes\tau_\sigma,\CC)$ are
isomorphisms of lines;
\item[(5)] if $d_0>0$, every invariant functional vanishes on $\tau_\pi\otimes\tau_\sigma$, and
$\pi\otimes\sigma\neq\tau_\pi\otimes\tau_\sigma+W_1(\pi\otimes\sigma)$.
\end{itemize}
\end{theorem}

\begin{proof}
By Proposition \ref{mult:prop:ggpinput}, (R1), (G1)--(G5) with (M$^+$), (G6$_{d_0}$) and (G7) hold for $\varepsilon$
trivial, with $d_{d_0}(\varepsilon)=1$. By Proposition
\ref{mult:prop:Anunitary}, (An) holds. Theorem \ref{mult:thm:A}\,(3) gives (2)--(5) and the bound $\leq1$ in
(1); restriction $\Hom_H(\pi^\infty\hat\otimes\sigma^\infty,\CC)\to\Hom_{\lieh,L}(\pi\otimes\sigma,\CC)$ is injective by
density, and its source contains the functional of Proposition \ref{mult:prop:Anunitary}; so both spaces are
lines. The extension in (2) is unique by density.
\end{proof}

The bound $\dim\Hom_H(\pi^\infty\hat\otimes\sigma^\infty,\CC)\leq1$ is a case of the theorem of Sun and Zhu
\cite[Theorem B, p.~24]{sunzhu2012}, and the existence of a non-zero continuous functional is Theorem
\ref{mult:thm:he}. What Theorem G adds is the bound at the level of Harish-Chandra modules, automatic continuity, and
statements (3)--(5) on the bottom layer. For $d_0>0$ the invariant functional does not see the bottom layer, so an
argument using the restriction to $\tau_\pi\otimes\tau_\sigma$ has to use $\mathrm{Fil}_{d_0}V$ instead. The theorem
says nothing when the Harish-Chandra order is a GGP order without $+$-interlacing. In that case a non-zero
continuous functional still exists by Proposition \ref{mult:prop:Anunitary}, so any bound
$\dim\Hom_{\lieh,L}(\pi\otimes\sigma,\CC)\leq1$ would give automatic continuity (Corollary
\ref{mult:cor:ACexistence}). Nor does the theorem use the converse direction of the Gan--Gross--Prasad conjecture,
namely the vanishing of $\Hom_H(\pi^\infty\hat\otimes\sigma^\infty,\CC)$ off the GGP orders.

\begin{remark}\label{mult:rmk:Gliterature}
For holomorphic discrete series $\pi$ the automatic continuity in (2) may also be obtainable from the
discrete decomposability of the restriction of $\pi$ to $H'$; we have not checked this.
\end{remark}
\endgroup

\begingroup\emergencystretch=3em
\section{Cases}\label{mult:sec:cases}

In this section we verify the hypotheses of Theorem A for the Rankin--Selberg pair, the pairs of
Gan--Gross--Prasad type for unitary and for orthogonal groups, and three families of symmetric pairs, and record
the conclusions. The verification is complete for the Rankin--Selberg pair at the real and at the complex places
(sections~\ref{mult:sec:caseRSreal}, \ref{mult:sec:caseRScomplex}), for the unitary and the orthogonal groups
(sections~\ref{mult:sec:caseunitary}, \ref{mult:sec:caseOGGP}, \ref{mult:sec:caseOGGPq}), for the linear periods and the
pairs $(\GL_{2n+1},\GL_{n+1}\times\GL_n)$ (sections~\ref{mult:sec:caseFJ}, \ref{mult:sec:caseodd}), and for the pairs
$(\Sp_{2n}(\RR),\GL_n(\RR))$ (section~\ref{mult:sec:caseSp}). The unitary case supplies the algebraic input of Theorem
\ref{mult:thm:G}. The complex Rankin--Selberg pair and the unitary groups use the orbits of $\GL_n$ on
$\mathrm{Fl}_{n+1}\times\mathrm{Fl}_n$ of section~\ref{mult:sec:glblock}, while the orthogonal groups use those of
section~\ref{mult:sec:caseRSreal}. The analytic input of Theorem O, and of Theorem O$'$ for $p\geq1$, is carried as a
hypothesis; it rests on statements of \cite{luo2020} and \cite{chenluo2022}, in the second case together with a
hypothesis (V) (Remarks \ref{mult:rmk:oggppreprints}, \ref{mult:rmk:oqpreprints}). The linear periods, the pairs
$(\GL_{2n+1},\GL_{n+1}\times\GL_n)$ and the pairs $(\Sp_{2n},\GL_n)$ are symmetric
(sections~\ref{mult:sec:caseFJ}--\ref{mult:sec:caseSp}). Automatic continuity is known for these pairs (for the last, see
the end of section~\ref{mult:sec:caseSp}), and multiplicity at most one for the continuous functionals is known for the
first two. We give them as examples of the method, with the attribution stated in each case.

We use two facts from the literature besides (D) of section~\ref{mult:sec:rsfunctional}.
\begin{itemize}
\item[(Br)] The branching laws from $\SO(m+1)$ to $\SO(m)$, from $\GL_{m+1}(\CC)$ to $\GL_m(\CC)$ and from
$\U(m+1)$ to $\U(m)$ are multiplicity free, the constituents being given by interlacing
\cite[(25.34), (25.35), p.~426, and Exercise 6.12, p.~80]{fultonharris1991}.
\item[(VZ)] Every discrete series representation of $\U(r,s)$, and every irreducible tempered
$(\lieg,K^0)$-module of $\SO_0(r,1)$ with non-zero relative Lie algebra cohomology, is a module $A_{\lieb'}(\lambda')$
for a $\theta$-stable Borel subalgebra $\lieb'$ and an admissible $\lambda'$ \cite[Theorems 5.3, 5.6
and 6.16]{voganzuckerman1984}.
\end{itemize}
Indeed, such a representation is unitary and has non-zero relative Lie algebra cohomology with coefficients in a
finite-dimensional representation (for the discrete series, because its infinitesimal character is regular and
integral). By Theorem 5.6 of loc.\ cit.\ it is therefore a module $A_\lieq(\lambda)$. By Theorem 6.16 there (cf.\
Proposition 6.3\,(c) and the remark following Theorem 2.5 there), it is tempered only if
$[\liel_\lieq,\liel_\lieq]\subseteq\liek$. Then $\liel_\lieq\cap\lies$ is central in $\liel_\lieq$, so for a
$\theta$-stable Borel subalgebra $\lieb'\subseteq\lieq$ containing a Cartan subalgebra of $\liel_\lieq\cap\liek$, the
non-compact roots in $\lieb'$ and in $\lieq$ agree. Hence $A_\lieq(\lambda)$ and $A_{\lieb'}(\lambda)$ have the same
data (a)--(c) of Theorem 5.3 there, and are isomorphic. In \cite{fultonharris1991} the orthogonal case is stated
without proof, with a reference to Zhelobenko, and the case $\GL_m\subseteq\GL_{m+1}$ is stated for polynomial
representations. The rational representations are twists of these by powers of $\det$, and the law for
$\U(m+1)\supseteq\U(m)$ follows by restriction of the holomorphic representations.

The weight $\lambda$ of the realization is compared with the coefficient system in
\cite[Lemma~\xnum{ind:lem:coefficientweight}{3.11} and Remark~\xnum{ind:rmk:coefficientweight}{3.12}]{indfunct}. Let
$\lieb\supseteq\liec$ be a $\theta$-stable Borel subalgebra with $\Delta(\lieu\cap\liek)\subseteq\Delta_K^+$, let
$\lambda$ be admissible and integral, and let $\pi^0$ be as in Theorem \ref{mult:thm:realization} for $\lieq=\lieb$. If
$H^*(\lieg,K^0;\pi^0\otimes F)\neq0$ for an irreducible finite-dimensional representation $F$ of $\lieg$, then
$\lambda|_\liet$ is the restriction to $\liet$ of the highest weight of $F$ with respect to $\lieb$. For the
Rankin--Selberg datum, the bottom layer of section~\ref{mult:sec:rslevi} is $\Gamma(Q,\Ll_{\mu_K})$
\cite[Lemma~\xnum{ind:lem:bottomgeo}{6.13}]{indfunct}. At a real place the formula (Wt) below is this comparison in coordinates.

\subsection{The Rankin--Selberg pair at a real place}\label{mult:sec:caseRSreal}

Let $n\geq2$, $F_v=\RR$, and let $G$, $H$, $K=\Oo(n+1)\times\Oo(n)$ and $L=\Oo(n)$ be as in section
\ref{mult:sec:rsdatum}. Let $\pi$ and $\sigma$ be irreducible cohomological essentially tempered $(\lieg,K)$-modules of
$\GL_{n+1}(\RR)$ and $\GL_n(\RR)$, and $V=\pi\otimes\sigma$. By Corollary \ref{mult:cor:R1R2} there are
$\theta$-stable Borel subalgebras, characters $\chi_\pi$, $\chi_\sigma$ and bottom layers $B_\pi\subseteq\pi$,
$B_\sigma\subseteq\sigma$ for which (R1) and (R2) hold for $\pi$ and for $\sigma$. We put $B=B_\pi\otimes B_\sigma$,
$\chi_V=\chi_\pi\otimes\chi_\sigma$, and give $V$ the product filtration. By Lemma \ref{mult:lem:productfiltration},
the K\"unneth formula and the paragraph following (R4) in section~\ref{mult:sec:hypothesesA}, (R1), (R2) and (R3)
hold for $V$ in the shape (b). We write $\lies_{n+1}=\lies'$ and $\lies_n=\lies_{H'}$, so that $F=\lies_n$.

The closed $K_\CC$-orbits are $Q_\pi=Q(\CC^{n+1})$ and $Q_\sigma=Q(\CC^n)$, in the notation introduced
before Lemma \ref{mult:lem:rsquadric} below. For $n$ odd, $Q_\sigma$ is connected and $Q_\pi$ has two components; for $n$ even, $Q_\pi$ is connected and $Q_\sigma$
has two components. Let $Q_\pi^0$, $Q_\sigma^0$ be components, $\mathcal X=Q_\pi^0\times Q_\sigma^0$, and $G_0=\SO(n,\CC)$,
acting diagonally. Every character $\varepsilon'$ of $L=\Oo(n)$ is trivial on $G_0$, so that the twist by
$\varepsilon'^{-1}$ in (G5)--(G7) does not change the $G_0$-modules involved. Let $\Ll_{\mu_\pi}$ and $\Ll_{\mu_\sigma}$ be the line bundles $\Ll_{\mu_K}$ of (R1) for $\pi$ and $\sigma$. Let
$\Gamma_\pi=\Gamma(\mathcal Y_\pi,\pr^*\Ll_{\mu_\pi})$ and
$\Gamma_\sigma=\Gamma(\mathcal Y_\sigma,\pr^*\Ll_{\mu_\sigma})$ be the graded modules of (R1) on the conormal bundles
of $Q_\pi$ and $Q_\sigma$, and let $\Gamma_\pi^0$ and $\Gamma_\sigma^0$ be their parts over $Q_\pi^0$ and $Q_\sigma^0$.
Here $\Gamma_\pi$ is an $S(\lies_n)$-module through $\lies_n\subseteq\lies_{n+1}$. For an $S(\lies_n)\otimes S(\lies_n)$-module $P$ we write $H_i(F;P)$ for the
Koszul homology of $F=\lies_n$ acting through $x\mapsto(x,-x)$. By (R2), the K\"unneth formula and
\eqref{mult:eq:koszulhomology},
$$
\mathbb H^{-i}(\mathcal X_Q,\mathcal K^Q_d)\;=\;H_i(F;\Gamma_\pi\otimes\Gamma_\sigma)_d,\qquad
\mathbb H^{-i}(\mathcal X,\mathcal K_d)\;=\;H_i(F;\Gamma_\pi^0\otimes\Gamma_\sigma^0)_d.
$$

\begin{lemma}\label{mult:lem:rscomponents}
For both characters $\varepsilon'$ of $L$ and all $i,d\geq0$,
$$
\dim\Hom_L\big(H_i(F;\Gamma_\pi\otimes\Gamma_\sigma)_d,\varepsilon'\big)\;=\;\dim H_i(F;\Gamma_\pi^0\otimes\Gamma_\sigma^0)_d^{\SO(n)}.
$$
In particular \textup{(G7)} holds, with equality.
\end{lemma}

\begin{proof}
Let $n$ be odd. Then $\delta=-{\bf1}_n\in\Oo(n)\smallsetminus\SO(n)$ is central in $L=\SO(n)\times\{1,\delta\}$ and
acts trivially on $F$. It acts on $\Gamma_\sigma$ by a scalar, $\Gamma_\sigma$ living over the connected $Q_\sigma$
and $\delta$ being central in $\GL_n$. As an element of $\Oo(n+1)$ it is $\diag(-{\bf1}_n,1)$, of determinant $-1$,
so that it exchanges the two components of $Q_\pi$, and $\Gamma_\pi=\Gamma_\pi^0\oplus\delta\Gamma_\pi^0$ as
$S(\lies_n)$-modules, the summands being $\SO(n)$-stable. Hence $H_i(F;\Gamma_\pi\otimes\Gamma_\sigma)=T\oplus\delta T$ with
$T=H_i(F;\Gamma_\pi^0\otimes\Gamma_\sigma)$, $\delta$ mapping $T$ onto $\delta T$ up to the scalar on $\Gamma_\sigma$. A
vector $t+\delta t'$, $t,t'\in T$, is $(L,\varepsilon')$-isotypic if and only if $t\in T^{\SO(n)}$ and $t'$ is
determined by $t$ and $\varepsilon'(\delta)$; so the projection to $T$ is an isomorphism of the
$(L,\varepsilon')$-isotypic part onto $T^{\SO(n)}$, for both $\varepsilon'$. Let $n$ be even, and
$\delta\in\Oo(n)\smallsetminus\SO(n)$. Then $\Gamma_\sigma=\Gamma_\sigma^0\oplus\delta\Gamma_\sigma^0$ is induced from
$\Gamma_\sigma^0$ as an $\Oo(n)$-equivariant $S(\lies_n)$-module, and so is $\Gamma_\pi\otimes\Gamma_\sigma$ from
$\Gamma_\pi\otimes\Gamma_\sigma^0$, $Q_\pi$ being connected; the Koszul complex commutes with this induction, so that
$H_i(F;\Gamma_\pi\otimes\Gamma_\sigma)=\mathrm{Ind}_{\SO(n)}^{\Oo(n)}H_i(F;\Gamma_\pi\otimes\Gamma_\sigma^0)$, and Frobenius
reciprocity gives the claim for both $\varepsilon'$, as $\varepsilon'|_{\SO(n)}=1$. By (R3) and the displayed
identifications, $d_r(\varepsilon)=\dim\Hom_L(\mathbb H^0(\mathcal X_Q,\mathcal K^Q_r),\varepsilon')$ with
$\varepsilon'=\varepsilon\cdot\chi_V|_L^{-1}$, which is $\dim\mathbb H^0(\mathcal X,\mathcal K_r\otimes\varepsilon'^{-1})^{G_0}$
by the case $i=0$; this is (G7), with equality.
\end{proof}

{\em The bottom layers.} In the coordinates of the proof of Corollary \ref{mult:cor:R1R2}, using the data
$(\lieb,\lambda)$ constructed there, let $\mu_\pi=(k_1,\dots,k_{\lfloor(n+1)/2\rfloor})$ and
$\mu_\sigma=(l_1,\dots,l_{\lfloor n/2\rfloor})$ be the weights $\mu_K$ of (R1) for $\pi$ and $\sigma$. The highest
weights of the bottom layers are $-w_{0,K}\mu_\pi$ and $-w_{0,K}\mu_\sigma$ (Theorem \ref{mult:thm:hodge}\,(iv)), which
differ from $\mu_\pi$ and $\mu_\sigma$ at most by the sign of the last coordinate. Here $k_1>k_2>\cdots>0$ and
$l_1>l_2>\cdots>0$. We set $\lambda_\pi=\mu_\pi-2\rho(\lieu\cap\lies)$ and
$\lambda_\sigma=\mu_\sigma-2\rho(\lieu\cap\lies)$ for the corresponding weights $\lambda|_\liet$. From the multiset
$\Delta(\lieu\cap\lies)$ determined in the proof of Corollary \ref{mult:cor:R1R2}, the coefficient of $e_j$ in
$2\rho(\lieu\cap\lies)$ for $\GL_m(\RR)$ is $2+2(r-j)$ for $m=2r$ and $3+2(r-j)$ for $m=2r+1$, i.\,e.\ $m+2-2j$. Hence
$\lambda_{\pi,j}=k_j-(n+3-2j)$ and $\lambda_{\sigma,j}=l_j-(n+2-2j)$. We consider
the condition
\begin{itemize}
\item[(Il)] $k_j>l_j>k_{j+1}$ whenever the terms are defined.
\end{itemize}

\begin{lemma}[{\cite[Lemma~\xnum{ind:lem:rsrealinterlacing}{3.13}]{indfunct}}]\label{mult:lem:rsrealinterlacing}
Let $\pi$, $\sigma$ be cohomological for the irreducible algebraic representations $M_\mu$, $M_\nu$ of
$\GL_{n+1}$ and $\GL_n$, of highest weights $\mu=(\mu_1,\dots,\mu_{n+1})$ and $\nu=(\nu_1,\dots,\nu_n)$, i.\,e.\
$H^*(\lieg,K^0;\pi\otimes M_\mu)\neq0$ and $H^*(\lieg,K^0;\sigma\otimes M_\nu)\neq0$. Then, in these coordinates,
$$
\lambda_\pi\;=\;(\mu_j-\mu_{n+2-j})_j,\qquad\lambda_\sigma\;=\;(\nu_j-\nu_{n+1-j})_j.
\leqno{(\mathrm{Wt})}
$$
If moreover
$$
\Hom_{\GL_n(\CC)}\big(M_\mu\otimes M_\nu,\det{}^{\,a}\big)\;\neq\;0\quad\mbox{for some }a\in\ZZ,
\leqno{(\mathrm{Bal}_\RR)}
$$
then \textup{(Il)} holds.
\end{lemma}

The lemma is proved in \cite{indfunct}, for every $n\geq1$, from the comparison of weights recalled above, the proof of
Corollary \ref{mult:cor:R1R2} and (Br) for $\GL_{n+1}\supseteq\GL_n$. The formula (Wt) is invariant under
$\mu\mapsto\mu^\vee$, so that it does not matter whether one asks for cohomology with coefficients in $M_\mu$ or in its
dual.

Condition (Il) concerns the bottom layers only. It is the condition under which we verify (M) below. For every $n\geq2$ and for parameters at positive distance from the interlacing ones, (G5) fails for every choice of
cocharacters and the method does not apply (Remark \ref{mult:rmk:rsrealrange}, Proposition
\ref{mult:prop:rsrealfailure}). For parameters at distance $0$ that violate (Il), i.\,e.\ with $k_j=l_j$ or
$l_j=k_{j+1}$ for some $j$, we do not know whether (G5) holds for $n\geq3$. For $n=2$ and $k_1=l_1$ it does hold, with
(M$^+$) at one of the two non-open orbits (Proposition \ref{mult:prop:rsrealtwo}).

{\em The orbits and the positivity.} We determine the $G_0$-orbits on $\mathcal X$ and construct the
cocharacters of (G4) for every $n$. Fix a point $x'\in Q_\sigma^0$ and let $B_L$ be the Borel subgroup of $\SO(n,\CC)$ fixing $x'$. The $G_0$-orbits on
$\mathcal X$ correspond to the $B_L$-orbits on $Q_\pi^0$ via $\mathcal C\ni y=(p,x')\leftrightarrow B_Lp$, with
$S_{\mathcal C}=B_L\cap B_p$ and $\mathrm{codim}_{\mathcal X}\mathcal C=\mathrm{codim}_{Q_\pi^0}B_Lp$. The slices are
$\Sigma_\pi\times\{x'\}$, where $\Sigma_\pi$ is a slice of Lemma \ref{mult:lem:bigcell} in $Q_\pi^0$ transversal to
$B_Lp$; they are transversal to $\mathcal C$, since $\lieso_n\to T_{x'}Q_\sigma$ is onto with kernel $\lieb_L$.
Condition ($\Omega$), i.\,e.\ (G2), holds because $\lies_n$ is self-dual. The pair is strongly tempered
(section~\ref{mult:sec:ggpsetting}), so $\dim B_L=\dim Q^0_\pi$, either by Corollary \ref{mult:cor:openorbitU}\,(iii)
(which gives $\dim S_0=0$) or by the count in the proof of Theorem \ref{mult:thm:rsorbits}\,(iii) below. We shall see
that $S_0$ is trivial, so $e=\dim\lies_n-\mathrm{rk}\,N=0$ by Corollary \ref{mult:cor:openorbitU}, and $R_{y_0}=0$ as
soon as $Z_{y_0}=0$. The
argument is a recursion on $n$ along the first line of the flag; it uses no machine computation.

Everything is over $\CC$. By a {\em datum of size} $n\geq0$ we mean an orthogonal space
$\mathsf V$ of dimension $n+1$ with form $(\ ,\ )$, a vector $e_0$ with $(e_0,e_0)=1$, and, in
$\mathsf V_n=e_0^\perp$, with $r=\lfloor n/2\rfloor$, vectors $f_{\pm1},\dots,f_{\pm r}$ and, for $n$
odd, $f_0$, with $(f_a,f_{-b})=\delta_{ab}$, $(f_a,f_b)=(f_{-a},f_{-b})=0$ for $a,b\geq1$,
$(f_0,f_0)=1$ and $f_0\perp f_{\pm a}$. Let
$$
(b_1,\dots,b_n)\;=\;(f_1,\dots,f_r,[f_0],f_{-r},\dots,f_{-1}),
$$
so that $(b_i,b_k)=\delta_{i+k,n+1}$, $\mathsf V_k=\langle b_1,\dots,b_k\rangle$, and $x'=\mathsf V_\bullet$, the
self-dual flag of $\mathsf V_n$. Let $B_L$ be its stabilizer in $L^0=\SO(\mathsf V_n)$, acting on $\mathsf V$ with $e_0$ fixed. Let $T_L\subseteq B_L$
be the torus acting on $f_{\pm a}$ by $t_a^{\pm1}$ and trivially on $f_0$ and $e_0$, and let $U_L$ be the unipotent
radical of $B_L$. Denote by $e_a\in X^*(T_L)$ the character $t\mapsto t_a$ and by $e_a^\vee$ the dual basis of
$X_*(T_L)$; for $J\subseteq\{1,\dots,r\}$, let $T_J\subseteq T_L$ be the subtorus with $t_l=1$ for $l\notin J$. In the
application, $\mathsf V=\CC^{n+1}$, the complexifications of $\Oo(n+1)$ and of $L=\Oo(n)$ are $\Oo(\mathsf V)$ and
$\Oo(\mathsf V_n)$, and $x'$ lies in a component $Q_\sigma^0$ of $Q_\sigma$. Let $X^\dagger$ be the adjoint of
$X\in\liegl(\mathsf V)$, and set $\liek_\pi=\{X^\dagger=-X\}$ and $\lies_{n+1}=\{X^\dagger=X\}$. We regard
$\liegl(\mathsf V_n)$ as consisting of those $X$ with $X(\mathsf V_n)\subseteq \mathsf V_n$ and $Xe_0=0$, and put
$\liel=\liek_\pi\cap\liegl(\mathsf V_n)$ and $\lies_n=\lies_{n+1}\cap\liegl(\mathsf V_n)$. Finally, let $\lieb_{x'}$,
$\lieu_{x'}\subseteq\liegl(\mathsf V_n)$ be the upper and strictly upper triangular matrices in the basis $(b_i)$,
respectively, and set $\lieb_L=\liel\cap\lieb_{x'}$ and $\lieu_L=\liel\cap\lieu_{x'}$.

For an orthogonal space $U$ let $Q(U)$ be the variety of flags $E_1\subset\cdots\subset E_d$
of isotropic subspaces, $\dim E_k=k$, $d=\lfloor\dim U/2\rfloor$; by $E_k\mapsto E_k$,
$E_k^\perp$ it is the variety of self-dual complete flags of $U$, and $Q(\mathsf V)$ is the
closed orbit $Q_\pi$ of the complexification of $\Oo(n+1)$. For $p\in Q(\mathsf V)$ with full self-dual flag $W_\bullet$, let $B_p$ be the stabilizer of $p$ in $\SO(\mathsf V)$, and let
$\lieb_p$, $\lieu_p\subseteq\liegl(\mathsf V)$ consist of those $X$ satisfying $X(W_k)\subseteq W_k$ and
$X(W_k)\subseteq W_{k-1}$, respectively. For $\mathcal C=B_Lp$, we set $S_{\mathcal C}=B_L\cap B_p$ and
$T_{\mathcal C}=T_L\cap B_p$. With the orthogonals taken for the trace form of
$\liegl(\mathsf V)$, put
$$
\begin{gathered}
N^*(p)=(\lieu_p\cap\liek_\pi)\cap\lieb_L^\perp,\quad
Z(p)=(\lieu_p\cap\lies_{n+1})\cap(\lies_n\cap\lieb_{x'})^\perp,\\
R(p)=\lies_n\cap\lieb_{x'}\cap\lieb_p,\quad
\lieu_{\mathcal C}(p)=\lieu_L\cap\lieb_p.
\end{gathered}
$$
At $y=(p,x')$, the first three spaces are $N_{\mathcal C}^*$, $Z_y$ and $R_y$ with the adjoint action, by Theorem
\ref{mult:thm:U}\,(1), (2) (applied to the trace forms, which satisfy (U0)) and Lemma \ref{mult:lem:rscompression} below,
and $\lieu_{\mathcal C}(p)$ is $\lieu_{\mathcal C}$ by Theorem \ref{mult:thm:rsorbits}\,(ii) below. The same notation
is used for the data occurring in the recursion. For $x$, $y$ among the vectors $f_{\pm a}$, $f_0$, $e_0$, let
$E_{x,y}$ be the endomorphism mapping $y$ to $x$ and the other vectors to $0$. Its $T_L$-weight is
$\mathrm{wt}\,x-\mathrm{wt}\,y$, where the vectors have weights $\pm e_a$ and $0$. The Lie algebra $\lieu_L$ is spanned
by $X^-_{ab}=E_{f_a,f_b}-E_{f_{-b},f_{-a}}$ and $X^+_{ab}=E_{f_a,f_{-b}}-E_{f_b,f_{-a}}$ for $1\leq a<b\leq r$,
together with $X^0_a=E_{f_a,f_0}-E_{f_0,f_{-a}}$ for $n$ odd.

\begin{lemma}\label{mult:lem:rsquadric}
Every $B_L$-orbit of isotropic lines in $\mathsf V$ contains exactly one of the lines
\begin{itemize}
\item[(A)] $\CC f_j$, $j\in\{\pm1,\dots,\pm r\}$;
\item[(B1)] $\CC(\alpha f_0+e_0)$, $\alpha=\pm i$, for $n$ odd;
\item[(B2)] $\CC w_j$, $w_j=-\frac12f_j+e_0+f_{-j}$, $1\leq j\leq r$.
\end{itemize}
\end{lemma}

\begin{proof}
Write an isotropic line as $\CC(u+ce_0)$, $u\in \mathsf V_n$, so that $u\neq0$, and let $m$
be minimal with $u\in \mathsf V_m$. As $B_L$ fixes $e_0$ and preserves $\mathsf V_n$ and every
$\mathsf V_k$, whether $c=0$ and the index $m$ are invariants. If $n$ is odd and
$m=r+1$, then $u\equiv\alpha f_0$ modulo $\mathsf V_r$, $(u,u)=\alpha^2$ as $\mathsf V_r$ is isotropic
and orthogonal to $f_0$, so $c\neq0$, and for $c=1$, $\alpha=\pm i$; an element of
$B_L$ acts on $\mathsf V_k/\mathsf V_{k-1}$ and $\mathsf V_{n+1-k}/\mathsf V_{n-k}$ by $t_k$, $t_k^{-1}$, $k\leq r$,
and, having determinant $1$, trivially on $\mathsf V_{r+1}/\mathsf V_r$, so that $\alpha$ is an
invariant as well. The lines of (A) have $c=0$ and $m=j$, resp.\ $m=n+1-|j|$ for
$j<0$, those of (B1) $c\neq0$, $m=r+1$ and the two values of $\alpha$, and those of
(B2) $c\neq0$ and $m=n+1-j$. So they lie in distinct orbits.

Conversely, if $m\leq r$, then $u\in \mathsf V_m$ is isotropic, so $c=0$; we may take
$u=f_m+\sum_{a<m}\lambda_af_a$, and $\prod_{a<m}\exp(-\lambda_aX^-_{am})\in U_L$ maps it
to $f_m$. If $n$ is odd and $m=r+1$, take $c=1$, $u=\alpha f_0+\sum_a\lambda_af_a$;
$\prod_a\exp(-\alpha^{-1}\lambda_aX^0_a)$ maps $u+e_0$ to $\alpha f_0+e_0$. Let
$m=n+1-j$, $1\leq j\leq r$. If $c=0$ we normalize the coefficient of $f_{-j}$ to
$1$; if $c\neq0$ we take $c=1$ and normalize it to $1$ by the element of $T_{\{j\}}$
with $t_j$ equal to it. Then
$u=f_{-j}+\sum_{l>j}\mu_lf_{-l}+[\gamma f_0]+\sum_{l>j}\nu_lf_l+\sum_{a<j}\lambda_af_a+\delta f_j$.
The element $\exp(\mu_lX^-_{jl})$ maps $f_{-j}$ to $f_{-j}-\mu_lf_{-l}$ and $f_l$ to
$f_l+\mu_lf_j$ and fixes the other basis vectors; applied for all $l>j$ it removes
the $f_{-l}$, $l>j$. Then, for $n$ odd, $\exp(\gamma X^0_j)$, which maps $f_{-j}$ to
$f_{-j}-\gamma f_0-\frac12\gamma^2f_j$ and $f_0$ to $f_0+\gamma f_j$, removes $f_0$; then
the $\exp(\nu'_lX^+_{jl})$, mapping $f_{-j}$ to $f_{-j}-\nu'_lf_l$ and $f_{-l}$ to
$f_{-l}+\nu'_lf_j$, remove the $f_l$, $l>j$, the coefficients $\nu'_l$ being the
current ones and the $f_{-l}$ being absent; finally the $\exp(-\lambda'_aX^+_{aj})$,
$a<j$, mapping $f_{-j}$ to $f_{-j}-\lambda'_af_a$ and $f_{-a}$ to $f_{-a}+\lambda'_af_j$,
remove the $f_a$, $a<j$. The result $f_{-j}+\delta'f_j+ce_0$ is isotropic, so
$2\delta'+c^2=0$: it is $f_{-j}$ if $c=0$ and $w_j$ if $c=1$.
\end{proof}

\begin{lemma}\label{mult:lem:rspeel}
Let $U=\langle f_1,f_{-1}\rangle\oplus U_0$ be an orthogonal space, $\dim U\geq2$,
$(f_1,f_{-1})=1$, $f_{\pm1}$ isotropic, $d=\lfloor\dim U/2\rfloor$, and
$P_1=(T_1\times\SO(U_0))\ltimes U_{P_1}$ the stabilizer of $\CC f_1$ in $\SO(U)$, with
$T_1$ acting on $f_{\pm1}$ by $t^{\pm1}$ and trivially on $U_0$, and
$U_{P_1}=\{g_v:v\in U_0\}$,
$$
g_v(f_1)=f_1,\qquad g_v(u)=u+(v,u)f_1\ \ (u\in U_0),\qquad g_v(f_{-1})=f_{-1}-v-\tfrac12(v,v)f_1.
$$
For $1\leq s\leq d$, $\epsilon=\pm1$ and $E'\in Q(U_0)$ let $\mathrm{ins}_{s,\epsilon}(E')\in Q(U)$
be the flag $E_k=E'_k$ for $k<s$ and $E_k=E'_{k-1}\oplus\CC f_{\epsilon}$ for $k\geq s$. Let
$H_0\subseteq\SO(U_0)$ be a subgroup and $H_1=(T_1\times H_0)\ltimes U_{P_1}$. Then every
$H_1$-orbit on $Q(U)$ contains a flag $\mathrm{ins}_{s,\epsilon}(E')$, and
$\mathrm{ins}_{s,\epsilon}(E')$, $\mathrm{ins}_{\tilde s,\tilde\epsilon}(\tilde E')$ lie in the
same $H_1$-orbit if and only if $s=\tilde s$, $\epsilon=\tilde\epsilon$ and $E'$, $\tilde E'$
lie in the same $H_0$-orbit.
\end{lemma}

\begin{proof}
With $X_v=f_1\otimes(v,\cdot)-v\otimes(f_1,\cdot)$ one has $X_v^3=0$ and
$g_v=\exp(X_v)$. An element of $P_1$ acts on $\CC f_1$ by some $t$ and on
$f_1^\perp/\CC f_1\cong U_0$ by some $h\in\SO(U_0)$; dividing by $(t,h)$ we may assume
both trivial, and then by a unique $g_v$ the element fixes $f_1$ and $U_0$
pointwise, hence $f_{-1}$, the unique isotropic vector orthogonal to $U_0$ with
$(f_{-1},f_1)=1$. This is the decomposition of $P_1$.

Let $\pi_0:f_1^\perp=\CC f_1\oplus U_0\to U_0$ be the projection, which is isometric. Let
$E\in Q(U)$. If $E_d\subseteq f_1^\perp$, then $E_d+\CC f_1$ is isotropic, so
$f_1\in E_d$ by maximality; conversely $f_1\in E_d$ implies $E_d\subseteq f_1^\perp$. In
the case $f_1\in E_d$, put $\epsilon=+1$, let $s$ be minimal with $f_1\in E_s$, and
$E'_k=\pi_0(E_k)$ for $k<s$, $E'_k=\pi_0(E_{k+1})$ for $s\leq k<d$. In the case
$f_1\notin E_d$, put $\epsilon=-1$, let $s$ be minimal with $E_s\not\subseteq f_1^\perp$, and
$E'_k=\pi_0(E_k)$ for $k<s$, $E'_k=\pi_0(E_{k+1}\cap f_1^\perp)$ for $s\leq k<d$. In both
cases $E'\in Q(U_0)$, $f_1$ not lying in the spaces projected. As $P_1$ preserves $\CC f_1$
and $f_1^\perp$, the pair $(s,\epsilon)$ is an invariant, and $E\mapsto E'$ is
$P_1$-equivariant, $(t,h)g_v$ acting on $Q(U_0)$ through $h$, as $\pi_0$ identifies
$f_1^\perp/\CC f_1$ with $U_0$.

If $\epsilon=+1$, then $E_{s-1}=\{u+\lambda(u)f_1:u\in E'_{s-1}\}$ for a linear form
$\lambda$; choose $v\in U_0$ with $(v,u)=-\lambda(u)$ on $E'_{s-1}$. Then $g_v$ maps $E_k$ to
$E'_k$ for $k<s$, and it preserves $E_k=E'_{k-1}\oplus\CC f_1\subseteq f_1^\perp$ for $k\geq s$;
so $g_vE=\mathrm{ins}_{s,+}(E')$. If $\epsilon=-1$, let $w\in E_s$ with $(w,f_1)=1$,
$w=f_{-1}+u_0+\alpha f_1$, $u_0\in U_0$. Isotropy gives $\alpha=-\frac12(u_0,u_0)$, and
$g_{u_0}(w)=f_{-1}$. Then $\tilde E=g_{u_0}E$ has $f_{-1}\in\tilde E_s$, so
$\tilde E_d\subseteq f_{-1}^\perp$ and $\tilde E_k\cap f_1^\perp\subseteq U_0$; as $\tilde E'=E'$, we get
$\tilde E_k=E'_k$ for $k<s$ and $\tilde E_k=(\tilde E_k\cap f_1^\perp)\oplus\CC f_{-1}=E'_{k-1}\oplus\CC f_{-1}$
for $k\geq s$, i.\,e.\ $\tilde E=\mathrm{ins}_{s,-}(E')$. This proves the first assertion. If
$(t,h)g_v$ maps $\mathrm{ins}_{s,\epsilon}(E')$ to $\mathrm{ins}_{\tilde s,\tilde\epsilon}(\tilde E')$,
the invariants agree and $\tilde E'=hE'$, by equivariance, the map $E\mapsto E'$ sending
$\mathrm{ins}_{s,\epsilon}(E')$ to $E'$. Conversely $h\in H_0$, acting trivially on
$f_{\pm1}$, maps $\mathrm{ins}_{s,\epsilon}(E')$ to $\mathrm{ins}_{s,\epsilon}(hE')$.
\end{proof}

\begin{lemma}\label{mult:lem:rsstabilizer}
Let $W_1$ be a line of Lemma \ref{mult:lem:rsquadric} and $\bar g$ the element of
$\Oo(W_1^\perp/W_1)$ induced by $g\in\mathrm{Stab}_{B_L}(W_1)$. Then
$\{\bar g\}$ is the following group.
\begin{itemize}
\item[(A)] $W_1=\CC f_j$, $k=|j|$: under $W_1^\perp/W_1\cong \mathsf V'=\mathsf V'_n\oplus\CC e_0$,
$\mathsf V'_n=\langle f_l:|l|\neq k\rangle\,[\oplus\,\CC f_0]$, the Borel subgroup $B_{L'}$ of
$\SO(\mathsf V'_n)$ of the datum $\mathsf V'$ of size $n-2$ (the basis $(b_i)$ with $f_{\pm k}$
deleted); $g\mapsto\bar g$ restricts to the inclusion on the subgroup of $B_L$ acting
trivially on $f_{\pm k}$, which is $B_{L'}$.
\item[(B1)] $W_1=\CC(\alpha f_0+e_0)$: $\mathrm{Stab}_{B_L}(W_1)$ is the stabilizer of $f_0$
in $B_L$, i.\,e.\ the Borel subgroup $B''$ of $\SO(\mathsf V''_n)$, $\mathsf V''_n=\langle f_{\pm1},\dots,f_{\pm r}\rangle$,
stabilizing $\mathsf V_1\subset\cdots\subset \mathsf V_r$, and $\mathsf V''_n\cong W_1^\perp/W_1$ identifies $\bar g$ with $g|_{\mathsf V''_n}$.
\item[(B2)] $W_1=\CC w_j$: let $\mathsf V_{\rm top}=\langle f_{\pm1},\dots,f_{\pm(j-1)}\rangle$,
$\tilde e_j=e_0-f_j$ and
$$
\mathsf V_{\rm mid}\;=\;\langle f_{\pm(j+1)},\dots,f_{\pm r}\rangle\,[\oplus\,\CC f_0]\oplus\CC\tilde e_j,
$$
a datum of size $n-2j$ with $\tilde e_j$ in the role of $e_0$, and $B_{\rm mid}$ its Borel
subgroup. Then $\mathsf V=\langle w_j,f_j\rangle\oplus \mathsf V_{\rm top}\oplus \mathsf V_{\rm mid}$ orthogonally,
$U:=\mathsf V_{\rm top}\oplus \mathsf V_{\rm mid}\cong W_1^\perp/W_1$, and $g\mapsto\bar g$ is an isomorphism
of $\mathrm{Stab}_{B_L}(W_1)$ onto
$$
H'\;=\;(T_{\{1,\dots,j-1\}}\times B_{\rm mid})\ltimes U_{P'}\;\subseteq\;P'\;=\;(T_{\{1,\dots,j-1\}}\times\SO(\mathsf V_{\rm mid}))\ltimes U_{P'},
$$
$P'$ the stabilizer in $\SO(U)$ of $\langle f_1\rangle\subset\cdots\subset\langle f_1,\dots,f_{j-1}\rangle$,
with its Levi decomposition, $T_{\{1,\dots,j-1\}}$ acting trivially on $\mathsf V_{\rm mid}$.
\end{itemize}
\end{lemma}

\begin{proof}
(A) $g$ acts on $W_1$ by some $\lambda$, hence on $\mathsf V/W_1^\perp\cong\CC f_{-j}$ by
$\lambda^{-1}$, and $\bar g$ fixes $e_0$ and preserves the image of $\mathsf V_n\cap W_1^\perp$,
which is $\mathsf V'_n$, with determinant $\det(g|_{\mathsf V_n})\lambda^{-1}\lambda=1$. The images of the
$\mathsf V_m\cap W_1^\perp$ are the subspaces of the flag of $\mathsf V'_n$ for the basis with $f_{\pm k}$
deleted, so $\bar g\in B_{L'}$; the elements of $B_L$ acting trivially on $f_{\pm k}$
are $B_{L'}$, and for them $\bar g=g|_{\mathsf V'}$.

(B1) $g(\alpha f_0+e_0)=\alpha g(f_0)+e_0$ lies in $W_1$ if and only if $g(f_0)=f_0$. An
element of $\SO(\mathsf V_n)$ fixing $f_0$ preserves $\mathsf V''_n=f_0^\perp\cap \mathsf V_n$, with determinant
$1$, and preserves $\mathsf V_\bullet$ if and only if its restriction preserves
$\mathsf V_1\subset\cdots\subset \mathsf V_r$, as $\mathsf V_{r+1}=\mathsf V_r\oplus\CC f_0$ and $\mathsf V_{n-k}=\mathsf V_k^\perp\cap \mathsf V_n$.
$\mathsf V''_n\subseteq W_1^\perp$ is a complement of $W_1$.

(B2) The orthogonality relations and $(w_j,f_j)=1$, $(\tilde e_j,\tilde e_j)=1$ are
direct, and $W_1^\perp=\CC w_j\oplus U$. Put $u_j=-\frac12f_j+f_{-j}$ and
$v_j=\frac12f_j+f_{-j}$. Then $(u_j,u_j)=-1$, $(v_j,v_j)=1$, $u_j\perp v_j$,
$w_j=u_j+e_0$, $f_j=v_j-u_j$ and $v_j+\tilde e_j=w_j$, and the projection
$W_1^\perp\to W_1^\perp/W_1$ restricts to an isometry
$\iota:u_j^\perp\cap \mathsf V_n\to W_1^\perp/W_1$, equivariant for $\mathrm{Stab}_{L^0}(W_1)$, which
is the identity on the $f_{\pm a}$, $a\neq j$, and on $f_0$, and maps $v_j$ to the class
of $-\tilde e_j$. For $g\in L^0$, $g(u_j)+e_0\in W_1$ if and only if $g(u_j)=u_j$, so that
$\mathrm{Stab}_{L^0}(W_1)\cong\SO(u_j^\perp\cap \mathsf V_n)$ by restriction, and through $\iota$ this is
$\SO(W_1^\perp/W_1)$; we identify $u_j^\perp\cap \mathsf V_n$ with $U$ by $\iota$. For $g$ in it, with
extension $\tilde g$ fixing $u_j$, $\tilde g\in B_L$ if and only if $\tilde g(\mathsf V_k)=\mathsf V_k$ for
$k\leq r$. For $k<j$, $\mathsf V_k\subseteq u_j^\perp$, and the condition is $g\in P'$. For $k=j$,
$\tilde g(f_j)=g(v_j)-u_j$, and $g(v_j)-u_j=cf_j+x$ with $x\in \mathsf V_{j-1}$ is equivalent to
$g(v_j)-cv_j-x=(1-c)u_j$, whose left hand side lies in $u_j^\perp$; given the condition
for $k<j$, the condition for $k=j$ is therefore $g(v_j)\in v_j+\mathsf V_{j-1}$. For $k>j$,
$\mathsf V_k=(\mathsf V_k\cap u_j^\perp)\oplus\CC f_j$ with
$\mathsf V_k\cap u_j^\perp=\mathsf V_{j-1}\oplus\langle f_{j+1},\dots,f_k\rangle$, as
$(f_j,u_j)=1$; given the conditions for $k\leq j$, the condition is that $g$ preserves
$\mathsf V_{j-1}\oplus\langle f_{j+1},\dots,f_k\rangle$. For $g\in P'$ the last two conditions
concern only the image $h$ of $g$ in $\SO(\mathsf V_{\rm mid})$, the action on
$\langle f_1,\dots,f_{j-1}\rangle^\perp/\langle f_1,\dots,f_{j-1}\rangle\cong \mathsf V_{\rm mid}$, and
say that $h$ fixes $\tilde e_j$ and preserves $\langle f_{j+1},\dots,f_k\rangle$, $j<k\leq r$,
i.\,e.\ $h\in B_{\rm mid}$.
\end{proof}

\begin{theorem}\label{mult:thm:rsorbits}
Let $n\geq0$. The $B_L$-orbits on $Q(\mathsf V)$ are finite in number, and every orbit
contains exactly one of the following flags $p$, defined by recursion on $n$. For
$n=0$, $Q(\mathsf V)$ is a point; for $n=1$ it consists of the two lines
$\CC(\pm if_0+e_0)$. For $n\geq2$, $p$ is $W_1$, a line of Lemma
\ref{mult:lem:rsquadric}, followed by the preimage in $W_1^\perp$ of a flag $E$ in
$W_1^\perp/W_1$, where:
\begin{itemize}
\item[(A)] $E=p'$ is a representative for the datum $\mathsf V'$ of Lemma
\ref{mult:lem:rsstabilizer}\,(A);
\item[(B1)] $E$ is $\langle f_{\epsilon_1a_1}\rangle\subset\langle f_{\epsilon_1a_1},f_{\epsilon_2a_2}\rangle\subset\cdots$
in $\mathsf V''_n$, with $\{a_1,\dots,a_r\}=\{1,\dots,r\}$ and $\epsilon_k=\pm1$;
\item[(B2)] $E=\mathrm{ins}_{s_1,\epsilon_1}(\mathrm{ins}_{s_2,\epsilon_2}(\cdots\mathrm{ins}_{s_{j-1},\epsilon_{j-1}}(p_{\rm mid})\cdots))$
in $U$ of Lemma \ref{mult:lem:rsstabilizer}\,(B2), the $a$-th insertion being that of
$\CC f_{\epsilon_aa}$ in $U^{(a)}=\langle f_{\pm a},\dots,f_{\pm(j-1)}\rangle\oplus \mathsf V_{\rm mid}$ at a
step $1\leq s_a\leq\lfloor\dim U^{(a)}/2\rfloor$, and $p_{\rm mid}$ a representative for
the datum $\mathsf V_{\rm mid}$.
\end{itemize}
Moreover, for every representative $p$:
\begin{itemize}
\item[(i)] $T_{\mathcal C}=T_L\cap B_p$ is $T_{\{k\}}\times T_{\mathcal C'}$ in case (A), $T_L$ in case (B1), and
$T_{\{1,\dots,j-1\}}\times T_{\mathcal C_{\rm mid}}$ in case (B2), $T_{\mathcal C'}$, $T_{\mathcal C_{\rm mid}}$ being
those of $p'$, $p_{\rm mid}$; so it is a coordinate subtorus $T_J$;
\item[(ii)] $S_{\mathcal C}=T_{\mathcal C}\ltimes U_{\mathcal C}$ with $U_{\mathcal C}=U_L\cap B_p$, which is connected with Lie
algebra $\lieu_L\cap\lieb_p=\lieu_L\cap\lieu_p$; so $S_{\mathcal C}$ is connected, $U_{\mathcal C}$ is its
unipotent radical and $T_{\mathcal C}$ a maximal torus;
\item[(iii)] each component of $Q(\mathsf V)$ contains exactly one orbit with $\dim T_{\mathcal C}=0$,
the orbit of the representative obtained by case (B2) with $j=1$ at every step (for $n$ odd
there are two such representatives, one in each component of $Q_\pi$); its
stabilizer is trivial, it is open, and every other orbit has smaller dimension.
\end{itemize}
\end{theorem}

\begin{proof}
For $n\leq1$, $B_L$ is trivial, and the two lines for $n=1$ lie in different
components, their intersection having dimension $0\not\equiv1$ modulo $2$. Let
$n\geq2$. The flags with first line $W_1$ correspond, by taking the quotient, to
$Q(W_1^\perp/W_1)$, equivariantly for $\mathrm{Stab}_{B_L}(W_1)$, so by Lemma
\ref{mult:lem:rsquadric} the orbits correspond to the orbits of the groups of Lemma
\ref{mult:lem:rsstabilizer} on $Q(W_1^\perp/W_1)$. In case (A) these are the $B_{L'}$-orbits on
$Q(\mathsf V')$. In case (B1), $B''=(T_{\{1\}}\times B''_1)\ltimes U_{P_1}$, with $B''_1$ the Borel
subgroup of $\SO\langle f_{\pm2},\dots,f_{\pm r}\rangle$, and Lemma \ref{mult:lem:rspeel}, applied $r$
times, gives the flags of (B1). In case (B2), let $P^{(a)}\subseteq\SO(U^{(a)})$ be the
stabilizer of $\langle f_a\rangle\subset\cdots\subset\langle f_a,\dots,f_{j-1}\rangle$, $P^{(a)}_1$ that of
$\CC f_a$, and $H^{(a)}=(T_{\{a,\dots,j-1\}}\times B_{\rm mid})\ltimes U_{P^{(a)}}$, so that
$H^{(1)}=H'$ and $H^{(j)}=B_{\rm mid}$. The Levi decompositions of the parabolic subgroups
$P^{(a)}\subseteq P^{(a)}_1$ give $P^{(a)}=(T_{\{a\}}\times P^{(a+1)})\ltimes U_{P^{(a)}_1}$ and
$U_{P^{(a)}}=U_{P^{(a+1)}}\ltimes U_{P^{(a)}_1}$, $U_{P^{(a)}_1}$ acting trivially on
$f_a^\perp/\CC f_a$ and so lying in $U_{P^{(a)}}$; hence
$H^{(a)}=(T_{\{a\}}\times H^{(a+1)})\ltimes U_{P^{(a)}_1}$, and Lemma \ref{mult:lem:rspeel}, applied
$j-1$ times, gives the flags of (B2). By induction there are finitely many
representatives, and they lie in distinct orbits.

(i), (ii). The flags of (B1) are $T_L$-stable, so $S_{\mathcal C}=T_L\ltimes(S_{\mathcal C}\cap U_L)$. In case (A),
write $g\in S_{\mathcal C}$ as $g=tu$, $t\in T_L$, $u\in U_L$. Then $u$ stabilizes $W_1$, $\bar t$ lies
in the torus and $\bar u$ in the unipotent radical of $B_{L'}$, and $\bar g=\bar t\bar u$
stabilizes $p'$; by induction and uniqueness of the decomposition in $B_{L'}$,
$\bar t\in T_{\mathcal C'}$, i.\,e.\ $t\in T_{\{k\}}\times T_{\mathcal C'}$, which stabilizes $p$, and then
$u=t^{-1}g\in U_L\cap B_p$. In case (B2), write $\bar g=(t_{\rm top},h)u'$ in $H'$; by the
equivariance in Lemma \ref{mult:lem:rspeel}, $h$ stabilizes $p_{\rm mid}$, so $h=t_{\rm mid}u_{\rm mid}$
with $t_{\rm mid}\in T_{\mathcal C_{\rm mid}}$, $u_{\rm mid}\in U_{\mathcal C_{\rm mid}}$, by induction. The
element $t$ of $B_L$ with $\bar t=(t_{\rm top},t_{\rm mid})$ acts diagonally on the
$f_{\pm a}$, $a\neq j$, and fixes $f_0$, $u_j$ and $v_j$, hence $f_{\pm j}$; so $t\in T_L$
with $t_j=1$, and $t$ stabilizes $p$, which is spanned by $w_j$, lines $\CC f_{\pm a}$ and
the lifts of the subspaces of $p_{\rm mid}$; $t^{-1}g$ is unipotent, and a unipotent
element of $B_L$ lies in $U_L$. In all cases $T_L\cap B_p$ is the torus stated: in
case (B2) an element of $T_L$ stabilizing $\CC w_j$ has $t_j=1$. Hence
$S_{\mathcal C}=T_{\mathcal C}\ltimes(U_L\cap B_p)$. For $u\in U_{\mathcal C}$, $X=\log u$ is a polynomial in $u$ without
constant term, so $X\in\lieu_L\cap\lieb_p$, $X^\dagger=\log(u^{-1})=-X$, and conversely
$\exp(zX)\in U_{\mathcal C}$ for $z\in\CC$; so $\exp:\lieu_L\cap\lieb_p\to U_{\mathcal C}$ is bijective and $U_{\mathcal C}$
connected. A nilpotent element of $\lieb_p$ acts by $0$ on the lines $W_k/W_{k-1}$, so
$\lieu_L\cap\lieb_p=\lieu_L\cap\lieu_p$.

(iii) By (i), $\dim T_{\mathcal C}=0$ only along case (B2) with $j=1$ at every step down to
$n\leq1$, and there $T_{\{1,\dots,j-1\}}$ and $U_{P'}$ are trivial and
$S_{\mathcal C}\cong S_{\mathcal C_{\rm mid}}$, so $S_{\mathcal C}=1$. There is one such representative for $n$ even
and two for $n$ odd. $\dim B_L=\dim Q_\pi^0$, namely $s^2$ for $n=2s$ and $s(s-1)$ for
$n=2s-1$, so their orbits have the dimension of $Q(\mathsf V)$, and every other orbit, with
$\dim S_{\mathcal C}\geq\dim T_{\mathcal C}\geq1$, a smaller one. Each component, being irreducible with
finitely many orbits, contains an open orbit, which therefore is one of these.
\end{proof}

In the application, the orbits in a component $Q_\pi^0$ are those of the representatives
lying in it, and by (ii) we may and do take $T_{\mathcal C}=T_L\cap B_p$ in
(G4). The torus $T_{\mathcal C}$ lies in a maximal torus $T_p$ of $B_p$, and $T_p\times T_L$ is a maximal torus of the
stabilizer $B_p\times B_{x'}$ of $y=(p,x')$ containing the diagonal $T_{\mathcal C}$, so Lemma \ref{mult:lem:bigcell}
gives the slices. For $n$ even, $Q_\sigma$ has two components. An element
$s\in\Oo(\mathsf V_n)\smallsetminus\SO(\mathsf V_n)$, e.\,g.\ the one exchanging $f_r$ and $f_{-r}$, maps $x'$ to the
other component, normalizes $\SO(\mathsf V_n)$ and preserves $Q_\pi$. Conjugation by $s$ then carries the orbits, the
spaces above and the tori for $x'$ to those for $sx'$, so it suffices to treat $x'$.

\begin{lemma}\label{mult:lem:rscompression}
For $X\in\liegl(\mathsf V)$ let $A=\pr_{\mathsf V_n}\circ X|_{\mathsf V_n}$, $\pr_{\mathsf V_n}$ the orthogonal
projection. Then, for $p\in Q(\mathsf V)$,
$$
N^*(p)=\{X\in\lieu_p\cap\liek_\pi:A\in\lieu_L\},\qquad Z(p)=\{X\in\lieu_p\cap\lies_{n+1}:A\in\lieu_{x'}\cap\lies_n\}.
$$
\end{lemma}

\begin{proof}
For $Y\in\liegl(\mathsf V_n)$, $\mathrm{tr}(XY)=\mathrm{tr}(AY)$, and $A\in\liel$, resp.\ $A\in\lies_n$, if
$X\in\liek_\pi$, resp.\ $X\in\lies_{n+1}$. In the basis $(b_i)$ the adjoint is
$X\mapsto JX^tJ$, $J$ the antidiagonal permutation matrix, so that $\lieb_{x'}$ and
$\lieu_{x'}$ are $\dagger$-stable and split as their parts in $\liel$ and $\lies_n$, which
are orthogonal for the trace form. The orthogonal of $\lieb_{x'}$ in $\liegl(\mathsf V_n)$ being
$\lieu_{x'}$, the orthogonal of $\lieb_L$ in $\liel$ is $\lieu_L$, and that of
$\lies_n\cap\lieb_{x'}$ in $\lies_n$ is $\lies_n\cap\lieu_{x'}$.
\end{proof}

\begin{lemma}\label{mult:lem:rsnegative}
Let $p\in Q(\mathsf V)$ have first line $\CC(u+e_0)$, $u\in \mathsf V_n$, let $T\subseteq T_L\cap B_p$ be a
torus and $\vartheta\in X_*(T)$ with $\langle\vartheta,\mathrm{wt}\,b_1\rangle\geq\cdots\geq\langle\vartheta,\mathrm{wt}\,b_n\rangle$.
Then $\langle\vartheta,\beta\rangle\geq0$ for every $T$-weight $\beta$ of $N^*(p)$, $Z(p)$, $R(p)$
and $\lieu_{\mathcal C}(p)$. If the inequalities are strict, then $\langle\vartheta,\beta\rangle>0$ for every
$T$-weight $\beta$ of $N^*(p)$, $Z(p)$ and $\lieu_{\mathcal C}(p)$.
\end{lemma}

\begin{proof}
$E_{b_i,b_k}$ has the $\vartheta$-weight
$\langle\vartheta,\mathrm{wt}\,b_i\rangle-\langle\vartheta,\mathrm{wt}\,b_k\rangle$, which is $\geq0$ for $i\leq k$, and
$>0$ for $i<k$ in the strict case; this gives the claim for
$R(p)\subseteq\lieb_{x'}$ and $\lieu_{\mathcal C}(p)\subseteq\lieu_{x'}$. Let $X\in N^*(p)\cup Z(p)$ be a
weight vector of weight $\beta$ with $\langle\vartheta,\beta\rangle<0$, resp.\ $\leq0$ in the
strict case. Then $A$ has weight $\beta$ and lies in $\lieu_{x'}$ by Lemma
\ref{mult:lem:rscompression}, so $A=0$ and $X(\mathsf V_n)\subseteq\CC e_0$. Write $X(e_0)=c+de_0$,
$c\in \mathsf V_n$. As $X\in\lieu_p$, $0=X(u+e_0)=c+((Xu,e_0)+d)e_0$, so $c=0$; as $X^\dagger=\pm X$,
$(Xv,e_0)=\pm(v,Xe_0)=\pm d(v,e_0)=0$ for $v\in \mathsf V_n$, so $X(\mathsf V_n)=0$, and then
$0=X(u+e_0)=de_0$. So $X=0$.
\end{proof}

\begin{lemma}\label{mult:lem:rsbtwo}
Let $n\geq2$ and $p$ a representative of case \textup{(B2)} with $j=1$, so that
$\mathsf V=\langle w_1,f_1\rangle\oplus \mathsf V_{\rm mid}$ and $p$ is $W_1=\CC w_1$ followed by
$\CC w_1\oplus E_k$, $E=p_{\rm mid}$. Regard $\liegl(\mathsf V_{\rm mid})\subseteq\liegl(\mathsf V)$ by extension by
$0$ on $\langle w_1,f_1\rangle$. Then $T_{\mathcal C}=T_{\mathcal C_{\rm mid}}$, and
$$
N^*(p)=N^*(p_{\rm mid}),\quad Z(p)=Z(p_{\rm mid}),\quad R(p)=R(p_{\rm mid}),\quad\lieu_{\mathcal C}(p)=\lieu_{\mathcal C_{\rm mid}}(p_{\rm mid}).
$$
\end{lemma}

\begin{proof}
Let $X\in N^*(p)$, $\sigma=-1$, or $X\in Z(p)$, $\sigma=1$, so that $X^\dagger=\sigma X$. By Lemma
\ref{mult:lem:rscompression}, $A(b_1)=0$, so $X(f_1)=ce_0$, and $Xw_1=0$ gives
$c=(w_1,Xf_1)=\sigma(Xw_1,f_1)=0$. So $X$ kills $\langle w_1,f_1\rangle$ and preserves its
orthogonal $\mathsf V_{\rm mid}$: $X=0\oplus X_{\rm mid}$. The full flag of $p$ consists of $0$, the
$\CC w_1\oplus E_k$, the $\CC w_1\oplus E_k^{\perp}$, $E_k^\perp$ the orthogonal in $\mathsf V_{\rm mid}$, $0\leq k$,
and $\mathsf V$, so that
$X\in\lieu_p$ if and only if $X_{\rm mid}\in\lieu_{p_{\rm mid}}$. The basis of $\mathsf V_n$ is $f_1$, the
basis $b'_1,\dots,b'_{n-2}$ of $\mathsf V_{\rm mid}\cap\tilde e_1^\perp=\langle f_{\pm2},\dots\rangle$, and
$f_{-1}$, with $\mathsf V_i=\CC f_1\oplus \mathsf V'_{i-1}$ for $1\leq i\leq n-1$. For $b'_{i-1}$ write
$X_{\rm mid}b'_{i-1}=y+\gamma\tilde e_1$, $y\in \mathsf V_{\rm mid}\cap\tilde e_1^\perp$; then
$A(b'_{i-1})=y-\gamma f_1$, which lies in $\mathsf V_{i-1}$ if and only if $y\in \mathsf V'_{i-2}$, the
condition for the compression of $X_{\rm mid}$ along $\tilde e_1$. At $f_{-1}=w_1-\frac12f_1-\tilde e_1$,
with $X_{\rm mid}\tilde e_1=z+\delta\tilde e_1$, $A(f_{-1})=-z+\delta f_1\in \mathsf V_{n-1}$ in any
case, and $A(f_1)=0$. With Lemma \ref{mult:lem:rscompression} for $\mathsf V$ and for $\mathsf V_{\rm mid}$ this
gives the first two equalities, the converse inclusions being the same computation.

Let $X\in R(p)$, $\sigma=1$, or $X\in\lieu_{\mathcal C}(p)$, $\sigma=-1$. Then $Xe_0=0$, $X(\mathsf V_n)\subseteq \mathsf V_n$,
$X(f_1)=af_1$, and $X(w_1)=\lambda w_1$; the $e_0$-component of $X(w_1)\in \mathsf V_n$ is $0$, so
$\lambda=0$, and $a=(w_1,Xf_1)=\sigma(Xw_1,f_1)=0$. So $X$ kills $w_1$, $f_1$, $e_0$, hence
$\tilde e_1$, and preserves $\langle f_1,f_{-1},e_0\rangle^\perp=\mathsf V_{\rm mid}\cap\tilde e_1^\perp$:
$X=0\oplus X_{\rm mid}$ with $X_{\rm mid}\tilde e_1=0$. As $X(f_{\pm1})=0$, the conditions
$X\in\lieb_{x'}$, resp.\ $\lieu_{x'}$, and $X\in\lieb_p$ are those for $X_{\rm mid}$ and $p_{\rm mid}$;
conversely the extension of an element of $R(p_{\rm mid})$, resp.\ $\lieu_{\mathcal C_{\rm mid}}(p_{\rm mid})$,
lies in $R(p)$, resp.\ $\lieu_{\mathcal C}(p)$. $T_{\mathcal C}=T_{\mathcal C_{\rm mid}}$ is Theorem \ref{mult:thm:rsorbits}\,(i).
\end{proof}

\begin{theorem}\label{mult:thm:rslp}
Let $n\geq1$, $\mathcal C$ a $B_L$-orbit on $Q(\mathsf V)$ and $p$ its representative of Theorem
\ref{mult:thm:rsorbits}.
\begin{itemize}
\item[(i)] If $\mathcal C$ is open, then $Z(p)=0$.
\item[(ii)] If $\mathcal C$ is not open, there is $\varphi\in X_*(T_{\mathcal C})$, whose non-zero coordinates
in the basis $(e_a^\vee)$ are a signed permutation of $1,\dots,\dim T_{\mathcal C}$, such that
$\langle\varphi,\beta\rangle\geq1$ for every $T_{\mathcal C}$-weight $\beta$ of $N^*(p)$ and of $Z(p)$, and
$\langle\varphi,\beta\rangle\geq0$ for every $T_{\mathcal C}$-weight $\beta$ of $R(p)$ and of $\lieu_{\mathcal C}(p)$.
\end{itemize}
In particular, for every $n\geq2$, $Z_{y_0}=0$ at the open orbits, and \textup{(G4)} holds at every non-open orbit, with
$T_{\mathcal C}=T_L\cap B_p$, on either component of $Q_\pi$ and for either component of $Q_\sigma$.
\end{theorem}

\begin{proof}
We argue by induction on $n$, including $n=0$, where $\lieu_p=0$. If $\mathcal C$ is open, then
$N^*(p)=0$, $\mathcal C$ having codimension $0$; so in the inductive step $\varphi=0$ satisfies the
inequalities for an open orbit, and we use this convention for $p'$, $p_{\rm mid}$. For
$n=1$ both orbits are open; for $X\in\lieu_p\cap\lies_2$, $p=\CC w$, $w=\pm if_0+e_0$, $X$ kills
$w$ and has image in $\CC w$, so $X=c\,w\otimes(w,\cdot)$, and its compression to
$\mathsf V_1=\CC f_0$ is $c(w,f_0)^2=-c$; as $\lieu_{x'}=0$, $X\in Z(p)$ forces $c=0$. Let $n\geq2$.
Since $\varphi\in X_*(T_{\mathcal C})\subseteq X_*(T_L)$, for a $T_{\mathcal C}$-weight vector
$X=\sum x_{x,y}E_{x,y}$ of weight $\beta$ every $E_{x,y}$ with $x_{x,y}\neq0$ has a $T_L$-weight
restricting to $\beta$, and $\langle\varphi,\beta\rangle=\langle\varphi,\mathrm{wt}\,x-\mathrm{wt}\,y\rangle$; we use
this without comment.

{\em Case (B2), $j=1$.} By Lemma \ref{mult:lem:rsbtwo} the four spaces and the torus are
those of $p_{\rm mid}$, and $\mathcal C$ is open if and only if the orbit of $p_{\rm mid}$ is (Theorem
\ref{mult:thm:rsorbits}\,(iii)). Take $\varphi=\varphi(p_{\rm mid})$; for open $\mathcal C$ this gives (i).

{\em Case (A).} $T_{\mathcal C}=T_{\{k\}}\times T_{\mathcal C'}$; let $S=\dim T_{\mathcal C'}$, $\varphi'$ the cocharacter for
$p'$, and $\xi_k=\mathrm{sgn}(j)e_k^\vee$, which acts by $1$, $0$, $-1$ on $f_j$, $\mathsf V'$, $f_{-j}$. Put
$\varphi=(S+1)\xi_k+\varphi'$. An element of $\lieb_p$ preserves $\CC f_j$ and
$W_n=f_j^\perp=\CC f_j\oplus \mathsf V'$, so the $\xi_k$-weights on $\lieb_p$, which contains the four
spaces, lie in $\{0,1,2\}$. If $\langle\xi_k,\beta\rangle\geq1$, a component $E_{x,y}$ has $x=f_j$ or
$y=f_{-j}$; the coordinates of $\varphi'$ have absolute value at most $S$ and vanish at $k$, so
$\langle\varphi,\beta\rangle\geq(S+1)-S=1$. The weight $0$ part of $\xi_k$ on $\liegl(\mathsf V)$ is
$\CC E_{f_j,f_j}\oplus\CC E_{f_{-j},f_{-j}}\oplus\liegl(\mathsf V')$; for $X=aE_{f_j,f_j}+bE_{f_{-j},f_{-j}}+X'$
in it, $X\in\lieu_p$ if and only if $a=b=0$ and $X'\in\lieu_{p'}$, $X\in\lieb_p$ if and only if
$X'\in\lieb_{p'}$, $X^\dagger=\pm X$ if and only if $b=\pm a$ and $X'^\dagger=\pm X'$, and the
compression $A$ is upper, resp.\ strictly upper, triangular if and only if that of $X'$
in $\mathsf V'_n$ is and, in the strict case, $a=b=0$. With Lemma \ref{mult:lem:rscompression}, the
weight $0$ parts of $N^*(p)$, $Z(p)$, $\lieu_{\mathcal C}(p)$ are $N^*(p')$, $Z(p')$, $\lieu_{\mathcal C'}(p')$, and that
of $R(p)$ is $\CC(E_{f_j,f_j}+E_{f_{-j},f_{-j}})\oplus R(p')$. On them $\varphi$ pairs as $\varphi'$,
and $\varphi'$ vanishes on $E_{f_j,f_j}+E_{f_{-j},f_{-j}}$; the induction hypothesis gives the
inequalities.

{\em Case (B1).} Here $T_{\mathcal C}=T_L$. The cocharacter $\varphi=\sum_a(r+1-a)e_a^\vee$ takes the
strictly decreasing values $r,\dots,1,0,-1,\dots,-r$ on $(b_i)$, and Lemma
\ref{mult:lem:rsnegative} applies.

{\em Case (B2), $j\geq2$.} $T_{\mathcal C}=T_{\{1,\dots,j-1\}}\times T_{\mathcal C_{\rm mid}}$,
$T_{\mathcal C_{\rm mid}}\subseteq T_{\{j+1,\dots,r\}}$; let $S=\dim T_{\mathcal C_{\rm mid}}$, $\varphi_{\rm mid}$ the
cocharacter for $p_{\rm mid}$, $\varphi_{\rm top}=\sum_{a<j}(S+j-a)e_a^\vee$ and
$\varphi=\varphi_{\rm top}+\varphi_{\rm mid}$. The values of $\varphi_{\rm top}$ on $(b_i)$ are
$S+j-1,\dots,S+1$, then $0$ on $f_j,\dots,f_{-j}$, then $-(S+1),\dots,-(S+j-1)$, weakly
decreasing, and the first line is $\CC(u_j+e_0)$; by Lemma \ref{mult:lem:rsnegative},
$\langle\varphi_{\rm top},\beta\rangle\geq0$ for the weights of the four spaces. If
$\langle\varphi_{\rm top},\beta\rangle>0$ and $E_{x,y}$ is a component, $\mathrm{wt}\,x$ or $\mathrm{wt}\,y$ is
$\pm e_a$ with $a<j$. If both are of this form or $0$ or $\pm e_j$, $\varphi_{\rm mid}$ vanishes on
them and $\langle\varphi,\beta\rangle=\langle\varphi_{\rm top},\beta\rangle\geq1$; if one is $\pm e_a$,
$a<j$, and the other $\pm e_c$, $c>j$, then $\langle\varphi_{\rm top},\beta\rangle=S+j-a\geq S+1$ and
$|\langle\varphi_{\rm mid},\beta\rangle|\leq S$. If $\langle\varphi_{\rm top},\beta\rangle=0$: the eigenspaces of
$\varphi_{\rm top}$ on $\mathsf V$ are the $\CC f_{\pm a}$, $a<j$, and $\mathsf V_{\rm bot}=\mathsf V_{\rm top}^\perp=\langle w_j,f_j\rangle\oplus \mathsf V_{\rm mid}$,
with distinct eigenvalues, so the weight $0$ part of $\varphi_{\rm top}$ on $\liegl(\mathsf V)$ is
$\bigoplus_{a<j}(\CC E_{f_a,f_a}\oplus\CC E_{f_{-a},f_{-a}})\oplus\liegl(\mathsf V_{\rm bot})$.
$\mathsf V_{\rm bot}$, with $e_0$ and the basis $f_j,\dots,f_{-j}$ of $\mathsf V_{\rm bot}\cap \mathsf V_n$, is a datum of
size $n-2j+2$, and by construction every $W_m$ of the full flag of $p$ is the sum of its
intersections with $\mathsf V_{\rm top}$, spanned by some of the $f_{\pm a}$, and with $\mathsf V_{\rm bot}$; the
latter form the representative $p_{\rm bot}$ of case (B2) with $j=1$ for $\mathsf V_{\rm bot}$,
with $p_{\rm mid}$ as its inner flag. For $X=D+X_{\rm bot}$ in the weight $0$ part, $D$ diagonal on
the $f_{\pm a}$, every $f_{\pm a}$ is the new vector of some step of the flag, so $X\in\lieu_p$ if
and only if $D=0$ and $X_{\rm bot}\in\lieu_{p_{\rm bot}}$; $X\in\lieb_p$ if and only if
$X_{\rm bot}\in\lieb_{p_{\rm bot}}$; and the compression is $D$ plus that of $X_{\rm bot}$ to
$\mathsf V_{\rm bot}\cap \mathsf V_n$, whose basis is a consecutive part of $(b_i)$. As in case (A), the weight
$0$ parts of $N^*(p)$, $Z(p)$, $\lieu_{\mathcal C}(p)$ are $N^*(p_{\rm bot})$, $Z(p_{\rm bot})$,
$\lieu_{\mathcal C_{\rm bot}}(p_{\rm bot})$, and that of $R(p)$ is
$\bigoplus_{a<j}\CC(E_{f_a,f_a}+E_{f_{-a},f_{-a}})\oplus R(p_{\rm bot})$; by Lemma
\ref{mult:lem:rsbtwo} for $p_{\rm bot}$ these are the spaces of $p_{\rm mid}$, on which $\varphi$ pairs as
$\varphi_{\rm mid}$, and the induction hypothesis gives the inequalities.

In each case the non-zero coordinates of $\varphi$ are as stated. The last assertion follows
with Theorem \ref{mult:thm:rsorbits} and the paragraph following it.
\end{proof}

For an open orbit we also have $R(p)=0$, since $e=0$, and $\lieu_{\mathcal C}(p)=0$ by Theorem
\ref{mult:thm:rsorbits}\,(iii). The proof determines $\varphi$ explicitly.

{\em The theorem.} We collect the hypotheses of Theorem A.

\begin{proposition}\label{mult:prop:rsrealaxioms}
Let $n\geq2$, $\pi$, $\sigma$ as above with \textup{(Il)}, and $\psi$ a continuous character of $H$. Then
\textup{(R1)} and \textup{(G1)}--\textup{(G7)} hold, with \textup{(M)} in \textup{(G5)}, and
$\dim\Hom_L(B,\varepsilon)=1$. Moreover $\mathbb H^{-i}(\mathcal X,\mathcal K_d\otimes\varepsilon'^{-1})^{G_0}\cong\delta_{i0}\delta_{d0}\,\CC$
for all $i,d\geq0$.
\end{proposition}

\begin{proof}
Conditions (R1) and (G7) were shown above (Lemma \ref{mult:lem:rscomponents}). For (G1), $\mathcal X$ is a product of
flag varieties of $\SO(n+1,\CC)$ and $\SO(n,\CC)$, and the orbits are finite in number by Theorem
\ref{mult:thm:rsorbits}. Conditions (G2) and (G3) were verified in the paragraph before the datum of size $n$ and in the
paragraph following Theorem \ref{mult:thm:rsorbits}. For $n=2$, we have $G_0=\SO(2,\CC)=T_L$, $Q_\sigma^0$ is a point
(the flag variety of the torus $\SO(2,\CC)$), and the non-open orbits are the fixed points $\CC f_{\pm1}$ of case (A),
with $T_{\mathcal C}=T_L$; Lemma \ref{mult:lem:bigcell} for $M=\SO(3,\CC)\times\SO(2,\CC)$ gives the slices, which are
the big cells of $Q_\pi^0$ through $\CC f_{\pm1}$. Condition (G4) is Theorem \ref{mult:thm:rslp}\,(ii). For (G6), $S_0$
is trivial by Theorem \ref{mult:thm:rsorbits}\,(iii) and $Z_{y_0}=0$ by Theorem \ref{mult:thm:rslp}\,(i), so Corollary
\ref{mult:cor:openorbitreductive} applies.

(G5). By \eqref{mult:eq:canonicalbundles}, $\Ll'=\Ll\otimes\det N^{-1}$ is the line bundle $\Ll_{\lambda_\pi}\boxtimes\Ll_{\lambda_\sigma}$
of the connections of section~\ref{mult:sec:hodge}, and by the Borel--Weil theorem recalled there,
$\Gamma(Q_\pi^0,\Ll_{\lambda_\pi})$ and $\Gamma(Q_\sigma^0,\Ll_{\lambda_\sigma})$ are the irreducible modules of
$\SO(n+1)$ and $\SO(n)$ of highest weights $-w_{0,K}\lambda_\pi$ and $-w_{0,K}\lambda_\sigma$, the latter being $\lambda_\pi$,
$\lambda_\sigma$ up to the sign of the last coordinate. By (Il) and $\lambda_{\pi,j}=k_j-(n+3-2j)$,
$\lambda_{\sigma,j}=l_j-(n+2-2j)$, we have $\lambda_{\pi,j}-\lambda_{\sigma,j}=k_j-l_j-1\geq0$ and
$\lambda_{\sigma,j}-\lambda_{\pi,j+1}=l_j-k_{j+1}-1\geq0$, where the last coordinate of $\lambda_\pi$, resp.\ $\lambda_\sigma$, is non-negative by the proof of Corollary
\ref{mult:cor:R1R2}; the chain ends with $\lambda_{\pi,r}\geq|\lambda_{\sigma,r}|$ for $n=2r$ and with
$\lambda_{\sigma,r-1}\geq|\lambda_{\pi,r}|$ for $n=2r-1$. By (Br) from $\SO(n+1)$ to $\SO(n)$, which involves the last coordinate
only through its absolute value,
$\Gamma(\mathcal X,\Ll')^{G_0}=(\Gamma(Q_\pi^0,\Ll_{\lambda_\pi})\otimes\Gamma(Q_\sigma^0,\Ll_{\lambda_\sigma}))^{\SO(n)}\neq0$, on either pair
of components; as $\varepsilon'$ is trivial on $G_0$, the same holds for $\Ll'\otimes\varepsilon'^{-1}$, and Lemma
\ref{mult:lem:lpmonotone} gives (M) at every non-open orbit.

By Proposition \ref{mult:prop:axiomsG} and Proposition \ref{mult:prop:openorbitterm} with $Z_{y_0}=R_{y_0}=0$ and $S_0=1$,
$\mathbb H^{-i}(\mathcal X,\mathcal K_d\otimes\varepsilon'^{-1})^{G_0}\cong\delta_{i0}\delta_{d0}\Ll_{y_0}$. Finally
$d_0(\varepsilon)=\dim\Hom_L(B,\varepsilon)$, and by Lemma \ref{mult:lem:rscomponents} it equals
$\dim(B_\pi^0\otimes B_\sigma^0)^{\SO(n)}$, $B_\pi^0$, $B_\sigma^0$ the bottom layers over the components; these are the
irreducible modules of highest weights $\mu_\pi$, $\mu_\sigma$ up to the sign of the last coordinate (Theorem
\ref{mult:thm:hodge}\,(iv)), and (Il) and (Br) give the value $1$.
\end{proof}

\begin{theorem}\label{mult:thm:rsreal}
Let $n\geq2$, $F_v=\RR$, $\pi$, $\sigma$ irreducible cohomological essentially tempered with \textup{(Il)}, for instance
with $(\mathrm{Bal}_\RR)$ \textup{(}Lemma \ref{mult:lem:rsrealinterlacing}\textup{)}, $V=\pi\otimes\sigma$, $B$ its bottom layer, and $\psi$ a continuous character of $H$. Then:
\begin{itemize}
\item[(i)] $V=B+W_\psi(V)$;
\item[(ii)] $\Hom_{\lieh,L}(V,\psi)$, $\Hom_H(V^\infty,\psi)$ and $\Hom_L(B,\psi|_L)$ are one-dimensional, and the restriction
maps $\Hom_H(V^\infty,\psi)\to\Hom_{\lieh,L}(V,\psi)\to\Hom_L(B,\psi|_L)$ are isomorphisms;
\item[(iii)] every element of $\Hom_{\lieh,L}(V,\psi)$ is continuous for the topology of $V^\infty$ and extends to an
$H$-equivariant functional, and $\Hom_{\lieh,L}(V,\psi)=\CC\cdot\Lambda_\psi|_V$, $\Lambda_\psi$ the functional of Lemma
\ref{mult:lem:rsfunctional};
\item[(iv)] $\Lambda_\psi|_B\neq0$;
\item[(v)] with $\xi$, $s_0$ as in Lemma \ref{mult:lem:rsfunctional}, $\psi_s=\psi^\xi_{s_0+s}$, and $b_0\in B$ a vector at
which the non-zero elements of $\Hom_L(B,\psi|_L)$ do not vanish, $s\mapsto\Lambda_{\psi_s}(b_0)$ is a non-zero constant
$c$; equivalently $\Psi(s',W^\xi_{b_0})=c\,L(s',\pi\times\sigma^\xi)$ for all $s'\in\CC$.
\end{itemize}
\end{theorem}

\begin{proof}
By (D) and the theorem of Casselman and Wallach, $\pi^\infty$ and $\sigma^\infty$ are topologically isomorphic to
irreducible induced representations as in Lemma \ref{mult:lem:rsfunctional}. This gives (An) with $\Lambda=\Lambda_\psi$,
which is non-zero on $V$ by (b) there, and (An$'$) with the family $(\psi_s,\Lambda_{\psi_s})_s$, since
$s\mapsto\Lambda_{\psi_s}(b_0)$ is a polynomial by (c) there and $\psi_s|_L=\psi|_L$ because $|\det|^{-s}$ is trivial
on $L$. By Proposition \ref{mult:prop:rsrealaxioms}, the hypotheses of Theorem \ref{mult:thm:A}\,(1), (2) and (4) hold.
Part (1) gives (i), part (2) gives (C3) and (C5), which are (ii)--(iv), and part (4) gives (v), where the second
form follows with Lemma \ref{mult:lem:rsfunctional}\,(c) and \eqref{mult:eq:rsfunctional}.
\end{proof}

For finitely many real places, Theorem \ref{mult:thm:A}\,(5) gives the same conclusions for the tensor products. The
theorem uses neither the multiplicity one theorem of Sun and Zhu \cite{sunzhu2012}, nor the theorem of Aizenbud,
Gourevitch, Kr\"otz and Liu \cite{agkl2016}; its analytic inputs are those of Lemma \ref{mult:lem:rsfunctional} and the
Casselman--Wallach theorem, and its algebraic inputs from the literature are (D) and (Br). For $n=3$ and $n=4$ it gives
a proof without machine computation of bottom layer generation under (Il).

\begin{remark}\label{mult:rmk:rsrealrange}
Outside (Il), the method does not apply for any $n\geq2$ at the parameters of positive distance defined below
(Proposition \ref{mult:prop:rsrealfailure} below). At distance $0$, it does not apply as it stands for $n\geq3$; for
$n=2$, see Proposition \ref{mult:prop:rsrealtwo}. Write $n=2r$ or $n=2r-1$, and put
$$
\mathrm{dist}(\mu_\pi,\mu_\sigma)\;=\;\sum_{i=1}^{r}(l_i-k_i)_++\sum_{i=1}^{r-1}(k_{i+1}-l_i)_+\quad(n=2r),
$$
$$
\mathrm{dist}(\mu_\pi,\mu_\sigma)\;=\;\sum_{i=1}^{r-1}\big((l_i-k_i)_++(k_{i+1}-l_i)_+\big)\quad(n=2r-1),
$$
the $\ell^1$-distance from $\mu_\sigma$ to the set of highest weights of the $\SO(n)$-types in the $\SO(n+1)$-module of
highest weight $\mu_\pi$ (up to the sign of the last coordinate), and consider the range
$$
l_{i+1}\;\leq\;k_i\quad\mbox{and}\quad l_i\;\geq\;k_{i+2}\qquad\mbox{whenever both sides are defined},
\leqno{(\mathrm R_n)}
$$
which imposes no condition for $n\leq3$ and contains every pair at distance $0$: then $l_{i+1}\leq k_{i+1}\leq k_i$ and
$l_i\geq k_{i+1}\geq k_{i+2}$. If $(\mu_\pi,\mu_\sigma)$ satisfies $(\mathrm R_n)$, then by the Euler identity of Proposition
\ref{mult:prop:rsrealeuler} below
$$
\sum_{i,d\geq0}(-1)^i\dim\mathbb H^{-i}(\mathcal X,\mathcal K_d)^{G_0}\,q^d\;=\;q^{\mathrm{dist}(\mu_\pi,\mu_\sigma)}.
$$
If $\mathrm{dist}(\mu_\pi,\mu_\sigma)>0$
and $(\mathrm R_n)$ holds, the Euler characteristic is the non-constant monomial $q^{\mathrm{dist}}$, so that some
$\mathbb H^{-i}(\mathcal X,\mathcal K_d)^{G_0}$ with $(i,d)\neq(0,0)$ is non-zero, and Proposition
\ref{mult:prop:obstruction} applies. For every pair at positive distance, whether in the range $(\mathrm R_n)$ or not, we have $\Hom_L(B,\varepsilon)=0$,
every element of $\Hom_{\lieh,L}(V,\psi)$ vanishes on $B$, and (G5) fails at some non-open orbit for every choice of
cocharacters satisfying (G2)--(G4) (Proposition \ref{mult:prop:rsrealfailure}). The localization does not reach these
parameters. For all parameters for which the two factors of $V$ are irreducible, essentially tempered and
cohomological, a different method in \cite[section~\xnum{ind:sec:genericvanishing}{6} and
subsection~\xnum{ind:sec:continuityRS}{6.7}, Corollary~\xnum{ind:cor:C}{6.7}]{indfunct} gives multiplicity one at the
level of Harish-Chandra modules off a discrete set of $s$, together with the continuity of the cohomologically induced
functional for every $s$. For $n=2$ bottom layer generation under (Il), and with it multiplicity one, is due to Kasten and Schmidt \cite[Theorem 4.4]{kastenschmidt2008};
see \cite[Proposition~\xnum{ind:prop:kastenschmidt}{2.32}]{indfunct}. For $n=1$ the hypotheses of Theorem A are verified directly in section~\ref{mult:sec:example}; see also
\cite[Corollary~\xnum{ind:cor:C}{6.7} and Theorem~\xnum{ind:thm:NR}{5.7}]{indfunct}.
\end{remark}

\begin{proposition}\label{mult:prop:rsrealfailure}
Let $n\geq2$, $F_v=\RR$, $\pi$, $\sigma$ irreducible cohomological essentially tempered, $V=\pi\otimes\sigma$, $B$ its
bottom layer, and $\psi$ a continuous character of $H$, and assume $\mathrm{dist}(\mu_\pi,\mu_\sigma)>0$. Then
$\Hom_L(B,\varepsilon)=0$, every element of $\Hom_{\lieh,L}(V,\psi)$ and of $\Hom_H(V^\infty,\psi)$ vanishes on $B$,
$V\neq B+W_\psi(V)$, and $\mathbb H^0(\mathcal X,\mathcal K_d\otimes\varepsilon'^{-1})^{G_0}\neq0$ for some $d\geq1$. For
every choice of tori and cocharacters at the non-open orbits for which \textup{(G2)}--\textup{(G4)} hold, \textup{(G5)}
fails at some non-open orbit.
\end{proposition}

\begin{proof}
The proof of Proposition \ref{mult:prop:rsrealaxioms} gives (R1), (G1)--(G4) (for $T_{\mathcal C}=T_L\cap B_p$ and the
cocharacters of Theorem \ref{mult:thm:rslp}), (G6) and (G7) without using (Il), which enters there only in (G5) and in
the value of $\dim\Hom_L(B,\varepsilon)$. Condition (An) holds with $\Lambda=\Lambda_\psi$, as in the proof of Theorem
\ref{mult:thm:rsreal}. By Lemma \ref{mult:lem:rscomponents},
$\dim\Hom_L(B,\varepsilon)=\dim(B_\pi^0\otimes B_\sigma^0)^{\SO(n)}$, where $B_\pi^0$ and $B_\sigma^0$ are the
irreducible modules of highest weights $\mu_\pi$ and $\mu_\sigma$ up to the sign of the last coordinate (Theorem
\ref{mult:thm:hodge}\,(iv)). By (Br), which involves the last coordinate only through its absolute value, this
dimension is $0$, since $\mathrm{dist}(\mu_\pi,\mu_\sigma)>0$. The restriction to $B$ of any element
of $\Hom_{\lieh,L}(V,\psi)$ lies in $\Hom_L(B,\varepsilon)$, and the same holds for any element of
$\Hom_H(V^\infty,\psi)$, since its restriction to $V$ lies in $\Hom_{\lieh,L}(V,\psi)$. Hence every element of either
space vanishes on $B$. In particular $\Lambda_\psi|_V$, which is
non-zero and vanishes on $W_\psi(V)$, vanishes on $B$, so that $V\neq B+W_\psi(V)$. Let $Q=V/W_\psi(V)$, and $Q_r$ the
image of $\mathrm{Fil}_rV$, $Q_{-1}=0$. Then $Q\neq0$, and by Lemma \ref{mult:lem:graded}\,(i), $\dim Q_r/Q_{r-1}\leq
d_r(\varepsilon)$ for $r\geq0$ and $Q=\bigcup_rQ_r$; as $d_0(\varepsilon)=\dim\Hom_L(B,\varepsilon)=0$, $d_r(\varepsilon)\geq1$
for some $r\geq1$, and by (G7), with equality (Lemma \ref{mult:lem:rscomponents}), $\mathbb H^0(\mathcal X,\mathcal
K_r\otimes\varepsilon'^{-1})^{G_0}\neq0$. If (G5) held for a choice of tori and cocharacters satisfying (G2)--(G4), the
hypotheses of Theorem \ref{mult:thm:A}\,(1) would hold, and Theorem \ref{mult:thm:A}\,(2) would give (C5), in particular
$\Hom_L(B,\varepsilon)\neq0$. Alternatively, Proposition \ref{mult:prop:obstruction} applies, with $(i,d)=(0,r)$,
$Z_{y_0}=R_{y_0}=0$ and $S_0=1$ (Theorem \ref{mult:thm:rsorbits}\,(iii), Theorem \ref{mult:thm:rslp}\,(i) and the paragraph
following its proof).
\end{proof}

The proposition uses neither $(\mathrm R_n)$ nor the Euler identity of Proposition \ref{mult:prop:rsrealeuler}; its
inputs from the literature are those of Theorem \ref{mult:thm:rsreal}. It does not determine the degree $d$, nor the
spaces $\mathbb H^{-i}$ with $i>0$; in the range $(\mathrm R_n)$ the Euler identity gives in addition the Euler
characteristic $q^{\mathrm{dist}(\mu_\pi,\mu_\sigma)}$ (Remark \ref{mult:rmk:rsrealrange}).

For $n=2$ condition (Il) is $k_1>l_1$, and the method also reaches the parameters with $k_1=l_1$.

\begin{proposition}\label{mult:prop:rsrealtwo}
Let $n=2$, $F_v=\RR$, and $\pi$, $\sigma$ irreducible cohomological essentially tempered, and $\psi$ a continuous character of $H$.
If $k_1\geq l_1$, then the assertions of Proposition \ref{mult:prop:rsrealaxioms} hold, except that in \textup{(G5)} \textup{(M)} holds at one of the
two non-open orbits and \textup{(M$^+$)} at the other, and the conclusions \textup{(i)}--\textup{(v)} of Theorem
\ref{mult:thm:rsreal} hold. If $k_1=l_1$, then $\Gamma(\mathcal X,\Ll')^{G_0}=0$, and at one of the two non-open orbits no
cocharacter satisfying \textup{(LP$'$)(a)} satisfies \textup{(M)}. If $l_1>k_1$, then $\Hom_L(B,\varepsilon)=0$,
$V\neq B+W_\psi(V)$, and \textup{(G5)} fails at one of the two non-open orbits for every choice of cocharacters satisfying
\textup{(G2)}--\textup{(G4)}; so the conclusions of Theorem \ref{mult:thm:rsreal} hold if and only if $k_1\geq l_1$.
\end{proposition}

\begin{proof}
The proof of Proposition \ref{mult:prop:rsrealaxioms} gives (R1), (G1)--(G4), (G6) and (G7) without using (Il). As
there, $G_0=\SO(2,\CC)=T_L$, $Q_\pi=Q_\pi^0$ is the conic of isotropic lines in $\mathsf V=\langle f_1,e_0,f_{-1}\rangle$,
a projective line, $\mathcal X=Q_\pi\times\{x'\}$, and the non-open orbits are the fixed points $y_\pm=(p_\pm,x')$,
$p_\pm=\CC f_{\pm1}$, with $T_{\mathcal C}=T_L$ and, by the proof of Theorem \ref{mult:thm:rslp} (case (A), $S=0$), the
cocharacters $\varphi_\pm=\pm e_1^\vee$. As $\varepsilon'$ is trivial on $G_0$, we may omit the twist in (G5).

{\em The weights of $\Ll'_{y_\pm}$.} The $\SO(3,\CC)$-equivariant line bundles on $Q_\pi$ correspond to the characters
of the stabilizer of $p_+$, i.\,e.\ to $X^*(T_L)=\ZZ e_1$, and $\OO(-1)|_{Q_\pi}$, whose fibre at $p_\pm$ is $\CC f_{\pm1}$,
of weight $\pm e_1$, corresponds to $e_1$; so they are the restrictions $\OO(m)|_{Q_\pi}$, $m\in\ZZ$. As $\OO(1)$ has degree $2$ on the conic, $\Gamma(Q_\pi,\OO(m))$ is $0$ for $m<0$, and for
$m\geq0$ irreducible of dimension $2m+1$, i.\,e.\ of highest weight $m$. By the proof of Proposition
\ref{mult:prop:rsrealaxioms}, $\Gamma(Q_\pi,\Ll_{\lambda_\pi})$ is irreducible of highest weight $\lambda_\pi\geq0$, so that
$\Ll_{\lambda_\pi}\cong\OO(\lambda_\pi)|_{Q_\pi}$, and its fibre at $p_\pm$ has weight $\mp\lambda_\pi e_1$. The fibre of
$\Ll_{\lambda_\sigma}$ at the point $x'$ is $\Gamma(Q_\sigma^0,\Ll_{\lambda_\sigma})$, of weight $\eta\lambda_\sigma e_1$ for a sign
$\eta$ (in fact $\eta=-1$, as for $\Ll_{\lambda_\pi}$ at $\CC f_1$; this is not needed). Hence
$$
\langle\varphi_\pm,\mathrm{wt}\,\Ll'_{y_\pm}\rangle\;=\;-\lambda_\pi\pm\eta\lambda_\sigma.
$$
As $\lambda_\pi,\lambda_\sigma\geq0$ by (Wt), at the orbit with $\pm\eta=-1$ this is $-(\lambda_\pi+\lambda_\sigma)\leq0$, which is
(M); at the other one it is $\lambda_\sigma-\lambda_\pi=l_1-k_1+1\leq1$.

{\em (M$^+$) at the other orbit.} Let $y=y_\pm$ be this point. $N_{\mathcal C}^*$ is a line, $\mathcal C$ being a point of the
projective line $Q_\pi\times\{x'\}$. As $R_y=\ker(F\to N_y)$ and $Z_y=\ker(\Phi_y\to F^*)$, $\dim F-\dim R_y=\dim
N_y-\dim Z_y$, and $\dim F=\mathrm{rk}\,N$, as $e=0$; so $\dim Z_y=\dim R_y$. The identity
$E_{f_1,f_1}+E_{f_{-1},f_{-1}}$ of $\mathsf V_2$ is self-adjoint, upper triangular in the basis $(f_1,f_{-1})$, and preserves
$\CC f_{\pm1}\subset\langle f_{\pm1},e_0\rangle$, so that it lies in $R(p_\pm)=R_y$; hence $Z_y\neq0$. By Theorem
\ref{mult:thm:rslp}\,(ii), $\varphi_\pm$ pairs to at least $1$ with every weight of $N_{\mathcal C}^*$ and of $Z_y$, so that the right
hand side of (M$^+$) is at least $2$, and (M$^+$) holds. This proves (G5).

By Proposition \ref{mult:prop:axiomsG} and Proposition \ref{mult:prop:openorbitterm}, as in the proof of Proposition
\ref{mult:prop:rsrealaxioms}, we have
$\mathbb H^{-i}(\mathcal X,\mathcal K_d\otimes\varepsilon'^{-1})^{G_0}\cong\delta_{i0}\delta_{d0}\Ll_{y_0}$. By Lemma
\ref{mult:lem:rscomponents}, $d_0(\varepsilon)=\dim\Hom_L(B,\varepsilon)=\dim(B_\pi^0\otimes B_\sigma^0)^{\SO(2)}$,
where $B_\pi^0=B_\pi$ is the irreducible module of $\SO(3)$ of highest weight $k_1$ and $B_\sigma^0$ is the character of
$\SO(2)$ of weight $\pm l_1$. Since $l_1\leq k_1$, this dimension is $1$ by (Br). Replacing Proposition
\ref{mult:prop:rsrealaxioms} by the present statement in the proof of Theorem \ref{mult:thm:rsreal} gives (i)--(v).

Let $k_1=l_1$. Then $\lambda_\sigma=\lambda_\pi+1$, and the $\SO(2)$-weights of $\Gamma(Q_\pi,\Ll_{\lambda_\pi})$ have absolute
value at most $\lambda_\pi$, so that $\Gamma(\mathcal X,\Ll')^{G_0}=(\Gamma(Q_\pi,\Ll_{\lambda_\pi})\otimes\Ll_{\lambda_\sigma,x'})^{\SO(2)}=0$. At
the second orbit, the cocharacters satisfying (LP$'$)(a) are the positive multiples of $\varphi_\pm$, $N_{\mathcal C}^*$ being a
line, and they pair positively with $\mathrm{wt}\,\Ll'_y$.
\end{proof}

If $l_1>k_1$, then $\mathrm{dist}(\mu_\pi,\mu_\sigma)=l_1-k_1>0$ and $\Hom_L(B,\varepsilon)=0$ by (Br). Hence
$V\neq B+W_\psi(V)$, since $\Lambda_\psi|_V\neq0$ (Lemma \ref{mult:lem:rsfunctional}), while $\Lambda_\psi$ vanishes
on $W_\psi(V)$ and, because $\Hom_L(B,\varepsilon)=0$, on $B$. By Proposition \ref{mult:prop:rsrealfailure}, (G5)
fails at one
of the two non-open orbits for every choice of cocharacters satisfying (G2)--(G4). Thus for $n=2$ the conclusions of Theorem
\ref{mult:thm:rsreal} hold if and only if $k_1\geq l_1$, consistently with the series $q^{(l_1-k_1)_+}$ of Proposition
\ref{mult:prop:rsrealeuler}. For $k_1=l_1$ the bundle $\Ll'$ has no non-zero $G_0$-invariant section,
while (LP$^+_{\mathcal C}$) holds at both non-open orbits.

\subsection{\texorpdfstring{The orbits of $\GL_n$ on $\mathrm{Fl}_{n+1}\times\mathrm{Fl}_n$}{The orbits of GL(n) on Fl(n+1) x Fl(n)}}\label{mult:sec:glblock}

At a complex place, the realization variety of the Rankin--Selberg pair is the product of the flag varieties of
$\GL_{n+1}(\CC)$ and $\GL_n(\CC)$ with the diagonal action of $\GL_n(\CC)$. For the unitary groups the same variety
appears as the factor attached to $V_1^+\supseteq V_2^+$. We treat both cases together
(sections~\ref{mult:sec:rscomplexlocal} and~\ref{mult:sec:caseunitary}), describing the orbits, their stabilizers and
conormal fibres, and a cocharacter which is positive on the conormal fibres.

Let $n\geq1$, set $V_2=\langle v_0,\dots,v_{n-1}\rangle$ and $V_1=V_2\oplus\CC e_0$, and embed $\GL(V_2)$ in
$\GL(V_1)$ as the stabilizer of $e_0$ and $V_2$. Let $B_n\subseteq\GL(V_2)$ be the Borel subgroup of upper
triangular matrices for the basis $(v_i)$, let $T_n$ be its diagonal torus, and let $\lien_n$ be the nilpotent
radical of $\Lie B_n$. Let $x'\in\mathrm{Fl}(V_2)$ be the flag of $(v_0,\dots,v_{n-1})$, put
$V_{<s}=\langle v_0,\dots,v_{s-1}\rangle$, and set
$$
\mathcal X_{\GL}\;=\;\mathrm{Fl}(V_1)\times\mathrm{Fl}(V_2),
$$
with the diagonal action of $\GL(V_2)$. Let $\pr:\liegl(V_1)\to\liegl(V_2)$, $\xi\mapsto\pr_{V_2}\circ\xi|_{V_2}$,
be the projection along $e_0$; it is the orthogonal projection for the trace forms, as
$\tr(\xi x)=\tr(\pr(\xi)x)$ for $x\in\liegl(V_2)$. For $y=(y_1,y_2)\in\mathcal X_{\GL}$, let $\lieu_{y_1}$ and
$\lieu_{y_2}$ be the nilpotent radicals of the stabilizers $\lieb_{y_1}$ and $\lieb_{y_2}$ of the flags, let
$S_y$ be the stabilizer of $y$ in $\GL(V_2)$, with Lie algebra $\liegl(V_2)\cap\lieb_{y_1}\cap\lieb_{y_2}$, and put
$$
\Xi_y\;=\;\{\xi\in\lieu_{y_1}:\pr(\xi)\in\lieu_{y_2}\},
$$
as in section~\ref{mult:sec:ggpsetting} for the pair $\GL(V_1)\supseteq\GL(V_2)$. As $\GL(V_2)$ acts transitively on
$\mathrm{Fl}(V_2)$, with stabilizer $B_n$ at $x'$, the map $y_1\mapsto(y_1,x')$ induces a bijection of the $B_n$-orbits on
$\mathrm{Fl}(V_1)$ onto the $\GL(V_2)$-orbits on $\mathcal X_{\GL}$, and $S_{(y_1,x')}$ is the stabilizer of $y_1$ in $B_n$.

{\em Parameters.} We consider triples $(k_0,\varsigma,\mathsf S)$, where $k_0\in\{0,\dots,n\}$,
$\varsigma:\{0,\dots,n\}\smallsetminus\{k_0\}\to\{0,\dots,n-1\}$ is a bijection, and $\mathsf S$ is an antichain in
$J=\{i:\varsigma^{-1}(i)>k_0\}$ for the order
$$
i\prec j\quad:\Longleftrightarrow\quad i<j\ \mbox{and}\ \varsigma^{-1}(i)<\varsigma^{-1}(j)
$$
on $\{0,\dots,n-1\}$. We write $i\preceq j$ for $i\prec j$ or $i=j$, put $I_{\rm act}=\{0,\dots,n-1\}\smallsetminus\mathsf S$,
$$
c_{k_0}=e_0+\sum_{i\in\mathsf S}v_i,\qquad c_k=v_{\varsigma(k)}\quad(k\neq k_0),
$$
and let $y_1(k_0,\varsigma,\mathsf S)$ be the flag $U_r=\langle c_0,\dots,c_{r-1}\rangle$, $0\leq r\leq n+1$. Let $U_\varsigma$ be the set of unipotent matrices $1+\sum_{i\prec j}u_{ij}E_{ij}$, which is a group since $\prec$ is
transitive. For the orbit $\mathcal C$ of $(y_1(k_0,\varsigma,\mathsf S),x')$, put
$T_{\mathcal C}=\{t\in T_n:t_i=1\mbox{ for }i\in\mathsf S\}\cong(\CC^\times)^{I_{\rm act}}$,
$$
U_{\mathcal C}=\Big\{u\in U_\varsigma:\textstyle\sum_{j\in\mathsf S,\,i\prec j}u_{ij}=0\ \mbox{for all}\ i\in J\smallsetminus\mathsf S\Big\},
$$
and $\lieu_{\mathcal C}=\Lie U_{\mathcal C}$. We write $e_i$, $i\in I_{\rm act}$, for the characters of $T_{\mathcal C}$,
set $e_i=0$ for $i\in\mathsf S$, and put $\varphi_i=\langle\varphi,e_i\rangle$ for $\varphi\in X_*(T_{\mathcal C})$.
The vector $c_{k_0}$ has weight $0$, and $c_k$ has weight $e_{\varsigma(k)}$ for $k\neq k_0$. For $i\in I_{\rm act}$ let
$\tau_i(t)=1+(t-1)E_{ii}\in T_{\mathcal C}$, $t\in\CC^\times$.

{\em The cocharacter.} Put $I_+=\{i\in I_{\rm act}:\varsigma^{-1}(i)<k_0,\mbox{ or }i\prec l\mbox{ for some }l\in\mathsf S\}$
and $I_-=I_{\rm act}\smallsetminus I_+$, and define $\varphi\in X_*(T_{\mathcal C})$ by
$$
\varphi_i=2^{|I_+|-1-\mathrm{pos}(i)}\ (i\in I_+),\qquad\varphi_i=-2^{\mathrm{pos}(i)}\ (i\in I_-),\qquad\varphi_i=0\ (i\in\mathsf S),
$$
$\mathrm{pos}(i)$ being the rank of $i$, from $0$, in increasing order within its set.

\begin{lemma}\label{mult:lem:ggpphi}
For $\prec$, $I_\pm$ and $\varphi$ as above:
\begin{itemize}
\item[(i)] $I_+$ is downward closed in $I_{\rm act}$ for $\prec$, and $i\prec j$ implies $\varphi_i>\varphi_j$.
\item[(ii)] If $i\prec j$ with $i,j\in I_+$, then $\varphi_i\geq2\varphi_j$; if $i\prec j$ with $i,j\in I_-$, then $\varphi_j\leq2\varphi_i$.
\item[(iii)] If $j\in I_+$ and $\varsigma^{-1}(j)>k_0$, there is $l\in\mathsf S$ with $j\prec l$.
\item[(iv)] If $i\in I_-$, then $\varsigma^{-1}(i)>k_0$, and there is no $l\in\mathsf S$ with $i\prec l$.
\end{itemize}
\end{lemma}

\begin{proof}
Downward closure follows from the definition and transitivity. For (i): if $i$, $j$ lie both in $I_+$ or both in
$I_-$, $\varphi$ is decreasing on that set and $i<j$; if $i\in I_+$, $j\in I_-$, then $\varphi_i>0>\varphi_j$, and
$i\in I_-$, $j\in I_+$ is excluded by downward closure; if $i\notin\mathsf S$, $j\in\mathsf S$, then $i\in I_+$ by definition, and
$\varphi_i>0$; if $i\in\mathsf S$, $j\notin\mathsf S$, then $\varsigma^{-1}(j)>\varsigma^{-1}(i)>k_0$, and $j\prec l\in\mathsf S$ would give $i\prec l$,
against the antichain condition, so that $j\in I_-$ and $\varphi_j<0$; and $i,j\in\mathsf S$ is impossible. (ii) holds as
$\prec$ implies $<$ and the values are powers of $2$. (iii) and (iv) restate the definition.
\end{proof}

{\em Rank functions.} For $y=(U_\bullet,W_\bullet)\in\mathcal X_{\GL}$, $1\leq r\leq n$ and $0\leq s\leq n$ put
$$
a_{r,s}(y)=\dim(U_r\cap W_s),\qquad b_{r,s}(y)=\dim\big(U_r\cap(W_s+\CC e_0)\big).
$$
They are invariant under $\GL(V_2)$, which fixes $e_0$, and upper semicontinuous on $\mathcal X_{\GL}$, the dimension of the
intersection of two subspaces depending upper semicontinuously on the pair. We write $a_{r,s}(\mathcal C)$, $b_{r,s}(\mathcal C)$ for
their values on an orbit $\mathcal C$, and put $\mathcal C'\leq_{\rm rk}\mathcal C$ if $a_{r,s}(\mathcal C')\geq a_{r,s}(\mathcal C)$ and
$b_{r,s}(\mathcal C')\geq b_{r,s}(\mathcal C)$ for all $r$, $s$.

\begin{theorem}\label{mult:thm:glblock}
Let $n\geq1$, and $y=(y_1(k_0,\varsigma,\mathsf S),x')$, with orbit $\mathcal C$.
\begin{itemize}
\item[(i)] \textup{(Orbits.)} $(k_0,\varsigma,\mathsf S)\mapsto y_1(k_0,\varsigma,\mathsf S)$ is a bijection of the set of triples onto a set of
representatives of the $B_n$-orbits on $\mathrm{Fl}(V_1)$. The number of $\GL(V_2)$-orbits on $\mathcal X_{\GL}$ is
$$
\sum_{k=1}^{n+1}\binom{n}{k-1}\frac{(n+1)!}{k!},
$$
that is $3$, $13$, $73$, $501$ for $n=1,2,3,4$.
\item[(ii)] \textup{(Stabilizers.)} $S_y=T_{\mathcal C}\ltimes U_{\mathcal C}$. It is connected, $T_{\mathcal C}$ is a maximal torus of it, and
the $c_k$ are $T_{\mathcal C}$-eigenvectors. Its dimension, which is the codimension of $\mathcal C$ in $\mathcal X_{\GL}$, is
$$
\dim S_y\;=\;|I_{\rm act}|+\#\{(i,j):i\prec j\}-\#\{i\in J\smallsetminus\mathsf S:\ i\prec l\mbox{ for some }l\in\mathsf S\}.
$$
There is a unique open orbit, that of $(0,k\mapsto n-k,\{0,\dots,n-1\})$, with trivial stabilizer, and $\mathcal C$ is open if
and only if $T_{\mathcal C}=1$.
\item[(iii)] \textup{(Invariants.)} The functions $a_{r,s}$, $b_{r,s}$ separate the orbits. If $\mathcal C'\subseteq\overline{\mathcal C}$, then
$\mathcal C'\leq_{\rm rk}\mathcal C$.
\item[(iv)] \textup{(Conormal fibre.)} $\xi\mapsto(\xi,-\pr\xi)$ is a $T_{\mathcal C}$-equivariant isomorphism of $\Xi_y$ onto the conormal
fibre of $\mathcal C$ at $y$ in $T_y^*\mathcal X_{\GL}=\lieu_{y_1}\oplus\lieu_{x'}$, and, as $T_{\mathcal C}$-modules,
$$
\Xi_y\oplus\liet_n\oplus\lien_n^-\;\cong\;\lieu_{y_1}\oplus\liet_{\mathcal C}\oplus\lieu_{\mathcal C}^*,
$$
$\liet_n$, $\liet_{\mathcal C}$ the Lie algebras of $T_n$, $T_{\mathcal C}$, with the trivial action, and $\lien_n^-$ the strictly lower
triangular matrices in $\liegl(V_2)$. The weights of $\lieu_{y_1}$ are the $\mathrm{wt}(c_k)-\mathrm{wt}(c_m)$, $k<m$, those of
$\lien_n^-$ the $e_j-e_i$, $i<j$, and those of $\lieu_{\mathcal C}$ are among the $e_i-e_j$, $i\prec j$.
\item[(v)] \textup{(Cocharacter.)} If $\mathcal C$ is not open, $\langle\varphi,\beta\rangle>0$ for every weight $\beta$ of $\Xi_y$ and of
$\lieu_{\mathcal C}$, and $\varphi$ is $0$ on $\liet_{\mathcal C}$.
\item[(vi)] \textup{(Mirabolic torus.)} If $\mathcal C$ is not open, then $I_{\rm act}\neq\emptyset$, and for $i\in I_{\rm act}$ the
cocharacter $\tau_i$ of $T_{\mathcal C}$ has $\det\tau_i(t)=t$, $E_{ii}$ being an idempotent of rank one.
\item[(vii)] \textup{(Codimension one.)} There are exactly $2n$ orbits of codimension one. At each of them $S_y=\tau_{i_0}(\Gm)$ for
the unique $i_0\in I_{\rm act}$. They are, with $w_0(i)=n-i$:
\begin{itemize}
\item[(A1)] $k_0=0$, $\varsigma^{-1}=w_0$, $\mathsf S=\{0,\dots,n-1\}\smallsetminus\{i_0\}$, for $i_0\in\{0,\dots,n-1\}$;
\item[(A2)] $k_0=0$, $\varsigma^{-1}=w_0\circ(i_0\ i_0{+}1)$, $\mathsf S=\{0,\dots,n-1\}\smallsetminus\{i_0\}$, for $i_0\in\{0,\dots,n-2\}$;
\item[(B)] $k_0=1$, $\varsigma^{-1}(n-1)=0$, $\varsigma^{-1}(i)=n-i$ for $i<n-1$, $\mathsf S=\{0,\dots,n-2\}$, $i_0=n-1$.
\end{itemize}
\item[(viii)] \textup{(Toral stabilizers.)} $\Lie S_y$ is abelian if and only if $U_{\mathcal C}=1$, and then $S_y=T_{\mathcal C}$.
\end{itemize}
\end{theorem}

\begin{proof}
{\em (i) and (ii).} Let $W_\bullet$ be a flag in $V_1$ and $k_0=\min\{k:W_{k+1}\not\subseteq V_2\}$. Then $W'_\bullet=(W_k\cap V_2)_k$,
with the repetition at $k_0$ omitted, is a full flag of $V_2$, and $W_k=W'_{k-1}+\CC u$ for $k>k_0$, where
$u=e_0+v$ spans $W_{k_0+1}$ modulo $W'_{k_0}$. So $W_\bullet$ corresponds to the datum
$(k_0,W'_\bullet,[v]\in V_2/W'_{k_0})$, and every datum occurs. The pair $(k_0,B_nW'_\bullet)$ is
$B_n$-invariant; by the Bruhat decomposition $W'_\bullet$ may be taken to be the flag of
$(v_{\varsigma(k)})_{k\neq k_0}$, with stabilizer $T_n\ltimes U_\varsigma$. This group acts linearly
on $Y=V_2/W'_{k_0}$, with basis the images of the $v_i$, $i\in J$; $1+tE_{ij}$ changes only the coordinate $y_i$,
by $ty_j$, and is non-trivial on $Y$ only for $i,j\in J$. Let $\mathsf S(y)$ be the set of $\prec$-maximal elements of the
support of $y$, an antichain in $J$. It is invariant: $T_n$ preserves supports, and $1+tE_{ij}$ changes $y_i$
only if $y_j\neq0$, in which case $i\prec j$ lies below an element of the support before and after. Every
non-maximal $i$ in the support lies below some $j\in\mathsf S(y)$, by transitivity, and $1+tE_{ij}$ with $t=-y_i/y_j$
kills $y_i$ without changing $\mathsf S(y)$; then $T_n$ scales $\mathsf S(y)$ to $1$. This gives the bijection.

If $tu$ fixes $1_{\mathsf S}=\sum_{i\in\mathsf S}v_i$ modulo $W'_{k_0}$, the coordinates in $\mathsf S$ give $t_i=1$ for $i\in\mathsf S$, as no
element of $\mathsf S$ lies below another; so $t$ fixes $1_{\mathsf S}$, and the stabilizer is $T_{\mathcal C}\ltimes\mathrm{Stab}_{U_\varsigma}(1_{\mathsf S})$.
The coordinate $i\in J\smallsetminus\mathsf S$ of $u\cdot1_{\mathsf S}-1_{\mathsf S}$ is $\sum_{j\in\mathsf S,\,i\prec j}u_{ij}$, which gives $U_{\mathcal C}$.
These are linear conditions on the entries $u_{ij}$, $i\prec j$; the condition attached to $i$ is non-trivial if and only
if $i\prec l$ for some $l\in\mathsf S$, and conditions attached to different $i$ involve disjoint sets of entries. This gives
$\dim U_{\mathcal C}$, and $\dim T_{\mathcal C}=|I_{\rm act}|$. Closed subgroups of unipotent groups are connected in characteristic
$0$, so that $S_y$ is connected, and $T_{\mathcal C}$ is a maximal torus of it. As $\dim B_n=\dim\mathrm{Fl}(V_1)$, the codimension
of $B_ny_1$ in $\mathrm{Fl}(V_1)$, which is that of $\mathcal C$ in $\mathcal X_{\GL}$, is $\dim S_y$. If $T_{\mathcal C}=1$, then
$|\mathsf S|=n$, hence $J=\{0,\dots,n-1\}$, which forces $k_0=0$, as $J$ has $n-k_0$ elements; and $\mathsf S=J$ being an antichain,
$\prec$ is empty, $\varsigma^{-1}$ is decreasing, and $U_\varsigma=1$. So $T_{\mathcal C}=1$ implies $S_y=1$, and then $\mathcal C$ is
open. Conversely an open orbit has $\dim S_y=0$, hence $T_{\mathcal C}=1$.

For the number of orbits let $w$ be the permutation of $\{0,\dots,n\}$ with $w(i)=\varsigma^{-1}(i)$ for $i<n$ and
$w(n)=k_0$. The condition on $\mathsf S$ says that $w$ is decreasing on $\mathsf S\cup\{n\}$: two elements of $\mathsf S$ are
incomparable, i.\,e.\ $w$ decreases between them, and $\mathsf S\subseteq J$ means $w(i)>w(n)$ for $i\in\mathsf S$. So the triples
correspond to the pairs $(w,P)$, $P$ a subset of $\{0,\dots,n\}$ containing $n$ on which $w$ is decreasing. For a fixed
$P$ with $|P|=k$ there are $(n+1)!/k!$ such $w$, and there are $\binom n{k-1}$ such $P$.

{\em (iii).} Let $y_1=y_1(k_0,\varsigma,\mathsf S)$, $\omega=\varsigma^{-1}$, and evaluate at $(y_1,x')$, where $W_s=V_{<s}$. As
$U_r\cap V_2$ is spanned by the $v_i$ with $\omega(i)<r$, $a_{r,n}=r$ for $r\leq k_0$ and $a_{r,n}=r-1$ for $r>k_0$, which
determines $k_0$, and $a_{r,s}=\#\{i<s:\omega(i)<r\}$, which determines $\omega$. For $r\leq k_0$, $U_r\subseteq V_2$ and
$b_{r,s}=a_{r,s}$. For $r>k_0$, $U_r=(U_r\cap V_2)\oplus\CC c_{k_0}$, and $b_{r,s}-a_{r,s}\in\{0,1\}$ is $1$ if and only if
$c_{k_0}+w\in V_{<s}+\CC e_0$ for some $w\in U_r\cap V_2$, i.\,e.\ if and only if every $l\in\mathsf S$ with $l\geq s$ has
$\omega(l)<r$. For $m\in J$ take $r=\omega(m)$, so that $k_0<r\leq n$, and $s=m$; then $b_{r,s}=a_{r,s}+1$ if and only if there
is no $l\in\mathsf S$ with $m\preceq l$. So the rank functions determine the set $D$ of the elements of $J$ lying below an element
of $\mathsf S$, and $\mathsf S$ is the set of the maximal elements of $D$, being an antichain. The functions $a_{r,s}$, $b_{r,s}$ are
upper semicontinuous and constant on the orbits; so they can only increase on the closure of an orbit.

{\em (iv).} The tangent space $T_y\mathcal X_{\GL}=\liegl(V_1)/\lieb_{y_1}\oplus\liegl(V_2)/\lieb_{x'}$ has the dual
$\lieu_{y_1}\oplus\lieu_{x'}$ through the trace forms, $T_{\mathcal C}$-equivariantly, as $\lieb^\perp=\lieu$ for every Borel
subalgebra. The tangent space of $\mathcal C$ is the image of $\liegl(V_2)$ under $x\mapsto(x,x)$. Its annihilator consists of
the $(\xi_1,\xi_2)$ with $\tr(\xi_1x)+\tr(\xi_2x)=\tr((\pr\xi_1+\xi_2)x)=0$ for all $x\in\liegl(V_2)$, i.\,e.\ $\xi_2=-\pr\xi_1$,
and then $\xi_1\in\Xi_y$; this is the argument of the proof of Theorem \ref{mult:thm:U}. Let $N_y$ be the normal space of $\mathcal C$ at $y$. Since $T_{\mathcal C}$-modules are semisimple, dualizing the
exact sequence of $T_{\mathcal C}$-modules $0\to\Lie S_y\to\liegl(V_2)\to T_y\mathcal X_{\GL}\to N_y\to0$ gives
$\Xi_y\oplus\liegl(V_2)^*\cong\lieu_{y_1}\oplus\lieu_{x'}\oplus(\Lie S_y)^*$.
Here $\liegl(V_2)^*\cong\liegl(V_2)=\lien_n^-\oplus\liet_n\oplus\lieu_{x'}$ by the trace form, and $\Lie
S_y=\liet_{\mathcal C}\oplus\lieu_{\mathcal C}$ by (ii); cancelling $\lieu_{x'}$ gives the isomorphism. The weights are read off from
the weights of the $c_k$ and of the $v_i$, and from $\lieu_{\mathcal C}\subseteq\langle E_{ij}:i\prec j\rangle$.

{\em (v).} By Lemma \ref{mult:lem:ggpphi}\,(i), $\varphi>0$ on the weights $e_i-e_j$, $i\prec j$, of $\lieu_{\mathcal C}$. The dual
basis of $(c_k)$ is $c_m^*=v_j^*$ if $\varsigma(m)=j\notin\mathsf S$, $c_m^*=v_l^*-e_0^*$ if $\varsigma(m)=l\in\mathsf S$, and
$c_{k_0}^*=e_0^*$. The weights of the $c_k\otimes c_m^*$, $k<m$, which span $\lieu_{y_1}$, are of four disjoint types, the
$e_i$, $i\in I_{\rm act}$, being independent. Let $X\in\Xi_y$ be a weight vector of weight $\beta$ with
$\langle\varphi,\beta\rangle\leq0$, and $A=\pr X\in\lien_n$.
\begin{itemize}
\item $\beta=e_i-e_j$: $X$ is a multiple of $E_{ij}$ with $\varsigma^{-1}(i)<\varsigma^{-1}(j)$, and $A\in\lien_n$ forces $i<j$; so
$i\prec j$, and $\langle\varphi,\beta\rangle>0$ unless $X=0$.
\item $\beta=e_i$, $i\in I_-$: $X=v_i\otimes(\alpha_0e_0^*+\sum_l\alpha_l(v_l^*-e_0^*))$, $l\in\mathsf S$,
$\varsigma^{-1}(l)>\varsigma^{-1}(i)$. Here $\alpha_0=0$, as $\varsigma^{-1}(i)>k_0$ by Lemma \ref{mult:lem:ggpphi}\,(iv), and
$A\in\lien_n$ forces $\alpha_l=0$ unless $i<l$, i.\,e.\ $i\prec l$, which (iv) excludes.
\item $\beta=-e_j$, $j\in I_+$: $X=(\alpha_0c_{k_0}+\sum_l\alpha_lv_l)\otimes v_j^*$, $l\in\mathsf S$, $\varsigma^{-1}(l)<\varsigma^{-1}(j)$,
with $\alpha_0=0$ unless $k_0<\varsigma^{-1}(j)$; the $E_{l'j}$-coefficient of $A$ is $\alpha_0+\alpha_{l'}$ for $l'\in\mathsf S$. If
$\alpha_0\neq0$, Lemma \ref{mult:lem:ggpphi}\,(iii) gives $l_*\in\mathsf S$ with $j\prec l_*$; then $\alpha_{l_*}=0$, as $\varsigma^{-1}(l_*)>\varsigma^{-1}(j)$, and $l_*>j$, so that
$\alpha_0=0$, a contradiction. Otherwise $\alpha_l\neq0$ needs $l<j$, i.\,e.\ $l\prec j$; then $\varsigma^{-1}(j)>k_0$, and (iii)
gives $l\prec j\prec l_*$ with $l,l_*\in\mathsf S$, against the antichain condition.
\item $\beta=0$: $X=\sum\alpha_{0,l'}c_{k_0}\otimes(v_{l'}^*-e_0^*)+\sum\alpha_{l,l'}v_l\otimes(v_{l'}^*-e_0^*)$, $l,l'\in\mathsf S$,
$\varsigma^{-1}(l)<\varsigma^{-1}(l')$ in the second sum. The diagonal coefficients of $A$ give $\alpha_{0,l'}=0$, and then
$\alpha_{l,l'}\neq0$ needs $l<l'$, i.\,e.\ $l\prec l'$ in $\mathsf S$, which is excluded.
\end{itemize}
So $X=0$ in every case, and $\varphi>0$ on the weights of $\Xi_y$.

{\em (vi).} By (ii), $T_{\mathcal C}\neq1$ off the open orbit, so that $I_{\rm act}\neq\emptyset$; $\tau_i(t)$ is the diagonal matrix
with $t$ at $i$ and $1$ elsewhere, and lies in $T_{\mathcal C}$ as $i\notin\mathsf S$.

{\em (vii).} An orbit of codimension one has $\dim S_y=1$, hence $T_{\mathcal C}\neq1$ by (ii), hence $\dim T_{\mathcal C}=1$ and
$U_{\mathcal C}=1$: $I_{\rm act}=\{i_0\}$ and $|\mathsf S|=n-1$. As $|J|=n-k_0\geq n-1$, $k_0\in\{0,1\}$.

If $k_0=1$, then $J=\mathsf S$ and $\omega(i_0)=0$, with $\omega=\varsigma^{-1}$ as in (iii). So $i_0\prec j$ for every $j>i_0$, no condition enters
in $U_{\mathcal C}$, as $J\smallsetminus\mathsf S=\emptyset$, and $\dim U_{\mathcal C}\geq n-1-i_0$; hence $i_0=n-1$. $\mathsf S$ being an
antichain, $\omega$ is decreasing on $\{0,\dots,n-2\}$, with values $\{2,\dots,n\}$; this is (B).

If $k_0=0$, then $J=\{0,\dots,n-1\}$ and $\mathsf S=J\smallsetminus\{i_0\}$. Every pair $i\prec j$ contains $i_0$, and the only condition
in $U_{\mathcal C}$ is attached to $i_0$, if $i_0\prec l$ for some $l\in\mathsf S$. So $U_{\mathcal C}=1$ if and only if no $j$ has
$j\prec i_0$ and at most one $j$ has $i_0\prec j$. If there is none, $\omega$ is decreasing, $\omega=w_0$; this is (A1). If there
is exactly one, $j_1$, then $(i_0,j_1)$ is the only pair $i<j$ with $\omega(i)<\omega(j)$, i.\,e.\ $w_0\circ\omega$ has exactly one
inversion; so $w_0\circ\omega$ is the transposition of two adjacent positions $k$, $k+1$, and $(i_0,j_1)=(k,k+1)$; this is (A2).
Conversely, in (A1), (A2) and (B), $\mathsf S$ is an antichain in $J$ and $\dim S_y=1$ by the formula in (ii). There are $n$, $n-1$
and $1$ orbits of the three kinds, and $S_y=T_{\mathcal C}=\tau_{i_0}(\Gm)$.

{\em (viii).} $\Lie S_y=\liet_{\mathcal C}\oplus\lieu_{\mathcal C}$ with $\lieu_{\mathcal C}$ an ideal; by (iv) the weights of
$\liet_{\mathcal C}$ on $\lieu_{\mathcal C}$ are among the $e_i-e_j$, $i\prec j$, which are non-zero, as $i$ and $j$ do not both lie
in $\mathsf S$. So $\Lie S_y$ is abelian if and only if $\lieu_{\mathcal C}=0$, and then $S_y=T_{\mathcal C}$ by connectedness.
\end{proof}

By Theorem \ref{mult:thm:glblock}\,(iii) the closure order is contained in $\leq_{\rm rk}$. For $n\leq4$ the converse will be treated, by machine computation, in
\cite{paper7}; it is not used in this paper. We do not know whether the closure order is $\leq_{\rm rk}$ for $n\geq5$.

\subsection{The Rankin--Selberg pair at a complex place}\label{mult:sec:caseRScomplex}

Let $n\geq2$ and $F_v=\CC$, and let $G$, $H$, $K=\U(n+1)\times\U(n)$ and $L=\U(n)$ be as in
section~\ref{mult:sec:rsdatum}. Let $\pi$ and $\sigma$ be irreducible cohomological essentially tempered
$(\lieg,K)$-modules, and set $V=\pi\otimes\sigma$ with the product filtration and with (R1) and (R2) from
Corollary \ref{mult:cor:R1R2}, as in section~\ref{mult:sec:caseRSreal}. Here $K$ is connected, and the closed
orbits are the flag varieties of $\GL_{n+1}(\CC)$ and $\GL_n(\CC)$. Let $a\in\ZZ^{n+1}$ and $b\in\ZZ^n$ be
the highest weights of the bottom layers $B_\pi$ and $B_\sigma$ as representations of $\U(n+1)$ and $\U(n)$.
For $l\in\ZZ$ put $\lambda(b,l)=(l-b_n,\dots,l-b_1)$, the highest weight of $B_\sigma^*\otimes\det^l$, and define
$$
\mathrm{dist}(a,\lambda)\;=\;\sum_{i=1}^n\big((\lambda_i-a_i)_++(a_{i+1}-\lambda_i)_+\big),
$$
the $\ell^1$-distance from $\lambda$ to the set of weights interlacing $a$. By (Br) for $\U(n+1)\supseteq\U(n)$,
$\Hom_L(B,\det^l)\neq0$ if and only if $\mathrm{dist}(a,\lambda(b,l))=0$, and then it is a line. We consider the range
$$
\lambda_{i+1}\leq a_i\quad\mbox{and}\quad\lambda_i\geq a_{i+2}\qquad(1\leq i\leq n-1),
\leqno{(\mathrm R^\CC_n)}
$$
which contains every $\lambda$ interlacing $a$. At the complex places the hypothesis (R4) of section
\ref{mult:sec:hypothesesA} replaces the localization; it rests on two facts, which we state. Where
$\mathrm{dist}(a,\lambda(b,l))=0$ the localization applies as well (section~\ref{mult:sec:rscomplexlocal}).

\begin{proposition}\label{mult:prop:rscomplexinputs}
Let $\psi$ be a character of $(\lieh,L)$ with $\psi|_L=\det^l$.
\begin{itemize}
\item[(i)] \textup{(No excess.)} $\Tor_i^{S(F)}(\mathrm{gr}\,V,\CC)=0$ for $i\geq1$.
\item[(ii)] \textup{(Euler identity.)} If $(a,\lambda(b,l))$ satisfies $(\mathrm R^\CC_n)$, the $(L,\det^l)$-isotypic Hilbert
series of $\Tor_0^{S(F)}(\mathrm{gr}\,V,\CC)$ is $q^{\mathrm{dist}(a,\lambda(b,l))}$.
\end{itemize}
In particular \textup{(R4)} holds if $\mathrm{dist}(a,\lambda(b,l))=0$.
\end{proposition}

The proof is given in section~\ref{mult:sec:euler}: (i) is a dimension count for the common zero set of the forms in $F$ on
the conormal bundle, and (ii) is a constant term identity.

\begin{theorem}\label{mult:thm:rscomplex}
Let $n\geq2$, $F_v=\CC$, $\pi$, $\sigma$ as above, and $\psi$ a continuous character of $H$ with $\psi|_L=\det^l$.
\begin{itemize}
\item[(a)] If $\mathrm{dist}(a,\lambda(b,l))=0$, the assertions \textup{(i)}--\textup{(v)} of Theorem \ref{mult:thm:rsreal} hold.
\item[(b)] If $\mathrm{dist}(a,\lambda(b,l))>0$ and $(a,\lambda(b,l))$ satisfies $(\mathrm R^\CC_n)$, then $\Hom_{\lieh,L}(V,\psi)$ and
$\Hom_H(V^\infty,\psi)$ are one-dimensional, restriction from the second to the first is an isomorphism, every element of
$\Hom_{\lieh,L}(V,\psi)$ is continuous, $\Lambda_\psi|_B=0$, and $V\neq B+W_\psi(V)$.
\end{itemize}
\end{theorem}

\begin{proof}
(An) and (An$'$) hold as in the proof of Theorem \ref{mult:thm:rsreal}. (a) By Proposition \ref{mult:prop:rscomplexinputs},
(R4) holds, and Corollary \ref{mult:cor:routeE} gives (C0)--(C5), which are (i)--(iv). As $\psi_s|_L=\psi|_L$, the same holds
for every $\psi_s$, and Lemma \ref{mult:lem:family} gives (v). (b) By Proposition \ref{mult:prop:rscomplexinputs} the Hilbert series is $q^\delta$ with
$\delta=\mathrm{dist}(a,\lambda(b,l))>0$, and $\Lambda_\psi|_V\neq0$ by Lemma \ref{mult:lem:rsfunctional}. The
assertions then follow from Proposition \ref{mult:prop:core}\,(iv), Proposition \ref{mult:prop:multone}, and the
paragraph following Corollary \ref{mult:cor:routeE}.
\end{proof}

At a complex place multiplicity one, and with it continuity, thus holds on the range $(\mathrm R^\CC_n)$, while bottom
layer generation holds only where $\mathrm{dist}(a,\lambda(b,l))=0$. Part (a) also follows from Theorem \ref{mult:thm:A}
itself, for every $n\geq1$, by the localization along the orbits of section~\ref{mult:sec:glblock} (Proposition
\ref{mult:prop:rscomplexlocal} and the paragraph following it); part (b) does not. For $n=1$ see also \cite[Corollaries~\xnum{ind:cor:C}{6.7} and~\xnum{ind:cor:Cbottom}{6.8}]{indfunct}.

\subsubsection{The Euler identities}\label{mult:sec:euler}

We prove Proposition \ref{mult:prop:rscomplexinputs} and the Euler identity used in Remark \ref{mult:rmk:rsrealrange}
(Proposition \ref{mult:prop:rsrealeuler} below). Part (i) of the former is a dimension count. At both the real and the complex places, the Euler identities reduce to a single constant term identity over the
symmetric group (Proposition \ref{mult:prop:ctidentity}), which is elementary and independent of representation theory.
We evaluate it term by term. The identity term factorizes, a family of cycles gives the corrections for the interlacing
inequalities, and a cone argument kills the remaining terms.

{\em Constant terms.} Let $m\geq0$, $x=(x_1,\dots,x_m)$, and let
$$
\mathsf R_m\;=\;\ZZ[x_1^{\pm1},\dots,x_m^{\pm1}][[q]]
$$
be the ring of formal power series in $q$ whose coefficients are Laurent
polynomials. For
$$
f\;=\;\sum_{d\geq0}q^d\sum_{u\in\ZZ^m}c_{d,u}x^u\;\in\;\mathsf R_m
$$
we say that $x^u$ {\em occurs in} $f$ if $c_{d,u}\neq0$ for some $d$, and we put
$$
\mathrm{CT}(f)\;=\;\sum_dq^dc_{d,0},\qquad
\mathrm{CT}^+(f)\;=\;\sum_dq^d\sum_{u\in\NN^m}c_{d,u}.
$$
Both are $\ZZ[[q]]$-linear maps $\mathsf R_m\to\ZZ[[q]]$. For $w\in\ZZ^m$, $w\neq0$, the
element $1-qx^w$ is invertible in $\mathsf R_m$, with inverse $\sum_{j\geq0}q^jx^{jw}$;
all quotients by such elements are understood in $\mathsf R_m$. The substitution $x_r\mapsto1$ is a ring homomorphism $\mathsf R_m\to \mathsf R_{m-1}$, where $\mathsf R_{m-1}$ is the
ring in the
variables
$x_k$, $k\neq r$. If $w'$ is the image of $w$ in $\ZZ^{m-1}$, the substitution maps $1/(1-qx^w)$ to $1/(1-qx^{w'})$
when $w'\neq0$,
and to $1/(1-q)$ when $w'=0$. Formally
$\mathrm{CT}^+(f)=\mathrm{CT}[f/\prod_k(1-x_k^{-1})]$, with $1/(1-x_k^{-1})$ expanded in
$x_k^{-1}$; statement (i) of the following lemma makes this precise.

\begin{lemma}\label{mult:lem:ctlemma}
Let $f\in \mathsf R_m$.
\begin{itemize}
\item[(i)] If $f=P\cdot\prod_{k=1}^m(1-x_k^{-1})$ with $P\in \mathsf R_m$, then
$\mathrm{CT}^+(f)=\mathrm{CT}(P)$.
\item[(ii)] If there is a $k$ such that $u_k<0$ for every $x^u$ occurring in
$f$, then $\mathrm{CT}^+(f)=0$.
\item[(iii)] If there is an $r$ such that $u_r\geq0$ for every $x^u$
occurring in $f$, then $\mathrm{CT}^+(f)=\mathrm{CT}^+(f|_{x_r=1})$, the right hand side being
formed in the $m-1$ variables $x_k$, $k\neq r$.
\item[(iv)] If $f=f'f''$ with $f'$ in the variables $x_k$, $k\in S$, and
$f''$ in the variables $x_k$, $k\notin S$, then $\mathrm{CT}^+(f)=\mathrm{CT}^+(f')\mathrm{CT}^+(f'')$.
\item[(v)] For $m=1$ and $c\in\ZZ$,
$$
(1-q)\,\mathrm{CT}^+\Big(\frac{x^c}{1-qx}\Big)\;=\;q^{(-c)_+},\qquad
(1-q)\,\mathrm{CT}^+\Big(\frac{x^{c-1}}{1-qx^{-1}}\Big)\;=\;\begin{cases}1-q^c,&c>0,\\0,&c\leq0.\end{cases}
$$
\end{itemize}
\end{lemma}

\begin{proof}
(i) Let $p_{d,u}$ be the coefficients of $P$. Then
$c_{d,u}=\sum_{S\subseteq\{1,\dots,m\}}(-1)^{|S|}p_{d,u+1_S}$, $1_S$ the indicator
vector of $S$, and for fixed $d$ the sum of the $c_{d,u}$ over $u\in\NN^m$, a
finite sum, telescopes in each variable to $p_{d,0}$. (ii) is clear from the
definition. (iii) Under the hypothesis the condition $u_r\geq0$ in the
definition of $\mathrm{CT}^+(f)$ is empty, and summing over all $u_r\in\ZZ$ is the
substitution $x_r=1$. (iv) is clear. (v) The first series is
$(1-q)\sum_{j\geq0}q^j[c+j\geq0]=(1-q)\sum_{j\geq(-c)_+}q^j$, the second is
$(1-q)\sum_{j\geq0}q^j[c-1-j\geq0]=(1-q)\sum_{0\leq j\leq c-1}q^j$.
\end{proof}

{\em The constant term identity.} Let $m\geq0$,
$A=(A_1,\dots,A_{m+1})\in\ZZ^{m+1}$ and
$\lambda=(\lambda_1,\dots,\lambda_m)\in\ZZ^m$. We regard $S_m$ as the stabilizer
of $m+1$ in $S_{m+1}$. For $p\in S_{m+1}$ put
\begin{equation}
\begin{split}
\mathsf F_p\;=\;&\prod_{k=1}^mx_k^{A_{p(k)}-p(k)+k-\lambda_k}\cdot
\prod_{\substack{1\leq i<j\leq m\\p(i)>p(j)}}\frac{1-q\,x_i/x_j}{1-q\,x_j/x_i}\\
&\cdot\prod_{\substack{1\leq k\leq m\\p(k)<p(m+1)}}\frac1{1-q\,x_k}\cdot
\prod_{\substack{1\leq k\leq m\\p(k)>p(m+1)}}\frac1{1-q\,x_k^{-1}}\;\in\;\mathsf R_m
\end{split}
\tag{$\mathsf F_p$}\label{mult:eq:ctFp}
\end{equation}
and
$$
\mathsf T_p\;=\;\mathsf T_p(A;\lambda)\;=\;\sgn(p)\,(1-q)^m\,\mathrm{CT}^+(\mathsf F_p)\;\in\;\ZZ[[q]].
$$
For $p\in S_m$ the element $\mathsf T_p$ does not depend on $A_{m+1}$. Put
$$
\mathsf U_k\;=\;q^{(\lambda_k-A_k)_+},\qquad \mathsf X_k\;=\;q^{(A_{k+1}-\lambda_k)_+}\qquad(1\leq k\leq m).
$$
For a subset $J\subseteq\{1,\dots,m\}$ let $p_J\in S_{m+1}$ be the permutation
with
$$
p_J(i)=i+1\quad(i\in J),\qquad p_J(b)=\min\{a\leq b:\{a,a+1,\dots,b-1\}\subseteq J\}\quad(b\notin J).
$$
So $p_J$ is the product of the cycles $(a+1,a+2,\dots,b,a)$ in the notation
$(p(a),\dots,p(b))$, one for each maximal interval $\{a,\dots,b-1\}$ of $J$;
$\sgn(p_J)=(-1)^{|J|}$, and $p_J\in S_m$ if and only if $m\notin J$.

\begin{proposition}\label{mult:prop:ctterms}
Assume $A_1\geq A_2\geq\cdots\geq A_{m+1}$,
$\lambda_1\geq\lambda_2\geq\cdots\geq\lambda_m$, and
\begin{equation}
\lambda_{i+1}\leq A_i\quad\mbox{and}\quad\lambda_i\geq A_{i+2}\qquad(1\leq i\leq m-1).
\tag{$\mathrm R'_m$}\label{mult:eq:ctrange}
\end{equation}
Then for $p\in S_{m+1}$:
\begin{itemize}
\item[(i)] $\mathsf T_p=0$ unless $p=p_J$ for a subset $J\subseteq\{1,\dots,m\}$.
\item[(ii)] For $J\subseteq\{1,\dots,m\}$,
$$
\mathsf T_{p_J}\;=\;\prod_{i\in J}(\mathsf X_i-1)\cdot\prod_{\substack{1\leq k\leq m\\k\notin J,\;k-1\notin J}}\mathsf U_k.
$$
\end{itemize}
For $p\in S_m$, {\rm(i)} and {\rm(ii)} hold if the second condition in
\eqref{mult:eq:ctrange} is only assumed for $1\leq i\leq m-2$.
\end{proposition}

\begin{proof}
By induction on $m$; for $m=0$ there is one term, $\mathsf T_1=1$. Let $m\geq1$ and
$r=p^{-1}(1)$. For $p\in S_m$ we have $r\leq m$, and the reductions below lead
from $S_m$ to $S_{m-1}$ resp.\ $S_{m-r}$, so that the last assertion is proved
along with the first; we indicate where the hypotheses are used.

{\em The case $r=1$.} For $j>1$ the pair $(1,j)$ is not an inversion, and
$p(1)<p(m+1)$. So $x_1$ occurs in $\mathsf F_p$ only in the factor
$x_1^{A_1-\lambda_1}/(1-qx_1)$, and by Lemma \ref{mult:lem:ctlemma}\,(iv), (v),
$$
\mathsf T_p(A;\lambda)\;=\;\mathsf U_1\cdot \mathsf T_{\tilde p}(A_2,\dots,A_{m+1};\lambda_2,\dots,\lambda_m),\qquad\tilde p(k)=p(k+1)-1,
$$
as $\sgn(\tilde p)=\sgn(p)$ and the exponent $A_{p(k)}-p(k)+k-\lambda_k$ is
invariant under the shift. The hypotheses hold for the shifted data, and the
claim follows from the induction hypothesis: $\tilde p=p_{J'}$ if and only if
$p=p_J$ with $J=J'+1$, and then $1\notin J$.

{\em Elimination of $x_r$ for $2\leq r\leq m$.} The factors of $\mathsf F_p$ containing
$x_r$ are the following. For $i<r$ the pair $(i,r)$ is an inversion, with the
factor $(1-qx_i/x_r)/(1-qx_r/x_i)$; for $r<j\leq m$ the pair $(r,j)$ is not an
inversion; and $p(r)<p(m+1)$ gives the factor $1/(1-qx_r)$. Only the $r-1$
numerators $1-qx_i/x_r$ lower the exponent of $x_r$, each by at most one. So
every $x^u$ occurring in $\mathsf F_p$ has
$$
u_r\;\geq\;(A_1-1+r-\lambda_r)-(r-1)\;=\;A_1-\lambda_r\;\geq\;A_1-\lambda_2\;\geq\;0,
$$
by the first condition in \eqref{mult:eq:ctrange}, and Lemma
\ref{mult:lem:ctlemma}\,(iii) gives $\mathrm{CT}^+(\mathsf F_p)=\mathrm{CT}^+(\mathsf F_p|_{x_r=1})$. At $x_r=1$ the
factor $1/(1-qx_r)$ becomes $1/(1-q)$, and for $i<r$ the factor of the pair
$(i,r)$ becomes $(1-qx_i)/(1-qx_i^{-1})$.

{\em Vanishing.} Let $r\geq2$ and assume $(p(1),\dots,p(r-1))\neq(2,\dots,r)$.
Let $i<r$ be minimal with $p(i)\neq i+1$. The values $1,2,\dots,i$ are taken
at $r,1,\dots,i-1$, so $p(i)\geq i+2$; in particular $i\leq m-1$, and
$i\leq m-2$ if $p\in S_m$. We consider $\mathsf F_p$ if $r=m+1$, and $\mathsf F_p|_{x_r=1}$ if
$r\leq m$, and bound the exponent of $x_i$ from above. No denominator raises
it: for $a<i$ the pair $(a,i)$ is not an inversion, as $p(a)=a+1<p(i)$; and if
$r\leq m$ and $p(i)<p(m+1)$, the denominator $1-qx_i$ is cancelled by the
numerator $1-qx_i$ coming from the pair $(i,r)$. The numerators which raise
it, each by at most one, are the $1-qx_i/x_j$ for $i<j\leq m$, $j\neq r$,
$p(j)<p(i)$, and, if $r\leq m$ and $p(m+1)<p(i)$, the numerator $1-qx_i$ coming
from the pair $(i,r)$. If $r=m+1$ then $p(m+1)=1<p(i)$ and there is no such
numerator. In both cases their number is
$$
\#\{j\in\{i+1,\dots,m+1\}\smallsetminus\{r\}:p(j)<p(i)\}\;=\;(p(i)-1)-i,
$$
as of the $p(i)-1$ values below $p(i)$ exactly $i$ are taken at
$1,\dots,i-1$ and $r$. Hence every $x^u$ which occurs has
$$
u_i\;\leq\;(A_{p(i)}-p(i)+i-\lambda_i)+(p(i)-1-i)\;=\;A_{p(i)}-1-\lambda_i\;\leq\;A_{i+2}-1-\lambda_i\;\leq\;-1,
$$
by the second condition in \eqref{mult:eq:ctrange} for $i$, and $\mathsf T_p=0$ by Lemma
\ref{mult:lem:ctlemma}\,(ii). Such a $p$ is not of the form $p_J$, as
$p_J^{-1}(1)=r$ forces $\{1,\dots,r-1\}\subseteq J$.

{\em The remaining terms.} Let $r\geq2$ and $(p(1),\dots,p(r))=(2,\dots,r,1)$.
Then $p$ maps $\{r+1,\dots,m+1\}$ to itself, and there are no inversions
$(i,j)$ with $i\leq r<j$ or with $i<j<r$. If $r=m+1$, then
$\mathsf F_p=\prod_{i\leq m}x_i^{A_{i+1}-1-\lambda_i}/(1-qx_i^{-1})$, $\sgn(p)=(-1)^m$, and
Lemma \ref{mult:lem:ctlemma}\,(iv), (v) give $\mathsf T_p=\prod_{i\leq m}(\mathsf X_i-1)$, which
is (ii) for $J=\{1,\dots,m\}$. If $r\leq m$, then for $i<r$ we have
$p(i)<p(m+1)$, so in $\mathsf F_p|_{x_r=1}$ the factor of $x_i$ is
$x_i^{A_{i+1}-1-\lambda_i}/(1-qx_i^{-1})$, the factor $1/(1-q)$ cancels one of the
$m$ factors $1-q$, and the variables $x_j$, $j>r$, carry the element
\eqref{mult:eq:ctFp} for the data $(A_{r+1},\dots,A_{m+1})$,
$(\lambda_{r+1},\dots,\lambda_m)$ and $\tilde p(k)=p(k+r)-r$. As
$\sgn(p)=(-1)^{r-1}\sgn(\tilde p)$,
$$
\mathsf T_p(A;\lambda)\;=\;\prod_{i=1}^{r-1}(\mathsf X_i-1)\cdot \mathsf T_{\tilde p}(A_{r+1},\dots,A_{m+1};\lambda_{r+1},\dots,\lambda_m).
$$
The hypotheses hold for the shifted data, and the claim follows from the
induction hypothesis: $\tilde p=p_{J'}$ if and only if $p=p_J$ with
$J=\{1,\dots,r-1\}\cup(J'+r)$, and then $r-1\in J$, $r\notin J$.
\end{proof}

\begin{proposition}\label{mult:prop:ctidentity}
Let $m\geq0$, $A_1\geq\cdots\geq A_{m+1}$ and $\lambda_1\geq\cdots\geq\lambda_m$.
\begin{itemize}
\item[(i)] If $\lambda_{i+1}\leq A_i$ and $\lambda_i\geq A_{i+2}$ for $1\leq i\leq m-1$, then
$$
\sum_{p\in S_{m+1}}\mathsf T_p(A;\lambda)\;=\;\prod_{k=1}^m\mathsf U_k\mathsf X_k\;=\;q^{\sum_{k=1}^m\left((\lambda_k-A_k)_++(A_{k+1}-\lambda_k)_+\right)}.
$$
\item[(ii)] If $\lambda_{i+1}\leq A_i$ for $1\leq i\leq m-1$ and $\lambda_i\geq A_{i+2}$ for
$1\leq i\leq m-2$, then
$$
\sum_{p\in S_m}\mathsf T_p(A;\lambda)\;=\;\prod_{k=1}^m\mathsf U_k\cdot\prod_{k=1}^{m-1}\mathsf X_k\;=\;q^{\sum_{k=1}^m(\lambda_k-A_k)_++\sum_{k=1}^{m-1}(A_{k+1}-\lambda_k)_+}.
$$
\end{itemize}
\end{proposition}

\begin{proof}
If $\mathsf X_i\neq1$, then $\lambda_i<A_{i+1}\leq A_i$, so $\mathsf U_i=1$, and, if $i<m$,
$\lambda_{i+1}\leq\lambda_i<A_{i+1}$, so $\mathsf U_{i+1}=1$. Hence in Proposition
\ref{mult:prop:ctterms}\,(ii) the product of the $\mathsf U_k$ may be extended over all
$k\leq m$ without changing $\mathsf T_{p_J}$, and
$$
\sum_J\mathsf T_{p_J}\;=\;\prod_{k=1}^m\mathsf U_k\cdot\sum_J\prod_{i\in J}(\mathsf X_i-1)\;=\;\prod_{k=1}^m\mathsf U_k\cdot\prod_i\big(1+(\mathsf X_i-1)\big),
$$
where $J$ runs through the subsets of $\{1,\dots,m\}$ in (i) and of
$\{1,\dots,m-1\}$ in (ii), and $i$ through the same set; by Proposition
\ref{mult:prop:ctterms}\,(i) the other terms vanish.
\end{proof}

{\em Characters.} Let $\mathsf J$ be a connected complex reductive group with maximal torus $T$, Weyl group $W$,
positive roots $\Delta^+$ and half sum $\rho$, and let $\mathsf J/B$ be its flag variety. Let $\Ll^\natural_\nu$ be the
homogeneous line bundles, normalized so that $H^0(\mathsf J/B,\Ll^\natural_\nu)$ has highest weight $\nu$ for dominant
$\nu$; on the closed orbits of section~\ref{mult:sec:hodge}, $\Ll^\natural_\nu=\Ll_{-w_{0,K}\nu}$. Let $\mu$ be a
character of $T$, and let $\mathcal E$ be a homogeneous vector bundle on $\mathsf J/B$ with a filtration by homogeneous
subbundles whose subquotients are the $\Ll^\natural_\beta$ as $\beta$ runs through a finite family $\Delta_n$ of
non-zero weights. Put
$$
[\mu;\Delta_n]\;=\;\sum_{r\geq0}q^r\sum_i(-1)^i\,\mathrm{ch}\,H^i(\mathsf J/B,\Ll^\natural_\mu\otimes S^r\mathcal E)\;\in\;\ZZ[X^*(T)]^W[[q]].
$$

\begin{lemma}\label{mult:lem:weylseries}
In $\ZZ[X^*(T)][[q]]$, resp.\ with coefficients in the field of fractions of
$\ZZ[X^*(T)]$,
$$
[\mu;\Delta_n]\cdot\prod_{\alpha\in\Delta^+}(1-e^{-\alpha})\;=\;\sum_{w\in W}\sgn(w)\,\frac{e^{w(\mu+\rho)-\rho}}{\prod_{\beta\in\Delta_n}(1-q\,e^{w\beta})},
$$
$$
[\mu;\Delta_n]\;=\;\sum_{w\in W}w\bigg(\frac{e^\mu}{\prod_{\alpha\in\Delta^+}(1-e^{-\alpha})\prod_{\beta\in\Delta_n}(1-q\,e^\beta)}\bigg).
$$
\end{lemma}

\begin{proof}
$S^r\mathcal E$ has a filtration by homogeneous subbundles whose subquotients
are the $\Ll^\natural_\nu$, $\nu=\sum_\beta n_\beta\beta$, $\sum_\beta n_\beta=r$, and the Euler
characteristic is additive. By the Weyl character formula for Euler characteristics
\cite[II.5.10]{jantzen2003},
$\sum_i(-1)^i\mathrm{ch}\,H^i(\mathsf J/B,\Ll^\natural_\nu)\cdot\prod_{\alpha\in\Delta^+}(1-e^{-\alpha})=\sum_w\sgn(w)e^{w(\nu+\rho)-\rho}$
for every character $\nu$. Summing over the $n_\beta$ gives the first
identity, the coefficient of each power of $q$ being a finite sum; the
second is the first, rewritten with
$w\prod_{\alpha\in\Delta^+}(1-e^{-\alpha})=\sgn(w)e^{\rho-w\rho}\prod_{\alpha\in\Delta^+}(1-e^{-\alpha})$.
\end{proof}

{\em The graded characters.} Let $F_v\in\{\RR,\CC\}$ and $m\geq1$, and let $V'$ be an irreducible cohomological
essentially tempered $(\lieg,K)$-module of $\GL_m(F_v)$. We use the data of Corollary \ref{mult:cor:R1R2}:
$\pi\cong V'\otimes\chi^{-1}$ for a character $\chi$ of $G$, $Q=Q_\lieb$, $\mu_K$, the normal bundle
$N=N_\lieb$, and $\Gamma=\Gamma(\mathcal Y_\lieb,\pr^*\Ll_{\mu_K})\cong\mathrm{gr}^H_{c+\bullet}\pi$. A component
$Q^0$ of $Q$ is the flag variety of $K^0_\CC$. Since the fibre of $N$ at the base point is $\lies/(\lies\cap\lieb)$, of
weights $-\Delta(\lieu\cap\lies)$, and the Borel subgroup is solvable, $N$ has a filtration by $K_\CC$-equivariant
subbundles whose subquotients are the line bundles $\Ll_\beta$ for $\beta\in\Delta(\lieu\cap\lies)$. By Theorem
\ref{mult:thm:hodge}\,(iii), the part $\Gamma^0$ of $\Gamma$ over $Q^0$ therefore has the graded $K^0$-character
$[\kappa;\Delta_n]$ of Lemma \ref{mult:lem:weylseries}, where $\kappa=-w_{0,K}\mu_K$ is the highest weight of its bottom
layer and $\Delta_n=-w_{0,K}\Delta(\lieu\cap\lies)$, since $\Ll_{\mu_K}=\Ll^\natural_\kappa$ and
$\Ll_\beta=\Ll^\natural_{-w_{0,K}\beta}$.

At a complex place, $K=\U(m)$ and $Q$ is connected. Multiplication by $\sqrt{-1}$ on the complex Lie algebra $\liegl_m(\CC)$, extended $\CC$-linearly to $\lieg$, commutes
with $\ad\lieg$ and with $\Ad K$, and anticommutes with $\theta$. It therefore preserves the centralizer $\liec$ of
$\liet$, every root space of $\liec$, and hence $\lieb$. It also maps $\lieb\cap\liek$ isomorphically onto
$\lieb\cap\lies$, so $\Delta(\lieu\cap\lies)=\Delta(\lieu\cap\liek)=\Delta_K^+$. Hence $\Delta_n=\Delta_K^+$, and the
graded character of $\Gamma$ is $[\kappa;\Delta_K^+]$, where $\kappa$ is the highest weight of the bottom layer.

At a real place, $K=\Oo(m)$, $m=2r+1$ or $m=2r$, and in the coordinates of the proof of Corollary \ref{mult:cor:R1R2}
$$
\Delta(\lieu\cap\lies)\;=\;\Delta_n(m)\;:=\;\{2e_i\}\cup\{e_i\pm e_j:i<j\}\cup\{e_i:m\mbox{ odd}\}\qquad(1\leq i,j\leq r),
$$
and $\mu_K=(k_1,\dots,k_r)$ with $k_1>\cdots>k_r>0$. If $m$ is odd, $Q$ is connected, $-w_{0,K}=1$, and $\Gamma$ has the
graded character $[\mu_K;\Delta_n(m)]$. If $m=2r$ is even, then $-w_{0,K}$ is $1$ when $r$ is even, and when $r$ is odd it is the reflection $s_r$ changing the
sign of $e_r$. An element $k_0\in K\smallsetminus K^0$ normalizing $\liet$ and acting on it by $s_r$ exchanges the two
components of $Q$, carrying the part of $\Gamma$ over one component onto that over the other with the action of $K^0$
twisted by $\Ad k_0$. As $s_r$ normalizes $W(D_r)$ and preserves $\Delta_K^+$, $s_r[\kappa;\Delta]=[s_r\kappa;s_r\Delta]$
by Lemma \ref{mult:lem:weylseries}. Hence in either case there is a component $Q^0$ of $Q$ over which $\Gamma^0$ has the
graded $K^0$-character $[\mu_K;\Delta_n(m)]$.

We use two standard facts. Let $L^0$ be a connected compact group with maximal torus $T_L$, Weyl group $W_L$, and roots
$\Delta_L$, and let $E$ be a finite-dimensional $L^0$-module in degree $1$. First, for graded $(S(E),L^0)$-modules $P$
and $P'$ with finite-dimensional graded pieces, in degrees $\geq0$,
\begin{equation}
\sum_i(-1)^i[\Tor_i^{S(E)}(P,P')]\;=\;[P]\,[P']\,\prod_\omega(1-q\,e^\omega),
\tag{$\mathrm{Ko}$}\label{mult:eq:koszulchar}
\end{equation}
where $\omega$ runs through the weights of $E$. Indeed, $\Tor_\bullet^{S(E)}(P,P')$ is the homology of the Koszul
complex $P\otimes\Lambda^\bullet E\otimes P'$, with $\Lambda^iE$ in degree $i$, whose graded pieces are
finite-dimensional. Up to signs, the same complex computes the Koszul homology $H_\bullet(E;P\otimes P')$ of $E$ acting
through $x\mapsto(x,-x)$, which therefore has the same Euler characteristic. Second, for a $W_L$-invariant
$X\in\ZZ[X^*(T_L)]$, the virtual character of a virtual $L^0$-module,
\begin{equation}
\mbox{the multiplicity of the trivial representation in $X$ is}\quad\frac1{|W_L|}\,\mathrm{CT}\Big[\prod_{\alpha\in\Delta_L}(1-e^\alpha)\cdot X\Big].
\tag{$\mathrm{WI}$}\label{mult:eq:weylintegration}
\end{equation}

{\em Complex places.} Let $n\geq1$ and $l\in\ZZ$, and let $A=(A_1,\dots,A_{n+1})\in\ZZ^{n+1}$ and
$A'=(A'_1,\dots,A'_n)\in\ZZ^n$ be weakly decreasing. Put $\lambda=\lambda(A',l)=(l-A'_n,\dots,l-A'_1)$, and let
$\mathrm{dist}(A,\lambda)$ be as in section \ref{mult:sec:caseRScomplex}. Let $\Delta^+(\liegl_m)$ be the set of
$e_i-e_j$ with $i<j$, and write $[N]=[A;\Delta^+(\liegl_{n+1})]$ and $[M]=[A';\Delta^+(\liegl_n)]$. Let
$\chi(q)\in\ZZ[[q]]$ be the series whose coefficient of $q^d$ is the multiplicity of $\det^{\,l}$ in the coefficient of
$q^d$ of
$$
[N]|_{x_{n+1}=1}\cdot[M]\cdot(1-q)^n\prod_{1\leq i\neq j\leq n}(1-q\,x_i/x_j),
$$
a virtual character of $\GL_n(\CC)$.

\begin{proposition}\label{mult:prop:eulerseriescomplex}
If $(A,\lambda)$ satisfies $(\mathrm R^\CC_n)$, with $A$ in place of $a$, then $\chi(q)=q^{\mathrm{dist}(A,\lambda)}$.
\end{proposition}

\begin{proof}
By Lemma \ref{mult:lem:weylseries} for $[M]$, as
$(1-q)^n\prod_{i\neq j}(1-qx_i/x_j)$ is $S_n$-invariant,
$$
[M]\cdot(1-q)^n\prod_{i\neq j}(1-q\,x_i/x_j)\;=\;(1-q)^n\sum_{u\in S_n}u\bigg(x^{A'}\prod_{i<j}\frac{1-q\,x_j/x_i}{1-x_j/x_i}\bigg).
$$
By \eqref{mult:eq:weylintegration}, applied to the product with $\det^{-l}$,
$\chi(q)$ is $\frac1{n!}$ times the constant term of the product of this sum
with $x^{-(l,\dots,l)}\prod_{i\neq j}(1-x_i/x_j)\cdot[N]|_{x_{n+1}=1}$. The latter
is $S_n$-invariant, its product with each term of the sum lies in $\mathsf R_n$, and
$\mathrm{CT}$ is $S_n$-invariant; so the $n!$ terms have the same constant
term, and we take $u=w_0$. As $w_0(x^{A'})x^{-(l,\dots,l)}=x^{-\lambda}$,
$$
\chi(q)\;=\;\mathrm{CT}(P),\qquad P\;=\;(1-q)^n\,x^{-\lambda}\prod_{1\leq i<j\leq n}(1-x_j/x_i)(1-q\,x_i/x_j)\cdot[N]|_{x_{n+1}=1}\;\in\;\mathsf R_n.
$$
We multiply the first identity of Lemma \ref{mult:lem:weylseries} for $[N]$ by
$(1-q)^nx^{-\lambda}\prod_{i<j\leq n}(1-qx_i/x_j)$ and put $x_{n+1}=1$. On the left
the factors $1-x_j/x_i$, $i<j\leq n$, of the Weyl denominator are those of
$P$, and the factors for $j=n+1$ become $1-x_k^{-1}$; so the left hand side
is $P\cdot\prod_{k\leq n}(1-x_k^{-1})$. On the right we write $w\in S_{n+1}$ as
$(wv)_k=v_{p(k)}$, so that $w(e_{p(k)})=e_k$ and $\sgn(w)=\sgn(p)$. The exponent
of $x_k$, $k\leq n$, in $e^{w(A+\rho)-\rho}x^{-\lambda}$ is
$A_{p(k)}-p(k)+k-\lambda_k$. The denominator $\prod_\beta(1-qe^{w\beta})$ is the
product of the $1-qx_i/x_j$ over the pairs $i\neq j$ with $p(i)<p(j)$. For
$i<j\leq n$ with $p(i)<p(j)$ it cancels the numerator $1-qx_i/x_j$; for
$i<j\leq n$ with $p(i)>p(j)$ there remains $(1-qx_i/x_j)/(1-qx_j/x_i)$; and
the pairs containing $n+1$ give, at $x_{n+1}=1$, the factors $1/(1-qx_k)$ for
$p(k)<p(n+1)$ and $1/(1-qx_k^{-1})$ for $p(k)>p(n+1)$. So the term of $w$ is
$\sgn(p)(1-q)^n\mathsf F_p$ with $\mathsf F_p$ as in \eqref{mult:eq:ctFp}, $m=n$, and
$$
P\cdot\prod_{k=1}^n(1-x_k^{-1})\;=\;\sum_{p\in S_{n+1}}\sgn(p)\,(1-q)^n\,\mathsf F_p.
$$
By Lemma \ref{mult:lem:ctlemma}\,(i) and the linearity of $\mathrm{CT}^+$,
$\chi(q)=\mathrm{CT}(P)=\sum_{p\in S_{n+1}}\mathsf T_p(A;\lambda)$, and Proposition
\ref{mult:prop:ctidentity}\,(i) gives the claim.
\end{proof}

\begin{proof}[Proof of Proposition \ref{mult:prop:rscomplexinputs}]
Let $\pi_1\otimes\sigma_1=V\otimes\chi_V^{-1}$ be the realization of Corollary \ref{mult:cor:R1R2}, with the product filtration,
$\Gamma_\pi$, $\Gamma_\sigma$ the graded modules of (R1) for $\pi_1$, $\sigma_1$, and $\mathcal K^Q$ the Koszul complex of section
\ref{mult:sec:hypothesesA} on $\mathcal X_Q=Q_\pi\times Q_\sigma$, which is connected, $F=\lies_n$ acting through $x\mapsto(x,-x)$.
By (R1), (R2), the sign rule of section~\ref{mult:sec:hypothesesA} (as in the proof of Corollary \ref{mult:cor:routeE}) and
\eqref{mult:eq:koszulhomology}, as graded $L$-modules
$$
\Tor_i^{S(F)}(\mathrm{gr}\,V,\CC)\;\cong\;H_i(F;\Gamma_\pi\otimes\Gamma_\sigma)\otimes\chi_V|_L\;=\;\mathbb H^{-i}(\mathcal X_Q,\mathcal K^Q)\otimes\chi_V|_L.
$$

(i) Let $\Phi_Q$ be the total space of $N^\vee$ on $\mathcal X_Q$, with the affine projection $\pr:\Phi_Q\to\mathcal X_Q$. The
elements of $F$ are linear forms on the fibres of $\pr$, through $F\to N$, and $\mathcal K^Q$, summed over $d$, is the
direct image under $\pr$ of their Koszul complex on $\pr^*\Ll$. Their common zero set is
$Y_0=\{(y,\zeta):\zeta\in Z_y\}$. We apply Theorem \ref{mult:thm:U} to $\lieg'\supseteq\lieh'$, the complexified Lie algebras of
$\GL_{n+1}(\CC)\supseteq\GL_n(\CC)$, with the complexification of the real part of the trace form, which satisfies (U0).
Multiplication by $\sqrt{-1}$ on $\liegl_{n+1}(\CC)$, extended $\CC$-linearly, commutes with $\ad\lieg'$, hence with
$\Int(\lieg')$ and $\Int(\lieh')$, preserves $\lieh'$, is symmetric for the form, and anticommutes with $\theta$. So it preserves
every Borel subalgebra of $\lieg'$ and of $\lieh'$ (as in the paragraph on the graded characters), commutes with $\pr$, and
preserves the $\theta$-stable space $\Xi_y$, exchanging $\Xi_y\cap\liek'$ and $\Xi_y\cap\lies'$. By Theorem \ref{mult:thm:U}\,(2),
$\dim Z_y=\dim N_{\mathcal C}^*=\mathrm{codim}_{\mathcal X_Q}\mathcal C$ for $y$ in a $G_0$-orbit $\mathcal C$. The part of $Y_0$ over $\mathcal C$ is a vector bundle of rank $\dim Z_y$ over $\mathcal C$. Since $\mathcal X_Q$ is
the variety $\mathcal X_{\GL}$ of section~\ref{mult:sec:glblock} (section \ref{mult:sec:rscomplexlocal}), there are
finitely many orbits by Theorem \ref{mult:thm:glblock}\,(i), so $\dim Y_0=\dim\mathcal X_Q$. By the same multiplication
$N\cong T\mathcal X_Q$, whence $\dim\Phi_Q=2\dim\mathcal X_Q$, while
$\dim F=n^2=\frac12n(n+1)+\frac12n(n-1)=\dim\mathcal X_Q$. Thus $Y_0$ is cut out of the smooth variety $\Phi_Q$ by
$\dim F=\dim\Phi_Q-\dim Y_0$ equations, so every component of $Y_0$ has dimension at least, and hence equal to,
$\dim Y_0$. Because the local rings of $\Phi_Q$ are regular and hence Cohen--Macaulay, the forms given by a basis of
$F$ are a regular sequence in the local ring of $\Phi_Q$ at every point of $Y_0$
\cite[II, Theorem 8.21A\,(a), (c)]{hartshorne1977}; at the remaining points one of them is a unit. Their Koszul complex
on $\pr^*\Ll$ is therefore a resolution of $\OO_{Y_0}\otimes\pr^*\Ll$. Since $\pr$ is affine, $\mathcal K^Q$ is
quasi-isomorphic to the sheaf $\pr_*(\OO_{Y_0}\otimes\pr^*\Ll)$ placed in degree $0$, whose hypercohomology vanishes in
negative degrees; hence $\mathbb H^{-i}(\mathcal X_Q,\mathcal K^Q)=0$ for $i\geq1$.

(ii) By (i) and \eqref{mult:eq:koszulchar} the $(L,\det^l)$-isotypic Hilbert series of $\Tor_0^{S(F)}(\mathrm{gr}\,V,\CC)$ is
the series of the multiplicities of $\varepsilon'=\det^l\cdot\chi_V|_L^{-1}$ in $[\Gamma_\pi]|_{\U(n)}\cdot[\Gamma_\sigma]\cdot
(1-q)^n\prod_{i\neq j}(1-q\,x_i/x_j)$, the weights of $F\cong\liegl_n$ being $0$, $n$ times, and the $e_i-e_j$, $i\neq j$. The
restrictions of $\chi_V$ to $\U(n+1)$ and $\U(n)$ are $\det^{c_\pi}$ and $\det^{c_\sigma}$ for integers $c_\pi$, $c_\sigma$, so that
$\varepsilon'=\det^{l'}$ with $l'=l-c_\pi-c_\sigma$, and the bottom layers of $\pi_1$, $\sigma_1$ have the highest weights
$a'=a-c_\pi(1,\dots,1)$ and $b'=b-c_\sigma(1,\dots,1)$. By the paragraph on the graded characters, $[\Gamma_\pi]=[a';\Delta^+(\liegl_{n+1})]$
and $[\Gamma_\sigma]=[b';\Delta^+(\liegl_n)]$, the torus of $\U(n)$ being $\{x_{n+1}=1\}$. So the series is $\chi(q)$ for
$(A,A',l)=(a',b',l')$. As $\lambda(b',l')=\lambda(b,l)-c_\pi(1,\dots,1)$, the pair $(a',\lambda(b',l'))$ is the translate of
$(a,\lambda(b,l))$ by the same vector; it satisfies $(\mathrm R^\CC_n)$ if and only if $(a,\lambda(b,l))$ does, with the
same distance. Proposition \ref{mult:prop:eulerseriescomplex} gives (ii). The last assertion is (R4).
\end{proof}

{\em Real places.} Let $n\geq1$, let $L^0=\SO(n)\subseteq\SO(n+1)$ with maximal tori $T_L\subseteq T_K$, and let
$\lies_n=\mathrm{Sym}^2(\CC^n)\subseteq\lies_{n+1}$. On $T_K$ we use coordinates $x_i=e^{e_i}$ as in the paragraph on
the graded characters; up to the Weyl groups, we may choose them compatibly with $T_L\subseteq T_K$. For $n=2r$ even,
$r\geq1$, the groups $\SO(2r+1)\supseteq\SO(2r)$ are of type $B_r$ and $D_r$, and $T_L=T_K$. Let
$\kappa=(\kappa_1,\dots,\kappa_r)$ and $\lambda=(\lambda_1,\dots,\lambda_r)$ be weakly decreasing with
$\kappa_r+\lambda_r\geq2$, and put $[N]=[\kappa;\Delta_n(2r+1)]$ and $[M^0]=[\lambda;\Delta_n(2r)]$. Let $\chi(q)$ be
the series of multiplicities of the trivial representation of $\SO(2r)$ in
$[N]\cdot[M^0]\cdot\prod_\omega(1-qe^\omega)$, where $\omega$ runs through the weights of $\lies_{2r}$. For $n=2r-1$
odd, $r\geq1$, the groups $\SO(2r)\supseteq\SO(2r-1)$ are of type $D_r$ and $B_{r-1}$, and
$T_L=\{x_r=1\}\subseteq T_K$. Let $\kappa=(\kappa_1,\dots,\kappa_r)$ and $\lambda=(\lambda_1,\dots,\lambda_{r-1})$ be
weakly decreasing with $\kappa_r+\lambda_{r-1}\geq2$ if $r\geq2$, and put $[N^0]=[\kappa;\Delta_n(2r)]$ and
$[M]=[\lambda;\Delta_n(2r-1)]$ (with $[M]=1$ for $r=1$). Let $\chi(q)$ be the series of multiplicities of the trivial
representation of $\SO(2r-1)$ in $[N^0]|_{x_r=1}\cdot[M]\cdot\prod_\omega(1-qe^\omega)$, where $\omega$ runs through
the weights of $\lies_{2r-1}$. In both cases $\mathrm{dist}(\kappa,\lambda)$ and the range $(\mathrm R_n)$ are those
of Remark \ref{mult:rmk:rsrealrange}, with $(\kappa,\lambda)$ in place of $(\mu_\pi,\mu_\sigma)$.

\begin{proposition}\label{mult:prop:eulerseriesreal}
If $(\kappa,\lambda)$ satisfies $(\mathrm R_n)$, then $\chi(q)=q^{\mathrm{dist}(\kappa,\lambda)}$.
\end{proposition}

\begin{proof}
{\em The case $n=2r$.} The weights of $\lies_{2r}$ are $0$, with multiplicity
$r$, and $\pm\beta$, $\beta\in\Delta_n(2r)$. As their product is
$W(D_r)$-invariant, Lemma \ref{mult:lem:weylseries} gives
$$
[M^0]\prod_\omega(1-q\,e^\omega)\;=\;(1-q)^r\sum_{u\in W(D_r)}u\bigg(\frac{e^\lambda\prod_{\beta\in\Delta_n(2r)}(1-q\,e^{-\beta})}{\prod_{\alpha\in\Delta_L^+}(1-e^{-\alpha})}\bigg).
$$
$[N]$ is $W(B_r)$-invariant. As in the proof of Proposition
\ref{mult:prop:eulerseriescomplex}, \eqref{mult:eq:weylintegration} and the
invariance of $\mathrm{CT}$ reduce the sum to the term $u=1$, and
$\prod_{\alpha\in\Delta_L}(1-e^\alpha)/\prod_{\alpha\in\Delta_L^+}(1-e^{-\alpha})=\prod_{\alpha\in\Delta_L^+}(1-e^\alpha)$.
We substitute $x_i\mapsto x_i^{-1}$ for all $i$, which preserves $\mathrm{CT}$
and, as $-1\in W(B_r)$, also $[N]$. So
$$
\chi(q)\;=\;\mathrm{CT}(P),\qquad P\;=\;(1-q)^r\,e^{-\lambda}\prod_{\alpha\in\Delta_L^+}(1-e^{-\alpha})\prod_{\beta\in\Delta_n(2r)}(1-q\,e^\beta)\cdot[N].
$$
We multiply the first identity of Lemma \ref{mult:lem:weylseries} for $[N]$ by
$(1-q)^re^{-\lambda}\prod_{\beta\in\Delta_n(2r)}(1-qe^\beta)$. As
$\Delta_K^+\smallsetminus\Delta_L^+=\{e_1,\dots,e_r\}$, the left hand side is
$P\cdot\prod_{k\leq r}(1-x_k^{-1})$. On the right we write $w\in W(B_r)$ as
$(wv)_k=\epsilon_kv_{p(k)}$ with $p\in S_r$, $\epsilon\in\{\pm1\}^r$, so that
$w(e_{p(k)})=\epsilon_ke_k$; with $\rho_K=(r-\frac12,\dots,\frac12)$ the exponent of
$x_k$ in $e^{w(\kappa+\rho_K)-\rho_K-\lambda}$ is
$$
E_k\;=\;\epsilon_k\big(\kappa_{p(k)}+r+\tfrac12-p(k)\big)-\big(r+\tfrac12-k\big)-\lambda_k.
$$
We cancel the common factors of $\prod_{\beta\in\Delta_n(2r)}(1-qe^\beta)$ and
$\prod_{\beta\in\Delta_n(2r+1)}(1-qe^{w\beta})$, and call the weights $\beta$ of
the remaining factors $1-qe^\beta$ the remaining numerators resp.\
denominators. They are the following.
\begin{itemize}
\item[] From the $w(e_a)$: the denominator $\epsilon_ke_k$, for every $k$.
\item[] From $w(2e_{p(k)})=2\epsilon_ke_k$ and $2e_k$: nothing if
$\epsilon_k=1$; the numerator $2e_k$ and the denominator $-2e_k$ if
$\epsilon_k=-1$.
\item[] From a pair $i<j$ with $p(i)<p(j)$, where
$\{w(e_{p(i)}\pm e_{p(j)})\}=\{\epsilon_ie_i\pm e_j\}$: nothing if $\epsilon_i=1$;
the numerators $e_i\pm e_j$ and the denominators $-e_i\pm e_j$ if
$\epsilon_i=-1$.
\item[] From a pair $i<j$ with $p(i)>p(j)$, where
$\{w(e_{p(j)}\pm e_{p(i)})\}=\{\epsilon_je_j\pm e_i\}$: the numerator $e_i-e_j$
and the denominator $e_j-e_i$ if $\epsilon_j=1$; the numerator $e_i+e_j$ and
the denominator $-e_i-e_j$ if $\epsilon_j=-1$.
\end{itemize}
So the term of $w$ is $\sgn(w)(1-q)^r\mathsf F_w$ with $\mathsf F_w\in \mathsf R_r$, and
$\chi(q)=\sum_w\sgn(w)(1-q)^r\mathrm{CT}^+(\mathsf F_w)$ by Lemma \ref{mult:lem:ctlemma}\,(i).

Let $w$ be such that $\epsilon_k=-1$ for some $k$, and choose such a $k$ with
$p(k)$ minimal. No remaining denominator has a positive coefficient at
$e_k$: for $i<k$ with $p(i)<p(k)$ we have $\epsilon_i=1$ and nothing remains;
for $i<k$ with $p(i)>p(k)$ the denominator is $-e_i-e_k$; for $j>k$ with
$p(k)<p(j)$ the denominators are $-e_k\pm e_j$; for $j>k$ with $p(k)>p(j)$ we
have $\epsilon_j=1$ and the denominator is $e_j-e_k$; and the others are
$-e_k$, $-2e_k$. The remaining numerators with a positive coefficient at
$e_k$ are $2e_k$; $e_i+e_k$ for the $c$ indices $i<k$ with $p(i)>p(k)$;
$e_k\pm e_j$ for the $a$ indices $j>k$ with $p(j)>p(k)$; and $e_k-e_j$ for
the $b$ indices $j>k$ with $p(j)<p(k)$. As $a+b=r-k$ and $a+c=r-p(k)$, every
$x^u$ occurring in $\mathsf F_w$ has
$$
\begin{aligned}
u_k\;&\leq\;E_k+2+c+2a+b\;=\;\big(-\kappa_{p(k)}-\lambda_k-2r-1+p(k)+k\big)+\big(2r+2-p(k)-k\big)\\
&=\;1-\kappa_{p(k)}-\lambda_k\;\leq\;-1,
\end{aligned}
$$
as $\kappa_{p(k)}+\lambda_k\geq \kappa_r+\lambda_r\geq2$, and $\mathrm{CT}^+(\mathsf F_w)=0$ by Lemma
\ref{mult:lem:ctlemma}\,(ii).

For $\epsilon=(1,\dots,1)$, $w=p\in S_r$, we have $E_k=\kappa_{p(k)}-p(k)+k-\lambda_k$, the
remaining factors are $(1-qx_i/x_j)/(1-qx_j/x_i)$ for the inversions $i<j$ of
$p$ and $1/(1-qx_k)$ for all $k$, and $\mathsf F_w$ is the element $\mathsf F_p$ of
\eqref{mult:eq:ctFp} for $m=r$, $A=(\kappa_1,\dots,\kappa_r,\kappa_r)$ and $p\in S_r\subseteq S_{r+1}$.
So $\chi(q)=\sum_{p\in S_r}\mathsf T_p(\kappa;\lambda)$, and Proposition
\ref{mult:prop:ctidentity}\,(ii) gives the claim, its hypotheses being
$(\mathrm R_n)$.

{\em The case $n=2r-1$.} For $r=1$ we have $T_L=1$, $[N^0]|_{x_1=1}=1/(1-q)$,
$[M]=1$, and $\lies_1$ has the weight $0$; so $\chi(q)=1$. Let $r\geq2$. The
weights of $\lies_{2r-1}$ are $0$, with multiplicity $r$, and $\pm\beta$,
$\beta\in\Delta_n(2r-1)$. The restriction $[N^0]|_{x_r=1}$ is invariant under
$W(B_{r-1})$ and under $x_i\mapsto x_i^{-1}$ ($i<r$): a signed permutation of
$x_1,\dots,x_{r-1}$ is the restriction of an element of $W(D_r)$, with a
sign change of $x_r$ if necessary, which is invisible at $x_r=1$. As in the
case $n=2r$,
$$
\chi(q)\;=\;\mathrm{CT}(P),\qquad P\;=\;(1-q)^r\,e^{-\lambda}\prod_{\alpha\in\Delta_L^+}(1-e^{-\alpha})\prod_{\beta\in\Delta_n(2r-1)}(1-q\,e^\beta)\cdot[N^0]|_{x_r=1}.
$$
In the Weyl denominator of $D_r$ at $x_r=1$ the factors for $i<j<r$ are those
of $\Delta_L^+$ and the factors for $j=r$ become $(1-x_i^{-1})^2$, of which
one is the factor of $e_i\in\Delta_L^+$; so the first identity of Lemma
\ref{mult:lem:weylseries} for $[N^0]$, multiplied by
$(1-q)^re^{-\lambda}\prod_{\beta\in\Delta_n(2r-1)}(1-qe^\beta)$ and restricted to
$x_r=1$ (no denominator vanishes there), has the left hand side
$P\cdot\prod_{k<r}(1-x_k^{-1})$. On the right we write $w\in W(D_r)$ as above,
with $\prod_k\epsilon_k=1$ and $\sgn(w)=\sgn(p)$; with $\rho_K=(r-1,\dots,0)$ the
exponent of $x_k$, $k<r$, is
$$
E_k\;=\;\epsilon_k\big(\kappa_{p(k)}+r-p(k)\big)-(r-k)-\lambda_k.
$$
The remaining numerators and denominators are the following.
\begin{itemize}
\item[] $w(2e_{p(r)})=2\epsilon_re_r$ restricts to $0$ and cancels one factor
$1-q$.
\item[] From $w(2e_{p(k)})$ and $2e_k$, $k<r$, and from the pairs $i<j<r$: as
in the case $n=2r$.
\item[] From the pair $(k,r)$, $k<r$, and $e_k\in\Delta_n(2r-1)$: if
$p(k)<p(r)$, the restriction of $\{w(e_{p(k)}\pm e_{p(r)})\}$ is
$\{\epsilon_ke_k,\epsilon_ke_k\}$, and there remains the denominator $e_k$ if
$\epsilon_k=1$, the numerator $e_k$ and the denominator $-e_k$ twice if
$\epsilon_k=-1$; if $p(k)>p(r)$, the restriction of
$\{w(e_{p(r)}\pm e_{p(k)})\}$ is $\{e_k,-e_k\}$, and there remains the
denominator $-e_k$.
\end{itemize}
Let $w$ be such that $\epsilon_k=-1$ for some $k<r$, and choose such a $k$
with $p(k)$ minimal among these. As in the case $n=2r$ no remaining
denominator has a positive coefficient at $e_k$, and with $a$, $b$, $c$ as
there, formed with indices $<r$, and $\delta=1$ if $p(r)>p(k)$, $\delta=0$
otherwise, we have $a+b=r-1-k$, $a+c+\delta=r-p(k)$, and every $x^u$ occurring
in the term has
$$
\begin{aligned}
u_k\;&\leq\;E_k+2+\delta+c+2a+b\;=\;\big(-\kappa_{p(k)}-\lambda_k-2r+p(k)+k\big)+\big(2r+1-p(k)-k\big)\\
&=\;1-\kappa_{p(k)}-\lambda_k\;\leq\;-1,
\end{aligned}
$$
as $\kappa_{p(k)}+\lambda_k\geq \kappa_r+\lambda_{r-1}\geq2$; so the term contributes $0$. If
$\epsilon_1=\dots=\epsilon_{r-1}=1$, then $\epsilon_r=1$ and $w=p\in S_r$. Then
$E_k=\kappa_{p(k)}-p(k)+k-\lambda_k$, and the remaining factors are
$(1-qx_i/x_j)/(1-qx_j/x_i)$ for the inversions $i<j<r$, $1/(1-qx_k)$ for
$p(k)<p(r)$, $1/(1-qx_k^{-1})$ for $p(k)>p(r)$, with $(1-q)^{r-1}$ in front.
This is $\sgn(p)(1-q)^{r-1}\mathsf F_p$ for $m=r-1$, $A=\kappa$. So
$\chi(q)=\sum_{p\in S_r}\mathsf T_p(\kappa;\lambda)$, and Proposition
\ref{mult:prop:ctidentity}\,(i) gives the claim, its hypotheses being
$(\mathrm R_n)$.
\end{proof}

\begin{proposition}\label{mult:prop:rsrealeuler}
Let $n\geq2$, $F_v=\RR$, and $\pi$, $\sigma$, $\mathcal X$ as in section~\ref{mult:sec:caseRSreal}, and assume that
$(\mu_\pi,\mu_\sigma)$ satisfies $(\mathrm R_n)$. Then
$$
\sum_{i,d\geq0}(-1)^i\dim\mathbb H^{-i}(\mathcal X,\mathcal K_d)^{G_0}\,q^d\;=\;q^{\mathrm{dist}(\mu_\pi,\mu_\sigma)},
$$
and the same series is obtained with
$$
\dim\Hom_L\big(\mathbb H^{-i}(\mathcal X_Q,\mathcal K^Q_d),\varepsilon'\big)
$$
in place of $\dim\mathbb H^{-i}(\mathcal X,\mathcal K_d)^{G_0}$, for both characters $\varepsilon'$ of $L$.
\end{proposition}

\begin{proof}
By Lemma \ref{mult:lem:rscomponents} and \eqref{mult:eq:koszulhomology}, both series are equal to
$\sum_{i,d}(-1)^i\dim H_i(F;\Gamma_\pi^0\otimes\Gamma_\sigma^0)_d^{\SO(n)}q^d$, for any choice of the components $Q_\pi^0$,
$Q_\sigma^0$. We choose them as in the paragraph on the graded characters, so that $\Gamma_\pi^0$ and $\Gamma_\sigma^0$ have
the graded characters $[\mu_\pi;\Delta_n(n+1)]$ and $[\mu_\sigma;\Delta_n(n)]$. As the Euler characteristic of a complex
with finite-dimensional graded pieces is that of its homology, \eqref{mult:eq:koszulchar} shows that the series is $\chi(q)$
for $(\kappa,\lambda)=(\mu_\pi,\mu_\sigma)$, the restriction from $T_K$ to $T_L$ being, for $n$ odd, the substitution
$x_r=1$. The entries of $\mu_\pi$ and $\mu_\sigma$ are positive, so that $k_r+l_r\geq2$, resp.\ $k_r+l_{r-1}\geq2$, and
Proposition \ref{mult:prop:eulerseriesreal} gives the claim.
\end{proof}

For $n\leq3$ the range $(\mathrm R_n)$ imposes no condition, for $n=4$ it is $l_2\leq k_1$, and for $n=5$ it is $l_2\leq k_1$,
$l_1\geq k_3$. The ranges $(\mathrm R_n)$ and $(\mathrm R^\CC_n)$ are what the proofs use. We do not know whether multiplicity
one holds outside them. The Euler identity itself fails there in general: for $n=2$ at a complex place, $A=(4,2,0)$ and
$\lambda=(-1,-3)$, the distance is $6$, and Weyl's formula shows that the coefficient of $q^6$ in the series $\chi(q)$ of Proposition
\ref{mult:prop:eulerseriescomplex} vanishes.

\subsubsection{Localization}\label{mult:sec:rscomplexlocal}

The localization applies at a complex place as well, using the orbits and cocharacters of
section~\ref{mult:sec:glblock}. Let $n\geq1$ and $F_v=\CC$, let $\pi$, $\sigma$, $V$, $a$, $b$, $\lambda(b,l)$ and
$\mathrm{dist}$ be as above (the definitions apply for $n=1$ as well), and let $V_1\supseteq V_2$ be as in
section~\ref{mult:sec:glblock}. Identifying $K_\CC$ with $\GL(V_1)\times\GL(V_2)$ and the closed orbits $Q_\pi$,
$Q_\sigma$ with $\mathrm{Fl}(V_1)$ and $\mathrm{Fl}(V_2)$, we obtain
$\mathcal X=\mathcal X_Q=Q_\pi\times Q_\sigma=\mathcal X_{\GL}$, with the diagonal action of $G_0=L_\CC=\GL(V_2)$.
Multiplication by $\sqrt{-1}$, as in the proof of Proposition \ref{mult:prop:rscomplexinputs}, gives a
$G_0$-equivariant isomorphism $N\cong T\mathcal X$. Every $G_0$-orbit $\mathcal C$ contains a point
$y=(y_1(k_0,\varsigma,\mathsf S),x')$; by Theorem \ref{mult:thm:glblock}\,(ii), its stabilizer is
$S_{\mathcal C}=S_y=T_{\mathcal C}\ltimes U_{\mathcal C}$, and the open orbit has trivial stabilizer $S_0=1$. At a
non-open orbit we take this torus $T_{\mathcal C}$ and the cocharacter $\varphi$ of
section~\ref{mult:sec:glblock}. By Theorem
\ref{mult:thm:glblock}\,(iv), the conormal space of $\mathcal C$ at $y$ is
$$
N_{\mathcal C}^*\;=\;\{(\xi,-\pr\xi):\xi\in\Xi_y\}\;\cong\;\Xi_y,
$$
where the isomorphism is $T_{\mathcal C}$-equivariant.

\begin{proposition}\label{mult:prop:rscomplexlocal}
Let $n\geq1$, $F_v=\CC$, $\pi$, $\sigma$ irreducible cohomological essentially tempered, $V=\pi\otimes\sigma$, and $\psi$ a
continuous character of $H$ with $\psi|_L=\det^l$, and let $T_{\mathcal C}$ and $\varphi$ be as above.
\begin{itemize}
\item[(i)] \textup{(R1)}, \textup{(G1)}--\textup{(G4)}, \textup{(G6)} and \textup{(G7)} hold. At every non-open orbit
$\mathcal C\ni y$, $Z_y\cong N_{\mathcal C}^*$ and $R_y\cong\Lie S_{\mathcal C}$ as $T_{\mathcal C}$-modules, $\dim T_{\mathcal C}\geq1$,
and $\varphi$ is positive on the weights of $N_{\mathcal C}^*$, $Z_y$ and $\lieu_{\mathcal C}$, and non-negative on those of
$R_y$.
\item[(ii)] If $\mathrm{dist}(a,\lambda(b,l))=0$, then at every non-open orbit $\mathcal C$ every $\varphi'\in X_*(T_{\mathcal C})$
satisfying \textup{(a)} of Definition \ref{mult:def:lp} satisfies $\langle\varphi',\nu_{\mathcal C}\rangle\leq-\dim T_{\mathcal C}$,
$\nu_{\mathcal C}$ being formed for the line bundle $\Ll\otimes\varepsilon'^{-1}$. In particular \textup{(G5)} holds in the form
\textup{(M$^+$)}, and $\mathbb H^{-i}(\mathcal X,\mathcal K_d\otimes\varepsilon'^{-1})^{G_0}\cong\delta_{i0}\delta_{d0}\,\CC$ for all
$i,d\geq0$, and the assertions \textup{(i)}--\textup{(v)} of Theorem \ref{mult:thm:rsreal} hold.
\item[(iii)] If $\mathrm{dist}(a,\lambda(b,l))>0$, then for every choice of tori and cocharacters at the non-open orbits
for which \textup{(G2)}--\textup{(G4)} hold, \textup{(G5)} fails at some non-open orbit.
\end{itemize}
\end{proposition}

\begin{proof}
(i) With the product filtration, (R1), (R2) and (R3) hold by Corollary \ref{mult:cor:R1R2} and the paragraph following
it, as in section~\ref{mult:sec:caseRScomplex}. Since $\mathcal X_Q$ is connected, (G7) follows from Lemma
\ref{mult:lem:G7connected}. For (G1), $\mathcal X$ is a product of flag varieties and has finitely many orbits by Theorem
\ref{mult:thm:glblock}\,(i). For (G2), $F\cong\liegl_n$ is self-dual for the trace form. Since $T_{\mathcal C}\subseteq B_y$
lies in a maximal torus of $B_y$, (G3) follows from the paragraph following Lemma \ref{mult:lem:bigcell} for
$M=\GL(V_1)\times\GL(V_2)$. As in the proof of Proposition \ref{mult:prop:rscomplexinputs}\,(i), Theorem \ref{mult:thm:U}
applies to $\lieg'\supseteq\lieh'$, and multiplication by $\sqrt{-1}$ preserves $\Xi_y$ and $\lieh'_y$, exchanges their
$\theta$-eigenspaces, and commutes with $\Int(\lieg')$, hence with the action of $T_{\mathcal C}$. By Theorem
\ref{mult:thm:U}\,(2) and (1), $Z_y\cong\Xi_y\cap\lies'\cong\Xi_y\cap\liek'\cong N_{\mathcal C}^*$ and
$R_y=\lieh'_y\cap\lies_{H'}\cong\lieh'_y\cap\liel'=\Lie S_{\mathcal C}$ as $T_{\mathcal C}$-modules. The weights of
$\Lie S_{\mathcal C}=\liet_{\mathcal C}\oplus\lieu_{\mathcal C}$ are $0$ and those of $\lieu_{\mathcal C}$. By Theorem
\ref{mult:thm:glblock}\,(v), $\varphi>0$ on the weights of $\lieu_{\mathcal C}$ and of $N_{\mathcal C}^*$, which is the
space $\Xi_y$ of section~\ref{mult:sec:glblock}. This gives (G4), since (a), (b) and (d) hold with strict inequalities,
and (c) holds because $R_y$ contains the weight $0$ with multiplicity $\dim T_{\mathcal C}$. By Theorem
\ref{mult:thm:glblock}\,(ii), $\dim T_{\mathcal C}\geq1$ at the non-open orbits. At the open orbit
$Z_{y_0}\cong N_{\mathcal C_0}^*=0$ and $S_0=1$, so Corollary \ref{mult:cor:openorbitreductive}, applied to the twisted
complex, gives (G6).

(ii) Let $\mathcal C\ni y$ be a non-open orbit, let $\varphi'$ satisfy (a), and put $\Ll_\varepsilon=\Ll\otimes\varepsilon'^{-1}$,
so that $(\Ll_\varepsilon)'=\Ll_\varepsilon\otimes\det N^{-1}$ and
$\nu_{\mathcal C}=\mathrm{wt}\,(\Ll_\varepsilon)'_y-\mathrm{wt}\det N_{\mathcal C}^*-\mathrm{wt}\det Z_y$. As $T_{\mathcal C}$ is reductive,
$T_y\mathcal X\cong T_y\mathcal C\oplus N_{\mathcal C,y}$, with $N_{\mathcal C,y}$ dual to $N_{\mathcal C}^*$ and $T_y\mathcal C\cong\lieg_0/\Lie
S_{\mathcal C}$. As $\det\Ad$ is trivial on $G_0=\GL(V_2)$, $\liet_{\mathcal C}$ has the weight $0$, and $N\cong T\mathcal X$, we
have $\mathrm{wt}\det N_y=-\mathrm{wt}\det\lieu_{\mathcal C}-\mathrm{wt}\det N_{\mathcal C}^*$, and so, with $Z_y\cong N_{\mathcal C}^*$,
$$
\nu_{\mathcal C}\;=\;\mathrm{wt}\,(\Ll_\varepsilon)_y+\mathrm{wt}\det\lieu_{\mathcal C}-\mathrm{wt}\det N_{\mathcal C}^*.
$$
An element $X$ of $\lieu_{\mathcal C}$ is a nilpotent element of $\lieb_{y_1}$ and of $\Lie B_n$, hence lies in $\lieu_{y_1}$
and in $\lien_n$; as $\pr X=X$, $(X,-X)\in N_{\mathcal C}^*$. So $\lieu_{\mathcal C}$ is a $T_{\mathcal C}$-submodule of
$N_{\mathcal C}^*$. As $\dim\mathcal X=\frac12n(n+1)+\frac12n(n-1)=n^2=\dim G_0$, $\dim N_{\mathcal C}^*=\mathrm{codim}\,\mathcal
C=\dim S_{\mathcal C}$, and the quotient $N_{\mathcal C}^*/\lieu_{\mathcal C}$ has dimension $\dim T_{\mathcal C}$; its weights are weights
of $N_{\mathcal C}^*$, and (a) gives $\langle\varphi',\mathrm{wt}\det N_{\mathcal C}^*-\mathrm{wt}\det\lieu_{\mathcal C}\rangle\geq\dim
T_{\mathcal C}$, the pairings being integers. By (R1), $\Gamma(\mathcal X_Q,\Ll)\cong\mathrm{Fil}_0=B\otimes\chi_V^{-1}$ as $K$-modules. Since
$\mathcal X=\mathcal X_Q$, $G_0=L_\CC$ with $L$ connected, and $\varepsilon'=\varepsilon\cdot\chi_V|_L^{-1}$, we obtain
$\Gamma(\mathcal X,\Ll_\varepsilon)^{G_0}\cong(B\otimes\varepsilon^{-1})^L$, which is non-zero by (Br) because
$\varepsilon=\det^l$ and $\mathrm{dist}(a,\lambda(b,l))=0$. Applying Lemma \ref{mult:lem:lpmonotone} to
$\mathcal M=\Ll_\varepsilon$ with the trivialization of the paragraph on twists in section~\ref{mult:sec:localcondition}
gives $\langle\varphi',\mathrm{wt}\,(\Ll_\varepsilon)_y\rangle\leq0$. By (i) it follows that
$\langle\varphi',\nu_{\mathcal C}\rangle\leq-\dim T_{\mathcal C}\leq-1$; for $\varphi'=\varphi$ this is (M$^+$) for
$\Ll_\varepsilon$ in the form following Lemma \ref{mult:lem:mplus}. Since $Z_{y_0}=0$, $R_{y_0}\cong\Lie S_0=0$ and
$S_0=1$, combining (i) with Propositions \ref{mult:prop:axiomsG} and \ref{mult:prop:openorbitterm} gives the assertion on
the
hypercohomology. As in the proof of Theorem
\ref{mult:thm:rscomplex}, (An) and (An$'$) hold, so the hypotheses of Theorem \ref{mult:thm:A}\,(1), (2) and (4) are
satisfied. Replacing Proposition \ref{mult:prop:rsrealaxioms} by the present statement in the proof of Theorem
\ref{mult:thm:rsreal} then gives (i)--(v).

(iii) If (G5) held as well, the hypotheses of Theorem \ref{mult:thm:A}\,(1) would hold by (i), and (An) holds as in the
proof of Theorem \ref{mult:thm:rscomplex}; Theorem \ref{mult:thm:A}\,(2) would give (C5), in particular
$\Hom_L(B,\varepsilon)\neq0$, against (Br).
\end{proof}

Part (ii) gives a second proof of Theorem \ref{mult:thm:rscomplex}\,(a) that includes $n=1$. It does not use the
assertions of Proposition \ref{mult:prop:rscomplexinputs}, so neither (R4) nor the constant term identity. For $n\geq2$,
Theorem
\ref{mult:thm:A}\,(5) then applies to finitely many real and complex places together, with
$\mathrm{dist}(a,\lambda(b,l))=0$
at the complex places and with (Il), or $n=2$ and $k_1\geq l_1$, at the real places (Propositions
\ref{mult:prop:rsrealaxioms} and \ref{mult:prop:rsrealtwo}). By (iii), localization does not reach part (b) of Theorem
\ref{mult:thm:rscomplex}, which rests on the Euler identity of Proposition \ref{mult:prop:rscomplexinputs}\,(ii). The
invariant section used in (ii) is a section of $\Ll\otimes\varepsilon'^{-1}$ rather than $\Ll'\otimes\varepsilon'^{-1}$,
so (M$^+$), and not (M), is obtained. The margin $\dim T_{\mathcal C}$ comes from the inclusion
$\lieu_{\mathcal C}\subseteq N_{\mathcal C}^*$ and from $N\cong T\mathcal X$. As it stands, the argument of (ii) does
not carry over to the real places, whereas that of (iii) does (Proposition \ref{mult:prop:rsrealfailure}).

\subsection{Unitary groups}\label{mult:sec:caseunitary}

We verify the hypotheses of Theorem \ref{mult:thm:A}\,(3) for the pair $\U(p+1,q)\times\U(p,q)\supseteq\Delta\U(p,q)$ of section
\ref{mult:sec:unitary} and discrete series representations whose Harish-Chandra order is a GGP order with $+$-interlacing
(Proposition \ref{mult:prop:ggpinput}); this is the input of Theorem \ref{mult:thm:G}. The model is that of section
\ref{mult:sec:caseRSreal}: a product of two flag varieties of maximal compact subgroups, on which the complexification of
$L$ acts diagonally. On the factor attached to $V_1^+\supseteq V_2^+$ the orbits and the cocharacter are those of
section~\ref{mult:sec:glblock}, for $n=p$ (Corollary \ref{mult:cor:ggporbits}), and conditions (a)--(d) of Definition
\ref{mult:def:lp} hold at every non-open orbit for an explicit cocharacter (Theorem \ref{mult:thm:ggplp}). The condition (M)
is not available, and we use (M$^+$) of Lemma \ref{mult:lem:mplus}.

\subsubsection{The setting}\label{mult:sec:ggpsettingunitary}

Let $p,q\geq0$ with $n=p+q\geq1$. Let $V_1=V_1^+\oplus V^-$ be a Hermitian space of signature $(p+1,q)$ with
$\dim V_1^+=p+1$ and $\dim V^-=q$. We decompose $V_1^+=V_2^+\oplus\CC e_0$ and write
$V_2^+=\langle v_0,\dots,v_{p-1}\rangle$ and $V^-=\langle w_0,\dots,w_{q-1}\rangle$, where the decompositions are
orthogonal and the bases are orthonormal up to sign. Set $G'=\U(p+1,q)$, let $H'=\U(p,q)$ be the stabilizer of $e_0$,
and put $K'=\U(p+1)\times\U(q)$, $L'=\U(p)\times\U(q)$ and $L=\Delta L'$; all these groups are connected. We write
$\lies_1=\lies'$ and $\lies_2=\lies_{H'}$; then $\lies_j=\lies_j^+\oplus\lies_j^-$ with $\lies_j^+=\Hom(V^-,V_j^+)$ and
$\lies_j^-=\Hom(V_j^+,V^-)$, and $F=\lies_2$. As in section~\ref{mult:sec:unitary}, $\psi$ is trivial, so that $\varepsilon=1$.

{\em Parameters.} Let $\liet$ be the diagonal Cartan subalgebra of $\liek$; it is compact and fundamental. For
$\U(r,s)$, a $\theta$-stable Borel subalgebra containing $\liet$ and the Borel subalgebra of $\liek$ fixed once and
for all is given by a word $\mathbf z'\in\{+,-\}^{r+s}$ with $r$ signs $+$. When the $r$ coordinates of $\liet$ from
the first block and the $s$ from the second are arranged along $\mathbf z'$ in their respective orders, they are
decreasing on the positive chamber. By (VZ), a discrete series representation of $\U(r,s)$ is a module
$A_{\lieb'}(\lambda')$ for such a $\lieb'$ and an admissible $\lambda'$. Its Harish-Chandra parameter is
$\gamma=\lambda'+\rho(\lieb')$, where the entries of $\rho(\lieb')$ along $\mathbf z'$ are
$\frac{r+s-1}2-\mathrm{pos}$ for $\mathrm{pos}=0,\dots,r+s-1$, so that $\lambda'$ is integral. The highest weight of
its minimal $K$-type is $\mu'=\gamma+\rho_n-\rho_c=\lambda'+2\rho(\lieu'\cap\lies)$.

\begin{lemma}\label{mult:lem:ggprealization}
Let $\pi\cong A_{\lieb'}(\lambda')$ be a discrete series representation of $\U(r,s)$, and $(\lieb,\lambda)$ the pair with
$(\lieb',\lambda')$ attached to it as in section~\ref{mult:sec:geometricrealization}. Then $\pi\cong\Gamma(\mathcal X_\lieb,i_*\Mm)$
for the data of section~\ref{mult:sec:hodge} with $\lieq=\lieb$; \textup{(R1)} and \textup{(R2)} hold for $\pi$ with $\chi_\pi$
trivial, $\mathrm{Fil}_r=F^H_{c+r}\pi$, $\Ll=\Ll_{\mu_K}$, and $B=F^H_c\pi$ the minimal $K$-type, of highest weight
$\mu'=-w_{0,K}\mu_K$. The word of $\lieb$ is $\mathbf z=\mathrm{rev}(\mathbf z')$.
\end{lemma}

\begin{proof}
The map $(\lieq,\lambda)\mapsto(\lieq',\lambda')$ of section~\ref{mult:sec:geometricrealization} is a bijection preserving
admissibility and integrality, so that $(\lieb,\lambda)$ exists. As $K$ is connected, $K_1=K$, $\pi=\pi^0$ in Theorem
\ref{mult:thm:realization}, (Out) is void, and Theorem \ref{mult:thm:realization}\,(iv) gives the isomorphism. Admissibility
implies (K-amp) (the last paragraph of section~\ref{mult:sec:hodge}), and Theorem \ref{mult:thm:hodge}\,(i)--(iv) give (R1),
(R2) and the bottom layer, as in the proof of Corollary \ref{mult:cor:R1R2}; by condition (a) in the proof of \cite[Theorem~\xnum{ind:thm:realization}{3.4}\,(iv)]{indfunct} it is the $K$-type of highest weight $\mu'$. Finally $\lieb'$ is defined by $-w_{0,K}$ applied to
the element defining $\lieb$, and $-w_{0,K}$ maps the $i$-th coordinate of a block of length $m$ to minus the
$(m-1-i)$-th; so it reverses the positions along the word and preserves the order within each block.
\end{proof}

For the contragredient, $\mathbf z'_{\sigma^*}=\mathrm{rev}(\mathbf z'_\sigma)=\mathbf z_\sigma$, $\gamma_{\sigma^*}=-w_{0,K}\gamma_\sigma$, and
likewise for $\lambda'$ and $\mu'$. The fibre of $\Ll_{\mu_K}$ at the base point has the weight $-\mu_K=w_{0,K}\mu'$
(section~\ref{mult:sec:hodge}).

{\em The Harish-Chandra order.} Let $\pi$, $\sigma$ be discrete series representations of $G'$ and $H'$, and $\mathfrak O$
their Harish-Chandra order (section~\ref{mult:sec:unitary}). We write $\gamma^\pm_{\pi,j}$, $\gamma^\pm_{\sigma^*,j}$ for the
entries of each block in decreasing order, indexed from $0$, $\mathrm v^-_\beta$, $\mathrm w^-_b$ for the corresponding marks,
and
$$
r'_b=\#\{\mathrm v^+\mbox{ before }\mathrm v^-_b\},\qquad s'_b=\#\{\mathrm w^+\mbox{ before }\mathrm w^-_b\},
\qquad\delta^0_b=1-r'_b+s'_b .
$$
Same-block neighbours in $\mathfrak O$ differ by at least $1$, others by at least $\frac12$. The condition of
$+$-interlacing reads
$\gamma^+_{\pi,0}>\gamma^+_{\sigma^*,0}>\gamma^+_{\pi,1}>\cdots>\gamma^+_{\sigma^*,p-1}>\gamma^+_{\pi,p}$.

{\em The model.} Let $Q_\pi=\mathrm{Fl}(V_1^+)\times\mathrm{Fl}(V^-)$ and
$Q_\sigma=\mathrm{Fl}(V_2^+)\times\mathrm{Fl}(V^-)$ be the closed orbits, and set
$\mathcal X=\mathcal X_Q=Q_\pi\times Q_\sigma$, which is connected. The group $G_0=L_\CC=\GL(V_2^+)\times\GL(V^-)$ acts
diagonally on $\mathcal X$. Put $N=N_{Q_\pi}\boxplus N_{Q_\sigma}$; then $\Phi=N^\vee$ has fibres
$\Phi_y=(\lieu_{y_\pi}\cap\lies_1)\oplus(\lieu_{y_\sigma}\cap\lies_2)$ at $y=(y_\pi,y_\sigma)$, and $F=\lies_2$ maps to
$N$ by $x\mapsto(x,-x)$. Let $\Ll=\Ll_{\mu_\pi}\boxtimes\Ll_{\mu_\sigma}$, where $\mu_\pi$ and $\mu_\sigma$ are the
weights $\mu_K$ of Lemma \ref{mult:lem:ggprealization}, set $\Ll'=\Ll\otimes\det N^{-1}$, and let $\mathcal K$ be the
Koszul complex (K). Finally, let $\Gamma_\pi=\Gamma(\mathcal Y_\pi,\pr^*\Ll_{\mu_\pi})$ and
$\Gamma_\sigma=\Gamma(\mathcal Y_\sigma,\pr^*\Ll_{\mu_\sigma})$, where $\Gamma_\pi$ is an $S(\lies_2)$-module through
$\lies_2\subseteq\lies_1$.

\begin{lemma}\label{mult:lem:ggpkoszul}
Let $V=\pi\otimes\sigma$, $B=\tau_\pi\otimes\tau_\sigma$ the tensor product of the minimal $K$-types, and $\mathrm{Fil}_\bullet V$
the product of the filtrations of Lemma \ref{mult:lem:ggprealization}. Then \textup{(R1)}, \textup{(R2)}, \textup{(R3)} and
\textup{(G7)} hold for $V$ with $\chi_V$ trivial, and $d_r(1)=\dim\mathbb H^0(\mathcal X,\mathcal K_r)^{G_0}$ for every
$r\geq0$. Moreover $\mathbb H^{-i}(\mathcal X,\mathcal K_d)\cong\Tor_i^{S(\lies_2)}(\Gamma_\pi,\Gamma_\sigma)_d$, $L$-equivariantly.
\end{lemma}

\begin{proof}
(R1) and (R2) follow from Lemma \ref{mult:lem:ggprealization} for both factors, Lemma \ref{mult:lem:productfiltration}
and the K\"unneth formula; (R3) then follows by the paragraph following (R4) in section~\ref{mult:sec:hypothesesA}.
Since $\mathcal X_Q$ is connected, Lemma \ref{mult:lem:G7connected} gives (G7), and since $G_0=L_\CC$, its proof gives
equality. The last assertion follows from \eqref{mult:eq:koszulhomology}: $\{x\otimes1-1\otimes x\}$ is a regular
sequence in $S(\lies_2)\otimes S(\lies_2)$ with quotient $S(\lies_2)$, and the sign of the second factor is absorbed as
in Lemma \ref{mult:lem:productfiltration}.
\end{proof}

Let $x'=(x'_+,x'_-)$ be the point of $Q_\sigma$ where $x'_+$ is the flag of $(v_0,\dots,v_{p-1})$ and $x'_-$ is that of
$(w_0,\dots,w_{q-1})$, and let $B_L=B_p\times B_q$ be its stabilizer. As in section~\ref{mult:sec:caseRSreal}, the
$G_0$-orbits on $\mathcal X$ correspond to the $B_L$-orbits on $Q_\pi$ via
$y=(y_+,y_-,x')\leftrightarrow B_L(y_+,y_-)$, with $S_{\mathcal C}=B_L\cap B_{(y_+,y_-)}$. On $\mathrm{Fl}(V^-)$ these
are the Bruhat cells: $y_-$ is the flag of $(d_0,\dots,d_{q-1})$ with $d_a=w_{w_-(a)}$ for $w_-\in\mathfrak S_q$, and
its stabilizer is $T_q\ltimes U_{w_-}$, where $T_q$ is the diagonal torus.

\subsubsection{The orbits}\label{mult:sec:ggporbits}

\begin{corollary}\label{mult:cor:ggporbits}
The $B_p$-orbits on $\mathrm{Fl}(V_1^+)$ are in bijection with the triples $(k_0,\varsigma,\mathsf S)$ of
section~\ref{mult:sec:glblock}, with $p$, $V_1^+$, $V_2^+$ in place of $n$, $V_1$, $V_2$, a representative being the flag
$y_+=y_1(k_0,\varsigma,\mathsf S)$, $U_r=\langle c_0,\dots,c_{r-1}\rangle$. Its stabilizer is $S_{\mathcal C}^+=T_{\mathcal C}^+\ltimes
U_{\mathcal C}^+$, where $T_{\mathcal C}^+\cong(\CC^\times)^{I_{\rm act}}$ and $U_{\mathcal C}^+$ are the groups $T_{\mathcal C}$ and
$U_{\mathcal C}$ of section~\ref{mult:sec:glblock}. $S_{\mathcal C}^+$ is connected, $T_{\mathcal C}^+$ is a maximal torus of it, and the
$c_k$ are $T_{\mathcal C}^+$-eigenvectors. The unique open orbit is that of $y_+^0=(0,k\mapsto p-k,\{0,\dots,p-1\})$, with
$S_{\mathcal C}^+=1$.
\end{corollary}

\begin{proof}
This follows from Theorem \ref{mult:thm:glblock}\,(i) and (ii), as $B_p$ is the stabilizer of $x'_+$ in $\GL(V_2^+)$. For $p=0$, $\mathrm{Fl}(V_1^+)$ is a point, and the assertions hold with the triple $(0,\emptyset,\emptyset)$.
\end{proof}

So $G_0$ has finitely many orbits on $\mathcal X$. The open orbit is that of $y_0=(y_+^0,w_0,x')$, where $w_0$ is the
longest element of $\mathfrak S_q$; its stabilizer is $S_0=\{1\}\times T_q$, and $e=\dim\lies_2-\mathrm{rk}\,N=-q$. For
$y=((k_0,\varsigma,\mathsf S),w_-)$, put $T_{\mathcal C}=T_{\mathcal C}^+\times T_q\subseteq S_{\mathcal C}$ and
$\lieu_{\mathcal C}=\lieu_{\mathcal C}^+\oplus\lieu_{\mathcal C}^-$ with
$\lieu_{\mathcal C}^-=\lien_q\cap\lieu_{y_-}$. With slices $\Sigma_\pi\times\{x'\}$ as in section
\ref{mult:sec:caseRSreal}, Lemma \ref{mult:lem:bigcell} gives (Tr$_{\mathcal C}$) and (Sl$_{\mathcal C}$) without the
contraction clause at every orbit. Condition ($\Omega$) holds because $\lies_2$ is self-dual. As in
section~\ref{mult:sec:glblock}, we write $e_i$ for the characters of $T_{\mathcal C}^+$ and $\varphi_i$ for
$\varphi\in X_*(T_{\mathcal C}^+)$, so that $e_i=0$ and $\varphi_i=0$ for $i\in\mathsf S$; we write $f_b$ for the
characters of $T_q$.

\subsubsection{The four spaces}\label{mult:sec:ggpblocks}

Fix $y=((k_0,\varsigma,\mathsf S),w_-)$, put $a(b)=w_-^{-1}(b)$, $\varpi(\beta)=w_-(q-1-\beta)$, and
$$
r(b)=\#\{+\mbox{ before the $a(b)$-th $-$ of }\mathbf z_\pi\},\qquad s(b)=\#\{+\mbox{ before the $b$-th $-$ of }\mathbf z_\sigma\}.
$$
Since $\mathbf z_\pi=\mathrm{rev}(\mathbf z'_\pi)$ and $\mathbf z_\sigma=\mathbf z'_{\sigma^*}$, we have
$r(b)=p+1-r'_{\varpi^{-1}(b)}$ and $s(b)=s'_b$. The function $r$ is weakly increasing along pairs with $b<b'$ and
$a(b)<a(b')$, and $s$ is weakly increasing in $b$. Set $V_{<s}=\langle v_0,\dots,v_{s-1}\rangle$, and let
$\pr:V_1^+\to V_2^+$ be the projection along $e_0$. With $r=r(b)$ and $s=s(b)$, the $f_b$-isotypic part of $\Phi_y$ is
$U_{r}\otimes w_b^*\oplus w_b\otimes U_r^\perp$ in the first factor and
$V_{<s}\otimes w_b^*\oplus w_b\otimes V_{<s}^\perp$ in the second; an element $x\in\lies_2$ pairs with $(\xi,\eta)$ by
$\tr(\xi x)-\tr(\eta x)$. Directly from the definitions of (K),
\begin{align*}
Z^+_{[b]}&=\{u\in U_r:\pr u\in V_{<s}\}\otimes w_b^*, & R^+_{[b]}&=(U_r\cap V_{<s})\otimes w_b^*,\\
Z^-_{[b]}&=(U_r+V_{<s})^\perp\otimes w_b, & R^-_{[b]}&=(U_r+V_{<s}+\CC e_0)^\perp\otimes w_b,
\end{align*}
and, by Theorem \ref{mult:thm:U}\,(2), $N_{\mathcal C}^*=N^{+,*}\oplus N^{-,*}$ with
$$
N^{+,*}=\{\xi\in\lieu_{y_+}\subseteq\liegl(V_1^+):\pr\circ\xi|_{V_2^+}\in\lien_p\},\qquad N^{-,*}=\lieu_{\mathcal C}^-,
$$
where the former is the space $\Xi_{(y_+,x'_+)}$ of section~\ref{mult:sec:glblock} and the latter has the weights
$f_b-f_{b'}$ for $b<b'$ and $a(b)<a(b')$, and $\lieu_{\mathcal C}^+\subseteq\langle E_{ij}:i\prec j\rangle$.
As $T_{\mathcal C}$-modules $R^\pm_{[b]}\subseteq Z^\pm_{[b]}$, and exactly one of the two inclusions is proper, as $e_0\in U_r+V_{<s}$ if and only
if $Z^+_{[b]}\not\subseteq V_2^+\otimes w_b^*$; so $\dim Z_y-\dim R_y=q$.

For $r,s\geq0$ let $\mathcal P_{r,s}=\{i\geq s:\varsigma^{-1}(i)\geq r\}$, $\mathcal N_{r,s}=\{i<s:\varsigma^{-1}(i)<r\}$,
$\iota_r=1$ if $r\leq k_0$ and $\iota_r=0$ otherwise, and, for $r\leq p+1$ and $s\leq p$, $E_{r,s}=V_1^+/(U_r+V_{<s})$.

\begin{proposition}\label{mult:prop:ggpblocks}\leavevmode
\begin{itemize}
\item[(i)] Let $r\leq p+1$ and $s\leq p$. Then $U_r\cap V_{<s}=\langle v_i:i\in\mathcal N_{r,s}\rangle$; the $T_{\mathcal C}^+$-weights of $E_{r,s}$ are the $e_i$,
$i\in\mathcal P_{r,s}$, together with $0$ if $\iota_r=1$; and
$\dim E_{r,s}=|\mathcal P_{r,s}|+\iota_r=p+1-r-s+|\mathcal N_{r,s}|$.
\item[(ii)] The weights of $Z^-_{[b]}$ are the $f_b-\beta$, $\beta$ running through the weights of $E_{r,s}$; the
weights of $Z^+_{[b]}$ are the $e_i-f_b$, $i\in\mathcal N_{r,s}$, together with $-f_b$ if $r>k_0$ and
$\mathsf S\cap\mathcal P_{r,s}=\emptyset$; here $r=r(b)$, $s=s(b)$.
\item[(iii)] At $y_+^0$, with $\delta_b=r(b)+s(b)-p$: $\dim Z^+_{[b]}=\max(0,\delta_b)$, $\dim R^+_{[b]}=\max(0,\delta_b-1)$,
$\dim Z^-_{[b]}=\max(0,1-\delta_b)$, $\dim R^-_{[b]}=\max(0,-\delta_b)$. At $y_0$, $\delta_b=\delta^0_b$.
\end{itemize}
\end{proposition}

\begin{proof}
(i) If $r\leq k_0$, $U_r$ is spanned by coordinate vectors $v_i$, and $E_{r,s}=\langle e_0,v_i:i\in\mathcal P_{r,s}\rangle$.
If $r>k_0$, then $U_r+V_{<s}=\langle v_i:i\notin\mathcal P_{r,s}\rangle+\CC c_{k_0}$ and
$c_{k_0}\equiv e_0+\sum_{l\in\mathsf S\cap\mathcal P_{r,s}}v_l$, so that $E_{r,s}$ is the quotient of
$\langle e_0,v_i:i\in\mathcal P_{r,s}\rangle$ by a line of weight $0$.
In both cases $U_r\cap V_{<s}$ is as stated, and $\dim E_{r,s}=p+1-\dim(U_r+V_{<s})=p+1-r-s+\dim(U_r\cap V_{<s})$.
(ii) The first assertion follows from (i). An element $u=\alpha c_{k_0}+\sum_k\alpha_kc_k$ of $U_r$ with
$\pr u\in V_{<s}$ and $\alpha\neq0$ exists if and only if $r>k_0$ and every $l\in\mathsf S$ with $l\geq s$ has
$\varsigma^{-1}(l)<r$, i.\,e.\ $\mathsf S\cap\mathcal P_{r,s}=\emptyset$; then $c_{k_0}-\sum_{l\in\mathsf S,\,l\geq s}v_l$ is such an
element, of weight $0$. (iii) At $y_+^0$, $\varsigma^{-1}(i)=p-i$, $\mathsf S=\{0,\dots,p-1\}$, $k_0=0$, so that
$\mathcal P_{r,s}=[s,p-r]\cap\{0,\dots,p-1\}$, $\mathcal N_{r,s}=\,]p-r,s[$; insert into (i), (ii) and the inclusions $R^\pm\subseteq Z^\pm$.
At $y_0$, $\varpi=\mathrm{id}$, so that $r(b)=p+1-r'_b$ and $\delta_b=\delta^0_b$.
\end{proof}

\subsubsection{\texorpdfstring{Condition \textup{(LP$'$)}}{Condition (LP')}}\label{mult:sec:ggplp}

Let $I_\pm$ and $\varphi\in X_*(T_{\mathcal C}^+)$ be as in section~\ref{mult:sec:glblock}, for $n=p$; their properties are
recorded in Lemma \ref{mult:lem:ggpphi}.

For $r,s\geq0$ put, with $\max\emptyset=-\infty$, $\min\emptyset=+\infty$,
$$
\begin{aligned}
\mathrm{lb}(r,s)&=\max\big(\varphi(\mathcal P_{r,s})\cup\{0\mbox{ if }\iota_r=1\}\big),\\
\mathrm{ub}(r,s)&=\min\big(\varphi(\mathcal N_{r,s})\cup\{0\mbox{ if }r>k_0,\ \mathsf S\cap\mathcal P_{r,s}=\emptyset\}\big).
\end{aligned}
$$

\begin{theorem}\label{mult:thm:ggplp}
At every non-open orbit, for every pair of words $(\mathbf z'_\pi,\mathbf z'_\sigma)$: $\varphi>0$ on the weights of
$\lieu_{\mathcal C}^+$ and of $N^{+,*}$; $\mathrm{lb}(r,s)<\mathrm{ub}(r,s)$ for all $r,s$; and $\mathrm{lb}$, $\mathrm{ub}$ are weakly
decreasing in $r$ and in $s$. Consequently, with $m_0=2q+2$, $c_0=2^{p+2}+2$,
$\mathrm{lb}'=\max(\mathrm{lb},-c_0)$, $\mathrm{ub}'=\min(\mathrm{ub},c_0)$, the cocharacter $\varphi_{\rm st}=(m_0\varphi,\zeta)$ of
$T_{\mathcal C}$, $\zeta_b=\lfloor m_0(\mathrm{lb}'+\mathrm{ub}')/2\rfloor-b$ at $(r,s)=(r(b),s(b))$, satisfies \textup{(a)--(d)} of
Definition \ref{mult:def:lp}, with strict inequalities.
\end{theorem}

\begin{proof}
On $\lieu_{\mathcal C}^+$ and on $N^{+,*}=\Xi_{(y_+,x'_+)}$ this is Theorem \ref{mult:thm:glblock}\,(v), for $n=p$, if $y_+\neq y_+^0$. If $y_+=y_+^0$, in particular if $p=0$, both spaces are $0$, by Corollary \ref{mult:cor:ggporbits} and Theorem \ref{mult:thm:glblock}\,(iv).

{\em Separation.} For $i\in\mathcal N_{r,s}$, $j\in\mathcal P_{r,s}$ we have $i<s\leq j$ and
$\varsigma^{-1}(i)<r\leq\varsigma^{-1}(j)$, so that $i\prec j$ and $\varphi_i>\varphi_j$. If $\iota_r=1$, then
$\mathcal N_{r,s}\subseteq I_+$, as $\varsigma^{-1}(i)<r\leq k_0$ and $\mathsf S\subseteq J$, so that $\varphi>0$ on $\mathcal N_{r,s}$. If the
$0$ in $\mathrm{ub}$ is present, then $\mathsf S\cap\mathcal P_{r,s}=\emptyset$ and $\varsigma^{-1}(j)\geq r>k_0$ for $j\in\mathcal P_{r,s}$, so
that $\mathcal P_{r,s}\subseteq I_-$ by Lemma \ref{mult:lem:ggpphi}\,(iii), and $\varphi<0$ on $\mathcal P_{r,s}$. The two zeros exclude each other. So
$\mathrm{lb}<\mathrm{ub}$.

{\em Monotonicity.} For $r\leq r'$, $s\leq s'$: $\mathcal P_{r',s'}\subseteq\mathcal P_{r,s}$, $\mathcal N_{r,s}\subseteq\mathcal N_{r',s'}$,
$\iota_{r'}\leq\iota_r$, and the condition for the $0$ in $\mathrm{ub}$ passes from $(r,s)$ to $(r',s')$.

{\em The cocharacter.} As $|\varphi|\leq2^{p-1}<c_0$, $\mathrm{lb}'=\mathrm{lb}$ and $\mathrm{ub}'=\mathrm{ub}$ where these
are finite, and $\mathrm{lb}'<\mathrm{ub}'$ in all cases, the values being integers. For $0\leq b\leq q-1$,
$$
m_0\mathrm{lb}'+1\;\leq\;m_0\mathrm{lb}'+\tfrac{m_0}2-1-(q-1)\;\leq\;\zeta_b\;\leq\;m_0\mathrm{ub}'-\tfrac{m_0}2\;<\;m_0\mathrm{ub}'.
$$
By Proposition \ref{mult:prop:ggpblocks}\,(ii), the weights of $Z_y$ pair with $\varphi_{\rm st}$ to
$\zeta_b-m_0\langle\varphi,\beta\rangle$ for $\beta$ a weight of $E_{r,s}$, to $m_0\varphi_i-\zeta_b$ for
$i\in\mathcal N_{r,s}$, or to $-\zeta_b$ for the extra weight. All of these are positive, which gives (b), and (c)
follows from $R_y\subseteq Z_y$. For $b<b'$ with $a(b)<a(b')$, we have $r(b)\leq r(b')$ and $s(b)\leq s(b')$; since
$\mathrm{lb}'$ and $\mathrm{ub}'$ are weakly decreasing in $r$ and $s$ and $-b$ is strictly decreasing, it follows that
$\zeta_b>\zeta_{b'}$. This gives (a) on $N^{-,*}$ and (d) on $\lieu_{\mathcal C}^-=N^{-,*}$, while (a) on $N^{+,*}$ and
(d) on $\lieu_{\mathcal C}^+$ were shown above.
\end{proof}

At the orbits with $y_+=y_+^0$, where $T_{\mathcal C}^+=1$ and $\varphi=0$, the theorem applies as stated. The
cocharacter $\varphi_{\rm st}$ does not satisfy (M) in general; we use
(M$^+$) instead.

\subsubsection{\texorpdfstring{Multiplicity one under $+$-interlacing}{Multiplicity one under +-interlacing}}\label{mult:sec:ggpD}

In this subsection $\pi$ and $\sigma$ are discrete series representations of $\U(p+1,q)$ and $\U(p,q)$ whose
Harish-Chandra order $\mathfrak O$ is a GGP order with $+$-interlacing, and
\begin{equation}
d_0\;=\;\sum_{b=0}^{q-1}\big(|\gamma^-_{\pi,b}-\gamma^-_{\sigma^*,b}|-\tfrac12\big).
\label{mult:eq:ggpdzero}
\end{equation}
We show that the open orbit term is concentrated in degree $d_0$, and that (M$^+$) holds at every non-open orbit
(Proposition \ref{mult:prop:ggpinput} below).

Let $\mathsf A_t,\mathsf B_t,\mathsf C_t,\mathsf D_t$ be the numbers of marks $\mathrm v^+$,
$\mathrm w^+$, $\mathrm v^-$, $\mathrm w^-$ among the first $t$ entries of $\mathfrak O$.

\begin{lemma}\label{mult:lem:ggpcomb}
Under the hypotheses of section~\ref{mult:sec:ggpD}, $\mathsf C_t-\mathsf D_t=(\mathsf A_t-\mathsf B_t)-(t\bmod2)\in\{-1,0,1\}$ for every $t$. The
minus marks come in adjacent pairs $\{\mathrm v^-_b,\mathrm w^-_b\}$; a pair following a mark $\mathrm v^+$
\textup{(}$\mathsf A=\mathsf B+1$\textup{)} is $(\mathrm v^-_b\mathrm w^-_b)$ and has $\delta^0_b=0$, and a pair following a mark $\mathrm w^+$
or at the beginning \textup{(}$\mathsf A=\mathsf B$\textup{)} is $(\mathrm w^-_b\mathrm v^-_b)$ and has $\delta^0_b=1$. For $b_1<b_2$,
$\min(\gamma^-_{\pi,b_1},\gamma^-_{\sigma^*,b_1})>\max(\gamma^-_{\pi,b_2},\gamma^-_{\sigma^*,b_2})$, and
$|\gamma^-_{\pi,b}-\gamma^-_{\sigma^*,b}|\geq\frac12$.
\end{lemma}

\begin{proof}
The GGP condition gives $\mathsf A_t+\mathsf D_t=\lceil t/2\rceil$ and $\mathsf B_t+\mathsf C_t=\lfloor t/2\rfloor$, and $+$-interlacing gives
$\mathsf A_t-\mathsf B_t\in\{0,1\}$; the first assertion follows. So the minus marks alternate between $\mathrm v^-$ and $\mathrm w^-$
in pairs of equal index. If $\mathrm v^-_b$ comes first, at position $t$, then $\mathsf C_t-\mathsf D_t=1$ forces $\mathsf A_t-\mathsf B_t=1$ and $t$
even; the entry at $t+1$ is odd, and is not $\mathrm v^+$, as $\mathsf A-\mathsf B$ would become $2$, so it is $\mathrm w^-_b$. If
$\mathrm w^-_b$ comes first, then $\mathsf A_t=\mathsf B_t$ and $t$ is odd; the entry at $t+1$ is even, and not $\mathrm w^+$, so it is
$\mathrm v^-_b$. The value of $\mathsf A-\mathsf B$ at the beginning of the pair is $r'_b-s'_b$, whence $\delta^0_b$. The last
assertions follow, as the pairs are adjacent and entries of different blocks differ by at least $\frac12$.
\end{proof}

{\em The open orbit.} By Proposition \ref{mult:prop:ggpblocks}\,(iii) and Lemma \ref{mult:lem:ggpcomb}, $R_{y_0}=0$ and
$Z_{y_0}$ has the weights $-f_b$ for $\delta^0_b=1$ and $f_b$ for $\delta^0_b=0$. Along $\mathbf z'$, the Blattner parameter is $\mu'=\gamma+\rho-2\rho_c$; for the minus coordinates this gives
$$
\mu'^-_{\pi,b}=\gamma^-_{\pi,b}+\tfrac{p+1}2-r'_b-\tfrac{q-1}2+b,\qquad
\mu'^-_{\sigma^*,b}=\gamma^-_{\sigma^*,b}+\tfrac p2-s'_b-\tfrac{q-1}2+b,
$$
since the entry of $\rho$ is $\frac n2-r'_b-b$ at $\mathrm v^-_b$ and $\frac{n-1}2-s'_b-b$ at $\mathrm w^-_b$, while
that of $2\rho_c$ is $q-1-2b$. By the definition of $\Ll_\nu$ in section~\ref{mult:sec:hodge}, the fibre at the base
point has weight $-\nu$, and $\mu'=-w_{0,K}\mu_K$ by section~\ref{mult:sec:geometricrealization}. Transporting to the
bases $(c_k)$ and $(d_a)$ and using $\mu'_{\sigma^*}=-w_{0,K}\mu'_\sigma$, we find that the $T_q$-weight of $\Ll_{y_0}$
is $\sum_bW_bf_b$ with
$$
W_b=\mu'^-_{\pi,b}-\mu'^-_{\sigma^*,b}=(\gamma^-_{\pi,b}-\gamma^-_{\sigma^*,b})+\delta^0_b-\tfrac12,
$$
which is $\leq0$ if $\delta^0_b=1$ and $\geq0$ if $\delta^0_b=0$ by Lemma \ref{mult:lem:ggpcomb}. A monomial
$\prod_bz_b^{m_b}$ of $S(Z_{y_0}^*)$ times a generator of $\Ll_{y_0}$ has weight $\sum_b(W_b\pm m_b)f_b$, with the sign
$+$ when $\delta^0_b=1$. So there is exactly one $T_q$-invariant, given by $m_b=|W_b|$, of degree $\sum_b|W_b|=d_0$.
Since $S_0$ is reductive, Proposition \ref{mult:prop:openorbitterm} gives
$(S^{d-i}Z_{y_0}^*\otimes\Lambda^iR_{y_0}\otimes\Ll_{y_0})^{S_0}=\delta_{i0}\delta_{d,d_0}\CC$.

{\em Reduction.} By Lemma \ref{mult:lem:mplus} and the paragraph following it, (Sl$_{\mathcal C}$) and (LV$_{\mathcal C}$)
at a non-open orbit $\mathcal C$ follow from (a)--(d) and (M$^+$), i.\,e.\ $\langle\varphi,\nu_{\mathcal C}\rangle\leq-1$, with
$$
\nu_{\mathcal C}=\mathrm{wt}\,\Ll'_y-\textstyle\sum\mathrm{wt}(N_{\mathcal C}^*)-\sum\mathrm{wt}(Z_y),
$$
the sums with multiplicity. Given $\varphi_{\rm st}$ of Theorem \ref{mult:thm:ggplp}, it suffices to find $\varrho\in X_*(T_{\mathcal C})$
with $\langle\varrho,\beta\rangle\geq0$ for the weights $\beta$ of $N_{\mathcal C}^*$, $Z_y$, $R_y$ and $\lieu_{\mathcal C}$ (the {\em closed cone}) and
$\langle\varrho,\nu_{\mathcal C}\rangle\leq-1$: then $\varphi_{\rm st}+k\varrho$ satisfies (a)--(d) and (M$^+$) for
$k\geq\max(0,\langle\varphi_{\rm st},\nu_{\mathcal C}\rangle+1)$. The non-open orbits are of two kinds: those with $y_+\neq y_+^0$ (the
{\em first kind}, $w_-$ arbitrary), and those with $y_+=y_+^0$ and $w_-\neq w_0$ (the {\em second kind}). We write
$\varrho=(\varrho^+,\varrho^-)$, and $\varrho_b=\langle\varrho,f_b\rangle$.

\begin{lemma}\label{mult:lem:ggpweight}
Let $g_k=\langle\varphi,\mathrm{wt}\,c_k\rangle$, i.\,e.\ $g_k=\varphi_{\varsigma(k)}$ and $g_{k_0}=0$, and write $\lambda'^\pm_{\pi,j}$,
$\lambda'^\pm_{\sigma^*,j}$ for the entries of $\lambda'$ in the blocks, in the order of $\mathfrak O$. For $\varrho=(\varphi,\varrho^-)$,
$$
\langle\varrho,\mathrm{wt}\,\Ll'_y\rangle=\sum_{k=0}^p\lambda'^+_{\pi,p-k}g_k+\sum_\beta\lambda'^-_{\pi,\beta}\varrho_{\varpi(\beta)}
-\sum_i\lambda'^+_{\sigma^*,i}\varphi_i-\sum_b\lambda'^-_{\sigma^*,b}\varrho_b.
$$
\end{lemma}

\begin{proof}
By \eqref{mult:eq:canonicalbundles}, we have $\Ll_{\mu_K}=\Ll_\lambda\otimes\det N$, so
$\Ll'=\Ll_{\lambda_\pi}\boxtimes\Ll_{\lambda_\sigma}$. By the definition of $\Ll_\lambda$ in
section~\ref{mult:sec:hodge} and the relation $\lambda'=-w_{0,K}\lambda$ of
section~\ref{mult:sec:geometricrealization}, the fibre at the point of the flags $(c_k)$ and $(d_a)$ has weight
$w_{0,K}\lambda'_\pi$ in the coordinates adapted to these flags; the same holds for $\sigma$, with
$\lambda'_{\sigma^*}=-w_{0,K}\lambda'_\sigma$. Since $w_{0,K}$ reverses each block, coordinate $k$ of the first block
of $\U(p+1,q)$ carries $\lambda'^+_{\pi,p-k}$ and coordinate $a$ of the second carries $\lambda'^-_{\pi,q-1-a}$.
Replacing the coordinates by $\mathrm{wt}\,c_k$ and $\mathrm{wt}\,d_a$ and using $d_a=w_{w_-(a)}$ and
$\varpi(\beta)=w_-(q-1-\beta)$ gives the first two sums, while the standard flags at $x'$ give the last two.
\end{proof}

Along $\mathfrak O$ the entries of $\lambda'$ are $\lambda'_z=\gamma_z-\frac n2+\#\{\mathrm v\mbox{ before }z\}$ for a mark
$\mathrm v^\pm$ and $\lambda'_z=\gamma_z-\frac{n-1}2+\#\{\mathrm w\mbox{ before }z\}$ for a mark $\mathrm w^\pm$. Let
$\tilde\lambda'$ be $\lambda'$ with $1$ subtracted at the first entry of each minus pair.

\begin{lemma}\label{mult:lem:ggpmonotone}
Under the hypotheses of section~\ref{mult:sec:ggpD}, $\tilde\lambda'$ is integral and weakly decreasing along $\mathfrak O$.
\end{lemma}

\begin{proof}
Integrality holds as $\gamma_\pi\in(\ZZ+\frac n2)^{n+1}$, $\gamma_{\sigma^*}\in(\ZZ+\frac{n-1}2)^n$. Let $z$, $z'$ be consecutive in
$\mathfrak O$, $\Delta\gamma=\gamma_z-\gamma_{z'}$, and $D_z=\#\{\mathrm v\mbox{ before }z\}-\#\{\mathrm w\mbox{ before }z\}$. Then
$\lambda'_z-\lambda'_{z'}$ is $\Delta\gamma-1$ for $z$, $z'$ of the same group ($\mathrm v$ or $\mathrm w$),
$\Delta\gamma-\frac12+D_z$ for $z$ a $\mathrm v$ and $z'$ a $\mathrm w$, and $\Delta\gamma+\frac12-D_z$ for $z$ a $\mathrm w$
and $z'$ a $\mathrm v$. By Lemma \ref{mult:lem:ggpcomb}, $D_z=(\mathsf A-\mathsf B)+(\mathsf C-\mathsf D)$ is $0$ before a $\mathrm v^+$, $1$ before a
$\mathrm w^+$, $1$ before a $\mathrm v^-$ opening a pair, $0$ before a $\mathrm w^-$ opening a pair, $2$ before the
second entry of a pair $(\mathrm v^-\mathrm w^-)$, and $-1$ before the second entry of a pair $(\mathrm w^-\mathrm v^-)$. With
the shift, the ten transitions which occur give
$$
\begin{array}{llll}
\mathrm v^+\to\mathrm w^+:&\Delta\gamma-\frac12, & \mathrm w^+\to\mathrm v^+:&\Delta\gamma-\frac12,\\
\mathrm v^+\to\mathrm v^-:&\Delta\gamma, & \mathrm w^+\to\mathrm w^-:&\Delta\gamma,\\
\mathrm v^-\to\mathrm w^-\ \mbox{(in a pair)}:&\Delta\gamma-\frac12, & \mathrm w^-\to\mathrm v^-\ \mbox{(in a pair)}:&\Delta\gamma-\frac12,\\
\mathrm w^-\to\mathrm v^-\ \mbox{(next pair)}:&\Delta\gamma-\frac12, & \mathrm v^-\to\mathrm w^-\ \mbox{(next pair)}:&\Delta\gamma-\frac12,\\
\mathrm w^-\to\mathrm w^+:&\Delta\gamma-1, & \mathrm v^-\to\mathrm v^+:&\Delta\gamma-1.
\end{array}
$$
For instance, for $\mathrm v^-\to\mathrm w^-$ in a pair, $D_z=1$ and $z$ is shifted, so that the difference is
$\Delta\gamma-\frac12+1-1$; for $\mathrm w^-\to\mathrm v^-$ from a pair $(\mathrm v^-\mathrm w^-)$ to the next, $D_z=2$ and $z'$
is shifted, giving $\Delta\gamma+\frac12-2+1$. All values are $\geq0$, as $\Delta\gamma\geq1$ within a group and
$\Delta\gamma\geq\frac12$ across groups. No other transition occurs: a pair after $\mathrm v^+$ is $(\mathrm v^-\mathrm w^-)$, a pair after $\mathrm w^+$ is
$(\mathrm w^-\mathrm v^-)$, and consecutive pairs have the same type because $\mathsf A-\mathsf B$ does not change
between them. The transitions $\mathrm v^+\to\mathrm v^+$, $\mathrm w^+\to\mathrm w^+$, $\mathrm w^-\to\mathrm v^+$ after
$(\mathrm v^-\mathrm w^-)$, and $\mathrm v^-\to\mathrm w^+$ after $(\mathrm w^-\mathrm v^-)$ would violate
$\mathsf A-\mathsf B\in\{0,1\}$.
\end{proof}

In particular the $+$ entries of $\lambda'_\pi$ and $\lambda'_{\sigma^*}$ interlace,
$\lambda'^+_{\pi,0}\geq\lambda'^+_{\sigma^*,0}\geq\lambda'^+_{\pi,1}\geq\cdots$, which is the branching condition for
$\GL_{p+1}\supseteq\GL_p$ on the first factor of $\Ll'$.

By Lemma \ref{mult:lem:ggpmonotone}, we may write $\tilde\lambda'=c\cdot{\bf1}+\sum_{t=1}^{2n}\alpha_t{\bf1}_{[1,t]}$
along $\mathfrak O$ with $\alpha_t\geq0$. In the formula of Lemma \ref{mult:lem:ggpweight} with $\tilde\lambda'$ in
place of $\lambda'$, the constant term pairs to $0$ because $\sum_kg_k=\sum_i\varphi_i$ and the $\varrho^-$-terms
cancel. Let $\mathsf A,\mathsf B,\mathsf C,\mathsf D$ be the counts at $t$, and set $r^*=p+1-\mathsf A$ and
$s^*=\mathsf B$. Then the coefficient of $\alpha_t$ is $\Sigma^+_t+\Sigma^-_t$, where
$$
\Sigma^+_t=\sum_{k\geq r^*}g_k-\sum_{i<s^*}\varphi_i
=\sum_{\mathcal P_{r^*,s^*}}\varphi-\sum_{\mathcal N_{r^*,s^*}}\varphi,\qquad
\Sigma^-_t=\sum_{\beta<\mathsf C}\varrho_{\varpi(\beta)}-\sum_{b<\mathsf D}\varrho_b,
$$
and the second expression for $\Sigma^+_t$ follows from
$\mathrm{wt}\det(V_1^+/U_r)-\mathrm{wt}\det V_{<s}=\mathrm{wt}\det E_{r,s}-\mathrm{wt}\det(U_r\cap V_{<s})$ and
Proposition \ref{mult:prop:ggpblocks}\,(i).

{\em Orbits of the first kind.} Let $\varrho=(\varphi,\varrho^-)$ with
$$
\varrho_b=\varrho(r(b),s(b)),\qquad\varrho(r,s)=\max\big(\mathrm{lb}(r,s),\min(0,\mathrm{ub}(r,s))\big),
$$
which is finite, and lies in $[\mathrm{lb},\mathrm{ub}]\cap\ZZ$ by Theorem \ref{mult:thm:ggplp}. Since the clamp is monotone, $\varrho(r,s)$ is weakly decreasing in $r$ and in $s$. The cocharacter $\varrho$ lies in
the closed cone: it pairs non-negatively with the weights of $\lieu_{\mathcal C}^+$ and $N^{+,*}$ by Theorem
\ref{mult:thm:ggplp}, with those of $Z_y$ by Proposition \ref{mult:prop:ggpblocks}\,(ii) since
$\mathrm{lb}\leq\varrho\leq\mathrm{ub}$, with those of $R_y$ since $R_y\subseteq Z_y$, and with those of
$N^{-,*}=\lieu_{\mathcal C}^-$ by the monotonicity of $r$ and $s$.

\begin{lemma}\label{mult:lem:ggpcancel}
At an orbit of the first kind, $\langle\varrho,\sum\mathrm{wt}(Z_y)\rangle\geq\sum_b|\varrho_b|$.
\end{lemma}

\begin{proof}
All terms are $\geq0$. If $\varrho_b>0$, then $\varrho_b=\mathrm{lb}=\varphi_{j^*}$ with $j^*\in\mathcal P_{r,s}\cap I_+$, and
$E_{r,s}$ has the weight $0$: if $\iota_r=1$ by Proposition \ref{mult:prop:ggpblocks}\,(i); if $\iota_r=0$, then
$\varsigma^{-1}(j^*)\geq r>k_0$, and Lemma \ref{mult:lem:ggpphi}\,(iii) gives $l\in\mathsf S\cap\mathcal P_{r,s}$, with $e_l=0$. So $f_b$ is a
weight of $Z^-_{[b]}$, contributing $\varrho_b$. If $\varrho_b<0$, then $\varrho_b=\mathrm{ub}=\varphi_{i^*}$ with
$i^*\in\mathcal N_{r,s}\cap I_-$; by Lemma \ref{mult:lem:ggpphi}\,(iv), $r>\varsigma^{-1}(i^*)>k_0$, and $\mathsf S\cap\mathcal P_{r,s}=\emptyset$, as an
$l$ in it would satisfy $i^*\prec l$. So $-f_b$ is a weight of $Z^+_{[b]}$, contributing $-\varrho_b$.
\end{proof}

\begin{lemma}\label{mult:lem:ggpsigmaplus}
Let $s\leq p$ and $\varrho^*=\varrho(r,s)$. If $r+s=p$, then $\Sigma^+(r,s):=\sum_{\mathcal P_{r,s}}\varphi-\sum_{\mathcal N_{r,s}}\varphi\leq-\max(0,\varrho^*)$;
if $r+s=p+1$, then $\Sigma^+(r,s)\leq\min(0,\varrho^*)$.
\end{lemma}

\begin{proof}
Every pair $j\in\mathcal P_{r,s}$, $i\in\mathcal N_{r,s}$ has $\varphi_j-\varphi_i\leq-1$, and by Proposition
\ref{mult:prop:ggpblocks}\,(i), $|\mathcal P_{r,s}|+\iota_r$ is $|\mathcal N_{r,s}|+1$ if $r+s=p$ and $|\mathcal N_{r,s}|$ if $r+s=p+1$.

{\em $r+s=p+1$, $\iota_r=0$.} Pair $\mathcal P_{r,s}$ with $\mathcal N_{r,s}$ bijectively; so $\Sigma^+\leq0$. If $\varrho^*<0$, then
$\varrho^*=\varphi_{i^*}$ with $i^*\in\mathcal N_{r,s}\cap I_-$. Its partner $j$ satisfies $i^*\prec j$; it is not in $\mathsf S$, by Lemma
\ref{mult:lem:ggpphi}\,(iv), and not in $I_+$, by downward closure; so $j\in I_-$, and $\varphi_j\leq2\varphi_{i^*}$ by (ii),
so that the pair contributes at most $\varphi_{i^*}=\varrho^*$.

{\em $r+s=p+1$, $\iota_r=1$.} Then $\mathcal N_{r,s}\subseteq I_+$ and $\varrho^*\geq0$; pairing leaves one $i_0\in\mathcal N_{r,s}$ with
$\varphi_{i_0}>0$, so that $\Sigma^+<0$.

{\em $r+s=p$, $\iota_r=1$.} Then $|\mathcal P_{r,s}|=|\mathcal N_{r,s}|$ and $\Sigma^+\leq0$. If $\varrho^*>0$, then
$\varrho^*=\varphi_{j^*}$ with $j^*\in\mathcal P_{r,s}\cap I_+$; its partner $i\prec j^*$ lies in $\mathcal N_{r,s}\subseteq I_+$, so that
$\varphi_i\geq2\varphi_{j^*}$ and the pair contributes at most $-\varrho^*$.

{\em $r+s=p$, $\iota_r=0$.} Then $|\mathcal P_{r,s}|=|\mathcal N_{r,s}|+1$. If $\varrho^*\leq0$, then $\mathrm{lb}\leq0$, so that
$\varphi\leq0$ on $\mathcal P_{r,s}$; leave out one element and pair the others, so that $\Sigma^+\leq0$. If $\varrho^*>0$, then
$\varrho^*=\max\varphi(\mathcal P_{r,s})=\varphi_{j^*}$, $j^*\in I_+$, and as $\varsigma^{-1}(j^*)\geq r>k_0$, (iii) gives $l\in\mathsf S$ with
$j^*\prec l$, so that $l\in\mathcal P_{r,s}$. Leave out $l$, for which $\varphi_l=0$, and pair the others. The partner $i$ of
$j^*$ is not in $\mathsf S$, as $i\in\mathsf S$, $i\prec j^*\notin\mathsf S$ would put $j^*$ in $I_-$ (proof of Lemma \ref{mult:lem:ggpphi}\,(i)),
so that $i\in I_+$ by downward closure, and the pair contributes at most $-\varrho^*$.
\end{proof}

\begin{lemma}\label{mult:lem:ggpexchange}
Let $\mathsf X=\varpi(\{0,\dots,\mathsf C-1\})$, $\mathsf Y=\{0,\dots,\mathsf D-1\}$, $r^*=p+1-\mathsf A$, $s^*=\mathsf B$. Every $b\in \mathsf X\smallsetminus\mathsf Y$ has
$r(b)\geq r^*$ and $s(b)\geq s^*$, hence $\varrho_b\leq\varrho(r^*,s^*)$; every $b\in \mathsf Y\smallsetminus\mathsf X$ has $r(b)\leq r^*$ and
$s(b)\leq s^*$, hence $\varrho_b\geq\varrho(r^*,s^*)$. Consequently $\Sigma^-_t\leq(\mathsf C-\mathsf D)\,\varrho(r^*,s^*)$.
\end{lemma}

\begin{proof}
For $b=\varpi(\beta)$, $\beta<\mathsf C$, the mark $\mathrm v^-_\beta$ lies in the prefix, so that $r'_\beta\leq \mathsf A$ and
$r(b)=p+1-r'_\beta\geq r^*$; for $b\geq \mathsf D$ the mark $\mathrm w^-_b$ lies outside it, so that $s(b)=s'_b\geq \mathsf B$. The second
case is symmetric. As $\Sigma^-_t=\sum_{\mathsf X\smallsetminus\mathsf Y}\varrho_b-\sum_{\mathsf Y\smallsetminus\mathsf X}\varrho_b$ and $|\mathsf X|-|\mathsf Y|=\mathsf C-\mathsf D$, the last
assertion follows.
\end{proof}

\begin{lemma}\label{mult:lem:ggpbracket}
At an orbit of the first kind, $\Sigma^+_t+\Sigma^-_t\leq0$ for every $t$.
\end{lemma}

\begin{proof}
By Lemma \ref{mult:lem:ggpcomb}, $(\mathsf C-\mathsf D,\mathsf A-\mathsf B)\in\{(0,0),(0,1),(1,1),(-1,0)\}$, and $r^*+s^*=p+1-(\mathsf A-\mathsf B)$. Let
$\varrho^*=\varrho(r^*,s^*)$. If $\mathsf C=\mathsf D$, then $\Sigma^-\leq0$ by Lemma \ref{mult:lem:ggpexchange} and $\Sigma^+\leq0$ by Lemma
\ref{mult:lem:ggpsigmaplus}. If $\mathsf C=\mathsf D+1$, then $\mathsf A=\mathsf B+1$, $r^*+s^*=p$, $\Sigma^-\leq\varrho^*\leq\max(0,\varrho^*)$ and
$\Sigma^+\leq-\max(0,\varrho^*)$. If $\mathsf C=\mathsf D-1$, then $\mathsf A=\mathsf B$, $r^*+s^*=p+1$, $\Sigma^-\leq-\varrho^*$ and
$\Sigma^+\leq\min(0,\varrho^*)\leq\varrho^*$.
\end{proof}

{\em Conclusion for the first kind.} Writing $\tilde\Ll'$ for the expression from Lemma \ref{mult:lem:ggpweight} with
$\tilde\lambda'$ in place of $\lambda'$, we have
$\langle\varrho,\mathrm{wt}\,\Ll'_y\rangle=\langle\varrho,\mathrm{wt}\,\tilde\Ll'_y\rangle
+\sum_{\delta^0_\beta=0}\varrho_{\varpi(\beta)}-\sum_{\delta^0_b=1}\varrho_b$, since the first entry of a pair is
$\mathrm v^-_\beta$ if $\delta^0_\beta=0$ and $\mathrm w^-_b$ if $\delta^0_b=1$. The sets
$\varpi(\{\beta:\delta^0_\beta=0\})$ and $\{b:\delta^0_b=1\}$ may overlap, but each $b$ occurs at most once with each
sign and the terms of the overlap cancel, so the last two sums are at most $\sum_b|\varrho_b|$. Hence, by Lemmas
\ref{mult:lem:ggpbracket} and \ref{mult:lem:ggpcancel},
$$
\begin{aligned}
\langle\varrho,\nu_{\mathcal C}\rangle\;\leq\;&\textstyle\sum_t\alpha_t(\Sigma^+_t+\Sigma^-_t)
+\sum_b|\varrho_b|-\langle\varrho,\sum\mathrm{wt}(Z_y)\rangle\\
&\textstyle-\langle\varrho^-,\sum\mathrm{wt}(N^{-,*})\rangle-\langle\varphi,\sum\mathrm{wt}(N^{+,*})\rangle\;\leq\;-1,
\end{aligned}
$$
since $\varrho\geq0$ on $N^{-,*}$, $\varphi\geq1$ on the weights of $N^{+,*}$ by Theorem \ref{mult:thm:ggplp}, and
$N^{+,*}\neq0$ because the orbit of $y_+$ is not open.

The proof uses the base $2$ only through the doubling property, Lemma \ref{mult:lem:ggpphi}\,(ii).

{\em Orbits of the second kind.} Here $T_{\mathcal C}^+=1$, $N^{+,*}=0$ and $T_{\mathcal C}=T_q$. By Proposition \ref{mult:prop:ggpblocks}\,(iii),
$\delta_b=r(b)+s(b)-p=1-r'_{\varpi^{-1}(b)}+s'_b$, and $(\sum\mathrm{wt}\,Z_y)_b$ is $1-\delta_b$ for $\delta_b\leq0$ and $-\delta_b$
for $\delta_b\geq1$. The weights of $N^{-,*}$ give
$(\sum\mathrm{wt}\,N^{-,*})_b=\#\{b'>b:\varpi^{-1}(b')<\varpi^{-1}(b)\}-\#\{b'<b:\varpi^{-1}(b')>\varpi^{-1}(b)\}=\varpi^{-1}(b)-b$, as
$a(b)<a(b')$ if and only if $\varpi^{-1}(b)>\varpi^{-1}(b')$. By Lemma \ref{mult:lem:ggpweight} and the formulas for $\lambda'$
along $\mathfrak O$, with $\Delta\gamma_b=\gamma^-_{\pi,\varpi^{-1}(b)}-\gamma^-_{\sigma^*,b}$,
$$
(\nu_{\mathcal C})_b=\Delta\gamma_b-\tfrac12+r'_{\varpi^{-1}(b)}-s'_b-(\textstyle\sum\mathrm{wt}\,Z_y)_b
=\begin{cases}\Delta\gamma_b-\frac12,&\delta_b\leq0,\\ \Delta\gamma_b+\frac12,&\delta_b\geq1.\end{cases}
$$
By Lemma \ref{mult:lem:ggpcomb}, $\Delta\gamma_b\leq-\frac12$ if $\varpi^{-1}(b)>b$ and $\Delta\gamma_b\geq\frac12$ if
$\varpi^{-1}(b)<b$.

\begin{lemma}\label{mult:lem:ggpkindb}
At an orbit of the second kind there is $\varrho$ in the closed cone with $\langle\varrho,\nu_{\mathcal C}\rangle\leq-1$.
\end{lemma}

\begin{proof}
Suppose there is $b_0$ with $\varpi^{-1}(b_0)>b_0$ and $\delta_{b_0}\leq0$, and let
$\Upsilon_+=\{b\leq b_0:\varpi^{-1}(b)\geq\varpi^{-1}(b_0)\}$, $\varrho={\bf1}_{\Upsilon_+}$. For $b\in \Upsilon_+$, $r'_{\varpi^{-1}(b)}\geq r'_{\varpi^{-1}(b_0)}$ and
$s'_b\leq s'_{b_0}$, so that $\delta_b\leq\delta_{b_0}\leq0$, and $\varpi^{-1}(b)\geq\varpi^{-1}(b_0)>b_0\geq b$, so that
$(\nu_{\mathcal C})_b\leq-1$. The weights $f_b-f_{b'}$ of $N^{-,*}$, $b<b'$, $\varpi^{-1}(b)>\varpi^{-1}(b')$, pair to $\geq0$, as $b'\in \Upsilon_+$
implies $b\in \Upsilon_+$; the weights $\pm f_b$ of $Z_y$ pair to $\geq0$, as $\varrho\geq0$ and $\delta_b\leq0$ on $\Upsilon_+$, so that $-f_b$
does not occur there; $R_y\subseteq Z_y$, and $\lieu_{\mathcal C}=N^{-,*}$. So $\varrho$ lies in the closed cone, and
$\langle\varrho,\nu_{\mathcal C}\rangle\leq-|\Upsilon_+|\leq-1$. Symmetrically, if there is $b_0$ with $\varpi^{-1}(b_0)<b_0$ and $\delta_{b_0}\geq1$,
then $\varrho=-{\bf1}_{\Upsilon_-}$, $\Upsilon_-=\{b\geq b_0:\varpi^{-1}(b)\leq\varpi^{-1}(b_0)\}$, lies in the closed cone, $(\nu_{\mathcal C})_b\geq1$ on $\Upsilon_-$, and
$\langle\varrho,\nu_{\mathcal C}\rangle\leq-|\Upsilon_-|\leq-1$.

Otherwise $\delta_b\geq1$ whenever $\varpi^{-1}(b)>b$, and $\delta_b\leq0$ whenever $\varpi^{-1}(b)<b$. By Lemma \ref{mult:lem:ggpcomb},
$r'_b\in\{s'_b,s'_b+1\}$. If $\varpi^{-1}(b)>b$, then $r'_b\leq r'_{\varpi^{-1}(b)}\leq s'_b\leq r'_b$; if $\varpi^{-1}(b)<b$, then
$s'_b+1\leq r'_{\varpi^{-1}(b)}\leq r'_b\leq s'_b+1$. So $r'_{\varpi^{-1}(b)}=r'_b$ for every $b$ not fixed by $\varpi$, with
$r'_b=s'_b$ if $\varpi^{-1}(b)>b$ and $r'_b=s'_b+1$ if $\varpi^{-1}(b)<b$. Since $w_-\neq w_0$, we have $\varpi\neq\mathrm{id}$. On a non-trivial cycle of $\varpi^{-1}$ with minimum $m$ and
maximum $m'>m$, $r'$ is constant, $\varpi^{-1}(m)>m$ and $\varpi^{-1}(m')<m'$, so that
$s'_m=r'_m=r'_{m'}=s'_{m'}+1>s'_{m'}$, contradicting $s'_m\leq s'_{m'}$.
\end{proof}

The bound $\Delta\gamma_b\leq-\frac12$ for $\varpi^{-1}(b)>b$ can be attained, for adjacent pairs
$(\mathrm v^-_b\mathrm w^-_b)(\mathrm v^-_{b+1}\mathrm w^-_{b+1})$ with $\gamma^-_{\sigma^*,b}-\gamma^-_{\pi,b+1}=\frac12$ and $\varpi$
exchanging $b$ and $b+1$; the proof uses only
$(\nu_{\mathcal C})_b\leq-1$ on $\Upsilon_+$ and $(\nu_{\mathcal C})_b\geq1$ on $\Upsilon_-$.

\subsubsection{The hypotheses of Theorem A}\label{mult:sec:ggpinput}

\begin{proposition}\label{mult:prop:ggpinput}
Let $\pi$ and $\sigma$ be discrete series representations of $\U(p+1,q)$ and $\U(p,q)$ whose Harish-Chandra order is a
GGP order with $+$-interlacing, $V=\pi\otimes\sigma$, $B=\tau_\pi\otimes\tau_\sigma$, $\psi$ trivial, and $d_0$ as in
\eqref{mult:eq:ggpdzero}. Then \textup{(R1)}, \textup{(G1)}--\textup{(G5)} with \textup{(M$^+$)}, \textup{(G6$_{d_0}$)} and
\textup{(G7)} hold, with $T_{\mathcal C}$ as in section~\ref{mult:sec:ggporbits} and the cocharacters
$\varphi_{\rm st}+k\varrho$, $k$ large; and for all $i,d\geq0$
$$
\mathbb H^{-i}(\mathcal X,\mathcal K_d)^{G_0}\;\cong\;\Tor_i^{S(\lies_2)}(\Gamma_\pi,\Gamma_\sigma)_d^L\;\cong\;\delta_{i0}\delta_{d,d_0}\,\CC,
\qquad d_r(1)=\delta_{r,d_0}.
$$
\end{proposition}

\begin{proof}
Conditions (R1) and (G7) follow from Lemma \ref{mult:lem:ggpkoszul}. For (G1), $\mathcal X$ is a product of flag
varieties and has finitely many orbits by Corollary \ref{mult:cor:ggporbits}; conditions (G2) and (G3) are verified in
the paragraph following that corollary, and (G4) is Theorem \ref{mult:thm:ggplp}. For (G5), a cocharacter $\varrho$ in
the closed cone with $\langle\varrho,\nu_{\mathcal C}\rangle\leq-1$ exists at orbits of the first kind by the
conclusion for the first kind, and at orbits of the second kind by Lemma \ref{mult:lem:ggpkindb}; hence
$\varphi_{\rm st}+k\varrho$ satisfies (a)--(d) and (M$^+$) for $k$ large by the paragraph following Lemma
\ref{mult:lem:mplus}. Condition (G6$_{d_0}$) follows from the open orbit computation, since $S_0$ is a torus and
$\varepsilon'$ is trivial. Proposition \ref{mult:prop:axiomsG} then gives the isomorphism with the open orbit term for
every $i$, which is $\delta_{i0}\delta_{d,d_0}\CC$ by the same computation. Finally, Lemma \ref{mult:lem:ggpkoszul}
gives the identification with $\Tor$ and, in the case $i=0$, the formula for $d_r(1)$.
\end{proof}

\begin{corollary}\label{mult:cor:ggpdzero}
Under the hypotheses of Proposition \ref{mult:prop:ggpinput}, $d_0=\sum_b|\mu'^-_{\pi,b}-\mu'^-_{\sigma^*,b}|$; so
$d_0=0$ if and only if $\mu'^-_\pi=\mu'^-_{\sigma^*}$, if and only if $\Hom_L(\tau_\pi\otimes\tau_\sigma,\CC)\neq0$.
\end{corollary}

\begin{proof}
At the open orbit $d_0=\sum_b|W_b|$ with $W_b=\mu'^-_{\pi,b}-\mu'^-_{\sigma^*,b}$. And
$\dim\Hom_L(\tau_\pi\otimes\tau_\sigma,\CC)=d_r(1)|_{r=0}=\delta_{0,d_0}$ by Proposition \ref{mult:prop:ggpinput}.
\end{proof}

With Proposition \ref{mult:prop:Anunitary}, Proposition \ref{mult:prop:ggpinput} completes the proof of Theorem
\ref{mult:thm:G}. For $d_0>0$ bottom layer generation fails exactly because a non-zero functional exists (Theorem
\ref{mult:thm:A}\,(3)); so the statement that it holds if and only if $d_0=0$ is a statement of existence, which He's theorem
supplies.

\begin{remark}\label{mult:rmk:ggpbeyond}
(a) Outside $+$-interlacing, the localization still applies at the non-open orbits through Theorem \ref{mult:thm:ggplp},
which holds for every pair of words. However, neither (M$^+$) nor the open orbit term is known in general, and we do
not treat these orders here. For orders that are not GGP orders, (M$^+$) can fail even with $+$-interlacing
(Proposition \ref{mult:prop:Ubfails}\,(2)). For discrete series representations with $(p,q)$ among $(1,1)$, $(2,1)$,
$(3,1)$, $(1,2)$ and $(2,2)$, the GGP orders without $+$-interlacing will be treated by machine computation in
\cite{paper7}.

(b) For $q\geq1$ and a compact-Levi $\theta$-stable parabolic subalgebra, the cohomologically induced functional of
\cite[section~\xnum{ind:sec:etaconstruction}{2.5.2}]{indfunct} is not defined for this pair: the transversality
condition fails because the codimension of $\lieh+\Ad(k)\lieq$ in $\lieg$ is at least $q$. Theorem \ref{mult:thm:G} is a
statement about all invariant functionals and does not use this functional. For $q=0$, that is, for
$\U(p+1)\times\U(p)$, the representations are finite-dimensional.
\end{remark}

\subsection{Linear periods}\label{mult:sec:caseFJ}

We treat the linear periods together with the other symmetric pairs $(\GL_m(\RR),\GL_p(\RR)\times\GL_q(\RR))$, which are
needed in section~\ref{mult:sec:caseodd}; the verification of the geometric hypotheses is the same for all of them, and only
the open orbit depends on $p-q$.

\subsubsection{The pairs \texorpdfstring{$(\GL_m(\RR),\GL_p(\RR)\times\GL_q(\RR))$}{(GL(m), GL(p) x GL(q))}}\label{mult:sec:symglpq}

Let $m=p+q$ with $p\geq q\geq1$, $G=\GL_m(\RR)$, $\theta(g)={}^tg^{-1}$ and $K=\Oo(m)$. Choose an orthogonal
decomposition $\RR^m=U_1\oplus U_2$ with $\dim U_1=p$, and let $s_\sigma\in\Oo(m)$ be the element acting as $1$ on $U_1$
and $-1$ on $U_2$. Set $\sigma=\Ad(s_\sigma)$, $H=G^\sigma=\GL(U_1)\times\GL(U_2)$ and $L=\Oo(U_1)\times\Oo(U_2)$, with
determinants $\det_1$ and $\det_2$ on the two factors. This is the symmetric shape (a) of section~\ref{mult:sec:datum}.
The involution $\sigma$ commutes with $\theta$, and on the complexified Lie algebras we have $\lieh=\lieg^\sigma$,
$\liel=\liek^\sigma$ and $\lieh\cap\lies=\lies^\sigma$. Every character of $L$ is $\det_1^{e_1}\det_2^{e_2}$ with
$e_1,e_2\in\ZZ/2$, and is trivial on $L^0$. Let $\pi$ be an irreducible cohomological essentially tempered
$(\lieg,K)$-module, and let $\lieb$, $\lambda$, $\chi_\pi$ and the bottom layer $\tau$ be as in Corollary
\ref{mult:cor:R1R2}. Then (R1) and (R2) hold for $V=\pi$ and $B=\tau$ with $\Ll=\Ll_{\mu_K}$; in the coordinates of the
proof of that corollary, $\mu_K=\lambda+2\rho(\lieu\cap\lies)=(k_1,\dots,k_l)$ with $l=\lfloor m/2\rfloor$, and
$\lambda|_\liet=(\lambda_1,\dots,\lambda_l)$. Let $\psi$ be a continuous character of $H$, and set $\varepsilon=\psi|_L$.
The restriction of $\chi_\pi$ to $K$ is $1$ or $\det$, so $\varepsilon'=\varepsilon\cdot\chi_\pi|_L^{-1}$ is again a
character of $L$, trivial on $L^0$, and its holomorphic extension is trivial on $L^0_\CC$.

Let $\beta$ be the bilinear extension to $\CC^m$ of the scalar product, and let $X^\dagger$ be the adjoint of
$X\in\liegl_m(\CC)$ for $\beta$, so that $\liek=\{X^\dagger=-X\}$ and $\lies=\{X^\dagger=X\}$. We identify duals by the
trace form $\tr(XY)$, which is $\theta$- and $\sigma$-invariant. Then $\liek\perp\lies$,
$\liek^\sigma\perp\liek^{-\sigma}$, $\lies^\sigma\perp\lies^{-\sigma}$, and $\lieb_y^\perp=\lieu_y$ for every Borel
subalgebra $\lieb_y$ with nilpotent radical $\lieu_y$. A Borel subalgebra of $\liegl_m(\CC)$ is the stabilizer of a
complete flag, and $\theta$ maps the stabilizer of a flag $(F_k)_k$ to that of $(F_{m-k}^\perp)_k$. Thus the
$\theta$-stable Borel subalgebras are the stabilizers of the self-dual flags; as in section~\ref{mult:sec:caseRSreal},
the closed orbit $\mathcal X_Q$ is the variety $Q(\CC^m)$ of these flags, on which $K_\CC=\Oo(m,\CC)$ acts transitively.
It is connected for $m$ odd, and for $m$ even it has two components, exchanged by $\Oo(m)\smallsetminus\SO(m)$. Each
component is the flag variety of $K^0_\CC=\SO(m,\CC)$. Let $B_y$ be the stabilizer of $y$ in $\GL_m(\CC)$; then on each
component $y\mapsto B_y\cap K^0_\CC$ is a bijection onto the set of Borel subgroups of $K^0_\CC$
(section~\ref{mult:sec:hodge}).
Since $p,q\geq1$, the group $L$ meets $\Oo(m)\smallsetminus\SO(m)$ and acts transitively on the components. Let
$\mathcal X=K^0_\CC x$ be the component containing the point $x$ of $\lieb$, let $L'$ be its stabilizer in $L$ ($L'=L$
for $m$ odd, and $L'=L\cap\SO(m)$ for $m$ even), and set $G_0=L'_\CC$; its identity component is
$L^0_\CC=((K^0_\CC)^\sigma)^0$. The Koszul data (K) are those of section~\ref{mult:sec:axiomsG}. Here $N$ is the
restriction to $\mathcal X$ of the normal bundle of $\mathcal X_Q$, with $N_y=\lies/(\lies\cap\lieb_y)$, the fibre of
$\Phi=N^\vee$ at $y$ is $\lies\cap\lieu_y$ (section~\ref{mult:sec:hodge}), and $T_y\mathcal X=\liek/(\liek\cap\lieb_y)$.
The space $F=(\lieh\cap\lies)/\CC{\bf1}_m$, which we identify with $\lies^\sigma\cap\liesl_m$, maps to $N_y$ through
$\lies$.

{\em Coordinates adapted to the flag.} Let $y\in\mathcal X$ and let $T_y$ be a maximal torus of $B_y\cap K^0_\CC$. The
weights of $T_y$ on $\CC^m$ are distinct, stable under negation, and non-zero except for one weight $0$ if $m$ is odd.
Since $T_y$ stabilizes the flag of $y$, every member of the flag is a sum of weight lines, and the isotropic members
contain neither opposite weights nor the weight $0$. There is therefore a basis
$f_1,\dots,f_l,[f_0],f_{-l},\dots,f_{-1}$ of weight vectors, adapted to the flag in this order, with
$\beta(f_a,f_{-b})=\delta_{ab}$ and $\beta(f_a,f_b)=\beta(f_{-a},f_{-b})=0$ for $a,b\geq1$, and, for $m$ odd,
$\beta(f_0,f_0)=1$ and $f_0\perp f_{\pm a}$. We write $e_a$ for the weight of $f_a$, so that $f_{-a}$ has weight $-e_a$,
and call $e_1,\dots,e_l$ the coordinates adapted to the flag of $y$. In this basis, $\lieb_y$ and $\lieu_y$ are the
upper and strictly upper triangular matrices, respectively. The centralizer $\liec_y$ of $T_y$ in $\lieg$ consists of the
diagonal matrices and is a $\theta$-stable Cartan subalgebra, with $X\mapsto X^\dagger$ mapping $\diag(a_x)$ to
$\diag(a_{-x})$. The weights of $T_y$ in $\lieu_y$ form the multiset $\Phi^+$ of the $e_a\pm e_b$, $a<b$, the $2e_a$ and,
for $m$ odd, the $e_a$. A cocharacter $\varphi_0=(x_1,\dots,x_l)$ with $x_1>\cdots>x_l>0$ is positive on all of them, so
that $\lieg=\lieu_y^-\oplus\liec_y\oplus\lieu_y$ with the weights $-\Phi^+$, $0$ and $\Phi^+$, and these three sets are
disjoint. Let $T$ be the maximal torus of $B_x\cap K^0_\CC$ with Lie algebra $\liet$, and take $k\in K^0_\CC$ with
$kx=y$ and $kTk^{-1}=T_y$. Since the $i$-th line of the flag of $x$ has $\liet$-weight $e_i$ in the coordinates of the
proof of Corollary \ref{mult:cor:R1R2}, conjugation by $k$ maps those coordinates to the adapted ones; thus the fibre of
$\Ll_\nu$ at $y$ has $T_y$-weight $-\nu$ in adapted coordinates.

\begin{lemma}\label{mult:lem:symtorus}
Let $y\in\mathcal X$, $B=B_y\cap K^0_\CC$, $U$ its unipotent radical, and $\mathcal C$ the $G_0$-orbit of $y$.
\begin{itemize}
\item[(i)] $B\cap\sigma(B)=T_y\ltimes(U\cap\sigma(U))$ for a $\sigma$-stable maximal torus $T_y$ of $K^0_\CC$.
\item[(ii)] For a $\sigma$-stable maximal torus $T_y$ of $K^0_\CC$ contained in $B$, for instance as in \textup{(i)}, $T_{\mathcal C}=(T_y^\sigma)^0$ is a torus in $S_{\mathcal C}^0$; $\sigma$ acts on $X^*(T_y)$, in
coordinates adapted to the flag of $y$, by a signed permutation; it maps the weight space of $\alpha$ in $\lieg$ onto that of
$\sigma\alpha=\alpha\circ\sigma$; and $\lieb_y\cap\sigma\lieb_y=\liec_y\oplus(\lieu_y\cap\sigma\lieu_y)$, the weights of $T_y$ in
$\lieu_y\cap\sigma\lieu_y$ being those in $\Phi^+\cap\sigma(\Phi^+)$.
\end{itemize}
\end{lemma}

\begin{proof}
(i) $B$ and $\sigma(B)$ are Borel subgroups of $K^0_\CC$, $\sigma$ preserving $K^0_\CC$, and their intersection contains a maximal
torus $T_1$. If $tu\in\sigma(B)$ with $t\in T_1$, $u\in U$, then $u$ is a unipotent element of $\sigma(B)$, hence lies in
$\sigma(U)$; so $H_0=B\cap\sigma(B)=T_1\ltimes U_0$, $U_0=U\cap\sigma(U)$, and $H_0$ is connected and solvable. As $\sigma(H_0)=H_0$,
$\sigma(T_1)$ is a maximal torus of $H_0$, and $\sigma(T_1)=uT_1u^{-1}$ with $u\in U_0$. Applying $\sigma$ gives
$\sigma(u)u\in N_{U_0}(T_1)$. An element $w\in U_0$ normalizing $T_1$ satisfies $wtw^{-1}t^{-1}\in T_1\cap U_0=1$ for $t\in T_1$, so
that $N_{U_0}(T_1)=1$ and $\sigma(u)=u^{-1}$. As $\exp:\Lie U_0\to U_0$ is a $\sigma$-equivariant isomorphism, $v=\exp(\frac12\log u)$
satisfies $v^2=u$ and $\sigma(v)=v^{-1}$, and $T_y=vT_1v^{-1}$ satisfies $\sigma(T_y)=v^{-1}uT_1u^{-1}v=T_y$. Cf.\
\cite[\S7]{steinberg1968}.

(ii) $T_{\mathcal C}$ is a connected subgroup of $K^0_\CC$ fixed by $\sigma$, hence lies in $L^0_\CC\subseteq G_0$, and it lies in $B_y$; so
it lies in $S_{\mathcal C}^0$. The element $s_\sigma\in\Oo(m)$ normalizes $T_y$ and preserves $\beta$, so that it permutes the weight
lines of $T_y$ on $\CC^m$, and the weights $\pm e_a$, compatibly with negation; this is a signed permutation of the $e_a$. The
assertion on the weight spaces holds as $\sigma$ normalizes $T_y$. As $T_y$ is $\sigma$-stable, so is its centralizer $\liec_y$, and
$\sigma\lieb_y=\liec_y\oplus\bigoplus_{\alpha\in\Phi^+}\lieg_{\sigma\alpha}$; comparing weight spaces, with the disjointness of
$-\Phi^+$, $\{0\}$ and $\Phi^+$, gives the last assertion.
\end{proof}

\begin{lemma}\label{mult:lem:symident}
Let $y\in\mathcal X$, $\mathcal C$ its $G_0$-orbit, and $T_{\mathcal C}$ as in Lemma \ref{mult:lem:symtorus}. Then, $T_{\mathcal C}$-equivariantly,
$$
N_{\mathcal C}^*\cong\lieu_y\cap\liek^{-\sigma},\qquad Z_y=\lieu_y\cap\lies^{-\sigma},\qquad R_y=\lieb_y\cap F,\qquad\Lie S_{\mathcal C}=\lieb_y\cap\liel,
$$
and every element of $\lieu_y$ which is an eigenvector of $\sigma$ lies in $\lieu_y\cap\sigma\lieu_y$.
\end{lemma}

\begin{proof}
The trace form identifies the dual of $T_y\mathcal X=\liek/(\liek\cap\lieb_y)$ with $\liek\cap\lieb_y^\perp=\liek\cap\lieu_y$, as
$\lieb_y=(\lieb_y\cap\liek)\oplus(\lieb_y\cap\lies)$ and $\liek\perp\lies$. The tangent space of $\mathcal C$ is the image of $\liel=\liek^\sigma$,
so that $N_{\mathcal C}^*=\lieu_y\cap\liek\cap(\liek^\sigma)^\perp=\lieu_y\cap\liek^{-\sigma}$. The fibre $\Phi_y=\lieu_y\cap\lies$ maps to $F^*$ by
the trace form. Let $\xi=\xi_++\xi_-$ be in the kernel, $\sigma\xi_\pm=\pm\xi_\pm$. Then $\xi_+\in\lies^\sigma$ is orthogonal to
$\lies^\sigma\cap\liesl_m$, hence lies in $\CC{\bf1}_m$; as $\xi$ is nilpotent, $\tr\xi=0$, and $\tr\xi_-=0$, the trace form being
$\sigma$-invariant; so $\xi_+=0$. Conversely $\lieu_y\cap\lies^{-\sigma}\perp\lies^\sigma$. Further $R_y=\ker(F\to\lies/(\lies\cap\lieb_y))=F\cap\lieb_y$,
and $S_{\mathcal C}=G_0\cap B_y$ has the Lie algebra $\liel\cap\lieb_y$. The last assertion holds as $\pm X=\sigma X\in\sigma\lieu_y$.
\end{proof}

\begin{proposition}\label{mult:prop:symlp}
Let $y\in\mathcal X$, $T_y$ and $T_{\mathcal C}$ as in Lemma \ref{mult:lem:symtorus}, $\varphi_0=(x_1,\dots,x_l)$, $x_1>\cdots>x_l>0$, in
coordinates adapted to the flag of $y$, and $\varphi=\varphi_0+\sigma\circ\varphi_0$. Then $\varphi\in X_*(T_{\mathcal C})$,
$\langle\varphi,\alpha\rangle>0$ for $\alpha\in\Phi^+\cap\sigma(\Phi^+)$, and $\langle\varphi,\mathrm{wt}\,\Ll'_y\rangle\leq0$. If the orbit $\mathcal C$
of $y$ is not open, then \textup{(G2)}--\textup{(G5)} hold at $\mathcal C$ for $T_{\mathcal C}$, $\varphi$, and the line bundle
$\Ll\otimes\varepsilon'^{-1}$, for every character $\varepsilon'$ of $G_0$ trivial on $L^0_\CC$, and likewise for $L^0_\CC$ in place of
$G_0$.
\end{proposition}

\begin{proof}
$\varphi$ is a $\sigma$-fixed cocharacter of $T_y$, so that its image is a connected subgroup of $T_y^\sigma$, hence of $T_{\mathcal C}$.
For $\alpha\in\Phi^+\cap\sigma(\Phi^+)$, $\langle\varphi,\alpha\rangle=\langle\varphi_0,\alpha\rangle+\langle\varphi_0,\sigma\alpha\rangle>0$, as $\alpha$ and
$\sigma\alpha$ lie in $\Phi^+$. By \eqref{mult:eq:canonicalbundles}, $\Ll'=\Ll_{\mu_K}\otimes\det N^{-1}=\Ll_\lambda$, so that $\Ll'_y$ has the
weight $-\lambda$ in adapted coordinates. By admissibility (section~\ref{mult:sec:hodge}) and the proof of Corollary
\ref{mult:cor:R1R2}, $\lambda$ is dominant for $\Delta(\lieu\cap\liek)$ and $\lambda_l\geq0$, i.\,e.\ $\lambda_1\geq\cdots\geq\lambda_l\geq0$. By Lemma \ref{mult:lem:symtorus}\,(ii), $\lambda\circ\sigma=w\lambda$ for a
signed permutation $w$, and by the rearrangement inequality $|\langle\varphi_0,w\lambda\rangle|\leq\langle\varphi_0,\lambda\rangle$, the
$x_a$ being decreasing and positive and the $\lambda_a$ decreasing and non-negative. Hence
$\langle\varphi,\mathrm{wt}\,\Ll'_y\rangle=-\langle\varphi_0,\lambda\rangle-\langle\varphi_0,w\lambda\rangle\leq0$.

Let $\mathcal C$ be non-open. The weights of $T_{\mathcal C}$ are restrictions of weights of $T_y$, and $\langle\varphi,\alpha|_{T_{\mathcal C}}\rangle=
\langle\varphi,\alpha\rangle$. (G2): the trace form is non-degenerate on $F$ and $T_{\mathcal C}$-invariant, so that $F\cong F^*$. (G3): $\mathcal X$
is the flag variety of $K^0_\CC$ and $T_{\mathcal C}\subseteq S_{\mathcal C}^0\cap T_y$, so that Lemma \ref{mult:lem:bigcell} applies. (G4): by Lemma
\ref{mult:lem:symident}, $N_{\mathcal C}^*$ and $Z_y$ lie in $\lieu_y\cap\sigma\lieu_y$, whose weights lie in $\Phi^+\cap\sigma(\Phi^+)$; this gives
(a) and (b). The spaces $R_y$ and $\Lie S_{\mathcal C}$ consist of $\sigma$-fixed elements of $\lieb_y$, hence lie in
$\lieb_y\cap\sigma\lieb_y=\liec_y\oplus(\lieu_y\cap\sigma\lieu_y)$, on whose weights $\varphi$ is $0$ or positive; $\lieu_{\mathcal C}\subseteq\Lie S_{\mathcal C}$ is
$T_{\mathcal C}$-stable, and this gives (c) and (d). (G5): $\varepsilon'$ is trivial on $T_{\mathcal C}\subseteq L^0_\CC$, so that the fibre of
$(\Ll\otimes\varepsilon'^{-1})'$ at $y$ has the weight of $\Ll'_y$, and (M) holds by the first part. The orbits of $L^0_\CC$ and of $G_0$
through $y$ have the same tangent space and the same identity component of the stabilizer.
\end{proof}

\begin{lemma}\label{mult:lem:glparity}
The $\lambda_a$ are integers of the same parity, $k_a-k_{a+1}\geq2$ for $a<l$, $k_1\equiv\cdots\equiv k_l\bmod2$, and $k_l\geq2$ for $m$
even. For $m$ odd every $k_a$ is odd, and $k_l\geq3$.
\end{lemma}

\begin{proof}
By the proof of Corollary \ref{mult:cor:R1R2}, the coefficient of $e_a$ in $2\rho(\lieu\cap\lies)$ is $m+2-2a$, so that
$k_a=\lambda_a+m+2-2a$, and $\lambda_1\geq\cdots\geq\lambda_l\geq0$; this gives the inequalities. In a basis $f_{\pm a}$, $[f_0]$ of
$\liet$-weight vectors, normalized as above, $\liec=Z_\lieg(\liet)$ consists of the diagonal matrices $\diag(a_x)$, with
$\liet=\{a_{-x}=-a_x\}$ and $\liea=\{a_{-x}=a_x\}$. Write $\lambda=\sum_xg_xa_x$. Integrality for the roots $a_x-a_y$ says
$g_x-g_y\in\ZZ$. The condition $\lambda|_{\liea\cap\liesl_m}=0$ says that $\lambda|_\liea$ is a multiple of the trace, i.\,e.\ that
$g_a+g_{-a}$ does not depend on $a$, and equals $2g_0$ for $m$ odd. On $\liet$, $\lambda_a=g_a-g_{-a}=2g_a-(g_a+g_{-a})$. Hence
$\lambda_a-\lambda_b=2(g_a-g_b)$ is even, and for $m$ odd $\lambda_a=2(g_a-g_0)$ is even. As $m+2-2a$ is even for $m$ even and odd for
$m$ odd, the assertions on the $k_a$ follow.
\end{proof}

\begin{lemma}\label{mult:lem:symG7}
\textup{(G7)} holds with equality: $d_r(\varepsilon)=\dim\mathbb H^0(\mathcal X,\mathcal K_r\otimes\varepsilon'^{-1})^{G_0}$ for all $r\geq0$.
\end{lemma}

\begin{proof}
By (R1), (R2) and the paragraph following (R4) in section~\ref{mult:sec:hypothesesA}, (R3) holds, and
$d_r(\varepsilon)=\dim\Hom_L(\mathbb H^0(\mathcal X_Q,\mathcal K^Q_r),\varepsilon')$. If $m$ is odd, $\mathcal X_Q=\mathcal X$ and $G_0=L_\CC$, and as in
the proof of Lemma \ref{mult:lem:G7connected} this is the dimension of the $L_\CC$-invariants of $\mathbb H^0(\mathcal X,\mathcal
K_r)\otimes\varepsilon'^{-1}$. If $m$ is even, let $k_0\in L\smallsetminus L'$; then $\mathcal X_Q=\mathcal X\sqcup k_0\mathcal X$, and
$\mathbb H^0(\mathcal X_Q,\mathcal K^Q_r)$ is the $L$-module induced from the $L'$-module $\mathbb H^0(\mathcal X,\mathcal K_r)$. By Frobenius
reciprocity $d_r(\varepsilon)=\dim\Hom_{L'}(\mathbb H^0(\mathcal X,\mathcal K_r),\varepsilon')$, which is the dimension of the
$L'_\CC$-invariants of $\mathbb H^0(\mathcal X,\mathcal K_r)\otimes\varepsilon'^{-1}$, $L'$ being Zariski dense in $L'_\CC$.
\end{proof}

{\em The open orbit.} Write $p-q=2\delta+\iota$ with $\iota\in\{0,1\}$, so that $l=q+\delta$ and $p=l+\delta+\iota$. Choose orthonormal
vectors $u_1,\dots,u_l$, $u'_{q+1},\dots,u'_l$ and, if $\iota=1$, $u_0$ in $U_1$, and $v_1,\dots,v_q$ in $U_2$, together forming
orthonormal bases, and put
$$
f_{\pm a}=\tfrac1{\sqrt2}(u_a\pm\sqrt{-1}\,v_a)\quad(a\leq q),\qquad
f_{\pm a}=\tfrac1{\sqrt2}(u_a\pm\sqrt{-1}\,u'_a)\quad(a>q),\qquad f_0=u_0.
$$
Then $\beta(f_a,f_{-b})=\delta_{ab}$, $\beta(f_a,f_b)=0$ for $a,b\geq1$, $\beta(f_0,f_0)=1$; $s_\sigma$ exchanges $f_a$ and $f_{-a}$ for
$a\leq q$, and fixes $f_{\pm a}$ for $a>q$ and $f_0$. Let $y_0\in\mathcal X_Q$ be the self-dual flag with isotropic part
$\langle f_1\rangle\subseteq\langle f_1,f_2\rangle\subseteq\cdots\subseteq\langle f_1,\dots,f_l\rangle$, and $T_{y_0}$ the torus of the
elements of $\SO(m,\CC)$ which are diagonal in the basis $f_{\pm a}$, $[f_0]$; it is a maximal torus of $B_{y_0}\cap K^0_\CC$. If
$y_0\notin\mathcal X$, we replace $y_0$, $T_{y_0}$ and the basis by their images under an element of $L\smallsetminus L'$, which
commutes with $s_\sigma$; the assertions below are unchanged.

\begin{lemma}\label{mult:lem:symopen}\leavevmode
\begin{itemize}
\item[(i)] $T_{y_0}$ is $\sigma$-stable, and $\sigma$ acts on $X^*(T_{y_0})$, in coordinates adapted to the flag of $y_0$, by $-1$ on
$e_1,\dots,e_q$ and by $1$ on $e_{q+1},\dots,e_l$. The space $\lieu_{y_0}\cap\sigma\lieu_{y_0}$ is spanned by the endomorphisms $E_{ab}$,
$f_b\mapsto f_a$, the other basis vectors $\mapsto0$, with $a$ before $b$ in the order of the basis and $a,b\in P=\{\pm c:c>q\}\cup\{0\}$
\textup{(}$0$ only if $\iota=1$\textup{)}, and $\sigma$ is the identity on it.
\item[(ii)] The orbit $O$ of $y_0$ is open, and $Z_{y_0}=0$.
\item[(iii)] If $\delta=0$, the stabilizer $S'_0$ of $y_0$ in $G_0$ consists of the elements which act on $f_{\pm a}$ by
$\epsilon_a\in\{\pm1\}$, $1\leq a\leq l$, and, for $m$ odd, on $f_0$ by $\epsilon_0\in\{\pm1\}$; it is finite and acts trivially on
$R_{y_0}=\liea_{y_0}\cap\liesl_m$, which has dimension $l+\iota-1$, $\liec_{y_0}=\liet_{y_0}\oplus\liea_{y_0}$ being the decomposition into
the eigenspaces of $\theta$. Its stabilizer in $L^0_\CC$ is the subgroup with $\prod_a\epsilon_a=1$, and $\epsilon_0=1$ for $m$ odd.
\item[(iv)] If $\delta\geq1$, then $E_{l,-l}\in\lieu_{y_0}\cap\lies^\sigma$; in particular $\lieu_{y_0}\cap\lies^\sigma\neq0$.
\end{itemize}
\end{lemma}

\begin{proof}
(i) $s_\sigma$ permutes the weight lines $\CC f_x$ of $T_{y_0}$, as stated, which gives the first assertion. The weights in
$\Phi^+\cap\sigma(\Phi^+)$ are those of $\Phi^+$ supported on $e_{q+1},\dots,e_l$: for $\alpha=e_a\pm e_b$, $a<b$, $2e_a$ or $e_a$, with $a\leq q$,
the coefficient of $e_a$ in $\sigma\alpha$ is negative, so that $\sigma\alpha\notin\Phi^+$. The weight of $E_{ab}$ is $\mathrm{wt}\,f_a-\mathrm{wt}\,f_b$,
and it is supported on $e_{q+1},\dots,e_l$ and non-zero only if $a,b\in P$; so Lemma \ref{mult:lem:symtorus}\,(ii) gives the description, and
$\sigma$ fixes the $E_{ab}$, $a,b\in P$, as $s_\sigma$ fixes the $f_a$, $a\in P$. (ii) By (i) and Lemma \ref{mult:lem:symident},
$N_O^*=\lieu_{y_0}\cap\liek^{-\sigma}=0$ and $Z_{y_0}=\lieu_{y_0}\cap\lies^{-\sigma}=0$; so the tangent space of the orbit is
$T_{y_0}\mathcal X$, and the orbit is open. (iii) For $\delta=0$, $s_\sigma$ maps the flag of $y_0$ to the opposite flag, with the basis in
the reversed order, so that $B_{y_0}\cap\sigma(B_{y_0})$ is the group of the elements of $\GL_m(\CC)$ which are diagonal in the basis
$f_x$. An element of $S'_0$ commutes with $s_\sigma$ and lies in $B_{y_0}$, hence in this group; being fixed by $\sigma$ and orthogonal, it
acts on $f_a$ and $f_{-a}$ by the same scalar $\epsilon_a$ with $\epsilon_a^2=1$, and on $f_0$ by $\epsilon_0$ with $\epsilon_0^2=1$.
Conversely these elements act on $u_a$, $v_a$ by $\epsilon_a$ and on $u_0$ by $\epsilon_0$, so that they lie in $L$, have determinant
$\prod_a\epsilon_a^2=1$ for $m$ even, and stabilize $y_0$. On $\liec_{y_0}=\{\diag(a_x)\}$, $\theta$ maps $a_x$ to $-a_{-x}$ and $\sigma$ maps
$a_x$ to $a_{-x}$; so $\liec_{y_0}\cap\lies=\liec_{y_0}\cap\lies^\sigma=\{a_{-x}=a_x\}=\liea_{y_0}$. By (i),
$\lieb_{y_0}\cap\sigma\lieb_{y_0}=\liec_{y_0}$, and $R_{y_0}=\lieb_{y_0}\cap F$ consists of $\sigma$-fixed elements of $\lieb_{y_0}$; so
$R_{y_0}=\liea_{y_0}\cap\liesl_m$, of dimension $l+\iota-1$, centralized by $S'_0$. The determinants of an element of $S'_0$ on $U_1$ and
$U_2$ are $\epsilon_0^\iota\prod_a\epsilon_a$ and $\prod_a\epsilon_a$. (iv) $E_{l,-l}$ lies in $\lieu_{y_0}$; as $\beta(E_{l,-l}f_{-l},f_{-l})=1$ and
$E_{l,-l}$ vanishes on the other basis vectors, $E_{l,-l}^\dagger=E_{l,-l}$, so that $E_{l,-l}\in\lies$; and $s_\sigma$ fixes $f_{\pm l}$, $l>q$.
\end{proof}

\begin{proposition}\label{mult:prop:symglpq}\leavevmode
\begin{itemize}
\item[(i)] \textup{(G1)}--\textup{(G5)} hold for $\mathcal X$, $G_0$, the tori $T_{\mathcal C}$ and the cocharacters of Proposition
\ref{mult:prop:symlp}, and every character $\varepsilon'$ of $G_0$ trivial on $L^0_\CC$, and likewise for $L^0_\CC$ in place of $G_0$; and
\textup{(G7)} holds with equality.
\item[(ii)] If $p-q\in\{0,1\}$, \textup{(G6)} holds as well, and for all $i,d\geq0$
$$
\mathbb H^{-i}(\mathcal X,\mathcal K_d\otimes\varepsilon'^{-1})^{G_0}\;\cong\;\delta_{i,d}\,\Lambda^iR_{y_0}\otimes(\Ll_{y_0}\otimes\varepsilon'^{-1})^{S'_0},
$$
and the same holds for $L^0_\CC$ and its stabilizer $S_0$ of $y_0$, with $\varepsilon'=1$.
\item[(iii)] If $p-q\geq2$, then $\mathbb H^0(\mathcal X,\mathcal K_d\otimes\varepsilon'^{-1})^{G_0}=0$ for all $d\geq0$.
\end{itemize}
\end{proposition}

\begin{proof}
(i) $\mathcal X$ is smooth and irreducible. By Lemma \ref{mult:lem:symfinite}, for $M=K^0_\CC$ and $\sigma|_M$, $L^0_\CC$ has finitely many
orbits on $\mathcal X$, and so has $G_0$, which has finitely many components; this is (G1). Proposition \ref{mult:prop:symlp} gives
(G2)--(G5), and Lemma \ref{mult:lem:symG7} gives (G7).

(ii) By Lemma \ref{mult:lem:symopen}\,(ii), (iii), $Z_{y_0}=0$ and $S'_0$ is finite, so that (G6) holds by Corollary
\ref{mult:cor:openorbitreductive}, applied to the twisted complex. By Proposition \ref{mult:prop:axiomsG} and Theorem
\ref{mult:thm:localization} for reductive $S'_0$, $\mathbb H^{-i}(\mathcal X,\mathcal K_d\otimes\varepsilon'^{-1})^{G_0}\cong H^{-i}(\mathcal
K_d(y_0)\otimes\varepsilon'^{-1})^{S'_0}$, and by Proposition \ref{mult:prop:openorbitterm} this is
$\delta_{i,d}(\Lambda^iR_{y_0}\otimes\Ll_{y_0}\otimes\varepsilon'^{-1})^{S'_0}$; $S'_0$ acts trivially on $R_{y_0}$. The same argument applies to
$L^0_\CC$.

(iii) Let $S'_0$ be the stabilizer of $y_0$ in $G_0$, $T_0=(T_{y_0}^\sigma)^0$, a torus in $S_0'^0$ (Lemma \ref{mult:lem:symtorus}\,(ii)), $\varphi=\varphi_0+\sigma\circ\varphi_0$ as in
Proposition \ref{mult:prop:symlp} at $y_0$, $S_0'^0=M_0\ltimes U_0$ a Levi decomposition with $T_0\subseteq M_0$ (section
\ref{mult:sec:localizationtheorem}), and $\lieu_0=\Lie U_0$. By (i) and Proposition \ref{mult:prop:axiomsG},
$\mathbb H^0(\mathcal X,\mathcal K_d\otimes\varepsilon'^{-1})^{G_0}\cong\mathbb H^0(S'_0,V^\bullet)$, $V^\bullet=\mathcal K_d(y_0)\otimes\varepsilon'^{-1}$, a
complex in the degrees $-d,\dots,0$. By the spectral sequence of Theorem \ref{mult:thm:localization} it suffices that
$H^a(S'_0,H^{-a}(V^\bullet))=0$ for all $a\geq0$, and by Lemma \ref{mult:lem:unipotentcoh} that $\langle\varphi,\omega\rangle<0$ for every
$T_0$-weight $\omega$ of $\Lambda^a\lieu_0^*\otimes H^{-a}(V^\bullet)$.

The weights of $\lieu_0$. $\lieu_0\subseteq\Lie S'_0$ lies in $\lieb_{y_0}\cap\sigma\lieb_{y_0}=\liec_{y_0}\oplus(\lieu_{y_0}\cap\sigma\lieu_{y_0})$
(proof of Proposition \ref{mult:prop:symlp}), and $\varphi$ is $0$ on $\liec_{y_0}$ and positive on the weights of
$\lieu_{y_0}\cap\sigma\lieu_{y_0}$. As $\lieu_0$ is $T_0$-stable, its $\varphi$-weight $0$ part lies in $\liec_{y_0}$; it is $0$, the elements of
$\lieu_0$ being nilpotent and those of $\liec_{y_0}$ semisimple. So $\langle\varphi,\cdot\rangle\geq1$ on the weights of $\lieu_0$.

The weights of $R_{y_0}$. As in the proof of Lemma \ref{mult:lem:symopen}\,(iii), $R_{y_0}=R^0\oplus R^+$ with $R^0=\liec_{y_0}\cap F$, on
which $\varphi$ is $0$, and $R^+=\lieu_{y_0}\cap\lies^\sigma$, on whose weights $\varphi$ is positive; $R^+\neq0$ by Lemma
\ref{mult:lem:symopen}\,(iv).

The weight of $\Ll_{y_0}$. By \eqref{mult:eq:canonicalbundles}, $\mathrm{wt}\,\Ll_{y_0}=\mathrm{wt}\,\Ll'_{y_0}+\mathrm{wt}\det N_{y_0}$, and the
weights of $N_{y_0}=\lies/(\lies\cap\lieb_{y_0})$ are the negatives of those of $\lieu_{y_0}\cap\lies$. Let $\lies_\alpha$ be the weight
space of $T_{y_0}$ in $\lies$ of weight $\alpha$, and let $A$, $A'$ be the sets of the weights $\alpha$ of $T_{y_0}$ in
$\lieu_{y_0}\cap\lies$ with $\sigma\alpha\in\Phi^+$, resp.\ $\sigma\alpha\notin\Phi^+$. For $\alpha\in A'$, $\sigma\alpha$ is a non-zero weight of
$\lies$, hence lies in $-\Phi^+$, so that $-\sigma\alpha\in A'$; and $\dim\lies_\alpha=\dim\lies_{\sigma\alpha}=\dim\lies_{-\sigma\alpha}$, $\sigma$
mapping $\lies_\alpha$ onto $\lies_{\sigma\alpha}$ and the trace form pairing $\lies_\gamma$ with $\lies_{-\gamma}$; so $\alpha\mapsto-\sigma\alpha$ is an involution of $A'$ preserving these
dimensions, and $\sum_{\alpha\in A'}\dim\lies_\alpha\langle\varphi_0,\sigma\alpha\rangle=-\sum_{\alpha\in A'}\dim\lies_\alpha\langle\varphi_0,\alpha\rangle$.
Hence the weights in $A'$ contribute $0$ to $\tr(\varphi\,|\,\lieu_{y_0}\cap\lies)$, and
$$
\tr(\varphi\,|\,\lieu_{y_0}\cap\lies)\;=\;\tr(\varphi\,|\,\lieu_{y_0}\cap\sigma\lieu_{y_0}\cap\lies)\;=\;\tr(\varphi\,|\,Z_{y_0})+\tr(\varphi\,|\,R^+)\;=\;\tr(\varphi\,|\,R^+),
$$
the middle space being the sum of its $\pm1$-eigenspaces for $\sigma$, which are $R^+$ and $Z_{y_0}=0$ (Lemma \ref{mult:lem:symident}).
So $\langle\varphi,\mathrm{wt}\,\Ll_{y_0}\rangle=\langle\varphi,\mathrm{wt}\,\Ll'_{y_0}\rangle-\tr(\varphi\,|\,R^+)$, and $\varepsilon'$ is trivial on
$T_0$.

By Proposition \ref{mult:prop:openorbitterm} for the torus $T_0\subseteq S'_0$ and $Z_{y_0}=0$,
$H^{-a}(V^\bullet)\cong\delta_{a,d}\Lambda^aR_{y_0}\otimes\Ll_{y_0}\otimes\varepsilon'^{-1}$ as $T_0$-modules. Choose weight bases of
$\lieu_0$ and of $R_{y_0}$ adapted to $R^0\oplus R^+$, with weights $u_j$ and $r_t$. A weight vector of
$\Lambda^a\lieu_0^*\otimes\Lambda^aR_{y_0}\otimes\Ll_{y_0}$ is $\xi_J\otimes e_S\otimes v$, $|J|=|S|=a$, of weight
$\omega=-\sum_{j\in J}u_j+\sum_{t\in S}r_t+\mathrm{wt}\,\Ll_{y_0}$, and
$$
\langle\varphi,\omega\rangle\;=\;-\sum_{j\in J}\langle\varphi,u_j\rangle-\sum_{t\in R^+\smallsetminus S}\langle\varphi,r_t\rangle+\langle\varphi,\mathrm{wt}\,\Ll'_{y_0}\rangle,
$$
$t$ running through the basis of $R^+$. Every term is $\leq0$, by the above and Proposition \ref{mult:prop:symlp}. If $a\geq1$, the first
sum is negative; if $a=0$, then $S=\emptyset$ and the second sum is negative, as $R^+\neq0$. So $\langle\varphi,\omega\rangle<0$.
\end{proof}

\subsubsection{Linear periods}

Let $n\geq2$, and $m=2n$, $p=q=n$ in section~\ref{mult:sec:symglpq}: $G=\GL_{2n}(\RR)$, $H=\GL_n(\RR)\times\GL_n(\RR)$, $L=\Oo(n)\times\Oo(n)$,
$V=\pi$, $B=\tau$, and $\varepsilon=\psi|_L=\det_1^{e_1}\det_2^{e_2}$. By Theorem \ref{mult:thm:hodge}\,(iv) the highest weight of $\Gamma(\mathcal X,\mathcal L_{\mu_K})$ is $-w_{0,K}\mu_K$, which differs from $\mu_K=(k_1,\dots,k_n)$ at most by the sign of $k_n$.

\begin{theorem}\label{mult:thm:fj}
Let $n\geq2$, $\pi$, $\tau$, $\mu_K$ and $\psi$ be as above.
\begin{itemize}
\item[(i)] $\pi=\tau+W_\psi(\pi)$, and
$$
\dim\Hom_{\lieh,L}(\pi,\psi)\;\leq\;\dim\Hom_L(\tau,\varepsilon)\;=\;[(-1)^{e_1+e_2}=(-1)^{k_1}],
$$
where $[\,\cdot\,]$ is $1$ if the condition holds and $0$ otherwise; the same bound holds for $\Hom_H(\pi^\infty,\psi)$, and every
non-zero element of either space is non-zero on $\tau$.
\item[(ii)] For all $i,d\geq0$, $H_i\big(K(F;\Gamma(\mathcal X,S(N)\otimes\Ll))\big)_d^{L^0}\cong\delta_{i,d}\Lambda^i\CC^{n-1}$; in particular the
invariant Euler characteristic $\sum_{i,d}(-1)^i\dim H_i(\cdots)_d^{L^0}t^d$ is $(1-t)^{n-1}$.
\item[(iii)] If \textup{(An)} holds for $\psi$, then \textup{(C3)} and \textup{(C5)} hold.
\end{itemize}
\end{theorem}

\begin{proof}
By Proposition \ref{mult:prop:symglpq}\,(i), (ii) with $\delta=\iota=0$, (R1) and (G1)--(G7) hold, and
$\mathbb H^{-i}(\mathcal X,\mathcal K_d\otimes\varepsilon'^{-1})^{G_0}\cong\delta_{i,d}\Lambda^iR_{y_0}\otimes(\Ll_{y_0}\otimes\varepsilon'^{-1})^{S'_0}$, with
$S'_0=\{t_\epsilon:\epsilon\in\{\pm1\}^n\}$, $t_\epsilon$ acting on $f_{\pm a}$ by $\epsilon_a$, and $R_{y_0}\cong\CC^{n-1}$ (Lemma
\ref{mult:lem:symopen}\,(iii)). The element $t_\epsilon$ lies in $T_{y_0}$, and acts on $\Ll_{y_0}$, of weight $-\mu_K$ in adapted coordinates,
by $\prod_a\epsilon_a^{k_a}=(\prod_a\epsilon_a)^{k_1}$ (Lemma \ref{mult:lem:glparity}). It acts on $u_a$ and $v_a$ by $\epsilon_a$, so that
$\det_1(t_\epsilon)=\det_2(t_\epsilon)=\prod_a\epsilon_a$, and $\chi_\pi(t_\epsilon)=1$, $t_\epsilon$ lying in $\SO(2n)$; so
$\varepsilon'(t_\epsilon)=(\prod_a\epsilon_a)^{e_1+e_2}$. Hence $(\Ll_{y_0}\otimes\varepsilon'^{-1})^{S'_0}$ is $\CC$ if
$(-1)^{e_1+e_2}=(-1)^{k_1}$, and $0$ otherwise, and by Lemma \ref{mult:lem:symG7}, $d_r(\varepsilon)=0$ for $r\geq1$ and
$\dim\Hom_L(\tau,\varepsilon)=d_0(\varepsilon)$ is the stated number. Theorem \ref{mult:thm:A}\,(1) and Lemma \ref{mult:lem:graded}\,(iv) give (i),
and Theorem \ref{mult:thm:A}\,(2) gives (iii). For (ii), the stabilizer of $y_0$ in $L^0_\CC$ consists of the $t_\epsilon$ with $\prod_a\epsilon_a=1$,
which act trivially on $\Ll_{y_0}$; so Proposition \ref{mult:prop:symglpq}\,(ii) for $L^0_\CC$ gives
$\mathbb H^{-i}(\mathcal X,\mathcal K_d)^{L^0_\CC}\cong\delta_{i,d}\Lambda^iR_{y_0}$. By (R2) and \eqref{mult:eq:koszulhomology} the left hand side is the
space of $L^0_\CC$-invariants of the Koszul homology in (ii), and these are its $L^0$-invariants, $L^0$ being Zariski dense in $L^0_\CC$.
\end{proof}

By \cite[Theorem 5.1]{sun2019}, (An) holds for every $\psi$ which agrees with $\omega_\pi$ on the centre of $\lieg$ and satisfies
$(-1)^{e_1+e_2}=(-1)^{k_1}$; by (i) and the action of the centre both spaces of functionals vanish for all other $\psi$.

This is the example of section~\ref{mult:sec:core}. The open orbit has a finite stabilizer but $R_{y_0}\neq0$, so the
higher Koszul homology does not vanish, while the zeroth Koszul homology is concentrated in degree $0$. No machine
computation enters.

{\em Relation to the literature.} These results are known. Automatic continuity for symmetric pairs holds for all
characters by \cite[Theorem 1.1]{sun2019}, after van den Ban--Delorme and Brylinski--Delorme \cite{bandelorme1988},
\cite{brylinskidelorme1992}, whose written proofs treat the trivial character. Multiplicity at most one for continuous
functionals is due to Aizenbud and Gourevitch for the trivial character \cite[Theorem 8.2.4]{aizenbudgourevitch2009}, to
Chen and Sun for all but countably many characters \cite[Theorem B]{chensun2017}, and to Li and Xiao for all characters
\cite[Theorem 1.1]{lixiao2026} (see also \cite[Theorem 4.1 and Remark 4.2]{weng2026}). For characters
$\chi=\chi_1\otimes\chi_2$ with $\chi_1\chi_2=\det^w$, the existence of a non-zero continuous functional and its
non-vanishing on the bottom layer are given by \cite[Theorem 5.1]{sun2019}. The bound at the level of Harish-Chandra
modules is therefore a corollary of the literature. Theorem \ref{mult:thm:fj} gives a second proof, without automatic
continuity or invariant distributions; we include it as an example of Theorem A in the symmetric shape.

\subsection{The pairs \texorpdfstring{$(\GL_{2n+1},\GL_{n+1}\times\GL_n)$}{(GL(2n+1), GL(n+1) x GL(n))}}\label{mult:sec:caseodd}

Let $n\geq1$, and take $m=2n+1$, $p=n+1$ and $q=n$ in section~\ref{mult:sec:symglpq}, so that $\delta=0$ and $\iota=1$.
Then $G=\GL_{2n+1}(\RR)$, $H=\GL_{n+1}(\RR)\times\GL_n(\RR)$, $K=\Oo(2n+1)=\SO(2n+1)\times\{\pm{\bf1}_{2n+1}\}$ and
$L=\Oo(n+1)\times\Oo(n)$; the variety $\mathcal X_Q=\mathcal X$ is connected, $L'=L$ and $G_0=L_\CC$. Let $\pi$ be an
irreducible cohomological essentially tempered $(\lieg,K)$-module with bottom layer $\tau$, central character
$\omega_\pi$, and $\mu_K=(k_1,\dots,k_n)$ as in section~\ref{mult:sec:symglpq}. By Lemma \ref{mult:lem:glparity}, the
$k_a$ are odd, $k_a-k_{a+1}\geq2$ and $k_n\geq3$. The element $-{\bf1}_{2n+1}$ acts on $\pi$ by $\omega_\pi(-1)$ and
trivially on $\lies$. We use the standard coordinates of type $B_n$. Because the Dynkin diagram has no non-trivial
automorphism, highest weights of representations of $\SO(2n+1)$ do not depend on the choice of a maximal torus and a
positive system; since $-w_{0,K}=1$, the restriction of $\tau$ to $\SO(2n+1)$ is the irreducible representation
$V_{\mu_K}$ (Theorem \ref{mult:thm:hodge}\,(iv)). For a dominant weight $\nu$ and a $K$-module $E$ on which
$-{\bf1}_{2n+1}$ acts by a scalar, let $E[\nu]$ be the sum of the $K$-submodules of $E$ isomorphic to $V_\nu$ on
$\SO(2n+1)$; it is an isotypic component of $E$. Write $\omega_\pi=\omega_\pi^1|\cdot|^{(2n+1)w}$ with $w\in\CC$ and $\omega_\pi^1\in\{1,\sgn\}$, and
for $s\in\CC$ and $e_1,e_2\in\ZZ/2$ let
$$
\psi_s(h_1,h_2)\;=\;|\det h_1\det h_2|^w\,\sgn(\det h_1)^{e_1}\sgn(\det h_2)^{e_2}\,|\det h_1|^{ns}|\det h_2|^{-(n+1)s}.
$$
Then $\psi_s|_L=\det_1^{e_1}\det_2^{e_2}=\varepsilon$ for every $s$. A non-zero element of $\Hom_{\lieh,L}(\pi,\psi)$, for a continuous
character $\psi$ of $H$, forces $\psi$ to agree with $\omega_\pi$ on the centre of $\lieg$ and at $-{\bf1}_{2n+1}\in L$; for given $(e_1,e_2)$ with
$\varepsilon(-{\bf1}_{2n+1})=\omega_\pi(-1)$ the characters $\psi$ with these two properties and $\psi|_L=\varepsilon$ are the $\psi_s$.

\begin{theorem}\label{mult:thm:odd}
Let $n\geq1$, $\pi$, $\tau$ and $\psi_s$ be as above.
\begin{itemize}
\item[(i)] For every $s\in\CC$, $\pi=\tau+W_{\psi_s}(\pi)$, and $\dim\Hom_{\lieh,L}(\pi,\psi_s)\leq\dim\Hom_L(\tau,\varepsilon)$, which is $1$ if
$e_1+e_2$ is odd and $(-1)^{n+e_1}=\omega_\pi(-1)$, and $0$ otherwise; the same bound holds for $\Hom_H(\pi^\infty,\psi_s)$, and every
non-zero element of either space is non-zero on $\tau$.
\item[(ii)] If $s\neq0$, then $\Hom_{\lieh,L}(\pi,\psi_s)=\Hom_H(\pi^\infty,\psi_s)=0$.
\item[(iii)] If $e_1+e_2$ is odd and $(-1)^{n+e_1}=\omega_\pi(-1)$, then
$$
\dim\Hom_{\lieh,L}(\pi,\psi_0)=\dim\Hom_H(\pi^\infty,\psi_0)=1,
$$
every element of $\Hom_{\lieh,L}(\pi,\psi_0)$ is continuous and extends to an element of $\Hom_H(\pi^\infty,\psi_0)$, and the restriction maps
$\Hom_H(\pi^\infty,\psi_0)\to\Hom_{\lieh,L}(\pi,\psi_0)\to\Hom_L(\tau,\varepsilon)$ are isomorphisms of lines.
\end{itemize}
In particular $\Hom_{\lieh,L}(\pi,\psi_s)\neq0$ if and only if $s=0$, $e_1+e_2$ is odd and $(-1)^{n+e_1}=\omega_\pi(-1)$. Moreover:
\begin{itemize}
\item[(iv)] for $m=p+q$ with $q\geq1$ and $p-q\geq2$, every irreducible cohomological essentially tempered $(\lieg,K)$-module $\pi$ of
$\GL_m(\RR)$ and every continuous character $\psi$ of $\GL_p(\RR)\times\GL_q(\RR)$, $\Hom_{\lieh,L}(\pi,\psi)=\Hom_H(\pi^\infty,\psi)=0$.
\end{itemize}
\end{theorem}

The proof occupies the rest of this section. Part (i) is Theorem A; part (iii) needs a construction of one continuous functional,
and part (ii) a relation on the bottom layer which holds at $s=0$ and fails for $s\neq0$.

{\em Part (i).} By Proposition \ref{mult:prop:symglpq}\,(i), (ii), (R1) and (G1)--(G7) hold, for every $s$, and
$\mathbb H^{-i}(\mathcal X,\mathcal K_d\otimes\varepsilon'^{-1})^{G_0}\cong\delta_{i,d}\Lambda^iR_{y_0}\otimes(\Ll_{y_0}\otimes\varepsilon'^{-1})^{S'_0}$, where
$S'_0$ is generated by the elements $t_\epsilon\in T_{y_0}$, $\epsilon\in\{\pm1\}^n$, acting on $f_{\pm a}$ by $\epsilon_a$ and fixing $f_0$, and
by $-{\bf1}_{2n+1}$ (Lemma \ref{mult:lem:symopen}\,(iii)), and $R_{y_0}\cong\CC^n$. The element $t_\epsilon$ acts on $\Ll_{y_0}$, of weight
$-\mu_K$ in adapted coordinates, by $\prod_a\epsilon_a^{k_a}=\prod_a\epsilon_a$, the $k_a$ being odd; it acts on $u_a$ and $v_a$ by $\epsilon_a$
and fixes $u_0$, so that $\det_1(t_\epsilon)=\det_2(t_\epsilon)=\prod_a\epsilon_a$, and $\chi_\pi(t_\epsilon)=1$; so
$\varepsilon'(t_\epsilon)=(\prod_a\epsilon_a)^{e_1+e_2}$. The element $-{\bf1}_{2n+1}$ acts trivially on $\mathcal X$; it acts on $\Ll$ by a
$K_\CC$-equivariant automorphism, which is a scalar, $\mathcal X$ being connected, and this scalar is that by which it acts on
$\Gamma(\mathcal X,\Ll)=\tau\otimes\chi_\pi^{-1}$, i.\,e.\ $\omega_\pi(-1)\chi_\pi(-1)^{-1}$; and
$\varepsilon'(-{\bf1}_{2n+1})=\varepsilon(-{\bf1}_{2n+1})\chi_\pi(-1)^{-1}$. Hence $(\Ll_{y_0}\otimes\varepsilon'^{-1})^{S'_0}$ is $\CC$ if $e_1+e_2$
is odd and $\varepsilon(-{\bf1}_{2n+1})=\omega_\pi(-1)$, and $0$ otherwise; and for $e_1+e_2$ odd,
$\varepsilon(-{\bf1}_{2n+1})=(-1)^{(n+1)e_1+ne_2}=(-1)^{n(e_1+e_2)+e_1}=(-1)^{n+e_1}$. By Lemma \ref{mult:lem:symG7}, $d_r(\varepsilon)=0$ for
$r\geq1$, and $\dim\Hom_L(\tau,\varepsilon)=d_0(\varepsilon)$ is the stated number. Theorem \ref{mult:thm:A}\,(1), applied to every $\psi_s$, and
Lemma \ref{mult:lem:graded}\,(iv) give (i).

The stabilizer of $y_0$ in $L^0_\CC$ consists of the $t_\epsilon$ with $\prod_a\epsilon_a=1$, which act trivially on $\Ll_{y_0}$; so, as in the
proof of Theorem \ref{mult:thm:fj}\,(ii), the $L^0$-invariants of the Koszul homology are $\Lambda^i\CC^n$ in degree $d=i$, and the
invariant Euler characteristic is $(1-t)^n$. This is not used below.

{\em Part (iv).} By Proposition \ref{mult:prop:symglpq}\,(iii) and Lemma \ref{mult:lem:symG7}, $d_r(\varepsilon)=0$ for every $r\geq0$, and
Lemma \ref{mult:lem:graded}\,(i) gives the vanishing.

{\em The inducing data.} For $l\geq2$, let $D_l$ be the discrete series representation of $\GL_2(\RR)$ with central
character $\sgn^l$ whose $\Oo(2)$-types are the $U_k$ ($k\geq l$, $k\equiv l\bmod2$), each with multiplicity one, where
$U_k$ is the two-dimensional irreducible representation of $\Oo(2)$ with $\SO(2)$-weights $\pm k$. We write $\ind$ for
normalized smooth parabolic induction, with $f(xg)=\delta_P(x)^{1/2}\varkappa(x)f(g)$ for $x$ in the standard upper block
triangular parabolic subgroup $P$; here $\delta_P(x)=|\det\Ad(x)|_{\lien_P}|$ and $\lien_P$ is the Lie algebra of the
unipotent radical of $P$. A function $\phi$ on a unimodular group $H_1$ with $\phi(xh)=\delta_Q(x)\phi(h)$ for a
parabolic subgroup $Q$ of $H_1$ has an $H_1$-invariant integral over $Q\backslash H_1$, which is compact.

\begin{lemma}\label{mult:lem:oddinduced}
Assume $w=0$. There are integers $l_1,\dots,l_n\geq2$ and $\eta\in\ZZ/2$ such that $\pi^\infty\cong\ind_P^G(D_{l_1}\otimes\cdots\otimes
D_{l_n}\otimes\sgn^\eta)$, $P=P_{2,\dots,2,1}$. For every such presentation, $(l_1,\dots,l_n)$ is a permutation of $\mu_K$; in particular the
$l_a$ are odd, distinct and $\geq3$, and $\omega_\pi(-1)=(-1)^{n+\eta}$.
\end{lemma}

\begin{proof}
By (D) and the paragraph following it, $\pi^\infty$ is induced from $n$ discrete series representations of $\GL_2(\RR)$
and a character of $\GL_1(\RR)$, twisted by one character $|\det|^t$, since the infinitesimal character is integral up to
the central twist. A discrete series representation of $\GL_2(\RR)$ is a $D_l$ twisted by a character of $\det$, and as
the central character of $\pi$ is $\pm$-valued for $w=0$, the twists are trivial. Reordering the inducing data gives
isomorphic representations, since they are irreducible and have the same infinitesimal character up to permutation
\cite[Theorem 1\,(c), p.~400, and p.~401]{knapp1994} (Knapp's $D_l$ is our $D_{l+1}$). By uniqueness of the
Casselman--Wallach globalization, we may therefore take the factor $\GL_1(\RR)$ last. Then $\omega_\pi(-1)=(-1)^{\sum_al_a+\eta}$.

Let $\varkappa=D_{l_1}\otimes\cdots\otimes D_{l_n}\otimes\sgn^\eta$ and $K_P=K\cap P=\Oo(2)^n\times\Oo(1)$, block diagonal. By Frobenius
reciprocity a $K$-type $U$ occurs in $\pi$ with the multiplicity $\dim\Hom_{K_P}(U,\varkappa)$, and the $K_P$-types of $\varkappa$ are the
$U_{k_1'}\boxtimes\cdots\boxtimes U_{k'_n}\boxtimes\sgn^\eta|_{\Oo(1)}$, $k'_a\geq l_a$, $k'_a\equiv l_a\bmod2$. Let $T_P=\SO(2)^n\subseteq K_P$, with
the coordinates of the blocks, a maximal torus of $\SO(2n+1)$, and $l^*$ the decreasing rearrangement of $(l_1,\dots,l_n)$; for a weight
$a$ let $a^*$ be the decreasing rearrangement of $(|a_1|,\dots,|a_n|)$, which is the dominant element of the orbit of $a$ under the Weyl
group, the signed permutations. For a weight $\nu$ put $\Sigma_i(\nu)=\sum_{k\leq i}\nu_k$; for a dominant $\nu$ and a weight $a$ of $V_\nu$,
$\nu-a^*$ is a sum of positive roots $e_i\pm e_j$, $i<j$, and $e_i$, so that $\Sigma_i(a^*)\leq\Sigma_i(\nu)$ for all $i$.

As $\tau\subseteq\pi$, $\Hom_{K_P}(\tau,\varkappa)\neq0$, so that $\tau\cong V_{\mu_K}$ has a $T_P$-weight $a$ with $|a_k|\geq l_k$ for all $k$;
then $a^*_k\geq l^*_k$ for all $k$, and $\Sigma_i(\mu_K)\geq\Sigma_i(a^*)\geq\Sigma_i(l^*)$. Conversely, let $E\subseteq V_{l^*}$ be the sum of
the weight spaces of the weights $(\pm l_1,\dots,\pm l_n)$, which are extremal, of multiplicity one and pairwise distinct, the $l_a$ being
non-zero. The group $N_P=K_P\cap\SO(2n+1)$ normalizes $T_P$ and acts on $X^*(T_P)$ by the sign changes, so that $E$ is $N_P$-stable; $N_P/T_P$ acts
simply transitively on its $2^n$ weights, so that $E$ is induced from the character $(l_1,\dots,l_n)$ of $T_P$ and irreducible. The
restriction of $\varkappa_0=U_{l_1}\boxtimes\cdots\boxtimes U_{l_n}\boxtimes\sgn^\eta|_{\Oo(1)}$ to $N_P$ has the same dimension and contains this
character, hence is isomorphic to $E$. As $K_P=N_P\times\{\pm{\bf1}_{2n+1}\}$, the $K$-type $U$ which is $V_{l^*}$ on $\SO(2n+1)$ and on which
$-{\bf1}_{2n+1}$ acts by its scalar on $\varkappa_0$ satisfies $\Hom_{K_P}(U,\varkappa_0)\neq0$, and $\varkappa_0$ is a $K_P$-type of $\varkappa$; so $U$
occurs in $\pi$. By Theorem \ref{mult:thm:realization}\,(iii), (iv) and condition (c) in the paragraph following it, for $m$ odd $\pi\otimes\chi_\pi^{-1}=\pi^0$, and its
$\SO(2n+1)$-types have highest weights $\mu_K+\sum_\beta n_\beta\beta$, $n_\beta\in\NN$, $\beta\in\Delta(\lieu\cap\lies)$, the $2e_i$, $e_i\pm e_j$,
$i<j$, and $e_i$ ($-w_{0,K}=1$); so $\Sigma_i(l^*)\geq\Sigma_i(\mu_K)$ for all $i$. Hence $l^*=\mu_K$, and the rest follows from Lemma
\ref{mult:lem:glparity}.
\end{proof}

{\em Existence at $s=0$.}

\begin{lemma}\label{mult:lem:oddlinear}
Let $n\geq1$, $l_1,\dots,l_n\geq3$ odd, $\Pi^\infty=\ind_{P_{2,\dots,2}}^{\GL_{2n}(\RR)}(D_{l_1}\otimes\cdots\otimes D_{l_n})$, $\RR^{2n}=U'\oplus U''$ with
$\dim U'=\dim U''=n$, $H'=\GL(U')\times\GL(U'')$, $e_1+e_2$ odd, $u\in\RR$ with $|u|<1$, and
$$
\chi_u(A,D)\;=\;\sgn(\det A)^{e_1}\sgn(\det D)^{e_2}|\det A|^u|\det D|^{-u},\qquad(A,D)\in H'.
$$
Then there is a non-zero continuous linear form $\Lambda'$ on $\Pi^\infty$ with $\Lambda'(\Pi(h)v)=\chi_u(h)\Lambda'(v)$ for $h\in H'$.
\end{lemma}

\begin{proof}
Induction on $n$. For $n=1$, $\Pi^\infty=D_{l_1}^\infty$, and $H'$ is the diagonal torus in a basis $a_1\in U'$, $b_1\in U''$. In the
Whittaker model put
$$
\Lambda'(W)\;=\;\int_{\RR^\times}W(\diag(a,1))\,\sgn(a)^{e_1}|a|^{-u}\,d^\times a.
$$
As $W(\diag(a,1)\diag(t_1,t_2))=\sgn(t_2)W(\diag(at_1/t_2,1))$, $D_{l_1}$ having the central character $\sgn$, the substitution
$b=at_1/t_2$ gives $\Lambda'(\Pi(t)W)=\sgn(t_1)^{e_1}\sgn(t_2)^{e_1+1}|t_1/t_2|^u\Lambda'(W)$, which is $\chi_u(t)\Lambda'(W)$, as $e_2\equiv
e_1+1$. The integral is the zeta integral of $W$ at $\frac12-u$ for the character $\sgn^{e_1}$, that is, the integral $\Psi(s,W,W')$ of
\cite[(2.4)]{jacquet2009} for $(n,n')=(2,1)$ and $s=\frac12-u$. It converges for $\mathrm{Re}\,s\gg0$ and extends to a meromorphic
function of $s$ which is a holomorphic multiple of $L(s,D_{l_1}\otimes\sgn^{e_1})=\Gamma_\CC(s+\frac{l_1-1}2)$
\cite[Theorem 2.1\,(ii)]{jacquet2009}, hence is holomorphic at $s=\frac12-u$, $|u|<1$, as $l_1\geq3$; and $W\mapsto\Psi(s,W,W')$ is a continuous
linear form on $D_{l_1}^\infty$ for each $s$ outside the poles \cite[Theorem 2.3\,(i)]{jacquet2009}. We take $\Lambda'$ to be this
continuation. The relation $\Lambda'(\Pi(t)W)=\chi_u(t)\Lambda'(W)$ holds for $\mathrm{Re}\,s\gg0$ by the substitution above, hence for all
$s$ by continuation. It is non-zero: for a vector $W$ of weight $l_1$, resp.\ $-l_1$, of the minimal $\Oo(2)$-type, $W(\diag(a,1))$ is, up to a
non-zero scalar, $|a|^{l_1/2}e^{-2\pi|a|}$ on one half line and $0$ on the other \cite[\S5]{jacquetlanglands1970}, for the standard additive character, so that
the integral converges for $|u|<1$ and is, up to sign and this scalar, $(2\pi)^{-(\frac{l_1}2-u)}\Gamma(\frac{l_1}2-u)\neq0$.

For $n\geq2$ write $\Pi^\infty=\ind_{P_{2,2n-2}}(D_{l_1}\otimes\Pi'^\infty)$ by induction in stages, $\Pi'^\infty$ the representation of
$\GL_{2n-2}(\RR)$ attached to $l_2,\dots,l_n$. Let $V'=\RR a_1\oplus\RR b_1$ with $a_1\in U'$, $b_1\in U''$ non-zero, $P_{V'}$ its stabilizer,
and $g_{V'}\in\GL_{2n}(\RR)$ with $g_{V'}P_{2,2n-2}g_{V'}^{-1}=P_{V'}$. An element of $H'$ preserves $V'$ if and only if it preserves $\RR a_1$
and $\RR b_1$, so that $Q=H'\cap P_{V'}=P_{1,n-1}(U')\times P_{1,n-1}(U'')$, and the orbit of $P_{2,2n-2}g_{V'}^{-1}$ under right translation
by $H'$ is $P_{2,2n-2}g_{V'}^{-1}H'\cong Q\backslash H'$, which is compact, hence closed. The Levi image of $h\in Q$ is
$(\diag(\alpha,\beta),(A',D'))\in\GL(V')\times\GL(\RR^{2n}/V')$, $\alpha$, $\beta$ the eigenvalues on $a_1$, $b_1$, and $A'$, $D'$ the actions
on $U'/\RR a_1$, $U''/\RR b_1$, and
$$
\delta_{P_{V'}}(h)^{1/2}\;=\;|\alpha\beta|^{n-1}|\det A'\det D'|^{-1}\;=\;\delta_{P_{1,n-1}}(\alpha,A')\,\delta_{P_{1,n-1}}(\beta,D')\;=\;\delta_Q(h).
$$
Moreover $\chi_u(h)$ is the product of the character $\chi_u$ of the diagonal torus of $\GL(V')$ at $\diag(\alpha,\beta)$ and of the
character $\chi_u$ for $n-1$ at $(A',D')$. Let $\Lambda'_1$ be the form of the case $n=1$ on $D_{l_1}^\infty$, $\Lambda''$ that given by
induction on $\Pi'^\infty$, and
$$
\Lambda'(f)\;=\;\int_{Q\backslash H'}(\Lambda'_1\otimes\Lambda'')\big(f(g_{V'}^{-1}h)\big)\,\chi_u(h)^{-1}\,dh.
$$
The integrand transforms under $Q$ by $\delta_{P_{V'}}^{1/2}=\delta_Q$, so that $\Lambda'$ is defined, and it is $\chi_u$-equivariant. It is
continuous, the domain of integration being compact and $\Lambda'_1\otimes\Lambda''$ continuous on the completed projective tensor
product. It is non-zero: let $v$ be a vector of the inducing representation with $(\Lambda'_1\otimes\Lambda'')(v)=1$, $\phi\geq0$ a
non-zero function in $C_c^\infty(H')$, and $F(g_{V'}^{-1}h)=\int_Q\phi(xh)\chi_u(xh)\delta_{P_{V'}}(x)^{-1/2}\varkappa'(x)^{-1}v\,d_rx$ on the
closed orbit, $\varkappa'$ the inducing representation transported to $P_{V'}$ and $d_rx$ a right Haar measure of $Q$; $F$ has the
equivariance of the induced representation, and extends to an element $f$ of $\Pi^\infty$, the orbit being closed. Then
$(\Lambda'_1\otimes\Lambda'')(f(g_{V'}^{-1}h))\chi_u(h)^{-1}=\int_Q\phi(xh)\delta_Q(x)^{-1}d_rx$, a continuous function on $H'$ which is
$\geq0$ and not identically $0$; so $\Lambda'(f)>0$, the invariant measure on $Q\backslash H'$ being positive with full support.
\end{proof}

\begin{proposition}\label{mult:prop:oddexistence}
Let $e_1+e_2$ be odd and $(-1)^{n+e_1}=\omega_\pi(-1)$. Then there is a non-zero continuous linear form $\Lambda$ on $\pi^\infty$ with
$\Lambda(\pi(h)v)=\psi_0(h)\Lambda(v)$ for $h\in H$; that is, \textup{(An)} holds for $\psi_0$.
\end{proposition}

\begin{proof}
Twisting $\pi$ by $|\det|^{-w}$ and $\psi_0$ by the restriction of $|\det|^{-w}$ to $H$, we may assume $w=0$. By Lemma
\ref{mult:lem:oddinduced}, $\pi^\infty\cong\ind_P^G(D_{l_1}\otimes\cdots\otimes D_{l_n}\otimes\sgn^\eta)$ with $l_a\geq3$ odd and
$\omega_\pi(-1)=(-1)^{n+\eta}$, so that the sign condition says $\eta=e_1$. By induction in stages
$\pi^\infty\cong\ind_{P_{2n,1}}^G(\Pi\otimes\sgn^\eta)$, $\Pi$ as in Lemma \ref{mult:lem:oddlinear}. Let $U'_1\subseteq U_1$ be a hyperplane,
$u_0\in U_1\smallsetminus U'_1$, $W=U'_1\oplus U_2$, $P_W$ its stabilizer and $g_W$ with $g_WP_{2n,1}g_W^{-1}=P_W$. An element $h=(h_1,h_2)$
of $H$ preserves $W$ if and only if $h_1U'_1=U'_1$, so that $Q=H\cap P_W=P_{n,1}(U_1)\times\GL(U_2)$, with
$h_1=\left(\begin{smallmatrix}A&b\\0&c\end{smallmatrix}\right)$ in the decomposition $U_1=U'_1\oplus\RR u_0$, and the orbit
$P_{2n,1}g_W^{-1}H\cong Q\backslash H$ is compact, hence closed. The Levi image of $h\in Q$ is $(A\oplus h_2,c)\in\GL(W)\times\GL_1$, and
$\delta_{P_W}(g,c)=|\det g||c|^{-2n}$, $\delta_Q(h)=|\det A||c|^{-n}$, so that
$$
\delta_{P_W}(h)^{-1/2}\delta_Q(h)\;=\;|\det A|^{1/2}|\det h_2|^{-1/2},
$$
the powers of $|c|$ cancelling. For $\Lambda(f)=\int_{Q\backslash H}\Lambda'(f(g_W^{-1}h))\psi_s(h)^{-1}dh$ to be defined we need, for $h\in Q$,
$$
\sgn(c)^\eta\,\Lambda'\circ\Pi(A\oplus h_2)\;=\;\psi_s(h)\,|\det A|^{1/2}|\det h_2|^{-1/2}\,\Lambda'.
$$
The component in $c$ reads $\sgn(c)^\eta=\sgn(c)^{e_1}|c|^{ns}$ for all $c\in\RR^\times$, which holds as $s=0$ and $\eta=e_1$. The remaining
condition is that of Lemma \ref{mult:lem:oddlinear} with $u=\frac12$, the signs $(e_1,e_2)$, $U'=U'_1$ and $U''=U_2$. With $\Lambda'$ from the
lemma, $\Lambda$ is defined, $\psi_0$-equivariant, continuous and non-zero, by the arguments of the proof of the lemma.
\end{proof}

No automatic continuity theorem is used. The construction uses only the closed orbit $P_{2n,1}g_W^{-1}H$, and the forcing of $s=0$ and
$\eta=e_1$ comes from the action of $c$ on the normal direction $u_0$; it says nothing about $\psi_s$ for $s\neq0$, to which the other
$H$-orbits on $P_{2n,1}\backslash G$ could contribute.

{\em Vanishing for $s\neq0$.} We use highest weight theory for the compact symmetric pair $(\SO(2n+1),L^1)$, where
$L^1=L\cap\SO(2n+1)=\mathrm S(\Oo(n+1)\times\Oo(n))$, with respect to a maximal torus on which $\sigma$ acts by $-1$.
Let $u_1,\dots,u_n,u_0$, $v_1,\dots,v_n$ and $f_{\pm a}$, $f_0$ be as in Lemma \ref{mult:lem:symopen}. Let
$T_A\subseteq\SO(2n+1)$ be the torus of rotations in the planes $\langle u_a,v_a\rangle$, whose complexification is
$T_{y_0}$, and write $e_a$ for the weight of $f_a$. By Lemma \ref{mult:lem:symopen}\,(i), $\sigma$ acts on $T_A$ by
inversion. We take the $e_a\pm e_b$, $a<b$, and the $e_a$ as positive roots of $\liek$, so that their root spaces span
$\lien_A=\lieu_{y_0}\cap\liek$, and put $\lieb_A=\liet_{A,\CC}\oplus\lien_A=\lieb_{y_0}\cap\liek$. Set
$\lies_0=\lies\cap\liesl_{2n+1}$, so that $\lies=\CC{\bf1}_{2n+1}\oplus\lies_0$ and $\lies_0\cong V_{2e_1}$. Its weights
are $0$, with multiplicity $n$, and the elements of $\Delta_n\cup-\Delta_n$, where
$\Delta_n=\Delta(\lieu_{y_0}\cap\lies)$ consists of the $2e_a$, the $e_a\pm e_b$, $a<b$, and the $e_a$. Let
$\lies_0^{\geq0}=\lieb_{y_0}\cap\lies_0$, the sum of the weight spaces of $0$ and of $\Delta_n$; it is $\lieb_A$-stable.
The group $T_A[2]=\{t\in T_A:t^2=1\}$ consists of the elements $t_\epsilon$ of Lemma \ref{mult:lem:symopen}\,(iii) with
$\epsilon_0=1$, and lies in $L^1$. Since $t_\epsilon$ acts on a vector of weight $\sum_ba_be_b$ by
$\prod_b\epsilon_b^{a_b}$, the space $\lies_0^{T_A[2]}$ of fixed vectors is the sum of the weight spaces of $0$ and
$\pm2e_a$, of dimension $3n$. On $L^1$, $\det_1\det_2=1$. For a dominant weight $\kappa$, let
$w^*_\kappa\in V_\kappa^*$ be a highest weight vector for $\lieb_A$ of weight $\kappa$; since $-1$ lies in the Weyl
group, it is non-zero exactly on the lowest weight line of $V_\kappa$. For a finite-dimensional representation $E$ of
$\SO(2n+1)$, put $\ev_E=\mathrm{id}_E\otimes w^*_\kappa:E\otimes V_\kappa\to E$.

\begin{lemma}\label{mult:lem:oddiwasawa}
$\liek=\liel\oplus\lieb_A$, and $U(\liek)=U(\lieb_A)U(\liel)$. In particular $U(\liek)x=U(\lieb_A)x$ for every vector $x$ annihilated by $\liel$ in a
$\liek$-module.
\end{lemma}

\begin{proof}
An element of $\liel\cap\lieb_A$ is a $\sigma$-fixed element of $\lieb_{y_0}$, hence lies in $\lieb_{y_0}\cap\sigma\lieb_{y_0}=\liec_{y_0}$ (Lemma
\ref{mult:lem:symopen}\,(i), $\delta=0$), and in $\liec_{y_0}\cap\liek=\liet_{A,\CC}$, on which $\sigma=-1$; so $\liel\cap\lieb_A=0$. As $\dim\liel=n^2$,
$\dim\lieb_A=n^2+n$ and $\dim\liek=n(2n+1)$, the sum is $\liek$. The second assertion follows by Poincar\'e--Birkhoff--Witt.
\end{proof}

\begin{lemma}\label{mult:lem:oddhw}
Let $E$ be a finite-dimensional representation of $\SO(2n+1)$ and $\kappa$ a dominant weight.
\begin{itemize}
\item[(i)] $\ev_E$ is injective on the subspace of $E\otimes V_\kappa$ annihilated by $\liel$.
\item[(ii)] Let $E'\subseteq E$ be a $\lieb_A$-stable subspace and $x\in E\otimes V_\kappa$ annihilated by $\liel$ with $\ev_E(x)\in E'$. If the
component of $x$ in $(E\otimes V_\kappa)[\nu]$ is non-zero, then $\kappa-\nu$ is a $T_A$-weight of $E'$.
\end{itemize}
\end{lemma}

\begin{proof}
For $Y\in\lieb_A$, $Yw^*_\kappa=\kappa(Y)w^*_\kappa$, $\kappa$ being extended by $0$ on $\lien_A$, so that
$$
\ev_E(Yy)\;=\;Y\ev_E(y)-\kappa(Y)\ev_E(y)\qquad(y\in E\otimes V_\kappa,\ Y\in\lieb_A).
$$
In particular $\ev_E$ maps vectors of weight $\omega$ to vectors of weight $\omega+\kappa$, and $\ev_E(U(\lieb_A)y)$ lies in the
$\lieb_A$-submodule of $E$ generated by $\ev_E(y)$. If $W\subseteq E\otimes V_\kappa$ is $\SO(2n+1)$-stable and $\ev_E(W)=0$, then $W=0$: for
$w\in W$ and $k\in\SO(2n+1)$, $0=\ev_E(k^{-1}w)=k^{-1}\big((\mathrm{id}_E\otimes kw^*_\kappa)(w)\big)$, and the $kw^*_\kappa$ span $V_\kappa^*$.
(i) Let $x$ be annihilated by $\liel$, and $W=U(\liek)x$, which is $U(\lieb_A)x$ by Lemma \ref{mult:lem:oddiwasawa}; it is
$\SO(2n+1)$-stable, the group being connected. If $\ev_E(x)=0$, then $\ev_E(W)=0$, so that $W=0$ and $x=0$. (ii) With $W$ as in (i),
$\ev_E(W)\subseteq E'$. The component of $x$ in $(E\otimes V_\kappa)[\nu]$ is the image of $x$ under an $\SO(2n+1)$-equivariant projection,
so that it lies in $W$, and $W$ contains a subrepresentation $V\cong V_\nu$. Then $\ev_E(V)\neq0$. Let $v_-\in V$ be a lowest weight vector;
its weight is $-\nu$, and $V=U(\lien_A)v_-$, so that $\ev_E(v_-)\neq0$ by the displayed identity. It lies in $E'$ and has the weight
$\kappa-\nu$.
\end{proof}

\begin{lemma}\label{mult:lem:oddspherical}
Let $\nu$ be a dominant weight.
\begin{itemize}
\item[(i)] If $0\neq v\in V_\nu$ and $xv=\det_2(x)v$ for all $x\in L^1$, then $\langle w^*_\nu,v\rangle\neq0$, and every $\nu_a$ is odd.
\item[(ii)] If every $\nu_a$ is odd, there is such a vector $v$, and it is unique up to a scalar.
\end{itemize}
\end{lemma}

\begin{proof}
(i) $v$ is annihilated by $\liel$, so that $\langle w^*_\nu,v\rangle\neq0$ by Lemma \ref{mult:lem:oddhw}\,(i) for $E=\CC$. For $t_\epsilon\in
T_A[2]$, $t_\epsilon=t_\epsilon^{-1}$ acts on $w^*_\nu$ by $\prod_a\epsilon_a^{\nu_a}$, so that
$\prod_a\epsilon_a^{\nu_a}\langle w^*_\nu,v\rangle=\langle w^*_\nu,t_\epsilon v\rangle=\det_2(t_\epsilon)\langle w^*_\nu,v\rangle$, and
$\det_2(t_\epsilon)=\prod_a\epsilon_a$. Hence every $\nu_a$ is odd.

(ii) Uniqueness follows from (i): for two such vectors $v$, $v'$ the vector $\langle w^*_\nu,v'\rangle v-\langle w^*_\nu,v\rangle v'$ is
annihilated by $w^*_\nu$, hence $0$. For existence, let $v'\in V_{\nu'}$ and $v''\in V_{\nu''}$ be non-zero vectors on which $L^1$ acts by
characters $\chi'$, $\chi''$, with $\langle w^*_{\nu'},v'\rangle\neq0\neq\langle w^*_{\nu''},v''\rangle$, and $\mathrm{p}$ the
$\SO(2n+1)$-equivariant projection of $V_{\nu'}\otimes V_{\nu''}$ onto its component of highest weight $\nu'+\nu''$, which occurs once. Then
$L^1$ acts on $\mathrm{p}(v'\otimes v'')$ by $\chi'\chi''$, and $w^*_{\nu'}\otimes w^*_{\nu''}$, which spans the weight space of the weight
$\nu'+\nu''$ of the dual, lies in the image of the transpose of $\mathrm{p}$, so that it is $w^*_{\nu'+\nu''}$ up to a non-zero scalar and
$\langle w^*_{\nu'}\otimes w^*_{\nu''},\mathrm{p}(v'\otimes v'')\rangle=\langle w^*_{\nu'},v'\rangle\langle w^*_{\nu''},v''\rangle\neq0$. Let
$\beta_j$ be the form induced by $\beta$ on $\Lambda^j\CC^{2n+1}$, by which we identify the representations below with their duals, and
$P_1$ the orthogonal projection onto $U_{1,\CC}$. The representation $\Lambda^n\CC^{2n+1}\cong V_{e_1+\cdots+e_n}$ contains
$v_1\wedge\cdots\wedge v_n$, on which $L^1$ acts by $\det_2$, and its highest weight vector $f_1\wedge\cdots\wedge f_n$ pairs with it to
$\det(\beta(f_a,v_b))=(\sqrt{-1}/\sqrt2)^n$. For $1\leq j\leq n$ let $V\subseteq\mathrm{Sym}^2(\Lambda^j\CC^{2n+1})$ be the component of
highest weight $2(e_1+\cdots+e_j)$, generated by $(f_1\wedge\cdots\wedge f_j)^2$, and $q_j(\omega)=\beta_j(\Lambda^jP_1\omega,\Lambda^jP_1\omega)$.
The quadratic form $q_j$ is $L^1$-invariant, so that its restriction to $V$ is an $L^1$-invariant vector of $V^*\cong V_{2(e_1+\cdots+e_j)}$,
and on the highest weight vector $(f_1\wedge\cdots\wedge f_j)^2$ of $V$ it takes the value
$q_j(f_1\wedge\cdots\wedge f_j)=\det(\beta(P_1f_a,P_1f_b))_{a,b\leq j}=2^{-j}$. Every $\nu$ with odd $\nu_a$ is
$$
\nu\;=\;(1,\dots,1)+\textstyle\sum_{j=1}^n\frac{\nu_j-\nu_{j+1}}2\cdot2(e_1+\cdots+e_j),\qquad\nu_{n+1}=1,
$$
with non-negative integer coefficients, and the product step, applied repeatedly to these vectors, gives a vector on which $L^1$ acts by
$\det_2$.
\end{proof}

Part (ii) is the existence half of the Cartan--Helgason theorem for $(\SO(2n+1),L^1)$ and the character $\det_2$, proved
here directly. Now let $e_1+e_2$ be odd and $(-1)^{n+e_1}=\omega_\pi(-1)$, so that $\Hom_L(\tau,\varepsilon)$ is spanned
by an element $\mu_\tau\neq0$ by part (i). Since $\tau$ is $V_{\mu_K}$ on $\SO(2n+1)$, we set
$\ev=\ev_{\lies_0}:\lies_0\otimes\tau\to\lies_0$ for $\kappa=\mu_K$ and write $w^*=w^*_{\mu_K}$. Put
$Y_\psi=\diag(n{\bf1}_{U_1},-(n+1){\bf1}_{U_2})$, and define
$$
\mathcal V_\varepsilon\;=\;(\lies_0\otimes\tau)^{(L,\varepsilon)},
$$
the space of vectors on which $L$ acts by $\varepsilon$.

\begin{lemma}\label{mult:lem:oddX}\leavevmode
\begin{itemize}
\item[(i)] $\ev$ restricts to an isomorphism $\mathcal V_\varepsilon\to\lies_0^{T_A[2]}$, so that $\dim\mathcal V_\varepsilon=3n$, and $\mathcal V_\varepsilon$
lies in the sum of $(\lies_0\otimes\tau)[\mu_K]$ and the $(\lies_0\otimes\tau)[\mu_K\pm2e_a]$, $1\leq a\leq n$.
\item[(ii)] The space $\tau^{(L,\varepsilon)}$ is a line $\CC v_\varepsilon$, and $\langle w^*,v_\varepsilon\rangle\neq0\neq\mu_\tau(v_\varepsilon)$. If
$x\in\mathcal V_\varepsilon$ and $\ev(x)\in\lieh\cap\lies_0$, then $x\in(\lieh\cap\lies_0)\otimes\tau$ and, with
$\ell_\psi(Y\otimes v)=\tr(YY_\psi)\mu_\tau(v)$ on $(\lieh\cap\lies)\otimes\tau$,
$$
\ell_\psi(x)\;=\;\tr(\ev(x)Y_\psi)\,\frac{\mu_\tau(v_\varepsilon)}{\langle w^*,v_\varepsilon\rangle}.
$$
\end{itemize}
\end{lemma}

\begin{proof}
We have $L=L^1\times\{\pm{\bf1}_{2n+1}\}$, $\varepsilon=\det_2^{e_1+e_2}=\det_2$ on $L^1$, and $\varepsilon(-{\bf1}_{2n+1})=(-1)^{n+e_1}=\omega_\pi(-1)$.
As $-{\bf1}_{2n+1}$ acts on $\tau$ and on $\lies_0\otimes\tau$ by $\omega_\pi(-1)$, the $(L,\varepsilon)$-vectors in $\tau$, in $\lies_0\otimes\tau$ and in
each $(\lies_0\otimes\tau)[\nu]$ are the vectors on which $L^1$ acts by $\det_2$. The $k_a$ are odd, $k_a-k_{a+1}\geq2$ and $k_n\geq3$, so that
the $\mu_K\pm2e_a$ are dominant.

{\em Multiplicities.} Let $\rho_K=(n-\frac12,\dots,\frac12)$ and $c=\mu_K+\rho_K$, so that $c_a-c_{a+1}=k_a-k_{a+1}+1\geq3$ and
$c_n=k_n+\frac12\geq\frac72$. By Brauer's formula in the form of Klimyk \cite[\S24, Exercise 9]{humphreys1972}, the multiplicity of $V_\nu$ in
$\lies_0\otimes V_{\mu_K}$ is $\sum_w\sgn(w)\,\mathrm{m}(w(\nu+\rho_K)-c)$, $w$ running through the Weyl group and $\mathrm{m}(\omega)$ being the
multiplicity of the weight $\omega$ in $\lies_0$; the weights of $\lies_0$ have coordinates in $\{0,\pm1,\pm2\}$. Let $\nu\in\{\mu_K,\mu_K\pm2e_a\}$,
$c'=\nu+\rho_K$, so that $c'$ and $c$ differ at most in the coordinate $a$, and $w\neq1$, $(wc')_k=\eta_kc'_{\varpi(k)}$ with signs $\eta_k$ and a
permutation $\varpi$. If some $\eta_k=-1$, then $|(wc')_k-c_k|=c'_{\varpi(k)}+c_k\geq\frac32+\frac72$. Otherwise $\varpi\neq1$; if
$\varpi(a)\neq a$, then $|(wc')_a-c_a|=|c_{\varpi(a)}-c_a|\geq3$, and if $\varpi(a)=a$, then $|(wc')_k-c_k|=|c_{\varpi(k)}-c_k|\geq3$ for every $k$
with $\varpi(k)\neq k$. So only $w=1$ contributes: $\tau$ occurs in $\lies_0\otimes\tau$ with the multiplicity $\mathrm{m}(0)=n$, and each
$V_{\mu_K\pm2e_a}$ once.

(i) The space $\mathcal V_\varepsilon$ is annihilated by $\liel$, so that $\ev$ is injective on it by Lemma \ref{mult:lem:oddhw}\,(i). For
$x\in\mathcal V_\varepsilon$ and $t_\epsilon\in T_A[2]\subseteq L^1$,
$$
\textstyle\prod_a\epsilon_a\,\ev(x)=\ev(t_\epsilon x)=t_\epsilon\big((\mathrm{id}\otimes t_\epsilon^{-1}w^*)(x)\big)
=\prod_a\epsilon_a^{k_a}\,t_\epsilon\ev(x)=\prod_a\epsilon_a\,t_\epsilon\ev(x),
$$
so that $\ev(\mathcal V_\varepsilon)\subseteq\lies_0^{T_A[2]}$ and $\dim\mathcal V_\varepsilon\leq3n$. On the other hand $\mathcal V_\varepsilon$ is the sum of the
spaces of the $(L,\varepsilon)$-vectors in the $(\lies_0\otimes\tau)[\nu]$. By Lemma \ref{mult:lem:oddspherical}\,(ii), applied to $\nu=\mu_K$ and
$\nu=\mu_K\pm2e_a$, whose coordinates are odd, and the multiplicities, the type $\mu_K$ contributes at least $n$ and each type $\mu_K\pm2e_a$
at least $1$. So $\dim\mathcal V_\varepsilon\geq3n$; hence $\dim\mathcal V_\varepsilon=3n$, $\ev(\mathcal V_\varepsilon)=\lies_0^{T_A[2]}$, and no other type
contributes.

(ii) The first assertion and $\langle w^*,v_\varepsilon\rangle\neq0$ are Lemma \ref{mult:lem:oddspherical}. The form $\mu_\tau$ is non-zero and
vanishes on the sum of the $L$-isotypic components of $\tau$ other than $\CC v_\varepsilon$, so that $\mu_\tau(v_\varepsilon)\neq0$. Let
$\lies_0=(\lieh\cap\lies_0)\oplus\lies_0^{-\sigma}$; this decomposition is $L$-stable, so that $x=x'+x''$ with $x'\in(\lieh\cap\lies_0)\otimes\tau$,
$x''\in\lies_0^{-\sigma}\otimes\tau$, both in $\mathcal V_\varepsilon$, and $\ev(x'')$ is the component of $\ev(x)$ in $\lies_0^{-\sigma}$, which is
$0$; so $x''=0$ by (i). Next, $\lieh\cap\lies_0=\CC Y_\psi\oplus\lies_1\oplus\lies_2$, $\lies_k$ the traceless symmetric endomorphisms of $U_k$,
extended by $0$ on the other summand, is an $L$-stable decomposition, and $L$ fixes $Y_\psi$; so $x=Y_\psi\otimes c'v_\varepsilon+x_1+x_2$ with
$c'\in\CC$ and $x_k\in\lies_k\otimes\tau$. As $\tr(YY_\psi)=0$ for $Y\in\lies_1\oplus\lies_2$,
$\ell_\psi(x)=c'\tr(Y_\psi^2)\mu_\tau(v_\varepsilon)$, and as $\ev(x_k)\in\lies_k$ is orthogonal to $Y_\psi$ for the trace form,
$\tr(\ev(x)Y_\psi)=c'\langle w^*,v_\varepsilon\rangle\tr(Y_\psi^2)$.
\end{proof}

The hypothesis $k_n\geq3$ enters the multiplicities.

\begin{proposition}\label{mult:prop:oddvanishing}
Let $s\neq0$. Then $\Hom_{\lieh,L}(\pi,\psi_s)=\Hom_H(\pi^\infty,\psi_s)=0$.
\end{proposition}

\begin{proof}
If $\Hom_L(\tau,\varepsilon)=0$, this is part (i). Otherwise $e_1+e_2$ is odd and $(-1)^{n+e_1}=\omega_\pi(-1)$. Twisting by $|\det|^{-w}$ changes
neither $\tau$, $\mu_\tau$ nor the assertion, so that we may assume $w=0$; then
$d\psi_s(Y)=s\tr(YY_\psi)$ for $Y\in\lieh\cap\lies$.

Let $Y_A=E_0-\frac1{2n+1}{\bf1}_{2n+1}$, $E_0$ the orthogonal projection onto $\CC u_0$. It is traceless and commutes with $T_A$, so that it
lies in the weight $0$ space of $\lies_0$, which lies in $\lies_0^{T_A[2]}$, in $\lies_0^{\geq0}$ and in $\lieh\cap\lies_0$; and
$\tr(Y_AY_\psi)=n$, as $u_0\in U_1$ and $\tr Y_\psi=0$. By Lemma \ref{mult:lem:oddX}\,(i) there is a unique $x_0\in\mathcal V_\varepsilon$ with
$\ev(x_0)=Y_A$, and by Lemma \ref{mult:lem:oddX}\,(ii) $x_0\in(\lieh\cap\lies_0)\otimes\tau$ and
$$
\ell_\psi(x_0)\;=\;n\,\frac{\mu_\tau(v_\varepsilon)}{\langle w^*,v_\varepsilon\rangle}\;\neq\;0.
$$
By Lemma \ref{mult:lem:oddhw}\,(ii) for $E'=\lies_0^{\geq0}$, the components of $x_0$ lie in the types $\mu_K-\beta$, $\beta\in\{0\}\cup\Delta_n$,
and by Lemma \ref{mult:lem:oddX}\,(i) in the types $\mu_K$, $\mu_K\pm2e_a$; so they lie in the types $\mu_K$ and $\mu_K-2e_a$, $1\leq a\leq n$.

Let $\mathrm a:\lies\otimes\pi\to\pi$ be the action, which is $K$-equivariant, so that it maps $(\lies\otimes\tau)[\nu]$ into $\pi[\nu]$. By Corollary
\ref{mult:cor:R1R2} the $K$-type $\tau$ has multiplicity one in $\pi$, so that $\pi[\mu_K]=\tau$; and by condition (c) in the paragraph following Theorem
\ref{mult:thm:realization}, as in the proof of Lemma \ref{mult:lem:oddinduced}, every $\SO(2n+1)$-type $\nu$ of $\pi$ satisfies
$\Sigma_i(\nu)\geq\Sigma_i(\mu_K)$ for all $i$, so that $\pi[\mu_K-2e_a]=0$. Hence $\mathrm a(x_0)\in\tau$, and $\mathrm a(x_0)$ depends on $\pi$ and
$x_0$ only, not on $s$.

Let $\Lambda_1\in\Hom_{\lieh,L}(\pi,\psi_s)$. Then $\Lambda_1|_\tau\in\Hom_L(\tau,\varepsilon)$, so that $\Lambda_1|_\tau=c\,\mu_\tau$ for some $c\in\CC$,
and for $x_0=\sum_kY_k\otimes v_k$
$$
c\,\mu_\tau(\mathrm a(x_0))\;=\;\Lambda_1(\mathrm a(x_0))\;=\;\sum_k\Lambda_1(Y_kv_k)\;=\;\sum_kd\psi_s(Y_k)\Lambda_1(v_k)\;=\;c\,s\,\ell_\psi(x_0).
$$
At $s=0$, Proposition \ref{mult:prop:oddexistence} and part (i) give an element which is non-zero on $\tau$, i.\,e.\ a solution with $c\neq0$;
hence $\mu_\tau(\mathrm a(x_0))=0$. For $s\neq0$, $c\,s\,\ell_\psi(x_0)=0$ gives $c=0$, i.\,e.\ $\Lambda_1|_\tau=0$, and $\Lambda_1=0$, as
$\pi=\tau+W_{\psi_s}(\pi)$ by part (i). The restriction $\Hom_H(\pi^\infty,\psi_s)\to\Hom_{\lieh,L}(\pi,\psi_s)$ is injective, $\pi$ being dense
in $\pi^\infty$.
\end{proof}

{\em End of the proof of Theorem \ref{mult:thm:odd}.} Part (ii) is Proposition \ref{mult:prop:oddvanishing}. Under the hypotheses of (iii),
Proposition \ref{mult:prop:oddexistence} gives (An) for $\psi_0$, and Theorem \ref{mult:thm:A}\,(2) with part (i) gives (iii). The last
assertion follows from (i)--(iii).

Among the $K$-types of $\pi$, the proof of (ii) uses only $\pi[\mu_K]=\tau$ and the absence of the types $\mu_K-2e_a$.
The types $\mu_K+2e_a$ of $\lies_0\otimes\tau$, which carry $(L,\varepsilon)$-vectors, enter only through the count
$\dim\mathcal V_\varepsilon=3n$; this concerns $\SO(2n+1)$ and $L$, not $\pi$. The vector $u_0$, i.\,e.\ $p=q+1$, enters
through $\tr(Y_AY_\psi)\neq0$. No machine computation enters.

{\em Relation to the literature.} The pair is symmetric. Automatic continuity holds for all characters by
\cite[Theorem 1.1]{sun2019}. Multiplicity at most one for continuous functionals is due to Aizenbud and Gourevitch for
the trivial character \cite[Theorem 8.2.4]{aizenbudgourevitch2009} and to Li and Xiao for all characters
\cite[Theorem 1.1]{lixiao2026} (see also \cite[Theorem 4.1 and Remark 4.2]{weng2026}). The bound in part (i) at the level
of Harish-Chandra modules is therefore a corollary of the literature. We have not found the exact existence criterion or
the vanishing for $s\neq0$ in the literature. The subgroup $\GL_{n+1}(\RR)\times\GL_n(\RR)$ is that of the zeta
integrals of Bump and Friedberg, whose archimedean theory is established in \cite{jinliusunbf2026}; these integrals are
defined on the Whittaker model together with a Schwartz function, and do not bear on the functionals considered here.

\subsection{The pairs \texorpdfstring{$(\Sp_{2n}(\RR),\GL_n(\RR))$}{(Sp(2n), GL(n))}}\label{mult:sec:caseSp}

Let $n\geq1$, $J=\left(\begin{smallmatrix}0&{\bf1}_n\\-{\bf1}_n&0\end{smallmatrix}\right)$ and
$G=\Sp_{2n}(\RR)=\{g\in\GL_{2n}(\RR):{}^tgJg=J\}$. Set $\theta(g)={}^tg^{-1}$, so that $K=G\cap\Oo(2n)\cong\U(n)$ by
$A+\sqrt{-1}B\mapsto\left(\begin{smallmatrix}A&-B\\B&A\end{smallmatrix}\right)$, and let
$\sigma=\Ad(D)$ with $D=\diag({\bf1}_n,-{\bf1}_n)$. Let $\beta$ be the standard symmetric bilinear form on $\CC^n$ and
$g^\dagger={}^tg$ the adjoint for $\beta$.

\begin{lemma}\label{mult:lem:spsetting}
$\sigma$ preserves $G$ and commutes with $\theta$; $H=G^\sigma=\{\diag(A,{}^tA^{-1}):A\in\GL_n(\RR)\}\cong\GL_n(\RR)$ and
$L=H\cap K\cong\Oo(n)$, embedded in $\U(n)$ as the real orthogonal matrices. On $K=\U(n)$, $\sigma$ is complex conjugation,
and on $K_\CC=\GL_n(\CC)$ it is $g\mapsto(g^\dagger)^{-1}$, with fixed points $L_\CC=\Oo(n,\CC)$. Moreover $\liez=0$,
$F=\lieh\cap\lies=\lies^\sigma$, $\sigma=-1$ on the Lie algebra $\liet$ of the diagonal torus $T$ of $K_\CC$, and
$\sigma(\liep^\pm)=\liep^\mp$, where $\lies=\liep^+\oplus\liep^-$ is the decomposition into the eigenspaces of the centre of
$\liek$.
\end{lemma}

\begin{proof}
$DJD=-J$, so that ${}^t(DgD)J(DgD)=-D\,{}^tgJg\,D=J$ for $g\in G$, and $\theta(DgD)=D\theta(g)D$. A block diagonal
$\diag(A,B)$ lies in $G$ if and only if ${}^tAB={\bf1}_n$. On $K$, $\left(\begin{smallmatrix}A&-B\\B&A\end{smallmatrix}\right)\mapsto
\left(\begin{smallmatrix}A&B\\-B&A\end{smallmatrix}\right)$, which is complex conjugation, and on $\U(n)$ it agrees with
$g\mapsto{}^tg^{-1}$; its fixed points in $\U(n)$ are the real orthogonal matrices, and it acts by inversion on the
diagonal torus. $\lieh\cap\lies$ consists of the $\diag(X,-X)$, $X$ symmetric. $\lieg=\mathfrak{sp}_{2n}$ is simple, and
$\sigma$ maps the centre of $\liek$ to its negative, which gives the last assertion.
\end{proof}

Let $e_1,\dots,e_n$ be the standard coordinates of $\liet$, so that the weights of $T$ on $\CC^n$ are the $e_i$, the
roots of $\liek$ are the $e_i-e_j$, $i\neq j$, and those of $\lies$ are the $\pm(e_i+e_j)$, $i\leq j$; we let $\liep^+$
be the summand with the weights $e_i+e_j$, so that $\liep^+\cong\mathrm{Sym}^2\CC^n$. As the ranks of $G$ and $K$ agree,
$\liec=\liet$ and $\liea=0$. Let $\Delta_K^+=\{e_i-e_j:i<j\}$, so that $\rho_K=\frac12(n-1,n-3,\dots,1-n)$ and $-w_{0,K}$
maps $(a_1,\dots,a_n)$ to $(-a_n,\dots,-a_1)$. The $\theta$-stable parabolic subalgebras $\lieq\supseteq\liet$ with
$\Delta(\lieu\cap\liek)\subseteq\Delta_K^+$ are those of section~\ref{mult:sec:hodge} for an element $\xi\in\liet$ with
$\xi_1\geq\cdots\geq\xi_n$; as $\lieq$ depends only on the signs of the roots on $\xi$, we take $\xi$ to be the
differential of a cocharacter of $T$. Let $I_1,\dots,I_r$ be the maximal intervals of $\{1,\dots,n\}$ on which the
coordinates of $\xi$ are constant, and $n_j=|I_j|$; then the Levi factor of $P_K$ containing $T$ is
$Z_{K_\CC}(\xi)=\prod_j\GL(I_j)$, block diagonally. $G$ and $K$ are connected, so that $K_1=K$, (Out) is void, $Q_\lieq=K_\CC/P_K$ is connected, and the
realization variety is $\mathcal X=Q_\lieq$, with $G_0=L_\CC=\Oo(n,\CC)$. Every character of $H$ is
$\psi=|\det|^s\sgn(\det)^e$, $s\in\CC$, $e\in\ZZ/2$, and $\varepsilon=\psi|_L={\det}^e$.

\begin{lemma}\label{mult:lem:sprealization}
Let $\lieq$ be as above, $\lambda$ admissible and integral, $\pi=\Gamma(\mathcal X_\lieq,i_*\Mm)$ as in section
\ref{mult:sec:geometricrealization}, and $\tau=F^H_c\pi$. Then $\pi$ is an irreducible $(\lieg,K)$-module, $\pi\cong
A_{\lieq'}(\lambda')$, $\tau$ is an irreducible $K$-type of multiplicity one in $\pi$, of highest weight
$k=-w_{0,K}\mu_K=\lambda'+2\rho(\lieu'\cap\lies)$, and with $\mathrm{Fil}_r=F^H_{c+r}\pi$, $B=\tau$, $\chi_V=1$ and
$\Ll=\Ll_{\mu_K}$ the hypotheses \textup{(R1)}, \textup{(R2)} hold for $V=\pi$ on $Q_\lieq$. Every module $A_\lieq(\lambda)$,
$\lambda$ admissible and integral, is such a $\pi$, and every discrete series representation of $G$ is such a $\pi$
with $\lieq$ a Borel subalgebra. The coordinates of $k$ are those of $\mu_K$, up to order and sign.
\end{lemma}

\begin{proof}
Since $K_1=K=K^0$, Theorem \ref{mult:thm:realization}\,(iii), (iv) give $\pi=\pi^0\cong A_{\lieq'}(\lambda')$, which is
irreducible. By the paragraph on admissibility in section~\ref{mult:sec:hodge}, (K-amp) holds and $\mu_K$ is
$\Delta_K^+$-dominant. Since (Out) is void, Theorem \ref{mult:thm:hodge}\,(iv) therefore gives the irreducibility of
$\tau$ and its
highest weight, and section~\ref{mult:sec:geometricrealization} gives
$-w_{0,K}\mu_K=\mu_K'=\lambda'+2\rho(\lieu'\cap\lies)$; multiplicity one follows from the paragraph following Theorem
\ref{mult:thm:realization}. Theorem \ref{mult:thm:hodge}\,(i), (ii) give (R1), and (iii) gives (R2). As
$(\lieq,\lambda)\mapsto(\lieq',\lambda')$ is a bijection, every $A_\lieq(\lambda)$ arises. A discrete series
representation of $G$ has regular integral infinitesimal character. By the argument following (VZ) at the beginning of
this section, it is therefore a module $A_{\lieb'}(\lambda')$ for a $\theta$-stable Borel subalgebra $\lieb'$ containing
a compact Cartan subalgebra and an admissible $\lambda'$, which is integral by
section~\ref{mult:sec:geometricrealization}; conjugating by $K$, we may take $\lieb'\supseteq\liet$ with
$\Delta(\lieu'\cap\liek)=\Delta_K^+$. The last assertion follows from the formula for $-w_{0,K}$.
\end{proof}

We call $\tau$ the bottom layer of $\pi$; the statements below are formulated in terms of its highest weight $k$.

{\em Coordinates adapted to a point.} Let $y\in Q_\lieq$, let $\lieq_y$ be the parabolic subalgebra $y$ with nilpotent
radical $\lieu_y$, let $P_y$ be the stabilizer of $y$ in $K_\CC$, and let $\mathcal C$ be the $G_0$-orbit of $y$.
Choose a $\sigma$-stable maximal torus $T_y$ of $K_\CC$ contained in $P_y$. Such a torus exists by the proof of
Lemma \ref{mult:lem:symtorus}\,(i), applied to a Borel subgroup of $K_\CC$ contained in $P_y$, since that proof uses
only that
$K_\CC$ is connected reductive and $\sigma$-stable. Choose $k_y\in K_\CC$ with $k_yx=y$ and $k_yTk_y^{-1}=T_y$ ($T_y$
and $k_yTk_y^{-1}$ are maximal tori of $P_y$), and transport the coordinates, $\xi$, $\lambda$ and $\mu_K$ by
$\Ad(k_y)$. We write $e_i$ and $\lambda_y$ for the transported weights, $\varphi_0\in X_*(T_y)$ for the transported
cocharacter, and $v_i=k_ye^{(i)}$ for the transported standard basis; the vectors $v_i$ form a basis of weight vectors
of $T_y$ on $\CC^n$ of weights $e_i$. Then $\liet_y=\Lie T_y$ is a Cartan subalgebra of $\lieg$ in $\lieq_y$, the root spaces are lines,
and, with $\Phi(\lieq)$, $\Phi(\lieu)$ the sets of roots $\alpha$ of $(\lieg,\liet_y)$ with $\langle\varphi_0,\alpha\rangle\geq0$, resp.\
$>0$,
$$
\lieq_y=\liet_y\oplus\bigoplus_{\alpha\in\Phi(\lieq)}\lieg_\alpha,\qquad\lieu_y=\bigoplus_{\alpha\in\Phi(\lieu)}\lieg_\alpha;
$$
the fibre of $\Ll_\nu$ at $y$ has the $T_y$-weight $-\nu$ in these coordinates.

\begin{lemma}\label{mult:lem:spsigma}
Let $T_y$ be a $\sigma$-stable maximal torus of $K_\CC$ and $v_1,\dots,v_n$ a basis of weight vectors of $T_y$ on $\CC^n$, of
weights $e_1,\dots,e_n$. There is an involution $w$ of $\{1,\dots,n\}$ such that $\beta(v_i,v_j)\neq0$ only for $j=w(i)$, and
$e_i\circ\sigma=-e_{w(i)}$ on $T_y$. In particular $\sigma$ acts on $X^*(T_y)$ as $-w$, $w$ being regarded as the element of
the Weyl group of $(\lieg,\liet_y)$ which permutes the $e_i$, and $\sigma$ maps the root space of $\alpha$ onto that of $-w\alpha$.
\end{lemma}

\begin{proof}
For $t\in T_y$ the adjoint $t^\dagger=\sigma(t)^{-1}$ lies in $T_y$. From $\beta(tv_i,v_j)=\beta(v_i,t^\dagger v_j)$ we get
$\beta(v_i,v_j)(e_i(t)-e_j(t^\dagger))=0$. As $\beta$ is non-degenerate, for each $i$ there is $j$ with $\beta(v_i,v_j)\neq0$, and
then $e_i=e_j\circ\dagger$; the $e_j$ being distinct, $j=w(i)$ is unique, and $w^2=1$ by the symmetry of $\beta$. Hence $e_i\circ\dagger=
e_{w(i)}$ and $e_i\circ\sigma=-e_{w(i)}$. As $\sigma$ normalizes $T_y$, it maps $\lieg_\alpha$ onto $\lieg_{\alpha\circ\sigma}=\lieg_{-w\alpha}$.
\end{proof}

We use the trace form $\tr(XY)$ on $\lieg\subseteq\liegl_{2n}(\CC)$, which is non-degenerate and invariant under $\theta$ and $\sigma$;
then $\liek\perp\lies$, $\lies^\sigma\perp\lies^{-\sigma}$, $\liek^\sigma\perp\liek^{-\sigma}$, the four eigenspaces of $(\theta,\sigma)$ are
non-degenerate, and $\lieq_y^\perp=\lieu_y$.

\begin{lemma}\label{mult:lem:spident}
Let $y\in Q_\lieq$, $T_y$ as above, and $T_{\mathcal C}=(T_y^\sigma)^0$. Then $T_{\mathcal C}$ is a torus in $S_{\mathcal C}^0$, and,
$T_{\mathcal C}$-equivariantly,
$$
N_{\mathcal C}^*\cong\lieu_y\cap\liek^{-\sigma},\qquad Z_y=\lieu_y\cap\lies^{-\sigma},\qquad R_y=\lieq_y\cap F,\qquad\Lie S_{\mathcal C}=\lieq_y\cap\liel.
$$
Every element of $\lieu_y$ which is an eigenvector of $\sigma$ lies in $\lieu_y\cap\sigma\lieu_y$.
\end{lemma}

\begin{proof}
$T_{\mathcal C}$ is a connected subgroup of $K_\CC$ fixed by $\sigma$, hence lies in $\SO(n,\CC)\subseteq G_0$, and it lies in $P_y$; so it
lies in $S_{\mathcal C}^0$. The rest is the proof of Lemma \ref{mult:lem:symident}, with $\lieb_y$ replaced by $\lieq_y$ and
$\lies^\sigma\cap\liesl_m$ by $F=\lies^\sigma$: the trace form identifies the dual of $T_yQ_\lieq=\liek/(\liek\cap\lieq_y)$ with
$\liek\cap\lieu_y$, the tangent space of $\mathcal C$ is the image of $\liel=\liek^\sigma$, the fibre $\lies\cap\lieu_y$ of $\Phi$ maps to
$F^*$ with kernel $\lieu_y\cap\lies\cap(\lies^\sigma)^\perp=\lieu_y\cap\lies^{-\sigma}$, $R_y=\ker(F\to\lies/(\lies\cap\lieq_y))$, and
$S_{\mathcal C}=G_0\cap P_y$. An eigenvector $X\in\lieu_y$ of $\sigma$ satisfies $\pm X=\sigma X\in\sigma\lieu_y$.
\end{proof}

\begin{proposition}\label{mult:prop:splp}
Let $y\in Q_\lieq$, $T_y$, $\varphi_0$, $\lambda_y$ and $T_{\mathcal C}$ as above, and $\varphi=\varphi_0+\sigma\circ\varphi_0$. Then
$\varphi\in X_*(T_{\mathcal C})$, and $\langle\varphi,\mathrm{wt}\,\Ll'_y\rangle\leq0$ for $\Ll'=\Ll_{\mu_K}\otimes\det N_\lieq^{-1}$. If the
orbit $\mathcal C$ of $y$ is not open, then \textup{(G2)}--\textup{(G5)} hold at $\mathcal C$ for $T_{\mathcal C}$, $\varphi$ and the
line bundle $\Ll_{\mu_K}\otimes\varepsilon'^{-1}$, for every character $\varepsilon'$ of $G_0$.
\end{proposition}

\begin{proof}
$\varphi$ is a $\sigma$-fixed cocharacter of $T_y$, so that its image is a connected subgroup of $T_y^\sigma$, hence of $T_{\mathcal C}$.
By Lemma \ref{mult:lem:spsigma}, $\sigma$ permutes the root spaces, so that
$$
\lieq_y\cap\sigma\lieq_y=\liet_y\oplus\bigoplus_{\alpha\in\Phi(\lieq)\cap\sigma\Phi(\lieq)}\lieg_\alpha,\qquad
\lieu_y\cap\sigma\lieu_y=\bigoplus_{\alpha\in\Phi(\lieu)\cap\sigma\Phi(\lieu)}\lieg_\alpha,
$$
and $\langle\varphi,\alpha\rangle=\langle\varphi_0,\alpha\rangle+\langle\varphi_0,\alpha\circ\sigma\rangle$ is positive on $\Phi(\lieu)\cap\sigma\Phi(\lieu)$
and non-negative on $\Phi(\lieq)\cap\sigma\Phi(\lieq)$.

By \eqref{mult:eq:canonicalbundles}, $\Ll'=\Ll_\lambda$, so that $\Ll'_y$ has the weight $-\lambda_y$, and by Lemma \ref{mult:lem:spsigma}
$$
\langle\varphi,-\lambda_y\rangle\;=\;-\langle\varphi_0,\lambda_y\rangle-\langle\varphi_0,\lambda_y\circ\sigma\rangle\;=\;-\langle\varphi_0,\lambda_y-w\lambda_y\rangle.
$$
Let $\Phi^+$ be the union of $\Phi(\lieu)$ and a positive system of the roots of $\liel_{\lieq_y}$. By admissibility,
$\langle\lambda_y,\alpha\rangle\geq0$ for $\alpha\in\Phi(\lieu)$, and $\lambda_y$ is orthogonal to the roots of $\liel_{\lieq_y}$, being the
differential of a character of $L_\lieq$; so $\lambda_y$ is dominant for the positive system $\Phi^+$ of the root system of type
$\mathrm C_n$ of $(\lieg,\liet_y)$, and $\lambda_y-w\lambda_y$ is a non-negative rational combination of elements of $\Phi^+$, on which
$\varphi_0$ is non-negative. Hence $\langle\varphi,\mathrm{wt}\,\Ll'_y\rangle\leq0$.

Let $\mathcal C$ be non-open. The weights of $T_{\mathcal C}$ on a $T_{\mathcal C}$-stable subspace of $\lieq_y\cap\sigma\lieq_y$ are
restrictions of weights $\alpha$ of $T_y$ in it, and $\langle\varphi,\alpha|_{T_{\mathcal C}}\rangle=\langle\varphi,\alpha\rangle$. (G2): the trace form
is non-degenerate on $F$ and $T_{\mathcal C}$-invariant. (G3): $T_{\mathcal C}\subseteq S_{\mathcal C}^0\cap T_y$ and $T_y$ is a maximal torus of
$P_y$, so that Lemma \ref{mult:lem:bigcell} applies for $\lieq=\lieb$, and Theorem \ref{mult:thm:Aq} in general. (G4): by Lemma
\ref{mult:lem:spident}, $N_{\mathcal C}^*$ and $Z_y$ are spanned by eigenvectors of $\sigma$ in $\lieu_y$, hence lie in $\lieu_y\cap\sigma\lieu_y$;
this gives (a) and (b). $R_y$ and $\Lie S_{\mathcal C}$ consist of $\sigma$-fixed elements of $\lieq_y$, hence lie in
$\lieq_y\cap\sigma\lieq_y$, and $\lieu_{\mathcal C}\subseteq\Lie S_{\mathcal C}$ is $T_{\mathcal C}$-stable; this gives (c) and (d). (G5): every character of
$G_0=\Oo(n,\CC)$ is trivial on $T_{\mathcal C}\subseteq\SO(n,\CC)$, so that the fibre of $(\Ll_{\mu_K}\otimes\varepsilon'^{-1})'$ at $y$ has the
weight of $\Ll'_y$, and (M) holds by the first part.
\end{proof}

\begin{lemma}\label{mult:lem:spopen}
Let $x\in Q_\lieq$ be the point $\lieq$ and $S_0$ its stabilizer in $G_0$.
\begin{itemize}
\item[(i)] The $G_0$-orbit of $x$ is open, $Z_x=0$, and $R_x=(\liel_\lieq\cap\lies)^\sigma$; $R_x=0$ if $\lieq$ is a Borel subalgebra.
\item[(ii)] $S_0=\prod_j\Oo(I_j,\CC)$, the block diagonal orthogonal matrices; it is reductive, and $S_0=\{\diag(\pm1,\dots,\pm1)\}$
if $\lieq$ is a Borel subalgebra.
\item[(iii)] The coordinates of $\mu_K$ are constant on each $I_j$, equal to $\mu^{(j)}$ say, $S_0$ acts on $\Ll_{\mu_K,x}$ by
$\prod_j{\det}_j^{\mu^{(j)}}$, and
$$
\dim(\Ll_{\mu_K,x}\otimes{\det}^{-e})^{S_0}\;=\;[k_1\equiv\cdots\equiv k_n\equiv e\bmod2].
$$
\end{itemize}
\end{lemma}

\begin{proof}
At $x$ we may take $T_x=T$ and the standard coordinates, so that $w=1$ in Lemma \ref{mult:lem:spsigma}, $\sigma=-1$ on $\liet$, and
$\sigma\lieq=\lieq^-$ is the opposite parabolic subalgebra. (i) $\Phi(\lieu)\cap\sigma\Phi(\lieu)=\Phi(\lieu)\cap(-\Phi(\lieu))=\emptyset$, so that by
Lemma \ref{mult:lem:spident} the conormal space of the orbit at $x$ and $Z_x$ vanish; the tangent space of the orbit is $T_xQ_\lieq$,
and the orbit is open. $R_x=\lieq\cap F$ consists of the $\sigma$-fixed elements of $\lies\cap\lieq\cap\sigma\lieq=\lies\cap\liel_\lieq$. For $\lieq=\lieb$, $\liel_\lieb=\liet\subseteq\liek$. (ii) An
element of $S_0=G_0\cap P_K$ is fixed by $\sigma$, hence lies in $P_K\cap\sigma(P_K)=N_{K_\CC}(\lieq)\cap N_{K_\CC}(\lieq^-)=Z_{K_\CC}(\xi)=
\prod_j\GL(I_j)$, and a block diagonal matrix is orthogonal if and only if its blocks are. (iii) $\Ll_{\mu_K}=K_\CC\times^{P_K}\CC_\kappa$ with
$d\kappa=-\mu_K$ on $\liet$, and $\mu_K$ is orthogonal to $\Delta(\liel_\lieq\cap\liek)$, which consists of the $e_a-e_b$ with $a,b$ in one
$I_j$. On the connected group $\prod_j\GL(I_j)$, $\kappa=\prod_j{\det}_j^{-\mu^{(j)}}$, which is $\prod_j{\det}_j^{\mu^{(j)}}$ on $S_0$.
As $\det^e$ restricts to $\prod_j{\det}_j^e$, $S_0$ acts on $\Ll_{\mu_K,x}\otimes\det^{-e}$ by $\prod_j{\det}_j^{\mu^{(j)}+e}$, which is
trivial if and only if $\mu^{(j)}\equiv e\bmod2$ for all $j$, i.\,e.\ if and only if all coordinates of $\mu_K$, equivalently of
$k$ (Lemma \ref{mult:lem:sprealization}), are $\equiv e\bmod2$.
\end{proof}

\begin{theorem}\label{mult:thm:sp}
Let $n\geq1$, $\lieq\supseteq\liet$ a $\theta$-stable parabolic subalgebra with $\Delta(\lieu\cap\liek)\subseteq\Delta_K^+$, $\lambda$
admissible and integral, $\pi$, $\tau$ and $k$ as in Lemma \ref{mult:lem:sprealization}, and $\psi=|\det|^s\sgn(\det)^e$.
Then the hypotheses \textup{(R1)} and \textup{(G1)}--\textup{(G7)} of Theorem \ref{mult:thm:A}, if $\lieq$ is a Borel
subalgebra, and of Theorem \ref{mult:thm:Aq} in general, hold for the datum $(G,H,L,\psi,\pi,\tau,Q_\lieq)$, $G_0=\Oo(n,\CC)$,
and the tori and cocharacters of Proposition \ref{mult:prop:splp}. Hence $\pi=\tau+W_\psi(\pi)$,
$$
\dim\Hom_{\lieh,L}(\pi,\psi)\;\leq\;\dim\Hom_L(\tau,\varepsilon)\;\leq\;[k_1\equiv\cdots\equiv k_n\equiv e\bmod2],
$$
where $[\,\cdot\,]$ is $1$ if the condition holds and $0$ otherwise; the same bound holds for $\Hom_H(\pi^\infty,\psi)$, and every
non-zero element of either space is non-zero on $\tau$. This applies to every discrete series representation $\pi$ of
$G$, with $\tau$ its bottom layer.
\end{theorem}

\begin{proof}
(R1) is Lemma \ref{mult:lem:sprealization}, with $\chi_V=1$, so that $\varepsilon'=\det^e$ on $G_0$. (G1): $Q_\lieq$ is smooth and
irreducible, and Lemma \ref{mult:lem:symfinite}, for $M=K_\CC$ and $\sigma$, gives the finiteness. (G2)--(G5): Proposition
\ref{mult:prop:splp}. (G6): by Lemma \ref{mult:lem:spopen}\,(i), (ii), $Z_x=0$ and $S_0$ is reductive, so that Corollary
\ref{mult:cor:openorbitreductive}, applied to the twisted complex, gives (G6). (G7): by Lemma \ref{mult:lem:sprealization}, (R1) and
(R2) hold, hence (R3) (section~\ref{mult:sec:hypothesesA}, resp.\ Theorem \ref{mult:thm:Aq}), and $Q_\lieq$ is connected, so that
Lemma \ref{mult:lem:G7connected} applies. Theorem \ref{mult:thm:A}\,(1), resp.\ Theorem \ref{mult:thm:Aq}, gives (C0), (C1), (C2) and
(C4). By (G7), Proposition \ref{mult:prop:axiomsG} and Corollary \ref{mult:cor:openorbitreductive},
$\dim\Hom_L(\tau,\varepsilon)=d_0(\varepsilon)\leq\dim(\Ll_{\mu_K,x}\otimes\det^{-e})^{S_0}$, which is the right hand side by Lemma
\ref{mult:lem:spopen}\,(iii). The last assertion is Lemma \ref{mult:lem:sprealization}.
\end{proof}

Of the open orbit only $Z_x=0$ and the reductivity of $S_0$ enter. The space $R_x$, which may be non-zero for
$\lieq\neq\lieb$, enters only the higher invariant hypercohomology, which we do not use. For $n=3$, the theorem gives
the following for the modules $A_\lieq(\lambda)$ of three $\theta$-stable parabolic subalgebras with non-compact
$L_\lieq$.

\begin{corollary}\label{mult:cor:spsix}
Let $n=3$, and let $\lieq$ be given by $\xi=(1,1,-1)$ or $\xi=(1,-1,-1)$, so that $L_\lieq\cong\U(2,1)$, or by $\xi=(1,0,-1)$, so that
$L_\lieq\cong\U(1,1)\times\Sp_2(\RR)$. Every admissible integral $\lambda$ is $t\xi$ with $t\in\ZZ_{\geq0}$. Let $\pi=A_\lieq(\lambda)$
and $\psi=|\det|^s\sgn(\det)^e$.
\begin{itemize}
\item[(i)] If $L_\lieq\cong\U(2,1)$, then $\Hom_{\lieh,L}(\pi,\psi)=0$ and $\Hom_H(\pi^\infty,\psi)=0$ for every $\psi$.
\item[(ii)] If $L_\lieq\cong\U(1,1)\times\Sp_2(\RR)$, then $\pi=\tau+W_\psi(\pi)$, $\dim\Hom_{\lieh,L}(\pi,\psi)\leq[t\mbox{ odd}][e\mbox{ even}]$,
the same bound holds for $\Hom_H(\pi^\infty,\psi)$, and every non-zero element of either space is non-zero on $\tau$.
\end{itemize}
\end{corollary}

\begin{proof}
The roots of $\liel_\lieq$ are $\pm(e_1-e_2)$, $\pm(e_1+e_3)$, $\pm(e_2+e_3)$ for $\xi=(1,1,-1)$, $\pm(e_2-e_3)$, $\pm(e_1+e_2)$, $\pm(e_1+e_3)$ for
$\xi=(1,-1,-1)$, and $\pm(e_1+e_3)$, $\pm2e_2$ for $\xi=(1,0,-1)$. An admissible $\lambda$ is orthogonal to them, hence a multiple of
$\xi$; integrality for the coroot $e_1$ of $2e_1$ and $\langle\lambda,2e_1\rangle\geq0$, $2e_1\in\Delta(\lieu)$, give $t\in\ZZ_{\geq0}$. The
weights of $\lieu\cap\lies$ are $\{2e_1,e_1+e_2,2e_2,-2e_3\}$, $\{2e_1,-e_2-e_3,-2e_2,-2e_3\}$ and $\{2e_1,e_1+e_2,-e_2-e_3,-2e_3\}$, so that by
Lemma \ref{mult:lem:sprealization} the bottom layer $\tau$ of $\pi$ has the highest weight $k=\lambda+2\rho(\lieu\cap\lies)$, which is
$(3+t,3+t,-2-t)$, $(2+t,-3-t,-3-t)$, resp.\ $(3+t,0,-3-t)$. In the first two cases the coordinates of $k$ do not all have the same
parity, and Theorem \ref{mult:thm:sp} gives $\Hom_{\lieh,L}(\pi,\psi)=0$, hence $\Hom_H(\pi^\infty,\psi)=0$; in the third
$k_1\equiv k_2\equiv k_3\equiv e$ if and only if $t$ is odd and $e$ is even.
\end{proof}

{\em Existence.} We show that the bound of Theorem \ref{mult:thm:sp} is attained for the discrete series, and also in
Corollary \ref{mult:cor:spsix}\,(ii) for $s=0$. We use the following lemma on $\Oo(n)$-invariants; for chambers other
than the holomorphic and antiholomorphic ones, we also use the construction of Sun \cite{sun2019}, in the form of
Theorem 1.10 there.

\begin{lemma}\label{mult:lem:spinvariants}
Let $k_1\geq\cdots\geq k_n$ be integers and $V_k$ the irreducible representation of $\GL_n(\CC)$ of highest weight $k$. Then
$\dim\Hom_{\Oo(n)}(V_k,\det^e)=[k_1\equiv\cdots\equiv k_n\equiv e\bmod2]$.
\end{lemma}

\begin{proof}
As ${\det}^2$ is trivial on $\Oo(n)$ and $V_k\otimes{\det}^c=V_{k+c(1,\dots,1)}$, we may twist by even powers of $\det$. ``$\leq$'': after
such a twist $k_n\geq n+1$. Let $\lieb$ be given by $\xi=(-1,-2,\dots,-n)$, so that $\Delta(\lieu\cap\lies)$ consists of the $-(e_i+e_j)$,
$2\rho(\lieu\cap\lies)=-(n+1)(1,\dots,1)$, and let $\lambda=(n+1-k_n,\dots,n+1-k_1)$, which is integral, decreasing, with $\lambda_1\leq0$, hence
admissible. Then $\mu_K=\lambda-(n+1)(1,\dots,1)$ and $-w_{0,K}\mu_K=k$, so that $V_k$ is the bottom layer of the module $\pi$ of Lemma
\ref{mult:lem:sprealization} for $(\lieb,\lambda)$, and Theorem \ref{mult:thm:sp} gives the bound. ``$\geq$'': let $k_i\equiv e$ for all $i$; after a twist by
${\det}^{-e}$ and an even power of $\det$ we may assume $k=2m$ with $m_1\geq\cdots\geq m_n\geq0$ and $e=0$. Let $\GL_n(\CC)$ act on
polynomials on the symmetric matrices by $(g\cdot P)(S)=P({}^tgSg)$, let $\Delta_j$ be the $j$-th leading principal minor, and
$\Delta=\prod_j\Delta_j^{m_j-m_{j+1}}$, $m_{n+1}=0$. For $b$ upper triangular, $\Delta_j({}^tbSb)=(b_{11}\cdots b_{jj})^2\Delta_j(S)$, so that
$b\cdot\Delta=\prod_ib_{ii}^{2m_i}\Delta$; hence $\Delta$ is a highest weight vector of weight $2m$ and generates a submodule
isomorphic to $V_{2m}$. The linear form $P\mapsto P({\bf1}_n)$ is $\Oo(n)$-invariant and non-zero on $\Delta$.
\end{proof}

\begin{proposition}\label{mult:prop:spholomorphic}
Let $\lieq=\lieb$ with $\lieb\cap\lies=\liep^+$ or $\lieb\cap\lies=\liep^-$ \textup{(}the holomorphic and the antiholomorphic
discrete series\textup{)}, $\pi$, $\tau$ and $k$ as in Lemma \ref{mult:lem:sprealization}, and $\psi=|\det|^s\sgn(\det)^e$, $s\in\CC$.
Then $\pi\cong U(\lieh)\otimes_{U(\liel)}\tau$ as $(\lieh,L)$-modules, and restriction to $\tau$ is an isomorphism
$$
\Hom_{\lieh,L}(\pi,\psi)\;\cong\;\Hom_L(\tau,\varepsilon),
$$
of dimension $[k_1\equiv\cdots\equiv k_n\equiv e\bmod2]$.
\end{proposition}

\begin{proof}
Let $\lieb\cap\lies=\liep^\pm$. As $\liep^\pm$ is $K_\CC$-stable, $\lies\cap\lieb_y=\liep^\pm$ for every $y\in Q_\lieb$, so that $N$ is the
trivial bundle with fibre $\lies/\liep^\pm\cong\liep^\mp$, and by (R1) $\mathrm{gr}\,\pi\cong S(\liep^\mp)\otimes\tau$ as a graded
$(S(\lies),K)$-module, $\liep^\pm$ acting by $0$. For $X\in\liep^\pm$ and $v\in\tau=\mathrm{Fil}_0$, $Xv\in\mathrm{Fil}_1$ has the image
$0$ in $\mathrm{gr}_1$, so that $Xv\in\tau$; the map $\liep^\pm\otimes\tau\to\tau$ so defined is $K$-equivariant, and the centre of $\liek$ acts on
$\liep^\pm\otimes\tau$ and on the irreducible $\tau$ by different characters, so that it is zero. With $\lieq_0=\liek\oplus\liep^\pm$, a
parabolic subalgebra with abelian nilpotent radical $\liep^\pm$, the map $U(\lieg)\otimes_{U(\lieq_0)}\tau\to\pi$ is therefore defined; it is
surjective, $\pi$ being irreducible, and both sides are isomorphic to $S(\liep^\mp)\otimes\tau$ as $K$-modules, with finite
multiplicities, the centre of $\liek$ acting on $S^r(\liep^\mp)\otimes\tau$ by a character which determines $r$; so it is an isomorphism.
As $\sigma(\liep^\pm)=\liep^\mp$ (Lemma \ref{mult:lem:spsetting}), a $\sigma$-fixed element of $\lieq_0$ lies in $\liek$, so that
$\lieh\cap\lieq_0=\liel$, and $\lieh+\lieq_0=\lieg$, as $n^2+(n^2+\frac{n(n+1)}2)-\frac{n(n-1)}2=2n^2+n=\dim\lieg$. By the
Poincar\'e--Birkhoff--Witt theorem $U(\lieg)\cong U(\lieh)\otimes_{U(\liel)}U(\lieq_0)$, so that $\pi\cong U(\lieh)\otimes_{U(\liel)}\tau$, compatibly
with $L$, and $\Hom_{\lieh,L}(\pi,\psi)\cong\Hom_L(\tau,\varepsilon)$ by restriction to $\tau$. Lemma \ref{mult:lem:spinvariants} gives the
dimension.
\end{proof}

\begin{proposition}\label{mult:prop:spexistence}
Let $\pi$ be a discrete series representation of $G$, $\tau$ its bottom layer, of highest weight $k$, and
$\psi=|\det|^s\sgn(\det)^e$, $s\in\CC$. Then $\dim\Hom_{\lieh,L}(\pi,\psi)=[k_1\equiv\cdots\equiv k_n\equiv e\bmod2]$, and every non-zero
element is non-zero on $\tau$. For the chambers other than those of Proposition \ref{mult:prop:spholomorphic} the existence rests
on \cite[Theorem 1.10]{sun2019}.
\end{proposition}

\begin{proof}
By Theorem \ref{mult:thm:sp} it suffices to construct, for $k_i\equiv e$, a non-zero element; for the holomorphic and the
antiholomorphic chamber this is Proposition \ref{mult:prop:spholomorphic}. In general let $\pi\cong A_{\lieb'}(\lambda')$ as in Lemma
\ref{mult:lem:sprealization}, $\lieb'$ given by $\xi'\in\liet$, and $x=\sqrt{-1}\,\xi'$, an element of the Lie algebra of $K$ with
$\sigma(x)=-x$, $\sigma$ being $-1$ on $\liet$. We check the hypotheses of \cite[Theorem 1.10]{sun2019} for $(G,\theta,H,\psi)$ and
$\lieq=\lieb'$. $G$ is a real reductive group in the sense of loc.\ cit., $H=G^\sigma$ is $\theta$-stable with finitely many
components, and $\lieb'=\lieq_x$ satisfies condition (5) of loc.\ cit.\ by \cite[Example 1.6]{sun2019}. The Lie algebra of
$N_G(\lieb')$ is $\liet\cap\lieg_\RR\subseteq\liek$, so that $N_G(\lieb')=Z_K(\liet)$ is the compact Cartan subgroup $T_\RR$, which is
connected, and $T_\RR\cap L=\{\diag(\epsilon_1,\dots,\epsilon_n):
\epsilon_i=\pm1\}$, the Lie algebra $\liet\cap\lieh$ being $0$. The character $\varepsilon_{L\cap H}$ of \cite[(4)]{sun2019} is that of
$T_\RR\cap L$ on $\Lambda^{\rm top}\liel$, $\liel=\mathfrak o(n)_\CC$, which is $\prod_i\epsilon_i^{n-1}$, $\diag(\epsilon_i)$ acting on
$E_{ij}-E_{ji}$ by $\epsilon_i\epsilon_j$; so $\chi_{L\cap H}=\prod_i\epsilon_i^{n-1+e}$. In the normalization of \cite[Chapter
V]{book_knappvogan1995}, the functor $\Pi^{\lieg,K}_{\bar\lieb',T_\RR}$ of loc.\ cit.\ is $X\mapsto\mathcal L_S(X\otimes\Lambda^{\rm
top}\lieu'^{-1})$, so that for $X=\CC_m$, $m=\lambda'+2\rho(\lieu')$, it gives $\mathcal L_S(\CC_{\lambda'})=A_{\lieb'}(\lambda')\cong\pi$. Let $E=X$.
By \cite[(8)]{sun2019}, the $K$-module $\Pi^{\liek,K}(E)$ of loc.\ cit.\ is the $K$-type of highest weight $m-2\rho(\lieu'\cap\liek)=\lambda'+2\rho(\lieu'\cap\lies)=k$,
i.\,e.\ $\tau$, which has multiplicity one in $\pi$, and the bottom layer map identifies it with $\tau$. As
$2\rho(\lieu'\cap\liek)=2\rho_K\equiv(n-1)(1,\dots,1)\bmod2$, there is a non-zero $\chi_{L\cap H}$-equivariant linear form on $X$ if and only
if $m_i\equiv n-1+e$ for all $i$, i.\,e.\ if and only if $k_i\equiv e$ for all $i$, with no condition on $s$, as $\liet\cap\lieh=0$; then
$\dim\Hom_{T_\RR\cap L}(E,\chi_{L\cap H})=1=\dim\Hom_L(\tau,\varepsilon)$ by Lemma \ref{mult:lem:spinvariants}. So \cite[Theorem 1.10]{sun2019}
applies and gives an element of $\Hom_{\lieh,L}(\pi,\psi)$ which is non-zero on $\tau$.
\end{proof}

The cohomologically induced functional of \cite{sun2019} for $\lieb'$ is an element of $\Hom_{\lieh,L}(\pi,\psi)$, which is a line under
the parity condition; so it is, up to a scalar, the only one.

\begin{proposition}\label{mult:prop:spsixexistence}
In Corollary \ref{mult:cor:spsix}\,(ii) let $s=0$. Then $\dim\Hom_{\lieh,L}(\pi,\psi)=[t\mbox{ odd}][e\mbox{ even}]$, and every
non-zero element is non-zero on $\tau$. This rests on \cite[Theorem 1.10]{sun2019}.
\end{proposition}

\begin{proof}
Let $t$ be odd and $e$ even, so that $\psi$ is trivial. As $-w_{0,K}$ fixes $\xi=(1,0,-1)$, $\pi=A_\lieq(\lambda)$ with $\lieq$ itself.
The argument of the proof of Proposition \ref{mult:prop:spexistence} applies with $x=\sqrt{-1}\,\xi$, with the following changes.
$N_G(\lieq)=L_\lieq\cong\U(1,1)\times\Sp_2(\RR)$ is connected, $G$ being connected \cite[Lemma 5.10]{book_knappvogan1995}, and $L_\lieq\cap K=T_\RR$,
as $\liel_\lieq$ has no compact roots. $\liel_\lieq\cap\lieh=(\liel_\lieq\cap\lies)^\sigma$ lies in $[\liel_\lieq,\liel_\lieq]$, and acts by $0$ on the
character $X=\CC_m$ of $\liel_\lieq$, $m=\lambda+2\rho(\lieu)=(t+5,0,-t-5)$, and on $\psi$. The character $\varepsilon_{L\cap H}=\prod_i\epsilon_i^2$ is
trivial, and $X$ admits a non-zero $(\liel_\lieq\cap\lieh,T_\RR\cap L)$-equivariant linear form to $\chi_{L\cap H}=\prod_i\epsilon_i^e$ if and
only if $t+5\equiv e$ and $0\equiv e$, which holds. The bottom layer has the highest weight $m-2\rho(\lieu\cap\liek)=(3+t,0,-3-t)=k$, and
$\dim\Hom_L(\tau,\varepsilon)=1$ by Lemma \ref{mult:lem:spinvariants}.
\end{proof}

For $s\neq0$, $d\psi$ is $s$ times a non-zero $\Oo(3)$-invariant linear form on
$F\cong\liep^+\cong\mathrm{Sym}^2\CC^3$ (under $X\mapsto X+\sigma X$), and hence is a multiple of the contraction with
$\beta$ by Lemma \ref{mult:lem:spinvariants}. It does not vanish on the image of the root vector of $2e_2$, which lies in
$\liel_\lieq\cap\lieh$. Thus no $(\liel_\lieq\cap\lieh)$-equivariant form on $X$ exists, and the construction of
\cite{sun2019} gives nothing. We do not know whether $\Hom_{\lieh,L}(\pi,\psi)\neq0$ for $s\neq0$; Corollary
\ref{mult:cor:spsix} does not exclude it.

{\em Continuity.} By Corollary \ref{mult:cor:ACexistence}, where the bound is attained, the continuity of every element of
$\Hom_{\lieh,L}(\pi,\psi)$ is equivalent to (An) for $\psi$. For $s\neq0$ we do not prove it, and carry it as a hypothesis:
\begin{itemize}
\item[(AC$_\psi$)] every element of $\Hom_{\lieh,L}(\pi,\psi)$ is continuous.
\end{itemize}
No statement of this paper depends on (AC$_\psi$).

\begin{proposition}\label{mult:prop:spcontinuity}
Let $\pi$ be a discrete series representation of $G$ with bottom layer $\tau$ of highest weight $k$, or $n=3$ and $\pi$ as in
Corollary \ref{mult:cor:spsix}\,(ii), and $\psi=|\det|^s\sgn(\det)^e$.
\begin{itemize}
\item[(i)] Let $s=0$. If $e$ is even, every element of $\Hom_{\lieh,L}(\pi,\psi)$ is continuous by \cite[Th\'eor\`eme
1]{brylinskidelorme1992}; if $e$ is odd, by the same theorem for the open subgroup $H^0=\GL_n(\RR)^+$ of $G^\sigma$, which is
\cite[Theorem 1.1]{sun2019} for the trivial character. If moreover $\Hom_{\lieh,L}(\pi,\psi)\neq0$, then \textup{(An)}, \textup{(C3)} and
\textup{(C5)} hold: the restriction maps
$$
\Hom_H(\pi^\infty,\psi)\;\to\;\Hom_{\lieh,L}(\pi,\psi)\;\to\;\Hom_L(\tau,\varepsilon)
$$
are isomorphisms of one-dimensional spaces, and every non-zero $\Lambda\in\Hom_H(\pi^\infty,\psi)$ is non-zero on $\tau$.
\item[(ii)] Let $s\neq0$ and $\pi$ a discrete series representation with $k_i\equiv e$ for all $i$. Then \textup{(AC$_\psi$)} is equivalent
to \textup{(An)} for $\psi$, and under it the conclusions of \textup{(i)} hold.
\end{itemize}
\end{proposition}

\begin{proof}
(i) For $e$ even $\psi$ is trivial. $G$ is the group of real points of the connected reductive group $\Sp_{2n}$ over $\RR$, and $H$ that of
the fixed points $\GL_n$ of $\sigma$, which is the setting of \cite[\S0.3]{brylinskidelorme1992}; by \cite[Th\'eor\`eme 1]{brylinskidelorme1992}
an $(\lieh,L)$-invariant linear form on $\pi$ extends continuously to the smooth globalization of moderate growth, which is
$\pi^\infty$. For $e$ odd, $\psi=\sgn\circ\det$ is trivial on $H^0$ and $d\psi=0$; an element of $\Hom_{\lieh,L}(\pi,\psi)$ is
$(\lieh,L\cap H^0)$-invariant, and \cite[Theorem 1.1]{sun2019}, for the open subgroup $H^0$ of $G^\sigma$ and the trivial character, gives
its continuity. A non-zero continuous element gives (An) by Corollary \ref{mult:cor:ACexistence}, and Theorem \ref{mult:thm:A}\,(2), resp.\
Theorem \ref{mult:thm:Aq}, with Theorem \ref{mult:thm:sp} gives (C3) and (C5). (ii) By Proposition \ref{mult:prop:spexistence}
$\Hom_{\lieh,L}(\pi,\psi)$ is a line, and Corollary \ref{mult:cor:ACexistence} gives the equivalence; then (i) applies verbatim.
\end{proof}

By Propositions \ref{mult:prop:spexistence} and \ref{mult:prop:spcontinuity}\,(i), for $s=0$ the bound of Theorem \ref{mult:thm:sp} is attained
for the continuous functionals, and the parity condition $k_1\equiv\cdots\equiv k_n\equiv e$ is exactly the condition for the existence of
a non-zero element of $\Hom_H(\pi^\infty,\psi)$.

{\em Relation to the literature.} The pairs are symmetric. Automatic continuity holds for all characters by
\cite[Theorem 1.1]{sun2019}, after van den Ban--Delorme and Brylinski--Delorme \cite{bandelorme1988},
\cite{brylinskidelorme1992}, whose written proofs treat the trivial character; for $s\neq0$ we do not use it and carry
(AC$_\psi$) instead. The existence of non-zero $(\lieh,L)$-equivariant functionals for the discrete series outside the
holomorphic and antiholomorphic chambers rests on the construction of Sun \cite[Theorem 1.10]{sun2019}. We have not
found in the literature the bounds at the level of Harish-Chandra modules or the statements for the modules
$A_\lieq(\lambda)$ of $\Sp_6(\RR)$ that are not discrete series; the search was not exhaustive.

\subsection{Orthogonal groups}\label{mult:sec:caseOGGP}

Let $n\geq3$, $G'=\SO(n,1)$, $H'=\SO(n-1,1)$, $G=G'\times H'$, $H=\Delta H'$, $K'=\mathrm S(\Oo(n)\times\Oo(1))$,
$L'=\mathrm S(\Oo(n-1)\times\Oo(1))$. An irreducible $(\lieg',K')$-module $\pi$ is called {\em tempered cohomological} if its
restriction to $(\lieg',K'^0)$ contains a tempered module $A_\lieb(\lambda)$, $\lieb$ a $\theta$-stable Borel subalgebra and
$\lambda$ integral. Let $\pi$ and $\sigma$ be tempered cohomological for $G'$ and $H'$, with coefficient systems $E_a$ and $E_b$. That is,
$E_a$ and $E_b$ are irreducible representations of $\SO(n+1,\CC)$ and $\SO(n,\CC)$ of highest weights $a$ and $b$ such
that the module $A_\lieb(\lambda)$ in the restriction of $\pi$ has non-zero relative Lie algebra cohomology with
coefficients in $E_a$, and similarly for $\sigma$ and $E_b$. Assume that $\Hom_{\SO(n,\CC)}(E_a\otimes E_b,\CC)\neq0$.
Set $V=\pi\otimes\sigma$, and let $B=\tau_\pi\otimes\tau_\sigma$ be the product of the bottom layers of Lemma
\ref{mult:lem:oggprealization} below. Let $\psi\in\{1,\chi^-\}$, where $\chi^-$ is the character of $H'/H'^0$, and put
$\varepsilon=\psi|_L$.

The model is that of section~\ref{mult:sec:caseRSreal} with $n$ replaced by $m=n-1$. Here
$\mathsf V=\mathsf V_m\oplus\CC e_0$ is the complexified standard representation of $K'^0$, $Q_\pi=Q(\mathsf V)$,
$Q_\sigma=Q(\mathsf V_m)$, and $G_0=\SO(m,\CC)$; we use the representatives and cocharacters of Theorems
\ref{mult:thm:rsorbits} and \ref{mult:thm:rslp}. We have $\lies'\cong \mathsf V\otimes{\det}$ as a $K'$-module and
$\lies_{H'}\cong \mathsf V_m\otimes\det$ as an $L'$-module. Let $E_{\rm top}(p)$ be the maximal isotropic member of the
flag $p$, let $\pr:\mathsf V\to \mathsf V_m$ be the projection along $e_0$, and set $r=\lfloor m/2\rfloor$. By Theorem
\ref{mult:thm:U}\,(1), (2), as in Lemma \ref{mult:lem:rscompression}, we have
$$
Z_y=\{\xi\in E_{\rm top}(p):\pr\,\xi\in \mathsf V_r\},\qquad R_y=\mathsf V_m\cap E_{\rm top}(p)^\perp\cap \mathsf V_{m-r},
$$
at $y=(p,x')$.
Indeed, $\lieg'=\lieso(\mathsf V\oplus\CC e_\infty)$ for the complexified form with $(e_\infty,e_\infty)=-1$, and
$\lies'=\{X_u:u\in\mathsf V\}$, $X_u(e_\infty)=u$, $X_u(v)=(u,v)e_\infty$ for $v\in\mathsf V$; $u\mapsto X_u$ is
$K'$-equivariant up to the character $\det$, which is trivial on $G_0$, and the trace form is $\tr(X_uX_v)=2(u,v)$. For
$p\in Q(\mathsf V)$ the $\theta$-stable Borel subalgebra $\lieb_p$ is the stabilizer of the isotropic flag $p$ of $\mathsf V\oplus\CC e_\infty$,
completed, for $n$ odd, by $E_{\rm top}(p)\oplus\CC(u_0\pm e_\infty)$, $u_0\in E_{\rm top}(p)^\perp\cap\mathsf V$ with
$(u_0,u_0)=1$ (both signs give the same Borel subalgebra). As $X_u$ maps $v\in E_{\rm top}(p)$ to $(u,v)e_\infty$, and, for $n$
odd and $u=w+cu_0$, $w\in E_{\rm top}(p)$, maps $u_0\pm e_\infty$ to $\pm c(u_0\pm e_\infty)\pm w$, we have $\lieb_p\cap\lies'=X(E_{\rm
top}(p)^\perp\cap\mathsf V)$, and $\lieu_p\cap\lies'$, its annihilator in $\lies'$ for the trace form, is $X(E_{\rm top}(p))$. Likewise
$\lieb_{x'}\cap\lies_{H'}=X(\mathsf V_{m-r})$ and $\lieu_{x'}\cap\lies_{H'}=X(\mathsf V_r)$, $\mathsf V_r=E_{\rm top}(x')$ and $\mathsf V_{m-r}=\mathsf V_r^\perp\cap\mathsf V_m$,
and the orthogonal projection $\lies'\to\lies_{H'}$ is $X_u\mapsto X_{\pr u}$. So Theorem \ref{mult:thm:U}\,(2) gives the formula for
$Z_y\cong\Xi_y\cap\lies'$, and Theorem \ref{mult:thm:U}\,(1) that for $R_y=\lies_{H'}\cap\lieb_p\cap\lieb_{x'}$, with the $T_{\mathcal C}$-weights of
the vectors.

\begin{lemma}\label{mult:lem:oggpcollapse}
At every $y=(p,x')\in\mathcal X$, $Z_y=R_y=E_{\rm top}(p)\cap \mathsf V_r$.
\end{lemma}

\begin{proof}
Let $\xi\in Z_y$, $\xi=\pr\,\xi+ce_0$. Then $0=(\xi,\xi)=(\pr\,\xi,\pr\,\xi)+c^2=c^2$, as $\pr\,\xi\in \mathsf V_r$ is
isotropic and orthogonal to $e_0$; so $\xi=\pr\,\xi\in \mathsf V_r$. Conversely $E_{\rm top}(p)\cap \mathsf V_r\subseteq Z_y$. The space
$E_{\rm top}(p)\cap \mathsf V_r$ lies in $\mathsf V_m$, in $\mathsf V_r\subseteq \mathsf V_{m-r}$, and, being contained in the isotropic space $E_{\rm top}(p)$,
in $E_{\rm top}(p)^\perp$; so it lies in $R_y$. Finally $R_y=(\CC e_0+E_{\rm top}(p)+\mathsf V_r)^\perp$ in $\mathsf V$ and
$Z_y=E_{\rm top}(p)\cap(\mathsf V_r\oplus\CC e_0)$, so that $\dim R_y-\dim Z_y=n-1-r-\lfloor n/2\rfloor=0$; hence $R_y=Z_y$.
\end{proof}

\begin{lemma}\label{mult:lem:oggpP}
For every representative $p$ of Theorem \ref{mult:thm:rsorbits}, for data of every size $m\geq0$, $E_{\rm top}(p)\cap \mathsf V_r$ is
spanned by the $f_a$, $a\in\mathcal P(p)\subseteq\{1,\dots,r\}$, which it contains, where recursively: $\mathcal P(p)=\emptyset$
for $m\leq1$; in case \textup{(A)}, $W_1=\CC f_j$, $k=|j|$, $\mathcal P(p)=\mathcal P(p')$, together with $k$ if $j>0$; in
case \textup{(B1)}, $\mathcal P(p)=\{a_i:\epsilon_i=+1\}$; in case \textup{(B2)}, $W_1=\CC w_j$,
$\mathcal P(p)=\{a<j:\epsilon_a=+1\}\cup\mathcal P(p_{\rm mid})$.
\end{lemma}

\begin{proof}
$E_{\rm top}(p)$ is the preimage in $W_1^\perp$ of the top member of the flag of $W_1^\perp/W_1$. (A): $W_1^\perp=\CC
f_j\oplus \mathsf V'$ and $E_{\rm top}(p)=\CC f_j\oplus E_{\rm top}(p')$; for $\xi=cf_j+\eta$, $\eta\in \mathsf V'$, $\xi\in \mathsf V_r$ if and only if
$c=0$ or $j>0$, and $\eta\in \mathsf V_r\cap \mathsf V'$, the coordinates being disjoint. (B1): $E_{\rm top}(p)=\CC(\alpha f_0+e_0)\oplus\langle
f_{\epsilon_ia_i}\rangle$; the $e_0$-coefficient of $\xi\in \mathsf V_r$ vanishes, and then so do the coefficients of the $f_{-a}$.
(B2): $W_1^\perp=\CC w_j\oplus \mathsf V_{\rm top}\oplus \mathsf V_{\rm mid}$, and, an insertion $\mathrm{ins}_{s,\epsilon}$ adding $\CC f_\epsilon$ to
the top member, $E_{\rm top}(p)=\CC w_j\oplus\langle f_{\epsilon_aa}:a<j\rangle\oplus E_{\rm top}(p_{\rm mid})$. Write
$\xi=cw_j+\sum_ax_af_{\epsilon_aa}+\eta$, $\eta=y+\gamma\tilde e_j\in E_{\rm top}(p_{\rm mid})$, $y\in \mathsf V_{\rm mid}\cap\tilde e_j^\perp$.
The $f_{-j}$-coordinate of $\xi$ is $c$, so that $\xi\in \mathsf V_r$ forces $c=0$, then $\gamma=0$, $x_a=0$ for $\epsilon_a=-1$, and
$y\in \mathsf V_r\cap \mathsf V_{\rm mid}$; conversely such $\xi$ lie in $\mathsf V_r$. For $m\leq1$, $\mathsf V_r=0$.
\end{proof}

The spaces $N_{\mathcal C}^*$ and $\lieu_{\mathcal C}$ of the orthogonal pair coincide with the spaces $N^*(p)$ and
$\lieu_{\mathcal C}(p)$ of section~\ref{mult:sec:caseRSreal} for the datum of size $m$. As in that section, this follows
from Theorem \ref{mult:thm:U}\,(2) for $\lieg'=\lieso(\mathsf V\oplus\CC)$, since $\pr$ is the compression of Lemma
\ref{mult:lem:rscompression}. Hence Theorem \ref{mult:thm:rslp} applies to them.

\begin{proposition}\label{mult:prop:oggplp}
Let $\mathcal C$ be a $B_L$-orbit on $Q(\mathsf V)$, $p$ its representative, and $\varphi$ the cocharacter of the proof of Theorem
\ref{mult:thm:rslp}. If $\mathcal C$ is open, $Z_y=R_y=0$. If not, $\langle\varphi,e_a\rangle\geq1$ for $a\in\mathcal P(p)$, so that
$\varphi\geq1$ on the weights of $Z_y$ and of $R_y$; with Theorem \ref{mult:thm:rslp}, $\varphi$ satisfies \textup{(a)--(d)} of
Definition \ref{mult:def:lp}.
\end{proposition}

\begin{proof}
By Lemmas \ref{mult:lem:oggpcollapse} and \ref{mult:lem:oggpP}, $Z_y=R_y$ has the weights $e_a|_{T_{\mathcal C}}$, $a\in\mathcal P(p)$. We
show by induction on $m$, along the recursion of Theorem \ref{mult:thm:rsorbits}, that $\langle\varphi,e_a\rangle\geq1$ for $a\in\mathcal
P(p)$ if $p$ is not open, and $\mathcal P(p)=\emptyset$ if it is; for $m\leq1$, $\mathcal P(p)=\emptyset$. Case (B2), $j=1$:
$\mathcal P(p)=\mathcal P(p_{\rm mid})$, $\varphi=\varphi(p_{\rm mid})$, and the orbit of $p$ is open if and only if that of $p_{\rm
mid}$ is. Case (A): $\varphi=(S+1)\xi_k+\varphi'$; for $a=k$ (only if $j>0$), $\langle\varphi,e_k\rangle=S+1$, and for
$a\in\mathcal P(p')$, $\langle\xi_k,e_a\rangle=0$ and $\langle\varphi,e_a\rangle=\langle\varphi',e_a\rangle$, which is $\geq1$ by induction if $p'$ is
not open, while $\mathcal P(p')=\emptyset$ if it is. Case (B1): $\langle\varphi,e_a\rangle=r+1-a\geq1$. Case (B2), $j\geq2$:
$\langle\varphi,e_a\rangle=S+j-a\geq1$ for $a<j$, and $\langle\varphi,e_a\rangle=\langle\varphi_{\rm mid},e_a\rangle$ for $a>j$, as in case (A). The
open orbits are those of case (B2) with $j=1$ at every step (Theorem \ref{mult:thm:rsorbits}\,(iii)), where
$\mathcal P=\emptyset$.
\end{proof}

{\em The realization.} Let $N\geq2$, $G_N=\SO(N,1)$, $K_N=\mathrm S(\Oo(N)\times\Oo(1))$, so that $K_N^0=\SO(N)$ and
$K_N/K_N^0\cong G_N/G_N^0\cong\ZZ/2$, and let $\chi^-$ be the non-trivial character of $G_N/G_N^0$. The closed $K_{N,\CC}$-orbit
$Q$ in the flag variety is $Q(\CC^N)$ (section~\ref{mult:sec:caseRSreal}): it is connected for $N$ odd and has two
components, exchanged by $K_N\smallsetminus K_N^0$, for $N$ even.

\begin{lemma}\label{mult:lem:oggprealization}
Let $A$ be an irreducible $(\lieg,K_N)$-module whose restriction to $(\lieg,K_N^0)$ contains a tempered module
$A_{\lieb_1}(\lambda_1)$, $\lieb_1$ a $\theta$-stable Borel subalgebra, with non-zero relative Lie algebra cohomology with
coefficients in an irreducible finite-dimensional representation $E$ of $\lieg$. Then there are a $\theta$-stable Borel subalgebra
$\lieb\supseteq\liec$ with $\Delta(\lieu\cap\liek)\subseteq\Delta_K^+$, an admissible integral $\lambda$ and $\chi\in\{1,\chi^-\}$ such that
$A\otimes\chi^{-1}\cong\pi=\Gamma(\mathcal X_\lieg,i_*\Mm)$ for the data of section~\ref{mult:sec:hodge} with $\lieq=\lieb$, and $\pi^0$
has non-zero cohomology with coefficients in $E$. The condition \textup{(Out)} holds, $F^H_c\pi$ is an irreducible $K_N$-module,
and with $\mathrm{Fil}_r=F^H_{c+r}\pi$, $\tau_A=F^H_c\pi\otimes\chi$ and $\Ll=\Ll_{\mu_K}$ the hypotheses \textup{(R1)} and
\textup{(R2)} of section~\ref{mult:sec:hypothesesA} hold for $A$, with $\chi_A=\chi$ and bottom layer $\tau_A$.
\end{lemma}

\begin{proof}
Conjugating by $K_N^0$, which does not change the isomorphism class of $A_{\lieb_1}(\lambda_1)$, we may assume that $\lieb_1$
contains $\liec$ and that $\Delta(\lieu_1\cap\liek)\subseteq\Delta_K^+$, as in the proof of \cite[Proposition~\xnum{ind:prop:cohomologicalrealization}{3.9}]{indfunct}. Let $(\lieb,\lambda)$ be the pair with $(\lieb',\lambda')=(\lieb_1,\lambda_1)$ (section
\ref{mult:sec:geometricrealization}); $\lambda$ is admissible, and integral by \cite[Theorem 5.5]{voganzuckerman1984} (section
\ref{mult:sec:geometricrealization}). By Theorem
\ref{mult:thm:realization}\,(iv), $\pi^0\cong A_{\lieb_1}(\lambda_1)$, and by Lemma \ref{mult:lem:quotients}\,(ii),
$A\cong\ind_{K_1}^{K_N}(\pi^0\otimes W)$ for an irreducible representation $W$ of $K_1/K_N^0$. If $N$ is odd, $Q$ is connected,
$K_1=K_N$, and $W$ is a character of $K_N/K_N^0$, the restriction of a unique $\chi\in\{1,\chi^-\}$; as the differential of $\chi$ is
zero, $A\cong\pi^0\otimes W=\pi\otimes\chi$, and (Out) is void. If $N=2k$ is even, $K_1=K_N^0$, $W$ is trivial, $A\cong\pi$, and
we put $\chi=1$. Here $\liec=\liet$, the weights of $\liet$ on $\lies\cong\CC^N$ are the $\pm e_i$, and a positive system of
type $B_k$ containing $\Delta_K^+=\{e_i\pm e_j:i<j\}$ contains $e_1,\dots,e_{k-1}$, as $-e_i$ and $e_i\pm e_k$ would give
$\pm e_k$; so $\Delta(\lieu\cap\lies)=\{e_1,\dots,e_{k-1},\epsilon e_k\}$ with $\epsilon=\pm1$, $2\rho(\lieu\cap\lies)=(1,\dots,1,\epsilon)$,
and $\epsilon\lambda_k\geq0$ by admissibility. So the last coordinate of $\mu_K=\lambda+2\rho(\lieu\cap\lies)$ is non-zero,
$\Gamma(Q^0,\Ll_{\mu_K})=V_{-w_{0,K}\mu_K}$ (Theorem \ref{mult:thm:hodge}\,(iv)) is not isomorphic to its conjugate under
$K_N\smallsetminus K_N^0$, which changes the sign of the last coordinate, and (Out) holds. In both cases (K-amp) holds by
admissibility, and $\mu_K$ is $\Delta_K^+$-dominant, $\lambda$ being dominant for $\Delta(\lieu\cap\liek)$ and $2\rho(\lieu\cap\lies)$ by
\cite[Lemma~\xnum{ind:lem:rhodominant}{2.26}]{indfunct}. Theorem \ref{mult:thm:hodge} gives the remaining assertions as in the proof of Corollary
\ref{mult:cor:R1R2}.
\end{proof}

We apply the lemma to $\pi$ on $G'=G_n$ and to $\sigma$ on $H'=G_{n-1}$, with $E=E_a$, $E_b$; $\tau_\pi$, $\tau_\sigma$ are
the bottom layers, $B=\tau_\pi\otimes\tau_\sigma$, $\chi_V=\chi_\pi\otimes\chi_\sigma$. With the product filtration, (R1), (R2) and
(R3) hold for $V$, as after Corollary \ref{mult:cor:R1R2}. We write $\lambda_\pi$, $\lambda_\sigma$ for the restrictions to $\liet$ of the
weights $\lambda$ of the two realizations, $\Gamma_\pi$, $\Gamma_\sigma$ for the graded modules of (R1), and $\Gamma_\pi^0$,
$\Gamma_\sigma^0$ for their parts over the components $Q_\pi^0$, $Q_\sigma^0$ of $\mathcal X$.

\begin{lemma}\label{mult:lem:oggpweights}
Up to the signs of their last coordinates, $\lambda_\pi=(a_1,\dots,a_{\lfloor n/2\rfloor})$ and
$\lambda_\sigma=(b_1,\dots,b_{\lfloor(n-1)/2\rfloor})$, and $\Gamma(\mathcal X,\Ll')^{G_0}\neq0$ for $\Ll'=\Ll\otimes\det N^{-1}$.
Hence \textup{(M)} holds at every non-open orbit for the cocharacters of Proposition \ref{mult:prop:oggplp}, also for
$\Ll'\otimes\varepsilon'^{-1}$, $\varepsilon'$ a character of $L$.
\end{lemma}

\begin{proof}
By Lemma \ref{mult:lem:oggprealization} and \cite[Lemma~\xnum{ind:lem:coefficientweight}{3.11}]{indfunct}, $\lambda_\pi$ is the restriction to $\liet$ of the highest
weight of $E_a$ with respect to $\lieb$. Let $n=2k$. Then $\liec=\liet$, and the highest weight of $E_a$ for the positive system of
the proof of Lemma \ref{mult:lem:oggprealization} is $(a_1,\dots,a_{k-1},\epsilon a_k)$. Let $n=2k+1$. The weights of $\liec$ on
$\CC^{n+1}$ are $\pm f_1,\dots,\pm f_{k+1}$ with $f_i|_\liet=e_i$ for $i\leq k$ and $f_{k+1}|_\liet=0$, the roots $\pm f_i\pm f_j$ are
non-zero on $\liet$, and $\lieb$ is defined by $\xi\in\liet$ with $\xi_1>\cdots>\xi_k>0$; so the highest weight of $E_a$ is
$\sum_{i\leq k}a_if_i\pm a_{k+1}f_{k+1}$, with restriction $(a_1,\dots,a_k)$ to $\liet$. The same holds for $\sigma$, with $n-1$ in place
of $n$. By (Br) for $\SO(n+1,\CC)\supseteq\SO(n,\CC)$, $\Hom_{\SO(n,\CC)}(E_a\otimes E_b,\CC)\neq0$ gives, for $n=2k$,
$a_1\geq b_1\geq\cdots\geq b_{k-1}\geq a_k\geq|b_k|$, and for $n=2k+1$, $a_1\geq b_1\geq\cdots\geq a_k\geq b_k\geq|a_{k+1}|$. In both
cases $\lambda_\pi$ and $\lambda_\sigma$ interlace for $\SO(n)\supseteq\SO(n-1)$ in the sense of (Br), the last coordinates in absolute
value. By \eqref{mult:eq:canonicalbundles}, $\Ll'=\Ll_{\lambda_\pi}\boxtimes\Ll_{\lambda_\sigma}$ on $\mathcal X$, and by the Borel--Weil theorem
of section~\ref{mult:sec:hodge}, $\lambda$ being admissible, $\Gamma(\mathcal X,\Ll')^{G_0}=\big(V_{-w_{0,K}\lambda_\pi}\otimes
V_{-w_{0,K}\lambda_\sigma}\big)^{\SO(n-1)}$, which is non-zero by (Br), $-w_{0,K}$ and the passage to the dual changing at most the signs
of the last coordinates. Characters of $L$ are trivial on $G_0$, and Lemma \ref{mult:lem:lpmonotone} gives (M), the cocharacters of
Proposition \ref{mult:prop:oggplp} satisfying (a) of Definition \ref{mult:def:lp}.
\end{proof}

\begin{lemma}\label{mult:lem:oggpcomponents}
For both characters $\varepsilon'$ of $L$ and all $i,d\geq0$,
$\dim\Hom_L\big(H_i(F;\Gamma_\pi\otimes\Gamma_\sigma)_d,\varepsilon'\big)=\dim H_i(F;\Gamma_\pi^0\otimes\Gamma_\sigma^0)_d^{\SO(m)}$. In particular
\textup{(G7)} holds, with equality.
\end{lemma}

\begin{proof}
The proof of Lemma \ref{mult:lem:rscomponents} applies, with $\Oo(\mathsf V_m)\cong L$ and the parities exchanged. Let $n$ be even. Then
$Q_\sigma$ is connected and $Q_\pi$ has two components. The element $\delta$ of $L$ which is $-1$ on $\mathsf V_m$ is, as an element of
$H'$, the element $-{\bf1}_n$, which is central, $n$ being even; so it acts on $\Gamma_\sigma$, which lives over the connected
$Q_\sigma$, by a scalar. It acts on $F=\lies_{H'}\cong\mathsf V_m\otimes\det$ by $(-1)\cdot(-1)^{n-1}=1$, and as an element of $K'\cong\Oo(\mathsf V)$
it is $\diag(-{\bf1}_m,1)$, of determinant $-1$, which exchanges the two components of $Q_\pi=Q(\mathsf V)$. The argument for $n$ odd in
the proof of Lemma \ref{mult:lem:rscomponents} gives the claim. Let $n$ be odd. Then $Q_\pi$ is connected, $Q_\sigma$ has two components,
and $\Gamma_\pi\otimes\Gamma_\sigma$ is induced from $\Gamma_\pi\otimes\Gamma_\sigma^0$ as an $L$-equivariant $S(F)$-module; Frobenius reciprocity
gives the claim, as in the case $n$ even there. (G7) follows from (R3) as in the proof of Lemma \ref{mult:lem:rscomponents}.
\end{proof}

{\em The analytic input.} We deduce (An) from the local Gan--Gross--Prasad conjecture for tempered representations of
real special orthogonal groups, as proved by Luo \cite{luo2020} and, for the characters of the distinguished members, by
Chen and Luo \cite{chenluo2022}. The former is a preprint, and we use the following statements of these two papers as hypotheses (Remark
\ref{mult:rmk:oggppreprints}), for the codimension one case of \cite[\S2.1]{luo2020}. Here $(W,\mathsf W)$ is an admissible
pair of real quadratic spaces with $\mathsf W=W\oplus D$, where $D$ is an anisotropic line, and
$H_W=\Delta\SO(W)\subseteq\SO(W)\times\SO(\mathsf W)$. For an irreducible tempered Casselman--Wallach representation
$\Pi$ of $\SO(W)\times\SO(\mathsf W)$, let $m(\Pi)$ denote the dimension of the space of continuous $H_W$-invariant
linear forms on $\Pi$ \cite[p.~10]{luo2020}, \cite[p.~2 and (2.3.5)]{chenluo2022}.
\begin{itemize}
\item[(L1)] \cite[Theorem 8.3.2]{luo2020}: if the pair is quasi-split, then for every tempered L-parameter $\phi$ of
$\SO(W)\times\SO(\mathsf W)$ there is exactly one $\Pi$ in the union of the L-packets $\Pi_{G_\alpha}(\phi)$ over the relevant pure inner
forms $G_\alpha=\SO(W_\alpha)\times\SO(W_\alpha\oplus D)$ with $m(\Pi)=1$; the relevant pure inner forms are those of
\cite[(2.2.1)--(2.2.5) and Remark 2.2.1]{chenluo2022}.
\item[(L2)] \cite[Corollary 3.0.7\,(1)]{luo2020}: if $\Pi=i_P^{G}(\varsigma)$ is induced from an irreducible tempered representation
$\varsigma$ of a Levi subgroup of the shape of \cite[(3.0.2)--(3.0.7)]{luo2020}, then $m(\Pi)=m(\tilde\varsigma)$ for the
component $\tilde\varsigma$ of $\varsigma$ on the smaller pair.
\item[(CL)] \cite[Theorem 2.3.2]{chenluo2022}: for the Whittaker datum fixed there and Vogan's parametrization of the
packets by characters of the component group $S_\phi$ \cite[(2.3.1)]{chenluo2022}, the member $\Pi_\phi$ of (L1) has the
character $\chi_\phi$ of \cite[(2.3.4)]{chenluo2022}.
\end{itemize}
Moreover we use Blattner's formula \cite[Theorem (1.3)]{hechtschmid1975}. For $t\in\frac12\ZZ_{>0}$ let
$\phi_t=\mathrm{Ind}_{\CC^\times}^{W_\RR}(z/\bar z)^t$, two-dimensional, symplectic with trivial determinant for $t\in\frac12+\ZZ$
and orthogonal with determinant $\sgn$ for $t\in\ZZ$; for the additive character $\psi_\RR(x)=e^{2\pi ix}$,
$\varepsilon(\frac12,\phi_t,\psi_\RR)=i^{2t+1}$, and $\phi_t\otimes\phi_u=\phi_{t+u}\oplus\phi_{|t-u|}$.

\begin{proposition}\label{mult:prop:oggpexistence}
Let $n\geq3$ and $\pi$, $\sigma$, $\psi$ as above, and assume \textup{(L2)}, and for $n$ even also \textup{(L1)} and \textup{(CL)}. Then
$\dim\Hom_H(\pi^\infty\hat\otimes\sigma^\infty,\psi)=1$.
\end{proposition}

\begin{proof}
Let $\mathsf W=\RR^{n,1}$, $W=\RR^{n-1,1}=e_0^\perp$, so that $\pi^\infty\hat\otimes\sigma^\infty$ is a representation of
$\SO(\mathsf W)\times\SO(W)$ and $H=H_W$; $\pi$, $\sigma$ are tempered with the infinitesimal characters of $E_a$, $E_b$, regular and
integral.

{\em Reduction to $\psi=1$.} $\chi^-$ on $H$ is the restriction of $\chi^-$ on $\SO(W)$, so that
$\Hom_H(\pi^\infty\hat\otimes\sigma^\infty,\chi^-)=\Hom_H(\pi^\infty\hat\otimes(\sigma\otimes\chi^-)^\infty,1)$, and $\sigma\otimes\chi^-$ is
again as in the statement, with the same $E_b$. So it suffices to treat $\psi=1$, for all $\sigma$.

{\em Packets.} For $N=2k$ the tempered representations of $\SO(2k,1)$ with the infinitesimal character of $E_a$ are
the discrete series: $\mathrm{Ind}_{\SO_0(2k,1)}^{\SO(2k,1)}\pi^+$, $\pi^\pm$ the two discrete series of $\SO_0(2k,1)$ with
Harish-Chandra parameters $(l_1,\dots,l_{k-1},\pm l_k)$, $l_i=a_i+k-i+\frac12$, which are exchanged by
$\SO(2k,1)\smallsetminus\SO_0(2k,1)$, so that the induced representation is irreducible and invariant under $\otimes\chi^-$; it is the
only member of its L-packet, of parameter $\oplus_i\phi_{l_i}$. A non-discrete tempered representation with this
infinitesimal character would be a constituent of a unitary principal series induced from $\SO(2k-1)$, whose infinitesimal
character has a coordinate $0$, which $(l_i)$ has not. For $N=2k+1$ there is no discrete series. The tempered representations with the infinitesimal character of $E_a$ (for
which $a_{k+1}=0$) are the $\pi_\eta=\eta\rtimes\tau$ ($\eta\in\{1,\sgn\}$), induced from the maximal parabolic subgroup
with Levi factor $\GL_1(\RR)\times\SO(2k)$, where $\tau$ is the representation of $\SO(2k)$ of highest weight
$(a_1+1,\dots,a_k+1)$. Because the infinitesimal character is real, the continuous parameter is $0$, and the
infinitesimal character determines $\tau$ up to the sign of its last coordinate. The non-trivial Weyl element changes
that sign and fixes $\eta$, and $a_k+1\neq0$; hence $\pi_\eta$ is irreducible and
$\eta\rtimes\tau\cong\eta\rtimes\tau^-$. By the compatibility of the parametrization with parabolic induction (cf.\
\cite[proof of Lemma 5.1.1]{chenluo2022}), $\pi_\eta$ is the only member of its L-packet, which has parameter
$\oplus_i\phi_{k_i}\oplus2\eta$ with $k_i=a_i+k+1-i$. Moreover $\pi_{\sgn}=\pi_1\otimes\chi^-$.

{\em Odd $n=2k+1$.} Here $\pi=\pi_\eta$ and $\sigma$ is the discrete series of $\SO(2k,1)$ with parameters $l_j=b_j+k-j+\frac12$.
Let $w_-\in W$ with $(w_-,w_-)=-1$, $z=e_0+w_-$, and $\tilde{\mathsf W}=\langle z,e_0-w_-\rangle^\perp\cong\RR^{2k,0}$. The stabilizer of
$\RR z$ in $\SO(\mathsf W)$ is a parabolic subgroup with Levi factor $\GL(\RR z)\times\SO(\tilde{\mathsf W})$, and
$W=\tilde{\mathsf W}\oplus\RR w_-$, so that $(\tilde{\mathsf W},W)$ is an admissible pair with $H_{\tilde{\mathsf W}}=\SO(2k)$ compact. By
(L2), $m(\sigma\boxtimes\pi_\eta)=\dim\Hom_{\SO(2k)}(\sigma^\infty\otimes\tau,\CC)=[\sigma|_{\SO(2k)}:\tau^\vee]$. By Blattner's
formula for $\pi^+$ of $\SO_0(2k,1)$, with lowest $K$-type $\Lambda=(b_1+1,\dots,b_k+1)$, the only positive non-compact roots
$e_1,\dots,e_k$ being linearly independent, $[\sigma^+:\nu]=\sum_{w\in W(D_k)}\epsilon(w)\mathcal P(w(\nu+\rho_c)-\Lambda-\rho_c)$ with
$\mathcal P$ the indicator of $\NN^k$; if $\nu_k\leq0$ no term contributes, and if $\nu_k>0$ only permutations contribute, and the
sum is $\det(1[x_j\geq y_i])_{i,j}$ with $x=\nu+\rho_c$, $y=\Lambda+\rho_c$ strictly decreasing, which is $1$ if
$x_i\geq y_i>x_{i+1}$ for all $i$ and $0$ otherwise. So $[\sigma^+:\nu]=1$ if $\nu_1\geq\Lambda_1\geq\nu_2\geq\cdots\geq\nu_k\geq\Lambda_k$
and $0$ otherwise, and $[\sigma^-:\nu]$ is obtained by changing the sign of $\nu_k$. As $\tau^\vee$ has highest weight
$(a_1+1,\dots,\pm(a_k+1))$, $[\sigma|_{\SO(2k)}:\tau^\vee]=1$ if $a_1\geq b_1\geq a_2\geq\cdots\geq a_k\geq b_k$, i.\,e.\ if $a$, $b$
interlace, which they do by hypothesis.

{\em The characters for $\SO(2k,1)$.} The det-factors of \cite[(2.3.4)]{chenluo2022} depend only on $n$, and
$\varepsilon(\frac12,\phi_t\otimes\phi_u,\psi_\RR)$ is $+1$ for $t>u$ and $-1$ for $u>t$ ($t\in\frac12+\ZZ$, $u\in\ZZ$), while
$\varepsilon(\frac12,\phi_t\otimes2\eta,\psi_\RR)=1$; so $\chi_\phi$ depends only on the relative order of the Harish-Chandra coordinates. As
$l_i>k_i$ if and only if $a_i\geq b_i$, and $k_i>l_{i+1}$ if and only if $b_i\geq a_{i+1}$ (and likewise for $n$ odd), the order is
the interlacing one: $l_1>k_1>l_2>\cdots>k_{k-1}>l_k$ for $n=2k$, $k_j=b_j+k-j$, and $k_1>l_1>\cdots>k_k>l_k$ for $n=2k+1$. For $n=2k$
and the generator $\delta_{l_i}$ of $S_\phi$ attached to $\phi_{l_i}$, \cite[(2.3.4)]{chenluo2022} gives, on the
$\SO(\mathsf W)$-component, $(-1)^{k-1}(-1)^{p_i}$ with $p_i=\#\{j:k_j>l_i\}=i-1$, i.\,e.\ $(-1)^{k+i}$; for $n=2k+1$ the same
computation gives $(-1)^{k+j}$ at $\delta_{l_j}$ on the $\SO(W)$-component. Let $\pi_l$ be the discrete series of $\SO(2k,1)$ with
parameter $\oplus_i\phi_{l_i}$, $l_i=a_i+k-i+\frac12$. By the odd case for $2k+1$ in place of $n$, with $\pi_l$ on the smaller group and
$\pi_\eta$ of coefficient $(a_1,\dots,a_k,0)$ on the larger one, which interlace, $m(\pi_l\boxtimes\pi_\eta)=1$; by (L1) and (CL) the
character of $\pi_l$ on $S_{\oplus\phi_{l_i}}$ is therefore $\chi_{\pi_l}(\delta_{l_i})=(-1)^{k+i}$, for the unique Whittaker datum of the
split adjoint group $\SO(2k+1)$, Vogan's parametrization of $\SO(W)\times\SO(\mathsf W)$ being the product of those of the factors.

{\em Even $n=2k\geq4$.} Here $\pi=\pi_l$ is the discrete series of $\SO(2k,1)$ and $\sigma=\sigma_\eta$ on $\SO(2k-1,1)$. The relevant
pure inner forms are $W_\alpha=\RR^{2k-1-2j,2j+1}$, $W_\alpha\oplus D=\RR^{2k-2j,2j+1}$, $0\leq j\leq k-1$, and $W_\alpha\oplus D$ determines
$W_\alpha$. By (L1) there is a unique $\sigma'\boxtimes\pi'$ in the Vogan packet of $\phi$ with $m=1$, and by (CL) $\chi_{\pi'}$ is the
$\SO(\mathsf W)$-component of $\chi_\phi$, which is $(-1)^{k+i}=\chi_{\pi_l}(\delta_{l_i})$ as $a$, $b$ interlace. Vogan's
parametrization being a bijection, $\pi'=\pi_l$, on $\RR^{2k,1}$; then $W_\alpha=\RR^{2k-1,1}$ and $\sigma'=\sigma_\eta$. So
$m(\sigma_\eta\boxtimes\pi_l)=1$.

{\em Continuity.} In all cases $m=1$ is the dimension of the space of continuous $H$-invariant forms on
$\pi^\infty\hat\otimes\sigma^\infty$ \cite[p.~10]{luo2020}; this is the assertion.
\end{proof}

For the present datum, $V^\infty=\pi^\infty\hat\otimes\sigma^\infty$, the hypothesis (An) of section~\ref{mult:sec:hypothesesA} reads:
\begin{itemize}
\item[(An)] there is a non-zero continuous $H$-equivariant functional $\Lambda:\pi^\infty\hat\otimes\sigma^\infty\to\CC_\psi$.
\end{itemize}
By Proposition \ref{mult:prop:oggpexistence} it follows from (L2), for $n$ even together with (L1) and (CL);
these are statements of \cite{luo2020}, a preprint, and of \cite{chenluo2022}. We carry (An) as a hypothesis in (3) and (4) of the following theorem.

\begin{theorem}[Theorem O]\label{mult:thm:O}
Let $n\geq3$ and $\pi$, $\sigma$, $\psi$ as above. Then:
\begin{itemize}
\item[(1)] $\Hom_L\big(\mathbb H^{-i}(\mathcal X_Q,\mathcal K^Q_d),\varepsilon'\big)\cong\delta_{i0}\delta_{d0}\,\CC$ for both characters
$\varepsilon'$ of $L$ and all $i,d\geq0$;
\item[(2)] $V=B+W_\psi(V)$, $\dim\Hom_{\lieh,L}(V,\psi)\leq1=\dim\Hom_L(B,\varepsilon)$, and the restriction to $B$ is injective;
\item[(3)] if \textup{(An)} holds, then $\dim\Hom_H(\pi^\infty\hat\otimes\sigma^\infty,\psi)=1$, $\Hom_{\lieh,L}(V,\psi)=\CC\cdot\Lambda|_V$, every
element of it is continuous and extends uniquely to an $H$-equivariant functional;
\item[(4)] if \textup{(An)} holds, then the restriction maps $\Hom_H(V^\infty,\psi)\to\Hom_{\lieh,L}(V,\psi)\to\Hom_L(B,\varepsilon)$ are isomorphisms of lines,
and $\Lambda|_B\neq0$.
\end{itemize}
Here $\Lambda$ is a non-zero element of $\Hom_H(\pi^\infty\hat\otimes\sigma^\infty,\psi)$, which exists by \textup{(An)}.
\end{theorem}

\begin{proof}
(R1) and (R2) hold by Lemma \ref{mult:lem:oggprealization}, and (R3) as noted there. (G1): $\mathcal X$ is a product of flag
varieties, and the orbits are those of Theorem \ref{mult:thm:rsorbits} for the datum of size $m$. (G2), (G3): $\lies_{H'}$ is
self-dual, and the slices are as in section~\ref{mult:sec:caseRSreal}. (G4): Proposition \ref{mult:prop:oggplp}. (G5) in the form (M):
Lemma \ref{mult:lem:oggpweights}. (G6): $S_0$ is trivial by Theorem \ref{mult:thm:rsorbits}\,(iii) and $Z_{y_0}=0$ by Proposition
\ref{mult:prop:oggplp}, so that Corollary \ref{mult:cor:openorbitreductive} applies. (G7): Lemma \ref{mult:lem:oggpcomponents}.

By Propositions \ref{mult:prop:axiomsG} and \ref{mult:prop:openorbitterm}, with $Z_{y_0}=R_{y_0}=0$ and $S_0=1$,
$\mathbb H^{-i}(\mathcal X,\mathcal K_d\otimes\varepsilon'^{-1})^{G_0}\cong\delta_{i0}\delta_{d0}\Ll_{y_0}$, a line, for both $\varepsilon'$, and by
Lemma \ref{mult:lem:oggpcomponents} and \eqref{mult:eq:koszulhomology} this is (1). For $i=d=0$, (1) and (R3) give
$\dim\Hom_L(B,\varepsilon)=1$ for both characters $\varepsilon$ of $L$. Theorem \ref{mult:thm:A}\,(1) gives (2). Under (An), Theorem
\ref{mult:thm:A}\,(2) gives (C3) and (C5), which, with (C2), are (3) and (4).
\end{proof}

\begin{remark}\label{mult:rmk:oggppreprints}
Assertions (1) and (2) of Theorem O do not depend on \cite{luo2020} and \cite{chenluo2022}; (3) and (4) are stated under (An),
which by Proposition \ref{mult:prop:oggpexistence} follows from (L1), (L2) and (CL), statements of these papers. For $n$ odd only
(L2) and Blattner's formula enter. The
proofs of (L1) and (L2) in \cite{luo2020} are by reference to the corresponding arguments for unitary groups of
Beuzart-Plessis, said to apply verbatim, and to Luo's thesis.
\end{remark}

{\em Relation to the literature.} The continuous multiplicity, $\dim\Hom_H(\pi^\infty\hat\otimes\sigma^\infty,\psi)=1$
at interlacing coefficients and $0$ otherwise, is a case of the theorems of Sun and Zhu \cite{sunzhu2012}, Luo, and
Chen--Luo. Automatic continuity for $(\Oo(1,n),\Oo(1,n-1))$ is known for spherical principal series and their
subquotients \cite[Corollary 4.12]{frahmorsted2019}, and for trivial $\sigma$ the pair is symmetric. For tempered
cohomological representations with non-trivial coefficients, Theorem O adds the bound at the level of Harish-Chandra
modules, the injectivity of the restriction to the bottom layer, and, under (An), the automatic continuity and the
isomorphisms with the bottom layer.

\subsection{Orthogonal groups of higher signature}\label{mult:sec:caseOGGPq}

Let $p\geq0$ and $q\geq2$ with $p+q\geq3$, $G'=\SO(p+1,q)$ and $H'=\SO(p,q)$, embedded as the stabilizer of a vector $e_0$ of
norm $1$, $G=G'\times H'$, $H=\Delta H'$, $K'=\mathrm S(\Oo(p+1)\times\Oo(q))$, $L'=\mathrm S(\Oo(p)\times\Oo(q))$, $L=\Delta L'$, and
$$
d=\lfloor\tfrac{p+1}2\rfloor,\qquad r=\lfloor\tfrac p2\rfloor,\qquad c=\lfloor\tfrac q2\rfloor\;\geq\;1.
$$
For $q=1$ this is the situation of section~\ref{mult:sec:caseOGGP}, with $n=p+1$. Tempered cohomological representations
of $G'$ and $H'$ are defined as there. For $p\geq1$ the continuous characters of $H$ are $1$ and $\chi^-$, the character of
$H'/H'^0\cong\ZZ/2$, as $H'^0$ is semisimple; for $p=0$, $H'=\SO(q)$ is compact and connected, $q\geq3$, and only $\psi=1$
occurs. Let $\psi$ be a continuous character of $H$ and $\varepsilon=\psi|_L$. In this subsection we treat the
representations whose Harish-Chandra order satisfies a condition (O$^+$), the analogue of the Gan--Gross--Prasad orders with
$+$-interlacing of section~\ref{mult:sec:unitary}; the result, Theorem O$'$ below, is of the shape of Theorem G.

\subsubsection{The setting}\label{mult:sec:oqsetting}

Let $\mathsf V=\mathsf V_p\oplus\CC e_0$ be the datum of size $p$ of section~\ref{mult:sec:caseRSreal}, with the basis $(b_i)$ of
$\mathsf V_p$, the flag $x'=\mathsf V_\bullet$, $B_L$, $T_L$, $e_a$, $e_a^\vee$ and $T_J$ as there; $\mathsf V$ and $\mathsf V_p$ are the complexified
standard representations of $\SO(p+1)$ and $\SO(p)$. Let $\mathsf U$ be the complexified standard representation of $\SO(q)$, with basis
$g_1,\dots,g_c,[g_0],g_{-c},\dots,g_{-1}$ (where $g_0$ is present for $q$ odd), satisfying $(g_k,g_{-l})=\delta_{kl}$ and
$(g_k,g_l)=(g_{-k},g_{-l})=0$ for $k,l\geq1$, together with $(g_0,g_0)=1$ and $g_0\perp g_{\pm k}$. Let $x'_-$ be the
flag $\langle g_1\rangle\subset\cdots\subset\langle g_1,\dots,g_c\rangle$, let $B_q$ be its stabilizer in
$\SO(\mathsf U)$, and let $T_q\subseteq B_q$ be the torus acting on $g_{\pm k}$ by $t_k^{\pm1}$ and trivially on $g_0$.
Write $\eta_k\in X^*(T_q)$ for the character $t\mapsto t_k$ and $\eta_k^\vee\in X_*(T_q)$ for the dual basis. Then
$\lieg'=\lieso(\mathsf V\oplus\mathsf U)$ with $\liek'=\lieso(\mathsf V)\oplus\lieso(\mathsf U)$ and
$\lies'=\{X_{v\otimes u}\}$, where $X_{v\otimes u}(x)=(u,x)v-(v,x)u$; the map $v\otimes u\mapsto X_{v\otimes u}$ is a
$K'$-equivariant isomorphism $\mathsf V\otimes\mathsf U\to\lies'$. Likewise $\lieh'=\lieso(\mathsf V_p\oplus\mathsf U)$,
$\liel'=\lieso(\mathsf V_p)\oplus\lieso(\mathsf U)$, and $\lies_{H'}\cong\mathsf V_p\otimes\mathsf U$. The trace form
satisfies $\tr(X_{v\otimes u}X_{v'\otimes u'})=-2(v,v')(u,u')$, so that the orthogonal projection $\pr:\lies'\to\lies_{H'}$ is
$\pr_{\mathsf V_p}\otimes\mathrm{id}$, and on $\liek'$ it is the compression of Lemma \ref{mult:lem:rscompression} on $\lieso(\mathsf V)$ and the
identity on $\lieso(\mathsf U)$. Here $G_0=\SO(\mathsf V_p)\times\SO(\mathsf U)$, acting diagonally, and (U0) holds for the trace forms.

{\em The flags.} Let $\lieb_\pi$ be a $\theta$-stable Borel subalgebra of $\lieg'$. It contains a $\theta$-stable Cartan subalgebra
$\liec$, fundamental, with $\liet=\liec\cap\liek'$ a Cartan subalgebra of $\liek'$, and $\liec=\liet$ unless $p+1$ and $q$ are odd, when
$\dim\liec\cap\lies'=1$. As $\liec$ has no real roots, $\lieb_\pi$ is spanned by $\liec$ and the root spaces of the roots which are positive on
an element $\xi\in\liet$ on which no root vanishes. Let $u_1,\dots,u_d\in\mathsf V$ and $v_1,\dots,v_c\in\mathsf U$ be isotropic
$\liet$-eigenvectors on which $\xi$ takes non-negative values $\xi^+_1>\cdots>\xi^+_d$ and $\xi^-_1>\cdots>\xi^-_c$, the absolute
values of the eigenvalues of $\xi$ on $\mathsf V$ and $\mathsf U$ (a vanishing value occurs at most once, for the last coordinate if
$\dim(\mathsf V\oplus\mathsf U)$ is even, and then either of the two isotropic eigenvectors is taken). The isotropic flag of $\mathsf V\oplus\mathsf U$
spanned successively by these vectors, in the order of decreasing $\xi$-values, is stabilized by $\lieb_\pi$, and is maximal unless $p+1$ and $q$
are odd, when it has the length $\frac{p+q-1}2$ and its stabilizer is still a Borel subalgebra, namely $\lieb_\pi$; we call
$$
p_+=(W_1\subset\cdots\subset W_d),\quad W_i=\langle u_1,\dots,u_i\rangle,\qquad p_-=(D_1\subset\cdots\subset D_c),\quad D_j=\langle v_1,\dots,v_j\rangle,
$$
the {\em flags} of $\lieb_\pi$, and complete them to the self-dual flag $W_\bullet$ of $\mathsf V$, $W_{p+1-i}=W_i^\perp$, and to
bases $u_{\pm i}$, $[u_0]$, $v_{\pm j}$, $[v_0]$ of $\liet$-eigenvectors, $(u_i,u_{-i'})=\delta_{ii'}$, $(v_j,v_{-j'})=\delta_{jj'}$. Put
$$
\rho_\pi(j)\;=\;\#\{i:\xi^+_i>\xi^-_j\},\qquad 1\leq j\leq c,
$$
a weakly increasing function. A maximal isotropic flag of $\mathsf V\oplus\mathsf U$ stabilized by $\lieb_\pi$ is unique if
$\dim(\mathsf V\oplus\mathsf U)$ is odd, and unique in its $\SO(\mathsf V\oplus\mathsf U)$-orbit otherwise; if $p+1$ and
$q$ are odd, the flag above is unique since it is determined by $\lieb_\pi$. Because
$K'_\CC\subseteq\SO(\mathsf V\oplus\mathsf U)$ and the flag determines $\lieb_\pi$, the map
$\Ad(k)\lieb_\pi\mapsto(kp_+,kp_-)$ ($k\in K'_\CC$) identifies the closed orbit $Q_\pi=K'_\CC\lieb_\pi$ with a
$K'_\CC$-orbit in $Q(\mathsf V)\times Q(\mathsf U)$, which is a union of connected components. At every point of
$Q_\pi$, the function $\rho_\pi$ is defined, and the analogue of the following
lemma holds, with the transported flags and bases. Likewise for a $\theta$-stable Borel subalgebra
$\lieb_\sigma$ of $\lieh'$, with $\mathsf V_p$, flags $p'_+$, $p'_-$ of lengths $r$, $c$, and $\rho_\sigma(k)=\#\{i:\xi'^+_i>\xi'^-_k\}$.

\begin{lemma}\label{mult:lem:oqborel}
In this notation,
$$
\lieu_\pi\cap\lies'\;=\;\bigoplus_{j=1}^c\big(W_{\rho_\pi(j)}^\perp\otimes v_j\;\oplus\;W_{\rho_\pi(j)}\otimes v_{-j}\big)\;\big[\oplus\;W_d\otimes v_0\big],
$$
and $\lieb_\pi\cap\lies'$ is the same space with $W_d^\perp\otimes v_0$ in place of $W_d\otimes v_0$, the last summand being present for $q$ odd.
Moreover $\lieb_\pi\cap\liek'$ is the Borel subalgebra of $\liek'$ stabilizing $p_+$ and $p_-$.
\end{lemma}

\begin{proof}
$\lies'$ is the sum of its $\liet$-weight spaces, each of which, for a non-zero weight, lies in the sum of the root spaces of the
roots restricting to it, which are all positive or all negative on $\xi$; the weight $0$ occurs only on $\liec\cap\lies'$. So
$\lieu_\pi\cap\lies'$ is the sum of the weight spaces on which $\xi$ is positive, and $\lieb_\pi\cap\lies'$ adds $\liec\cap\lies'$, which
is $\CC\,u_0\otimes v_0$ if $p+1$ and $q$ are odd, and $0$ otherwise. On $x\otimes v_{\pm j}$, $x$ an eigenvector, $\xi$ takes the
value $\xi(x)\pm\xi^-_j$. It is positive on $x\otimes v_j$ unless $x=u_{-i}$ with $\xi^+_i>\xi^-_j$, i.\,e.\ $i\leq\rho_\pi(j)$, which gives
$W_{\rho_\pi(j)}^\perp$; on $x\otimes v_{-j}$ if and only if $x=u_i$ with $i\leq\rho_\pi(j)$; and on $x\otimes v_0$ if and only if $x=u_i$ with
$\xi^+_i>0$, which for $q$ odd is every $i\leq d$, $\dim(\mathsf V\oplus\mathsf U)$ being odd or $p+1$ and $q$ odd. The last assertion holds as
$\lieb_\pi$ stabilizes the flag of $\mathsf V\oplus\mathsf U$, and $\lieb_\pi\cap\liek'$ is a Borel subalgebra of $\liek'$.
\end{proof}

{\em Harish-Chandra orders.} Let $\pi$ and $\sigma$ be tempered cohomological representations of $G'$ and $H'$, and $(\lieb_1,\lambda_1)$ the
pairs of the definition, for $\pi$ and for $\sigma$. Let $\gamma^+_{\pi,1}>\cdots>\gamma^+_{\pi,d}\geq0$ and $\gamma^-_{\pi,1}>\cdots>\gamma^-_{\pi,c}\geq0$
be the absolute values of the coordinates of the restriction of $\lambda_1+\rho(\lieb_1)$ to $\liet$ in the blocks of $\lieso(p+1)$ and
$\lieso(q)$, and $\gamma^+_{\sigma,1}>\cdots>\gamma^+_{\sigma,r}\geq0$, $\gamma^-_{\sigma,1}>\cdots>\gamma^-_{\sigma,c}\geq0$ those for $\sigma$. Since $\lambda_1|_\liet$ has integral coordinates, the entries for $\pi$ lie in $\ZZ+\frac{p+1+q}2$ and those for
$\sigma$ lie in $\ZZ+\frac{p+q}2$. Indeed, in all parities the $j$-th entry of $\rho$ for $\SO(m_1,m_2)$, ordered by
absolute value, is $\frac{m_1+m_2}2-j$; this holds also when $m_1$ and $m_2$ are odd, with the coordinate on
$\liec\cap\lies'$ coming last. Hence the $N=d+r+2c$ entries are pairwise distinct. The {\em Harish-Chandra order} $\mathfrak O$ of $(\pi,\sigma)$ is their
decreasing arrangement, each entry marked $\mathrm v^+$, $\mathrm v^-$ (an entry for $\pi$ in the first, resp.\ second block) or
$\mathrm w^+$, $\mathrm w^-$ (the same for $\sigma$). We consider the condition
\begin{itemize}
\item[(O$^+$)] the odd positions of $\mathfrak O$, counted from $1$, carry $\mathrm v^+$ or $\mathrm w^-$, the even positions $\mathrm v^-$ or
$\mathrm w^+$, and the marks $+$ of $\mathfrak O$ read $\mathrm v^+\mathrm w^+\mathrm v^+\cdots$,
\end{itemize}
i.\,e.\ $\mathfrak O$ is a GGP order with $+$-interlacing in the sense of section~\ref{mult:sec:unitary}, and put
\begin{equation}
d_0\;=\;\sum_{k=1}^c\big(|\gamma^-_{\pi,k}-\gamma^-_{\sigma,k}|-\tfrac12\big).
\label{mult:eq:oqdzero}
\end{equation}
Under (O$^+$), Lemma \ref{mult:lem:ggpcomb} and its proof apply to the counts $\mathsf A_t$, $\mathsf B_t$,
$\mathsf C_t$, $\mathsf D_t$ of the marks $\mathrm v^+$, $\mathrm w^+$, $\mathrm v^-$, $\mathrm w^-$ among the first $t$
entries of $\mathfrak O$. Here the minus marks form adjacent pairs $\{\mathrm v^-_k,\mathrm w^-_k\}$, and
$\delta^0_k=1-\rho_\pi(k)+\rho_\sigma(k)$, where $\rho_\pi(k)$ is the number of marks $\mathrm v^+$ before
$\mathrm v^-_k$ and $\rho_\sigma(k)$ is the number of marks $\mathrm w^+$ before $\mathrm w^-_k$. Hence
$\rho_\pi(k)-\rho_\sigma(k)\in\{0,1\}$, $d_0\in\ZZ_{\geq0}$, and $\gamma^-_{\pi,k}-\gamma^-_{\sigma,k}$ is
$\geq\frac12$ if $\delta^0_k=0$ and $\leq-\frac12$ if $\delta^0_k=1$. Orders with (O$^+$) exist for all
$p\geq0$ and $q\geq2$, e.\,g.\ the chain of the marks $+$ followed by the minus pairs. For $q=1$, (O$^+$) is the interlacing of the
Harish-Chandra parameters, $\mathrm v\mathrm w\mathrm v\cdots$, which by the proof of Proposition \ref{mult:prop:oggpexistence} is the
condition $\Hom_{\SO(p+1,\CC)}(E_a\otimes E_b,\CC)\neq0$ of section~\ref{mult:sec:caseOGGP}. For $q\geq2$ an order of the form
$\mathrm v\mathrm w\mathrm v\cdots$ never satisfies (O$^+$): its odd positions would carry $\mathrm v^+$ and its even positions $\mathrm w^+$, while
$c\geq1$.

{\em The realization.} For $m_1\geq0$, $m_2\geq1$ let $G_{m_1,m_2}=\SO(m_1,m_2)$ and $K_{m_1,m_2}=\mathrm S(\Oo(m_1)\times\Oo(m_2))$,
and for $m_1\geq1$ let $\chi^-$ be the non-trivial character of $G_{m_1,m_2}/G_{m_1,m_2}^0\cong K_{m_1,m_2}/K_{m_1,m_2}^0\cong\ZZ/2$.

\begin{lemma}\label{mult:lem:oqrealization}
Lemma \ref{mult:lem:oggprealization} holds for $G_{m_1,m_2}$ in place of $G_N$, $m_1\geq1$, $m_2\geq2$. The closed orbit $Q$ is
connected if $m_1$ and $m_2$ are odd, and has two components, exchanged by $K_{m_1,m_2}\smallsetminus K^0_{m_1,m_2}$, otherwise.
\end{lemma}

\begin{proof}
The proof of Lemma \ref{mult:lem:oggprealization} applies, with the following changes. An element $\delta\in K_{m_1,m_2}\smallsetminus
K^0_{m_1,m_2}$ has determinant $-1$ on both blocks. If $m_1$ and $m_2$ are odd, $\delta=-{\bf1}$ is central, so that $Q$ is connected,
$K_1=K_{m_1,m_2}$ and (Out) is void. Otherwise $\delta$ exchanges the two components of the variety of isotropic flags of an
even-dimensional block, and $K_1=K^0_{m_1,m_2}$, $\chi=1$; for (Out) we show that $\mu_K=\lambda+2\rho(\lieu\cap\lies)$ has a non-zero last
coordinate in an even-dimensional block, on which $\delta$, taken as a reflection there and as $-{\bf1}$ on an odd-dimensional block,
acts by a change of sign. Here $\liec=\liet$, and the weights of $\liet$ on $\lies\cong\CC^{m_1}\otimes\CC^{m_2}$ are the $\pm x_i\pm y_j$, together
with the $\pm y_j$ if $m_1$ is odd and the $\pm x_i$ if $m_2$ is odd, $x_i$, $y_j$ the coordinates of the two blocks. Let $\xi$ define
$\lieb$, with coordinates $\xi_i$, $\xi'_j$, numbered such that their absolute values decrease in each block, so that $\Delta_K^+$ is the
standard positive system and $\mu_K$, being $\Delta_K^+$-dominant, has in each block coordinates of decreasing absolute values. If $m_1$ is odd and $m_2=2c$, let $\epsilon$ be the sign of $\xi'_c$; then $\epsilon y_c\in\Delta(\lieu\cap\lies)$,
and $\pm x_i+\epsilon y_c\in\Delta(\lieu\cap\lies)$ for the $i$ with $|\xi_i|<|\xi'_c|$, while for the other $i$ the two roots $\epsilon_ix_i\pm y_c$ of
$\Delta(\lieu\cap\lies)$ cancel in the coordinate $y_c$; so the last coordinate of $2\rho(\lieu\cap\lies)$ in the second block is
$\epsilon(1+2\#\{i:|\xi_i|<|\xi'_c|\})$, and $\epsilon\lambda_{y_c}\geq0$ by admissibility, $\epsilon y_c$ being a root of $\lieu$. The case $m_1$ even,
$m_2$ odd is symmetric. If $m_1=2a$ and $m_2=2c$ are even, and, say, $|\xi_a|>|\xi'_c|$, then $\epsilon x_a\pm y_c$, $\epsilon$ the sign of $\xi_a$,
lie in $\Delta(\lieu\cap\lies)$, the last coordinate of $2\rho(\lieu\cap\lies)$ in the first block is $2\epsilon\#\{j:|\xi'_j|<|\xi_a|\}$, of
absolute value $\geq2$, and $\epsilon\lambda_{x_a}\geq|\lambda_{y_c}|\geq0$ by admissibility; symmetrically if $|\xi'_c|>|\xi_a|$. In each case the last
coordinate of $\mu_K$ in the block concerned is non-zero, and $\Gamma(Q^0,\Ll_{\mu_K})=V_{-w_{0,K}\mu_K}$ is not isomorphic to its conjugate
under $\delta$.
\end{proof}

For $p=0$, $H'=\SO(q)$ is compact, $\sigma$ is finite-dimensional, $Q_\sigma$ is the flag variety of $\SO(q,\CC)$, the normal bundle is $0$, and (R1), (R2)
hold for $\sigma$ with $\mathrm{Fil}_0=\sigma$, the bottom layer $\tau_\sigma=\sigma$, by the Borel--Weil theorem of section~\ref{mult:sec:hodge}. We
apply the lemma to $\pi$ on $G'=G_{p+1,q}$ and, for $p\geq1$, to $\sigma$ on $H'=G_{p,q}$; $\tau_\pi$, $\tau_\sigma$ are the bottom layers,
$B=\tau_\pi\otimes\tau_\sigma$, $\chi_V=\chi_\pi\otimes\chi_\sigma$, and with the product filtration (R1), (R2) and (R3) hold for $V=\pi\otimes\sigma$,
as after Corollary \ref{mult:cor:R1R2}. Let $(\lieb,\lambda)$ be the pairs of the lemma, for $\pi$ and for $\sigma$ (for $p=0$ and $\sigma$: the Borel subalgebra and the weight
of the Borel--Weil realization). As $(\lieb',\lambda')=(\lieb_1,\lambda_1)$,
$\lambda+\rho(\lieb)=-w_{0,K}(\lambda_1+\rho(\lieb_1))$ on $\liet$ (section~\ref{mult:sec:geometricrealization}), with the same absolute values of the
coordinates in each block. We take $\xi=\lambda+\rho(\lieb)$ in the definition of the flags, for $\lieb_\pi=\lieb$ and for $\lieb_\sigma$ the
Borel subalgebra of the lemma for $\sigma$; it is regular, $\lambda$ being admissible, and vanishes on $\liec\cap\lies'$. Then
$\xi^\pm_i=\gamma^\pm_{\pi,i}$, $\rho_\pi(k)$ is the number of marks $\mathrm v^+$ before $\mathrm v^-_k$, and likewise for $\sigma$. The weight
$\lambda$ is dominant for $\lieb$, and $\rho(\lieb)$ is $\frac{p+1+q}2-t$ on the vector in position $t$ of the flag of $\lieb$; so in the
coordinates of the flags, $\lambda=\sum_i\lambda^+_{\pi,i}\,\mathrm{wt}\,u_i+\sum_j\lambda^-_{\pi,j}\,\mathrm{wt}\,v_j$ with, along $\mathfrak O$,
\begin{equation}
\lambda_z=\begin{cases}\gamma_z-\frac{p+q-1}2+\#\{\mathrm v\mbox{ before }z\},&z\mbox{ marked }\mathrm v^\pm,\\
\gamma_z-\frac{p+q-2}2+\#\{\mathrm w\mbox{ before }z\},&z\mbox{ marked }\mathrm w^\pm,\end{cases}
\label{mult:eq:oqlambda}
\end{equation}
the second formula for $\lambda_\sigma$. The two expressions differ from those for $\lambda'$ in section~\ref{mult:sec:ggpD}, with $n=p+q$, by the constant
$\frac12$. The entries for $\pi$ lie in $\ZZ+\frac{p+q+1}2$ and those for $\sigma$ in $\ZZ+\frac{p+q}2$, entries of the
same group differ by at least $1$, and entries of different groups differ by at least $\frac12$. Under (O$^+$), Lemma
\ref{mult:lem:ggpmonotone} and its proof therefore hold for the vector $\tilde\lambda$ obtained from the $\lambda_z$ by
subtracting $1$ at the first entry of each minus pair. By the definition of $\Ll_\nu$ in section~\ref{mult:sec:hodge},
the fibre of $\Ll_\lambda$ at the base point has weight $-\lambda$. Transporting by $K'_\CC$, we find that at a point of
$Q_\pi$ fixed by a torus $T$, with flags $W_\bullet$ and $D_\bullet$, the fibre has $T$-weight
$-\sum_i\lambda^+_{\pi,i}\,\mathrm{wt}(W_i/W_{i-1})-\sum_j\lambda^-_{\pi,j}\,\mathrm{wt}(D_j/D_{j-1})$, and likewise
for $\sigma$. By
\eqref{mult:eq:canonicalbundles}, $\Ll'=\Ll\otimes\det N^{-1}=\Ll_{\lambda_\pi}\boxtimes\Ll_{\lambda_\sigma}$.

{\em Components.} $Q_\pi$ is connected if $p+1$ and $q$ are odd and has two components otherwise, and likewise $Q_\sigma$ with $p$ in
place of $p+1$; for $p=0$, $Q_\sigma$ is connected. Let $\mathcal X_Q=Q_\pi\times Q_\sigma$, $\Gamma_\pi$, $\Gamma_\sigma$ the graded modules of (R1), and for a
component $\mathcal X=Q_\pi^0\times Q_\sigma^0$ let $\Gamma_{\mathcal X}=\Gamma_\pi^0\otimes\Gamma_\sigma^0$ be the part over it, so that, as in
section~\ref{mult:sec:caseRSreal}, $\mathbb H^{-i}(\mathcal X_Q,\mathcal K^Q_d)=H_i(F;\Gamma_\pi\otimes\Gamma_\sigma)_d$ and $\mathbb H^{-i}(\mathcal X,\mathcal
K_d)=H_i(F;\Gamma_{\mathcal X})_d$. The characters $\varepsilon'$ of $L$ are trivial on $L^0$, hence on $G_0$.

\begin{lemma}\label{mult:lem:oqcomponents}
Let $\mathfrak R$ be a set of representatives of the $L$-orbits on the set of components of $\mathcal X_Q$. For every character $\varepsilon'$ of $L$ trivial on $L^0$
and all $i,d\geq0$,
$$
\dim\Hom_L\big(H_i(F;\Gamma_\pi\otimes\Gamma_\sigma)_d,\varepsilon'\big)\;=\;\sum_{\mathcal X\in\mathfrak R}\dim H_i(F;\Gamma_{\mathcal X})_d^{G_0}.
$$
There is one $L$-orbit of components for $q$ odd and there are two for $q$ even; for $p\geq1$, $L/L^0$ acts freely on the set of components.
\end{lemma}

\begin{proof}
For $p=0$, $L=\SO(q)$ is connected, and $\mathcal X_Q$ has one component for $q$ odd and two for $q$ even, $Q_\pi$ having two components and
$Q_\sigma$ one. Let $p\geq1$ and $\delta\in L\smallsetminus L^0$; it has determinant $-1$ on $\mathsf V_p$ and on $\mathsf U$. For $q$ even, a component of
$Q_\pi$ or $Q_\sigma$ is determined by its projection to $Q(\mathsf U)$, which has two components, exchanged by $\delta$; so $\delta$ moves each of
the four components of $\mathcal X_Q$, and there are two $L$-orbits. For $q$ odd, $Q(\mathsf U)$ is connected, exactly one of $Q_\pi$, $Q_\sigma$ has two
components, those of $Q(\mathsf V)$, resp.\ $Q(\mathsf V_p)$, of even dimension, and $\delta$, of determinant $-1$ on $\mathsf V$ and on $\mathsf V_p$,
exchanges them. In each case $\Gamma_\pi\otimes\Gamma_\sigma=\bigoplus_{\mathcal X}\Gamma_{\mathcal X}$ is, as an $L$-equivariant $S(F)$-module, the sum over
$\mathcal X\in\mathfrak R$ of the modules induced from $\Gamma_{\mathcal X}$, from $L^0$ to $L$ if $p\geq1$; the Koszul complex commutes with this
induction, and Frobenius reciprocity gives the claim, as $\varepsilon'|_{L^0}=1$ and the $L^0$-invariants of the algebraic modules
$H_i(F;\Gamma_{\mathcal X})_d$ are the $G_0$-invariants.
\end{proof}

For $q$ even we call a component $\mathcal X$ of $\mathcal X_Q$ {\em transversal} if its open $G_0$-orbit consists of points whose two flags in
$\mathsf U$ are transversal, $D_c\cap D'_c=0$; for $q$ odd every component is called transversal. Transversality is preserved by $L$. In the
coordinates fixed below, $\mathcal X$ is transversal if and only if the element $w_0^-=-1$ of $W(B_c)$ lies in the coset of $\mathcal X$
(Proposition \ref{mult:prop:oqorbits}); for $q$ even this depends on the parity of $c$.

\subsubsection{The orbits and the four spaces}\label{mult:sec:oqorbits}

Let $\mathcal X=Q_\pi^0\times Q_\sigma^0$ be a component of $\mathcal X_Q$. Since $G_0=L^0_\CC$ acts transitively on $Q_\sigma^0$, we may take $y_\sigma=x'=(\mathsf V_\bullet,x'_-)$ after
exchanging $f_r$ with $f_{-r}$ and $g_c$ with $g_{-c}$ as necessary (cf.\ the paragraph following
Theorem~\ref{mult:thm:rsorbits}). The stabilizer of $x'$ in $G_0$ is $B_L\times B_q$. For a bijection $j$ of $\{1,\dots,c\}$ and signs
$\epsilon(k)\in\{\pm1\}$ let $p_-(j,\epsilon)\in Q(\mathsf U)$ be the flag $D_\bullet$ with basis $d_1,\dots,d_c$, $d_{j(k)}=g_{\epsilon(k)k}$; it is $w\,x'_-$ for
the signed permutation $w$ with $w(j(k))=\epsilon(k)k$, and we put $d_{-j(k)}=g_{-\epsilon(k)k}$.

\begin{proposition}\label{mult:prop:oqorbits}
The $G_0$-orbits on $\mathcal X$ are in bijection with the pairs $(\mathcal C^+,p_-)$, $\mathcal C^+$ a $B_L$-orbit on the projection of
$Q_\pi^0$ to $Q(\mathsf V)$, with its representative $p_+$ of Theorem \ref{mult:thm:rsorbits}, and $p_-=p_-(j,\epsilon)$ in the projection of
$Q_\pi^0$ to $Q(\mathsf U)$: for $q$ odd all $(j,\epsilon)$ occur, for $q$ even those with $\prod_k\epsilon(k)$ of one fixed sign, the sign
$(-1)^c$ occurring if and only if $\mathcal X$ is transversal. The orbit is that of $y=((p_+,p_-),x')$. Its stabilizer is
$S_{\mathcal C}=(T_{\mathcal C}^+\ltimes U_{\mathcal C}^+)\times(T_q\ltimes U_{p_-})$, with $T_{\mathcal C}^+$, $U_{\mathcal C}^+$ those of Theorem
\ref{mult:thm:rsorbits} and $U_{p_-}=U_q\cap B_{p_-}$, $U_q$ the unipotent radical of $B_q$; it is connected, and $T_{\mathcal C}=T_{\mathcal C}^+\times T_q$ is
a maximal torus. In each component the orbit with $p_+$ open and $\epsilon\equiv-1$, $j=\mathrm{id}$, resp., if $\mathcal X$ is not
transversal, $\epsilon(k)=-1$ for $k<c$, $\epsilon(c)=+1$, $j=\mathrm{id}$, is the open orbit; there $S_0=\{1\}\times T_q$.
\end{proposition}

\begin{proof}
The orbits of $G_0$ on $\mathcal X$ correspond to the orbits of the stabilizer $B_L\times B_q$ of $x'$ on $Q_\pi^0$, which by
the identification of section~\ref{mult:sec:oqsetting} is the product of a component of $Q(\mathsf V)$ and a component of $Q(\mathsf U)$,
with $B_L$ acting on the first and $B_q$ on the second factor. The first factor is Theorem \ref{mult:thm:rsorbits}. For the second,
by the Bruhat decomposition of $\SO(\mathsf U)$ the $B_q$-orbits on a component of $Q(\mathsf U)$ are those of the $w\,x'_-$, $w$ running
through the Weyl group $W(B_c)$ of signed permutations for $q$ odd, and through one coset of $W(D_c)$, the signed permutations with an
even number of signs $-1$, in $W(B_c)$ for $q$ even, $x'_-$ and $wx'_-$ lying in the same component if and only if $w\in W(D_c)$; and
$D_c\cap\langle g_1,\dots,g_c\rangle=0$ for $p_-=w\,x'_-$ if and only if $\epsilon\equiv-1$. The stabilizer of $wx'_-$ in $B_q$ is
$T_q\ltimes(U_q\cap wU_qw^{-1})$, $U_q\cap wU_qw^{-1}=U_{p_-}$ being connected. With Theorem \ref{mult:thm:rsorbits}\,(ii) this gives
$S_{\mathcal C}$. The open orbit of $B_q$ in a component of $Q(\mathsf U)$ is that of the longest element of $W(B_c)$, $-1$, resp.\ of the longest
element of the other coset of $W(D_c)$, which is $-1$ followed by the sign change of the last coordinate; with Theorem
\ref{mult:thm:rsorbits}\,(iii) this gives the open orbits and $S_0$.
\end{proof}

So $G_0$ has finitely many orbits on $\mathcal X$. Since $T_{\mathcal C}$ lies in a maximal torus of the stabilizer of $y$ in $K_\CC$ (as in
section~\ref{mult:sec:caseRSreal}), Lemma \ref{mult:lem:bigcell} implies that (Tr$_{\mathcal C}$) and (Sl$_{\mathcal C}$)
without the contraction clause hold at every orbit. Condition ($\Omega$) also holds because $\lies_{H'}$ is self-dual. We write $\varphi_a=\langle\varphi,e_a\rangle$ for $\varphi\in X_*(T_{\mathcal C}^+)$, and
$\varrho_k=\langle\varrho,\eta_k\rangle$ for $\varrho\in X_*(T_q)$.

Fix $y=((p_+,p_-),x')$ with $p_-=p_-(j,\epsilon)$, let $W_\bullet$ be the full self-dual flag of $p_+$, $U_i=W_i$ for $i\leq d$, and put
$$
m(k)=\rho_\pi(j(k))\ \mbox{if }\epsilon(k)=+1,\qquad m(k)=p+1-\rho_\pi(j(k))\ \mbox{if }\epsilon(k)=-1,\qquad s(k)=\rho_\sigma(k),
$$
$\rho_\pi$, $\rho_\sigma$ formed at $y$ as in section~\ref{mult:sec:oqsetting}; they are those of the base points, the numbers of marks $\mathrm v^+$
before $\mathrm v^-_{j}$, resp.\ $\mathrm w^+$ before $\mathrm w^-_k$. For $0\leq m\leq p+1$ and $0\leq s\leq r$ put
\begin{align*}
Z^+(m,s)&=W_m^\perp\cap(\mathsf V_{p-s}\oplus\CC e_0), & R^+(m,s)&=W_m^\perp\cap\mathsf V_{p-s},\\
Z^-(m,s)&=W_m\cap(\mathsf V_s\oplus\CC e_0), & R^-(m,s)&=W_m\cap\mathsf V_s,
\end{align*}
$T_{\mathcal C}^+$-submodules of $\mathsf V$, $\mathsf V_{p-s}$ being the orthogonal of $\mathsf V_s$ in $\mathsf V_p$.

\begin{lemma}\label{mult:lem:oqspaces}
As $T_{\mathcal C}$-modules, with $m=m(k)$, $s=s(k)$ in the $k$-th summands,
\begin{align*}
Z_y&\cong\textstyle\bigoplus_{k=1}^c\big(Z^+(m,s)\otimes g_k\oplus Z^-(m,s)\otimes g_{-k}\big)\big[\oplus(U_d\cap\mathsf V_r)\otimes g_0\big],\\
R_y&\cong\textstyle\bigoplus_{k=1}^c\big(R^+(m,s)\otimes g_k\oplus R^-(m,s)\otimes g_{-k}\big)\big[\oplus(U_d\cap\mathsf V_r)\otimes g_0\big],
\end{align*}
the last summands for $q$ odd; $N_{\mathcal C}^*\cong N^*(p_+)\oplus N^{-,*}$ and $\lieu_{\mathcal C}=\lieu_{\mathcal C}(p_+)\oplus N^{-,*}$, with $N^*(p_+)$,
$\lieu_{\mathcal C}(p_+)$ as in section~\ref{mult:sec:caseRSreal} for the datum of size $p$, and $N^{-,*}=\lieu_{x'_-}\cap\lieu_{p_-}\subseteq\lieso(\mathsf U)$, whose
$T_q$-weights are, for $1\leq k<l\leq c$: $\eta_k$ \textup{(}$q$ odd\textup{)} if and only if $\epsilon(k)=+1$; $\eta_k-\eta_l$ if and only if
$(\epsilon(k),\epsilon(l))=(+1,-1)$, or $(+1,+1)$ and $j(k)<j(l)$, or $(-1,-1)$ and $j(k)>j(l)$; $\eta_k+\eta_l$ if and only if
$(\epsilon(k),\epsilon(l))=(+1,+1)$, or $(+1,-1)$ and $j(k)<j(l)$, or $(-1,+1)$ and $j(k)>j(l)$. Moreover $R^\pm(m,s)=Z^\pm(m,s)\cap\mathsf V_p$,
and for every $(m,s)$ exactly one of the inclusions $R^+(m,s)\subseteq Z^+(m,s)$, $R^-(m,s)\subseteq Z^-(m,s)$ is proper; it has
codimension $1$, with quotient of $T_{\mathcal C}^+$-weight $0$. In particular $R_y\subseteq Z_y$ as $T_{\mathcal C}$-modules.
\end{lemma}

\begin{proof}
By Theorem \ref{mult:thm:U}\,(1), (2), $Z_y\cong\Xi_y\cap\lies'$, $N_{\mathcal C}^*\cong\Xi_y\cap\liek'$ and $R_y=\lies_{H'}\cap\lieb_{y_\pi}\cap\lieb_{y_\sigma}$. By
Lemma \ref{mult:lem:oqborel} at $y_\pi$, with $d_{\pm j(k)}=g_{\pm\epsilon(k)k}$, the $g_k$-component of an element of $\lieu_{y_\pi}\cap\lies'$ lies
in $W_{m(k)}^\perp$ and its $g_{-k}$-component in $W_{m(k)}$, $W_{\rho}=W_{p+1-\rho}^\perp$; at $x'$, the $g_k$-, $g_{-k}$- and $g_0$-components
of an element of $\lieu_{x'}\cap\lies_{H'}$ lie in $\mathsf V_{p-s(k)}$, $\mathsf V_{s(k)}$ and $\mathsf V_r$, those of an element of $\lieb_{x'}\cap\lies_{H'}$ in
$\mathsf V_{p-s(k)}$, $\mathsf V_{s(k)}$ and $\mathsf V_{p-r}$. As $\pr=\pr_{\mathsf V_p}\otimes1$, this gives the summands for $g_{\pm k}$, and for $g_0$ the spaces
$\{x\in U_d:\pr x\in\mathsf V_r\}$ and $\mathsf V_p\cap U_d^\perp\cap\mathsf V_{p-r}$, which are both $U_d\cap\mathsf V_r$ by the proof of Lemma
\ref{mult:lem:oggpcollapse}, which applies for every $p\geq0$. On $\liek'=\lieso(\mathsf V)\oplus\lieso(\mathsf U)$, $\pr$ is the compression on the
first summand and the identity on the second, and by Lemma \ref{mult:lem:oqborel} $\lieu_{y_\pi}\cap\liek'=\lieu_{p_+}\cap\lieso(\mathsf V)\oplus\lieu_{p_-}\cap\lieso(\mathsf U)$;
Lemma \ref{mult:lem:rscompression} gives $N_{\mathcal C}^*$, and $\lieu_{\mathcal C}$ is the Lie algebra of the unipotent radical of $S_{\mathcal C}$. A root
of $\lieso(\mathsf U)$ lies in $\lieu_{p_-}$ if and only if it is positive on $\xi^-=\sum_k\epsilon(k)(c+1-j(k))\eta_k^\vee$, which takes the values
$c,c-1,\dots,1$ on $d_1,\dots,d_c$; this gives the weights of $N^{-,*}$. Finally $\mathsf V_{p-s}^\perp=\mathsf V_s\oplus\CC e_0$ in $\mathsf V$, so that
$Z^-(m,s)=(W_m^\perp+\mathsf V_{p-s})^\perp$, and $x\mapsto(x,e_0)$ has kernel $\mathsf V_p$; so $Z^-(m,s)\neq R^-(m,s)$ if and only if
$e_0\notin W_m^\perp+\mathsf V_{p-s}$, while $Z^+(m,s)\neq R^+(m,s)$ if and only if $W_m^\perp$ contains an element $v+e_0$, $v\in\mathsf V_{p-s}$, i.\,e.\
$e_0\in W_m^\perp+\mathsf V_{p-s}$.
\end{proof}

\subsubsection{\texorpdfstring{Condition \textup{(LP$'$)}}{Condition (LP')}}\label{mult:sec:oqlp}

Let $\varphi\in X_*(T_{\mathcal C}^+)$ satisfy the conclusions of Theorem \ref{mult:thm:rslp} and of Proposition \ref{mult:prop:oggplp} for $p_+$ and
the datum of size $p$, $\varphi=0$ if $p_+$ is open: $\langle\varphi,\beta\rangle\geq1$ on the weights of $N^*(p_+)$ and on the $e_a$, $a\in\mathcal P(p_+)$,
and $\langle\varphi,\beta\rangle\geq0$ on the weights of $\lieu_{\mathcal C}(p_+)$. For instance $\varphi$ may be the cocharacter of the proof of Theorem
\ref{mult:thm:rslp}, or $\varphi^{(2)}$ of Lemma \ref{mult:lem:oqphitwo} below. With $\max\emptyset=-\infty$, $\min\emptyset=+\infty$, put
$$
\mathrm{lb}(m,s)=\max\{-\langle\varphi,\beta\rangle:\beta\in\mathrm{wt}\,Z^+(m,s)\},\qquad\mathrm{ub}(m,s)=\min\{\langle\varphi,\gamma\rangle:\gamma\in\mathrm{wt}\,Z^-(m,s)\}.
$$

\begin{lemma}\label{mult:lem:oqseparation}
For $0\leq m,m_1,m_2\leq p+1$ and $0\leq s,s_1,s_2\leq r$:
\begin{itemize}
\item[(i)] $\langle\varphi,\beta+\gamma\rangle\geq1$ for all weights $\beta$ of $Z^+(m,s)$ and $\gamma$ of $Z^-(m,s)$; so $\mathrm{lb}(m,s)<\mathrm{ub}(m,s)$;
\item[(ii)] if $m\leq d$, then $\mathrm{ub}(m,s)\geq1$;
\item[(iii)] $\mathrm{lb}$ and $\mathrm{ub}$ are weakly decreasing in $m$ and in $s$;
\item[(iv)] if $m_1+m_2\leq p+1$, then $\mathrm{lb}(m_2,s_2)\geq-\mathrm{ub}(m_1,s_1)$, and $\mathrm{ub}(m_1,s_1)+\mathrm{ub}(m_2,s_2)\geq1$.
\end{itemize}
\end{lemma}

\begin{proof}
(i) Let $w\in Z^+(m,s)$ and $u\in Z^-(m,s)$ be non-zero weight vectors of weights $\beta$, $\gamma$. If they are linearly independent,
$X=u\wedge w$, $X(v)=(w,v)u-(u,v)w$, is a non-zero element of $\lieso(\mathsf V)$ of weight $\beta+\gamma$. For $v\in W_i$: if $i\leq m$, then
$(w,v)=0$, and if $i>m$, then $u\in W_m\subseteq W_{i-1}$; if $i\leq p+1-m$, then $(u,v)=0$, as $u\in W_m=W_{p+1-m}^\perp$, and if $i>p+1-m$, then
$w\in W_{p+1-m}\subseteq W_{i-1}$. So $X\in\lieu_{p_+}$. Write $u=u_0+c_ue_0$, $w=w_0+c_we_0$ with $u_0\in\mathsf V_s$, $w_0\in\mathsf V_{p-s}$; the
compression of $X$ to $\mathsf V_p$ is $u_0\wedge w_0$, and the same argument, with $\mathsf V_s$, $\mathsf V_{p-s}=\mathsf V_s^\perp$ in place of $W_m$, $W_m^\perp$,
shows that it lies in $\lieu_L$. By Lemma \ref{mult:lem:rscompression}, $0\neq X\in N^*(p_+)$, and $\langle\varphi,\beta+\gamma\rangle\geq1$. If they are
proportional, then $u\in W_m\cap W_m^\perp=W_{\min(m,p+1-m)}$, which is isotropic, so that $0=(u,u)=(u_0,u_0)+c_u^2=c_u^2$, $u_0\in\mathsf V_s$ being
isotropic and orthogonal to $e_0$; so $u\in U_d\cap\mathsf V_r$, $\gamma=e_a$ with $a\in\mathcal P(p_+)$ by Lemma \ref{mult:lem:oggpP}, and
$\langle\varphi,\beta+\gamma\rangle=2\langle\varphi,\gamma\rangle\geq2$. (ii) For $m\leq d$, $W_m$ is isotropic, and the same argument gives
$Z^-(m,s)\subseteq U_d\cap\mathsf V_r$. (iii) $W_m$ and $\mathsf V_s$ increase with $m$, $s$. (iv) As $s_1+s_2\leq2r\leq p$ and $m_1\leq p+1-m_2$,
$Z^-(m_1,s_1)\subseteq W_{p+1-m_2}\cap(\mathsf V_{p-s_2}\oplus\CC e_0)=Z^+(m_2,s_2)$; so every weight of the former is one of the latter, which
is the first assertion, and with (i) for $(m_2,s_2)$ the second follows, the values being integers.
\end{proof}

\begin{theorem}\label{mult:thm:oqlp}
Let $p\geq0$, $q\geq2$, $\lieb_\pi$, $\lieb_\sigma$ arbitrary $\theta$-stable Borel subalgebras, $\mathcal X$ a component of $\mathcal X_Q$ and $\mathcal C$
a non-open orbit, with $\varphi$ as above. Put $m_0=2c+2$, $M=\max_a|\varphi_a|$, $c_0=M+1$, $\mathrm{ub}'=\min(\mathrm{ub},c_0)$, and
$$
\varphi_{\rm st}=(m_0\varphi,\zeta)\in X_*(T_{\mathcal C}^+\times T_q),\qquad\zeta_k=m_0\,\mathrm{ub}'(m(k),s(k))-k.
$$
Then $\varphi_{\rm st}$ satisfies \textup{(a)--(d)} of Definition \ref{mult:def:lp}. In particular
Conjecture \ref{mult:conj:Ua} holds for $\SO(p+1,q)\times\SO(p,q)$ for all $p\geq0$, $q\geq1$, $p+q\geq3$.
\end{theorem}

\begin{proof}
The weights of $\mathsf V$ are $0$ and the $\pm e_a$, so that $\mathrm{lb}\leq M$ where finite and $\mathrm{ub}\geq-M$; so
$-M\leq\mathrm{ub}'\leq c_0$, and $\mathrm{lb}\leq\mathrm{ub}'-1$ by Lemma \ref{mult:lem:oqseparation}\,(i). By Lemma \ref{mult:lem:oqspaces} the weights of $Z_y$
are the $\beta+\eta_k$, $\beta\in\mathrm{wt}\,Z^+(m(k),s(k))$, which pair to $m_0(\langle\varphi,\beta\rangle+\mathrm{ub}')-k\geq m_0-c>0$; the
$\gamma-\eta_k$, $\gamma\in\mathrm{wt}\,Z^-(m(k),s(k))$, which pair to $m_0(\langle\varphi,\gamma\rangle-\mathrm{ub}')+k\geq k>0$; and, for $q$ odd, the
$e_a$, $a\in\mathcal P(p_+)$, which pair to $m_0\varphi_a\geq m_0$. This is (b), and (c) follows from $R_y\subseteq Z_y$. On $N^*(p_+)$ and
$\lieu_{\mathcal C}(p_+)$ (a) and (d) hold by the choice of $\varphi$. On $N^{-,*}$, which is also the second summand of $\lieu_{\mathcal C}$: if $\eta_k$ is a weight,
then $\epsilon(k)=+1$, $m(k)\leq d$, $\mathrm{ub}'\geq1$ by Lemma \ref{mult:lem:oqseparation}\,(ii), and $\zeta_k\geq m_0-c>0$. If $\eta_k-\eta_l$, $k<l$, is a weight,
then $s(k)\leq s(l)$, and $m(k)\leq m(l)$ in each of the three cases, as $\rho_\pi$ is weakly increasing and $\rho_\pi(j)\leq d\leq p+1-d$; so
$\mathrm{ub}'(m(k),s(k))\geq\mathrm{ub}'(m(l),s(l))$ by (iii), and $\zeta_k-\zeta_l\geq l-k\geq1$. If $\eta_k+\eta_l$ is a weight, then $m(k)+m(l)\leq p+1$ in
each of the three cases, $2d\leq p+1$; by (iv), and as one value $c_0=M+1$ and one value $\geq-M$ have a positive sum,
$\mathrm{ub}'(m(k),s(k))+\mathrm{ub}'(m(l),s(l))\geq1$, and $\zeta_k+\zeta_l\geq m_0-2c=2$. The last assertion follows by Corollary \ref{mult:cor:cone}\,(ii), for $q=1$
by Proposition \ref{mult:prop:oggplp}.
\end{proof}

The cocharacter $\varphi_{\rm st}$ does not satisfy (M) in general; under (O$^+$) we use (M$^+$), and for the first kind of orbits below a
variant of $\varphi$ with powers of $2$ as coefficients.

\begin{lemma}\label{mult:lem:oqphitwo}
For a representative $p$ of Theorem \ref{mult:thm:rsorbits}, for data of every size, define $\varphi^{(2)}(p)\in X_*(T_{\mathcal C})$ along the
recursion of that theorem, $e^\vee_{(a)}$ denoting $e^\vee_{c_a}$ for the coordinates $c_1<\cdots<c_{r'}$ of the datum of size $n'$, $r'=\lfloor
n'/2\rfloor$, in which the step takes place: $\varphi^{(2)}(p)=0$ if the orbit of $p$ is open; in case \textup{(B2)} with $j=1$,
$\varphi^{(2)}(p)=\varphi^{(2)}(p_{\rm mid})$; in case \textup{(A)}, $\varphi^{(2)}(p)=2^S\xi_k+\varphi^{(2)}(p')$, $S=\dim T_{\mathcal C'}$, $\xi_k$ as in the
proof of Theorem \ref{mult:thm:rslp}; in case \textup{(B1)}, $\varphi^{(2)}(p)=\sum_{a=1}^{r'}2^{r'-a}e^\vee_{(a)}$; in case \textup{(B2)} with $j\geq2$,
$\varphi^{(2)}(p)=\sum_{a=1}^{j-1}2^{S+j-1-a}e^\vee_{(a)}+\varphi^{(2)}(p_{\rm mid})$, $S=\dim T_{\mathcal C_{\rm mid}}$. Then the non-zero coordinates of
$\varphi^{(2)}(p)$ are a signed permutation of $1,2,4,\dots,2^{\dim T_{\mathcal C}-1}$, and the conclusions of Theorem \ref{mult:thm:rslp}\,(ii) and of
Proposition \ref{mult:prop:oggplp} hold for $\varphi^{(2)}(p)$ in place of $\varphi$.
\end{lemma}

\begin{proof}
The first assertion follows from Theorem \ref{mult:thm:rsorbits}\,(i) by induction. The cocharacter of the proof of Theorem \ref{mult:thm:rslp} is
defined by the same recursion with the coefficients $S+1$, $r'+1-a$, $S+j-a$ in place of $2^S$, $2^{r'-a}$, $2^{S+j-1-a}$, and the proofs of
Theorem \ref{mult:thm:rslp} and of Proposition \ref{mult:prop:oggplp} use of these coefficients only the following: in case (A) the new coefficient
exceeds the absolute values of the coordinates of $\varphi^{(2)}(p')$ by at least $1$, which holds as these are at most $2^{S-1}$ for $S\geq1$ and $0$ for
$S=0$; in case (B1) the values on $(b_i)$ are strictly decreasing; in case (B2), $j\geq2$, the values of the first summand on $(b_i)$ are weakly
decreasing, and each of its non-zero coefficients exceeds the absolute values of the coordinates of $\varphi^{(2)}(p_{\rm mid})$ by at least $1$,
$2^S-2^{S-1}\geq1$; and all coefficients are $\geq1$. So these proofs apply verbatim.
\end{proof}

\begin{remark}\label{mult:rmk:oqphitwo}
The bound of Lemma \ref{mult:lem:oqsigmaplus} below relies on the coordinates of $\varphi$ being $0$ or $\pm$ powers of
$2$, just as Lemma \ref{mult:lem:ggpsigmaplus} uses Lemma \ref{mult:lem:ggpphi}\,(ii). For $\dim T_{\mathcal C}\leq2$,
and in particular for $p\leq5$, $\varphi^{(2)}$ is the cocharacter of the proof of Theorem \ref{mult:thm:rslp}; from
$p=6$ on, that cocharacter does not satisfy the bound. For $p=6$, take $p_+$ to be the flag
$\CC f_3\subset\langle f_3,f_{-1}\rangle\subset\langle f_3,f_{-1},f_2\rangle$, arising from three steps of case (A).
Then that cocharacter is $3e_3^\vee-2e_1^\vee+e_2^\vee$, while $\varphi^{(2)}=4e_3^\vee-2e_1^\vee+e_2^\vee$. At
$(r^*,s^*)=(1,1)$ in the notation of the lemma, $Z^+=\CC f_3$ and $Z^-=\langle f_1,e_0\rangle$, so that
$\varrho^*=\mathrm{ub}=-2$, while $\Sigma^+(1,1)$ is $-1$ for the former and $-2$ for $\varphi^{(2)}$. The condition (LP$^+_{\mathcal C}$) itself, a
cone condition (Corollary \ref{mult:cor:cone}\,(iii)), does not depend on the choice.
\end{remark}

\subsubsection{\texorpdfstring{Multiplicity one under (O$^+$)}{Multiplicity one under (O+)}}\label{mult:sec:oqD}

In this subsection $\pi$ and $\sigma$ satisfy (O$^+$), and $\mathsf A_t$, $\mathsf B_t$, $\mathsf C_t$, $\mathsf D_t$ are the counts of section
\ref{mult:sec:oqsetting}. Let $\varphi$ be as in section~\ref{mult:sec:oqlp}, with coordinates in $\{0\}\cup\{\pm2^t:t\geq0\}$, e.\,g.\
$\varphi=\varphi^{(2)}(p_+)$, and put
$$
\varrho(m,s)=\max\big(\mathrm{lb}(m,s),\min(0,\mathrm{ub}(m,s))\big),\qquad\Sigma^+(r^*,s^*)=-\langle\varphi,\mathrm{wt}\det U_{r^*}+\mathrm{wt}\det\mathsf V_{s^*}\rangle;
$$
$\varrho(m,s)$ is finite, lies in $[\mathrm{lb},\mathrm{ub}]$ by Lemma \ref{mult:lem:oqseparation}\,(i), and is weakly decreasing in $m$ and $s$, the clamp being
monotone.

\begin{lemma}\label{mult:lem:oqsigmaplus}
Let $0\leq s^*\leq r$, $r^*\in\{s^*,s^*+1\}$, $r^*\leq d$, and $\varrho^*=\varrho(p+1-r^*,s^*)$. If $r^*=s^*+1$, then
$\Sigma^+(r^*,s^*)\leq-\max(0,\varrho^*)$; if $r^*=s^*$, then $\Sigma^+(r^*,s^*)\leq\min(0,\varrho^*)$.
\end{lemma}

\begin{proof}
Let $m=p+1-r^*$, so that $W_m^\perp=U_{r^*}$, and $A=Z^+(m,s^*)$, $A_0=R^+(m,s^*)$, $B^+=Z^-(m,s^*)$, $B=R^-(m,s^*)$. The map
$\mathsf V_{s^*}\to\mathsf V/W_m$ has kernel $B$ and cokernel $\mathsf V/(W_m+\mathsf V_{s^*})$, and for a $T_{\mathcal C}^+$-submodule $E$ the form
identifies $\mathsf V/E$ with $(E^\perp)^*$; as $W_m^\perp=U_{r^*}$ and $(W_m+\mathsf V_{s^*})^\perp=A$, the exact sequence gives $\dim A-\dim B=r^*-s^*$ and
$$
\Sigma^+(r^*,s^*)=\textstyle\sum_ia_i-\sum_jb_j,
$$
$a_1,\dots,a_{\dim A}$ the values $-\langle\varphi,\beta\rangle$ and $b_1,\dots,b_{\dim B}$ the values $\langle\varphi,\gamma\rangle$ on the weights of $A$ and $B$.
By Lemma \ref{mult:lem:oqseparation}\,(i), $a_i<b_j$, and all values lie in $\{0\}\cup\{\pm2^t\}$; so $a_i-b_j\leq-1$, $a_i-b_j\leq-a_i$ if $a_i>0$, and
$a_i-b_j\leq b_j$ if $b_j<0$. By Lemma \ref{mult:lem:oqspaces} exactly one of $A_0\subseteq A$, $B\subseteq B^+$ is proper. If $B^+=B$, then $A$ has the
weight $0$, so some $a_{i_0}=0$, every $b_j>0$, $\mathrm{ub}(m,s^*)>0$, and $\varrho^*=\mathrm{lb}(m,s^*)\geq0$. If $B^+\neq B$, then the weights of $B^+$ are
those of $B$ and $0$, every $a_i<0$ by (i), and $\varrho^*=\mathrm{ub}(m,s^*)\leq0$, attained at $0$ or at some $b_j$.

{\em $r^*=s^*$.} Pair the $a_i$ with the $b_j$ bijectively; so $\Sigma^+\leq0$. If $\varrho^*<0$, then $B^+\neq B$ and $\varrho^*=b_{j^*}<0$, whose
partner gives $a_i-b_{j^*}\leq b_{j^*}=\varrho^*$.

{\em $r^*=s^*+1$, $B^+\neq B$.} Leave out one $a_{i_0}<0$ and pair the others; so $\Sigma^+<0$, and $\varrho^*\leq0$.

{\em $r^*=s^*+1$, $B^+=B$.} Leave out $a_{i_0}=0$ and pair the others; so $\Sigma^+\leq0$. If $\varrho^*>0$, then $\varrho^*=a_{i^*}$, $i^*\neq i_0$, whose
partner gives $a_{i^*}-b_j\leq-a_{i^*}=-\varrho^*$.
\end{proof}

{\em The open orbit.} Let $y_0$ be the point of the open orbit of a component $\mathcal X$ (Proposition \ref{mult:prop:oqorbits}), $p_+=p_+^0$ the open
representative, so that $T_{\mathcal C}^+=1$, and $U_r=\langle w_1,\dots,w_r\rangle$ with $w_m=-\frac12f_m-\sum_{a<m}f_a+e_0+f_{-m}$ for $m\leq\lfloor p/2\rfloor$
and, for $p$ odd, $w_d=\pm if_0+e_0-\sum_{a<d}f_a$, by Theorem \ref{mult:thm:rsorbits}\,(iii) and Lemma \ref{mult:lem:rsquadric}. Reading off the
coordinates at $f_{-1},\dots,f_{-s}$, resp.\ the pairings with the $w_m$, gives for $0\leq t\leq d$, $0\leq s\leq r$:
\begin{equation}
\dim U_t\cap(\mathsf V_{p-s}\oplus\CC e_0)=\max(0,t-s),\quad\dim U_t^\perp\cap(\mathsf V_s\oplus\CC e_0)=\max(0,s-t+1),\quad U_d\cap\mathsf V_r=0,
\label{mult:eq:oqopendims}
\end{equation}
and so $\dim U_t^\perp\cap(\mathsf V_{p-s}\oplus\CC e_0)=p+1-t-s$; these are $Z^+(p+1-t,s)$, $Z^-(p+1-t,s)$ and $Z^+(t,s)$, while $Z^-(t,s)\subseteq U_d\cap\mathsf V_r=0$
by the proof of Lemma \ref{mult:lem:oqseparation}\,(ii).

\begin{lemma}\label{mult:lem:oqopen}
Let $\mathcal X$ be transversal. Then $R_{y_0}=0$, $Z_{y_0}$ has the weights $\eta_k$ for $\delta^0_k=0$ and $-\eta_k$ for $\delta^0_k=1$, each once, the
$T_q$-weight of $\Ll_{y_0}$ is $\sum_kW_k\eta_k$ with $W_k=\gamma^-_{\pi,k}-\gamma^-_{\sigma,k}-\frac12+\delta^0_k$, and
$$
\big(S^{d-i}Z_{y_0}^*\otimes\Lambda^iR_{y_0}\otimes\Ll_{y_0}\big)^{S_0}\;=\;\delta_{i0}\delta_{d,d_0}\,\CC.
$$
If $\mathcal X$ is not transversal, then $\mathbb H^{-i}(S_0,\mathcal K_d(y_0))=0$ for all $i,d\geq0$.
\end{lemma}

\begin{proof}
Let $\mathcal X$ be transversal: $\epsilon\equiv-1$, $j=\mathrm{id}$, $m(k)=p+1-\rho_\pi(k)$, $s(k)=\rho_\sigma(k)$, and $\rho_\pi(k)-\rho_\sigma(k)=1-\delta^0_k\in\{0,1\}$.
By \eqref{mult:eq:oqopendims}, $Z^+(m(k),s(k))$ is a line and $Z^-=0$ if $\delta^0_k=0$, and conversely if $\delta^0_k=1$; by Lemma
\ref{mult:lem:oqspaces} the corresponding $R^\pm$ vanish, and $U_d\cap\mathsf V_r=0$. By \eqref{mult:eq:canonicalbundles}, $\Ll=\Ll'\otimes\det N$, and
$N_y\cong(\lieu_{y_\pi}\cap\lies')^*\oplus(\lieu_{y_\sigma}\cap\lies_{H'})^*$; by Lemma \ref{mult:lem:oqborel} the coefficient of $\eta_k$ in $\mathrm{wt}\det N_y$ is
$-(p+1-2m(k))-(p-2s(k))=1-2\rho_\pi(k)+2\rho_\sigma(k)$. By section~\ref{mult:sec:oqsetting} that of $\mathrm{wt}\,\Ll'_{y_0}$ is
$\lambda^-_{\pi,k}-\lambda^-_{\sigma,k}$, $d_k=g_{-k}$, and by \eqref{mult:eq:oqlambda}, the marks before $\mathrm v^-_k$ being $\rho_\pi(k)$ marks $\mathrm v^+$ and
$k-1$ marks $\mathrm v^-$, and likewise for $\mathrm w^-_k$, it is $\gamma^-_{\pi,k}-\gamma^-_{\sigma,k}-\frac12+\rho_\pi(k)-\rho_\sigma(k)$. The sum is $W_k$. By
Lemma \ref{mult:lem:ggpcomb}, as extended in section~\ref{mult:sec:oqsetting}, $W_k\geq0$ if $\delta^0_k=0$ and $W_k\leq0$ if $\delta^0_k=1$, and
$|W_k|=|\gamma^-_{\pi,k}-\gamma^-_{\sigma,k}|-\frac12$. As in section~\ref{mult:sec:ggpD}, a monomial $\prod_kz_k^{n_k}$ in $S(Z_{y_0}^*)$ times a generator of
$\Ll_{y_0}$ has the weight $\sum_k(W_k\mp n_k)\eta_k$, the sign being $-$ for $\delta^0_k=0$; so there is exactly one $T_q$-invariant, $n_k=|W_k|$, of
degree $d_0$, and $R_{y_0}=0$.

Let $\mathcal X$ not be transversal, so that $q=2c$ and $\epsilon(c)=+1$ at $y_0$, $m(c)=\rho_\pi(c)$. By \eqref{mult:eq:oqopendims}, $Z^+(m(c),s(c))$ has
dimension $p+1-\rho_\pi(c)-\rho_\sigma(c)$ and $Z^-=0$, so that $R^+$ has dimension $p-\rho_\pi(c)-\rho_\sigma(c)$, all of weight $\eta_c$. The
computation above, with $-\lambda^-_{\pi,c}$ in place of $\lambda^-_{\pi,c}$ and $m(c)=\rho_\pi(c)$, gives the coefficient
$W_c=-\gamma^-_{\pi,c}-\gamma^-_{\sigma,c}-\frac12-(p-\rho_\pi(c)-\rho_\sigma(c))$ of $\eta_c$ in $\mathrm{wt}\,\Ll_{y_0}$, and
$\gamma^-_{\pi,c}+\gamma^-_{\sigma,c}\geq\frac12$, the two entries lying in different cosets of $\ZZ$. The coefficient of $\eta_c$ in a weight of
$S^{d-i}Z_{y_0}^*\otimes\Lambda^iR_{y_0}\otimes\Ll_{y_0}$ is at most $\dim R^++W_c=-\gamma^-_{\pi,c}-\gamma^-_{\sigma,c}-\frac12\leq-1$; by Proposition \ref{mult:prop:openorbitterm}, $S_0=T_q$ being a torus,
the invariants vanish.
\end{proof}

{\em Reduction.} Given the cocharacter $\varphi_{\rm st}$ of Theorem \ref{mult:thm:oqlp}, it suffices to find at each
non-open orbit a cocharacter $\varrho\in X_*(T_{\mathcal C})$ in the closed cone (that is, $\geq0$ on the weights of
$N_{\mathcal C}^*$, $Z_y$, $R_y$ and $\lieu_{\mathcal C}$) such that $\langle\varrho,\nu_{\mathcal C}\rangle\leq-1$,
where $\nu_{\mathcal C}=\mathrm{wt}\,\Ll'_y-\mathrm{wt}\det N_{\mathcal C}^*-\mathrm{wt}\det Z_y$. As in
section~\ref{mult:sec:ggpD}, this follows from Lemma \ref{mult:lem:mplus} and the paragraph following it. The
characters $\varepsilon'$ of $L$ are trivial on $T_{\mathcal C}$. By section~\ref{mult:sec:oqsetting}, at $y$,
\begin{equation}
\mathrm{wt}\,\Ll'_y=-\sum_{i=1}^d\lambda^+_{\pi,i}\,\mathrm{wt}\,u_i-\sum_{i=1}^r\lambda^+_{\sigma,i}e_i-\sum_{k=1}^c\big(\epsilon(k)\lambda^-_{\pi,j(k)}+\lambda^-_{\sigma,k}\big)\eta_k,
\label{mult:eq:oqweight}
\end{equation}
$u_i$ a $T_{\mathcal C}^+$-eigenvector spanning $U_i$ modulo $U_{i-1}$. The orbits with $p_+\neq p_+^0$ are of the {\em first kind}, the non-open orbits
with $p_+=p_+^0$ of the {\em second kind}.

\begin{lemma}\label{mult:lem:oqkindb}
At an orbit of the second kind there is $\varrho\in X_*(T_q)$ in the closed cone with $\langle\varrho,\nu_{\mathcal C}\rangle\leq-1$.
\end{lemma}

\begin{proof}
Here $T_{\mathcal C}=T_q$, $N_{\mathcal C}^*=\lieu_{\mathcal C}=N^{-,*}$, and $U_d\cap\mathsf V_r=0$. Splitting the positive roots of $\lieso(\mathsf U)$ according to their
sign on $\xi^-$, $\mathrm{wt}\det N^{-,*}$ is the sum of the half sums of the positive roots for $x'_-$ and for $p_-$, with coefficient
$(\frac q2-k)+\epsilon(k)(\frac q2-j(k))$ at $\eta_k$, in both parities of $q$. Put $r_k=\rho_\pi(j(k))$, $s_k=\rho_\sigma(k)$. By \eqref{mult:eq:oqopendims},
the coefficient of $\eta_k$ in $\mathrm{wt}\det Z_y$ is $p+1-r_k-s_k$ if $\epsilon(k)=+1$, and $r_k-s_k$ if $\epsilon(k)=-1$, $r_k>s_k$, and $-(s_k-r_k+1)$ if
$\epsilon(k)=-1$, $r_k\leq s_k$. With \eqref{mult:eq:oqweight} and \eqref{mult:eq:oqlambda} all terms in $p$, $q$, $k$, $j(k)$ cancel, and
$$
(\nu_{\mathcal C})_k=\begin{cases}-\gamma^-_{\pi,j(k)}-\gamma^-_{\sigma,k}-\frac12,&\epsilon(k)=+1,\\
\gamma^-_{\pi,j(k)}-\gamma^-_{\sigma,k}-\frac12,&\epsilon(k)=-1,\ r_k>s_k,\\
\gamma^-_{\pi,j(k)}-\gamma^-_{\sigma,k}+\frac12,&\epsilon(k)=-1,\ r_k\leq s_k.\end{cases}
$$
If $\Upsilon=\{k:\epsilon(k)=+1\}$ is not empty, let $\varrho={\bf1}_\Upsilon$. By Lemma \ref{mult:lem:oqspaces}, no weight $\eta_k-\eta_l$ of $N^{-,*}$ has $k\notin\Upsilon$,
$l\in\Upsilon$, and the weights $\eta_k$, $\eta_k+\eta_l$ pair to $\geq0$; the weights of $Z_y$ at $k\in\Upsilon$ are $\eta_k$, as $Z^-(m(k),s(k))=0$ by
\eqref{mult:eq:oqopendims}. So $\varrho$ lies in the closed cone, and $\langle\varrho,\nu_{\mathcal C}\rangle\leq-|\Upsilon|$, as $\gamma^-_{\pi,j}+\gamma^-_{\sigma,k}\geq\frac12$.
Otherwise $\epsilon\equiv-1$, $j\neq\mathrm{id}$, the orbit being not open, $N^{-,*}$ has the weights $\eta_k-\eta_l$, $k<l$, $j(k)>j(l)$, and with
$\delta_k=1-r_k+s_k$ the weights of $Z_y$, $\nu_{\mathcal C}$ and $N^{-,*}$ are those of section~\ref{mult:sec:ggpD} at an orbit of the second kind, with $j$ in
place of $\varpi^{-1}$, $\rho_\pi(j(k))$, $\rho_\sigma(k)$ in place of $r'_{\varpi^{-1}(b)}$, $s'_b$, and $\gamma^-_\sigma$ in place of $\gamma^-_{\sigma^*}$; the properties of
these used in the proof of Lemma \ref{mult:lem:ggpkindb} hold by Lemma \ref{mult:lem:ggpcomb}, as extended in section~\ref{mult:sec:oqsetting}, and that proof applies.
\end{proof}

At an orbit of the first kind let $\varphi=\varphi^{(2)}(p_+)$, $\varrho=(\varphi,\varrho^-)$, $\varrho_k=\varrho(m(k),s(k))$, and $\tilde\lambda$ as after
\eqref{mult:eq:oqlambda}.

\begin{lemma}\label{mult:lem:oqkinda}
At an orbit of the first kind:
\begin{itemize}
\item[(i)] $\varrho$ lies in the closed cone, and $\langle\varrho,\sum\mathrm{wt}(Z_y)\rangle\geq\sum_k|\varrho_k|$;
\item[(ii)] $\tilde\lambda=\sum_{t=1}^N\alpha_t{\bf1}_{[1,t]}$ along $\mathfrak O$ with $\alpha_t\geq0$, and the coefficient of $\alpha_t$ in the pairing of $\varrho$
with \eqref{mult:eq:oqweight}, $\tilde\lambda$ in place of $\lambda$, is $\Sigma^+(\mathsf A_t,\mathsf B_t)+\Sigma^-_t\leq0$, where
$\Sigma^-_t=-\sum_{j(k)\leq\mathsf C_t}\epsilon(k)\varrho_k-\sum_{k\leq\mathsf D_t}\varrho_k$;
\item[(iii)] $\langle\varrho,\nu_{\mathcal C}\rangle\leq-1$.
\end{itemize}
\end{lemma}

\begin{proof}
(i) On $N^*(p_+)$, $\lieu_{\mathcal C}(p_+)$ and $U_d\cap\mathsf V_r$ by Lemma \ref{mult:lem:oqphitwo}. On $Z^+(m(k),s(k))\otimes g_k$ and $Z^-(m(k),s(k))\otimes g_{-k}$
as $\mathrm{lb}\leq\varrho_k\leq\mathrm{ub}$; on $R_y\subseteq Z_y$. On $N^{-,*}$: if $\eta_k$ occurs, $m(k)\leq d$, $\mathrm{ub}\geq1$ and $\varrho_k\geq0$; if $\eta_k-\eta_l$
occurs, $\varrho_k\geq\varrho_l$ by monotonicity, as in the proof of Theorem \ref{mult:thm:oqlp}; if $\eta_k+\eta_l$ occurs and, say, $\varrho_k<0$, then
$\varrho_k=\mathrm{ub}(m(k),s(k))$, and $\varrho_l\geq\mathrm{lb}(m(l),s(l))\geq-\varrho_k$ by Lemma \ref{mult:lem:oqseparation}\,(iv), $m(k)+m(l)\leq p+1$. For the second
assertion all terms are $\geq0$. If $\varrho_k>0$, then $\varrho_k=\mathrm{lb}>0$, so $Z^-(m(k),s(k))$ has no weight $0$, and by Lemma \ref{mult:lem:oqspaces}
$Z^+(m(k),s(k))$ has; so $\eta_k$ is a weight of $Z_y$, contributing $\varrho_k$. If $\varrho_k<0$, then $\varrho_k=\mathrm{ub}<0$, and symmetrically $-\eta_k$
is a weight of $Z_y$, contributing $-\varrho_k$.

(ii) By Lemma \ref{mult:lem:ggpmonotone}, as extended after \eqref{mult:eq:oqlambda}, $\tilde\lambda$ is integral and weakly decreasing, and its last entry,
which is not the first entry of a pair, is the coordinate of the dominant weight $\lambda_\pi$ or $\lambda_\sigma$ on the last vector of its flag,
which is $\gamma_z-\frac12$, $\gamma_z$ or $\gamma_z-1$ with $\gamma_z\geq\frac12$, $\geq0$, $\geq1$ according as the group is of type $B$, of type $D$,
or has no compact Cartan subgroup, hence $\geq0$. The coefficient of $\alpha_t$ is read off from \eqref{mult:eq:oqweight}, with $\sum_{i\leq\mathsf A}\mathrm{wt}\,u_i=\mathrm{wt}\det U_{\mathsf A}$. Let
$\mathsf A,\mathsf B,\mathsf C,\mathsf D$ be the counts at $t$, $\varrho^*=\varrho(p+1-\mathsf A,\mathsf B)$, $\mathsf X=\{k:j(k)\leq\mathsf C\}$, $\mathsf Y=\{k:k\leq\mathsf D\}$,
$S_\pm=\{k:\epsilon(k)=\pm1\}$. For $k\in\mathsf X$ the mark $\mathrm v^-_{j(k)}$ lies among the first $t$ entries, so that $\rho_\pi(j(k))\leq\mathsf A$, and for
$k\notin\mathsf X$, $\rho_\pi(j(k))\geq\mathsf A$; likewise $s(k)\leq\mathsf B$ for $k\in\mathsf Y$ and $s(k)\geq\mathsf B$ for $k\notin\mathsf Y$. So, by
monotonicity: $\varrho_k\leq\varrho^*$ for $k\in S_-\cap(\mathsf X\smallsetminus\mathsf Y)$; $\varrho_k\geq\varrho^*$ for $k\in S_-\cap(\mathsf Y\smallsetminus\mathsf X)$, and for
$k\in S_+\cap\mathsf Y$, as $m(k)\leq d\leq p+1-\mathsf A$; and $-\varrho_k\leq\varrho^*$ for $k\in S_+\cap\mathsf X$, as $\varrho_k\geq0$, $m(k)\leq d$, and, if $\varrho^*<0$,
$\varrho^*=\mathrm{ub}(p+1-\mathsf A,\mathsf B)$ and $\varrho_k\geq-\varrho^*$ by Lemma \ref{mult:lem:oqseparation}\,(iv), $m(k)\leq\mathsf A$. As
$\Sigma^-_t=\sum_{S_-\cap(\mathsf X\smallsetminus\mathsf Y)}\varrho_k-\sum_{S_-\cap(\mathsf Y\smallsetminus\mathsf X)}\varrho_k-\sum_{S_+\cap\mathsf X}\varrho_k-\sum_{S_+\cap\mathsf Y}\varrho_k$,
this gives $\Sigma^-_t\leq(|\mathsf X|-|\mathsf Y|)\varrho^*=(\mathsf C-\mathsf D)\varrho^*$. By Lemma \ref{mult:lem:ggpcomb},
$(\mathsf C-\mathsf D,\mathsf A-\mathsf B)\in\{(0,0),(0,1),(1,1),(-1,0)\}$, and Lemma \ref{mult:lem:oqsigmaplus} at $(r^*,s^*)=(\mathsf A,\mathsf B)$ gives
$\Sigma^+_t+\Sigma^-_t\leq0$ as in the proof of Lemma \ref{mult:lem:ggpbracket}.

(iii) The difference $\lambda-\tilde\lambda$ contributes $-\sum_{\delta^0_{j(k)}=0}\epsilon(k)\varrho_k-\sum_{\delta^0_k=1}\varrho_k$, the first entry of a pair being
$\mathrm v^-_j$ if $\delta^0_j=0$ and $\mathrm w^-_k$ if $\delta^0_k=1$; each $k\in S_+$ contributes $\leq0$, as $\varrho_k\geq0$, and each $k\in S_-$ at most once
with each sign, so that the sum is at most $\sum_k|\varrho_k|$. With (i), (ii), $\langle\varrho^-,\mathrm{wt}\det N^{-,*}\rangle\geq0$ and
$\langle\varphi,\mathrm{wt}\det N^*(p_+)\rangle\geq1$, $N^*(p_+)\neq0$ as $p_+$ is not open,
$\langle\varrho,\nu_{\mathcal C}\rangle\leq\sum_t\alpha_t(\Sigma^+_t+\Sigma^-_t)+\sum_k|\varrho_k|-\langle\varrho,\sum\mathrm{wt}(Z_y)\rangle-1\leq-1$.
\end{proof}

\subsubsection{The theorem}\label{mult:sec:oqtheorem}

We take the base points of section~\ref{mult:sec:oqsetting} such that $\mathcal X=Q_\pi^0\times Q_\sigma^0$ is transversal; for $q$ even this is possible, as
$K'\smallsetminus K'^0$ exchanges the components of $Q_\pi$, and the realization of Lemma \ref{mult:lem:oqrealization} is over all of $Q_\pi$.

\begin{proposition}\label{mult:prop:oqinput}
Let $p\geq0$, $q\geq2$, $p+q\geq3$, $\pi$, $\sigma$ tempered cohomological with \textup{(O$^+$)}, $V=\pi\otimes\sigma$, $B=\tau_\pi\otimes\tau_\sigma$, $d_0$ as in
\eqref{mult:eq:oqdzero}, and $\psi$ a continuous character of $H$. Then \textup{(R1)}, \textup{(G1)}--\textup{(G5)} with \textup{(M$^+$)},
\textup{(G6$_{d_0}$)} and \textup{(G7)} hold, with $T_{\mathcal C}$ as in Proposition \ref{mult:prop:oqorbits} and the cocharacters $\varphi_{\rm st}+k\varrho$, $k$ large,
$\varphi_{\rm st}$ formed with $\varphi^{(2)}$; and for every character $\varepsilon'$ of $L$ trivial on $L^0$ and all $i,d\geq0$
$$
\Hom_L\big(\mathbb H^{-i}(\mathcal X_Q,\mathcal K^Q_d),\varepsilon'\big)\;\cong\;\delta_{i0}\delta_{d,d_0}\,\CC.
$$
\end{proposition}

\begin{proof}
(R1)--(R3): Lemma \ref{mult:lem:oqrealization} and the paragraph following it. (G1): $\mathcal X$ is a product of flag varieties, with finitely many orbits by
Proposition \ref{mult:prop:oqorbits}. (G2), (G3): the paragraph following that proposition. (G4): Theorem \ref{mult:thm:oqlp}. (G5): at an orbit of the first
kind by Lemma \ref{mult:lem:oqkinda}, at an orbit of the second kind by Lemma \ref{mult:lem:oqkindb}, with the paragraph following Lemma \ref{mult:lem:mplus}.
(G6$_{d_0}$): Lemma \ref{mult:lem:oqopen} and Proposition \ref{mult:prop:openorbitterm}, $S_0$ being a torus and $\varepsilon'$ trivial on it. As (G1)--(G5)
hold on every component, Proposition \ref{mult:prop:axiomsG} and Lemma \ref{mult:lem:oqopen} give $\mathbb H^{-i}(\mathcal X',\mathcal K_d\otimes\varepsilon'^{-1})^{G_0}
\cong\delta_{i0}\delta_{d,d_0}\CC$ for a transversal component $\mathcal X'$ and $0$ for the others. Among the representatives of Lemma \ref{mult:lem:oqcomponents}
exactly one is transversal, transversality being preserved by $L$, and for $q$ even the components of either kind forming one $L$-orbit; with
\eqref{mult:eq:koszulhomology} this gives the displayed isomorphism, and for $i=0$ it gives (G7), with equality, by (R3), $\mathcal X$ being transversal.
\end{proof}

For the present datum the hypothesis (An) of section~\ref{mult:sec:hypothesesA} reads, as in section~\ref{mult:sec:caseOGGP}:
\begin{itemize}
\item[(An)] there is a non-zero continuous $H$-equivariant functional $\Lambda:\pi^\infty\hat\otimes\sigma^\infty\to\CC_\psi$.
\end{itemize}

{\em The analytic input.} We use the statements (L1), (L2) and (CL) of section~\ref{mult:sec:caseOGGP}, Blattner's
formula, (Br), and one further statement. In \cite{luo2020} and \cite{chenluo2022}, (L1) and (CL) are stated for
admissible pairs $(W,\mathsf W)$ of every codimension, with $\mathsf W=W\oplus D\oplus Z$ and $Z$ hyperbolic. Here
$m(\Pi)$ is the dimension of the space of continuous linear forms on $\Pi$ that are equivariant for the Bessel subgroup
of $\SO(W)\times\SO(\mathsf W)$ and its character \cite[Definition 2.1.3 and p.~10]{luo2020}. In (L2), the smaller pair
is admissible up to the order of its two spaces \cite[(3.0.2)--(3.0.7)]{luo2020}. For $q$ odd we use these statements
also in codimension $3$. Let $\phi_t$ be as in section~\ref{mult:sec:caseOGGP} for $t\in\frac12\ZZ_{>0}$, and put
$\phi_0=1\oplus\sgn$.
For $m_1,m_2\geq0$ with $m_1m_2$ even, let $\tau$ be a discrete series representation of $\SO(m_1,m_2)$ whose
Harish-Chandra parameter has absolute values $x_1>\cdots>x_m\geq0$, where
$m=\lfloor\frac{m_1}2\rfloor+\lfloor\frac{m_2}2\rfloor$. Then $\tau$ has L-parameter $\phi=\oplus_i\phi_{x_i}$, and the
component group $S_\phi$ is generated by elements $\delta_{x_i}$ attached to the summands $\phi_{x_i}$. Set
$\epsilon_i(\tau)=1$ if the coordinate $x_i$ belongs to the block of $\SO(m_1)$, and $\epsilon_i(\tau)=-1$ otherwise.
For a Whittaker datum $\mathfrak w$ of a quasi-split group $\SO(X)$, or of a product of two such groups, we use the
parametrization $\iota_{\mathfrak w}$ of the Vogan packets over the pure inner forms constructed by Kaletha
\cite[section 5.6]{kaletha2016} from the work of Shelstad, under which the $\mathfrak w$-generic member corresponds to
the trivial character; we write $\chi_\tau=\iota_{\mathfrak w}(\tau)$. This is the parametrization for which the
endoscopic character identities hold with the transfer factors normalized by $\mathfrak w$, by
\cite[Proposition 5.10]{kaletha2016} (which rests on \cite[Theorem 11.5]{shelstad2008}) and the theorem of Shelstad on
spectral transfer recalled there.

\begin{lemma}\label{mult:lem:oqvogan}
Let $X$ be a quadratic space of signature $(m_1,m_2)$ with $m_1m_2$ even and $\SO(X)$ quasi-split, $\mathfrak w$ a Whittaker datum of $\SO(X)$,
$\phi=\oplus_i\phi_{x_i}$ a discrete series parameter of $\SO(X)$, $\tau_0$ the $\mathfrak w$-generic member of its L-packet, and $\tau$ a
discrete series representation of a pure inner form $\SO(X_\alpha)$ with parameter $\phi$. Then
$\chi_\tau(\delta_{x_i})=\epsilon_i(\tau_0)\epsilon_i(\tau)$ for $1\leq i\leq m$.
\end{lemma}

\begin{proof}
We recall the construction of \cite[pp.~613--615]{kaletha2016} for pure inner twists, i.\,e.\ rigid inner twists realized by the trivial
group \cite[p.~592]{kaletha2016}, for which the cohomology set of loc.\ cit.\ attached to a torus $T$ is $H^1(\RR,T)$ and the pairing of
\cite[Corollary 5.4]{kaletha2016} is the Tate--Nakayama pairing. As $\phi$ is discrete, $\phi(\sigma)$ acts by inversion on the maximal torus
of the dual group normalized by $\phi(W_\RR)$, so that the real torus of loc.\ cit., which we denote by $T$, is $\SO(2)^m$, its $i$-th factor $T_i$ being the
one on which the Harish-Chandra parameter has the coordinate $x_i$, and $S_\phi=\hat T^\Gamma=\{\pm1\}^m$, $\delta_{x_i}$ being $-1$ in the
$i$-th coordinate. An admissible embedding $\eta:T\to\SO(X_\alpha)$ is given by an orthogonal decomposition of $X_\alpha$ into oriented
definite planes $P_i$, and a line if $\dim X$ is odd, with $\eta(T_i)=\SO(P_i)$, and the representation attached to $\eta$ has the
Harish-Chandra parameter whose coordinate on $P_i$ is $x_i$; so its sign $\epsilon_i$ is $1$ if and only if $P_i$ is positive definite. Let
$\eta_0:T\to\SO(X)$ and $\eta:T\to\SO(X_\alpha)$ correspond to $\tau_0$ and $\tau$, with planes $P_i^0$ and $P_i$, and let the pure inner
twist be given by an isometry $g_0:X\otimes\CC\to X_\alpha\otimes\CC$ with $z(\sigma)=g_0^{-1}\sigma(g_0)\in\SO(X)(\CC)$. For
$g\in\SO(X)(\CC)$ with $\eta=\Ad(g_0g)\circ\eta_0$, which exists as $\eta_0$ and $\eta$ are admissible, let $h=g_0g$. Then $g^{-1}z(\sigma)\sigma(g)=h^{-1}\sigma(h)$, which lies in
$\eta_0(T)(\CC)=\prod_i\SO(P_i^0)(\CC)$, as $\eta_0$ and $\eta$ are defined over $\RR$, and the invariant of $\tau$ relative to $\tau_0$ is
the class of $\eta_0^{-1}(h^{-1}\sigma(h))$ in $H^1(\RR,T)=\prod_iH^1(\RR,T_i)$. The isometry $h$ maps $P_i^0\otimes\CC$ onto $P_i\otimes\CC$,
compatibly with the orientations, and the $i$-th component of the class is the class in $H^1(\RR,\SO(P_i^0))=\{\pm1\}$ of the real form
$P_i$ of $P_i^0\otimes\CC$. It is trivial if and only if $P_i$ and $P_i^0$ have the same sign, i.\,e.\ the invariant is
$(\epsilon_i(\tau_0)\epsilon_i(\tau))_i$. As the pairing of $H^1(\RR,\SO(2))$ with $\{\pm1\}$ is perfect, the claim follows from
\cite[(5.13)]{kaletha2016}.
\end{proof}

In \cite{chenluo2022} the parametrization is quoted from Vogan \cite[(2.3.1)]{chenluo2022}, and we use:
\begin{itemize}
\item[(V)] for an admissible pair $(X,\mathsf X)$ of codimension $1$ or $3$, the parametrization of the Vogan packets of discrete series parameters
of $\SO(X)\times\SO(\mathsf X)$ by characters of $S_\phi$ with which \cite[Theorem 2.3.2]{chenluo2022} is stated,
for the Whittaker datum $\mathfrak w$ fixed there, is $\iota_{\mathfrak w}$.
\end{itemize}
We call $\mathfrak O$ a {\em GGP order} if its odd positions carry $\mathrm v^+$ or $\mathrm w^-$ and its even positions $\mathrm v^-$ or $\mathrm w^+$,
i.\,e.\ if the first condition of (O$^+$) holds.

\begin{proposition}\label{mult:prop:oqexistence}
Let $p\geq1$, $q\geq2$, and $\pi$, $\sigma$, $\psi$ as above, the order $\mathfrak O$ being a GGP order \textup{(}in particular if
\textup{(O$^+$)} holds\textup{)}. Assume \textup{(L1)}, \textup{(CL)} and \textup{(V)}, and for $q$ odd also \textup{(L2)}. Then
$\dim\Hom_H(\pi^\infty\hat\otimes\sigma^\infty,\psi)=1$. For $p=0$ this holds without these hypotheses.
\end{proposition}

\begin{proof}
Let $\mathsf W=\RR^{p+1,q}$, $W=\RR^{p,q}=e_0^\perp$, so that $\pi^\infty\hat\otimes\sigma^\infty$ is a representation of $\SO(\mathsf W)\times\SO(W)$.

{\em Reduction to $\psi=1$.} For $p\geq1$, as in the proof of Proposition \ref{mult:prop:oggpexistence}, $\chi^-$ on $H$ is the restriction of
$\chi^-$ on $H'$, and $\sigma\otimes\chi^-$ is again tempered cohomological, with the same Harish-Chandra order, $\chi^-$ being trivial on $H'^0$.
So it suffices to treat $\psi=1$, for all $\sigma$.

{\em Packets.} If $m_1m_2$ is even, the tempered cohomological representations of $\SO(m_1,m_2)$ are discrete series representations,
and their Harish-Chandra entries and blocks in the sense of section~\ref{mult:sec:oqsetting} are the $x_i$ and the signs $\epsilon_i$. If $m_1$
and $m_2$ are odd, they are the representations $\eta\rtimes\tau$, $\eta\in\{1,\sgn\}$, induced from the parabolic subgroup stabilizing an
isotropic line, with Levi factor $\GL_1(\RR)\times\SO(m_1-1,m_2-1)$, and $\tau$ a discrete series representation whose entries and blocks
are those of $\eta\rtimes\tau$, all $\geq1$ (section~\ref{mult:sec:oqsetting}); as for $\SO(2k+1,1)$ in the proof of Proposition
\ref{mult:prop:oggpexistence}, $\eta\rtimes\tau$ is irreducible, of parameter $\oplus_i\phi_{x_i}\oplus2\eta$, by the compatibility of the parametrization with parabolic induction, cf.\ \cite[proof of Lemma 5.1.1]{chenluo2022}.

{\em The characters.} Let $(X,\mathsf X)$ be an admissible pair of codimension $1$ or $3$, $\Pi=\tau\boxtimes\tilde\tau$ a discrete series
representation of $\SO(X)\times\SO(\mathsf X)$, of parameter $\phi$, and $P(x)$ the position of an entry $x$ of $\tau$ or $\tilde\tau$ in the
decreasing arrangement of all of them. By \cite[(2.3.4)]{chenluo2022}, $\chi_\phi(\delta_x)$ is the product of a sign depending only on the
dimensions with the root numbers $\varepsilon(\frac12,\phi_x\otimes\phi_y,\psi_\RR)$, $y$ running through the entries of the other factor; these are
$+1$ or $-1$ according as the half-integral one of $x$, $y$ is the larger or the smaller one, also if one of them is $0$, as
$\varepsilon(\frac12,\phi_t)^2=1$ for $t\in\frac12+\ZZ$. So $\chi_\phi(\delta_x)=c_x(-1)^{P(x)}$, $c_x$ depending only on the dimensions and the index
of $x$ among the entries of its own factor, the number of entries of the other factor larger than $x$ being $P(x)$ minus that index. Assume now
that the family of pure inner forms of $(X,\mathsf X)$ contains a pair $(X_0,\mathsf X_0)$ on which, for every parameter of either factor, there
is a member $\Pi_0$ with $m(\Pi_0)=1$, of that parameter on that factor, with all signs $\epsilon_i$ equal to $1$ on both factors, and whose
order has the entries of the factor of $\mathsf X_0$ at the odd positions. By construction, $\iota_{\mathfrak w}$ for $\SO(X)\times\SO(\mathsf X)$ is the product of the parametrizations of the
factors for the Whittaker data induced by $\mathfrak w$, and the Whittaker datum of (CL) depends only on the family.
Writing $\epsilon_x=\epsilon_i$ for $x=x_i$ and $P_0$ for the positions in $\Pi_0$, we therefore deduce from (L1), (CL),
(V) and Lemma \ref{mult:lem:oqvogan} applied to $\Pi_0$ that $\epsilon_x(\tau_{\rm gen})=c_x(-1)^{P_0(x)}$ for the
generic member $\tau_{\rm gen}$ of the packet of the factor of $x$. By (L1), (CL) and the bijectivity of the parametrization, $m(\Pi)=1$ if and only if $\chi_\Pi=\chi_\phi$, i.\,e.\ by (V) and Lemma \ref{mult:lem:oqvogan} if and only
if $\epsilon_x(\Pi)=(-1)^{P(x)-P_0(x)}$ for all entries $x$. As $P_0(x)$ is odd for the entries of $\mathsf X$ and even for those of $X$, $m(\Pi)=1$
if and only if the order of $\Pi$, marked as in section~\ref{mult:sec:oqsetting}, is a GGP order.

{\em $q$ even.} Let $q$ be even, $q\geq0$, and $(X,\mathsf X)=(\RR^{p,q},\RR^{p+1,q})$. Then $\pi$ and $\sigma$ are discrete series
representations, and the compact pair $(\RR^{p+q,0},\RR^{p+q+1,0})$ belongs to the family of pure inner forms. By (Br), for finite
dimensional representations of $\SO(p+q+1)\times\SO(p+q)$ the multiplicity is $1$ if and only if the entries interlace, those of
$\SO(p+q+1)$ coming first, and for every parameter of either factor there is a parameter of the other one in this position, obtained by
adding or subtracting $\frac12$, and adding an entry $0$ if necessary. So the assumption above holds, and $m(\sigma\boxtimes\pi)=1$ if and only if $\mathfrak O$ is a GGP order. For
$q=0$ this is (Br).

{\em $q$ odd, $p$ even.} Then $\pi=\eta\rtimes\tau$. Let $w_-\in W=\RR^{p,q}$ with $(w_-,w_-)=-1$, $z=e_0+w_-$, and $\tilde U=\langle
e_0,w_-\rangle^\perp\cong\RR^{p,q-1}$, so that the stabilizer of $\RR z$ in $\SO(\mathsf W)$ has the Levi factor $\GL(\RR z)\times\SO(\tilde U)$ and
$W=\tilde U\oplus\RR w_-$. By (L2), $m(\sigma\boxtimes\pi)=m(\tau\boxtimes\sigma)$ for the pair $(\tilde U,W)$, which after changing the sign of
the quadratic forms is $(\RR^{q-1,p},\RR^{q,p})$, with $p$ even. Changing the sign exchanges the blocks, so that the marks $\mathrm v^\pm$,
$\mathrm w^\pm$ of the new pair are the marks $\mathrm w^\mp$, $\mathrm v^\mp$ of the old one, the entries of $\tau$ being those of $\pi$; this
preserves the classes $\{\mathrm v^+,\mathrm w^-\}$ and $\{\mathrm v^-,\mathrm w^+\}$, hence the GGP orders, and the case $q$ even applies.

{\em $q$ odd, $p$ odd.} Then $\sigma=\eta\rtimes\tau$, induced from the stabilizer of an isotropic line of $W$, with Levi factor
$\GL_1(\RR)\times\SO(\tilde W)$, $W=\tilde W\oplus\mathbb H$, $\mathbb H$ a hyperbolic plane, $\tilde W\cong\RR^{p-1,q-1}$. By (L2),
$m(\sigma\boxtimes\pi)=m(\tau\boxtimes\pi)$ for the pair $(\tilde W,\mathsf W)$, $\mathsf W=\tilde W\oplus\RR e_0\oplus\mathbb H$, of codimension
$3$, and $\tau$, $\pi$ are discrete series representations. Its family of pure inner forms contains $(\RR^{p+q-2,0},\RR^{p+q,1})$. For $n=p+q$,
Proposition \ref{mult:prop:oggpexistence} and (L2) give, for the discrete series $\pi_1$ of $\SO(n,1)$ and the representation $\tau_0$ of
$\SO(n-2)$ whose entries interlace with those of $\pi_1$, those of $\pi_1$ coming first, $m(\tau_0\boxtimes\pi_1)=1$, all signs being $1$; and for
every parameter of either factor there is one of the other in this position, the entries of $\tau$ being $\geq1$. So the assumption above
holds, and $m(\tau\boxtimes\pi)=1$ if and only if $\mathfrak O$, which is the order of $\tau\boxtimes\pi$, is a GGP order.

{\em $p=0$.} Here $H'=\SO(q)=K'^0$, and $\dim\Hom_H(\pi^\infty\hat\otimes\sigma^\infty,\CC)$ is the multiplicity of $\sigma^\vee$ in
$\pi|_{\SO(q)}$. For $q$ even it is computed by Blattner's formula as in the case $n$ odd of the proof of Proposition
\ref{mult:prop:oggpexistence}, $\SO(1,q)$ being isomorphic to $\SO(q,1)$: it is $1$ if and only if the entries of $\sigma$ and $\pi$ interlace,
those of $\sigma$ coming first. For $q$ odd, $\pi=\eta\rtimes\tau$ with $\tau$ an irreducible representation of $\SO(q-1)$, $\pi|_{\SO(q)}\cong
\mathrm{Ind}_{\SO(q-1)}^{\SO(q)}\tau$, and by Frobenius reciprocity and (Br) the multiplicity is $1$ if and only if the entries of $\sigma$ and
$\tau$ interlace, those of $\sigma$ coming first. As all marks are $\mathrm v^-$ and $\mathrm w^-$, in both cases this is the condition that
$\mathfrak O$ is a GGP order.

{\em Continuity.} For $p\geq1$, $m$ is the dimension of the space of continuous $H$-invariant forms on $\pi^\infty\hat\otimes\sigma^\infty$
\cite[p.~10]{luo2020}, and for $p=0$ the multiplicity computed is that of $\sigma^\vee$ in $\pi^\infty$; this is the assertion. The proof shows moreover that the dimension is $0$ if $\mathfrak O$ is not a GGP order, as it is at most $1$ by \cite{sunzhu2012}.
\end{proof}

By Proposition \ref{mult:prop:oqexistence}, under (O$^+$) the hypothesis (An) holds for $p=0$, and for $p\geq1$ it
follows from (L1), (CL) and (V), together with (L2) when $q$ is odd. Here (L1), (L2) and (CL) are statements of
\cite{luo2020} and \cite{chenluo2022}, whereas (V), a compatibility of parametrizations, is not proved here. We carry (An) as a hypothesis in (3) of the
following theorem.

\begin{theorem}[Theorem O$'$]\label{mult:thm:Oprime}
Let $p\geq0$, $q\geq2$, $p+q\geq3$, and let $\pi$ and $\sigma$ be tempered cohomological representations of $\SO(p+1,q)$ and $\SO(p,q)$ whose
Harish-Chandra order satisfies \textup{(O$^+$)}, $V=\pi\otimes\sigma$, $B=\tau_\pi\otimes\tau_\sigma$ the tensor product of the bottom layers,
$\mathrm{Fil}_\bullet V$ the product of the Hodge filtrations, $\psi$ a continuous character of $H$, $\varepsilon=\psi|_L$, and $d_0$ as in
\eqref{mult:eq:oqdzero}. Then:
\begin{itemize}
\item[(1)] $\Hom_L\big(\mathbb H^{-i}(\mathcal X_Q,\mathcal K^Q_d),\varepsilon'\big)\cong\delta_{i0}\delta_{d,d_0}\,\CC$ for every character $\varepsilon'$ of $L$ trivial on $L^0$ and all
$i,d\geq0$;
\item[(2)] $\dim\Hom_{\lieh,L}(V,\psi)\leq1$, $\dim\Hom_H(V^\infty,\psi)\leq1$, $V=\mathrm{Fil}_{d_0}V+W_\psi(V)$, and every element of
$\Hom_{\lieh,L}(V,\psi)$ vanishes on $\mathrm{Fil}_{d_0-1}V$; $\dim\Hom_L(B,\varepsilon)=1$ if $d_0=0$ and $=0$ if $d_0>0$; if $d_0=0$, then
$V=B+W_\psi(V)$ and the restriction to $B$ is injective;
\item[(3)] if \textup{(An)} holds, then $\dim\Hom_H(V^\infty,\psi)=1$, $\Hom_{\lieh,L}(V,\psi)=\CC\cdot\Lambda|_V$, and every element of it is continuous
and extends uniquely to an $H$-equivariant functional; if $d_0=0$, the restriction maps
$\Hom_H(V^\infty,\psi)\to\Hom_{\lieh,L}(V,\psi)\to\Hom_L(B,\varepsilon)$ are isomorphisms of lines; if $d_0>0$, every element of $\Hom_{\lieh,L}(V,\psi)$
vanishes on $B$, and $V\neq B+W_\psi(V)$.
\end{itemize}
Here $\Lambda$ is a non-zero element of $\Hom_H(V^\infty,\psi)$, which exists by \textup{(An)}.
\end{theorem}

\begin{proof}
(1) is Proposition \ref{mult:prop:oqinput}. For $i=d=0$, (1) and (R3) give $\dim\Hom_L(B,\varepsilon)=\delta_{d_0,0}$. Theorem \ref{mult:thm:A}\,(3), whose
hypotheses hold by Proposition \ref{mult:prop:oqinput}, gives (2) and, under (An), (3); restriction from $V^\infty$ to $V$ is injective by density.
\end{proof}

For $q=1$, (O$^+$) is the interlacing condition of section~\ref{mult:sec:caseOGGP}, $d_0=0$, and the statement of Theorem O$'$ is that of Theorem O
(Theorem \ref{mult:thm:O}), which is proved there with (M) in place of (M$^+$).

\begin{remark}\label{mult:rmk:oqpreprints}
Assertions (1) and (2) of Theorem O$'$ do not depend on \cite{luo2020} and \cite{chenluo2022}; (3) is stated under (An), which by
Proposition \ref{mult:prop:oqexistence} follows from (L1), (L2), (CL) and (V). The first three are statements of these papers, cf.\ Remark
\ref{mult:rmk:oggppreprints}: \cite[Theorem 8.3.2 and Corollary 3.0.7\,(1)]{luo2020} and \cite[Theorem 1.0.2]{chenluo2022}, which is
\cite[Theorem 2.3.2]{chenluo2022}. For Kaletha's parametrization, Lemma \ref{mult:lem:oqvogan} gives the description of the discrete series in a Vogan
packet in terms of the pure inner forms of the compact Cartan subgroup, which goes back to Shelstad. Hypothesis (V) is
stated separately because Chen and Luo do not specify their parametrization beyond its base point, and Kaletha leaves
aside the comparison of his parametrization with that of Adams, Barbasch and Vogan \cite[p.~612]{kaletha2016}. For $q=1$ the packets of $\SO(2k,1)$ are singletons and (V) is not needed. For $p=0$ only Blattner's formula and the branching law
for $\SO(q)\supseteq\SO(q-1)$ enter.
\end{remark}

\begin{remark}\label{mult:rmk:oqliterature}
(a) Under (L1), (CL) and (V), together with (L2) when $q$ is odd, Proposition \ref{mult:prop:oqexistence} and its proof,
combined with \cite{sunzhu2012}, show that $\Hom_H(\pi^\infty\hat\otimes\sigma^\infty,\psi)$ is a line exactly at the
GGP orders, with or without $+$-interlacing. This is as predicted by the local Gan--Gross--Prasad conjecture for
tempered representations of real special orthogonal groups (Luo \cite{luo2020}, Chen--Luo \cite{chenluo2022}). Assertions
(1) and (2) of Theorem O$'$ do not depend on this statement.

(b) Condition (O$^+$) requires minus marks for $q\geq2$, so that the interlacing condition $\Hom_{\SO(p+q,\CC)}(E_a\otimes E_b,\CC)\neq0$ of the
coefficient systems, which forces the Harish-Chandra order $\mathrm v\mathrm w\mathrm v\cdots$, never gives an order with (O$^+$) for $q\geq2$
(section~\ref{mult:sec:oqsetting}). Orders without $+$-interlacing are not treated here; as in Remark \ref{mult:rmk:ggpbeyond}, Theorem \ref{mult:thm:oqlp} applies to
them, but (M$^+$) and the open orbit term are not known in general, and outside (O$^+$) (M$^+$) can fail (Proposition
\ref{mult:prop:Ubfails}\,(3)).
\end{remark}

\endgroup

\section*{Formalization}

Parts of this paper are formalized in the proof assistant Lean~4 with the library Mathlib. The formalization covers algebraic and
combinatorial steps of the proofs of Proposition \ref{mult:prop:multone} and of Theorems \ref{mult:thm:A}\,(1), (2), \ref{mult:thm:Aq}, \ref{mult:thm:U}\,(1),
\ref{mult:thm:G}, \ref{mult:thm:rsorbits}, \ref{mult:thm:rslp}, \ref{mult:thm:sp} and \ref{mult:thm:O}\,(2)--(4).
The geometric results, among them the localization along the orbits, and the results quoted from the literature enter as hypotheses of the formal statements. These are
therefore conditional, and some of them cover only a part of the printed statement; the differences are listed in the repository. No proof in this paper depends on the formalization. The Lean code was
written with the artificial intelligence models named below. It is available at
\begin{center}
\url{https://github.com/drjanosch42/invariant-functionals-harish-chandra-modules},\\
commit \nolinkurl{3523674b4dbeff7a63c34f9157da4662e23ddcb0}, and archived under \url{https://doi.org/10.5281/zenodo.25803156}.
\end{center}

\section*{Acknowledgements}

Artificial intelligence models were used in the preparation of this paper, both for the exploration of proofs
and for drafting the manuscript. The following models were used: Anthropic's Claude models Claude Opus 5.5, Claude Opus 5.6, Claude Fable 5.2, Claude
Sonnet 5.5, Claude Sonnet 5.6 and Claude Haiku 5.5, Google's Gemini 4 Neon, and Mistral AI's Mistral Large 4. The author bears sole responsibility for the content of this paper.

\end{document}